\documentclass[11pt,reqno]{amsart}
\usepackage{amsmath,amssymb,amsthm}
\usepackage[letterpaper,textwidth=6.32in,textheight=9.35in,centering,headheight=14pt,headsep=16pt]{geometry}
\usepackage{microtype}
\usepackage[hidelinks,bookmarksnumbered]{hyperref}
\hypersetup{bookmarksdepth=3,pdfauthor={Kaixin Deng and Senping Luo},pdftitle={Classification of Minimizers for the Riesz Liquid Drop Model in Dimension Three}}
\newcommand{\R}{\mathbb R}
\newcommand{\E}{\mathcal E}
\newcommand{\Av}{\mathop{\rm Av}}
\newtheorem{theorem}{Theorem}[section]
\newtheorem{lemma}[theorem]{Lemma}

\newtheorem{remark}{Remark}[section]
\newcommand{\bremark}{\begin{remark} \em}
\newcommand{\eremark}{\end{remark} }
\newtheorem{numericallemma}[theorem]{Numerical Lemma}
\numberwithin{equation}{section}
\allowdisplaybreaks[2]
\title[Minimizers for the Riesz liquid drop model]{Classification of Minimizers for the
Riesz Liquid Drop Model in Dimension Three}
\author{Kaixin Deng}
\address[K.~Deng]{School of Mathematics and Statistics, Jiangxi Normal University, 330022 Nanchang, P.~R.~China}
\email[K.~Deng]{Dengkaixin1999@163.com}
\author{Senping Luo}
\address[S.~Luo]{School of Mathematics and Statistics, Jiangxi Normal University, 330022 Nanchang, P.~R.~China}
\email[S.~Luo]{luosp1989@163.com}
\date{Research draft, December 2026}
\begin{document}
\begin{abstract}
We consider Gamow's liquid drop model in dimension three with the
Coulomb interaction replaced by the Riesz interaction $|x-y|^{-s}$,
$0<s<3$. We prove that the existence and shape of minimizers are
completely determined by a single comparison between a ball and
two equal balls at infinite separation. More precisely, let $V_*(s)$
be the volume at which the energy of a ball equals twice the energy
of a ball of half its volume. For every $0<s<3$, the ball is the
unique minimizer up to translations for $0<V\leq V_*(s)$, whereas
no minimizer exists for $V>V_*(s)$. In particular, no other shape
intervenes between the spherical regime and the loss of existence.
\end{abstract}
\maketitle

\section{Introduction}
In Gamow's liquid drop model~\cite{Gamow}, the ball minimizes the
surface energy and maximizes the Coulomb energy among all drops of
a given volume. In this paper we consider the corresponding problem
in dimension three for the Riesz potential $|x-y|^{-s}$, $0<s<3$.
The classical model corresponds to $s=1$. For the origins of the
problem and its applications we refer to Choksi, Muratov and
Topaloglu~\cite{CMT}.

Let us replace a ball by two balls of half its volume and let the
distance between them tend to infinity. The surface energy increases
by a factor of $2^{1/3}$, whereas the interaction energy decreases
to $2^{s/3-1}$ times its original value. These two changes balance
at precisely one volume. Could a nonspherical drop have lower energy
than the ball below this volume? Above it, can a nonspherical drop
attain the infimum?

We answer both questions in the negative. At the critical volume,
two equal balls whose distance tends to infinity form a minimizing
sequence. The only minimizer, however, is a single ball.

\begin{theorem}[Classification of Minimizers]\label{main:thm}
Let $0<s<3$ and $V>0$. For a measurable set $E\subset\R^3$,
let $P(E)$ denote its De Giorgi perimeter. Consider
\begin{equation*}
 e_s(V)=\inf_{|E|=V}\E_s(E),\qquad
 \E_s(E)=P(E)+D_s(E),\qquad
 D_s(E)=\frac12\iint_{E\times E}\frac{dx\,dy}{|x-y|^s}.
\end{equation*}
With $a=3-s$, set
\begin{equation}\label{main:cross}
 V_*(s)=\frac{4\pi}{3}
 \left(\frac{a(1+a)(3+a)}{2^{1+a}\pi}
             \frac{2^{1/3}-1}{1-2^{-a/3}}\right)^{3/(1+a)} .
\end{equation}
Then the following assertions hold.
\begin{enumerate}
\item[\textup{(i)}] If $0<V\le V_*(s)$, the ball of volume $V$
is the unique minimizer up to translations and sets of measure zero.
\item[\textup{(ii)}] If $V>V_*(s)$, the infimum $e_s(V)$ is not attained.
\end{enumerate}
\end{theorem}

\begin{remark}
For $s\geq3$ and $V>0$, no set of volume $V$ has finite energy.
Indeed, by continuity of translations in $L^1(\R^3)$,
$|E\cap(E+z)|\to V$ as $z\to0$. Hence for some $\delta>0$,
\[
 D_s(E)=\frac12\int_{\R^3}\frac{|E\cap(E+z)|}{|z|^s}\,dz
 \geq\pi V\int_0^\delta r^{2-s}\,dr=+\infty .
\]
For the renormalization at $s=3$ and its relation to the
$0$-fractional perimeter, see De Luca, Novaga and Ponsiglione~\cite{DNP}.
\end{remark}

Let $B=B_1(0)$, $V_0=|B|=4\pi/3$, $\sigma=2^{1/3}$ and
$R=(V/V_0)^{1/3}$. By scaling, we have
\begin{equation}\label{main:ball}
 \E_s(RB)=4\pi R^2+D_s(B)R^{3+a},\qquad
 D_s(B)=\frac{2^{3+a}\pi^2}{a(1+a)(3+a)} .
\end{equation}
It follows from \eqref{main:cross} that
\[
 2\E_s((R/\sigma)B)-\E_s(RB)
 =4\pi(\sigma-1)R^2\left[1-
       \left(\frac{V}{V_*(s)}\right)^{(1+a)/3}\right].
\]
In particular, for the Coulomb and inverse-square potentials we obtain
\[
 V_*(1)=5\,\frac{2^{1/3}-1}{1-2^{-2/3}},\qquad
 V_*(2)=\frac{16}{3\sqrt\pi}.
\]

For $s=1$, Choksi and Peletier~\cite{CP} conjectured that the
ball minimizes up to the volume determined by the two-ball comparison
and that no minimizer exists above it. Frank~\cite[Problems~2.1 and~2.2]{Frank}
asked for which dimensions and exponents this description holds
and, in particular, whether minimizers can exist at arbitrarily
large volumes when the exponent exceeds two. Theorem~\ref{main:thm}
answers both questions in dimension three.

For small volumes, the main difficulty is to bound the loss in Riesz
energy by the perimeter excess. For results on the minimality and
stability of the ball we refer to Kn\"upfer and Muratov~\cite{KM},
Julin~\cite{Julin}, Bonacini and Cristoferi~\cite{BC}, and
Figalli, Fusco, Maggi, Millot and Morini~\cite{FFMMM}.
For sufficiently small $s$, Bonacini and Cristoferi~\cite{BC}
proved that the ball is the unique minimizer whenever a minimizer
exists. For all $0<s<3$, Frank and Nam~\cite[Theorems~1 and~2]{FN}
proved existence for $0<V\le V_*(s)$. They also showed that
nonexistence for every $V>V_*(s)$ implies minimality of the ball
for $V\le V_*(s)$ and uniqueness for $V<V_*(s)$.

In the Coulomb case, Chodosh and Ruohoniemi~\cite{CR} proved that
the ball is the unique minimizer for $0<V\le1$. At the other end,
Kn\"upfer and Muratov~\cite{KM} and Lu and Otto~\cite{LO} proved
nonexistence for sufficiently large volumes. Frank, Killip and
Nam~\cite{FKN} obtained the explicit bound $V>8$, which
Schulz~\cite{Schulz} improved to $V\ge7.5$.
Chodosh and Gianocca~\cite[Theorem~1.1]{CG} proved the full
classification for $s=1$, including uniqueness at $V=V_*(1)$.
Their use of the Newtonian equilibrium measure in the first
variation is the starting point of Section~\ref{part:small}.

The distinction between minimality and stationarity is already
apparent for $s=1$. Frank~\cite{FrankBif} constructed a branch of
nonspherical critical points bifurcating from the ball of volume
$10$, well above $V_*(1)$. For volumes below the threshold,
Gao and Zhang~\cite{GZstab} showed that the optimal quadratic
stability constant vanishes linearly as $V\uparrow V_*(1)$.
In a separate work, Gao and Zhang~\cite{GZ} proved the classification
for $s$ in a two-sided neighborhood of $1$. For the planar problem
with kernel $|x-y|^{-1}$
we refer to Luo and Wei~\cite{LW}.

For $s\le2$, Frank and Nam~\cite[Theorem~3]{FN} proved
nonexistence for sufficiently large volumes. The plane-cut
argument of Frank, Killip and Nam~\cite{FKN} bounds an interaction
of exponent $s-1$. For $2<s<3$ we have
$\int_1^\infty r^{1-s}\,dr<\infty$, so this bound alone does not
rule out long drops of fixed cross section. For an estimate on
the thickness of possible minimizers at large volumes, see
Mazzoleni, Pratelli and Ruffini~\cite[Theorem~1.1]{MPR}, whose
parameter is $\alpha=3-s$. We shall also estimate the interaction
at short distances.

\subsection{Two comparisons}
We identify sets that agree almost everywhere. For a set of volume $V_0$, let
\begin{equation}\label{main:notation}
 p=\frac{P(E)}{4\pi},\quad d=p-1,\quad
 q_s=\frac{D_s(E)}{D_s(B)},\quad
 t=\frac{D_s(B)}{4\pi}R^{1+a},\quad
 t_s=\frac{\sigma-1}{1-\sigma^{-a}} .
\end{equation}
By scaling and comparison with two equal balls at infinite separation, we obtain
\[
 \frac{\E_s(RE)}{4\pi R^2}=p+tq_s,\qquad
 \frac{e_s(V)}{4\pi R^2}\le\min\{1+t,\sigma+t\sigma^{-a}\}.
\]
The two affine functions agree at $t_s$, corresponding to $V_*(s)$.
Let $g_E(r)$ denote the spherical mean of $|E\cap(E+r\omega)|/V_0$ and set
\begin{equation}\label{main:profile}
 \theta=\frac{d}{\sigma-1},\qquad
 v(r)=(1-\theta)g_B(r)+\theta g_B(\sigma r).
\end{equation}
For $p\le\sigma$ this is a convex combination. By \eqref{rd:pre:over},
\[
 (g_E-v)(0)=(g_E-v)'(0+)=0 .
\]
For $B_a=\int_0^\infty r^{a-1}g_B(r)\,dr$, polar integration gives
\begin{equation}\label{main:mellin}
 \begin{aligned}
 p+tq_s&=(1-\theta)(1+t)+\theta(\sigma+t\sigma^{-a})\\
 &\quad+\frac{t}{B_a}\int_0^\infty r^{a-1}(g_E-v)(r)\,dr .
 \end{aligned}
\end{equation}
The last integral remains finite at $a=0$ for bounded $E$,
even though $B_a\to\infty$.

\begin{lemma}\label{main:reduction}
Fix $0<s<3$. Suppose every minimizer for $t>t_s$ satisfies
$p\le\sigma$. If the ball is the unique minimizer at $t=t_s$,
then Theorem~\ref{main:thm} holds at this exponent.
\end{lemma}
\begin{proof}
At $t=t_s$ the two affine functions in \eqref{main:mellin} coincide.
It follows that for every set other than a ball
\begin{equation}\label{main:slope}
 d-t_s(1-q_s)=\frac{t_s}{B_a}
       \int_0^\infty r^{a-1}(g_E-v)(r)\,dr>0.
\end{equation}
If $t<t_s$, then $d-t(1-q_s)>0$ since $q_s\le1$.
If $t>t_s$, a minimizer cannot be a ball and has $0<\theta\le1$
by hypothesis. Thus \eqref{main:mellin} yields
\[
 p+tq_s>(1-\theta)(1+t)+\theta(\sigma+t\sigma^{-a})
          \ge\sigma+t\sigma^{-a},
\]
contrary to the upper bound obtained by separating the two balls.
\end{proof}

At the first exponent at which uniqueness could fail, the ball
is still a minimizer by continuity. We call a second minimizer
at $t_s$ a \emph{tied minimizer}. Keeping this set fixed and applying
\eqref{main:slope} at each smaller exponent, we obtain
\[
 \int_0^\infty r^{y-1}(g_E-v)(r)\,dr
 \begin{cases}
 =0 & y=a,\\
 >0 & a<y<3 .
 \end{cases}
\]
We shall use these one-sided inequalities to compare the same set
with the ball for more singular kernels.

\subsection{Outline of the proof}
In Section~\ref{sec:pre} we derive geometric estimates for the overlap.
In Section~\ref{part:small} we use Newtonian capacity to give an
analytic proof of both assertions for $0<s\le1.07$. For larger $s$
we also use numerical lemmas. In Sections~\ref{part:enclosure}
and~\ref{part:gaussian} we prove the perimeter bound required in
Lemma~\ref{main:reduction}. Thus for each $s$ it remains to prove
uniqueness at the critical volume.

In Section~\ref{part:near} we prove uniqueness up to and including
$s=2.01$. In Section~\ref{sec:first} we show that at the first
exponent at which uniqueness fails, the function
\[
 y\longmapsto\log\left(\frac{D_{3-y}(B)-D_{3-y}(E)}{3-y}\right)
\]
is convex and extends continuously to $y=0$.
In Sections~\ref{part:inter}--\ref{part:angles} we use the boundary
equation and moment identities to rule out a second minimizer up
to and including $s=2.74$. For $2.74<s<3$, in
Sections~\ref{part:log}--\ref{crit:sec4} we use two fixed Mellin
moments and a sharper comparison near $y=0$. We complete the proof
in Section~\ref{final:proof}.

We make all numerical comparisons on compact subsets of Euclidean
spaces. In Section~\ref{sec:compact} we distinguish multipliers
of integrated identities, common to every boundary point, from
pointwise multipliers. If the expression depends affinely
on $m$ common coefficients, \eqref{num:dual} reduces the comparison to a maximum
over at most $m+1$ points and their weights. Bounds such as
\eqref{cen:compact}, \eqref{cl:ex:compact},
\eqref{crit:curves:optimization} and \eqref{crit:finite} include
the integration, truncation and interpolation errors over the
entire parameter domain.

\tableofcontents

\section{Variations, cuts and interaction deficits}\label{sec:pre}

\subsection{Scaling, existence and first variation}
We first pass from the normalization $|E|=V_0$ to one in which
the unit ball minimizes the energy per unit volume among all balls.
Let
\begin{equation}\label{main:dimension}
 \alpha_s=\frac{4\pi}{aD_s(B)}=\frac{(1+a)(3+a)}{2^{1+a}\pi},
 \qquad n=(at)^{3/(1+a)}=\frac{V}{V_0\alpha_s^{3/(1+a)}} .
\end{equation}
After dilation by $n^{1/3}$, we minimize $P+\alpha_s D_s$ at
volume $v=nV_0$. For a ball of radius $b$, the energy per unit
volume is $3/b+3b^a/a$, minimized at $b=1$. In this normalization
we write $\alpha_s$ as $\alpha$. Then
\begin{equation*}
 u=P(E)/v=3p/n^{1/3},\qquad p\ge\sigma
    \quad\Longleftrightarrow\quad u\ge3(2/n)^{1/3}.
\end{equation*}
Here $p$ is the ratio of the perimeter of the set to that of
the ball of the same volume. At the critical volume let $n_*=(at_s)^{3/(1+a)}$. Writing
$L=(\log\sigma)/2$, we have
\begin{equation}\label{main:nstar}
 n_*=\sqrt2\left(\frac{a\sinh L}{\sinh(aL)}\right)^{3/(1+a)},
 \qquad
 \begin{cases}
 \sqrt2\le n_*<2,&0<a\le1,\\
 n_*>1.4,&1\le a\le2.
 \end{cases}
\end{equation}
Indeed $at_s=e^{(1+a)L}a\sinh L/\sinh(aL)$.
For $a\le1$ the quotient in parentheses is at least one, while
$at_s\le\sigma$ by concavity of $1-\sigma^{-a}$.
For $1\le a\le2$ the quotient is at least $1/\cosh L$ by
monotonicity of $\sinh x/x$, and $\cosh^3 L=(1+\sigma)^3/(8\sqrt2)<50/49$.

For sets of volume $V_0$ we write
\begin{equation}\label{main:ms}
 M_s(E)=\frac{2D_s(E)}{V_0^2},\qquad
 m_s=M_s(B)=\frac{9\cdot2^a}{a(1+a)(3+a)},\qquad
 B_a=\frac{m_s}{3}.
\end{equation}

Write $g_E(r)=\Av_\omega |E\cap(E+r\omega)|/|E|$,
where $\Av_\omega$ denotes normalized integration on the unit sphere.
For sets of arbitrary volume, the translation formula for functions
of bounded variation gives
\begin{equation}\label{rd:pre:over}
 g_E(r)\ge\left(1-\frac{P(E)}{4|E|}r\right)_+,\qquad
 g_E'(0+)=-\frac{P(E)}{4|E|}.
\end{equation}
Indeed, the loss of overlap equals half the measure of the symmetric
difference, and $\Av_\omega|\omega\cdot\nu|=1/2$ for each unit vector $\nu$.
Also $D_s(E)=2\pi|E|\int_0^\infty r^{a-1}g_E(r)\,dr$.
Computing the volumes of the two spherical caps, we obtain
$g_B(r)=(1-3r/4+r^3/16)\mathbf1_{[0,2]}(r)$, proving
\eqref{main:ball}. At volume $V_0$ it follows that
\begin{equation*}
 (1+a/3)(2/3)^a p^{-a}\le q_s\le1 .
\end{equation*}
To prove the upper bound, we use the rearrangement inequality~\cite{Riesz} to obtain
\begin{equation}\label{rd:pre:dist}
 3\int_0^r u^2g_E(u)\,du
 =\frac1{V_0^2}\iint_{E\times E}\mathbf1_{\{|x-y|\le r\}}\,dx\,dy
 \le 3\int_0^r u^2g_B(u)\,du.
\end{equation}
By the layer-cake representation,
\begin{equation}\label{rd:pre:layer}
 \frac{D_s(B)-D_s(E)}s
 =\frac{3V_0^2}{2}\int_0^\infty r^{-1-s}
    \int_0^r u^2(g_B-g_E)(u)\,du\,dr .
\end{equation}
If the set is not a ball, the isoperimetric inequality gives $p>1$.
Hence the inner integral is positive near zero by \eqref{rd:pre:over}. Thus $q_s<1$.

At $|E|=V_0$ the coefficient of $D_s$ in the unnormalized
functional $P+\alpha D_s$ is $\alpha=4\pi t/D_s(B)$.
We recall the compactness argument of Frank and Lieb~\cite{FL}
and the comparison used by Frank and Nam~\cite{FN} to prove
existence up to the critical volume.

\begin{lemma}\label{found:binding}
The function $e_s$ is continuous on $(0,\infty)$. If
$e_s(V)<e_s(u)+e_s(V-u)$ for every $0<u<V$, then $e_s(V)$
is attained.
\end{lemma}
\begin{proof}
By scaling and the relative isoperimetric inequality on unit cubes, we have
\[
 h^2\le\frac{e_s(h^3V)}{e_s(V)}\le h^{6-s}\quad(h\ge1),\qquad
 |A|\le C P(A)\sup_{k\in\mathbb Z^3}|A\cap(k+[0,1]^3)|^{1/3}
\]
where in the second inequality we assume that the supremum is at
most $1/2$. The first inequality implies continuity. By the second
inequality we may translate a minimizing sequence $E_j$ so that
a subsequence converges in $L^1$ locally to a set $E$ with
$u=|E|>0$. Here we have used compactness in $BV$.

If $u<V$, choose a subsequence with
$|(E_j\triangle E)\cap B_{2j}|\le1/j$. By the coarea formula there is a radius
$r_j\in(j,2j)$ at which cutting $E_j$ increases the total perimeter
by at most $4V/j$. The volumes on the two sides tend to $u$ and
$V-u$. Omitting the interaction across the cut and using continuity,
we obtain $e_s(V)\ge e_s(u)+e_s(V-u)$, a contradiction. Hence $u=V$,
and it follows from lower semicontinuity of the perimeter and
Fatou's lemma that the limit attains the infimum.
\end{proof}

\begin{lemma}\label{found:exist}
For $0<t\le t_s$ the infimum of $p+tq_s$ is attained at volume $V_0$.
\end{lemma}
\begin{proof}
For $0\le v\le1$ we first show that
\begin{equation}\label{found:twoparts}
 v^{2/3}+(1-v)^{2/3}+t\big(v^{1+a/3}+(1-v)^{1+a/3}\big)\ge1+t.
\end{equation}
On $0<v<1/2$ the derivative of the sum has the sign of
\[
 \frac{v^{-1/3}-(1-v)^{-1/3}}{(1-v)^{a/3}-v^{a/3}}
      -\frac{3+a}2\,t .
\]
The fraction is $1/a$ times the ratio of the integrals of
$x^{-4/3}$ and $x^{a/3-1}$ over $[v,1-v]$. We fold both integrals
about $1/2$ and write $2h=\tanh u$. The ratio of the resulting
integrands at distance $h$ from $1/2$ is
\[
 (2\cosh u)^{(1+a)/3}
 \frac{\cosh(4u/3)}{\cosh((1-a/3)u)} .
\]
This ratio is strictly increasing in $u>0$ since $b\tanh(bu)$ increases
in $b>0$. Its weighted average over $0\le h\le1/2-v$ therefore
decreases strictly in $v$.
Thus any critical point in $(0,1/2)$ is a strict maximum.
The values at $0$ and $1/2$ are $1+t$ and
$\sigma+t\sigma^{-a}\ge1+t$, proving \eqref{found:twoparts}.

Let $F$ denote the infimum. If $F=1+t$, the ball attains it.
Suppose now that $F<1+t$. For any set $A$ of volume $vV_0$,
$0<v<1$, we estimate $F$ from above using $v^{-1/3}A$ and apply the
isoperimetric inequality to obtain
\begin{equation}\label{cut:dilation}
 \frac{P(A)}{4\pi}+t\frac{D_s(A)}{D_s(B)}
 \ge v^{1+a/3}F+(1-v^{(1+a)/3})\frac{P(A)}{4\pi}
 \ge v^{2/3}+(F-1)v^{1+a/3}.
\end{equation}
Adding these estimates for two sets of volume fractions $v$ and
$1-v$, we find that the sum of the lower bounds is at least
\[
 F+(1+t-F)\big(1-v^{1+a/3}-(1-v)^{1+a/3}\big)>F
\]
by \eqref{found:twoparts}. Taking the infimum for each set and returning
to the original normalization, we obtain the strict inequality in
Lemma~\ref{found:binding}.
\end{proof}

\begin{lemma}\label{rd:pre:reg}
Every minimizer has a bounded connected open representative with
$C^{2,\gamma}$ boundary for some $\gamma>0$. At volume $V_0$ the
equation for the sum $H$ of its principal curvatures, positive on
spheres, is
\begin{equation}\label{rd:pre:euler}
 H+\alpha\int_E |x-z|^{-s}\,dz=\lambda,\qquad
 \lambda=2p+(6-s)tq_s .
\end{equation}
If $(s_j,t_j)\to(s,t)\in(0,3)\times(0,\infty)$, a sequence of
normalized minimizers has, after translations and passage to a
subsequence, a limiting minimizer. Convergence holds in $L^1$ and
locally in $C^1$ boundary charts, with all sets in a common ball.
\end{lemma}

\begin{proof}
For sets of bounded volume, rearrangement gives
$\sup_x\int_E |x-z|^{-s}dz\le4\pi(|E|/V_0)^{a/3}/a$.
Thus the interaction is Lipschitz with respect to the measure of
the symmetric difference, uniformly on the indicated compact
parameter sets. Comparison with the ball bounds the perimeters.
If $F$ differs from $E$ only in a sufficiently small ball, we restore
the volume by dilating it by the factor $(V_0/|F|)^{1/3}=1+O(|F\triangle E|)$. We need only consider
$P(F)\le P(E)$, so this proves
$P(E)\le P(F)+C|F\triangle E|$ with uniform constants.

The density estimates and regularity theory for perimeter
quasiminimizers in dimension three
\cite[Chapters~21, 26 and 28]{Maggi} give an open representative
with $C^{1,\gamma}$ boundary and a uniform lower density bound.
Boundedness follows by packing disjoint balls of fixed small radius.
There are finitely many components by compactness of the boundary and
its local graph representation. Distinct components have disjoint
closures, and separating them strictly decreases their interaction.
Thus the representative is connected. Applying the same packing argument along
the projection onto a diameter, we obtain a uniform diameter bound.

For $\varphi=\mathbf1_F-\mathbf1_E$, rearrangement on
$E\triangle F$ gives
\[
 D_s(F)-D_s(E)=\int\varphi(x)\int_E |x-z|^{-s}\,dz\,dx
                 +O(\|\varphi\|_1^{2-s/3}).
\]
Taking the first variation gives \eqref{rd:pre:euler}. By dilation
we obtain $3|E|\lambda=2P(E)+(3+a)\alpha D_s(E)$ in either
normalization. Splitting the potential integral at twice the distance
between the two evaluation points gives local H\"older continuity
of every order less than $\min\{1,3-s\}$. By elliptic regularity
for the graph equation~\cite{GT}, the boundary is of class
$C^{2,\gamma}$, possibly with a smaller $\gamma$. For $s<2$ we may
differentiate the potential. The same splitting shows that
its gradient is H\"older continuous of every order less than
$\min\{1,2-s\}$.

Finally, we apply compactness in $BV$ on the common ball.
The kernels converge in $L^1$ on the ball of differences.
For any fixed competitor of finite volume, dominated convergence
also applies at infinity, where the kernel is bounded by one.
Lower semicontinuity and comparison with fixed competitors imply
that the limit is a minimizer and that the perimeters converge.
The density estimates imply Hausdorff convergence of the boundaries.
In each chart of the smooth limit, the excess regularity theorem
for quasiminimizers gives $C^1$ convergence on a smaller chart.
By compactness, finitely many such charts cover the boundary.
\end{proof}

\begin{lemma}\label{rd:pre:cut}
If $E$ minimizes $P+\alpha D_s$ at any fixed volume, then
\begin{equation*}
 \alpha D_{s-1}(E)\le4|E|.
\end{equation*}
Here the same integral defines $D_j$ for nonpositive $j$ on bounded sets.
\end{lemma}
\begin{proof}
We recall the argument of Frank, Killip and Nam~\cite{FKN,FN}.
We cut the set by the plane $x\cdot\omega=z$ and let the distance
between the two pieces tend to infinity. For almost every $z$, the
interaction lost in this way, multiplied by $\alpha$, is bounded by
twice the area of the section. Integration in $z$ counts
each ordered pair with weight $|(x-y)\cdot\omega|/2$. Its spherical
mean is $|x-y|/4$. Thus $\alpha D_{s-1}(E)/2\le2|E|$.
\end{proof}

\subsection{Translation and the interaction deficit}
At fixed perimeter, the ball maximizes the loss of overlap at
every distance.
\begin{lemma}
Let $0<|A|<\infty$ and $P(A)=4\pi R^2$. Then
\begin{equation*}
 h(A,r):=|A|(1-g_A(r))\le h(B_R,r)
 =\begin{cases}
  \pi R^2r-\pi r^3/12,&0\le r\le 2R,\\
  4\pi R^3/3,&r\ge2R .
 \end{cases}
\end{equation*}
Consequently, for $|E|=V_0$,
\begin{equation}\label{eq:universal-cubic}
 g_B(r)-g_E(r)\le\tfrac34 d\,r\qquad (0\le r\le2).
\end{equation}
\end{lemma}
\begin{proof}
The assertion is immediate for $r=0$ and follows from the isoperimetric
inequality for $r\ge2R$. In the remaining case we scale to $r=1$,
so $P(A)\ge\pi$. If the assertion fails, choose $\lambda>1/4$
close to $1/4$ and a smooth probability density $\rho$ supported
in $(1-\epsilon,1)$ with $\epsilon>0$ small. By continuity,
with $L(A,r)=\int h(A,tr)\rho(t)\,dt$ we have
\[
 m=\sup_{P(A)\ge\pi}\{L(A,1)-\lambda P(A)\}>-\pi/12 .
\]
The supremum is over sets of finite volume and perimeter.
By \eqref{rd:pre:over}, $L(A,1)\le P(A)/4$, so a maximizing
sequence $A_j$ has bounded perimeter and volume. Moreover
\[
 \liminf_j |A_j|\ge\liminf_j L(A_j,1)\ge m+\lambda\pi>\pi/6 .
\]
By the isoperimetric inequality, the perimeters therefore stay
uniformly above the lower bound in the constraint.

After translations and passage to a subsequence, $A_j\to A$ locally
in $L^1$, with $|A|>0$. Indeed, if the supremum of the volumes in
unit cubes tended to zero, summing the relative isoperimetric
inequality over the grid would give
$|A_j|\le cP(A_j)\sup_Q|A_j\cap Q|^{1/3}\to0$.
We claim that the nonzero limit is stationary for $L(\cdot,1)-\lambda P$.
If $F\triangle A$ is compactly supported and of sufficiently small
volume, replace $A_j$ inside a larger ball by $F$, obtaining $F_j$.
By the coarea formula we may choose the radius so that the traces of $A_j$
converge to those of $A$ in $L^1$ on the sphere along a subsequence,
and $|D\mathbf1_A|$, $|D\mathbf1_F|$ give it mass zero.
The gluing formula and lower semicontinuity imply
\[
 \limsup_j(P(F_j)-P(A_j))\le P(F)-P(A).
\]
Since the interaction has finite range, local convergence gives
$L(F_j,1)-L(A_j,1)\to L(F,1)-L(A,1)$.
Since $|F_j|>\pi/6$ for large $j$, the comparison is admissible.
Hence
\[
 \lambda(P(A)-P(F))\le L(A,1)-L(F,1)\le3|A\triangle F|.
\]
Thus $A$ is a perimeter quasiminimizer. As in
Lemma~\ref{rd:pre:reg}, it is bounded with $C^{1,\gamma}$ boundary.
Since the averaged kernel is smooth, the first variation and
elliptic regularity imply that the boundary is smooth and that
\[
 b_A(x):=1-2\int\rho(t)\Av_\omega\mathbf1_A(x-t\omega)\,dt
        =\lambda H(x)\quad (x\in\partial A).
\]

We estimate the radial derivative in two ways. First, among sets
of directions of fixed area, a cap about $\nu(x)$
maximizes the normal moment. Thus
\[
 \Av_\omega(\omega\cdot\nu(x))\mathbf1_{A_j}(x-t\omega)
 \le\tfrac14\big[1-(1-2\Av_\omega\mathbf1_{A_j}(x-t\omega))^2\big].
\]
Differentiating the translated overlap in distributions gives
$\partial_t h(A_j,t)=\int_{\partial^* A_j}
\Av_\omega(\omega\cdot\nu)\mathbf1_{A_j}(x-t\omega)\,dS$.
To see this, we test against a smooth function supported away from
zero and apply the Gauss--Green formula in the translated variable.
We multiply the cap estimate by $t\rho(t)$ and use $t\le1$ on
the nonnegative right hand side. By Jensen's inequality,
\[
 \partial_r L(A_j,1)
 \le\tfrac14 P(A_j)-\tfrac14\int_{\partial^*A_j} b_{A_j}^2\,dS .
\]
Since $b_{A_j}$ converges locally uniformly to $b_A$, weighted lower
semicontinuity and the Willmore inequality give
\[
 \liminf_j\int_{\partial^*A_j} b_{A_j}^2\,dS
 \ge\lambda^2\int_{\partial A}H^2\,dS\ge16\pi\lambda^2 .
\]
For completeness, fix $x_0\in\partial A$ and write
$u=(x-x_0)\cdot\nu/|x-x_0|^2$. The tangential divergence of
$(x-x_0)/|x-x_0|^2$ is $2u^2$. Removing a small ball about $x_0$, we obtain $\int Hu=2\int u^2+2\pi$, since the inner conormal flux
tends to $-2\pi$. Thus $\int(H-4u)^2=\int H^2-16\pi$.

Second, $z^3L(A_j,1/z)-\lambda z^2P(A_j)$ is bounded above by
$m$ near $z=1$ and tends to $m$ at $z=1$. The smoothing and the
volume bound give a uniform bound for the second derivative.
The two difference quotients at $1$ therefore give
$3L(A_j,1)-\partial_r L(A_j,1)-2\lambda P(A_j)=o(1)$.
Combining the two estimates, we obtain
\[
 3m=\lim_j\big(\partial_r L(A_j,1)-\lambda P(A_j)\big)
       \le-4\pi\lambda^2<-\pi/4 ,
\]
a contradiction. Subtracting the ball formula proves
\eqref{eq:universal-cubic}.
\end{proof}

We next use two moments of the overlap to subtract the tangent
line to $z^{-s/2}$ at $z=\rho^2$.

Let $E\subset\R^3$ be bounded, of finite perimeter and volume $V_0$.
For any choice of origin put
\[
 U=\frac1{4\pi}\int_{\partial^*E}(x\cdot\nu-1)^2\,d\mathcal H^2(x),
 \qquad T=\frac1{V_0}\min_{y\in\R^3}\int_E|x-y|^2\,dx-\frac35 ,
\]
where $\nu$ is the outward measure-theoretic unit normal. For $\rho>0$ set
\begin{align*}
 \beta_\rho&=\frac{5-a}{2}\rho^{a-3},&
 \gamma_\rho&=\frac{3-a}{2}\rho^{a-5},\\
 A_\rho&=aB_a-\beta_\rho+2\gamma_\rho,&
 C_\rho&=\frac{2^{a-1}}{3+a}-\frac23\beta_\rho+2\gamma_\rho .
\end{align*}

\begin{lemma}\label{sc:ex:local}
For every $\rho>0$ and $0<a<3$ we have
\begin{equation}\label{sc:ex:over}
 B_a(1-q_s)\le A_\rho d+C_\rho\min\{U,3d\}+\tfrac23\gamma_\rho T .
\end{equation}
\end{lemma}
\begin{proof}
The overlap $g_E$ of \eqref{rd:pre:over} is Lipschitz by the
$BV$ translation estimate, and $g_E(0)=g_B(0)=1$.
By polar integration and \eqref{main:ms},
\begin{equation}\label{rd:og:int}
 \int_0^\infty r^{a-1}g_E(r)\,dr
 =q_s B_a,\qquad
 B_a=\int_0^2r^{a-1}g_B(r)\,dr
 =\frac{3\cdot 2^a}{a(a+1)(a+3)} .
\end{equation}
The minimum in the definition of $T$ is attained at the centroid. Expanding
$|x-y|^2$ about this point gives
$\iint_{E\times E}|x-y|^2\,dx\,dy=2V_0^2(T+3/5)$.
Thus
\begin{equation}\label{rd:og:two}
 \int_0^\infty r^2(g_B-g_E)\,dr=0,\qquad
 \int_0^\infty r^4(g_B-g_E)\,dr=-\frac23 T .
\end{equation}

Write $\chi=\mathbf1_E$, $Y=x\cdot\nu(x)$ and $dS=d\mathcal H^2$ on $\partial^*E$.
For almost every $r>0$ we have
\begin{align*}
 \Av_\omega\int_{\partial^*E}\chi(x-r\omega)\nu(x)\cdot\omega\,dS
 &=-V_0 g_E'(r),\\
 \Av_\omega\int_{\partial^*E}\chi(x-r\omega)Y\,dS
 &=\frac{V_0}{2}(3g_E(r)-rg_E'(r)).
\end{align*}
The first identity follows from $D\chi=-\nu\,dS$. For the second,
test $b^3V_0g_E(r/b)$ against $\psi\in C_c^\infty(0,\infty)$.
Then
\[
 \int_0^\infty b^3V_0g_E(r/b)\psi(r)\,dr
 =\iint_{bE\times bE}\frac{\psi(|x-y|)}{4\pi|x-y|^2}\,dx\,dy.
\]
Differentiating at $b=1$ and applying the Gauss--Green formula
in $x,y$, we obtain two equal boundary terms. Testing away from zero justifies both
differentiations.

Since $\nu\cdot\omega$ has normalized density $1/2$ on $[-1,1]$,
\[
 \Av_\omega (\nu\cdot\omega-rY/2)_+\le\tfrac14(1-rY/2)^2 .
\]
Subtract $r/2$ times the second identity from the first. Using
$\int Y\,dS=4\pi$ and $\int Y^2\,dS=4\pi(U+2-p)$, we obtain
\[
 -(1-r^2/4)g_E'(r)-\tfrac34rg_E(r)
 \le\tfrac34\left[p-r+(U+2-p)r^2/4\right].
\]
Equality holds for the centered ball when $0<r<2$. Subtracting the
identity for the ball and multiplying by the integrating factor, we obtain
\[
 \left(\frac{g_B-g_E}{(1-r^2/4)^{3/2}}\right)'
 \le\frac34\left(\frac{d}{(1-r^2/4)^{3/2}}
                  +\frac{r^2 U}{4(1-r^2/4)^{5/2}}\right).
\]
Integration from zero, followed by continuity at $r=2$, gives
\begin{equation}\label{rd:og:cubic}
 g_B(r)-g_E(r)\le\frac34\left[r(1-r^2/4)d+\frac{r^3}{12}U\right]
 \qquad (0\le r\le2).
\end{equation}

The tangent inequality for $u^{(a-3)/2}$ at $u=\rho^2$,
applied to $u=r^2$ and multiplied by $r^2$, gives
\[
 r^{a-1}-\beta_\rho r^2+\gamma_\rho r^4\ge0 .
\]
The right hand side of \eqref{rd:og:cubic} at $U=3d$ is
exactly the right hand side of \eqref{eq:universal-cubic}.
Thus \eqref{rd:og:cubic} holds with $U$ replaced by $\min\{U,3d\}$.
We multiply this inequality by the preceding nonnegative weight and
integrate. Beyond $2$ the difference $g_B-g_E$ is nonpositive.
By \eqref{rd:og:int} and \eqref{rd:og:two}, the integral of the
weighted difference on $(0,\infty)$ is $B_a(1-q_s)-2\gamma_\rho T/3$.
The coefficients of $d,\min\{U,3d\}$ on the right are $A_\rho,C_\rho$, since
for $b>0$
\[
 \frac34\int_0^2 r^b(1-r^2/4)\,dr=\frac{3\cdot2^b}{(b+1)(b+3)},
 \qquad
 \frac1{16}\int_0^2 r^{b+2}\,dr=\frac{2^{b-1}}{b+3}.
\]
Here we take $b=a,3,5$ with respective multipliers $1,-\beta_\rho,\gamma_\rho$.
\end{proof}

Since $C_\rho$ is the integral of a nonnegative function, we
may replace $\min\{U,3d\}$ by $U$ in \eqref{sc:ex:over}.

Unless otherwise stated, we take the centroid as the origin.
At volume $V_0$ we use the notation
\begin{equation}\label{joint:geom}
 \begin{split}
 D&=\operatorname{diam} E,\qquad M=\sup_{x\in E}|x|,\qquad
 I=\frac1{V_0}\int_E|x|^2\,dx,\qquad T=I-\frac35,\\
 \delta&=1+t-p-tq_s,\qquad j=T/d\quad(d>0).
 \end{split}
\end{equation}
Then $T\ge0$ by comparison with $B$, and $\delta\ge0$ for
a minimizer. In particular, at a tie we have $\delta=0$ and
\eqref{rd:pre:euler} becomes
\begin{equation}\label{late:euler}
 H(x)+\frac{3t_s}{2\pi B_a}\int_E |x-y|^{-s}\,dy
 =2+(3+a)t_s-(1+a)d .
\end{equation}

\subsection{A finite-dimensional comparison principle}\label{sec:compact}
For an integrated identity we must use the same multiplier $g$ at
every boundary point. For a pointwise identity the multiplier $l$
may depend on the point. This distinction determines the order of
minimization and maximization.

\begin{lemma}\label{num:compact}
Let $P,G,L$ be nonempty compact subsets of Euclidean spaces,
$G\subset\mathbb R^m$, and let the nonempty fibres $Z_\xi$
have compact graph over $\xi\in P$. Suppose $F(\xi,g,z,l)$
is continuous on this graph times $G\times L$. Put
\begin{equation}\label{num:order}
 h_\xi(g,z)=\min_{l\in L}F(\xi,g,z,l),\qquad
 \Gamma=\max_{\xi\in P}\min_{g\in G}\max_{z\in Z_\xi}h_\xi(g,z).
\end{equation}
All extrema are attained. If $G,L$ are convex and $F$ is
jointly convex in $(g,l)$, then, for each $\xi$,
\begin{equation}\label{num:helly}
 \min_{g\in G}\max_{z\in Z_\xi}h_\xi(g,z)=
 \max_{z_0,\ldots,z_m\in Z_\xi}\min_{g\in G}
                  \max_{0\le i\le m}h_\xi(g,z_i).
\end{equation}
\end{lemma}
\begin{proof}
By uniform continuity, taking the minimum over $L$ preserves continuity.
For fixed $\xi$, maximization over $Z_\xi$ preserves continuity in
$g$. For fixed $g$ it gives an upper semicontinuous function of
$\xi$, by taking a subsequence of maximizing points. Its infimum
over $g$ is still upper semicontinuous. This proves attainment.

To prove the second assertion, fix $\xi$ and take a level strictly below
the left hand side. The closed sublevel sets of $h_\xi(\cdot,z)$
in $G$ have empty intersection. Each is convex as the projection of a convex
sublevel set in $(g,l)$. By compactness we may choose a minimal
finite subfamily with empty intersection. If it has at least $m+2$
members, pick, for each member, a point belonging to all the other
members. The points are affinely dependent. Separating positive and
negative coefficients in a nonzero affine dependence gives two
disjoint groups whose convex hulls meet. The common point belongs
to every member, a contradiction. Thus $m+1$ points suffice, allowing
repetitions. Let the level increase to the left hand side. The
reverse inequality is immediate.
\end{proof}

Here $\xi$ consists of shape parameters and the exponent, $z$ of
local coordinates, $g$ of the coefficients of integrated
identities, and $l$ of the pointwise multipliers. If $\Gamma<0$,
fix one minimizing $g$ for the given $\xi$. For each $z$ the same
choice of $l$ works on a relative neighborhood of $z$. We take a finite
subcover and at each point use the multiplier corresponding to the
first neighborhood containing it. This choice is measurable.
In our applications it would make an integral with nonnegative
average strictly negative.

Terminating decimals denote rationals. Unless a smaller bound is
specified, we restrict auxiliary coefficients in a minimum to
$[-10^{12},10^{12}]$, retaining all sign constraints. This finite
restriction can only raise the minimum. For piecewise linear
functions with unspecified knots we admit
\[
 c_0+c_1r+\sum_{i=1}^{4096} b_i(r-r_i)_+,\qquad
 0\le r_1\le\cdots\le r_{4096}\le R
\]
on $[0,R]$, allowing zero weights. We fix the knots before
applying \eqref{num:helly}. Global side conditions are imposed
before the local maximization. For parameter-dependent constraints
we take a common admissible choice on each closed parameter box.
At a change of bound, we consider the closed pieces separately.

An upper bound requires one admissible $g$ on each parameter
box, while $l$ may vary between spatial boxes.
For powers and logarithms we use, for $n\ge1$,
\[
 \begin{aligned}
 \left|\log x-2\sum_{i=0}^{n-1}\frac{w^{2i+1}}{2i+1}\right|
 &\le\frac{2|w|^{2n+1}}{(2n+1)(1-w^2)},\quad
 w=\frac{x-1}{x+1},\quad x>0,\\
 \left|e^u-\sum_{i=0}^{n-1}\frac{u^i}{i!}\right|
 &\le\frac{|u|^n}{n!}\left(1-\frac{|u|}{n+1}\right)^{-1},
 \qquad |u|<n+1 .
 \end{aligned}
\]
Both estimates follow by bounding the remainders by geometric series.

For fixed boxes or rational polytopes $G,L$, let $G_n,L_n$
be finite nets of vanishing mesh, for instance barycentric
grids of denominator $2^n$ in triangulations. Cover the graph
of $Z_\xi$ by closed cubes $I\times J$ of side $2^{-n}$. Retain
all cubes meeting the graph and require that all limits of
retained cubes lie on it. Interval relaxations of continuous
weak inequalities suffice. Let $F_n^+$ enclose $F$ from above
on each cube with uniformly vanishing excess, including
truncation and quadrature errors. Then
\begin{equation}\label{num:upper}
 \Gamma\le U_n:=
 \max_I\min_{g\in G_n}\max_{J:\,(I,J)\ {\rm retained}}
                    \min_{l\in L_n}F_n^+(I,g,J,l).
\end{equation}
In fact, $U_n\to\Gamma$. Passing to a subsequence along which the
limit is $\limsup U_n$, we may take maximizing cubes $I_n\to\xi$. Choose $g$ minimizing
$\max_{z\in Z_\xi}h_\xi(g,z)$ and grid points $g_n\to g$.
For these $g_n$ take maximizing $J_n\to z\in Z_\xi$ along a
further subsequence. Choose $l$ attaining $h_\xi(g,z)$ and
grid points $l_n\to l$.
Thus
\[
 \limsup U_n\le F(\xi,g,z,l)=h_\xi(g,z)\le\Gamma .
\]
Consequently $\Gamma<0$ if and only if $U_n<0$ for some $n$.
For an upper bound one may restrict either minimum to any
nonempty set of candidates, keeping $g$ common to all $J$ over $I$.
For each maximum we must cover the entire domain. The number of
subdivisions may vary from cell to cell.

\begin{lemma}\label{num:moment}
Let $U$ and $F$ be integrable functions on a finite measure
space with values in $\mathbb R^k$ and $\mathbb R^m$, respectively. Fix $u\in\mathbb R^k$.
A vector $v\in\mathbb R^m$ is of the form
\[
 (u,v)=\int (U,F)\chi,\qquad 0\le\chi\le1 ,
\]
if and only if
\begin{equation}\label{num:support}
 \max_{|q|\le1}\left(q\cdot(u,v)-\int(q\cdot(U,F))_+\right)=0 .
\end{equation}
For continuous dependence of $(U,F)$ in $L^1$ and of $u$
on parameters in a compact set, the graph of these $v$ is compact.
\end{lemma}
\begin{proof}
The integrals form a compact convex set, by weak-star compactness
of the order interval $0\le\chi\le1$ in $L^\infty$. The support function
in the direction $q$ is attained by the indicator of
$\{q\cdot(U,F)>0\}$. A point outside this set of integrals is
strictly separated by the direction from its nearest point.
This gives \eqref{num:support}, since $q=0$ gives zero.
The change in the support function is bounded by the $L^1$ norm
of the change in $(U,F)$,
uniformly in $q$. Thus the graph is closed and bounded.
\end{proof}

For directions restricted to $\Omega_r\subset\mathbb S^2$, integrate
over this set. More generally, if
$l(r)\le\int_{\Omega_r}\chi\,d\omega\le h(r)$ is imposed at
almost every radius, replace the angular integral of $f_+$ in
\eqref{num:support}, with $f=q\cdot(U,F)$, by
\[
 \min_{|t|\le\|f(r,\cdot)\|_\infty}
 \left(\int_{\Omega_r}(f-t)_+\,d\omega+h(r)t_+-l(r)(-t)_+\right).
\]
Here $0\le l\le\min(h,|\Omega_r|)$ and the angular functions
are bounded at almost every radius. The upper bound follows by subtracting $t$. Equality follows by filling the positive levels
when their area is admissible. Otherwise fill the highest levels
to area $l$ or $h$, respectively, using a constant fraction
on the threshold level. For full or zero area take respectively
$t=-\|f(r,\cdot)\|_\infty$ or $t=\|f(r,\cdot)\|_\infty$.
For intermediate area a measurable threshold is the infimum
over rational levels where the strict superlevel area is at
most the required area. The constraints are weak-star closed, as is seen by testing against nonnegative functions
of $r$. The same compactness follows when the supports are
continuous, in particular by dominated convergence for moving
caps and piecewise continuous area bounds on each closed range.

Let $K_\xi$ be the set of pairs $(z,v)$ satisfying the spatial
constraints and \eqref{num:support} with the prescribed moments
$u$. Write the boundary expression as
$c(\xi,g,z)+\int(g\cdot F)\chi$, adjoining a unit coefficient for
fixed terms. We obtain
\begin{equation}\label{num:feasible}
 \max_\xi\min_g\max_{(z,v)\in K_\xi}
                  \big(c(\xi,g,z)+g\cdot v\big).
\end{equation}
We need only consider nonempty fibres. We may also include a continuous
local minimization over a fixed compact set as in
\eqref{num:order}. If a local choice must be made before
maximizing in $v$, we use $\max_z\min_l\max_v$ in this order.
Indeed the inner maximum is upper semicontinuous by compactness
of the graph and continuous in the coefficients uniformly for
fixed $\xi,z$, so the same attainment argument applies.

The pointwise multipliers have an exact interpretation.
For the constraints in Lemma~\ref{num:moment}, take $f=g\cdot F$,
a feasible $u$ and $R>0$. Then
\begin{align*}
 \min_{|b|\le R}\left(b\cdot u+\int(f-b\cdot U)_+\right)
 &=\max_{0\le\chi\le1}
   \left(\int f\chi-R\left|\int U\chi-u\right|\right)\\
 &\downarrow\max_{\substack{0\le\chi\le1\\\int U\chi=u}}\int f\chi
 \qquad(R\to\infty).
\end{align*}
Denote the penalized maximum by $t$. Separate
the compact convex set of pairs $(\int U\chi,\int f\chi)$ from
$\{(x,y):y>t+R|x-u|\}$. The separating functional has positive
last coefficient when oriented towards the open set, whose
projection is all of $\mathbb R^k$. Normalize it to $y-b\cdot x$.
Finiteness of its infimum on that set forces $|b|\le R$ and
gives $b\cdot u+\int(f-b\cdot U)_+\le t$. The reverse bound
is pointwise. Compactness gives the limit, since maximizers
satisfy $|\int U\chi-u|\le 2\|f\|_1/R$.

For interpolation we fix a density realizing the moments at the
point under consideration. We use its exact moments to bound the
derivatives before estimating the vertex values by the positive
parts, since the maximizing densities at the vertices need not
have the prescribed moments.

Suppose the expression in \eqref{num:feasible} is
$A(x)+g\cdot B(x)$ for $x=(z,v)\in K_\xi$, with the dependence
on $\xi$ suppressed. Let $G=\prod_{i=1}^m[\alpha_i,\beta_i]$.
For each nonempty fibre the inner two extrema in
\eqref{num:feasible} equal
\begin{equation}\label{num:dual}
 \max_{\substack{x_0,\ldots,x_m\in K_\xi\\
              w_j\ge0,\ \sum_{j=0}^m w_j=1}}
 \left\{\sum_{j=0}^m w_j A(x_j)+
     \sum_{i=1}^m\big(\alpha_i(b_i)_+-\beta_i(b_i)_-\big)\right\},
 \qquad b=\sum_{j=0}^m w_j B(x_j).
\end{equation}
For a convex polytope $G$ replace the second sum by
$\min_{g\text{ a vertex of }G} g\cdot b$.

Indeed, by \eqref{num:helly} we need only consider $m+1$ points.
For a fixed tuple let $\tau$ be the minimum over $G$ of the
largest of their $m+1$ values. The vectors of values form a
compact convex set disjoint from $(-\infty,\tau)^{m+1}$.
A separating normal, oriented towards the compact set, has
nonnegative entries and can be normalized to have sum one.
With these weights the minimum of the weighted sum is at least
$\tau$. The reverse bound holds for every choice of weights.
Minimizing the resulting linear function gives \eqref{num:dual}.

In \eqref{num:upper} or \eqref{num:dual} retain a moment cell
only if the lower enclosure of the expression in parentheses
in \eqref{num:support} is nonpositive for all
$q\in 2^{-n}\mathbb Z^{k+m}$ with $|q|\le1$. The componentwise
$L^1$ estimates for $F$ give a bound for $v$. Every limiting cell satisfies
the test for each fixed dyadic direction, hence for all directions.

On a fixed parameter cell enclose $(A,B)$ on each retained
spatial and moment cell by a rational box, with center
$(A_j,B_j)$ and half widths $(e_j,f_j)$. The resulting
upper estimate is the least $t$ subject to
\[
 g\in G,\qquad u_i\ge g_i,\quad u_i\ge-g_i,\qquad
 A_j+e_j+B_j\cdot g+f_j\cdot u\le t\quad\text{for all }j .
\]
Equality for each box follows by taking $u_i=|g_i|$.
For a rational polytope $G$ this is a linear program. We start
with a single constraint indexed by $j$ and minimize. If any
constraint is violated, we add one with maximal violation and
minimize again. Each step introduces a new index. Any feasible $g$ giving strict negativity on all cells
suffices. Convergence follows as in \eqref{num:upper}.

\section{Newtonian capacity and the range \texorpdfstring{$0<s\le1.07$}{0 < s <= 1.07}}\label{part:small}

Following Chodosh and Gianocca~\cite[Lemma~2.3 and Proposition~2.4]{CG},
we integrate the Euler equation against the Newtonian equilibrium
measure. The comparison with a spherical shell gives the Coulomb
estimate at $s=1$ and controls the error for $1<s\le1.07$.
For $s<1$ we transfer the Coulomb estimate using a diameter bound.

\subsection{Perimeter and capacity below the Coulomb exponent}
We work at volume $V_0$ and extend \eqref{main:ms} to all real $j<3$
by putting
\[
 M_j(E)=V_0^{-2}\iint_{E\times E}|x-y|^{-j}\,dx\,dy,\qquad
 m_j=M_j(B)=\frac{9\cdot2^{3-j}}{(3-j)(4-j)(6-j)}\quad(j<3).
\]
We have $q_s=M_s(E)/m_s$ and
\begin{equation}\label{rd:small:cutprice}
 3tM_{s-1}(E)\le4m_s,\qquad p+tq_s\le\sigma+t\sigma^{s-3}
\end{equation}
by Lemma~\ref{rd:pre:cut} and comparison with two equal balls.

\begin{lemma}\label{rd:small:per}
For $0<s\le21/40$ and $t\ge t_s$, every minimizer satisfies
$p<\sigma$.
\end{lemma}
\begin{proof}
Suppose $p\ge\sigma$. The tangent inequality for $y^{-s/(1-s)}$
at $y=10^{1-s}$ gives
\[
 r^{-s}-A_s+B_s r^{1-s}\ge0,\qquad
 A_s=\frac{10^{-s}}{1-s},\quad B_s=\frac{s}{10(1-s)} .
\]
We use \eqref{rd:small:cutprice} and integrate the remainder over
the unit interval. By \eqref{rd:pre:over} we obtain
\[
 M_s(E)\ge A_s-\frac{4m_s B_s}{3t_s}
   +3\int_0^1 r^2(r^{-s}-A_s+B_s r^{1-s})(1-3pr/4)\,dr .
\]
The resulting affine lower bound for $p+tq_s$ increases with $p$.
Indeed $M_{s-1}(E)\ge M_1(E)^{s-1}\ge5/6$ by Jensen's inequality
and rearrangement, so $t/m_s\le8/5$. Also $A_s>0.6$, $B_s<0.111$
and
\[
 \frac94\int_0^1 r^3(r^{-s}-A_s+B_s r^{1-s})\,dr
 =\frac94\left(\frac1{4-s}-\frac{A_s}4+\frac{B_s}{5-s}\right)
 <\frac58 .
\]

We may evaluate the bound at $p=\sigma$ and replace $\sigma$ by
$1.26$ only in the integral. To contradict
\eqref{rd:small:cutprice} it suffices to show
\begin{equation}\label{rd:small:finite}
 \frac3{3-s}-\frac{2.835}{4-s}
 +B_s\left(\frac3{4-s}-\frac{2.835}{5-s}\right)+0.70875 A_s
 >m_s\left(2^{(s-3)/3}+\frac{4B_s}{3t_s}\right).
\end{equation}
We prove this on the whole interval by one polynomial inequality.
Set $x=0.525-s$. Convexity gives
\[
 10^{-s}>0.298(1+x),\quad
 2^{-2s/3}<0.785+0.41x,\quad 2^{-s}<0.695+0.59x.
\]
The first bound follows from the tangent to $10^x$ at zero,
and the other two from the chords on $[0,0.525]$. The endpoint comparisons
follow by taking integer powers.
After multiplying the difference in \eqref{rd:small:finite} by
$(1-s)\prod_{i=3}^6(i-s)$, we obtain for the subtracted term
\[
 36(5-s)\left[(1-s)2^{-2s/3}+
   \frac{2s}{15(\sigma-1)}(2^{1-s}-2^{-2s/3})\right].
\]
Replace $2/[15(\sigma-1)]$ by its upper bound $0.515$.
The coefficients of both powers are still positive since
$1-1.515s>0$. Inserting the three bounds and expanding, we find that the
scaled difference exceeds
\[
 0.29+31x+72x^2+27x^3+3.7x^4+0.21x^5>0.
\]
\end{proof}

\begin{lemma}\label{early:capacity}
Let $K$ be the closure of a bounded connected $C^{2,\gamma}$ domain
in $\mathbb R^3$ with connected exterior. Let $u$ be its Newtonian
capacitary potential, equal to one on $K$, harmonic outside $K$ and
tending to zero at infinity. With $g=|\nabla u|$ taken from the
exterior, one has
\[
 \int_{\partial K}g^2\,dS\ge4\pi,\qquad
 \int_{\partial K}Hg\,dS\ge4\int_{\partial K}g^2\,dS-8\pi .
\]
\end{lemma}
\begin{proof}
For smooth domains the first inequality follows from the monotonicity
formula of Agostiniani and Mazzieri~\cite[Theorem~1.1(ii) and (1.6)]{AM}.
The second is the case $t=1$ of Chodosh and
Gianocca~\cite[Lemma~2.1]{CG}. We give a direct proof of both
inequalities, including the passage through critical levels.
Define $F(t)=\int_{\{u=t\}}g^2\,dS$ for regular values in $(0,1)$.
For $\zeta\in C_c^\infty(0,1)$, the coarea formula and harmonicity give
\[
 \int_0^1F(t)\zeta''(t)\,dt
 =\int_{\mathbb R^3\setminus K}g\,\Delta(\zeta(u))\,dx
 =\int_{\mathbb R^3\setminus K}\zeta(u)\,d(\Delta g).
\]
Here $\Delta g$ is a nonnegative measure since the Euclidean
norm of a vector of harmonic functions is subharmonic. Thus $F$
has a convex representative, agreeing with its given values near
every regular level. With $\Sigma=\{u=t\}$, normal
$\nu=-\nabla u/g$ and second fundamental form $A$, one has
\[
 F'=\int_\Sigma Hg\,dS,\qquad
 F''=\int_\Sigma\frac{\Delta g}{g}\,dS
 =\int_\Sigma (|A|^2+|\nabla_\Sigma\log g|^2)\,dS.
\]
Indeed the normal speed is $-1/g$ and $\partial_\nu g=-Hg$.
The second formula follows by coarea and by resolving
$g\Delta g=|D^2u|^2-|\nabla g|^2$ into normal and tangential parts.

Every regular level is connected. In fact $\{u>t\}$ contains
the connected conductor and has no other component by the
maximum principle. The same principle rules out bounded
components of $\{u<t\}$. Separation of the embedded components
then gives the claim. Since the level has a support point in every direction,
its Gauss map covers the sphere. Thus
$\int_\Sigma |A|^2\ge2\int_\Sigma |K_\Sigma|\ge8\pi$,
where $K_\Sigma$ is the Gauss curvature. Also
$|A|^2=H^2-2K_\Sigma$, and Gauss--Bonnet gives
$\int_\Sigma K_\Sigma\le4\pi$. Hence
\[
 F''\ge8\pi,\qquad
 F''\ge (F')^2/F-8\pi
\]
almost everywhere by Sard's theorem and Cauchy--Schwarz.
Both estimates hold in distributions since the singular
part of $F''$ is nonnegative. In particular
\[
 \left(F'-4F/t+8\pi t\right)'
 \ge (F'-2F/t)^2/F\ge0 .
\]
At infinity $u(x)=C/|x|+O(|x|^{-2})$ with $C>0$ and the
corresponding differentiated estimates, by harmonic expansion.
Thus for small $t$ the levels are radial graphs of radius
$C/t+O(1)$, $F(t)=O(t^2)$ and $F'(t)=O(t)$.
Integrating the inequalities gives $F(t)\ge4\pi t^2$ and
$F'(t)\ge4F(t)/t-8\pi t$ at all regular levels.
The Hopf lemma and boundary regularity permit passage to $t=1$.
\end{proof}

Let $K$ be the complement of the unbounded component of
$\mathbb R^3\setminus\overline E$ and $u$ its capacitary
potential as in Lemma~\ref{early:capacity}. Put
\[
 C=\frac1{4\pi}\int_{\partial K}|\nabla u|\,dS
  =\frac1{4\pi}\int_{\mathbb R^3}|\nabla u|^2\,dx,\qquad
 r=1/C,\qquad d\mu=\frac{|\nabla u|}{4\pi C}\,dS_{\partial K}.
\]

Here $E$ is the representative from Lemma~\ref{rd:pre:reg}.
In particular the filled region $K$ is connected with connected
exterior and $\partial K$ is a union of boundary components of
$E$. We take derivatives of $u$ from the exterior.
The measure $\mu$ is a probability measure on $\partial K$.
Green's formula gives $-\Delta u=4\pi C\mu$ in all of space and
\begin{equation}\label{rd:cap:green}
 \int_{\partial K}|x-y|^{-1}\,d\mu(y)=r u(x) .
\end{equation}
This identifies $C$ with the capacity normalized to be one
for the unit ball.

We average \eqref{rd:pre:euler} against $\mu$ at volume $V_0$.
By Lemma~\ref{early:capacity} and Cauchy--Schwarz,
\[
 \int_{\partial K}|\nabla u|^2\,dS
 \ge\max\{4\pi,(4\pi C)^2/P(K)\}.
\]
Since $P(K)\le4\pi p$, it follows that
\begin{equation}\label{rd:cap:EL}
 \lambda\ge\max\left\{2r,\frac4{pr}-2r\right\}
               +\frac{6t}{m_s V_0}\int_E\int_{\partial K}|x-y|^{-s}\,d\mu(y)\,dx .
\end{equation}

\begin{lemma}\label{diam:all}
Let $0<s\le1.07$ and suppose that a minimizer at volume $V_0$
has $p\ge\sigma$. Its diameter satisfies
\[
 D<12.4\left[\tfrac23+(2-s/3)(p+tq_s-1)\right]^2.
\]
\end{lemma}
\begin{proof}
Put $c=2/3+(2-s/3)(p+tq_s-1)$ and
$v(R)=|E\cap B_R(x)|/V_0$ for $x\in\overline E$. We use
\[
 (1-v)^{2/3}\ge1-2v/3-v^2/3,\qquad
 (1-v)^{2-s/3}+v^{2-s/3}\ge1-(2-s/3)v+3v^2/2 .
\]
The first inequality follows from the tangent to $w^{-1/3}$ at one.
For the second we use $(2-s/3)(1-s/3)>1$ and $v^{2-s/3}\ge v^2$.
We apply \eqref{cut:dilation} to both pieces of the spherical cut.
As $p+tq_s-1\ge\sigma-1>2/9$, the quadratic correction is nonnegative.
The cut costs $2v'/3$, whence
\[
 \tfrac23v'\ge v^{2/3}-cv,\qquad v(R)^{1/3}\ge(1-e^{-cR/2})/c.
\]
By connectedness, spacing projections by $2R$ along a diameter
gives at least $D/(2R)$ disjoint balls of radius $R$ with centers
in $\overline E$. With $R=4/c$ we get $D\le8c^2/(1-e^{-2})^3<12.4c^2$.

\end{proof}

\begin{lemma}\label{rd:cap:more}
For $21/40\le s\le1$ and $t\ge t_s$, every minimizer satisfies
$p<\sigma$.
\end{lemma}

\begin{proof}
Suppose $p\ge\sigma$. We keep the normalization $|E|=V_0=4\pi/3$
and write
\[
 b=\sigma^{s-3},\qquad z=1-q_s/b.
\]
Thus $M_s(E)=m_s q_s$. The two-ball comparison and the plane cut give
\begin{equation*}
 \begin{gathered}
 0\le z\le1,\qquad \sigma\le p\le\sigma+tbz,\\
 0<t_s\le t\le \frac{4m_s}{3m_{s-1}}
 =\frac{2(5-s)(7-s)}{3(3-s)(6-s)}\le1.6 .
 \end{gathered}
\end{equation*}
Indeed $M_{s-1}(E)\ge m_{s-1}$ by rearrangement applied to the
indicators of distance sublevel sets. The last rational function increases with $s$, as does $t_s$.
In particular $t\ge t_{21/40}>0.596$. By Lemma~\ref{diam:all},
\[
 D<12.4\big[2/3+(2-s/3)(\sigma-1+1.6b)\big]^2<100 .
\]
The expression in brackets decreases with the exponent. Three times its derivative is
$1.6b((6-s)\log\sigma-1)-(\sigma-1)$, negative at $21/40$
and decreasing since $(6-s)\log\sigma<2$.

First, $r\le M_1(E)$ by positivity of the Newtonian energy
of $V_0^{-1}\mathbf1_E\,dx-\mu$. The mixed integral and the
self-interaction of $\mu$, without the factor $1/2$, both equal
$r$ by \eqref{rd:cap:green}. Positivity follows by writing
$|x-y|^{-1}$ as a positive integral of Gaussians, each a
convolution square. The kernel $(v^{-1}-v^{-s})_+$ is
decreasing, so rearrangement gives
\begin{align*}
 r&\le m_s b(1-z)+3\int_0^1(v-v^{2-s})g_B(v)\,dv\\
  &=m_s b(1-z)+\frac{63}{80}-\frac3a+
              \frac9{4(a+1)}-\frac3{16(a+3)}
   <0.789-0.599z .
\end{align*}
Here $m_s b=9\cdot2^{2a/3}/[a(a+1)(a+3)]$ increases with $s$
and exceeds $0.599$ at $s=21/40$. To bound the constant term we clear
the denominator $a(a+1)(a+3)$ and set $x=a-2$. It suffices to prove
\[
 23.67+9.234x+0.9525x^2+0.0015x^3-9\cdot2^{(4+2x)/3}>0 .
\]
The left side is concave since its second derivative is at most
$1.91-9\cdot2^{4/3}(0.46)^2$. At both endpoints of
$[0,0.475]$ the value exceeds $0.02$, as one sees by taking integer powers.

Next let $\rho$ be the density of $|x-y|$ for the probability
measure $V_0^{-1}\mathbf1_E(x)\,dx\,d\mu(y)$.
By polar integration and \eqref{rd:cap:green},
\[
 0\le\rho(v)\le3v^2,\qquad \int_0^{100}\rho(v)\,dv=1,\qquad
 \int_0^{100}\frac{\rho(v)}v\,dv=r .
\]
Fix $w=0.72$, $L=\sqrt{2w/3}$ and set
\[
 J(w)=2(4-s)(6-s)(w/6)^{a/2},\quad
 f(v)=v^{-s}-L^{1-s}v^{-1},\quad x=s-21/40 .
\]
The function $f$ is nonpositive below $L$ and nonnegative above.
Retaining the contribution from distances greater than $0.81$ gives
\begin{align*}
 \frac{6t}{m_s V_0}\int_E\int_{\partial K}|x-y|^{-s}\,d\mu(y)\,dx
 &=\frac{6t}{m_s}\left(L^{1-s}r+\int_0^{100}f(v)\rho(v)\,dv\right)\\
 &\ge t\left[J(w)+J'(w)(r-w)+(0.196-1.044x)_+\right].
\end{align*}
Indeed integration of $3v^2f(v)$ on $[0,L]$ gives the tangent
term, since $3L^2/2=w$ and $J'(w)=6L^{1-s}/m_s$. For the rest,
\[
 \min_{0.81\le v\le100} f(v)\ge(0.079-0.42x)_+.
\]
The minimum occurs at an endpoint by differentiation in $v$.
Since the proposed lower bound vanishes for larger exponents,
it suffices to consider $s\le0.72$. At $v=0.81$ the function is concave
in $s$ since $v^{1-s}\log^2v$ decreases on $[L,1]$.
At $s=21/40$ it exceeds $0.079$, and it vanishes at $s=1$.
At $v=100$ use $L^{1-s}<0.91$ and the tangent to $100^{-s}$
at $21/40$. Finally $6/m_s>5.3$ up to $s=0.72$ by
log-convexity, and $\int_{0.81}^{100}\rho\ge1-0.81^3$.

Use the tangent of $4/(pr)$ at $(\sigma,w)$ in
\eqref{rd:cap:EL}. Since $J'(w)\le5$ as shown below and $t\le1.6$,
the coefficient of $r$ is at most $-4/(\sigma w^2)-2+8<0$.
Substituting the upper bounds for $p,r$ and using
$\lambda\le2\sigma+(6-s)tb-(4-s)tbz$, we obtain
\[
 0\ge (1-z)G(0)+zG(1),
\]
where for $i=0,1$,
\begin{align*}
 G(i)={}&\frac4{\sigma w}-2w-2\sigma+
          (0.599i-0.069)\left(\frac4{\sigma w^2}+2\right)\\
 &+t\bigg[J(w)-(0.599i-0.069)J'(w)\\
 &\hspace{12mm}-
 \left(6-s+i\left(\frac4{\sigma^2w}-(4-s)\right)\right)b
 +(1-i)(0.196-1.044x)\bigg].
\end{align*}
Both brackets increase in $s$. Indeed
\[
 \partial_s\log J(w)=
 \tfrac12\log(6/w)-(4-s)^{-1}-(6-s)^{-1}>0.52 .
\]
Hence $J'(w)=aJ(w)/(2w)$ increases to $5$ at $s=1$.
At $s=21/40$ we have $J(w)>2.759$ and $b<0.5645$ by
integer powers. For $i=0$ the bracket increases since
\[
 2.759(0.52-0.069/(2w))
 -(5.475\cdot0.232-1)0.63>1.044 .
\]
For $i=1$ use $1-0.53a/(2w)>0$ and
$2.759\cdot0.53/(2w)>(2+4/(\sigma^2 w))0.63\cdot0.232$.
Thus, using $1.2599<\sigma<1.26$, we get
\[
 G(0)>-0.112+0.191t>0,\qquad
 G(1)>4.75-2.86t>0 .
\]
This is the desired contradiction.
\end{proof}

\subsection{Spherical comparison and boundary variance}
The equilibrium potential in \eqref{rd:cap:green} is constant
on $E$, giving a sharp estimate at $s=1$. For $s>1$ we
compare with a spherical shell.

\begin{lemma}
Let $1\le s<2$. For a minimizer at coefficient $t$ and volume
$V_0=4\pi/3$, let $r$ be the reciprocal Newtonian capacity of its
filled region $K$, in the convention $\operatorname{Cap}(B_1)=1$.
Then $0<r\le1$ and
\begin{equation}\label{rd:above:major}
 2p+(6-s)tq_s\ge
 \max\left\{2r,\frac4{pr}-2r\right\}+
 (6-s)t\left(1+\frac{s(3-s)}{2(2-s)}(r-1)\right).
\end{equation}
\end{lemma}
\begin{proof}
To estimate the integral in \eqref{rd:cap:EL}, we first bound
the distribution function of $u$. For $0<b<1$ set
$w(b)=|\{u>b\}|/V_0$. At regular values the flux of $|\nabla u|$
through the level set is $4\pi C$ by harmonicity. Coarea,
Cauchy--Schwarz and isoperimetry give
\[
 -V_0 w'(b)=\int_{\{u=b\}}|\nabla u|^{-1}\,dS
 \ge \frac{(4\pi)^2 w(b)^{4/3}}{4\pi C}.
\]
Thus $(w^{-1/3})'\ge 1/C$ almost everywhere. As $w^{-1/3}$
is increasing and vanishes at $0$ by continuity from the right,
$w(b)\le(C/b)^3$. In particular $C\ge1$ since $E\subset\{u>b\}$,
and the spherical decreasing rearrangement satisfies
$u^*(y)\le\min(1,C/|y|)$.

We claim that
\begin{equation}\label{rd:above:transfer}
 V_0^{-1}\int_E\int_{\partial K}|x-y|^{-s}\,d\mu(y)\,dx
 \ge h_s(r):=V_0^{-1}\int_{B_1}|x-Ce_1|^{-s}\,dx.
\end{equation}
For $s=1$ this holds with equality. Both sides equal $r$ by
\eqref{rd:cap:green} and the mean value property applied to
$|x-Ce_1|^{-1}$ on concentric balls of radii tending up to one.
As $m_1=6/5$, this proves \eqref{rd:above:major}
in that case. Suppose $1<s<2$.
For $x\in E$ we have
\[
 4\pi C\int_{\partial K}|x-y|^{-s}\,d\mu(y)
 =s(s-1)\int_{\mathbb R^3}
             \frac{1-u(y)}{|x-y|^{s+2}}\,dy.
\]
The integrations by parts are justified since $1-u$ vanishes near $x$
and the boundary terms on a sphere of radius $R$ are
$O(R^{1-s})$ as $R\to\infty$.

For each $x$, the integral of $\min\{N,|x-y|^{-s-2}\}$
over all $y$ is finite and independent of $x$. By rearrangement
the double integral with the additional factor $u(y)$ increases if we
replace $E$ by $B_1$ and $u$ by $u^*$. Subtraction and monotone
convergence as $N\to\infty$ give
\[
 \int_E\int_{\mathbb R^3}\frac{1-u(y)}{|x-y|^{s+2}}\,dy\,dx
 \ge \int_{B_1}\int_{\mathbb R^3}
     \frac{(1-C/|y|)_+}{|x-y|^{s+2}}\,dy\,dx .
\]
The right hand side corresponds to the equilibrium probability
measure on $\partial B_C$, proving \eqref{rd:above:transfer} by
rotation invariance.

By angular integration and the binomial series, for $0<r<1$,
\[
 h_s(r)=\frac{3}{2-s}\sum_{k\ge0}
   \binom{2-s}{2k+1}\frac{r^{s+2k}}{2k+3}.
\]
All coefficients are positive, so $h_s$ is convex.
At $r=1$ we have
\[
 h_s(1)=\frac{6-s}6m_s,\qquad
 h_s'(1)=\frac{3s\,2^{1-s}}{(2-s)(4-s)}
     =h_s(1)\frac{s(3-s)}{2(2-s)}.
\]
Differentiating the energy of the ball under dilation gives the
first identity. The second follows by integration by parts from
$(3/2)\int_{-1}^1 v(2-2v)^{-s/2}\,dv$, which converges for $s<2$.
The tangent line at $1$ now gives \eqref{rd:above:major}.
\end{proof}

For the rest of this comparison let $1\le s\le1.07$. Write
$\langle f\rangle=(4\pi)^{-1}\int_{\partial E}f\,dS$ and extend
$g=|\nabla u|$ by zero from $\partial K$ to $\partial E$.
Then $\langle g^2\rangle\ge\max\{1,C^2/p\}$ and
Lemma~\ref{early:capacity} bounds the curvature average from below
by $4r\langle g^2\rangle-2r$. Keeping this term in \eqref{rd:above:major}
will give a bound on the variance of $g$. Set
\[
 \theta_s=\frac{s(3-s)}{2(2-s)},\qquad
 K_s=2+(6-s)t_s\theta_s .
\]
We record the elementary bounds
\begin{equation}\label{eq:elementary}
 \sigma^{s-3}<0.641,\qquad m_s<1.231,\qquad
 (6-s)\theta_s<5.48,\qquad K_s<5.955 .
\end{equation}
Indeed $m_s$ is log-convex by H\"older and the other quantities
increase by differentiation. At the right endpoint,
$\theta_s=20651/18600$, $\sigma<1.2599211$ and
$0.64023<2^{-193/300}<0.64024$ by taking integer powers.
Together with $m_1=6/5$ these give \eqref{eq:elementary}.

\begin{lemma}\label{eq:small-d}
For $1\le s\le1.07$ any minimizer at $t_s$ satisfies
\begin{equation}\label{shell:delta}
 (4-s)d\le K_s(1-p^{-1/2}).
\end{equation}
In particular $d<0.022$. If $s(6-s)t_s\le4(2-s)$, then $d=0$.
\end{lemma}
\begin{proof}
Comparison with the ball gives $\lambda\le 2+(6-s)t_s-(4-s)d$.
By \eqref{rd:cap:EL} and \eqref{rd:above:major},
\begin{equation}\label{shell:budget}
 0\ge (4-s)d+K_s(r-1)+4r\big(\langle g^2\rangle-1\big).
\end{equation}
Replace $\langle g^2\rangle$ by $\max\{1,1/(pr^2)\}$.
The resulting expression decreases up to $r=p^{-1/2}$, since
its left derivative there is $K_s-8<0$ and the left branch
is convex. It increases thereafter. Evaluating at this point
gives \eqref{shell:delta}. If $d>0$, it follows that
\[
 2(4-s)<(4-s)(p+\sqrt p)\le K_s<5.955 .
\]
The bound on the deficit follows since
$2.93(1.022+\sqrt{1.022})>5.955$. The stated condition is equivalent to $K_s\le2(4-s)$.

\end{proof}

If $s=1$ the preceding lemma gives $p=1$. Existence by
Lemma~\ref{found:exist} therefore gives the Coulomb inequality
\begin{equation}\label{rd:above:coulomb}
 m_1-M_1(E)\le\frac{m_1}{t_1}(p-1)
\end{equation}
for every competitor at volume $V_0$.

\begin{lemma}\label{shell:per}
For $1\le s\le1.07$ every minimizer at $t\ge t_s$ satisfies $p<\sigma$.
\end{lemma}
\begin{proof}
Suppose $p\ge\sigma$. By Lemma~\ref{diam:all} and
\eqref{rd:small:cutprice},
\[
 D<12.4\left[\tfrac23+\tfrac53(\sigma-1+t\sigma^{s-3})\right]^2
 <12.4(1.1+1.069t)^2 .
\]
We have $t<2.4$. Indeed if $y=t/2.4\ge1$, then $D<167y^2$.
Since $D\ge2$ and $M_{s-1}(E)\ge D^{1-s}$,
\eqref{rd:small:cutprice} gives
\[
 2.4y=t\le\tfrac43m_s D^{s-1}<1.642(167y^2)^{0.07}<2.4y .
\]
Now compare with two equal balls in \eqref{rd:cap:EL} and use
\eqref{rd:above:major}. We obtain
\begin{equation}\label{shell:line}
 0\ge \max\{2r,4/(pr)-2r\}+(4-s)p-(6-s)\sigma
        +(6-s)t[1-\sigma^{s-3}+\theta_s(r-1)] .
\end{equation}
For fixed $p,r$ the right hand side is affine in $t$.
At $t_s$ it is positive by the minimization in
Lemma~\ref{eq:small-d}, since $p\ge\sigma$. At $t=2.4$, using
$r\le1$ and \eqref{eq:elementary}, it is at least
\begin{align*}
 &4\sqrt{2.93/r}+(5.48t-2)r-5.48t-6.3+4.93\cdot0.359t\\
 &\qquad\ge3\sqrt[3]{4\cdot2.93(5.48t-2)}
          -5.48t-6.3+4.93\cdot0.359t>0 .
\end{align*}
This contradicts \eqref{shell:line}.
\end{proof}

The Rellich identity relates the variance discarded in
Lemma~\ref{eq:small-d} to $U$. We estimate $U$ by transporting
the centered set $E$ onto $B$.

\begin{lemma}\label{trace:lemma}
Suppose $1<s\le1.07$ and $E$ minimizes at $t_s$ with
$0<d\le0.022$. Then, with $U$ as in Section~\ref{sec:pre},
\begin{equation}\label{trace:goal}
 M<3,\qquad U\le(31.3+500d)d .
\end{equation}
\end{lemma}
\begin{proof}
Let $A_0\subset E$ have finite perimeter, and write
$v=|A_0|/V_0$, $u=\min(v,1-v)^{1/3}$. We have
\begin{equation}\label{trace:I}
 \frac{P(A_0;E)}{V_0}\ge \mathcal I(v):=\tfrac32 u^2 G(u),\qquad
 G(u)=\max\{1-2u,1-3u/4-0.022/u^2\}.
\end{equation}
Here $G(0)=1$ by continuity. The sum of the perimeters of the pieces is
$P(E)+2P(A_0;E)$. Ordinary isoperimetry and
$(1-u^3)^{2/3}\ge1-3u^3/4$ give the second entry.
For the first we apply \eqref{cut:dilation} to both pieces,
discard their interaction and use $p+t_s q_s-1\le t_s<0.723$,
$(1-u^3)^{2-s/3}\ge1-5u^3/3$ and $3/4+5t_s/3<2$.

Let $\xi(v)$ be the height below which the volume fraction in
a given direction is $v$. The section areas are locally bounded
away from zero inside the projection by openness and connectedness.
Thus $\xi$ is locally absolutely continuous and
$\xi'\le1/\mathcal I(v)$ almost everywhere. The centroid
condition gives
\[
 \xi(1)=\int_0^1 v\xi'(v)\,dv\le 2\int_0^{1/\sigma}\frac{du}{G(u)}<3.
\]
For the last inequality, observe that $G$ dominates the polygonal line joining
\[
 (0,1),\quad (0.26,0.479),\quad (0.45,0.553),\quad (0.794,0.369).
\]
Use $1-2u$ on the first interval and concavity of the second
entry thereafter. For $h,k>0$ we have
\[
 \int_0^1\frac{dt}{(1-t)h+tk}
 \le\frac16\left(\frac1h+\frac8{h+k}+\frac1k\right).
\]
In the expansion about the midpoint the odd terms cancel, and
the averages of $(2t-1)^{2j}$ are at most $1/3$ for $j\ge1$.
Thus the three contributions to the bound on $\xi(1)$ are
less than $0.737$, $0.738$ and $1.514$.

For $0<v<1$ put $l=v(1-v)$ and $L=l^{4/5}$. We claim
\begin{equation}\label{trace:point}
 G(u)\ge 0.44(1-u^3)^{1/3},\qquad
 -\mathcal I(v)^2 L''(v)\ge 0.7 L(v).
\end{equation}
Since $-L''/L=0.16(1+6l)/l^2$ and $l=u^3(1-u^3)$,
both estimates follow from
\[
 G(u)\ge\max\left\{0.44(1-u^3/3),
                  \frac{1.4u(1-u^3)}{\sqrt{1+6l}}\right\}.
\]
For $u\le1/4$ use $G(u)\ge1/2$. For $1/4\le u<4/5$ write
$u=(5+16t)/(20+20t)$, $t\ge0$. In each of the polynomials
\begin{align*}
 &(1+t)^5\left[u^2(1-3u/4)-0.022-0.44u^2(1-u^3/3)\right],\\
 &(1+t)^{12}\left[(1+6l)\big(u^2(1-3u/4)-0.022\big)^2
                         -(1.4l)^2\right]
\end{align*}
every coefficient in $t$ exceeds $1/2500$ by expansion.
The first bound justifies taking square roots in the second.
Since $1/\sigma<4/5$, this proves \eqref{trace:point}.

We shall also use the following matrix estimate.
If $M$ is symmetric positive with $\det M\ge1$ and
$e=\operatorname{tr}M-3$, then, in the Hilbert--Schmidt norm,
\begin{equation}\label{trace:matrix}
 |M-\mathrm{Id}|^2\le \tfrac94 e+\tfrac32 e^2 .
\end{equation}
To prove this, maximize the left side at fixed trace. The case
$e=0$ is immediate. Otherwise strict convexity forces the
product of the eigenvalues to be one. The two constraints then
have independent gradients. The multiplier equations show that
each eigenvalue solves the same quadratic, so the three are
$y^2,y^{-1},y^{-1}$ for some $y>0$. Multiplying the difference between
the right and left sides by $4y^2$ gives
\[
 (y-1)^2\left[2(y-1)^4+\frac43 y(3y-4)^2+
                 \frac{21y^2-58y+42}{3}\right]\ge0,
\]
since the final quadratic has negative discriminant.

Write $\mathbb E$ for the volume average over $E$.
Let $Z_0=\nabla\phi$ be the optimal transport map for the quadratic cost between
the uniform measures on $E$ and $B$. We apply the theorems of
Brenier and Alexandrov in the form given in
\cite[proof of Theorem~2.3]{FMP}. We may choose the potential to be
convex and $1$-Lipschitz on $\mathbb R^3$ by taking the
supremum of its supporting affine functions with slopes in
$\overline B$. The density of the absolutely continuous part
of $D^2\phi$ has determinant one almost everywhere in $E$.
Write $Z$ for the convolution of $Z_0$ with a smooth probability
density supported in $B_\epsilon$, and $W=Z-x$. Thus $|Z|\le1$,
$DZ\ge0$ and $\mathbb EW=o(1)$. At points at distance greater than
$\epsilon$ inside $E$ we have $\det DZ\ge1$, by concavity
of $\det^{1/3}$ and positivity of the singular part.
With $w=1-Z\cdot\nu$ and
\[
 e_\epsilon=\operatorname{div}Z-3+
       6\mathbf1_{\{\operatorname{dist}(x,\partial E)\le\epsilon\}}
\]
we therefore have
\[
 |DW|^2\le e_\epsilon(9/4+3e_\epsilon/2),\qquad
 \mathbb E e_\epsilon=3(d-\langle w\rangle)+o(1).
\]
Indeed in the boundary layer $|DW|\le\operatorname{tr}(DZ)+\sqrt3$,
and elsewhere we apply \eqref{trace:matrix}. The integral identity
follows from the divergence theorem.

Take a sequence on which $\mathbb E e_\epsilon\to3d\alpha$,
where $0\le\alpha\le1$. Write
$Q=\mathbb E|Z_0-x|^2=\lim\mathbb E|W|^2$.

For each centered component $f$ of $W$ write $Q_i=\mathbb E f^2$,
let $f^*$ be its decreasing rearrangement on $(0,1)$ and put
\[
 Z_i(v)=\int_0^v f^*(u)\,du,\qquad m(t)=\mathbb P(f>t),
\]
where $\mathbb P$ is normalized volume on $E$. We may perturb
each component by an arbitrarily small linear function so that
its gradient is nonzero almost everywhere, by Fubini. Then its
law has no atoms by coarea, and $m(f)$ is uniform on $(0,1)$.
The perturbations preserve centering and have vanishing errors
in the estimates below. Since $\mathbb E f=0$,
$Z_i(m(t))=\mathbb E[f\mathbf1_{\{f>t\}}]\ge0$. Hence by
Fubini, \eqref{trace:I} and coarea,
\begin{equation}\label{trace:coarea}
 Q_i=\int_{\mathbb R} Z_i(m(t))\,dt
 \le\mathbb E\left[|\nabla f|\frac{Z_i(m(f))}{\mathcal I(m(f))}\right],
\end{equation}
where the quotient is assigned zero at the endpoints.

For the mean square we use
\[
 \int_0^1\frac{Z_i^2}{\mathcal I^2}\,dv
 \le\frac1{0.7}\int_0^1\frac{-L''}{L}Z_i^2\,dv
 \le\frac{Q_i}{0.7} .
\]
Indeed $Z_i\in H^1_0(0,1)$. Expanding
$\int L^2|(Z_i/L)'|^2$ first for compactly supported
functions and then using density proves the second inequality.
For the supremum, $Z_i\le\min\{(4+o(1))u^3,\sqrt{Q_i l}\}$ by
centering and Cauchy--Schwarz. Taking the first bound to the power
$1/3$ and the second to the power $2/3$ and using \eqref{trace:point},
we find
\[
 \sup_v\frac{Z_i(v)}{\mathcal I(v)}
 \le \frac{2(4+o(1))^{1/3}}{3\cdot0.44} Q_i^{1/3}.
\]
We sum \eqref{trace:coarea} over the three centered components
of $W$. Since $m(f)$ is uniform for each component, the sum of
the squared quotients has mean at most $Q/0.7+o(1)$ and
supremum at most $(2.9)^2 Q^{2/3}+o(1)$. For the latter
estimate we used $\sum_iQ_i^{2/3}\le3^{1/3}(\sum_i Q_i)^{2/3}$.
Apply Cauchy--Schwarz to the rows of $DW$, then use
$|DW|\le\sqrt{e_\epsilon}\sqrt{9/4+3e_\epsilon/2}$ and
apply Cauchy--Schwarz in the volume integral, keeping
$\sqrt{e_\epsilon}$ in the first factor.
Passing to the limit gives
\[
 Q^2\le3d\alpha\left(\frac{9Q}{4\cdot0.7}
       +\frac92 d\alpha (2.9)^2 Q^{2/3}\right).
\]
It follows that $Q\le (10+300d)d\alpha$. Indeed if
$Q>10d\alpha$, the preceding inequality implies
\[
 \frac{Q}{d\alpha}
 \le\frac{27}{2.8}+\frac{27(2.9)^2}{2\sqrt[3]{10}}\,d^{2/3}
 <\frac{27}{2.8}+54d^{2/3}<10+300d,
\]
since the maximum of $54d^{2/3}-300d$ is $0.2592$.

For almost all $x\in\mathbb R^3$ monotonicity gives
\[
 0\le\mathbb E_y[(x-y)\cdot(Z_0(x)-Z_0(y))]
 =x\cdot Z_0(x)+\mathbb E_y[y\cdot Z_0(y)].
\]
The equality uses the fact that both measures are centered. Since $\mathbb E|Z_0|^2=3/5$,
the expectation on the right is at most $3/5+\sqrt{3Q/5}$. Averaging
over the mollifier gives uniformly on $\overline E$
\[
 |W|^2\le 11.2+2\sqrt{3Q/5}+o(1)<11.3+100d .
\]
Here $3Q/5\le0.6(10+300d)d<10d$. Since $w=1-Z\cdot\nu\ge0$,
\[
 (1-x\cdot\nu)^2
 \le |W|^2 Z\cdot\nu+(|W|^2+8)w .
\]
Indeed $1-x\cdot\nu=W\cdot\nu+w$ and
$2W\cdot\nu+w=1+Z\cdot\nu-2x\cdot\nu\le8$.
Integrate the first term by the divergence theorem and use
$\operatorname{div}Z\le3+e_\epsilon$. Estimating
$2|W||DW|$ by the same weighted Cauchy--Schwarz inequality gives
\begin{align*}
 U&\le Q+(11.3+100d)d\alpha+(19.3+100d)d(1-\alpha)\\
  &\quad+\frac23\sqrt{3d\alpha
       \left(\frac94 Q+\frac92 d\alpha(11.3+100d)\right)}\\
 &\le d\alpha\left(21.3+400d+\sqrt{97.8+1500d}\right)
      +d(1-\alpha)(19.3+100d).
\end{align*}
Now $\sqrt{97.8+1500d}\le10+75d$, proving \eqref{trace:goal}.
\end{proof}

\begin{lemma}\label{variance:end}
Every minimizer at $t_s$ for $1<s\le1.07$ is a ball.
\end{lemma}
\begin{proof}
Suppose $d>0$. Lemma~\ref{eq:small-d} gives $d<0.022$.
Write $\bar g=C/p$ and $\mathcal V=\langle(g-\bar g)^2\rangle$.
Multiplying \eqref{shell:budget} by $C$ gives
\begin{equation}\label{eq:variance}
 4\mathcal V\le 4-4C^2/p+K_s(C-1)-(4-s)dC .
\end{equation}
For $C\ge1$ the right hand side is strictly decreasing since
$8/p>K_s$. At $C=1+0.53d$ it is negative, as
$C^2/p\ge1+0.06d$ and
$-0.24+0.53\cdot5.955-2.93<0$.
Consequently $C<1+0.53d$ and $\bar g<1$.
On the other hand, $\langle g^2\rangle\ge1$ in \eqref{shell:budget} gives
$1-1/C\ge (4-s)d/K_s\ge d/2.0325$.
Using $C\ge(1-d/2.0325)^{-1}$ in the decreasing right side of
\eqref{eq:variance}, we retain the quadratic term to obtain
\[
 \frac{\mathcal V}d
 \le\frac1d\left(1-\frac{(1-d/2.0325)^{-2}}{1+d}\right)
 \le\frac{1-2/2.0325-3d/(2.0325)^2}{1+d}
 <0.016-0.72d .
\]
The Rellich identity gives $\langle(x\cdot\nu)g^2\rangle=C$.
Indeed the vector field $|\nabla u|^2x-2(x\cdot\nabla u)\nabla u$
has divergence $|\nabla u|^2$ in the exterior of $K$. Its flux at
infinity vanishes and its inner flux density is $(x\cdot\nu)g^2$.
The zero extension of $g$ permits integration over $\partial E$.
Since $\langle x\cdot\nu\rangle=1$ and $\langle g-\bar g\rangle=0$,
Lemma~\ref{trace:lemma} yields
\begin{align*}
 C-\bar g^2
 &=2\bar g\langle(x\cdot\nu-1)(g-\bar g)\rangle
      +\langle(x\cdot\nu)(g-\bar g)^2\rangle\\
 &\le2\sqrt{U\mathcal V}+3\mathcal V\\
 &<d\left(2\sqrt{(31.3+500d)(0.016-0.72d)}+0.048\right)
 <d(1.47-2d).
\end{align*}
For the last step, $4(31.3+500d)(0.016-0.72d)<(1.42-2d)^2$
by expansion. But $C-C^2/p^2$ decreases for $C\ge1$ here, so
\[
 C-\bar g^2\ge1+0.53d-(1-0.47d/p)^2
 \ge d(1.47-1.17d),
\]
a contradiction.
\end{proof}

\subsection{Transfer from the Coulomb kernel}
For $0<s<1$ we compare the two interaction deficits at $t_s$.
The required truncation of the kernels depends on the diameter.

\begin{lemma}\label{rd:small:diam}
Let $0<s<1$. Suppose $E$ is a minimizer at $t=t_s$, normalized
by $|E|=4\pi/3$, with $p<\sigma$. Then
\[
 D<3.8+20d .
\]
\end{lemma}

\begin{proof}
Put $\beta=2-s/3$ and recall $\delta\ge0$ from \eqref{joint:geom}.
For any normalized competitor with data $p',q'_s$ we have
\[
 p'+v q'_s\ge1+v-\delta v/t_s\qquad(0\le v\le t_s)
\]
by interpolation between isoperimetry and minimality.
Consider a plane cutting off a volume fraction $0<r\le1/2$,
and denote the area of the plane section by $\pi b$.
The pieces have total perimeter $4\pi p+2\pi b$ for almost every
cut. Apply the preceding inequality with $v=t_s r^{\beta-2/3}$
to the rescaled first piece, and similarly to the other.
Restoring the sizes and using $|x-y|\le D$ in the cross interaction,
we get
\begin{align*}
 \frac b2 &\ge r^{2/3}+(1-r)^{2/3}-1+
 (t_s-\delta)(r^\beta+(1-r)^\beta-1)
 +\frac{2t_s}{m_s}r(1-r)D^{-s}\\
 &\ge K(r)+\frac{7r(1-r)}{6D},\\
 K(r)&=r^{2/3}+(1-r)^{2/3}-1+t_s(r^\beta+(1-r)^\beta-1).
\end{align*}
Here $D\ge2$ by the isodiametric inequality. By \eqref{rd:pre:dist},
\[
 \frac{m_s}{t_s}=\frac3{\sigma-1}
  \int_0^2 r^{2-s}\big(g_B(r)-g_B(\sigma r)\big)\,dr
 \le 2^{1-s}\frac{m_1}{t_1},
\]
so $2t_s D^{1-s}/m_s\ge2t_1/m_1>7/6$. We claim
\begin{equation*}
 K(r)\ge(r^{2/3}-1.84r)_+ .
\end{equation*}
Indeed $K\ge0$ by \eqref{found:twoparts}. The tangent bound
for $(1-r)^{-1/3}$ gives $(1-r)^{2/3}\ge1-2r/3-r^2/3$.
Since $5/3\le\beta\le2$, Taylor's formula gives
$(1-r)^\beta+r^\beta\ge1-\beta r+7r^2/5$. Hence
$K(r)\ge r^{2/3}-(2/3+\beta t_s)r$ by $t_s>1/2$.
The product $\beta t_s$ increases since
$t_s'/t_s=(\log\sigma)/(\sigma^{3-s}-1)\ge\log\sigma>1/(6-s)$,
and $2/3+5t_1/3<1.84$.

Measure the height $\xi$ along a diameter and let $u$ be the fraction
of volume below height $\xi$. By connectedness and openness the
section area is locally bounded below in the interior of the projection,
so the inverse $\xi(u)$ is locally Lipschitz with $v=\xi'=4/(3b)$.
With $B_u=\sqrt{(1-4(2u-1)^2/9)/3}$ we have
\begin{equation*}
 D=\int_0^1v\,du,\qquad
 p\ge\int_0^1\left(\frac4{9v}+B_u\sqrt v\right)\,du.
\end{equation*}
For the perimeter bound we integrate $1\ge \tfrac23(2u-1)\nu_\xi+
B_u\sqrt{3(1-\nu_\xi^2)}$ over $\partial E$.
We apply the divergence theorem to the first term and the coarea
formula and planar isoperimetry to the second.

For $x=\min(u,1-u)^{1/3}$ and $w=\min(1,9/D)v$, the cut gives
\[
 w\le\frac2{3[x^2(1-1.84x)_++7x^3(1-x^3)/54]}
 \le\max\{6.2^2,x^{-2}\}.
\]
For $x\le1/6$ retain only the first term in brackets. Thereafter
the minimum occurs at $1/6$ or $1/1.84$ by concavity in $x^2$
between those points and monotonicity beyond.

Writing $y=\sqrt v$, we have
\[
 \frac4{9y^2}+B_u y-\frac{\min(y^2,6.2y)}{20}
 \ge\min\{[3(B_u-0.08)^2]^{1/3},\,6.2(B_u-0.31)\}
 \ge 0.90-0.19(2u-1)^2 .
\]
Indeed for $y\le1.6$ use $y^2/20\le0.08y$ and minimize
$4/(9y^2)+(B_u-0.08)y$. For $y\ge6.2$ discard $4/(9y^2)$.
Between these ranges the derivative $B_u-y/10-8/(9y^3)$
is concave and positive at $1.6$, so the minimum lies at an
endpoint. Both bounds are concave in $(2u-1)^2$ and exceed
the affine lower bound at zero and one.

Since $w\le v$, the omitted part is bounded by
$(w-6.2\sqrt w)_+\le x^{-1}(x^{-1}-6.2)_+$. Integration gives
\begin{equation*}
 \min(D,9)\le20\left(p-0.90+\frac{0.19}3\right)
         +6\int_0^{1/6.2}(1-6.2x)\,dx<3.8+20d<9
\end{equation*}
since $d<\sigma-1<0.26$.

\end{proof}

\begin{lemma}\label{rd:small:transfer}
Let $0<s<1$. At $t=t_s$ every minimizer with $p<\sigma$ is a ball.
\end{lemma}
\begin{proof}
Suppose $d>0$. For $0\le j\le1$ write
\[
 \frac{m_j}{t_j}=\frac3{\sigma-1}
  \int_0^2r^{2-j}\big(g_B(r)-g_B(\sigma r)\big)\,dr.
\]
The right side is convex in $j$. Differentiating the explicit
formula for $m_j/t_j$ at $1$ gives
\[
 \left.\frac{d}{dj}\frac{m_j}{t_j}\right|_{j=1}=\frac{m_1}{t_1}\left(\frac12+\frac13+\frac15-\log 2
       -\frac{\log\sigma}{\sigma^2-1}\right)<-0.09 ,
\]
using $1.25992<\sigma<1.25993$ and $\log2>0.69314$.
Thus with $z=1-s$, minimality and \eqref{rd:above:coulomb} give
\begin{equation}\label{coul:comparison}
 m_s-M_s(E)-(m_1-M_1(E))\ge d\left(\frac{m_s}{t_s}-\frac{m_1}{t_1}\right)>0.085zd .
\end{equation}
By Lemma~\ref{rd:small:diam}, all pair distances in $E$ are
less than $4+20d$.
Set $R=4+20d$ and
\[
 L=2-(4d/5)^{1/4},\qquad f(r)=\frac{\log r}r .
\]
Put $x=2-L=(4d/5)^{1/4}<0.676$. The first three terms of
$-\log(1-x/2)$ and $\log 2<0.694$ give
\[
 \frac{f(2)-f(2-x)}{x^4}
 \ge\frac{0.306+x/4+x^2/12}{2(2-x)x^3}>\frac58 .
\]
The last quotient decreases term by term up to $0.676$,
since $x^j(2-x)$ increases there for $j=1,2,3$.
Since $f'\ge-1/(2\mathrm e^3)>-1/40$, we obtain
$f(L)<f(2)-5x^4/8=f(4)-d/2\le f(R)$.

Now $F(r)=r^{-s}-r^{-1}=f(r)\int_0^z r^t\,dt$
satisfies $F(R)\ge F(L)$. Since $F'(r)=(1-sr^z)/r^2$,
$F$ increases up to $L$ and stays above $F(L)$ on $[L,R]$.
The expectation of $F(\min(r,L))$ for two independent points
uniformly distributed in $E$ is at least that for the ball by
\eqref{rd:pre:dist}. Removing the truncation only increases
the first expectation. In the ball the increase is at most
$3z\int_L^2 r^2g_B(r)(1/L-1/r)\,dr$, since $F'(r)\le z/r^2$
for $r\ge L$. Consequently \eqref{coul:comparison} implies
\[
 0.085d<3\int_L^2r^2g_B(r)(1/L-1/r)\,dr
 =\frac{(2-L)^4}{160}(L+8+10/L)<0.085d ,
\]
since $1.32<L<2$ and $(2-L)^4=4d/5$. This is a contradiction.
\end{proof}

\begin{proof}[Conclusion for $0<s\le1.07$]
By Lemma~\ref{found:exist} the infimum at $t_s$ is attained.
Lemmas~\ref{rd:small:per}, \ref{rd:cap:more} and~\ref{shell:per}
give $p<\sigma$ whenever $t\ge t_s$. At $t=t_s$,
Lemma~\ref{rd:small:transfer} for $s<1$, Lemma~\ref{eq:small-d}
for $s=1$ and Lemma~\ref{variance:end} for $s>1$ give $p=1$.
Isoperimetry and Lemma~\ref{main:reduction} complete the proof.
\end{proof}

\section{Enclosing regions and the perimeter above the crossing}\label{part:enclosure}

For $1.05\le s\le2.70$ and $t\ge t_s$ we prove $p<\sigma$ by
estimating the same potential from both sides. Enclosing regions
give a lower bound, a radial flux gives an upper bound, and
the Euler equation connects the two through mean curvature.

\subsection{Enclosing regions and potential estimates}

The parameter $\tau$ allows us to treat the Coulomb and screened interactions together.

\begin{lemma}\label{scr:hull}
Let $E$ be a bounded connected open set with $C^2$ boundary,
$V=|E|$, $P=P(E)$ and $M=\int_{\partial E} H_+\,dS$.
For $\tau,t\ge0$ put
\[
 p(t)=\min_{F\supset E+B_t}\{P(F)+\tau |F|\},
\]
where $E+B_0=E$ and the competitors are bounded. Then
\begin{equation}\label{rc:scr:penalty}
 p(t)\le P+\tau V+
 \int_0^t \big[M+\tau P+8\pi(t-r)\big]e^{\tau r}\,dr .
\end{equation}
There is a nonnegative $1$-Lipschitz function $q$ vanishing on $E$
whose sublevel set $\{q<t\}$ realizes $p(t)$ up to null sets for
almost every $t>0$.
\end{lemma}
\begin{proof}
For the obstacle $E_t=E+B_t$ choose a minimizer $\Omega_t$
of largest volume. Existence follows from compactness in $BV$. To see this,
one can restrict the minimization to a ball $B$ containing $E_t$, since
\[
 P(F\cap B)+P(F\cup B)\le P(F)+P(B)
\]
and $P(F\cup B)>P(B)$ if $|F\setminus B|>0$, by isoperimetry.
The volume terms cancel in the union and intersection comparison,
so the same argument gives uniqueness of the largest minimizer.
More generally, for nested obstacles the corresponding largest minimizers
are nested, since the intersection and union minimize for the smaller
and larger obstacles, respectively. Our choice also commutes with
translations.

Since $E_t$ need not have a smooth boundary, we give the regularity
argument for the minimizer.
For each fixed $t$, $E_t$ is a union of balls of a common radius $\rho>0$
and has an interior tangent ball of this radius at each
boundary point. For $t>0$ take $\rho=t$, and at zero use compactness and
the $C^2$ regularity of the boundary. For a ball $B_\rho$ we have
\[
 P(F\cup B_\rho)\le P(F)+(3/\rho)|B_\rho\setminus F|.
\]
This follows from the perimeter inequality for the union and
intersection and $P(F\cap B_\rho)\ge(3/\rho)|F\cap B_\rho|$.
Adding the balls of a countable cover of $E_t$ one at a time and passing to
the limit gives
\[
 P(F\cup E_t)\le P(F)+(3/\rho)|E_t\setminus F|.
\]
Adding the volume penalty increases the cost per unit of added
volume by $\tau$. Thus $\Omega_t$ is a perimeter quasiminimizer.
By the regularity theory for perimeter quasiminimizers in dimension
three \cite[Chapters 21, 26 and 28]{Maggi}, it has an open
representative with $C^{1,\alpha}$ boundary for some $\alpha>0$.
We use this representative from now on. The inclusions then hold for the
open sets themselves because each boundary locally separates
the two sides of a graph. By the first variation inequality the weak mean
curvature satisfies $-\tau\le H_t\le3/\rho$, with $H_t=-\tau$
away from contact with $\partial E_t$. Outward variations are admissible.
An inward variation becomes admissible upon adjoining $E_t$ at a cost of at
most $3/\rho+\tau$ per unit
of removed volume. Subtracting the variation of the volume term
gives the asserted upper bound.

In fact $\partial\Omega_t$ is $C^{1,1}$. To see this, write the
boundary locally as a graph of $u$ with the interior below it.
At a point of contact, a tangent ball in $E_t$ gives a smooth
lower barrier $\psi$ touching $u$ there. The nonnegative difference
$w=u-\psi$ satisfies $\operatorname{div}(A\nabla w)=f$ with
$A$ uniformly elliptic and $f$ bounded. This follows by subtracting
the graph equations and averaging the derivative of
$z\mapsto z/\sqrt{1+|z|^2}$ along a segment. Combining the local
supremum and weak Harnack estimates \cite[Theorems 8.17 and 8.18]{GT}
on rescaled disks, both with exponent two, gives
\[
 \sup_{B_r}w\le C(\inf_{B_r}w+r^2\|f\|_{L^\infty(B_{4r})})
 \le Cr^2
\]
on sufficiently small disks centered at the contact point, since
$w$ vanishes there. The constants are uniform
on smaller coordinate patches. Thus $u$ differs from its tangent
plane by at most $Cr^2$ at every such contact.

At a free point at distance $d$ from the contact set in the graph
coordinates, subtract the tangent plane at a nearest contact point.
For small $d$ the resulting function is $O(d^2)$ on the disk of
radius $d/2$ about the free point. It solves the constant mean curvature
equation in nondivergence form with coefficients evaluated at
$\nabla u$. Under quadratic rescaling these coefficients have
uniformly bounded H\"older norms and the right-hand side is the constant
$\pm\tau$. Interior Schauder estimates \cite[Chapter~6]{GT} give
$|D^2u|\le C$ at the free point. For two contact points distance
$d$ apart, the two tangent planes differ by $O(d^2)$ throughout
a disk of radius $d$ by the quadratic estimates, so their gradients
differ by $O(d)$. On any segment in a smaller coordinate patch, we use the
estimate at free points up to the first contact and after the last, and the
estimate at contact points in between. This proves the
claimed Lipschitz bound for $\nabla u$.

Each $\Omega_t$ is connected since its obstacle is connected and
any extra component can be deleted. The compact boundary has
finitely many components by the local graph property. Their
number is one more than the number of bounded complementary
components, by the separation property of closed embedded surfaces.

Each bounded complementary component $C$ satisfies
$P(C)\le\tau|C|$ by comparison with its filling. Thus no such component
exists if $\tau=0$. Otherwise, each has area at least $36\pi/\tau^2$ by
isoperimetry. Gauss--Bonnet gives
\[
 \int_{\partial\Omega_t} K_t\,dS\le4\pi+\tau^2 P(\Omega_t)/9
\]
for the Gauss curvature $K_t$. For a $C^{1,1}$ surface this
follows from the degree formula for the Lipschitz Gauss map.
Its degree agrees with that for a smooth approximation in $C^1$
by homotopy of normals, and equals half the Euler characteristic.

Put $b(t)=\int_{\partial\Omega_t}(H_t+\tau)\,dS$.
At zero the two graphs have equal gradients on the contact set.
Differentiating at density points of that set shows that their second
derivatives agree there almost everywhere. Off contact $H_0=-\tau$, so
$b(0)\le M+\tau P$.
For small $h>0$ the parallel regions at signed distances $\pm h$
are admissible at $t\pm h$ when $t>0$. Indeed every point of
$E_{t-h}$ has distance greater than $h$ from $E_t^c$.
At zero only the outer comparison is needed.
The normal Jacobian $(1\pm hk_1)(1\pm hk_2)$ in the tubular
neighborhood gives
\begin{align*}
 p(t\pm h)&\le p(t)\pm h b(t)
 +\frac{h^2}{2}\left(2\int_{\partial\Omega_t} K_t\,dS
     +\tau b(t)-\tau^2 P(\Omega_t)\right)+O_t(h^3)\\
 &\le p(t)\pm h b(t)+\tfrac12 h^2(8\pi+\tau b(t))+O_t(h^3).
\end{align*}
Monotonicity and the outer comparison give right continuity of $p$. Left
continuity follows from monotonicity and lower semicontinuity along the
nested sets at earlier times. For $\varepsilon>0$,
\[
 p(t)-(8\pi+\varepsilon)\int_0^t(t-r)e^{\tau r}\,dr
 \quad\text{is concave in}\quad z=\int_0^t e^{\tau r}\,dr.
\]
Indeed the local quadratic upper expansion in $z$ has second-order
coefficient at most $-\varepsilon e^{-2\tau t}/2$.
A value below a chord would give an interior minimum of the
difference from that chord, contradicting this expansion.
Letting $\varepsilon\downarrow0$ and taking the outer comparison
at zero proves \eqref{rc:scr:penalty}.

Set $q(x)=\inf\{t\ge0:x\in\Omega_t\}$.
Translation invariance and monotonicity give
$\Omega_t+B_h(0)\subset\Omega_{t+h}$.
Thus $q$ is $1$-Lipschitz. Its sublevel sets are bounded, and
$\{q<t\}=\Omega_t$ up to null sets for almost every $t>0$.
Indeed $\{q<t\}=\bigcup_{s<t}\Omega_s$, and the volume is monotone
in $t$.
\end{proof}

\begin{lemma}\label{is:hull:lemma}
Let $E\subset\R^3$ be a bounded connected open set with $C^2$ boundary.
Put $V=|E|$, $P=P(E)$ and $M=\int_{\partial E}H_+\,d\mathcal H^2$,
where $H$ is the sum of the outward principal curvatures. Then
\begin{equation}\label{is:hull:capacity}
 \frac{D_1(E)}V\ge
 2\pi V\int_0^\infty\frac{dt}{P+Mt+4\pi t^2}
 +\frac{2\pi V^2}{3P^2}.
\end{equation}
The exterior contribution is exact for balls. In the proof we
obtain the stronger estimates \eqref{is:hull:sharp} and
\eqref{is:hull:interior}, which will be used below.
\end{lemma}

\begin{proof}
Use Lemma~\ref{scr:hull} at $\tau=0$, so that
$0\le H_0\le\Lambda$ almost everywhere whenever
$H\le\Lambda$ on $\partial E$ and $\Lambda>0$. Retaining the initial slope
bound $M_0=\int_{\partial\Omega_0}H_0\,dS\le M$
in the parallel comparison gives
\begin{equation}\label{is:hull:parallel}
 p(t)\le p(0)+M_0t+4\pi t^2\le P+M_0t+4\pi t^2 .
\end{equation}
Put $U(x)=\int_E |x-y|^{-1}\,dy$. Then
$-\Delta U=4\pi\mathbf 1_E$ and
$\int_{\R^3}|\nabla U|^2=8\pi D_1(E)$ by integration by parts.
For any bounded set $F$ of finite perimeter the flux identity gives
\[
 \int_{\partial^*F}|\nabla U|^2\,d\mathcal H^2
 \ge \frac{16\pi^2|E\cap F|^2}{P(F)}
\]
by Cauchy--Schwarz, with zero assigned to $0/0$.
One may first mollify $U$ and pass to the limit using continuity
of $\nabla U$ and local $L^1$ convergence of the Laplacians.

Write $A(s)$ for the perimeter of the inner parallel region
of $\Omega_0$ at distance $s$ and $v(s)$ for the volume of
its intersection with $E$. Applying the coarea formula to $q$ outside
$\Omega_0$ and to the distance inside, followed by the flux estimate and
\eqref{is:hull:parallel}, gives
\begin{equation}\label{is:hull:sharp}
 \frac{D_1(E)}V\ge
 2\pi V\int_0^\infty\frac{dt}{P+M_0t+4\pi t^2}
 +\frac{2\pi}V\int_0^\infty\frac{v(s)^2}{A(s)}\,ds .
\end{equation}
Here we used $|\nabla q|\le1$ and the coarea formula for the reduced
boundaries of the sublevel sets.

Suppose $H\le\Lambda$ on $\partial E$ with $\Lambda>0$. For almost
every $s>0$,
\begin{equation}\label{is:hull:interior}
 A(s)\le P-\frac{M_0}{\Lambda}\big[1-(1-\Lambda s/2)_+^2\big],
 \qquad v(s)\ge V-\int_0^s A(r)\,dr .
\end{equation}
Indeed the inner normal map up to the nearest point distance has
nonnegative principal factors and Jacobian at most
$(1-H_0s/2)_+^2$. Integrating this bound over $\partial\Omega_0$ gives an
upper bound for $A(s)$ by the area formula. In fact, every point of the
level set has a nearest point, and the Lipschitz map at fixed $s$ sends the
exceptional set of normals where curvature is undefined to a null set.
As a function of $H_0$, the integrand lies below its chord between zero and
$\Lambda$, by convexity. The estimate on $v$ follows from coarea
and $|\nabla\operatorname{dist}(\cdot,\partial\Omega_0)|=1$ a.e.
in $\Omega_0$.

In particular $A(s)\le P$ and $v(s)\ge(V-Ps)_+$.
Inserting these bounds and $M_0\le M$ in \eqref{is:hull:sharp}
proves \eqref{is:hull:capacity}. Replacing $A(s),v(s)$ by $P,(V-Ps)_+$ in
the last step makes the inequality strict for balls. In
\eqref{is:hull:sharp} both integrals are exact
for balls, as is seen by radial integration.
\end{proof}

For such a domain with $|E|=V_0$ we derive two supporting planes for $q_1$.
With $H_0$ and $M_0$ on the enclosing region $\Omega_0$ of
Lemma~\ref{is:hull:lemma}, put
\[
 m=\frac{M_0}{8\pi},\qquad e_2=\frac1{16\pi}\int_{\partial\Omega_0} H_0^2\,dS .
\]
The inner normal estimate of that lemma gives
$A(s)/(4\pi)\le B(s):=p-2ms+e_2s^2$ by dropping the positive part
in $(1-H_0s/2)_+^2$. Hence $3v(s)/(4\pi)\ge 1-3\int_0^s B(r)\,dr$.
In \eqref{is:hull:sharp} we complete the square in the interior integral.
We use the nonnegative function supported on $[0,L]$, $L=0.62308$, given on
this interval by
\[
 f(s)=0.9037(1-z)^3+3(0.62162)z(1-z)^2+3(0.5309)z^2(1-z),
 \qquad z=s/L .
\]
This gives
\[
 q_1\ge\frac56\left[I(p,m)+\int_0^L
 \left(2f(s)\left(1-3\int_0^s B(r)\,dr\right)-f(s)^2 B(s)\right)\,ds\right],
\]
where $I(p,m)=\int_0^\infty(p+2ms+s^2)^{-1}\,ds$.

We use the tangent plane to the graph of $I$ at $(p_0,m_0)=(1.12,1.211)$.
With $z=1-p_0/m_0^2$ the substitution $t=m_0/(m_0+s)$
and differentiation give
\[
 I=\frac1{m_0}\sum_{j\ge0}\frac{z^j}{2j+1},\qquad
 -I_m=\frac{m_0 I-1}{m_0^2-p_0},\qquad
 -I_p=\frac{I+m_0I_m}{2p_0}.
\]
In both estimates below put
$A_j=\int_0^L s^j(f^2+6sf/(j+1))\,ds$.
The coefficients of $(1,p,m,e_2)$ are therefore
\[
 \frac56\left(I-p_0I_p-m_0I_m+2\int_0^L f,\quad
 I_p-A_0,\quad I_m+2A_1,\quad -A_2\right).
\]
The dependence on $I$ is affine. After eleven terms the remainder lies in $[0,z^{11}/(23m_0(1-z))]$.
At both endpoints, integrating the polynomials term by term
gives
\[
 q_1\ge 1.795568-0.746827p-0.04121m-0.024052e_2 .
\]
Since $H_0$ vanishes away from contact and equals $H$ almost
everywhere on contact, we conclude that
\begin{equation}\label{is:ang:low}
 q_1+\frac1{4\pi}\int_{\partial E}\Phi(H)\,dS
 \ge 1.795568-0.746827p,
 \qquad \Phi(h)=0.020605h_++0.006013h_+^2 .
\end{equation}

Using $(p_0,m_0)=(1.045,1.09)$ and
$f(s)=1.02(1-s/0.64)_+$ in the same argument gives
\begin{equation}\label{is:kappa:low}
 q_1+\frac1{4\pi}\int_{\partial E}\Phi(H)\,dS
 \ge 1.877977-0.783188p,
 \qquad \Phi(h)=0.040852h_++0.00545925h_+^2 .
\end{equation}

For the screened interaction return to an arbitrary bounded
connected $C^2$ domain $E$ of volume $v=nV_0>0$ and write
\[
 u=P(E)/v,\qquad
 d_\kappa=\frac1{2v}\iint_{E\times E}
      \frac{e^{-\kappa|x-y|}}{|x-y|}\,dx\,dy .
\]
The finite-volume correction comes from the Gauss curvature
of enclosing surfaces. This correction decreases if we can exclude bounded
complementary components on an initial time interval.

\begin{lemma}\label{mid:screenlemma}
Let $\kappa,\tau>0$. Allow a delay $b_0=0$ without further
conditions. A finite delay $b_0>0$ is admissible if, for some
$m\ge0$,
\begin{equation}\label{mid:time}
 \frac1v\int_{\partial E}H_+\,dS\le m u,\qquad
 \tau b_0\le1,\qquad
 \tau^2\big[nu(1+mb_0)+3b_0^2\big]<54 .
\end{equation}
The choice $b_0=\infty$ is admissible when $E$ lies in a ball
of radius $R_0$ with $\tau R_0<3$.

Take a finite sum $f(t)=\sum_i c_i e^{-z_i t}$ with
$c_i\ge0$, $z_i>0$. For each pair of indices let
$Z=z_i+z_j>\tau$, $\gamma=2\tau^2/9$, $d_{ij}=\gamma/(Z^2-\gamma)$,
and take
\[
 (x,\mu_{ij},\rho,\sigma_0)=
 \begin{cases}
 (0,(z_i z_j+\kappa^2)/(Z^2-\gamma),0,0)& b_0=0,\\
 (Zb_0,(z_i z_j+\kappa^2)/Z^2,d_{ij} e^{-Zb_0},d_{ij} e^{-Z/\tau})
                      &0<b_0<\infty,\\
 (0,(z_i z_j+\kappa^2)/Z^2,0,0)&b_0=\infty.
 \end{cases}
\]
Assume for all pairs
\begin{equation}\label{mid:rate}
 \tau(Z-\tau-\tau\sigma_0)\mu_{ij}\ge\kappa^2 .
\end{equation}
With the corresponding parameters in each summand put
\begin{equation}\label{mid:lmt}
 (L,M,T)=\sum_{i,j}c_i c_j\mu_{ij}
 \left(Z(1+\rho),\,1+\rho(1+x),\,
             \frac6Z\big[1+\rho(1+x+x^2/2)\big]\right).
\end{equation}
At $b_0=0$ one may equally use the middle formula evaluated
at zero, with its stronger rate condition.

Let $g$ be nondecreasing and absolutely continuous with
$g(0)=0$, $g'\in L^2$ supported in $[0,b]$. Write
\begin{align*}
 G&=g(b),\qquad D=\kappa^2(f(0)+G)^2,\\
 w(t)&=g'(t)^2+2(1-\kappa^2(f(0)+G))(G-g(t))
                      +\kappa^2(G-g(t))^2,\\
 \psi(h)&=L+Mh+\int_0^b w(t)(1-ht/2)_+^2\,dt .
\end{align*}
Suppose $w\ge0$. If $B_*\ge\max\{\psi(-\tau),D/\tau\}$, put
$\Psi(h)=\max\{B_*,\psi(\max\{h,-\tau\})\}$.
Then
\begin{equation}\label{mid:screen}
 d_\kappa+\frac{2\pi}v\int_{\partial E}\Psi(H)\,dS
      \ge 2\pi\left[2(f(0)+G)-D-\frac Tn\right].
\end{equation}
In particular, expand the untruncated square by setting
\begin{align*}
 K&=2\pi\big(2(f(0)+G)-D-T/n\big),\qquad B_0=(\eta\tau^2-C\tau)_+,\\
 (\ell,C,\eta)&=2\pi\left[(L,M,0)+\int_0^b(1,-t,t^2/4)w(t)\,dt\right].
\end{align*}
If $\ell+B_0\ge2\pi D/\tau$, then
\begin{equation}\label{mid:quadratic}
 d_\kappa+\frac1v\int_{\partial E}
      \max\{B_0, C H_++\eta H_+^2\}\,dS\ge K-\ell u .
\end{equation}
\end{lemma}

\begin{proof}
Let $\Omega_t$ be the largest enclosure of $E+B_t$ minimizing
$P+\tau|\cdot|$, with obstacle $E$ at zero. In the notation
of the enclosure argument in Lemma~\ref{scr:hull}, normalized
here by $v$, write
\[
 A_t=P(\Omega_t)/v,\quad U_t=|\Omega_t|/v,\quad
 \mathcal P(t)=A_t+\tau U_t,\qquad
 h_0=v^{-1}\int_{\partial\Omega_0}H_0\,dS.
\]
The nonnegative $1$-Lipschitz function $\xi$ of that proof
vanishes on $\Omega_0$ and has $\{\xi<t\}=\Omega_t$ up to
null sets for almost every $t>0$. The maximal enclosures are
right-continuous in measure. By lower semicontinuity and the continuity of
$\mathcal P$, the decreasing limit from later times is itself a minimizer.
Maximality therefore gives equality.
Thus coarea yields $dU=A_t\,dt+d\delta$ on $(0,\infty)$
with a nonnegative measure $d\delta$. Also
$A_0+\tau U_0\le u+\tau$ and $U_0\ge1$.
On the free part $H_0=-\tau$, and on the contact set the
curvatures agree almost everywhere. Hence $h_0\le m u$
under \eqref{mid:time}.

By the filling comparison in Lemma~\ref{scr:hull} each bounded
complementary component has volume at least $36\pi/\tau^3$ and area at
least $36\pi/\tau^2$.
If such a component exists, the outer boundary has area at least
$36\pi/\tau^2$ as well, by filling all components and applying
isoperimetry. Thus $A_t\ge54/(n\tau^2)$ in this case.
The parallel comparison and the Gauss--Bonnet count in
Lemma~\ref{scr:hull} therefore give
\begin{equation}\label{mid:second}
 \mathcal P''-\tau\mathcal P'+\tau^2 A_t
 \le 6/n+\gamma A_t\mathbf1_{\{A_t\ge54/(n\tau^2)\}},\qquad
 \mathcal P'(0+)\le h_0+\tau A_0 .
\end{equation}
The almost everywhere bound by twice the total Gauss curvature divided by
$v$ holds distributionally because
$\mathcal P(t)+6t/(n\tau)$ is concave in $e^{\tau t}$.

Integrate twice and substitute $U_t=U_0+\int_0^t A_r\,dr+
\delta((0,t])$. This gives
\begin{align}
 A_t&\le A_0+h_0t+3t^2/n
 +\gamma\int_0^t(t-r)A_r\mathbf1_{\{A_r\ge54/(n\tau^2)\}}\,dr
 \notag\\
 &\qquad-\tau\int_{(0,t]}(1-\tau(t-r))\,d\delta(r).
 \label{mid:volterra}
\end{align}
For $0<b_0<\infty$ the last term is nonpositive on $[0,b_0]$.
The first line is continuous and cannot reach $54/(n\tau^2)$
there. Up to the first such time the integral in that line would vanish,
and the other terms would give a strictly smaller value by
\eqref{mid:time}.

For $b_0=\infty$ translate so that $E\subset B_{R_0}$. Fix a
half-space $U$ containing this ball. Polarization toward $U$
places the union of a set
and its reflection on $U$ and their intersection on the other side.
It preserves volume and does not increase perimeter. The estimate
off the plane follows from perimeter submodularity, and on the
plane the absolute difference of the two traces is unchanged by
sorting them. The obstacle is invariant under polarization since it is a
union of balls centered in $E$ when $t>0$ and lies in $U$ at $t=0$. The
polarized set is therefore a minimizer and coincides with
$\Omega_t$ up to a null set by maximality and equality of volumes.
Consequently reflection in $\partial U$ sends
$\overline{\Omega_t}\setminus\overline U$ into
$\overline{\Omega_t}$, as one sees first on small balls about interior
points and then by taking closures. If $|x|>R_0$ and
$x\notin\overline{\Omega_t}$, the entire ray $\{r x:r\ge1\}$
avoids $\overline{\Omega_t}$, by reflecting $rx$ into $x$
across their perpendicular bisector for $r>1$. A bounded
complementary component would thus lie in $\overline B_{R_0}$,
contrary to its volume lower bound. In all three cases, the
indicator in \eqref{mid:second} and \eqref{mid:volterra}
may therefore be replaced by the indicator of $[b_0,\infty)$,
understood to vanish identically if $b_0=\infty$.

Put $X=\int_0^\infty e^{-Zt}A_t\,dt$,
$X_b=\int_{b_0}^\infty e^{-Zt}A_t\,dt$ and
$\Delta=\int_{(0,\infty)} e^{-Zt}\,d\delta(t)$.
We integrate \eqref{mid:second} with the new indicator against $e^{-Zt}$.
The growth bound of Lemma~\ref{scr:hull}
allows smooth cutoffs tending to one. We obtain
\begin{equation}\label{mid:laplace}
 Z^2X+\tau(Z-\tau)\Delta\le ZA_0+h_0+6/(nZ)+\gamma X_b .
\end{equation}
For $b_0=0$ we have $X_b=X$ and for $b_0=\infty$ we have
$X_b=0$. For any finite $b_0\ge0$, integrate \eqref{mid:volterra}
from $b_0$ to infinity with the same weight to obtain
\[
 (Z^2-\gamma)X_b
 \le e^{-x}\left(ZA_0+(1+x)h_0+
            \frac6{nZ}(1+x+x^2/2)\right)
    +\tau^2e^{-Z/\tau}\Delta .
\]
For the last term we used
$\int_0^\infty e^{-Zt}\tau(\tau t-1)_+\,dt
       =\tau^2 e^{-Z/\tau}/Z^2$.
Coarea, $|\nabla\xi|\le1$ and layer integration bound the
contribution of a pair to
$v^{-1}\int_{\R^3}(|\nabla f(\xi)|^2+\kappa^2 f(\xi)^2)$,
before multiplication by $c_i c_j$, by
$(z_i z_j+\kappa^2)X+\kappa^2(U_0+\Delta)$.
By \eqref{mid:rate} and \eqref{mid:laplace} the $\Delta$ term
is absorbed. Summation gives the upper bound
\begin{equation}\label{mid:exterior}
 L A_0+M h_0+\kappa^2 f(0)^2 U_0+T/n .
\end{equation}

Write $d=\operatorname{dist}(\cdot,\Omega_0^c)$ and
$F=f(\xi)+g(d)$. Completing the square with the potential
of $\mathbf1_E$ for the fundamental solution
$e^{-\kappa r}/(4\pi r)$ of $-\Delta+\kappa^2$ gives
\[
 \frac{vd_\kappa}{2\pi}\ge 2\int_E F
           -\int_{\R^3}(|\nabla F|^2+\kappa^2 F^2).
\]
On $\Omega_0$ the exterior test is constant, and
$\int_E g(d)\ge vG-\int_{\Omega_0}(G-g(d))$.
The resulting interior cost has density
$2(G-g(d))+g'(d)^2+\kappa^2(f(0)+g(d))^2=D+w(d)$.
Integrate along inward normals up to the cut point. The
Jacobian is at most $(1-H_0 t/2)_+^2$, by the arithmetic
mean inequality for the two nonnegative principal factors.
This also justifies $g(d)\in H^1$ by approximation, since
the bound is uniform on $[0,b]$. Using $w\ge0$ and
\eqref{mid:exterior} yields
\[
 \frac{d_\kappa}{2\pi}\ge2(f(0)+G)-D U_0-T/n
                 -\frac1v\int_{\partial\Omega_0}\psi(H_0)\,dS .
\]
The integrand $(\psi(H_0)-B_*)_+$ vanishes off the contact set. Its
integral is thus bounded by the integral of $\Psi(H)-B_*$ over
$\partial E$. We also have $B_*A_0+D U_0\le B_*u+D$ since
$B_*\ge D/\tau$. This proves \eqref{mid:screen}.
Finally $2\pi\psi(h)\le\ell+Ch+\eta h^2$. With
$2\pi B_*=\ell+B_0$ the right side on $[-\tau,0]$ is at
most $2\pi B_*$. This proves \eqref{mid:quadratic}.
\end{proof}

For the applications, let $0<a<2$, $s=3-a$, and suppose $E$
minimizes $\mathcal F=P+\alpha D_s$ at $v=n V_0$. Write
\begin{equation}\label{mid:units}
 S=\mathcal F(E)/v,\qquad
 \varphi=\alpha|\cdot|^{-s}*\mathbf1_E,\qquad
 H+\varphi=\lambda=\frac{(3+a)S-(1+a)u}{3}
 \quad\text{on }\partial E .
\end{equation}
Here we use $\alpha$ from \eqref{main:dimension}.
Integrating \eqref{rd:pre:over} up to $4/u$ gives
\begin{equation}\label{mid:strip}
 S\ge u+\frac{3+a}a(2/u)^a .
\end{equation}
This holds for every set of positive finite volume and finite
perimeter. We record a consequence used on both sides of $a=1$.
For $u\ge4.5$ the right side increases in $u$. At $4.5$ its excess
over $3+3/a$ is
\[
 1.5-3/a+(1+3/a)e^{-a\log(9/4)} .
\]
This increases in $a$, since $e^x>1+x+x^2/(3\log(9/4))$ for
$x>0$. Its limit at zero is $2.5-3\log(9/4)>0.06$, and its
value at one exceeds $0.27$. For $a<1$ we also have
\begin{equation}\label{mid:modulus}
 |\varphi(x)-\varphi(y)|\le
 \frac{4\pi\alpha}{a(1-a)}(|x-y|/2)^a .
\end{equation}
To see this, we integrate the positive part of the difference of the
kernels over all space. Translating along the line of centers reduces
the integral to that of $\alpha|z|^{-s}$ on a slab of width
$|x-y|$ centered at zero.

For $R>0$ the screened test uses
$A=\tfrac12((2-a)/(\mathrm e\kappa))^{2-a}$ and
\[
 F(r)=\int_{\min\{r,R\}}^R
 \left(A t^{a-1}-\tfrac12 t e^{-\kappa t}\right)dt,\qquad
 Z(x)=\int_E\frac{x-y}{|x-y|^3}F(|x-y|)\,dy .
\]
The integrand defining $F$ is nonnegative, as follows by maximizing
$t^{2-a}e^{-\kappa t}$. The distributional divergence of the
vector kernel is $4\pi F(0)\delta_0+F'(r)/r^2$.
Thus by mollification
\begin{equation}\label{mid:bulk}
 \frac1v\int_{\partial E} Z\cdot\nu\,dS
 \ge4\pi F(0)-2A(S-u)/\alpha+d_\kappa .
\end{equation}
For the direct test set $A=1$ and omit both the exponential
term in $F$ and $d_\kappa$ in \eqref{mid:bulk}.
In either case the kernel is integrable, so $Z$ is continuous. The
regular part of the divergence is also integrable, and the
point mass gives $4\pi F(0)\mathbf1_E$ after convolution.

In polar coordinates centered at $x\in\partial E$, write
$z=\omega\cdot\nu(x)$ and $\chi=\mathbf1_E(x-r\omega)$.
Then $Z\cdot\nu=\int Fz\chi\,dr\,d\omega$. For $q\ge0$,
using \eqref{mid:units} and integrating the positive part over
the sphere gives
\begin{equation}\label{mid:polar}
 \begin{aligned}
 Z\cdot\nu+qH&\le q\lambda+J(q),\qquad
 J(q)=\pi\int_0^R Q(F(r),q\alpha r^{a-1})\,dr,\\
 Q(f,p)&=2\int_{-1}^1(fz-p)_+\,dz=(f-p)_+^2/f
 \quad(f>0),\qquad Q(0,p)=0 .
 \end{aligned}
\end{equation}
A refinement used later starts from the surface identity
\begin{equation}\label{mid:surface}
 \int_{\partial E}\int_0^\infty\int_{\mathbb S^2}
 \big[L/r-L'+HLz+(L'-3L/r)z^2\big]\chi\,d\omega\,dr\,dS=0
\end{equation}
for compactly supported Lipschitz $L$ with $L(0)=0$.
Apply the first variation of area on $\partial E$ to
$(x-y)|x-y|^{-3}L(|x-y|)$ and integrate over $y\in E$.
A smooth cutoff at $|x-y|=\epsilon$ may be removed by dominated
convergence, since the derivative is $O(r^{-2})$ uniformly.

The quadratic in \eqref{mid:surface} suggests pairing the two
latitudes $z$ and $-z$. This separates the contribution of a
hemisphere from the gain obtained by changing the occupied directions.

\begin{lemma}\label{mid:paired}
Put
\[
 \mathcal Q(X,Y,Z)=2\int_{-1}^1(X+Yz+Zz^2)_+\,dz,\qquad
 \mathcal R=\mathcal Q-2X-Y-\tfrac23 Z .
\]
Then $Q(f,p)=\mathcal Q(-p,f,0)$ for $p,f\ge0$, and
\begin{equation}\label{mid:latitudes}
 \mathcal R(X,Y,Z)
 =2\int_0^1\big(\max\{|X+Zz^2|,|Y|z\}-Yz\big)\,dz .
\end{equation}
In particular $\mathcal R$ is nonnegative, convex and
nonincreasing in $Y$, with coordinate Lipschitz constants
$2,2,2/3$. The constant for $\mathcal Q$ in $Y$ is one.
If $Y-|Z|\ge L>0$ and $|X|\le U$, then
\[
 \mathcal R\le X^2/L .
\]
On this region one may use the smaller coordinate bounds
$2d,d^2,2d^3/3$ for $\mathcal R$, where $d=\min(1,U/L)$.
\end{lemma}
\begin{proof}
Use $2t_+=t+|t|$ and $|t+v|+|t-v|=2\max(|t|,|v|)$.
This gives \eqref{mid:latitudes} and the global bounds by
integration. In the indicated region the integrand, apart from the factor
two, is $(|X+Zz^2|-Yz)_+\le(|X|-Lz)_+$.
Integrating the majorant on the positive half-line gives
$X^2/L$. For two triples in the region both integrands vanish beyond $d$,
so integrating $2,2z,2z^2$ only up to $d$ proves
the last assertion.
\end{proof}

In \eqref{mid:quadratic} we shall use
\begin{equation}\label{mid:profile}
 g(t)=\int_0^t(1-r/b)_+(c+e r/b)\,dr,\qquad
 G=b(c/2+e/6),\qquad b,c>0,\quad e\ge0 .
\end{equation}
All choices below have $\kappa^2(f(0)+G)<1$ and $\ell>2\pi D/\tau$.
Suppose $H\le j_*/10$, $\eta>0$, $\tau>0.05$. Use the pairs
\begin{equation}\label{mid:pairs}
 (q,d_0)=(0,B_0),\qquad
 (q,d_0)=(C+2\eta y,-\eta y^2),\quad
 y=i/10,\quad 0\le i\le j_*,\quad q\ge0 .
\end{equation}
Where the quadratic exceeds $B_0$ choose $y$ nearest to $H$.
Then $q\ge0$, since if $C<0$ this branch requires
$H>\tau-C/\eta$. Elsewhere use the first pair.
In either case the maximum in \eqref{mid:quadratic} is bounded
above by $qH+d_0+\eta/400$.

Let $S_0\ge S$. Combining \eqref{mid:quadratic},
\eqref{mid:bulk} and \eqref{mid:polar} shows that at least one
pair must satisfy
\begin{equation}\label{mid:sign}
 0\le B+u(X-uY)+u\eta/400 ,
\end{equation}
where
\begin{align*}
 B&=2A S_0/\alpha-4\pi F(0)-K,\qquad Y=q(1+a)/3,\\
 X&=J(q)+\ell-2A/\alpha+d_0+q(3+a)S_0/3 .
\end{align*}
Indeed one bounds the boundary integrand pointwise by the
largest of the scalar expressions indexed by the pairs.
For a cutoff $U>0$ the applicable expression
\begin{equation}\label{mid:check}
 \mathcal L=\max_{0\le t\le U}\{B+t(X-tY)\}\quad(u\le U),
 \qquad
 \mathcal H=\max(B,0)+U(X-UY)\quad(u\ge U)
\end{equation}
is therefore at least $-U\eta/400$ for one pair. For the
second bound multiply \eqref{mid:sign} by $U/u$ and use
$Y\ge0$. If a shorter interval for $u$ is known, one can
instead maximize the quadratic directly on that interval.

\subsection{Perimeter bounds for \texorpdfstring{$1.05\le s\le2.70$}{1.05 to 2.70}}

\begin{numericallemma}\label{early:volume}
For $1.05\le s\le2$ and $n\ge2.65$ the infimum is not attained.
\end{numericallemma}
\begin{proof}
Use the screened test with $1\le a\le1.95$,
$U=2.96$ and zero delay $b_0=0$. We take $S_0=3+3/a+0.012$. To see
this, for $2.65\le n\le3$ compare
with three equal balls and for $n\ge3$ choose the number $j$
of equal balls nearest to $n$ in logarithmic distance.
Then $|z|=|\log(j/n)|/3<0.048$, whence
\[
 S\le3e^z+(3/a)e^{-az}
 \le 3+3/a+\tfrac32(1+a)z^2e^{2|z|}< S_0 .
\]
In particular $H\le (3+a)S_0/3<9$.
The time and screening conditions, the radial comparison
and \eqref{mid:sign}--\eqref{mid:check} apply with
$(\tau,z_1,z_2,z_3)=\kappa(1.15,1.915,4.5,10.5)$,
taking $n=2.65$ in the negative contribution $-T/n$ to $K$.
Use \eqref{mid:profile} and \eqref{mid:pairs} with $j_*=90$.

We divide $[1,1.95]$ into $760$ intervals of length $1/800$. For each
interval $I$ and each choice of $\mathcal L$ or
$\mathcal H$, use the same eight parameters at the two endpoints,
\[
 \xi=(\kappa,R,c,b,e,c_1,c_2,c_3)\in
       [0,3]^8\cap10^{-4}\mathbb Z^8 .
\]
Retain the conditions of Lemma~\ref{mid:screenlemma} and
\eqref{mid:profile} with the three rates specified above. Impose also
\[
 \begin{gathered}
 0.075\le\kappa\le0.60,\quad 1<R\le2.7,\quad A\le1,\quad
 \kappa^2(f(0)+G)<1,\quad \ell>2\pi D/\tau,\\
 0<\eta<0.018,\qquad C>\eta\tau,\qquad
 0\le q<0.45\quad\text{for all pairs in \eqref{mid:pairs}} .
 \end{gathered}
\]
We impose the admissibility conditions at both endpoints.
In particular $B_0=0$. Denote by a superscript $T$ the
replacement of $J$ by its trapezoidal sum at
$r_j=R(64/65)^j$, $0\le j\le1500$, omitting $[0,r_{1500}]$.
The required numerical inequality is
\begin{equation}\label{early:finite}
 \max_{I}\ \max_{\mathcal A\in\{\mathcal L,\mathcal H\}}
 \ \min_{\xi}\ \max_{a\in\partial I}
 \ \max_{(q,d_0)\ {\rm in}\ \eqref{mid:pairs}}\mathcal A^T
 <-0.016 .
\end{equation}
Here and below an empty minimum has value $+\infty$.

At each endpoint we have
\[
 F(r)=\frac{A}{a}(R^a-r^a)-
 \frac{(1+\kappa r)e^{-\kappa r}-(1+\kappa R)e^{-\kappa R}}{2\kappa^2}.
\]
We order the nodes by $F(r_j)/(\alpha r_j^{a-1})$. For each $q$, only nodes
with ratio greater than $q$ contribute to the sum. At these nodes
the summand before multiplication by the quadrature weight is
$\pi(F-2q\alpha r_j^{a-1}+q^2\alpha^2r_j^{2a-2}/F)$.
Only three partial sums are needed for all the pairs. For
$\mathcal L$ evaluate at $0,U$ and at $X/(2Y)$ if $Y>0$
and the vertex lies in the interval. To bound the minimum from above, it
suffices to find one admissible $\xi$ giving the strict inequality. The
same choice suffices on successive intervals as long as the inequality
holds.
For example, for $\mathcal H$ throughout the mesh on $[1,1.27]$,
the choice
\[
 10^4\xi=(3286,20813,3279,6215,1896,1718,382,470)
\]
gives an upper bound $-0.01612$. The chosen $\xi$ need not minimize the
expression. For bounds on the elementary functions one may use the
exponential series through degree $25$ after
repeated halving of the argument into $[-1,1]$, with remainder bounded by $3/26!$.
For logarithms we reduce the argument by powers of two to $1\le x\le2$.
For $z=(x-1)/(x+1)$ the series for $2\operatorname{arctanh} z$
through degree $59$ has error at most $2z^{61}/(61(1-z^2))$.

To estimate the radial error, put $p_r=q\alpha r^{a-1}$, which is concave
in $r$. On $[d,65d/64]$ we have
\[
 F''(r)\ge-A(a-1)r^{a-2}-1/(2\mathrm e^2)\ge-1.07-1/d .
\]
The angular integrand $Q(F,p_r)$ is jointly convex, increasing
and $1$-Lipschitz in its first argument, decreasing and
$2$-Lipschitz in its second. On each such cell replace the arguments by their linear interpolants.
The resulting error in the integral over the cell is at most
$(1.07+1/d)(d/64)^3/12$ by the one-sided second derivative bound.
The trapezoidal rule bounds the interpolated cost from above.
Since $r/d\le65/64$, the total interpolation error in $r$ is at most
\[
 \frac{3\pi}{12\cdot64^2}\int_0^{2.7}
 (1.07r^2+1.016r)\,dr<0.0021 .
\]
The contribution from the omitted interval is less than $10^{-6}$ since
$r_{1500}<10^{-9}$ and $F\le R^a/a<7.3$.

For the error in $a$ use $0.55<\alpha<0.70$,
$|(\log\alpha)'|<0.2$, $-(\log\alpha)''<0.32$,
$|(\log A)'|<2.6$ and $(\log A)''=1/(2-a)\le20$.
These estimates follow by substitution and the log concavity of $\alpha$
(the tangent at $a=1$ suffices for the upper bound).
Log convexity gives $A\le1$ between the knots. Thus
$(A/\alpha)''<55$ and
\begin{align*}
 \partial_a^2 F(0)&\le 7.3\big((2.6+1)^2+20+1\big)<250 ,\\
 \int_0^R\sup_{1\le a\le1.95}(\partial_a^2 p_r)_+\,dr&\le
 0.45\cdot0.7\int_0^{2.7}\max(1,r)(|\log r|+0.2)^2\,dr<3 .
\end{align*}
For each fixed $r$, $F(r)$ is convex in $a$ by its integral
formula. Also $AS_0/\alpha$ and $(3+a)S_0$ are convex by
log convexity of the factors in the first product and direct
differentiation in the second. Thus the only chord errors in the
quadratics come from $-4\pi F(0)$, $-2tA/\alpha$ and $tJ(q)$
for a perimeter variable $t\le3$. For $J$ we use joint convexity as above
and allow twice the possible excess of the linear interpolant of $p_r$ over
$p_r$. These bounds pass to maxima,
including the positive part of $B$.
The resulting interpolation error in \eqref{mid:check} is therefore at most
$(4\pi\cdot250+6\cdot55+6\pi\cdot3)/(8\cdot800^2)<0.0007$.
Including $U\eta/400$, all errors sum to less than $0.003$.
This contradicts \eqref{mid:sign}.
\end{proof}

\begin{numericallemma}\label{early:middle}
Let $1.05\le s\le2$ and $t\ge t_s$. Every minimizer
satisfies $p<\sigma$.
\end{numericallemma}
\begin{proof}
In the units of \eqref{main:dimension} and \eqref{mid:units},
\eqref{main:nstar} gives $n\ge n_*>1.4$.
By Lemma~\ref{early:volume} we need only consider $n\le2.65$.

Suppose $p\ge\sigma$. Partition the range of $n$ at the points
\[
 100(n_i)_{i=0}^8=(140,145,155,165,180,200,220,240,265).
\]
On $[N,M]=[n_i,n_{i+1}]$, $0\le i\le7$, set
\[
 \begin{aligned}
 100(U_i)_{i=0}^7&=(333,326,319,310,300,290,282,273),\\
 1000(\epsilon_i)_{i=0}^7&=(66,53,33,19,6,23,23,23).
 \end{aligned}
\]
Then $u\ge3(2/M)^{1/3}\ge U_i$ and $S\le S_0=3+3/a+\epsilon_i$.
For the second inequality, when $M\le2$ we compare with two balls. Taylor's
theorem bounds the excess by
$\tfrac32 z^2(e^z+1.95)$ with $z=\log(2/N)/3$.
For $N\ge2$ we choose the nearer of two and three in logarithmic distance
and bound the excess by
$\tfrac32 z^2(e^z+1.95e^{1.95z})$ with $z=\log(3/2)/6$.

As $\epsilon_i\le0.066<0.27$ and $a\ge1$, the estimate
following \eqref{mid:strip} gives $u<4.5$.
In particular
\[
 H\le\lambda\le((3+a)S_0-(1+a)u)/3<6.5
\]
by the endpoint bounds on $(3+a)S_0$ and $u\ge2.73$.

Use the same screened comparison with delay $b_0=1$,
$(\tau,z_1,z_2,z_3)=\kappa(1.25,1.875,4.5,10.5)$
and $0.075\le\kappa\le0.60$. In the initial interval use
$h_0\le6.5u$ by contact. The delay is admissible because
$\tau<1$ and
\[
 (4.5(1+6.5)\cdot 2.65+3)\,(0.75)^2<54 .
\]
Use $n=N$ in the contribution $-T/n$ to $K$.
In place of \eqref{mid:check}, maximize
$B+t(X-tY)$ on $U_i\le t\le4.5$ by evaluating it at the endpoints and at
the vertex if it lies in the interior. All other trial restrictions and
curvature tests are as in Lemma~\ref{early:volume}.

Let $\mathcal A_i$ be this quadratic maximum with the
above choices of $N,S_0$ and delay. Use the same intervals $I$
as in \eqref{early:finite}, now with $\xi\in[0,3]^8\cap
10^{-5}\mathbb Z^8$. Numerically, summing as in \eqref{early:finite},
\[
 \max_{0\le i\le7}\ \max_I\ \min_\xi\ \max_{a\in\partial I}
 \ \max_{(q,d_0)\ {\rm in}\ \eqref{mid:pairs}}\mathcal A_i^T
 <-0.013 .
\]
For instance, for $i=1$ on the mesh in $[1.17,1.31]$ take
\[
 10^5\xi=(31583,212770,29299,55757,21194,13414,4973,4333).
\]
The upper bound for this choice is $-0.01316$.
We use the estimates for the radial error, interpolation in $a$ and
curvature discretization from the proof of Lemma~\ref{early:volume}. Each
error increases by at most a factor of $4.5/3$ when the bound $3$ for the
quadratic variable is replaced by $4.5$.
Their sum is less than $0.0045$, contradicting \eqref{mid:sign}.
\end{proof}

A Gaussian convolution controls the loss in the directional
translation inequality. To estimate its total variation by
minimality, we use levels that vary in space. The correlation
length of the random levels will be a free parameter.

\begin{lemma}\label{gauss:lemma}
Let $E\subset\mathbb R^3$ be bounded with $C^2$ boundary,
$v=|E|>0$ and $P=P(E)$. Denote by $G_t$ the Gaussian density
with mean zero and covariance $t^2\mathrm{Id}$. Put
\[
 f=G_\epsilon*\mathbf1_E,\qquad
 \zeta(\epsilon)=1-\frac1P\int|\nabla f|,\qquad
 \delta(r)=1-\frac1{\pi P}\int_{\partial E}\int_{\mathbb S^2}
   (\omega\cdot\nu(x))\mathbf1_E(x-r\omega)\,d\omega\,dS .
\]
Then $0\le\delta\le2$ and for every $\epsilon>0$,
\begin{equation}\label{gauss:line}
 \int_0^\infty e^{-r^2/(8\epsilon^2)}\delta(r)\,dr
       \le\sqrt{2\pi}\,\epsilon\zeta(\epsilon).
\end{equation}
Let $\Phi,\phi$ denote the standard normal distribution function
and density. Given $L>0$, let $X$ be a smooth centered Gaussian
field with covariance $\rho(x-y)=e^{-|x-y|^2/(2L^2)}$.
For $A=\{X<\Phi^{-1}(f)\}$ and $\eta=\epsilon/L$ we have
\begin{equation}\label{gauss:levels}
 \begin{aligned}
 \mathbb E|A|&=v,\qquad
 \operatorname{Var}|A|\le(2\pi)^{3/2}L^3\epsilon P/\sqrt\pi,\\
 P^{-1}\mathbb E P(A)
   &\le1+\eta^2-(1-1.6\eta)\zeta(\epsilon).
 \end{aligned}
\end{equation}
If $L=\sqrt{2\epsilon}$, $0<a=3-s<3$ and
$\alpha=(1+a)(3+a)/(2^{1+a}\pi)$, then
\begin{equation}\label{gauss:cost}
 \frac\alpha P\big(\mathbb E D_s(A)-D_s(E)\big)
 \le\frac{(1+a)(3+a)\Gamma(1+a/2)}{a\sqrt\pi}
                         \epsilon^{1+a/2}.
\end{equation}
\end{lemma}

\begin{proof}
For $g=\mathbf1_E$ or $g=G_b*\mathbf1_E$ define $\delta_g$
almost everywhere by
\[
 \operatorname{Av}_{\omega\in\mathbb S^2}
       \int |g(x+r\omega)-g(x)|\,dx
     =\frac P2\int_0^r(1-\delta_g(t))\,dt .
\]
The left side is Lipschitz with constant $P/2$ by the directional
translation bound and spherical averaging. Thus $0\le\delta_g\le2$.
For the indicator, differentiation of the mean overlap in the
sense of distributions gives $\delta_{\mathbf1_E}=\delta$.
The one-dimensional Gaussian of standard deviation $t$ is
a mixture of uniform laws on $[-l,l]$ with mixing density
$\sqrt{2/\pi}\,l^2t^{-3}e^{-l^2/(2t^2)}$ for $l>0$.
Differentiating these interval averages along $\omega$, using $L^1$
contraction under transverse convolution and averaging in $\omega$, we
obtain
\begin{align*}
 \frac1P\int|\nabla(G_t*g)|
 &\le\int_0^\infty\frac{le^{-l^2/(2t^2)}}{\sqrt{2\pi}\,t^3}
                   \int_0^{2l}(1-\delta_g(r))\,dr\,dl\\
 &=1-\frac1{\sqrt{2\pi}\,t}
                 \int_0^\infty e^{-r^2/(8t^2)}\delta_g(r)\,dr .
\end{align*}
In particular this proves \eqref{gauss:line}. The same translation
bound and the Gaussian semigroup identity give
\begin{equation}\label{gauss:var}
 \int f(1-f)=\frac12\int G_{\sqrt2\epsilon}(z)
                 |E\triangle(E+z)|\,dz\le\epsilon P/\sqrt\pi .
\end{equation}

Put $I(w)=\phi(\Phi^{-1}(w))$, with value zero at the endpoints.
We first show
\begin{equation}\label{gauss:bv}
 \epsilon|\nabla f|\le I(f)\le
             \epsilon G_\epsilon*|D\mathbf1_E| .
\end{equation}
For the first bound, differentiation reduces the assertion to
maximizing a linear moment of a set of given Gaussian measure.
The maximizing half-space gives $I(f)$. For the second, set
$f_t=G_{\sqrt t}*\mathbf1_E$. Since $I''=-1/I$,
\[
 (\partial_t-\tfrac12\Delta)I(f_t)=
 \frac{|\nabla f_t|^2}{2I(f_t)}
 \le\frac1{2\sqrt t}G_{\sqrt t}*|D\mathbf1_E|.
\]
Integrate against the backward heat kernel to time $\epsilon^2$.
One may first restrict time to compact subintervals of
$(0,\epsilon^2)$ and use expanding spatial cutoffs in the
distributional identity. Boundedness of $I$ controls the cutoff
terms, the upper bound has integrable heat convolution in time,
and $I(f_t)\to0$ almost everywhere at the initial time. This gives
the second bound.

In terms of independent standard normal variables $Z_\beta$, the field has
the representation
\[
 X(x)=e^{-|x|^2/(2L^2)}
  \sum_{\beta\in\mathbb N_0^3}
         Z_\beta\frac{(x/L)^\beta}{\sqrt{\beta!}} .
\]
The series and its derivatives converge locally uniformly almost
surely by summability of the expected suprema on compact sets.
At each point $L\nabla X$ is a standard normal vector independent
of $X$, as follows by differentiation of the covariance.
At each point the probability of membership in $A$ equals the value of $f$.
For the expected perimeter we have
\[
 \mathbb E P(A)=
    \int\mathbb E|\nabla f-I(f)N/L|\,dx ,
\]
where $N$ is a standard normal vector in three dimensions.
To prove this identity, condition on all coefficients except $Z_0$. Its weight
is everywhere positive, so one can solve the defining inequality
for $Z_0$ and integrate relative perimeters on bounded open cubes
by coarea with weight $\phi$. The resulting integrand, averaged
over the other coefficients, is the density of $X(x)$ at
$\Phi^{-1}(f(x))$ times the conditional expectation of
$|\nabla\Phi^{-1}(f(x))-\nabla X(x)|$ there. The identity follows by
independence and exhaustion of space by cubes.

For a unit vector $e$,
$\mathbb E|e+\eta N|\le1+\eta^2$. This follows by integrating
the heat equation to time $\eta^2$, using
$\Delta |x|=2/|x|$ in distributions and the spherical mean
$1/\max(1,r)$ of $|e+r\omega|^{-1}$.
Thus \eqref{gauss:bv} and $\mathbb E|N|<1.6$ bound the
perimeter integrand by
$(1+\eta^2)|\nabla f|+1.6\eta(G_\epsilon*|D\mathbf1_E|-|\nabla f|)$.
Integration proves the claimed estimate.

For the variance, expand the centered threshold indicators
in orthonormal Hermite polynomials with coefficients $c_j(x)$,
$j\ge1$. The covariance is
$\sum_{j\ge1} c_j(x)c_j(y)\rho(x-y)^j$. Indeed the mixed moment
of degrees $i,j$ is $\mathbf1_{i=j}\rho^j$ by the exponential
generating function, and completeness follows by analyticity of
the Laplace transform against Gaussian measure.
Cauchy--Schwarz bounds the covariance by $\rho$ times the
arithmetic mean of the two variances. Integration and \eqref{gauss:var}
give \eqref{gauss:levels}. Likewise
\[
 \mathbb E D_s(A)\le D_s(f)
       +\tfrac12\int f(1-f)\,dx
                         \int |z|^{-s}\rho(z)\,dz .
\]
Here $D_s(f)$ denotes the interaction energy with density $f$ in both
variables and is at most $D_s(E)$. Indeed $|z|^{-s}$ is a positive mixture
of
Gaussian kernels, and their quadratic forms decrease under
Gaussian convolution by the semigroup property. With
$L=\sqrt{2\epsilon}$ the radial integral is
$2\pi(4\epsilon)^{a/2}\Gamma(a/2)$. This gives
\eqref{gauss:cost}.
\end{proof}

The same line estimate controls every singular Gaussian weight
needed below. If $\zeta(t)\le C t^b$ for $0<t\le\ell/\sqrt8$,
$b>0$ and $0\le \nu<1+b$, then
\begin{equation}\label{gauss:moment}
 \int_0^\infty r^{-\nu}e^{-(r/\ell)^2}\delta(r)\,dr
 \le\frac{C\sqrt{2\pi}\,\ell^{1+b-\nu}}{8^{(1+b)/2}}
 \frac{\Gamma((1+b-\nu)/2)}{\Gamma((1+b)/2)} .
\end{equation}
For $\nu=0$ this is \eqref{gauss:line}. For $\nu>0$ integrate
that estimate at $t=[8(z+\ell^{-2})]^{-1/2}$ against
$z^{\nu/2-1}\,dz/\Gamma(\nu/2)$. Tonelli's theorem gives the
left side and the substitution $y=\ell^2z$ gives the beta
integral on the right.

The dependence on volume in the remaining tests can be
removed before quadrature. Write
\[
 B_a(z)=z+3\int_0^{\log(3/z)}e^{at}\,dt .
\]
For $a>0$, $3/a+B_a(z)$ is the energy per unit volume of
a ball of radius $3/z$. The integral also defines $B_0$.

\begin{lemma}\label{mid:edge}
Let $0\le a\le1$, $1\le k\le1.15$, $0.99\le L\le1$ and
$2.802\le kw\le3.38$. For $c>0$ and $q\in\mathbb R$ the function
\[
 \left(c+\tfrac{3+a}3 qLw\right) B_a(kw)
             -\tfrac{1+a}3 qL^2w^2
\]
is strictly convex wherever the coefficient of $B_a$ is positive.
\end{lemma}
\begin{proof}
For $b(w)=B_a(kw)$ and $r=(3/(kw))^{1+a}$,
$b'=k(1-r)$ and $wb''=k(1+a)r$.
If $q\le0$, use $b'<0.25<(1+a)L/(3+a)$ in the product rule.
Indeed $1.15[1-(3/3.38)^2]<0.25$.
For $q\ge0$ the second derivative is
\[
 cb''+\tfrac{qL}3
 \big[(3+a)k(2-(1-a)r)-2(1+a)L\big].
\]
Since $r\le(3/2.802)^2<1.15$, the bracket is at least
$(3+a)(0.85+1.15a)-2(1+a)>0$.
\end{proof}

\begin{numericallemma}\label{mid:perimeter}
Let $2\le s\le2.70$. There is no minimizer at $n\ge3$.
Every minimizer with $t\ge t_s$ satisfies $p<\sigma$.
\end{numericallemma}

\begin{proof}
Here $0.30\le a\le1$. By \eqref{main:nstar},
\begin{equation*}
 t\ge t_s\quad\Longrightarrow\quad n\ge n_*\ge\sqrt2.
\end{equation*}
It suffices to exclude two alternatives,
\[
 \sqrt2\le n\le3,\quad p\ge\sigma,
 \qquad\text{or}\qquad n\ge3 .
\]
Use \eqref{mid:units} with $u=3p/n^{1/3}$ and $P=P(E)$.
Comparison with $j$ equal balls gives
\begin{equation}\label{mid:balls}
 S\le 3e^y+\frac3a e^{-ay}
 \le3+\frac3a+3y^2 e^{|y|},\qquad y=\tfrac13\log(j/n).
\end{equation}
Choosing the nearest integer on a logarithmic scale gives
$|y|\le(\log2)/6$, so $S\le S_c:=3+3/a+0.045$.

For any set of positive finite volume and finite perimeter, write $U$ for
its perimeter per unit volume. The bound in
\eqref{mid:strip} is at least
\[
 3/a+1+U-(3+a)\log(U/2)>3/a+2 ,
\]
by minimizing at $U=3+a$. For $U\ge4.5$ the excess estimate
following \eqref{mid:strip} gives an energy per unit volume greater than
$S_c$, since $0.06>0.045$. In particular $u<4.5$.
Also $0.55<\alpha<0.65$ and
$0<\lambda\le(3+a)S_c/3<15$.

For a competitor $A$ of finite volume put $x=|A|/v$. We have
\begin{equation}\label{mid:volume}
 \mathcal F(A)\ge S|A|-
 v\big[(1+1.02a)(1-x)_++(2+7a/3)(x-1)_+\big].
\end{equation}
For $0<x\le1$ use dilation, which gives
$\mathcal F(A)/v\ge x^{1+a/3}S$, and $aS/3\le1+1.02a$.
The case $x=0$ is immediate. For $x\ge2$ use the lower bound
$3/a+2$ per volume and $x\le2(x-1)$.
For $1<x<2$ we may assume $U=P(A)/|A|<4.5$, since otherwise
$\mathcal F(A)\ge S_c|A|$. Rescaling $A$ to $v$ then gives
\[
 \frac{\mathcal F(A)}v-xS
 \ge xS(x^{a/3}-1)-xU(x^{(1+a)/3}-1)
 \ge (aS/3-3(1+a))(x-1) .
\]
Here $aS/3\ge1+2a/3$, proving \eqref{mid:volume}.

Use Lemma~\ref{gauss:lemma} with $L=\sqrt{2\epsilon}$,
$0<\epsilon\le0.0036$, writing $\zeta(\epsilon)$ and $\delta(r)$
as there. By \eqref{gauss:levels} the two mean deviations
$\mathbb E(\pm(|A|-v))_+$ are equal and each is bounded by
$\sqrt{2\pi}\,\epsilon^{5/4}\sqrt P$. Combining
\eqref{mid:volume}, \eqref{gauss:levels} and
\eqref{gauss:cost}, and using $P\ge4\pi n^{2/3}>15$ and
$\Gamma(1+a/2)\le1$, gives
\[
 \frac{\zeta(\epsilon)}\epsilon
 \le\frac{1/2+\frac{(1+a)(3+a)}{a\sqrt\pi}(0.0036)^{a/2}
 +(3+3.36a)\sqrt{2\pi/15}(0.0036)^{1/4}}{1-1.6\sqrt{0.0036/2}}
 <5.1 .
\]
For the last inequality, observe that the middle term in the numerator is
log convex in $a$. The other terms are affine, so the quotient is convex.
At $a=0.30,1$ it is less than $4.94,1.91$, respectively.
For $g_*>0$ put
\begin{equation*}
 N(r)=0.01g_*\,e^{-10^4r^2} r^{-1}
                  \mathbf1_{(0,0.035]}(r) .
\end{equation*}
Use \eqref{gauss:moment} with $\nu=b=1$, $C=5.1$,
$\ell=0.01$ to get
\begin{equation}\label{mid:weightcost}
 \int_0^\infty N\delta\,dr
 \le0.01g_*\,\frac{5.1\sqrt2\pi}{800}<0.000285g_* .
\end{equation}

Only for $0.30\le a\le0.40$ will we use $H>-74$.
Fix $x\in\partial E$, put $U=E\cap B_r(x)$ and
$\mu=|U|$. Applying dilation to $E\setminus U$ gives, for
almost every $0<r\le1$,
\[
 P(E;B_r(x))+\int_U\varphi-\alpha D_s(U)\le\mu'+15\mu .
\]
Indeed $\mathcal F(E\setminus U)\ge
v(1-\mu/v)^{1+a/3}S$ and $(1+a/3)S<15$.
Dropping the nonnegative interaction loss and applying
isoperimetry to $U$ gives $2h'\ge1-5h$,
$h=(\mu/V_0)^{1/3}$. Thus $h(1/2)>0.117$. Integration gives an admissible
radius $1/2<r<1$ at which $\mu'/\mu\le13$.
At this radius use $\alpha D_s(U)/\mu\le2\pi\alpha/a$ by
rearrangement and \eqref{mid:modulus}. Since $\alpha<0.58$,
\[
 \varphi(x)\le 15+13+2\pi\alpha/a+
              \frac{4\pi\alpha\,2^{-a}}{a(1-a)}<69 .
\]
The claim follows from $H=\lambda-\varphi$.

We refine \eqref{mid:polar} by using \eqref{mid:surface},
\eqref{mid:weightcost} and the exact volume. Let $L_*(r)$
be continuous, nonnegative and piecewise affine, vanishing
at zero and outside $[0,0.2]$, with $L_*/r$ nonincreasing.
With
$p_1=q\alpha r^{a-1}+\beta r^2$ write
\[
 \frac{J(q,h,\beta)}{\pi}=0.000285g_*+
 \int_0^R\left[\mathcal Q\left(
 \frac{L_*}r-L_*'-p_1,F+N+hL_*,L_*'-\frac{3L_*}r\right)-N\right]dr .
\]
Here $q,h,\beta\ge0$, $R\ge1.5$. By Lemma~\ref{mid:paired},
$\mathcal Q$ is nondecreasing in $|Y|$.
Since $\mathcal Q(0,N,0)=N$, the Lipschitz bounds give an
integrable difference $O(1+r^{a-1})$ at zero.

We replace the integrand $Fz\chi$ in \eqref{mid:bulk} by
$(F+N)z\chi-N/4$. After integration over the sphere, radius
and boundary and division by $v$, the change is
$-\pi u\int N\delta$. This accounts for the first summand
of $J$. Also add the integrand of \eqref{mid:surface} with
$L=L_*$. For each $x$ insert $qH=q\lambda-q\varphi$ and add
\[
 \beta\left(v-\int_0^\infty\int_{\mathbb S^2}
                       \chi r^2\,d\omega\,dr\right)=0 .
\]
Beyond $R$ one may discard nonpositive integrands. If
$|F+HL_*|\le F+hL_*$, azimuthal integration and maximization
over $0\le\chi\le1$ give the boundary contribution
$J(q,h,\beta)+q\lambda+\beta v$ as an upper bound, including
the cost from \eqref{mid:weightcost}. The parameters may
depend on the selected curvature pair at $x$, whereas $N,L_*$
are fixed on the entire boundary. We first cut off $N$ near zero and then
pass to the limit by dominated convergence, using the preceding integrable
bound.

For the direct test in \eqref{mid:bulk}, set $R=1.576$, $g_*=6$,
$L_*=0$. If $\int_{\partial E}H_+\,dS\ge4P$, add
$0.224(v^{-1}\int H_+\,dS-4u)$ to the left of
\eqref{mid:bulk} and take $q=0$ for $H\le0$, $q=0.224$ for
$H>0$. We obtain, for at least one of the two values,
\begin{equation}\label{mid:direct}
 0\le\frac{2(S_c-u)}\alpha-4\pi F(0)+
 u\left[J(q,0,0)-0.896+q\frac{(3+a)S_c-(1+a)u}{3}\right].
\end{equation}
The finite calculation below rules out this inequality on $0\le u\le4.5$.
Thus we can use $m=4$ in \eqref{mid:time}.

For the screened test, use \eqref{mid:profile},
\eqref{mid:pairs} with $j_*=150$ and put
\[
 h=\begin{cases}
 (\tau-C/\eta)_+ & (q,d_0)=(0,B_0),\\
 y+0.05&\text{for a tangent at }y,
 \end{cases}
 \qquad \beta=(\beta_0-q/8)_+ .
\]
On the constant branch, solving the quadratic gives $H\le h$. Otherwise,
the choice of the nearest grid point gives $0<H\le h$.
All trials with $L_*\ne0$ have $a\le0.40$ and
$74L_*\le2F$ as checked below. Thus in both cases
$|F+HL_*|\le F+hL_*$. Consequently \eqref{mid:sign} holds
for one pair, with the sole change
\begin{equation}\label{mid:replace}
 J(q)\quad\longmapsto\quad J(q,h,\beta)+\beta v .
\end{equation}

The four modes $i=0,3,4,8$ refer to
$[\sqrt2,3]$, $[3,4]$, $[4,8]$, $[8,\infty)$ respectively.
Let $[l,h_1]$ be a subinterval of the range for $u$. All
maxima below concern $B+u(X-uY)$ in \eqref{mid:sign}, with
\eqref{mid:replace}.

For $i=0$ put $w=3(2/n)^{1/3}$, so $2.62\le w\le3.38$
and $u\ge w$. Use $S_0=3/a+B_a((j/2)^{1/3}w)$ with $j=3$
up to $w=2.803$ and $j=2$ thereafter. At fixed $u$ the
dependence on $w$ is convex on each piece since $B_a$ is convex,
$1/n=w^3/54$ and $v=72\pi/w^3$. On $u=w$ the only terms
besides affine functions and nonnegative multiples of $w^3,w^{-2}$
are those of Lemma~\ref{mid:edge} with
$c=2A/\alpha$, $k=(j/2)^{1/3}$ and $L=1$.
Thus it suffices to consider the endpoints of the diagonal.
At fixed $w$ take the quadratic
maximum on $[\max(l,w),h_1]$ if nonempty. It suffices to do
this at $w=2.62,2.803,3.38,l,h_1$ when applicable, using both
choices of $j$ at $2.803$.

For $i\ge3$ take $\beta_0=0$, and apart from $S_0$
the only dependence on $n$ is the term $2\pi T/n$.
For $i=3$ use the two tests
\[
 (n,S_0)=(3,3+3/a),\qquad (\sqrt{12},3+3/a+0.015).
\]
Indeed for $3\le n\le\sqrt{12}$ apply \eqref{mid:balls} with
$j=3$. Its upper bound is convex in $1/n$ and at $\sqrt{12}$
is less than $3+3/a+0.015$. From $\sqrt{12}$ to $4$ the latter
bound still holds by taking $j=4$. For $i=4,8$ use $n=i$ and
$S_0=3+3/a+\epsilon_i$ with $(\epsilon_4,\epsilon_8)=(0.006,0.002)$
from \eqref{mid:balls} with $|y|\le\log(1+1/i)/6$. A test with zero delay
for $i=4$ also applies to $i=8$, since
both $S_0$ and $1/n$ decrease. In all these cases
take the quadratic maximum on $[l,h_1]$.

We take the closed intervals $I$ between consecutive points of the partition
\[
 1000a\in\{300,400,480,640,820,1000\}.
\]
For $i=0$ partition the $u$ interval at
\[
 1000u\in\{2620,2840,2940,3050,3160,3200,3270,3380,3520,3560,3760,4500\},
\]
and for $i=3,4,8$ at
$1000u\in\{0,2900,3030,3050,3240,3500,4500\}$.
Let $[l,h_1]$ denote an interval between consecutive points of this partition.
For each of these $5(11+3\cdot6)=145$ rectangles consider
\[
 \xi=(b_0,\kappa,R,c,b,e,c_1,c_2,c_3,\beta_0,\rho,g_*)
      \in[0,4]^{12}\cap10^{-6}\mathbb Z^{12}.
\]
Use $(\tau,z_1,z_2,z_3)/\kappa=(1.31,1.833,4.5,10.5)$.
Interpolate $L_*$ linearly through the origin and the points
$10^{-6}(r_i,\rho v_i)$, $1\le i\le16$. Set $L_*=0$ beyond
the last point. The successive abscissae and ordinates are
\[
 \begin{aligned}
 (r_i)_{i=1}^8&=(10,50,200,600,1000,2000,4000,7000),\\
 (r_i)_{i=9}^{16}&=10^3(12,20,35,60,90,120,160,200),\\
 (v_i)_{i=1}^8&=(600,1000,1500,2050,2350,2800,3250,3500),\\
 (v_i)_{i=9}^{16}&=(3650,3600,3250,2450,1450,750,200,0).
 \end{aligned}
\]
In particular $L_*=0$ identically when $\rho=0$.
In the minimum below use the conditions of
Lemma~\ref{mid:screenlemma} and \eqref{mid:profile},
always using the finite delay formula, even at zero, and require
\[
 \begin{gathered}
 0.30\le\kappa\le0.93,\quad 1.5\le R\le3.1,\quad
 0\le\beta_0\le0.003,\quad0\le\rho\le1.15,\quad
 0.2\le g_*\le3,\\
 0<\eta<0.012,\quad 0\le q<0.36,\quad
 (\tau-C/\eta)_+\le2,\quad \kappa^2(f(0)+G)<1,\quad
 \ell>2\pi D/\tau .
 \end{gathered}
\]
Here $q$ ranges over the indicated pairs. Take $b_0=0$ for $i=8$.
For positive delays use $m=4$ and the upper endpoints for $n,u$ in
\eqref{mid:time}. At all nodes $a\in I\cap\frac1{500}\mathbb Z$
impose $A\le1$ and $F(0)<6$. If $\rho>0$ impose also $a\le0.40$,
$\kappa\ge0.65$ and $F(0.2)>0.16$ at these nodes.
In this case $A<0.48$, $|(\log A)'|<1$ and
$\int_{0.2}^{3.1}r^{a-1}\,dr<3.11$, whence
$|\partial_a F(0.2)|<0.48\cdot2.61\cdot3.11<4$.
Thus $F(0.2)>0.156$ throughout and $74L_*\le2F$ since
$L_*\le0.0042$.

Use the trapezoidal sum for $J$ between $d=10^{-7}$ and $R$,
adding the bound below on $(0,d)$. Divide each interval $[x,y]$
between $d$, the sixteen radial knots and $R$ into a geometric
progression with $1+\lfloor130\log(y/x)\rfloor$ steps.
The ratio is at most $129/128$. Use one-sided values of $N,L_*'$
at the endpoints. The same rule applies when $\rho=0$.
For $\mathcal Q$, intersect $[-1,1]$ with the interval where
$X+Yz+Zz^2>0$ and integrate the polynomial there, using its
primitive $2Xz+Yz^2+2Zz^3/3$ after multiplication by two.
Here $L_*'-3L_*/r\le0$ by monotonicity of $L_*/r$.
For $Z=0$ and $X\le0$ this gives $(Y+X)_+^2/Y$, interpreted
as zero at $Y=0$.

Denote by $\mathcal A_i^T$ the resulting maximum of $B+u(X-uY)$
with \eqref{mid:replace}, over the pairs and the volume and
perimeter choices just proved sufficient for $i$ and $[l,h_1]$.
Write $\mathcal D^T$ for the corresponding maximum in
\eqref{mid:direct} over $q=0,0.224$ and $0\le u\le4.5$.
Numerically,
\begin{equation*}
 \begin{aligned}
 \max_{150\le j\le500,\ j\in\mathbb Z}\mathcal D^T(j/500)
      &<-0.029,\\
 \max_{i,I,[l,h_1]}\ \min_\xi\
 \max_{a\in I\cap\frac1{500}\mathbb Z}\mathcal A_i^T(a,\xi;l,h_1)
      &<-0.0033 .
 \end{aligned}
\end{equation*}
As in \eqref{early:finite}, it suffices to exhibit one choice
for each rectangle. A choice valid on a larger rectangle is
valid on each subrectangle, since the maximization is over
fewer parameters. For example, for $i=0$, $I=[0.4,0.48]$,
$[l,h_1]=[2.84,2.94]$, take
\[
 \begin{aligned}
 10^6\xi={}&(1039151,733864,3079791,296581,597064,174295,\\
            &\phantom{(}182206,0,7752,1387,0,1587748).
 \end{aligned}
\]
The upper bound for this choice is $-0.003365$.
One can use rational intervals throughout, as in
\eqref{early:finite}. For the exponential on $[-1/2,1/2]$ the
Taylor polynomial of degree $14$ has error less than $10^{-13}$.
For logarithms the series above through degree $31$ on
$0\le(x-1)/(x+1)\le0.34$ gives the same error bound.
Root enclosures may be refined by squaring. Equivalently,
one may enlarge the interval of positivity, adding the length
times the larger negative part at its endpoints by concavity.

On $0<r<d$ we have $L_*/r=L_*'$ and, at the exponent nodes, $F+hL_*\le6$.
For $\rho=0$ this
is the imposed bound on $F(0)$, and otherwise
$F+hL_*\le0.48\cdot3.1^{0.3}/0.3+15.05\cdot0.0042$.
Drop the nonpositive quadratic term and bound the integrand
after subtraction of $N$ by
$6-2p_1+p_1^2/N$. This follows by using the positive-part
formula for $Z=0$ and then omitting its positive-part
restriction inside the square. Since $N\ge0.0099g_*/r$,
an upper bound for this part of the integral is
\[
 6d-2q\alpha d^a/a+
 \frac{((q\alpha+0.001)d^a)^2}{2a\cdot0.0099g_*}.
\]
This quantity is included in the grid calculation.

On the remaining cells $p_1''\le0.28r^{a-3}+0.006$ and
$F''\ge-1/(2\mathrm e^2)>-0.07$. On each linear segment the intercept
$b'=L_*-rL_*'$ lies in $[0,0.01]$.
Use the representation of $\mathcal Q$ as the supremum
of $2\int_{-1}^1 (X+Yz+Zz^2)\theta(z)\,dz$ over $0\le\theta\le1$,
restricted by reflection to $\int z\theta\ge0$.
Thus the multiplier of $Y$ lies in $[0,1]$, and that of
$N$ after subtraction in $[-1,0]$. In particular a lower
bound for $N$ suffices. In the interior of its support, $0<N''\le0.30/r^3$ follows from
$e^{-x}(2+2x+4x^2)<5$ for $x\ge0$ and $g_*\le6$.
The $L_*$ contribution to the second radial derivative of the polynomial
is $2b'(1-3z^2)/r^3$. Its integrated contribution is at least
$-0.031/r^3$, since $\int_{-1}^1(3z^2-1)_+\,dz=4/(3\sqrt3)$.

Adding a quadratic on each cell shows that the lower bound for the second
derivative is preserved under the supremum. If the lower
bound is $-M$, the excess of the integral over its trapezoidal
sum is at most $M$ times the cube of the cell width divided by $12$.
On $[d_1,d_2]$ use $d_2-d_1\le d_1/128$,
$1.12d_1^{a-1}\le1.14r^{a-1}$ and $0.331/d_1\le0.34/r$.
The total radial cost, including $u\pi$, is at most
\[
 \frac{4.5\pi}{12\cdot128^2}
 \left(\int_0^{3.1}(0.094r^2+1.14r^{a-1})\,dr
       +0.34\log(0.2/d)\right)<0.00085 .
\]

For each fixed test $A/\alpha$ and $S_0$ are positive,
decreasing and convex in $a$, and $(3+a)S_0$ is convex.
For the ball comparison we use the fact that $(3/z)^a/a$ is log convex
and decreasing for $z=(j/2)^{1/3}w\ge2.802$. Also $F(r)$ is convex in $a$ by its integral
formula. We have
\[
 -1.74<(\log A)'\le0,\quad 0\le(\log A)''\le1,\quad
 0<(\log\alpha)'<0.38,\quad -(\log\alpha)''<0.70 .
\]
These estimates include the direct test with $A=1$.
Log convexity gives $A\le1$ between knots, so
$(A/\alpha)''<12$ and
\[
 \partial_a^2 F(0)=\frac{AR^a}a\left[
 \left(\log R+(\log A)'-\frac1a\right)^2+
 \frac1{a^2}+(\log A)''\right]<160 ,
\]
using $R^a/a\le3.1^{0.3}/0.3$.
Finally,
\[
 \int_0^R\sup_{0.30\le a\le1}(\partial_a^2p_1)_+\,dr
 \le0.234\int_0^{3.1}\max(1,r^{-0.7})(|\log r|+0.38)^2\,dr<21 .
\]
Since $\mathcal Q$ is $4$-Lipschitz in its first argument,
the excess of the exact expression over its chord in $a$ is at most
\[
 \frac{4\pi\cdot160+9\cdot12+4.5\pi\cdot4\cdot21}
      {8\cdot500^2}<0.00166 .
\]
The bound holds uniformly for each admissible $u$ and pair.
Including $4.5\eta/400$ gives a combined error below $0.0027$,
contradicting the necessary inequalities. This rules out both
alternatives and proves the lemma.
\end{proof}

\section{Gaussian smoothing and the perimeter for \texorpdfstring{$2.70\le s<3$}{2.70 <= s < 3}}\label{part:gaussian}

As $a\downarrow0$, the leading term $3/a$ in $\alpha_sD_s(E)/|E|$
depends only on the exponent. This term cancels at fixed volume.
For the random level sets of a smoothed indicator we recover the
cancellation by controlling the volume variance. The resulting
estimate bounds both the perimeter and the surface integral of
the positive part of the mean curvature.

\subsection{A volume comparison for Gaussian levels}\label{su:sec8}

Fix $0<a=3-s\le0.30$ and set
\[
 \alpha=\frac{(1+a)(3+a)}{2^{1+a}\pi},\qquad
 v=\frac{V}{\alpha^{3/(1+a)}}=\frac{4\pi}3n,\qquad
 \mathcal F=P+\alpha D_s .
\]
Assume $n\ge\sqrt2$ and suppose that there is a minimizing
drop. Denote its dilation to volume $v$ by $E$, so that $E$
minimizes $\mathcal F$ at this volume. Write $P=P(E)$,
$u=P/v=3p/n^{1/3}$ and $S=\mathcal F(E)/v=3/a+S_0$.
We use the bounded connected open representative with $C^2$
boundary from Lemma~\ref{rd:pre:reg}. By \eqref{mid:units},
\begin{equation}\label{su:tf:pressure}
 H+\varphi=\lambda=\frac{(3+a)S-(1+a)u}3,\qquad
 \varphi(x)=\alpha\int_E|x-y|^{-s}\,dy .
\end{equation}
We first show
\begin{equation}\label{su:tl:bal}
 1.8<u<4.5,\qquad 2.73\le S_0\le3.04 .
\end{equation}

For a set $A$ of finite perimeter and finite positive volume
write $U=P(A)/|A|$. By \eqref{mid:strip} and $e^x\ge1+x$,
\begin{equation}\label{su:tl:strip}
 \frac{\mathcal F(A)}{|A|}
 \ge U+\frac{3+a}{a}(2/U)^a
 \ge\frac3a+1+U-(3+a)\log(U/2).
\end{equation}
Apply the arithmetic--geometric mean inequality with weights
$a/(1+a),1/(1+a)$ to $U$ and $(3+a)(2/U)^a$. This gives
\[
 \frac{\mathcal F(A)}{|A|}\ge
 \frac{3(1+a)}a\exp\left(\frac{\log(1+a/3)+a\log(2/3)}{1+a}\right)
 \ge\frac3a+4+3\log(2/3)-a/6>\frac3a+2.73 ,
\]
using $\log(1+a/3)\ge a/3-a^2/18$.
For $U\le1.8$ the last bound in \eqref{su:tl:strip} exceeds
$3/a+3.04$. For $U\ge4.5$ the first bound exceeds $3/a+3.06$
by the observation following \eqref{mid:strip}.
A ball of radius $e^t$ has energy per unit volume $3e^{-t}+3e^{at}/a$.
We compare with $j$ equal balls in the limit of infinite separation, where
$\log j$ is nearest to $\log n$. Then $t=\log(n/j)/3$,
$|t|\le(\log2)/6$. The first derivative vanishes at zero
and the second is at most $4.4$ on this interval.
This gives the upper bound in \eqref{su:tl:bal}.

We estimate the loss of perimeter under Gaussian convolution
by testing minimality against random level sets. The nonnegative
correlations of the Gaussian field defining the levels allow us to bound
the volume error by a constant times the variance of the random volume,
even as $a$ decreases to zero. For $a\le0.03$
we obtain a quadratic estimate down to a fixed length scale
by averaging over intervals of levels.

Until the end of this subsection $\sigma$ denotes a smoothing length.
With $G_t$ as in Lemma~\ref{gauss:lemma}, put
\[
 f=G_\sigma*\mathbf1_E,\qquad
 \zeta(\sigma)=1-\frac1P\int|\nabla f| .
\]
This loss is continuous and nondecreasing. It takes values in $[0,1]$ by
convolution with $D\mathbf1_E$.

\begin{numericallemma}\label{su:in:heat120}
Assume $n\ge\sqrt2$ and $0<a\le0.03$.
Set
\[
 \delta_0=10^{-5},\qquad U(t)=\min\{120t^2,24t^{3/2},1\}.
\]
For all $\sigma>0$,
\begin{equation}\label{su:tl:bound}
 \zeta(\sigma)\le U(\sigma)\max\{1,(\delta_0/\sigma)^{1/2}\}.
\end{equation}
\end{numericallemma}
\begin{proof}
The first estimates hold for arbitrary smoothing lengths and are
independent of the interaction exponent.
For $u=\mathbf1_E$ or $u=f$ write
\[
 g_u(r)=v-\frac12\int G_r(z)\int |u(x+z)-u(x)|\,dx\,dz
       =v-\frac{Pr}{\sqrt{2\pi}}+P d_u(r)
\]
using the subscript $E$ for the indicator. Then with
$R_\sigma(r)=(g_f(r)-g_E(r))/P$ we have
\begin{align}
 0\le R_\sigma(r)&\le 0.465 r\,\zeta(\sqrt{\sigma^2+0.36r^2}),
 \qquad
 0\le d_E'(r)\le0.90\,\zeta(r). \label{su:tl:translation}
\end{align}
The lower bound for $R_\sigma$ follows from contraction.
In terms of $\delta_u$ from the proof of Lemma~\ref{gauss:lemma},
radial integration gives
\[
 d_u(r)=\tfrac14\int_0^\infty\delta_u(y)Q(y/r)\,dy,\qquad
 Q(x)=\sqrt{2/\pi}\int_x^\infty t^2e^{-t^2/2}\,dt .
\]
We use $Q(x)\le1.23 e^{-x^2/(8\cdot0.36)}$ for $x\ge0$.
Indeed $Q(x)\le\sqrt{2/\pi}(x+1/x)e^{-x^2/2}$ by integration by
parts for $x>0$. At a positive maximum of $e^{x^2/(8\cdot0.36)}Q(x)$
we have $Q(x)=1.44\sqrt{2/\pi}xe^{-x^2/2}$, so $x^2\le25/11$.
On this range $xe^{-11x^2/72}$ is increasing and the maximum is at
most $1.44\sqrt{2/\pi}(5/\sqrt{11})e^{-25/72}<1.23$.
Thus the line estimate in the proof of \eqref{gauss:line}
with smoothing length $0.6r$ and input $f$ yields
$R_\sigma(r)\le d_f(r)\le(1.23\cdot0.6\sqrt{2\pi}/4)
 r\,\zeta(\sqrt{\sigma^2+0.36r^2})$.
To estimate the derivative, we differentiate the tail in $d_E$ and apply
\eqref{gauss:line} with smoothing length $r$. The remaining factor is bounded by
$\tfrac12\max_{x\ge0}x^3e^{-3x^2/8}=4e^{-3/2}<0.90$.
We also use \eqref{gauss:line} with length $r/\sqrt2$. Since
$(2\sqrt2)^{-1}\max_{x\ge0}x^3e^{-x^2/4}=
6^{3/2}e^{-3/2}/(2\sqrt2)<1.16$,
$d_E'(r)\le1.16\,\zeta(r/\sqrt2)$.
In particular, with $T=\sqrt{r^2+2\sigma^2}$,
\begin{equation}\label{su:tl:subtract}
 \frac{g_E(r)-g_E(T)}{P}\ge
 (T-r)\big(1/\sqrt{2\pi}-\min(0.90\zeta(T),1.16\zeta(T/\sqrt2))\big)_+ ,
\end{equation}
since $g_E(r)=\|G_{r/\sqrt2}*\mathbf1_E\|_2^2$ is decreasing.

We retain the notation $\Phi,\phi,I$ from the proof of Lemma~\ref{gauss:lemma}.
By \eqref{gauss:bv},
\begin{equation}\label{su:tl:bv}
 \sigma|\nabla f|\le I(f)\le\sigma G_\sigma*|D\mathbf1_E| .
\end{equation}
For $h(u,w)=\min(u,w)-uw$ we use
\begin{equation}\label{su:tl:bridge}
 \int_0^1\frac{h(u,w)}{I(w)}\,dw=I(u),\qquad
 0\le h(u,w)\le w(1-w)\le0.627 I(w).
\end{equation}
The integral is the Dirichlet Green representation of $I$ on
$(0,1)$ since $I''=-1/I$. Equivalently, substitute $w=\Phi(t)$
and integrate on both sides of $\Phi^{-1}(u)$. For the last bound,
$\sqrt{\pi/8}\,I(w)-w(1-w)$ vanishes at $0$ and $1/2$, has zero
derivative at $1/2$, and its second derivative changes sign once
from negative to positive on $(0,1/2)$. The bound on the other half of the
interval follows by symmetry. Define
\[
 C_\sigma(r)=\frac1P\iint G_r(x-y) h(f(x),f(y))\,dx\,dy .
\]
Integrating $f(x)f(y)$ against $G_r(x-y)$ gives $g_E(T)$, whereas
integrating the smaller marginal gives $g_f(r)$. Thus
\[
 R_\sigma(r)=C_\sigma(r)-(g_E(r)-g_E(T))/P .
\]
We shall use the two upper bounds
\begin{equation}\label{su:tl:projection}
 C_\sigma(r)\le
 \min\left\{0.565\sigma,\,
 \frac{\sigma^2}{\sqrt{2\pi}\,r}
       +0.627\sigma\zeta(\sqrt{\sigma^2+r^2})\right\}.
\end{equation}
The first bound follows from \eqref{gauss:var}.
For the second, fix $u$ and set
$B_u(w)=\int_0^w h(u,t)/I(t)\,dt$. By \eqref{su:tl:bridge},
$0\le B_u\le I(u)$ and $0\le B_u'\le0.627$.
For any unit vector $e$, \eqref{su:tl:bv} gives
\[
 h(u,f)\le\sigma e\cdot\nabla B_u(f)
                     +0.627\sigma(G_\sigma*|D\mathbf1_E|-e\cdot\nabla f).
\]
For fixed $x$, convolve in the second variable with $G_r$, keeping
$u=f(x)$ fixed. Choose $e$ in the direction of $G_r*\nabla f(x)$, or
arbitrarily if this vector vanishes. The convolution of the first term is
at most $\sigma I(f(x))/(\sqrt{2\pi}\,r)$ since
$\int(\partial_eG_r)_+=1/(\sqrt{2\pi}\,r)$. Integrate in $x$
using $\int I(f)\le\sigma P$.

For $L>0$ take the random set $A=\{X<\Phi^{-1}(f)\}$ where $X$
is the centered Gaussian field with covariance
$\exp(-|x-y|^2/(2L^2))$. Put $\eta=\sigma/L$.
Applying \eqref{gauss:levels} gives
\begin{equation}\label{su:tl:levels}
 \mathbb E|A|=v,\quad
 \operatorname{Var}|A|\le (2\pi)^{3/2} L^3\sigma P/\sqrt\pi,\quad
 \frac{\mathbb E P(A)}P\le 1+\eta^2-(1-1.6\eta)\zeta(\sigma).
\end{equation}

We compare the energy of $A$ to the prescribed-volume minimum.
The estimates through \eqref{su:tl:associate} below hold at every
volume $v>0$ where $E$ minimizes $\mathcal F$ and
$S\le3/a+3.04$, for $0<a\le0.30$.
A bound proportional to the standard deviation would be too large for small
$\sigma$. Retaining the correlation between the volume and the long-range
part of the interaction gives an error proportional to the variance.

For $0<\epsilon<1$ put $\ell=|\log\epsilon|$ and
\[
 c=\frac{2\pi\alpha\epsilon^a}a,\qquad
 R_\epsilon(A)=\frac\alpha2\iint_{A\times A}
             \mathbf1_{\{|x-y|\ge\epsilon\}}|x-y|^{-s}\,dx\,dy .
\]
Write $\alpha D_s(A)=c|A|+R_\epsilon(A)-H_\epsilon(A)$.
The translation inequality in \eqref{su:tl:strip} gives
$0\le H_\epsilon(A)\le
\pi\alpha\epsilon^{1+a}P(A)/(2(1+a))\le\epsilon P(A)$.
Also $2\pi\alpha\ge3$ and hence $S-c\le3.04+3\ell$.

For $x=|A|/v$, $b=(1+a)/3$ and $\eta_0(x)=b(1-1/\max(x,1/2))$,
we claim that every set $A$ of finite volume satisfies
\begin{equation}\label{su:tl:var}
 \begin{aligned}
 \mathcal F(A)&\ge v\big[S+(2S/3+bc)(x-1)-(2.65+2\ell)(x-1)^2\big]\\
 &\quad+\eta_0(x)R_\epsilon(A)-\epsilon P(A).
 \end{aligned}
\end{equation}
If $x<1/2$, use $\mathcal F(A)\ge vx(S-0.31)$ from
\eqref{su:tl:strip}. Indeed $\eta_0\le0$, $S/3-bc\le1.014+\ell$ and
$2(1.014+\ell)+2\cdot0.31<2.65+2\ell$.
For $x\ge1/2$, dilation to volume $v$ gives
\[
 \mathcal F(A)\ge vS x^{2/3}+(1-x^{-b})\alpha D_s(A).
\]
Here $\eta_0(x)\le1-x^{-b}\le1$ by concavity of $t^b$.
To estimate the remaining term $v[S x^{2/3}+c(x-x^{1-b})]$, write
$T_p(x)=1+p(x-1)-x^p$. For $1/2\le p\le2/3$,
\[
 0\le T_p(x)\le(1-p)(x-1)^2,\qquad
 \partial_p T_p(x)\le(x-1)^2 .
\]
The first upper bound follows from the tangent inequality
for $x^{p-1}$ at one. For the second use
$\sqrt x|\log x|\le1-x$ when $x\le1$ and
$\log x\ge1-1/x$ with the same tangent inequality when $x>1$.
Thus
\[
 S T_{2/3}-cT_{1-b}
 \le\big((S-c)_+/3+ac/3\big)(x-1)^2
 \le(2.2+\ell)(x-1)^2 ,
\]
which proves \eqref{su:tl:var}.

For the random set above we have
$\mathbb E[\eta_0(x)R_\epsilon(A)]\ge\mathbb E \eta_0(x)\,\mathbb E R_\epsilon(A)$.
Both variables are nonincreasing functions of the Gaussian field,
whose covariance is nonnegative. To prove this in finite dimensions, let
$Z,Z'$ be independent copies of a centered Gaussian vector with covariance
$C$. Differentiate
$\mathbb E[F(Z)G(tZ+\sqrt{1-t^2}Z')]$ for $0<t<1$.
Gaussian integration by parts gives
$\sum C_{ij}\mathbb E[\partial_i F(Z)
  \partial_j G(tZ+\sqrt{1-t^2}Z')]$, nonnegative for smooth
bounded nonincreasing functions with bounded derivatives.
Smooth approximation gives the same correlation inequality
for finite threshold tests, since the marginals have densities.
On bounded cubes use Riemann sums for both integrals, noting
that the equality set of the continuous field and its threshold
has volume zero almost surely by Fubini. Pass to expanding cubes
by dominated convergence, since $\eta_0$ is bounded and $R_\epsilon(A)$
is integrable by the second moment bound for the volume.

Since $\eta_0(x)\ge b(x-1)-2b(x-1)^2$ we have
$\mathbb E \eta_0\ge-2b\operatorname{Var}(x)$. Moreover
$\mathbb E R_\epsilon(A)\le\mathbb E\mathcal F(A)-cv$.
Taking expectations in \eqref{su:tl:var} and dividing by
$1+2b\operatorname{Var}(x)$ therefore gives
\begin{equation}\label{su:tl:associate}
 \mathbb E\mathcal F(A)\ge Sv-(5.3+4.6\ell)
              \frac{\operatorname{Var}|A|}{v}
              -\epsilon\,\mathbb E P(A).
\end{equation}

We multiply the part of the interaction outside the cutoff by a coefficient
that increases with the volume. We choose it to cancel two errors of second
order in the volume change. Throughout the remainder of
this proof $0<a\le0.03$, $n\ge\sqrt2$,
$0<\sigma\le0.1202$, $L>1.6\sigma$. Set
$\epsilon=0.15\sigma$, $\ell=|\log\epsilon|$.
Continue to write $x=|A|/v$, $b=(1+a)/3$ and
$c=2\pi\alpha\epsilon^a/a$. Define
\[
 N=\max(1,n/3),\quad J_0=\frac{2\pi\alpha}{a}3.01^{a/3},
 \quad J=J_0 N^{a/3},\quad F(t)=Jt^{a/3}-c .
\]
For $x>0$ we have
$0\le Y=R_\epsilon(A)/(vx)\le F(\max(1,x))$.
At each point we can bound the interaction by placing the available volume
in the annulus of inner radius $\epsilon$ and outer radius
$(nx+\epsilon^3)^{1/3}\le (3.01N\max(1,x))^{1/3}$.

Set
\[
 q(x)=b(x-1)\frac{F(1)}{F(\max(1,x))}.
\]
Since $F$ is positive, increasing and concave on $[1,\infty)$,
$q$ is nondecreasing and
$q(x)\ge b(x-1)-b F'(1)(x-1)^2/F(1)$.
With $T_p$ as above we have
\begin{equation}\label{su:in:gain}
 x\big(q(x)-1+x^{-b}\big)Y
 \le F(1)\big(b(x-1)^2-T_{1-b}(x)\big).
\end{equation}
For $x\le1$ use $Y\le F(1)$ and $1-x^{-b}\le b(x-1)$.
For $x>1$, if the left side is positive, replace $Y$ by
$F(x)$ and then use $F(x)\ge F(1)$ in the negative term.

Recall that dilation gives
$\mathcal F(A)\ge v S x^{2/3}+(1-x^{-b})\alpha D_s(A)$.
For $x\le1$ we may omit $H_\epsilon(A)$ on the right.
For $x>1$ use
\[
 H_\epsilon(A)\le\frac{\epsilon}{1-\epsilon}
       \big(\mathcal F(A)-vx(c+Y)\big)
\]
and solve for $\mathcal F(A)$. Thus in both cases
\begin{align*}
 \frac{\mathcal F(A)}v
 &\ge S x^{2/3}+(x-x^{1-b})(c+Y)-D_1(x),\\
 D_1(x)&=\frac{\epsilon(1-x^{-b})}{1-\epsilon x^{-b}}
          (S x^{2/3}-c x^{1-b})\quad(x>1),\qquad
 D_1(x)=0\quad(x\le1).
\end{align*}
Here we dropped $Y\ge0$ only in the error term.
By \eqref{su:in:gain} this yields
\begin{align*}
 \frac{\mathcal F(A)}v
 &\ge S+(2S/3+bc)(x-1)+q(x)R_\epsilon(A)/v-D_1(x)\\
 &\quad -bF(1)(x-1)^2-S T_{2/3}(x)+J T_{1-b}(x).
\end{align*}
The same bound holds for $x=0$ by direct substitution.
The estimates on $T_p$ in the proof of \eqref{su:tl:var} give
\[
 S T_{2/3}-J T_{1-b}\le ((S-J)_++aJ)(x-1)^2/3 .
\]
By positive association, just as for \eqref{su:tl:associate},
\[
 \mathbb E[q(x)R_\epsilon(A)]\ge
 -\frac{bF'(1)}{F(1)}\operatorname{Var}(x)\,\mathbb E R_\epsilon(A).
\]
One can first truncate $q$ above and then pass to the limit by
monotone convergence after adding $b$.

For the constants in this estimate we have
\[
 3/a+2.96\le J_0\le3/a+3.08,\qquad
 J\le N J_0,\qquad F'(1)=aJ/3\le1.031N.
\]
For the first bounds take logarithms and use
$0.987a\le\log(aJ_0/3)\le1.008a$ by
$z-z^2/2\le\log(1+z)\le z$ for $z\ge0$.
Also $J_0-c\ge 3(1-e^{-4a})/a>11$ since $\ell>4$,
and $c\ge3/a-3\ell$. Concavity of $N^{a/3}$ gives
\[
 F(1)\le J_0-c+1.031(N-1)\le N(3.08+3\ell),
 \qquad (S-c)_+/F(1)\le1.01
\]
by \eqref{su:tl:bal}. For $x>1$, $x^b-1\le b(x-1)$,
$x^{2/3-b}\le1+(x-1)/3$ and
$x^{2/3-b}\log x\le x-1$. Hence
\[
 D_1(x)\le \frac{\epsilon b}{1-\epsilon}\left[
 (3.04+3\ell)(x-1)_++(2.05+\ell)(x-1)^2\right].
\]
Here we used $ac/3\le1.031$. The quadratic coefficient is
below $0.04$ because $\epsilon\le0.01803$.

Assume $\mathbb E\mathcal F(A)\le Sv$, since the desired lower bound is
immediate in the opposite case. Then
$\mathbb E R_\epsilon(A)\le v(S-c)$, and the total coefficient
of $\operatorname{Var}(x)$ in the error for
$\mathbb E\mathcal F(A)/v$ is bounded by
\[
 bF(1)+\frac{(S-J)_++aJ}{3}
 +1.01 bF'(1)+0.04\le N(2.53+1.03\ell).
\]
Since $\mathbb E(x-1)_+\le\sqrt{\operatorname{Var}(x)}/2$,
the remaining term in $(Sv-\mathbb E\mathcal F(A))/(P\sigma^2)$
is bounded by
\[
 \frac{0.08(1.02+\ell)}{P\sigma}\sqrt{\operatorname{Var}|A|}
 \le0.30+\frac{0.003(1.02+\ell)^2}{vP\sigma^2}\operatorname{Var}|A| ,
\]
using $u>1.8$. As $v/N\ge 4\pi\sqrt2/3>5.92$, this proves
\begin{equation}\label{su:in:associate}
 \frac{Sv-\mathbb E\mathcal F(A)}{P\sigma^2}
 \le0.30+\frac{C_\sigma^*\operatorname{Var}|A|}{5.92P\sigma^2},
 \qquad C_\sigma^*=2.53+1.03\ell+0.003(1.02+\ell)^2 .
\end{equation}

We compare the expected interaction with that of $E$ by
expanding the threshold functions in Gaussian orthogonal
polynomials. This comparison and the interval estimate
\eqref{su:tl:band} below hold for all $0<a\le0.30$ and all
$\sigma,L>0$. In the current range, combining the comparison
with \eqref{su:in:associate} gives
\begin{equation}\label{su:tl:heatcomp}
 (1-1.6\eta)\zeta(\sigma)\le
 \eta^2+k(a)\int_0^L r^{a-1}\rho_L(r) R_\sigma(r)\,dr
 +0.30\sigma^2+C_\sigma^*\frac{\operatorname{Var}|A|}{5.92 P},
\end{equation}
where
\[
 k(a)=\frac{\alpha\pi^{3/2}2^{a/2}}{\Gamma(s/2)},\qquad
 \rho_L(r)=(1-r^2/L^2)_+^{(s-2)/2}.
\]

Expand the centered threshold indicators
in orthonormal Hermite polynomials. If the coefficient of
degree $j\ge1$ at $x$ is $c_j(x)$, the covariance has terms
$c_j(x)c_j(y)e^{-j|x-y|^2/(2L^2)}$, whereas
$\sum_{j\ge1}c_j(x)c_j(y)=h(f(x),f(y))$ by taking the same
normal variable at both points. The geometric mean of the two variances
bounds the sum of the absolute values of the products. The kernel integrals
therefore converge absolutely by the Gaussian decay of $f$ at infinity. In
the Gaussian representation of
$\alpha|z|^{-s}/2$, multiplication by $e^{-j|z|^2/(2L^2)}$
replaces the measure $k(a)r^{a-1}\,dr$ on the densities $G_r$
by
\[
 k(a)r^{a-1}(1-jr^2/L^2)_+^{(s-2)/2}\,dr .
\]
This follows by shifting the Laplace variable $1/(2r^2)$.
Since each Gaussian quadratic form on $c_j$ is nonnegative
and $s>2$, the factor can be increased to $\rho_L(r)$.
The product of the marginals contributes $g_E(T)$, so
\[
 \frac{\alpha}{P}\big(\mathbb E D_s(A)-D_s(E)\big)
 \le k(a)\int_0^\infty r^{a-1}
 \left(\rho_L(r) C_\sigma(r)-\frac{g_E(r)-g_E(T)}P\right)dr .
\]
Applying $\rho_L\le1$ to the subtracted term and then using
\eqref{su:in:associate} and \eqref{su:tl:levels} gives
\eqref{su:tl:heatcomp}.

For $b=r/\sqrt2\ge0.636\sigma$ we prove
\begin{equation}\label{su:tl:band}
 C_\sigma(r)\le\frac{\sigma^2}{\sqrt{2\pi}\,r}
 +0.798\sigma^2\left(
 \frac{\zeta(\sqrt{\sigma^2+b^2})}{b}
 +\int_{0.636\sigma}^{b}\frac{\zeta(\sqrt{\sigma^2+t^2})}{t^2}\,dt
                         \right).
\end{equation}
Use Lebesgue measure $dJ=du\,dv'$ on the triangle of intervals
$J=(u,v')\subset(0,1)$. Let $A_J=\mathbf1_{\{f\in J\}}$,
$\ell_J=\int_J dw/I(w)$ and $E_w=\{f>w\}$. Then
\[
 \int \mathbf1_J(y)\mathbf1_J(w)\,dJ=h(y,w),\qquad
 \int_{J\ni w}\ell_J\,dJ=I(w),\qquad
 P C_\sigma(r)=\int\|G_b*A_J\|_2^2\,dJ .
\]
The second identity follows from \eqref{su:tl:bridge}. For $t>0$ put
\[
 B_t(w)=|\nabla(G_t*\mathbf1_{E_w})|,\qquad
 M_t(J)=\int_J B_t(w)\frac{dw}{I(w)},\qquad
 d(t)=1-\frac1P\int_0^1\int B_t(w)\,dx\,dw .
\]
Here $d$ is continuous and nondecreasing. Indeed the gradient is
a convolution of $D\mathbf1_{E_w}$ for almost every $w$,
and $\int_0^1 P(E_w)\,dw=\int|\nabla f|$ by coarea.
Also $0\le d(t)\le\zeta(\sqrt{\sigma^2+t^2})$ by the layer
representation of $f$ and the triangle inequality.

By coarea and \eqref{su:tl:bv} we have
\[
 0\le\sigma M_t(J)
 \le G_t*\left(A_J\frac{\sigma|\nabla f|}{I(f)}\right)
 \le G_t*A_J.
\]
The integral of $G_t*A_J-\sigma M_t(J)$ over $x,J$ is at most
$0.627\sigma P d(t)$. To see this, integrate first over the intervals
containing a given $w$. This gives the weight
$w(1-w)/I(w)$ against the nonnegative measure
\[
 f_{\#}\big(I(f)\,dx\big)-\sigma\left(\int B_t(w)\,dx\right)dw,
\]
where $f_{\#}$ denotes the pushforward. The measure is nonnegative by
\eqref{su:tl:bv}, coarea and contraction, and its mass is at most
$\sigma P d(t)$. The estimate follows from \eqref{su:tl:bridge}.

Take a partition $0.636\sigma=t_0<t_1<\cdots<t_N=b$,
allowing $N=0$ in case of equality. To bound $\int\|G_b*A_J\|_2^2\,dJ$, we
replace $G_{t_0}*A_J$ by $\sigma M_{t_0}(J)$. We then smooth to scale $b$
by convolution with $G_{\sqrt{b^2-t_0^2}}$, using the identity at zero
variance.
Since both functions lie in $[0,1]$, the decrease is at most
$2\cdot0.627\sigma P d(t_0)$. At each subsequent step we use
\[
 M_{t_{i+1}}(J)\le G_{\sqrt{t_{i+1}^2-t_i^2}}*M_{t_i}(J),
 \qquad M_{t_i}(J)\le\frac{\ell_J}{\sqrt{2\pi}\,t_i}.
\]
The second inequality uses the integral of the positive part of
a directional Gaussian derivative to bound $B_{t_i}(w)$.
After smoothing both sides of the first inequality to scale $b$,
the loss in the integrated squared norms, with the factor
$\sigma^2$, is bounded by
\[
 \frac{2\sigma^2 P}{\sqrt{2\pi}\,t_i}
                    (d(t_{i+1})-d(t_i)).
\]
We bound the sum of the two functions by twice
$\ell_J/(\sqrt{2\pi}t_i)$ and integrate the difference using
$\int_{J\ni w}\ell_J\,dJ=I(w)$.

At the terminal scale Cauchy--Schwarz gives
\begin{align*}
 \int\|M_b(J)\|_2^2\,dJ
 &\le \int\ell_J\int_J\|B_b(w)\|_2^2\,\frac{dw}{I(w)}\,dJ
 =\int_0^1\|B_b(w)\|_2^2\,dw
 \le\frac{P}{\sqrt{2\pi}\,r}.
\end{align*}
For the last step use
$\|B_b(w)\|_2^2=\int \nabla(G_r*\mathbf1_{E_w})\cdot
dD\mathbf1_{E_w}\le P(E_w)/(\sqrt{2\pi}\,r)$.
Since $2\cdot0.627\cdot0.636<0.798$, we can sum the losses
and pass to the Riemann--Stieltjes integral. Integration by parts
in $d(t_0)/t_0+\int_{t_0}^b t^{-1}\,d d(t)$ gives
$d(b)/b+\int_{t_0}^b d(t)\,dt/t^2$. This proves \eqref{su:tl:band}.

Let $\Lambda=\max(1,(\delta_0/\sigma)^{1/2})$.
We show that if $0<\sigma\le0.1202$ and
$\zeta(t)\le\Lambda U(t)$ for all $t>\sigma$, then
$\zeta(\sigma)<\Lambda U(\sigma)$. By continuity, this proves
\eqref{su:tl:bound}. If the bound failed, the supremum of the scales at
which it fails would contradict the strict inequality there. Indeed
$U(t)=1$ for $t\ge0.1202$, and
the multiplier on the right of \eqref{su:tl:bound} is nonincreasing.

Integrating the three branches of $U$ gives
\[
 \mathcal H(b)=\frac{U(b)}b+\int_0^b \frac{U(t)}{t^2}\,dt
 =
 \begin{cases}
  240b&b\le 0.04,\\
  72\sqrt b-4.8&0.04\le b\le 24^{-2/3},\\
  3\cdot24^{2/3}-4.8&b\ge 24^{-2/3}.
 \end{cases}
\]
Since $z\mapsto U(\sqrt z)$ is Lipschitz with constant $120$,
the parentheses in \eqref{su:tl:band} are bounded by $\Lambda$ times
\[
 \mathcal H(b)+120\big(\sigma/0.636-\min(0.636\sigma,0.04)\big).
\]
The subtracted term comes from integrating $U(t)/t^2$
from zero to $0.636\sigma$.

We need a sharper bound on the variance term in
\eqref{su:tl:heatcomp}. Assume $L>1.6\sigma$ and put $r_j=L/\sqrt j$.
In terms of the Hermite coefficients,
\[
 \frac{\operatorname{Var}|A|}{(2\pi)^{3/2}L^3P}
 =\frac1P\sum_{j=1}^\infty j^{-3/2}
          \langle c_j,G_{r_j}*c_j\rangle .
\]
For $i\le j$ we have
$\langle c_i,G_{r_i}*c_i\rangle\le\langle c_i,G_{r_j}*c_i\rangle$
by the Gaussian semigroup. All these quadratic forms are nonnegative.
Summing at the common radius $r_j$ and using the Hermite expansion
of $h$ therefore gives
\[
 \sum_{i\le j}\langle c_i,G_{r_i}*c_i\rangle
 \le \sum_{i\ge1}\langle c_i,G_{r_j}*c_i\rangle
 =P C_\sigma(r_j).
\]
Since $i^{-3/2}=\sum_{j\ge i}(j^{-3/2}-(j+1)^{-3/2})$,
Tonelli's theorem gives
\[
 \frac{\operatorname{Var}|A|}{(2\pi)^{3/2}L^3P}
 \le \sum_{j\ge1}\big[j^{-3/2}-(j+1)^{-3/2}\big] C_\sigma(r_j).
\]
For $r_j\ge\sigma$, use \eqref{su:tl:band} with
$\mathcal H(b)\le3\cdot24^{2/3}-4.8$ and omit the negative correction.
For $r_j<\sigma$ use $C_\sigma(r_j)\le0.565\sigma$ from
\eqref{su:tl:projection}. In both cases
\[
 C_\sigma(r_j)\le\sigma^2
 \left(\frac{0.565\sqrt{j}}{L}+
                \Lambda(16.1+151\sigma)\right).
\]
Indeed $0.798(3\cdot24^{2/3}-4.8)<16.1$ and $0.798\cdot120/0.636<151$.
The weights sum to one and
\[
 \sum_{j\ge1}\big[j^{-3/2}-(j+1)^{-3/2}\big]\sqrt j
 =\sum_{j\ge1}\frac{j^{-2}}{1+\sqrt{1-1/j}}
 \le 1+(2-\sqrt2)(\pi^2/6-1).
\]
After multiplication by $0.565$ this is less than $0.78$.

The same Hermite expansion gives a second estimate without summing over the
individual degrees. We use $L^2$ contraction and bound $j^{-3/2}$ by
$3^{-3/2}$ for all degrees from three onwards.
At threshold $z=\Phi^{-1}(f)$ the first two coefficients are
$-\phi(z)$ and $-z\phi(z)/\sqrt2$, by integration by parts.
Since $1+z^2/2\le e^{z^2/2}$, Parseval gives
\[
 \sum_{j\ge1} j^{-3/2}c_j^2
 \le 3^{-3/2} f(1-f)+(1-3^{-3/2})\,I(f)/\sqrt{2\pi}.
\]
Integrating and applying \eqref{gauss:var} and \eqref{su:tl:bv}
bounds $\operatorname{Var}|A|/(L^3\sigma P)$ by
$2\pi[1+(\sqrt2-1)/\sqrt{27}]<6.8$. Thus
\begin{equation}\label{su:tl:vbound}
 \frac{\operatorname{Var}|A|}{P\sigma^2}
 \le\min\{16L^2(0.78+\Lambda L(16.1+151\sigma)),\,6.8L^3/\sigma\}.
\end{equation}

For $m=2/(r+T)$, $b=r/\sqrt2$, put
\[
 D=0.399(1/r-m)+m\min(0.399,0.90 U(T),1.16 U(T/\sqrt2)).
\]
By \eqref{su:tl:translation}--\eqref{su:tl:projection} and
\eqref{su:tl:band}, $R_\sigma(r)/(\Lambda\sigma^2)$ is at most
the minimum $M$ of
\begin{align*}
 M_1&=0.465rU(\sqrt{\sigma^2+0.36r^2})/\sigma^2,\\
 M_2&=D+0.627 U(\sqrt{\sigma^2+r^2})/\sigma,\\
 M_3&=0.565/\sigma,\\
 M_4&=D+0.798\left(\mathcal H(b)
      +120\big(\sigma/0.636-\min(0.636\sigma,0.04)\big)\right).
\end{align*}
Use $M_4$ only for $r\ge0.901\sigma$, which ensures
$b\ge0.636\sigma$. All bounds on $\zeta$ involve strictly larger scales. In
forming the upper bounds for
$R_\sigma/(\Lambda\sigma^2)$ one uses $\Lambda\ge1$ on the
terms independent of $\zeta$. In $M_2,M_4$ we round $1/\sqrt{2\pi}$ upwards
since $1/r-m\ge0$.
For $0<r\le1$ we use $k(a)r^a\le W(r)$, with
\[
 W(r)=\max(3,3(3r)^{0.03}).
\]
Indeed $k(0)=3$ and
$(\log k)'(a)\le4/3-\frac12\log2+\frac12\psi(3/2)<1.02$,
where $\psi=\Gamma'/\Gamma$ and
$\psi(3/2)=2-\gamma-2\log2$, with $\gamma$ Euler's constant.
Hence $k(a)r^a\le 3\exp(a(1.02+\log r))$, and we may
maximize the latter at the endpoints. Also $(s-2)/2\ge0.485$.
For fixed $1.6\sigma<L\le1$, \eqref{su:tl:heatcomp} thus gives
\begin{equation}\label{su:tl:super}
 \frac{\zeta(\sigma)}{\Lambda\sigma^2}
 \le\frac{E_L+\displaystyle\int_0^L W(r)
             (1-r^2/L^2)^{0.48}M\,dr/r}{1-1.6\sigma/L}.
\end{equation}
Here \eqref{su:tl:vbound} allows us to take
\[
 \Lambda E_L=L^{-2}+0.30+\frac{C_\sigma^*}{5.92}
 \min\{16L^2(0.78+\Lambda L(16.1+151\sigma)),\,6.8L^3/\sigma\}.
\]

For $0<\sigma\le10^{-3}$ take $L=0.20/\sqrt\Lambda$. In the integral of
\eqref{su:tl:super} increase the cutoff to $0.20$, so $W=3$.
On $(0,r_0)$ with $r_0=0.4\sigma^{2/3}$ use $M_1$ and
$U(t)\le120t^2$. Above $r_0$ use $M_4$, bounded by
\[
 \frac{\min(0.399,1.16 U(r/\sqrt2))}r
 +0.798\mathcal H(r/\sqrt2)
 +\frac{0.399\sigma^2}{2r^3}
 +120\left(\frac{1.16\sigma^2}{r}+\frac{0.798\sigma}{0.636}\right).
\]
Indeed $1/r-m\le\sigma^2/(2r^3)$, and
$U(T/\sqrt2)\le U(r/\sqrt2)+120\sigma^2$.

The sum of the first two terms is at most
\[
 \begin{cases}
 205.1r & 0<r\le0.057,\\
 65\sqrt r-3.83 &0.057<r\le0.084,\\
 0.399/r+48.4\sqrt r-3.83 &0.084<r\le0.20.
 \end{cases}
\]
Use $\mathcal H(b)\le240b$ everywhere and
$\mathcal H(b)\le72\sqrt b-4.8$ for $b\ge0.04$.
For the first term use $1.16\cdot60r$,
$1.16\cdot24\sqrt r/2^{3/4}$ and $0.399/r$, respectively.
The three integrals against $3(1-25r^2)^{0.48}\,dr/r$
are at most $34.62$, $14.52$ and $31.99$, with sum below $81.2$.
To see this, integrate the majorant
$(1-x)^{0.48}\le1-0.48x-0.1248x^2$ at $x=25r^2$ termwise.
For negative logarithmic coefficients use
$\log(v/u)\ge2(t+t^3/3)$ with $t=(v-u)/(v+u)$ on $[u,v]$,
and enclose square roots to $10^{-6}$ by squaring.

The combined contribution from the interval below $r_0$ and the remaining
two terms above it is at most
\begin{equation}\label{su:heat:remainder}
 3\cdot0.465\cdot120(r_0+0.12r_0^3/\sigma^2)
 +\frac{0.399\sigma^2}{2r_0^3}
 +120\left(\frac{3.48\sigma^2}{r_0}
 +\frac{3\cdot0.798\sigma}{0.636}\log\frac{0.20}{r_0}\right).
\end{equation}
It remains to show that adding $E_L+960\sigma\sqrt\Lambda$ to this
expression gives a sum below $38.8$. For $\delta_0\le\sigma\le10^{-3}$,
use $\Lambda=1$ and
$E_L\le25.3+0.64\cdot4.031 C_\sigma^*/5.92$.
The resulting sum is convex in $\log\sigma$. Indeed the only
term requiring a check is $\sigma\log(0.20/r_0)$, whose second
derivative in this variable is
$\sigma(\log(0.20/r_0)-4/3)>0$.
At the endpoints the sum is below $37.2$ and $38.4$, respectively,
using $\ell<13.411,8.806$ and
$\log(0.20/r_0)<6.99,3.913$, respectively.

For $\sigma\le\delta_0$ both \eqref{su:heat:remainder} and
$\sigma\sqrt\Lambda$ are increasing, so their combined contribution,
including the factor $960$, is below $4.5$.
With $z=\log(\delta_0/\sigma)$ we have $\ell\le14+z$ and
\[
 E_L\le25.3+\frac{0.64\cdot4.001}{5.92}
 (17.7+1.13z+0.003z^2)e^{-3z/4}<33
\]
by differentiation. This proves the strict comparison for scales up to
$10^{-3}$.

For $10^{-3}\le\sigma\le0.1202$ we have $\Lambda=1$. We partition the scale axis at
$10^{-3}(1.02)^i$, $0\le i\le242$. On each successive interval $[l,h]$ with
initial index $i$, we take $L=0.20$ if
$l<0.05$ and $L=0.45$ otherwise. Then $L>1.6h$.
Since $\ell<8.81-0.0198i$, convexity in $i$ and evaluation at the endpoints
$0,241$ give $C_\sigma^*\le12-0.021i$.
We partition the radial axis at $1.01^{-j}$, $0\le j\le1852$.
On each rectangle $[l,h]\times[x,y]$ let $\overline M$
be the minimum of the four upper bounds for $M_1,\ldots,M_4$
obtained by taking the larger endpoint value of each positive
factor. For $1/r-m$ we evaluate $2\sigma^2/(r(r+T)^2)$ at $(h,x)$, and for
$m$ we use $(l,x)$. In $M_4$ the difference involving
$\sigma$ increases in $\sigma$. Omit $M_4$ unless $x\ge0.901h$.

Numerically, on each of these $242$ intervals,
\begin{equation*}
 \begin{aligned}
 &L^{-2}+0.30002+
 \frac{12-0.021i}{5.92}
 \min\{16L^2(0.78+16.1L+151Lh),6.8L^3/l\}\\
 &\quad+0.01\sum_{[x,y]:x<L}
 W(y)(1-x^2/L^2)^{0.48}\overline M\\
 &\qquad <0.996(1-1.6h/L)\min(120,24/\sqrt h,1/h^2).
 \end{aligned}
\end{equation*}
Since all exponents are rational, integer powers and division give
enclosures in units of $10^{-24}$. The ratios to the last line with the
factor $0.996$ omitted are at most $0.995026$ for
$L=0.20$ and $0.972843$ for $L=0.45$.
Since $\log(1.01)<0.01$, the sum majorizes the integral
in \eqref{su:tl:super} except for the tail below $10^{-8}$,
whose contribution is less than $0.00002$ by $M_1$. The last minimum
bounds $U(\sigma)/\sigma^2$ from below. This proves the strict comparison
on the remaining scales and completes the proof.
\end{proof}

\subsection{Perimeter bounds up to the singular exponent}\label{su:sec9}

\begin{numericallemma}\label{su:tf:upper}
Let $2.70\le s\le2.97$. There is no minimizer for $n\ge3$.
Every minimizer with $t\ge t_s$ satisfies $p<\sigma$.
\end{numericallemma}
\begin{proof}
With the normalization of Section~\ref{su:sec8}, we use
$\epsilon$ for the standard deviation in the smoothing estimates,
reserving $\sigma=2^{1/3}$ for the perimeter ratio.
We measure curvatures in the units of $\mathcal F=P+\alpha D_s$. The proof
combines an estimate
for random sets of variable volume, a modification of the
screened inequality of Lemma~\ref{mid:screenlemma}, and a test of the
first variation on the original surface. In the first variation we use a
signed radial function, retain the curvature in the angular integral and
allow the multiplier of the Euler equation to
depend on it.

By \eqref{main:nstar} we have $n(t_s)\ge\sqrt2$.
Suppose there is a minimizer $E$ at
volume $v=nV_0$ with either
\[
 \sqrt2\le n\le3,\quad p\ge\sigma,\qquad
 \text{or}\qquad n\ge3.
\]
We first consider $0.03\le a\le0.30$. The comparisons
\eqref{su:tf:balls}, \eqref{su:tf:screen} and \eqref{su:tf:test}
also hold for $0<a\le0.30$ under the stated trial and
volume hypotheses. In particular, for positive delay the screened
comparison requires \eqref{su:tf:mean}.
The lower cutoff in $a$ enters the numerical bounds for
smoothing and curvature and the finite verification.

With $B_a$ from Lemma~\ref{mid:edge}, comparison with $j$
equal balls gives
\begin{equation}\label{su:tf:balls}
 S_0\le B_a(z),\qquad z=3(j/n)^{1/3},\quad j\ge1 .
\end{equation}
Choose $j$ nearest on a logarithmic scale as in the proof of
\eqref{su:tl:bal}. For $n\ge4$ and $n\ge8$ one may use
$|\log(z/3)|\le\log(5/4)/6$ and $\log(9/8)/6$, respectively.
The second derivative of $B_a(3e^t)$ is at most $4.1$ on
$|t|\le0.038$, which gives $S_0\le3.003$ and $S_0\le3.001$
in these cases.

For the random set $A$ in
\eqref{su:tl:levels}, take $L=D\epsilon$, $D>1.6$, and use
\eqref{su:tl:associate} with interaction cutoff $\epsilon^2/2$.
Since $\mathbb E P(A)\le2P$, we can use the Hermite expansion
in the proof of \eqref{su:tl:heatcomp}, here with the volume
error of \eqref{su:tl:associate}. The spectral argument requires
only $s>2$ and the proof of \eqref{su:tl:band} is independent
of $s$ and of the upper cutoff on the smoothing length.
This gives, for $0<\epsilon\le1/8$,
\begin{align}
 (1-1.6/D)\zeta(\epsilon)
 &\le D^{-2}+\epsilon^2+
 \big[5.3+4.6\log(2/\epsilon^2)\big]\frac{\operatorname{Var}|A|}{vP}
 \notag\\
 &\quad+\int_0^D k(a)(\epsilon y)^a
    (1-y^2/D^2)^{0.35} R_\epsilon(\epsilon y)\frac{dy}{y}.
 \label{su:tf:iterate}
\end{align}
Here and below we use $C_\epsilon,R_\epsilon$ of
Section~\ref{su:sec8} with smoothing length $\epsilon$.

For the variance we apply the summation by parts of Section~\ref{su:sec8}
and group the terms in dyadic intervals to obtain
\begin{align}
 \frac{\operatorname{Var}|A|}{(2\pi)^{3/2}L^3P}
 &\le\sum_{m\ge1}\big[m^{-3/2}-(m+1)^{-3/2}\big] C_\epsilon(L/\sqrt m)
 \notag\\
 &\le\sum_{k\ge0}(2^{-3k/2}-2^{-3(k+1)/2})
                 C_\epsilon(2^{-(k+1)/2} L).
 \label{su:tf:variance}
\end{align}
Indeed $C_\epsilon$ is nonincreasing by its expansion as
a sum of Gaussian quadratic forms. On $2^k\le m<2^{k+1}$
we use $L/\sqrt m\ge 2^{-(k+1)/2}L$.

For $\epsilon_*=2^{-50}$ the bounds needed below are
\begin{equation}\label{su:tf:loss}
 \zeta(\epsilon)\le C_\ell\epsilon
 \qquad (\epsilon_*\le\epsilon\le\ell/\sqrt8)
\end{equation}
for the seven lengths $\ell_i$ and constants $C_{\ell_i}$ defined by
\[
 \begin{aligned}
 10^6(\ell_i)_{i=1}^7&=(30,100,500,2000,6000,15000,24000),\\
 10^5(C_{\ell_i})_{i=1}^7&=(220,720,3600,14300,42300,110000,178000).
 \end{aligned}
\]
For smaller positive lengths we use $\zeta(\epsilon)\le150\epsilon$. This
follows from the proof of \eqref{su:tf:iterate} with $L=\sqrt{2\epsilon}$,
the variance bound \eqref{su:tl:levels} and the estimate
\eqref{gauss:cost} for the full interaction increase.
Since $a\ge0.03$ and $\Gamma(1+a/2)\le1$ by log convexity,
the coefficient in \eqref{gauss:cost} is less than $81$.
The variance error divided
by $\epsilon$ is at most
$5[5.3+4.6\log(2/\epsilon^2)]\epsilon^{3/2}<1$
using $v\ge\sqrt2 V_0$. Together these estimates give the stated bound.

To verify \eqref{su:tf:loss}, for $y\ge1$ set $T_j=\epsilon\sqrt{1+y^2/j}$,
$m=2/(\sqrt{y^2+2}+y)$ and let $J_y$ be the smaller of
\[
 0.627\zeta(T_1),\qquad
 0.798\left[
 \frac{\sqrt2\,\zeta(T_2)}{y}
 +\int_{0.636}^{y/\sqrt2}\zeta(\epsilon\sqrt{1+t^2})
                   \frac{dt}{t^2}\right].
\]
Then \eqref{su:tl:translation}, \eqref{su:tl:subtract},
\eqref{su:tl:projection} and \eqref{su:tl:band} give, by monotonicity of $\zeta$,
\begin{align*}
 C_\epsilon(\epsilon y)/\epsilon
 &\le\min\{0.565,\,0.399/y+J_y\},\\
 R_\epsilon(\epsilon y)/\epsilon
 &\le\min\big\{0.665y\zeta(T_2),\
 J_y+0.399(1/y-m)+m\min(0.399,0.90\zeta(\sqrt2\,T_2))\big\}.
\end{align*}
The bounds $0.565$ and $0.665y\zeta(T_2)$ also hold for
$0<y<1$. The estimate $k(a)\le3.1\cdot 2^{1.5a}$ follows from
log convexity of $\Gamma$ at $3/2$. Indeed the digamma value
$\psi(3/2)=2-\gamma-2\log2$ is below $0.06$, since
$\gamma\ge\sum_{i=1}^{30}i^{-1}-\log31>0.56$.
Thus $\Gamma((3-a)/2)\ge \frac12\sqrt\pi e^{-0.009}$.
Now use $(1+a)(1+a/3)2^{-a/2}\le 2^{1.5a}$.

Take $q=2^{1/32}$. Starting with $Z_i=1$ for $i<96$,
define $Z_i$ successively for $96\le i\le1600$ as the minimum
of $Z_{i-1}$ and the upper sums for the right side of
\eqref{su:tf:iterate} divided by $1-1.6/D$, with
$\epsilon=q^{-i}$ and $D=q^p$ for $32\le p\le i$.
In these sums replace each $\zeta(q^{-j})$ by $Z_j$. On $(0,1)$ use
$R_\epsilon(\epsilon y)/\epsilon\le0.665y\zeta(q^{-i+10})$
and replace $y^a$ by one. For $q^{j-1}\le y\le q^j$,
$1\le j\le p$, use the left endpoint in decreasing factors,
in particular in $m$, $1/y-m=m^2/(2y)$, $1/y$ and the
weight $(1-y^2/D^2)^{0.35}$. Use the right endpoint for
$y^a$ and in all arguments of $\zeta$. In the integral in
$J_y$ subdivide at $q^k/\sqrt2$ for $1\le k\le j$, using
the right endpoint in the argument of $\zeta$ and integrating
$t^{-2}$ exactly. Monotonicity allows us to round the arguments of $\zeta$
up to grid points. The corresponding indices are all smaller than $i$.
Taking the minimum with $Z_{i-1}$ is justified by
the same monotonicity and allows rounding to any larger grid
point if the comparison is inconclusive. For $3.1(2^{1.5}\epsilon q^j)^a$ it suffices
to use $a=0.02$ or $0.30$ according to the sign of the
logarithm of the base. Use $\log q<0.6932/32$.
In \eqref{su:tf:variance} sum the dyadic weights exactly on
the tail where $2^{-(k+1)/2}D<1$, using
$C_\epsilon\le0.565\epsilon$. For the other terms the
arguments divided by $\epsilon$ are already grid points.
Use $(2\pi)^{3/2}/v<2.67$ and $\log2<0.6932$ in the
variance term. The recursion gives $\zeta(q^{-i})\le Z_i$.
For $1\le k\le7$ the numerical inequalities are
\[
 10^5\max_{\substack{96\le i<1600\\q^{-i-1}\le\ell_k/\sqrt8}}
 q^{i+1}Z_i
 \le (220,717,3599,14288,42299,109896,177366)_k .
\]
All roots in these sums can be enclosed by integer powers
in units of $10^{-37}$. An upper bound for the minimum requires only a
subset of the values of $p$. Starting with $p_*=64$, at step $i$ we test
$p_*-4,\ldots,p_*+5$ and $i-120,i-100,i-80$
in $[32,i]$. We take the first index giving the smallest sum as the
next $p_*$ and reset it to $64$ if no sum is less than one.
The smaller of one and the least of these upper sums bounds $Z_i$ even
if it exceeds the preceding bound. It can be used at later
steps since all sums are nondecreasing in their inputs.
On $[q^{-i-1},q^{-i}]$ use
$\zeta(\epsilon)/\epsilon\le q^{i+1}Z_i$, proving
\eqref{su:tf:loss}.

For the angular deficit $\delta$ of Lemma~\ref{gauss:lemma}, write
$\chi(x,r,\omega)=\mathbf1_E(x-r\omega)$ as in
\eqref{mid:surface}.
With $b=1$ and $\nu=0,3/2$, \eqref{gauss:moment} gives
the following bounds on $(0,\infty)$,
\begin{align}
 \int \ell^{-1} e^{-(r/\ell)^2}\delta(r)\,dr
 &\le 0.3134\,\ell\,C_\ell\qquad(10^6\ell\ge100),\label{su:tf:gauss}\\
 \int \ell^{1/2} r^{-3/2} e^{-(r/\ell)^2}\delta(r)\,dr
 &\le 1.26\,\ell\cdot 0.005\qquad(10^6\ell=30).\notag
\end{align}
Indeed $\sqrt{2\pi}/8<0.3134$ and
$\Gamma(1/4)=4\Gamma(5/4)\le4$ by log convexity.
For $\nu=3/2$ the part of the beta integral with $t<\epsilon_*$
requires the bound $150$ in place of $C_\ell$.
The fraction of the integral of $z^{-1/4}/(z+\ell^{-2})$
where $z+\ell^{-2}>1/(8\epsilon_*^2)$ is at most
\[
 \frac4{\Gamma(3/4)\Gamma(1/4)}
 \left(\frac{\ell^2}{8\epsilon_*^2}-1\right)^{-1/4}
 <10^{-5}.
\]
Thus one can use $0.005$ in place of $C_\ell=0.0022$,
since $0.0022+150\cdot10^{-5}<0.005$.

For the mean curvature we have
\begin{equation}\label{su:tf:Hrange}
 \begin{aligned}
 0.03\le a\le0.07&\ \Longrightarrow\ -350<H<105,
  \qquad H>-110\ \text{if }n\le8,\\
 0.07\le a\le0.30&\ \Longrightarrow\ -180<H<50,
  \qquad H>-50\ \text{if }n\le8.
 \end{aligned}
\end{equation}
The upper bound follows from \eqref{su:tf:pressure} and
$S_0\le3.04$. If $n\le8$, rearrangement gives
$\varphi\le4\pi\alpha n^{a/3}/a\le2(1+a)(3+a)/a$.
The lower bounds then follow from $\lambda\ge3/a+2$.

For the other volumes fix $x\in\partial E$ and let
$U=E\cap B_r(x)$, $\mu=|U|$, $0<r\le1$.
Removing $U$ and rescaling the remainder gives, for almost
every $r$,
\[
 P(E;B_r(x))+\int_U\varphi-\alpha D_s(U)
 \le\mu'+d\mu,\qquad d=(1+a/3)S .
\]
The larger of the two exponents under volume dilation is $1+a/3$,
and $1-(1-\mu/v)^{1+a/3}\le (1+a/3)\mu/v$. Thus
$d-\lambda=(1+a)u/3<2$. Dropping the nonnegative
interaction loss and applying isoperimetry to $U$ gives
$2\rho'\ge1-d\rho/3$ for $\rho=(\mu/V_0)^{1/3}$.
When $a\ge0.07$, $d<48$, so $\rho(1/2)>0.061$.
Integration gives an admissible radius $1/2<r<1$ at which $\mu'/\mu\le17$.
At this radius use
$\alpha D_s(U)/\mu\le2\pi\alpha/a$ and the potential modulus
\eqref{mid:modulus} to obtain
\[
 \varphi(x)-\lambda\le 2+17+\frac{2\pi\alpha}a+
 \frac{4\pi\alpha}{a(1-a)}<180 ,
\]
since $\alpha<0.56$. For $a\le0.07$ use $d<105$ and
$\alpha<0.50$, which give $\rho(1/2)>0.028$. We can
replace $17$ by $22$ and $180$ by $350$.
This proves \eqref{su:tf:Hrange}.

For the screened test we also need
\begin{equation}\label{su:tf:mean}
 \int_{\partial E}H_+\,dS<4.7P .
\end{equation}
We verify this below by a preliminary test independent of the
screened inequality.

Apply Lemma~\ref{mid:screenlemma} with the profile
\eqref{mid:profile}, $b,c,e>0$ and
\[
 (\tau,z_1,z_2,z_3)=\kappa(1.31,1.833,4.5,10.5),\qquad
 \kappa>0,\quad c_1,c_2,c_3\ge0 .
\]
Take a finite delay subject to \eqref{mid:time} with $m=4.7$
when positive, using \eqref{su:tf:mean}. In
\eqref{mid:rate} and \eqref{mid:lmt} use the positive-delay
formulas even at $b_0=0$. Thus $x=Zb_0$ and
$\rho=d_{ij}e^{-x}$ for every pair.

Assume $\kappa^2(f(0)+G)\le1$ and $\psi(-\tau)\ge D/\tau$.
The interior weight in $\psi$ is nonnegative, so
$\psi$ is convex with slopes at most $M$.
Choosing $B_*=\psi(-\tau)$ gives
\[
 \Psi(h)=\max\{\psi(-\tau),\psi(\max\{h,-\tau\})\}.
\]
It is convex with slopes in $[0,M]$, since to the right of
$-\tau$ we take the maximum with the horizontal line through
$(-\tau,\psi(-\tau))$ and extend by that constant to the left.
In particular \eqref{mid:screen} gives
\begin{equation}\label{su:tf:screen}
 d_\kappa+\frac{2\pi}v\int_{\partial E}\Psi(H)\,dS
 \ge 2\pi\big[2(f(0)+G)-D-T/n\big].
\end{equation}
Thus a point off the contact set contributes the value at $-\tau$,
even when that value is smaller than $\psi(0)$.

For the screened test set
\begin{align*}
 A&=\tfrac12\left((2-a)/(\mathrm e\kappa)\right)^{2-a},\\
 F(r)&= A(R^a-r^a)/a+
     \frac{(1+\kappa R)e^{-\kappa R}
                     -(1+\kappa r)e^{-\kappa r}}{2\kappa^2},
                      \qquad 0<r<R,\\
 B&=2\pi\left[D-2(f(0)+G)+T/n+
     \frac{1-(1+\kappa R)e^{-\kappa R}}{\kappa^2}\right],
 \qquad C(h)=2\pi\Psi(h).
\end{align*}
Extend $F$ by zero for $r\ge R$. In the preliminary test assume
\eqref{su:tf:mean} fails and use instead
\[
 A=1,\qquad F(r)=(R^a-r^a)_+/a,\qquad
 B=0,\quad C(h)=0.25(h_+-4.7).
\]
In both cases let $N$ be a nonnegative combination
of the kernels in \eqref{su:tf:gauss} and let $D_N$ denote the
resulting bound for $\int N\delta$. In the angular integral
use $N$ only on $(0,R)$, which is permissible since
$\delta\ge0$. Let $J$ be a continuous piecewise affine
function on $[0,R]$ with $J(0)=J(R)=0$. We impose no sign restriction on
$J$. For a prescribed $h$ choose real $q,\beta$
satisfying
\begin{equation}\label{su:tf:q}
 \beta\ge0,\qquad \beta+q\alpha R^{a-3}\ge0.
\end{equation}
Use the angular functions of Lemma~\ref{mid:paired} and set
\begin{align*}
 X&=J/r-J'-q\alpha r^{a-1}-\beta r^2,\qquad
 Y=F+N+hJ,\qquad Z=J'-3J/r,\\
 \mathcal I(h,q,\beta)
 &=\pi\left[D_N+\int_0^R(F+hJ)\,dr-\tfrac23\beta R^3
             +\int_0^R\mathcal R(X,Y,Z)\,dr\right].
\end{align*}
Put $D_a=(2\pi\alpha R^a-3)/a$ and
$\widehat\lambda=1+((3+a)S_0-(1+a)u)/3-D_a$.
For every continuous choice of admissible multipliers depending
on $h$, there is some $h$ in the range of $H$ for which
\begin{equation}\label{su:tf:test}
 0\le \mathcal J=
 \frac{2A}\alpha(S_0-u-D_a)+B+
 u\big[C(h)+q(\widehat\lambda-h)+\beta v+
                            \mathcal I(h,q,\beta)\big]
\end{equation}
holds. Piecewise choices in the preliminary test are justified
below.

To prove the inequality, put $h=H(x)$ and $z=\omega\cdot\nu(x)$.
Adding \eqref{mid:bulk} to \eqref{su:tf:screen} cancels
$d_\kappa$. Substituting $F(0)$ gives
\[
 \frac1v\int_{\partial E}\left(C(H)+\int Fz\chi\,d\omega\,dr\right)dS
 \ge-\frac{2A}\alpha(S_0-u-D_a)-B .
\]
In the preliminary test the same bound follows directly from
\eqref{mid:bulk} since the average of $C(H)$ is nonnegative
under the assumed failure of \eqref{su:tf:mean}.
In the flux integral with measure $\chi\,d\omega\,dr\,dS(x)$ add
\[
 J/r-J'+hJz+(J'-3J/r)z^2 .
\]
Its integral is zero by the surface divergence identity
\eqref{mid:surface}. Linearity permits either sign of $J$.
First truncate $N$ away from zero. Adding $Nz$ to the integrand
changes the unnormalized flux by
$\pi P\int_0^R N(1-\delta)\,dr$.
Thus, after subtracting $\pi P\int_0^R N\,dr$ from the
modified flux, the correction needed is at most $\pi P D_N$.
Write $C(h)=(C(h)-qh)+q(\lambda-\varphi(x))$ by
\eqref{su:tf:pressure}, and add $\beta(v-\int\chi r^2\,dr\,d\omega)$
at each boundary point. By \eqref{su:tf:q} the omitted integrand
on $r>R$ is nonpositive. Integration of the positive part on
the remaining spheres gives the upper bound
$\pi[D_N+\int_0^R(\mathcal Q-N)\,dr]$ for the angular cost.
After subtraction of $2X+Y+2Z/3$ in this integral, $2\pi q\alpha R^a/a$
cancels against the corresponding term in $q\lambda$, and $J'$ integrates
to zero. This gives \eqref{su:tf:test}. One may first truncate
$N$ away from zero, then pass to the limit since $\mathcal R$
decreases as $N$ increases and is integrable with $N=0$.
For the preliminary test take $J=0$, $\beta=0$ and choose
$q=0$ or $0.25$ according as $h\le0$ or $h>0$.
Then $C(h)-qh=-1.175$ in both cases, so that no continuity
of the choice is needed.

In all three volume comparisons the radial functions stay
fixed as $h$ varies, as in Lemma~\ref{num:compact}.

Set $R=1.58$ and $S_0=3.04$. In the order of
\eqref{su:tf:loss} take the weights $(4,4,4,4,4,0.65,1.75)$,
with the singular kernel at the first length. In fact
$Y=F+N>0$, $X=-q\alpha r^{a-1}\le0$, $Z=0$, and
\[
 \mathcal R(X,Y,0)=
 \begin{cases}X^2/Y,&-X\le Y,\\ -2X-Y,&-X\ge Y.\end{cases}
\]
Thus the expression is independent of the curvature. For each $q\in\{0,1/4\}$
the right side of \eqref{su:tf:test} is a concave quadratic
or an affine function of $u$. With $C(h)-qh=-1.175$ we use
\begin{equation}\label{su:preliminary}
 \max_{\substack{0.03\le a\le0.30,\ 0\le u\le4.5\\ q=0,1/4}}
       \mathcal J<-0.21 .
\end{equation}
Here the angular costs are those of \eqref{su:tf:gauss}.
This proves \eqref{su:tf:mean} independently of any positive delay.

For $0.03\le a\le0.30$ the four closed intervals indexed by
$i=0,3,4,8$ are $[\sqrt2,3]$, $[3,4]$, $[4,8]$ and
$[8,\infty)$ for $n$. We take $1.8\le u\le4.5$ with
$u\ge w=3(2/n)^{1/3}$ if $i=0$. On the unbounded interval it will suffice
to consider the finite endpoint. Let
\[
 0.55\le\kappa\le1.07,\quad 2.64\le R\le3.35,\quad
 0\le b_0\le2,\quad 0<b,c,e\le1,\quad 0\le c_j\le1
 \quad(1\le j\le3).
\]
Use only parameters satisfying the conditions preceding
\eqref{su:tf:screen}, with $b_0=0$ for $i=8$.
The function $J$ vanishes at the endpoints and is affine
between consecutive knots. Its interior knots multiplied
by $10^6$ are
\[
 \begin{gathered}
 10,50,200,700,2000,4500,9000,16000,27000,44000,72000,\\
 110000,160000,230000,330000,470000,640000,840000,\\
 1060000,1300000,1540000,1770000,1990000,2200000,2410000,2600000 .
 \end{gathered}
\]
Take $|J|\le0.05$, $J'(0+)\ge0$ and the seven weights of $N$
in $[0,5]$, the first at least one. For the local variables take
\[
 -0.08\le q\le0.25,\qquad 0\le\beta\le0.02,
 \qquad \beta=0\quad(i\ge3)
\]
and impose \eqref{su:tf:q}. All global scalar choices, including
the interior values of $J$, may be restricted to multiples
of $10^{-8}$. Thus the strict admissibility conditions select a subset of a finite set.

Write $\min_{\rm global}$ for the minimum over these
choices other than $q,\beta$. With the bounds for $S_0$ given below, the
required numerical inequality is
\begin{equation}\label{su:tf:compact}
 \sup_{i,a,u,n}\ \min_{\rm global}\ \sup_h\ \min_{q,\beta}
       \mathcal J(h,q,\beta)\le-10^{-6}.
\end{equation}
Here $h$ ranges over the closed intervals in \eqref{su:tf:Hrange}.

For $0\le a\le0.30$ we have $\alpha<0.56$, and
$x\mapsto(x/(\mathrm e\kappa))^x$ increases for $x>\kappa$.
Hence $2A/\alpha\ge(1.7/(1.07\mathrm e))^{1.7}/0.56>0.6$,
also in the preliminary case. The coefficient of $S_0$ is
at least $0.6-4.5\cdot0.08\cdot1.1>0$.
For $i=0$ we have $2.62\le w\le3.368$ and $u\ge w$.
Use \eqref{su:tf:balls} with $j=3$ if $w\le2.803$ and $j=2$
otherwise. At fixed $u$ the expression is convex in $w$
on each interval. Indeed $z=(j/2)^{1/3}w$,
$B_a(z)$ is convex, and the other terms depending on $w$
are nonnegative multiples of $w^3$ and $w^{-3}$.
On $w=u$ use Lemma~\ref{mid:edge} with $c=2A/\alpha$,
$k=(j/2)^{1/3}$ and $L=1$, since $2.802\le z\le3.368$.
The other nonlinear terms are nonnegative multiples of
$w^3,w^{-2}$. Thus it suffices to test the vertices of each clipped
rectangle, allowing for the quadratic interpolation error in $u$ described
below.

In groups $i\ge3$, $\beta=0$. For $i=3$ use the two tests
$(n,S_0)=(3,3),(3.46,3.005)$. To see this, apply \eqref{su:tf:balls} with
$j=3,4$ on opposite sides of $3.46$.
Each right side is convex in $n^{-1/3}$, as is $1/n$,
and at $n=3.46$ both ball bounds are below $3.005$ by
Taylor's formula. The bound at $n=4$ is no larger than that at $n=3$.
For $i=4,8$ take $n=i$ and the respective bounds
$S_0\le3.003,3.001$. At fixed $n$ the expression in $u$
is quadratic. For an interval of width $d$ we add
$(1+a)q_+d^2/12$ at its endpoints, using the width of the
entire rectangle even for a clipped edge. In the preliminary test
we use subintervals of width $0.05$.

Between consecutive curvature nodes $h_0,h_1$ interpolate
$q,\beta$ affinely. Only the term $-uqh$ in \eqref{su:tf:test} can fail to
be convex. With endpoint bounds $-d_0,-d_1<0$ after
all other errors, the bound at fraction $t$ is therefore
\[
 -d_0(1-t)^2-d_1t^2+
 \big[u_{\max}(q_1-q_0)_+(h_1-h_0)-d_0-d_1\big]t(1-t).
\]
By the arithmetic--geometric mean inequality it suffices to check
\begin{equation}\label{su:tf:chord}
 [u_{\max}(q_1-q_0)_+(h_1-h_0)-d_0-d_1]_+^2<4d_0d_1 .
\end{equation}
Beyond the extreme nodes we extend the multipliers by their endpoint
values. For $h\le-\tau$ the expression is
nondecreasing if $q\le-\pi\int|J|$. As a function of $h$, it is
nonincreasing if $q\ge 2\pi M+\pi\int|J|$. Both assertions follow from the
slope bound on $\Psi$ and the fact that $\mathcal Q$ has Lipschitz constant
one in $Y$. Impose these inequalities at the two ends unless
\eqref{su:tf:Hrange} suffices.

The integral of $F$ in $\mathcal I$ equals
\[
 \frac{A R^{1+a}}{1+a}+
 \frac{((\kappa R)^2+2\kappa R+2)e^{-\kappa R}-2}{2\kappa^3},
\]
with the second term omitted in the preliminary case. For
the residual use homogeneity and set $z=\log r$. On a linear
piece $J=mr+b'$ the arguments in this coordinate are
\[
 X_*=b'-q\alpha r^a-\beta r^3,\quad
 Y_*=r(F+hJ+N),\quad Z_*=-2mr-3b'.
\]
On $(0,\delta_0)$ with $\delta_0=10^{-7}$ we have $b'=0$,
$0\le m\le5000$ and
$Y_*-|Z_*|\ge (g_0-0.002)\sqrt{\ell/r}$, where $g_0$
is the weight of the first kernel, $\ell=30\cdot10^{-6}$.
This uses $1\le g_0\le5$, $|h|\le350$ and $F\ge0$.
Lemma~\ref{mid:paired} bounds the residual by
$X_*^2/(Y_*-|Z_*|)$. Integration in $z$ gives the upper bound
\[
 \frac{(|q|\alpha\delta_0^a+\beta\delta_0^3)^2}
       {17.32(2a+1/2)(g_0-0.002)} .
\]
This tail bound is convex in $a$ throughout $[0,0.30]$.
After expansion, each summand is a nonnegative multiple of
$\alpha^j\delta_0^{ja}/(2a+1/2)$, $j=0,1,2$, whose
logarithmic second derivative is at least
$4/(1.1)^2-2(1+1/9)>0$. Thus the singular part contributes no error to the
upper interpolation bound, even at $a=0$.

Replace the residual on $(0,\delta_0)$ by this majorant.
At consecutive exponent nodes $a,a+\Delta$ in $[0,0.30]$,
the upper interpolation error in \eqref{su:tf:test} is at most
\begin{equation}\label{su:tf:aerror}
 \frac{\Delta^2}8\left[620+16|q|\min\left\{1640,\,
      \frac{2}{a^3}+\frac{1.3}{a^2}+\frac{1.6}a+8\right\}\right],
\end{equation}
using $1640$ at $a=0$.

Here derivatives are with respect to $a$. Direct calculation gives
$A\le1$, $|(\log A)'|\le1.3$, $0\le(\log A)''<0.59$,
$|(\log\alpha)'|<0.65$ and $|(\log\alpha)''|<1.12$.
We have $2A/\alpha\le4.2$, $|(\log(A/\alpha))'|<1.95$ and
$|(\log(A/\alpha))''|<1.65$, the last by convexity of
$(2-a)^{-1}+(1+a)^{-2}+(3+a)^{-2}$. For the upper bounds on
$S_0$, $|S_0'|<0.023$ and $|S_0''|<0.002$ by integrating
$3e^{at}$ from zero to $\log(3/z)$ in \eqref{su:tf:balls}.
Similarly,
\[
 D_a=3\int_0^{\log(R/2)}e^{at}\,dt+(4+a)(R/2)^a,\quad
 |D_a|\le6.86,\qquad |D_a'|\le4.3,\qquad |D_a''|\le2.8 .
\]
Since $|S_0-u-D_a|\le8.66$ and $|\widehat\lambda''|<2.84$,
the absolute value of the second derivative of
$(2A/\alpha)(S_0-u-D_a)+uq\widehat\lambda$ is at most
\[
 4.2[(1.95^2+1.65)8.66+3.90\cdot4.33+2.81]+4<300 .
\]
Differentiating the $a$-dependent part $A\int_r^R t^{a-1}\,dt$
of $F$ and interchanging the radial integrals gives
\[
 \int_0^R\sup_a|\partial_a^2 F|\,dr
 \le\int_0^{3.35}\max(1,r^{0.3})
                 ((|\log r|+1.3)^2+0.59)\,dr<22 .
\]
For the integral over $[\delta_0,R]$ of the supremum of
$|\partial_a^2(\alpha r^{a-1})|$ on the mesh interval,
divide by $0.56$ and split at one. The part above one is
at most $8$, by integrating $r^{-0.7}((\log r+0.65)^2+1.12)$.
Below one, writing $t=-\log r$, the bound is
\[
 \int_0^{16.2} e^{-at}(t^2+1.3t+1.6)\,dt.
\]
Omitting the exponential gives a bound below $1640-8$.
Extending to infinity instead gives the other bound in
\eqref{su:tf:aerror} after adding $8$.

Interpolate the arguments of $\mathcal R$ and use convexity.
By Lemma~\ref{mid:paired}, $F+\mathcal R$ has Lipschitz
constant one in $F$ and two in $X$. Thus
$300+4.5\pi\cdot22<620$ and $4.5\pi\cdot2\cdot0.56<16$
give \eqref{su:tf:aerror}.

For $0.03\le a\le0.30$ the exponent mesh takes steps
of $\lfloor100a\rfloor$ units of $10^{-4}$, capped at $12$
units for the preliminary test and $18$ for screened tests
with $a\ge0.07$. In the screened tests below $0.07$ use
eight units. Shorten the last step as necessary. To cover
both adjacent intervals use the unshortened step at each
node and lower $a$ by that step in \eqref{su:tf:aerror},
stopping at zero. In the quadratic error for $u$ increase
$a$ by the same step.

Subdivide the remaining linear pieces uniformly in $z$
with steps at most $1/115$ for $a\ge0.07$, $1/160$ in the
screened tests below $0.07$, and $1/110$ in the preliminary
test. We further reduce the maximum step to $1/320$ for
pieces starting at $r\le0.0002$.
On each step of length $d$, the additional error in the trapezoidal bound
is at most the following quantity, with derivatives taken in $z$,
\[
 \frac{d^3}{12}
 \left(2\sup|X_*''|+2\sup(Y_*'')_+
                           +\tfrac23\sup|Z_*''|\right).
\]
This follows by integrating the chord error of the arguments
and using convexity and monotonicity of the residual. We bound each term by
interval arithmetic, using
\[
 (r F)''=rF-A(2+a)r^{1+a}
       +\tfrac12r^3(4-\kappa r)e^{-\kappa r}
\]
with the last term omitted in the preliminary test. Here
$F$ is nonincreasing and $\kappa R<4$. Each Gaussian term
of $rN$ is a weight times $x^j e^{-x^2}$ with $x=r/\ell$
and $j=-1/2,1$. Its second derivative in $z$ is the same term
times $(j-2x^2)^2-4x^2$. For $x\ge5$ we may discard the term at a node by
monotonicity. We use $10^{-6}$ times
its weight for the derivative bound on cells above this cutoff.

For rational enclosures we can take endpoints in units of
$10^{-13}$ or finer, rounding outwards. For $\log x$, reduce by powers
of two and use $2\sum_{j=0}^{15} y^{2j+1}/(2j+1)$ with
$y=(x-1)/(x+1)\in[0,0.34]$ after reduction. The tail is at most
$2y^{33}/(33(1-y^2))<10^{-13}$. For $\exp x$ use the Taylor
polynomial of degree $14$ at $x/64$ after checking
$|x/64|\le1/2$, with error below $10^{-13}$, then square six times.
The polynomial weight in $\psi$ is integrated up to $b$ or
$2/h$ if $0<2/h<b$. To integrate the positive
part of either angular quadratic on $[0,1]$, replace each
coefficient by its upper endpoint and integrate between its
real roots, clipping the intervals to $[0,1]$. Equivalently,
on any subinterval with lower and upper bounds $m,M$ for
the quadratic and upper bound $p$ for its mean, use
$\min(M,p+(-m)_+)$ for the mean of its positive part if $M>0$,
and zero otherwise.

The finite test for \eqref{su:tf:compact} also applies at $a=0$ below. We
partition the full domain into closed pieces, giving endpoints for $u,w$ in
thousandths. For $i\ge3$ take $1000u$
from $1000$ to $4500$, enlarging the interval if necessary.
On $a\in[0.03,0.07]$, $[0.07,0.125]$, $[0.125,0.30]$ we use the following
interior points, respectively.
\[
 \begin{gathered}
 2500,2730,2870,3000,3130,3350,\\
 2540,2760,2900,3040,3190,3450,\\
 2570,2800,3030,3240,3480 .
 \end{gathered}
\]
This gives $7+7+6=20$ rectangles in each of the three ranges.

For $i=0$ take $2620\le1000u\le4500$, $2620\le1000w\le3368$
and clip by $w\le u$. Use the following subdivisions of $1000u$.
\begin{itemize}
\item For $0.03\le a\le0.07$ insert $2812,2880,2950,3025,3110,
3200,3500,3760$. On $[3200,3500]$ split at $1000w=3060$.
In the upper part insert $3290,3370$.
\item For $0.07\le a\le0.125$ insert $3160,3490,3720$.
Below $3160$ insert $2816,2910,3030$ for $a\le0.08$,
and $2810,2920,3045$ for $a\ge0.08$.
On $[3160,3490]$ split at $1000w=3040$ and in the upper
part insert $3270,3370$. Split the full range at $a=0.08$.
\item For $0.125\le a\le0.30$ insert $2840,3000,3160,3650$.
On $[3160,3650]$ split at $1000w=3040$ and in the upper
part insert $3310,3480$.
\end{itemize}
Thus there are $12+10+10+8=40$ rectangles before clipping.
When a rectangle crosses a change in $j$ in \eqref{su:tf:balls}, we use the
same global coefficients for both sets of vertices.
For positive delay we check the delay condition at the largest values of
$u,n$ in the rectangle, with $n\le3$ in group zero. For
\eqref{su:tf:q} use the upper endpoint of $a$ since
$\alpha R^{a-3}$ increases with $a$ for $R\ge2.10$.

For each rectangle and fixed global coefficients test triples
$(h,q,\beta)$ with $h\in[-350,105]\cap\tfrac1{20}\mathbb Z$ and
$q,\beta\in10^{-8}\mathbb Z$ subject to the restrictions above.
For the global search we can further impose $c_2=0$,
$0.59\le\kappa\le1.05$, $0.39\le b\le0.65$,
$0.23\le c\le0.35$ and $0.06\le e\le0.18$. For each triple we take the
largest bound over all exponent nodes and all vertices in the volume and
perimeter variables. We include all errors and $10^{-6}$ and retain only
negative bounds. A rectangle qualifies if one global choice
admits a path from a lower to an upper terminal node in at most
$33$ increasing steps in $h$, each satisfying \eqref{su:tf:chord}.
For fixed $\kappa,b_0,b,c,e,c_1,c_2,c_3,R$ and curvature nodes,
convexity in the other weights and multipliers permits minimizing
the largest excess first and testing nearby grid values.

Numerically, \eqref{su:preliminary} gives an upper bound
$-0.2196$ with the stated enclosures. For the screened inequality the
numbers of qualifying rectangles in the four ranges are $40,20,20,20$. This
gives
\eqref{su:tf:compact}, contradicting \eqref{su:tf:test}.
\end{proof}

\begin{numericallemma}\label{su:tf:bridge}
Suppose $0<a\le0.03$, $\sqrt2\le n\le3$, and
$w=3(2/n)^{1/3}\le3.15$. Every minimizer has $p<\sigma$.
\end{numericallemma}

\begin{proof}
Argue by contradiction. We have $2.62\le w\le u<4.5$ by
\eqref{su:tl:bal} and \eqref{su:tf:balls}. Although the
comparison \eqref{su:tf:test} requires $a>0$, its radial
coefficients on $10^{-7}\le r\le R$ and the upper tail bound
extend continuously to $a=0$. Hence the closed interval
$[0,0.03]$ suffices for evaluation. The two slope inequalities
cover all curvatures outside the extreme nodes.

Apply Lemma~\ref{su:in:heat120} in
the weaker form
\[
 \zeta(\epsilon)\le120\epsilon^2
            \max\{1,(10^{-5}/\epsilon)^{1/2}\}
 \qquad (0<\epsilon\le0.009).
\]
Take the ten lengths
\[
 10^6\ell=30,75,180,420,980,2200,5000,9600,15800,24600 .
\]
For each of them $\zeta(\epsilon)\le42.5\ell\epsilon$ on
$0<\epsilon\le\ell/\sqrt8$, since
$10^{-5}<\ell/\sqrt8\le0.009$. The proof of
\eqref{su:tf:gauss} therefore gives $0.3134\cdot42.5\ell^2$ for
the kernel $\ell^{-1}e^{-(r/\ell)^2}$ at the last nine
lengths. At the first length use the kernel
$\ell^{1/2}r^{-3/2}e^{-(r/\ell)^2}$ with the same bound
$1.26\cdot0.005\ell$ as in \eqref{su:tf:gauss}.

We first obtain \eqref{su:tf:mean} by the argument of Lemma~\ref{su:tf:upper},
using $R=1.58$, $S_0\le3.04$ and weights
\[
  (4,4,4,4,4,4,4,1,0.65,1.75)
\]
at these lengths.
For the screened tests use group zero in \eqref{su:tf:compact}.
Take $2.295\le R\le3.35$. The interior knots of $J$, in units
of $10^{-6}$, are now
\[
 \begin{gathered}
 10,25,50,105,205,375,695,1250,2200,3700,5950,9400,15000,\\
 24000,37000,56000,83000,121000,172000,237000,320000,424000,\\
 550000,700000,870000,1020000,1170000,1320000,1470000,1620000,\\
 1770000,1920000,2070000,2190000,2280000.
 \end{gathered}
\]
Each of the ten Gaussian weights satisfies the same individual restrictions
as before. In \eqref{su:tf:balls} take $j=3$ below $w=2.802$
and $j=2$ above. Lemma~\ref{mid:edge} applies on both intervals.
Use $|h|\le20$ at the nodes, imposing the lower and upper
slope conditions in the proof of \eqref{su:tf:compact} at the
two terminal nodes. The two constant extensions then cover
all $h\in\mathbb R$.

At $a=0$ take
\[
 D_0=4+3\log(R/2),\qquad
 \left.(R^a-r^a)/a\right|_{a=0}=\log(R/r) .
\]
The exponent estimate \eqref{su:tf:aerror} applies without change.
The steps are $0.0012$ for the preliminary test and $0.0006$
for the screened tests, shortened at the right endpoint.

The cells in the logarithmic radial variable have maximum lengths $1/115$ and
$1/180$, respectively, subject also to the earlier $1/320$
restriction near zero. We sharpen only the error term
arising from $(rN)''$. Let $L$ be a positive lower bound on
$Y_*-|Z_*|$ throughout one cell and let $U$ bound $|X_*|$
there. Both bounds persist under linear interpolation.
Lemma~\ref{mid:paired} gives the coefficient
$\min\{1,(U/L)^2\}$ for $\sup((rN)'')_+$ in the
trapezoid error. Even twice this bound suffices. If no positive $L$ is
available, we use two.

For $J=mr+b'$ we take as $L$ a lower bound on
$rN-20r|J|-|2mr+3b'|$, and as $U$ an upper bound on
$|b'|+0.55Q+0.02r^3$, where $Q$ is the smallest of
$0.005,0.01,0.02,0.04,0.25$ that bounds $|q|$. These choices
use $F\ge0$, $\alpha r^a<0.55$, $|h|\le20$ at the nodes,
and $0\le\beta\le0.02$. On the full interval
$0\le a\le0.03$ take $2620\le1000w\le3150$ and
$2620\le1000u\le4500$ with $w\le u$. Divide the $1000u$
interval at $2815,3300,3550$. On $[2815,3300]$ split at
$1000w=2760$. Below the split insert $2910,3020,3150$ in
the $1000u$ interval, and above it insert
$2875,2925,3000,3080,3150$. The remaining enclosures
are as in the proof of Lemma~\ref{su:tf:upper}. Numerically the preliminary
maximum is below $-0.2128$, and all $3+4+6=13$ screened
rectangles pass the same chord test with the margin $10^{-6}$.
Hence \eqref{su:tf:compact} holds with the same right side,
giving the contradiction.
\end{proof}

\begin{numericallemma}\label{su:tl:large}
Let $2.70\le s<3$. If $n\ge3$, then $e_s(V)$ is not attained.
If $n\ge\sqrt2$ and
$w=3(2/n)^{1/3}\ge3.15$, then every minimizer satisfies
$p<\sigma$.
\end{numericallemma}
\begin{proof}
Lemma~\ref{su:tf:upper} treated both alternatives
for $0.03\le a\le0.30$. It remains to consider
$0<a\le0.03$. We retain the notation of the proof of Lemma~\ref{su:tf:upper},
including $\epsilon$ for the smoothing length. As $a$ decreases to zero,
the pointwise estimates for negative mean curvature deteriorate. We bound
the excess beyond
a fixed threshold in $L^1$, using the same angular deficit
as in the screened inequality.

Suppose a minimizer exists with $n\ge3$, or with
$n\ge\sqrt2$ and $u\ge w\ge3.15$. For $x\in\partial E$ define
\[
 \delta_x(r)=1-\frac1\pi\int_{\mathbb S^2}
        \chi(x,r,\omega)\,\omega\cdot\nu(x)\,d\omega .
\]
Then $\delta_x\ge0$, $\delta$ is its surface average and
\begin{equation}\label{su:tl:cap}
 \int_{\mathbb S^2}\chi(x,r,\omega)\,d\omega
 \le 2\pi(1+\sqrt{\delta_x(r)}).
\end{equation}
Among subsets of the sphere of a given area, the cap centered at $\nu(x)$
maximizes the first moment in this
direction. For the cap $\omega\cdot\nu(x)>-t$ the area is
$2\pi(1+t)$ and the moment is $\pi(1-t^2)$.

By \eqref{su:tl:bound} and the line-averaging estimate
\eqref{gauss:line}, for every $\epsilon>0$ we have
\begin{equation}\label{su:tl:intdelta}
 \int_0^\infty e^{-r^2/(8\epsilon^2)}\delta(r)\,dr
 \le \sqrt{2\pi}\epsilon\zeta(\epsilon),\qquad
 \zeta(\epsilon)\le130\epsilon^2
              \max\{1,(10^{-5}/\epsilon)^{1/2}\}.
\end{equation}
Take $\xi=10^{-6}$. With $\ell=\xi$, $\nu=b=3/2$ and
$C=130\sqrt{10^{-5}}$, \eqref{gauss:moment} yields
\[
 \int_0^\xi r^{-3/2}\delta(r)\,dr
 \le\frac{130\sqrt{2\pi\,10^{-5}}\,\mathrm e}{8^{5/4}}
 \frac{\Gamma(1/2)}{\Gamma(5/4)}\xi<\frac{\xi}{2}.
\]
Indeed $\Gamma(5/4)\ge\Gamma(3/2)^2/\Gamma(7/4)\ge\pi/4$
by log convexity. Cauchy--Schwarz with
$\int_0^\xi r^{-1/2}\,dr=2\sqrt\xi$ gives
$\int_0^\xi\sqrt{\delta(r)}\,dr/r\le\xi^{3/4}$.
Jensen's inequality on the surface now gives
\begin{equation}\label{su:tl:avg}
 e(x)=2\pi\alpha\int_0^\xi r^{a-1}\sqrt{\delta_x(r)}\,dr,
 \qquad
 \frac1P\int_{\partial E}e(x)\,dS
 \le3.14\,\xi^{3/4}<10^{-4},
\end{equation}
since $2\pi\alpha\le3+2a\le3.14$ by concavity.

For the seven lengths in \eqref{su:tf:loss}, $\ell/\sqrt8\ge10^{-5}$.
Thus \eqref{su:tl:intdelta} gives $\zeta(t)\le46\ell t$ for
$t\le\ell/\sqrt8$. Applying \eqref{gauss:moment} with $b=1$, $\nu=0,3/2$, we obtain
\begin{align}
 \int_0^\infty \ell^{-1}e^{-(r/\ell)^2}\delta(r)\,dr
     &\le 0.3134\cdot46\,\ell^2,\notag\\
 \int_0^\infty \ell^{1/2}r^{-3/2}e^{-(r/\ell)^2}\delta(r)\,dr
     &\le 1.6\cdot46\,\ell^2 .\label{su:tl:endgauss}
\end{align}

We claim that for almost every $x\in\partial E$,
\begin{equation}\label{su:tl:hlower}
 H(x)\ge -h_*-e(x),\qquad
 h_*=\begin{cases}50& n\le8,\\150& n>8.\end{cases}
\end{equation}
By \eqref{su:tl:bal}, $\lambda\ge3/a+2$. For $n\le8$ we bound the inner
part of $\varphi(x)$ by \eqref{su:tl:cap}. Outside
$B_\xi(x)$ use rearrangement in the shell
$\xi<|y-x|<(n+\xi^3)^{1/3}$. Thus
\[
 \varphi(x)-\lambda-e(x)
 \le \frac{(3+2a)(2(n+\xi^3)^{a/3}-\xi^a)-3}{a}-2
 \le 3.14(2\cdot0.75+13.82)<50 .
\]
Here $((n+\xi^3)^{a/3}-1)/a<0.75$ and
$(1-\xi^a)/a\le|\log\xi|$.

For arbitrary $n$ we first bound the exterior potential.
Set $U=E\cap B_r(x)$, $\mu=|U|$, $0<r\le1$.
The removal argument before \eqref{su:tf:mean} gives for almost
every $r$
\[
 \frac{\mathcal F(U)}{\mu}
 +\frac{\alpha}{\mu}\iint_{U\times(E\setminus U)}
                 |y-z|^{-s}\,dy\,dz
 \le 2\frac{\mu'}\mu+(1+a/3)S .
\]
In fact $P(U)=P(E;B_r(x))+\mu'$ at these radii.
The last term on the right is at most $3/a+4.12$. By
\eqref{su:tl:strip}, $\mathcal F(U)/\mu\ge3/a+P(U)/(2\mu)$,
since $1+t/2-(3+a)\log(t/2)>0$ for $t>0$.
Putting $\rho=(3\mu/(4\pi))^{1/3}$ and using isoperimetry gives
$2\rho'\ge1/2-4.12\rho/3$. Integration yields
$\rho(1/2)>0.10$, so at some admissible $1/2<r<1$ one has
$\mu'/\mu\le14$. Applying the lower bound $3/a+2.73$
for $\mathcal F(U)/\mu$ gives
\[
 \alpha\int_{E\setminus B_3(x)} |x-z|^{-s}\,dz
 \le (4/3)^3(28+4.12-2.73)<70 ,
\]
because $|y-z|\le(4/3)|x-z|$ there for every $y\in U$.
Integrating inside $B_3(x)$ as before, using
$(3^a-1)/a<1.20$, gives
$\varphi(x)-\lambda-e(x)\le70+3.14(2\cdot1.20+13.82)<150$.
This proves \eqref{su:tl:hlower}.

We apply the two tests from the proof of Lemma~\ref{su:tf:upper}, with
\eqref{su:tl:endgauss} in place of \eqref{su:tf:gauss}.
In the preliminary test take $\beta=0$, and likewise in the
screened test for $n\ge3$. In the remaining case we use
signed $q$ with $\beta$ satisfying \eqref{su:tf:q}. The proof of \eqref{su:tf:test} gives
\begin{equation}\label{su:tl:avgtest}
 0\le\frac1P\int_{\partial E}
     \mathcal J(H(x),q(H(x)),\beta(H(x)))\,dS .
\end{equation}
This is the estimate before taking the supremum over the curvature. In the
preliminary test we assume failure of
\eqref{su:tf:mean} and take $C(h)=0.25(h_+-4.7)$,
$q(h)=0.25\mathbf1_{\{h>0\}}$. As $J=0$, the expression
in \eqref{su:tl:avgtest} depends only on the sign of $h$.
Excluding both possibilities establishes \eqref{su:tf:mean},
so we can then use the delay in the screened test.

In the screened test for $n\ge3$ let $q=0$ on $h\le-h_*$,
and require $\int_0^R|J(r)|\,dr\le0.03$. For $h\le-h_*$
the term $C(h)$ is constant. By Lemma~\ref{mid:paired},
$\mathcal Q$ has Lipschitz constant one in $Y$.
Thus the error from replacing $H$ by $\max(H,-h_*)$ in \eqref{su:tl:avgtest} is at most
\[
 \frac{\pi u}P\int_{\partial E}e(x)\,dS\int_0^R |J|\,dr
 <\pi\cdot4.5\cdot10^{-4}\cdot0.03<0.0001
\]
by \eqref{su:tl:avg} and \eqref{su:tl:hlower}.
It suffices to prove $\mathcal J<-0.0001$ for all $h\ge-h_*$.

The volume groups for $n\ge3$ are $[3,4]$, $[4,5]$, $[5,8]$ and
$[8,\infty)$, indexed by their lower endpoints.
The expression $\mathcal J$ is increasing in $S_0=S-3/a$.
For $i=3,4$ we need only the pairs $(n,S_0)=(i,3)$ and
$(n,S_0)=(3.46,3.0039)$ or $(4.47,3.0024)$, respectively.
For $i=5$ and $i=8$ a single pair suffices in each case,
$(5,3.0016)$ and $(8,3.0007)$, respectively.
To verify these reductions write $t=\log(n/j)/3$. The upper bound
in \eqref{su:tf:balls} is at most
$3+1.605t^2+0.54|t|^3$ for $|t|\le0.05$, by Taylor's
formula. In each of the first two groups take $j$ equal to
the left endpoint up to the indicated interior point and
the right endpoint thereafter. At the interior point
$|t|\le0.0484,0.0374$, respectively, for either choice.
The two pieces of \eqref{su:tf:balls} are convex in $n^{-1/3}$,
as is the term in $1/n$ in \eqref{su:tf:test}. The bound at the right
endpoint does not exceed that at the left endpoint. In the last two groups
take
$j$ nearest on the logarithmic scale, which gives
$|t|\le0.0304,0.0197$, respectively. In particular $S_0\le3.004$
on these groups.

The remaining case $u\ge w\ge3.15$ is group zero.
Here $3.15\le w\le3.368$ and $S_0\le B_a(w)$ by comparison
with two balls. Use Lemma~\ref{mid:edge} with $k=L=1$.
Since $q$ may have either sign, we can use all real curvatures.

We apply the finite comparison from the proof of Lemma~\ref{su:tf:upper},
adding $0.0001$ to $\mathcal J$ before testing the sign,
to allow for the curvature threshold.

In the preliminary test take $R=1.58$, $S_0=3.04$ and
the seven weights of $N$ equal to $(4,4,4,4,4,0.65,1.75)$.
Use the second kernel of \eqref{su:tl:endgauss} at the smallest
length, the first kernel at all others. Test both values of $q$
for $0\le u\le4.5$, using intervals of width $0.05$.
For the screened test take $0\le a\le0.03$,
$1.8\le u\le4.5$ for $i\ge3$ and
$3.15\le w\le3.368$, $w\le u\le4.5$ for $i=0$.
For $i\ge3$ divide the $1000u$ interval at $2720,2910,3010,3240$.
For $i=0$ divide at $3240,3320,3368,3450,3620$.
In this group we use shorter truncation
radii $2.10\le R\le3.35$ and replace the final eight knots for $J$ by
\[
 1.01,\quad1.20,\quad1.38,\quad1.55,\quad1.71,\quad
 1.85,\quad1.96,\quad2.05.
\]
Use $h_*=150$ throughout group eight, which is also valid
at $n=8$. For $i\ge3$ take the first curvature node
$-h_*$ with $q=0$, impose $\int_0^R|J|\le0.03$ and
use $q\ge0$. For $i=0$ impose the lower slope condition.
At the last node require $q\ge2\pi M+\pi\int_0^R|J|$.
On both tails we extend the multipliers by their endpoint values.
Use the same chord tests in $h$ and $u$ as in the proof of Lemma~\ref{su:tf:upper}.
In the preliminary test and the screened tests for $i=0$ and $i\ge3$,
respectively, take maximum steps $1/110,1/280,1/170$ in $\log r$.
On pieces starting at $r\le0.0002$ reduce them to $1/320,1/500,1/320$.
The corresponding steps in $a$ are $0.0012,0.0005,0.0008$,
shortened at the final endpoint if needed.

For the scalar bounds at $a=0$ use the continuous extensions
in the proof of Lemma~\ref{su:tf:bridge}. Use
\eqref{su:tf:aerror} for both tests with the same tail
on $0<r<10^{-7}$.
After this addition the preliminary test gives a numerical upper bound
below $-0.0743$. All $6+4\cdot5=26$ rectangles pass
the chord test, so \eqref{su:tf:compact}
holds with $\mathcal J+0.0001$ in place of $\mathcal J$ and
$h\ge-h_*$ for $i\ge3$. This excludes \eqref{su:tl:avgtest}.
\end{proof}

\begin{lemma}\label{hp:joint}
Let $2.70\le s<3$. Every minimizer for $t\ge t_s$ satisfies
$p<\sigma$. In the units of Section~\ref{su:sec8}, every
minimizer with $n\ge\sqrt2$ satisfies \eqref{su:tf:mean}.
\end{lemma}
\begin{proof}
The perimeter estimate follows from $n\ge n(t_s)\ge\sqrt2$ and
Lemmas~\ref{su:tf:upper}, \ref{su:tf:bridge} and \ref{su:tl:large}.
For the curvature estimate, the preliminary tests in the proofs of
Lemmas~\ref{su:tf:upper} and~\ref{su:tl:large} use only minimality,
$n\ge\sqrt2$ and \eqref{su:tl:bal}, independently of the alternatives
on $p$ and $n$ in the screened tests.
\end{proof}
A sharper count of the bounded complementary components strengthens the
exterior test at every volume.

\begin{lemma}\label{hp:refined}
In Lemma~\ref{mid:screenlemma} suppose $0\le b_0<\infty$.
For $b_0>0$ assume \eqref{mid:time}. Use the finite positive
delay formulas in that lemma, also when $b_0=0$, and assume
\eqref{mid:rate}. Keep the pairwise notation of \eqref{mid:lmt}.
In \eqref{mid:exterior} and hence in \eqref{mid:screen}
one may replace $T/n$ by
\begin{equation}\label{su:tf:outer}
 \sum_{i,j}c_i c_j\mu_{ij}
 \left[\frac{6}{nZ}
      -\rho\left(Z\frac3{n^{1/3}}+(1+x)\frac6{n^{2/3}}\right)\right].
\end{equation}
In particular this substitution applies to \eqref{su:tf:screen}
and the definition of $B$ in \eqref{su:tf:test}.
\end{lemma}
\begin{proof}
Subtract the area and volume of the expanding ball of initial
volume $v$. Its normalized volume and area are
$Q(t)=(n^{1/3}+t)^3/n$ and $Q'(t)$, respectively.
After filling all bounded complementary components, we obtain a normalized
outer area of at least $Q'(t)$ by Brunn--Minkowski and isoperimetry. Each
bounded component accounts for at least $27/(n\tau^2)$
of the remaining area. Thus the extra Gauss--Bonnet term
$6k/n$ from $k$ such components is bounded by
$\gamma(A_t-Q'(t))$, and vanishes before $b_0$ as in
\eqref{mid:volterra}.

The exterior comparison is linear in these differences. Indeed
$d(U-Q)-(A_t-Q')\,dt=d\delta$ and
\[
 (\partial_t^2-\tau\partial_t)(Q'+\tau Q)+\tau^2 Q'=Q'''=6/n .
\]
Consequently \eqref{mid:second} holds for the differences with
the delay indicator, with $h_0$ replaced by $h_0-Q''(0)$
and the constant $6/n$ removed. The same changes apply to both the Laplace
estimate in \eqref{mid:laplace} and the one immediately following it. The
rate condition still absorbs $\Delta$.
Restoring the transform
\[
 Z^2\int_0^\infty e^{-Zt}Q'(t)\,dt=ZQ'(0)+Q''(0)+6/(nZ)
\]
leaves the correction
$6/(nZ)-\rho[ZQ'(0)+(1+x)Q''(0)]$ for each pair before the
factor $c_i c_j\mu_{ij}$. This is \eqref{su:tf:outer}.
\end{proof}

\begin{lemma}\label{joint:perimeter}
For $1.05\le s<3$ and $t\ge t_s$, every minimizer satisfies
$p<\sigma$.
\end{lemma}
\begin{proof}
For $s\le2$ use Lemma~\ref{early:middle} and for $2\le s\le2.70$
use Lemma~\ref{mid:perimeter}. For $s\ge2.70$ use
\eqref{main:nstar} and Lemma~\ref{hp:joint}.
\end{proof}

It remains to prove uniqueness at the crossing. Henceforth
we take $t=t_s$ unless otherwise specified.

\section{Uniqueness at the crossing for \texorpdfstring{$1.05\le s\le2.01$}{1.05 <= s <= 2.01}}\label{part:near}

The ball comparison forces equality in the isoperimetric
inequality once $d\le0.007$ and $M\le1.32$. We prove this
criterion on a larger exponent interval and then establish
the two bounds for minimizers at the crossing.

\subsection{A local estimate uniform up to the singular exponent}

The overlap inequality assigns distinct weights to the normal
and volume moments. For centroid zero and volume $V_0$ put
\[
 d=p-1,\qquad
 U=\frac{1}{4\pi}\int_{\partial^*E}(x\cdot\nu-1)^2\,d\mathcal H^2,
 \qquad T=\frac{1}{V_0}\int_E |x|^2\,dx-\frac35 .
\]
Both $U$ and $T$ are nonnegative, the latter by comparison with the
centered ball.

\begin{lemma}\label{af:pk:local}
In cases 1 and 2, respectively, take
\[
 (R,d_0,B_0,\theta)=(1.32,0.007,4.80,1.67),\qquad
 (1.259,0.004,3.46,1.58).
\]
For every set $E\subset B_R$ of finite perimeter with $d\le d_0$,
\begin{equation}\label{af:pk:weighted}
 U+\theta T\le (1+B_0)d.
\end{equation}
If also $p+t_s q_s\le1+t_s$, then $E$ is a ball for
$0<s\le2.55$ in case 1 and for $2.35\le s<3$ in case 2.
\end{lemma}
\begin{proof}

A first test controls the $L^2$ deviation $D$ of the radial
sections and a second controls $U+\theta T$. We initially
assume $D\le D_0=0.033$ and remove this restriction by continuous
symmetrization.
Write $\langle\cdot\rangle$ for normalized integration on $\mathbb S^2$.
For $\xi\in\mathbb S^2$ put
\[
 s_j(\xi)=\frac j2\int_0^{R^2}\mathbf1_E(\sqrt u\,\xi)u^{j/2-1}\,du,
 \qquad l=s_2,\quad D=\langle(l-1)^2\rangle,\quad
 \delta=1-\langle l\rangle,\quad b=R^2.
\]
We first treat smooth sets. Bounds on $d$ derived below at a specified
value of $D$ also hold for finite-perimeter sets by approximation, as
explained at the end.

On almost every ray write the section in the $u$ variable as
$\bigcup_i(v_i,w_i)$ in increasing order. The section has finitely
many intervals by Sard's theorem, omitting directions tangent at
the origin when necessary. Set
\[
 L_\xi=2\sum_i v_i,\qquad L=\langle L_\xi\rangle,\qquad
 w=\max_i w_i,\qquad v=w-l,\qquad C_\xi=\sum_i(v_i^2+w_i^2)
\]
with zero values on empty rays. We have
\begin{gather*}
 2v\le L_\xi,\qquad C_\xi\le l^2+wL_\xi,\qquad
 l^{j/2}\le s_j\le w^{j/2}-v^{j/2}\quad(j\ge2),\\
 \langle s_3\rangle=1,\qquad \langle s_4\xi\rangle=0,\qquad
 T=\tfrac35(\langle s_5\rangle-1).
\end{gather*}
Indeed $v$ is the sum of the gaps, and
$C_\xi=\sum_i((w_i-v_i)^2+2w_iv_i)$. Moving the section to
either end of $[0,w]$ gives the other bounds. In particular
\begin{equation}\label{sc:sp:delta}
 0\le\delta\le D/3+L/2,\qquad L\le d+\delta\le 2d+2D/3 .
\end{equation}
For the upper bound on $\delta$, average
$2s_3\le 2(w^{3/2}-v^{3/2})\le l^2+l+3v$.
The last inequality follows by putting $t=\sqrt{v/w}$ and using
$(1-t^2)^2(1+2t^2)-(1-t^3)^2=t^3(1-t)^2(2+t)\ge0$
in the quadratic in $\sqrt w$ after division by $w>0$.
Jensen's inequality gives $\delta\ge0$. At a boundary point
$x=\sqrt u\,\xi$ write $\tau=|\xi\cdot\nu|$ and $d\mu=dS/(4\pi)$.
Radial projection has Jacobian $\tau/u$. Thus
$\int\tau\,d\mu=1-\delta+L$, proving the remaining bounds.
For a smooth tangent field $Z$ on the sphere, extended along rays,
divergence gives
\begin{equation}\label{sc:sp:flux}
 \int Z\cdot\nu\,d\mu=\tfrac12\langle l\,\operatorname{div}_{\mathbb S^2}Z\rangle .
\end{equation}

Use the spherical harmonic decomposition $l=\langle l\rangle+h_1+h_2+g$, with
$h_j$ of degree $j$ and $g$ of degrees at least three. Set
\[
 h=h_1+h_2,\qquad f=(-\Delta_{\mathbb S^2})^{-1}g,\qquad
 Z=-\nabla h/6-\nabla f,
\]
\[
 X=\langle h_1^2\rangle,\quad Y=\langle h_2^2\rangle,\quad
 G=\langle g^2\rangle,\quad H=X/3+Y,\quad
 H+G=D-\delta^2-2X/3 .
\]
Since $0\le s_4-l^2\le bL_\xi$, the degree-one projection of
$(l-1)^2+s_4-l^2$ equals $-2h_1$ by centering. The projection
kernel $3\xi\cdot\eta$ therefore gives
\[
 X\le \tfrac34(D+bL)^2,\qquad
 \int Z\cdot\nu\,d\mu=(H+G)/2,\qquad
 \langle|Z|^2\rangle\le H/6+G/12 .
\]
The last two relations use \eqref{sc:sp:flux} and the eigenvalues
$j(j+1)$. Also
\begin{equation}\label{sc:sp:sup}
 \|Z\|_\infty\le 0.0175b+\tfrac32\sqrt D .
\end{equation}
Indeed the kernel of $-Z$ is the spherical gradient in $\xi$ of
$-\log(1-z)-z$, $z=\xi\cdot\eta$. The logarithm gives the Green
function up to a constant and the linear term removes two thirds
of its degree-one component. In a unit tangential direction the
kernel is $z\sqrt{(1+z)/(1-z)}\cos\phi$, with $\phi$ the azimuth.
Cap the coefficient of $\cos\phi$ at $\sqrt{2/0.006}$. The squared
norm of the capped kernel is at most
\[
 \tfrac14\int_{-1}^{0.994}\frac{(1+z)z^2}{1-z}\,dz+\tfrac12
 <\tfrac94 ,
\]
by $\log(1000/3)<5.81$ (sum the exponential series through
degree $15$). By azimuthal symmetry we may pair the capped
kernel with $l-1$ and the remainder with $l-b/2$.
We apply Cauchy--Schwarz to the first term. The second is bounded by
\[
 \frac b{2\pi}\int_{0.994}^1
 \left(\sqrt{\frac2{1-z}}-\sqrt{\frac2{0.006}}\right)dz
 =\frac{b\sqrt{0.012}}{2\pi}<0.0175b.
\]
All the field identities follow for bounded $l$ by smoothing
under rotations. The fields converge uniformly by the integrable
kernel bound near the pole and $L^2$ convergence away from it.

We use the weighted estimate
\begin{align}
 \langle l|Z|^2\rangle
 &\le \left(\tfrac16+\tfrac{\sqrt{5D}}{42}\right)H
 +\left(\tfrac b{12}+\tfrac{\sqrt{15D}}{36}\right)G
 +\frac{2\sqrt D+4\sqrt{3X}}{18}\sqrt{HG}
 +\frac{\sqrt D}{9}X .\label{sc:sp:cubic}
\end{align}
Integration by parts gives
$\langle h|\nabla h|^2\rangle=3\langle h_2^3\rangle+
5\langle h_1^2 h_2\rangle$. The respective cubic moments are
bounded in absolute value by $(2\sqrt5/7)Y^{3/2}$ and
$(2/\sqrt5)X\sqrt Y$. For the first write
$h_2=\xi^{\mathsf T}Q\xi$ with $Q$ symmetric and trace free.
Then $Y=2\operatorname{tr}(Q^2)/15$ and
$\langle h_2^3\rangle=8\operatorname{tr}(Q^3)/105$ by integration
of monomials. At an extremum for fixed $Y$ two eigenvalues coincide
by the multiplier equations. The second bound follows by subtracting
$X$ from $h_1^2$ and using $\langle h_1^4\rangle=9X^2/5$.
These estimates give the $H$ and $X$ terms of \eqref{sc:sp:cubic}
since $\sqrt5/18\le 1/9+\sqrt5/126$.

The terms linear in $g$ equal
$\langle g(|\nabla h|^2+6h^2)\rangle/36
=\langle g(2h_2^2+8h_1h_2)\rangle/36$, by integration
by parts and projection onto degrees four and three. Use
$\|h_2^2-Y\|_2\le2Y$ and $\|h_1h_2\|_2\le\sqrt{3XY}$ from the
addition formula. Finally $\langle l|\nabla f|^2\rangle\le bG/12$
and
\[
 \langle g\nabla h\cdot\nabla f\rangle
 =\left\langle\left(\nabla^2h-\tfrac12\Delta h\,\mathrm{Id}\right)
     [\nabla f,\nabla f]\right\rangle\le\sqrt{15Y}\,G/12 .
\]
The trace-free Hessian vanishes on $h_1$ and its operator norm
on $h_2$ is the eigenvalue spread of $Q$ restricted to the tangent
plane, at most $\sqrt{2\operatorname{tr}(Q^2)}$. This proves
\eqref{sc:sp:cubic}.

To handle the negative multiplier $\lambda$ in case 2 we use
\begin{equation}\label{af:pk:loss}
 w^{3/2}-v^{3/2}-s_3\le \tfrac32 R(L_\xi/2-v).
\end{equation}
Indeed replacing the section by $(v,w)$ increases the integral of
$3\sqrt u/2$ by at most $3R/2$ times the length added.
On a nonempty ray the added length is at most the left
endpoint of the last interval minus $v$, hence at most $L_\xi/2-v$.

Set $q=3\theta/5$, $\lambda=(2B_0-4-3\theta)/3$ and
$b_*=b+3R(-\lambda)_+/4$. In the second test take
$(\alpha,g_0,m,k)=(3.225,4.48,0.072,11.7)$ in case 1
and $(2.732,3.356,0.093,10)$ in case 2.
The radial inequality is
\begin{align}
 C_\xi-1+q(s_5-1)+\lambda(s_3-1)-B_0(l-1)
 &\le \alpha(l-1)^2+2g_0v+b_*(L_\xi-2v).
 \label{af:pk:ray}
\end{align}
To see this, put $x=\sqrt w$, $z=\sqrt v$. We have
$C_\xi\le x^4+z^4+b(L_\xi-2v)$. By \eqref{af:pk:loss} and the
upper estimates for $s_j$ it suffices to prove
\[
 (x-1)^2 f(x)+z^2\big[2g_0-B_0-2\alpha(x^2-1)+\lambda z
                      +(\alpha-1)z^2+qz^3\big]\ge0,
\]
where
\[
 f(x)=(\alpha-1)(x+1)^2-q(x^3+2x^2+3x+3/2)-\lambda(x+1/2).
\]
In both cases $f(0),f(R)>0$ and $f'(0)=2f(0)>0$.
The derivative is quadratic with negative leading coefficient,
so the minimum on any closed subinterval of $[0,R]$ is at an endpoint.
In case 2 the bracket is bounded below by
$2g_0-B_0-2\alpha(R^2-1)-\lambda^2/(4(\alpha-1))>0.0015$.
In case 1, $\lambda>0$ and $2g_0>B_0$, so only $x>1$ needs attention.
There $f(x)>0.35$ and
\[
 2\alpha(x+1)+(B_0-2g_0)/(x-1)
 \le 2\alpha(R+1)+(B_0-2g_0)/(R-1)<1.97 .
\]
Since $\alpha-1+2\sqrt{q\lambda}>3.1$, the left side of the
polynomial inequality is at least
$0.35(x-1)^2-1.97(x-1)z^2+3.1z^4\ge0$.

\smallskip
For the two boundary tests, let $x$ bound $\sqrt D$ from above.
By \eqref{sc:sp:sup}
we may take
\begin{gather*}
 z_0=k(0.0175b+3x/2),\qquad y=(B_0+\sqrt{B_0^2-z_0^2})^{-1},\\
 c=(1/\sqrt2-\sqrt{m(B_0-mz_0^2)})_+^2 .
\end{gather*}
The first test temporarily uses $B_0=1$, $\alpha=1/3$, $g_0=1/2$, $k=1.9$,
$m=y$ and $c=0$. In both tests $z_0<B_0$ throughout the
respective ranges. In the second test we check
\[
 m<1/(2B_0),\qquad c<1/32,\qquad
 (y-m)z_0^2/2<g_0-b_* .
\]
The first test integrates the pointwise bound
$1\ge(1-yk^2|Z|^2)\tau+kZ\cdot\nu$ on $\partial E$.
This follows by Cauchy--Schwarz since $k|Z|\le z_0$.
For the second test we claim
\begin{equation}\label{sc:sp:support}
 B_0-u\tau^2\ge
 (B_0-u-\min\{y,m+c/u\} k^2|Z|^2)\tau+kZ\cdot\nu .
\end{equation}
For $y$ use Cauchy--Schwarz and $u\tau^2\le u\tau$. For $m+c/u$
apply the arithmetic--geometric mean inequality twice,
\begin{align*}
 B_0(1-\tau)+m\tau k^2|Z|^2
 &= (B_0-mk^2|Z|^2)(1-\tau)+mk^2|Z|^2\\
 &\ge2k|Z|\sqrt{m(B_0-mz_0^2)(1-\tau)},\\
 u\tau(1-\tau)+c\tau k^2|Z|^2/u
 &\ge2\tau k|Z|\sqrt{c(1-\tau)}.
\end{align*}
Their sum dominates $kZ\cdot\nu\le k|Z|\sqrt{1-\tau^2}$, since
\[
 2\sqrt{m(B_0-mz_0^2)}+2\tau\sqrt c
 \ge \sqrt2-(1-\tau)/(2\sqrt2)\ge\sqrt{1+\tau}
\]
by $c\le1/32$ and concavity of the square root.
Project \eqref{sc:sp:support} radially, using $m+c/u$ at
the last endpoint $w=l+v$ and $y$ at all others. The sum of
$u$ times the chosen coefficient is at most
$ml+c+yL_\xi-(y-m)v$. Since $\int u\tau^2\,d\mu=U+1-d$,
the radial inequality \eqref{af:pk:ray} gives
\begin{equation}\label{sc:sp:master}
 \mathcal F\ge \tfrac k2(H+G)-k^2\langle(ml+c)|Z|^2\rangle
 -\alpha D+\left(B_0-g_0-\tfrac{y+m}2z_0^2\right)L ,
\end{equation}
where $\mathcal F=(B_0+1)d-U-\theta T$.
Indeed we have used the bound
\[
 2g_0v+b_*(L_\xi-2v)+[yL_\xi-(y-m)v]z_0^2
 \le [g_0+(y+m)z_0^2/2]L_\xi ,
\]
which follows from $2v\le L_\xi$ and
$(y-m)z_0^2/2<g_0-b_*$. In the first test the same
estimate \eqref{sc:sp:master} holds with $\mathcal F=d$,
by \eqref{sc:sp:delta}.

Let $e,J$ bound $D/3+L/2$ and $(D+bL)/2$, respectively. Put
\[
 N=\frac k2-k^2\lambda_{\max}
 \begin{pmatrix}
 (m+c)/6+m\sqrt5\,x/42 & m(x+6J)/18\\
 m(x+6J)/18 & (mb+c)/12+m\sqrt{15}\,x/36
 \end{pmatrix}.
\]
By \eqref{sc:sp:cubic} and the largest eigenvalue bound, the first
two terms in \eqref{sc:sp:master} are bounded below by
$N(H+G)-k^2mxX/9$, using $X\le3J^2$. Any positive lower
bound for $N$ suffices here. Substituting $H+G=D-\delta^2-2X/3$,
$\delta^2\le e(D/3+L/2)$ and $X\le3J(D+bL)/2$ yields
$\mathcal F\ge C_1D+C_2L$, where
\[
\begin{aligned}
 C_1&=N(1-e/3-J)-k^2mxJ/6-\alpha,\\
 C_2&=B_0-g_0-(y+m)z_0^2/2-N(e/2+bJ)-k^2mxbJ/6 .
\end{aligned}
\]

The first test gives $C_1D+C_2L\le d_0$. Maximizing the three
linear forms $D,D/3+L/2,(D+bL)/2$ on this triangle improves
the bounds simultaneously. Starting with $(x,e,J)=(0.182,0.029,0.048)$,
valid by $D\le D_0$ and \eqref{sc:sp:delta}, we use the recurrence
\begin{equation}\label{ray:contract}
\begin{aligned}
 x&\gets\min\{x,\sqrt{d_0/C_1}\},\\
 e&\gets d_0\max\{1/(3C_1),1/(2C_2)\},\\
 J&\gets (d_0/2)\max\{1/C_1,b/C_2\}.
\end{aligned}
\end{equation}
We make three iterations, updating all bounds simultaneously.
At each step $C_1>0.188$ and $C_2>0.25$. The final bounds are
\[
 (x,e,J)=(0.175,0.012,0.021),\qquad (0.12,0.005,0.008)
\]
respectively. In particular $D=D_0$ is impossible.

Hold $e,J$ fixed at these bounds and now let $x=\sqrt D$.
On an interval in $x$ take $P_i,Q_i$ to be the chords of $C_i$
in the first and second tests, respectively. We claim
\[
 P_1 x^2+P_2 L\le d_0,\qquad
 (1+B_0)d-U-\theta T\ge Q_1 x^2+Q_2 L .
\]
Indeed $y,m,c$ are nonnegative, increasing and convex in $x$,
as are the entries of the matrix defining $N$.
The largest eigenvalue is convex and increasing in the entries
of a nonnegative symmetric matrix, by the Rayleigh quotient
on nonnegative vectors. Thus $N$ is concave. Replace it by
its chord \emph{before} substituting for $H+G$. All remaining
nonaffine terms of $C_i$ are negatives of convex products of
nonnegative increasing convex functions, proving the claim.

Trisect $[0,0.175]$ in case 1 and $[0,0.12]$ in case 2.
At the four endpoints of each partition
$P_1,P_2,Q_1>0.06$ and the side bounds on $z_0,m,c,y,N$ hold,
hence also between them. On each third the quartic
\[
 x^2(P_2Q_1-P_1Q_2)+d_0Q_2
\]
has all five Bernstein coefficients greater than $0.00004$.
For each product of four linear factors we
average the products of endpoint values with exactly $j$ right
endpoints for coefficient $j$, adjoining constant factors $1$
as needed. The least coefficients exceed $0.000043$ and
$0.000064$, respectively. These rational comparisons and
\eqref{ray:contract} use square roots rounded up to multiples of
$10^{-10}$ except in $y,c$, where they are rounded down. This
enlarges $y,c$ and the matrix entries, and lowers the endpoint
values used for $N$.
If $Q_2<0$, substitute $L\le(d_0-P_1x^2)/P_2$ and use the
quartic. For $Q_2\ge0$ the conclusion is immediate. This proves
\eqref{af:pk:weighted} for $D\le D_0$.

\smallskip
The exclusions at $D_0$ and the bounds for $D<D_0$ pass to sets
of finite perimeter. To see this, take strict smooth approximations in
$BV$, translate to the centroid and dilate to volume $V_0$.
The radii are at most $R+o(1)$ by using level sets of mollifications.
The moments $T$ and $D$ converge, the latter since
$\langle|l_E-l_F|\rangle\le(2\pi)^{-1}\int_{E\triangle F}|x|^{-1}\,dx$
and $l$ is uniformly bounded. The boundary integral defining $U$
converges by the continuity theorem for strict convergence of
vector measures. Pass to a subsequence on which $L$ converges,
using \eqref{sc:sp:delta}. The estimates through \eqref{sc:sp:master}
hold in the limit, using the actual parameters before taking
limits. The strict bounds persist under small perturbations
of the endpoint parameters. In particular one may first take limits in
the first test, exclude $D=D_0$, and then apply the second test
at the limiting moments.

Finally the continuous Steiner symmetrization of Brock
\cite[Section~2]{BrockC} provides an $L^1$-continuous path from
$E$ to its Steiner symmetral in any direction, preserving volume
and inclusion in $B_R$. The perimeter is nonincreasing by
\cite[(2.16)]{BrockC} with the linear integrand, applied to
mollifications of the indicator, followed by $L^1$ contraction
and lower semicontinuity. The transverse first
moments are unchanged by preservation of fibre lengths, and
the longitudinal first moment is multiplied by $e^{-t}$. Indeed
on each fibre consisting of finitely many intervals their centers
move by the factor $e^{-t}$ up to first contact, by the interval
rule, monotonicity and preservation of measure. At contact
touching intervals become one interval whose center is the
length-weighted mean. Iteration by the semigroup rule gives the
identity. Almost every fibre has this form by $BV$ slicing.
Thus the path keeps the centroid at the origin.

Iterate full symmetrizations, at each step choosing a direction
maximizing the decrease of $\int_E|x|^2\,dx$. Such a direction
exists by continuity of rotations and $L^1$ contraction. The
decreases tend to zero, and $BV$ compactness gives a subsequential
$L^1$ limit. In every direction the limit has zero decrease,
so almost every fibre is a centered interval by strict minimization
of its second moment. Hence the limit is invariant under all
reflections through zero and agrees almost everywhere with the
ball, by the interval property. In particular $D$ tends to zero
along the subsequence. If $D\ge D_0$ initially, one of the paths
must meet $D=D_0$, contradicting its exclusion. This proves
\eqref{af:pk:weighted} in full generality.

\smallskip
To apply the overlap comparison, put
\[
 B_a=\frac{3\cdot2^a}{a(1+a)(3+a)},\quad
 \beta=\frac{5-a}{2}\rho^{a-3},\qquad
 \gamma=\frac{3-a}{2}\rho^{a-5} .
\]
We use the inequality
\begin{equation}\label{af:pk:over}
 B_a(1-q_s)\le (aB_a-\beta+2\gamma)d+
 \left(\frac{2^{a-1}}{3+a}-\tfrac23\beta+2\gamma\right)U+
 \tfrac23\gamma T .
\end{equation}
This is \eqref{sc:ex:over} with $\beta=\beta_\rho$ and
$\gamma=\gamma_\rho$.

Write $A=1+B_0$ and choose $\rho=1.80,1.75$ in cases 1 and 2,
respectively. We show
\[
 aB_a-\beta+2\gamma+
 A\max\left\{\frac{2^{a-1}}{3+a}-\tfrac23\beta+2\gamma,
             \frac{2\gamma}{3\theta}\right\}<B_a/t_s .
\]
Indeed put $h=(5-a)/(2\rho^3)$, $g=(3-a)/(2\rho^5)$.
Subtracting the left side from the right and multiplying by
$(1+a)(3+a)2^{-a}$ gives the smaller of
\[
 3\left(\frac{1-\sigma^{-a}}{a(\sigma-1)}-1\right)
 -J+(1+a)(3+a)(\rho/2)^aK
\]
with
\[
 (J,K)=
 \left(A(1+a)/2,(1+2A/3)h-(2+2A)g\right)
 \quad\text{or}\quad
 \left(0,h-(2+2A/(3\theta))g\right).
\]
The affine functions $K$ are positive at the two endpoints of
each interval. Use $L_*=0.231049<\log\sigma$, $\sigma-1<0.259922$
and bound $\log(2/\rho)$ above by $0.1054$ and $0.1336$,
respectively. Taylor bounds give
\[
 \frac{1-\sigma^{-a}}{a(\sigma-1)}
 \ge\frac{L_*-L_*^2a/2+L_*^3a^2/6-L_*^4a^3/24}{0.259922},
 \qquad
 (\rho/2)^a\ge1-z+z^2/2-z^3/6,
\]
where $z=0.1054a$ or $0.1336a$, respectively.
With $a=0.45+2.55x$ in case 1 and $a=0.65x$ in case 2,
write either lower polynomial as $\sum_{j=0}^6 b_jx^j$.
The constant and linear coefficients control all four polynomials.
Indeed substitution gives $b_0>0.0018$, $b_1>0.109$ and
\[
 b_2-\sum_{j=3}^6(-b_j)_+>-0.067 .
\]
For the last comparison the respective rational lower bounds,
in the order of the two choices of $(J,K)$, are $-0.067,1.15$
in case 1 and $0.101,0.070$ in case 2. Hence on $[0,1]$
\[
 \sum_{j=0}^6 b_jx^j>0.0018+x(0.109-0.067x)\ge0.0018 .
\]
Now $d\le t_s(1-q_s)$, \eqref{af:pk:over} and \eqref{af:pk:weighted}
force $d=0$. The isoperimetric equality case finishes the proof.
\end{proof}

\subsection{Perimeter at the crossing and the inverse-square interaction}

We interpolate before taking positive parts. The following
estimate will also be used for the projection and boundary tests.

\begin{lemma}\label{common:box}
Let $W$ be continuous on each coordinate segment of a rectangle
and twice differentiable in its relative interior.
On a side of length $L$ suppose $\partial_{ii}W\ge-K$, with
$K\ge0$ valid throughout the rectangle. Two endpoint upper
bounds $A,B$ give the upper bound
\begin{equation}\label{common:edge}
 \max(A,B)+\frac{(e-|A-B|)_+^2}{4e},
 \qquad e=KL^2/2,
\end{equation}
on the whole segment, with the fraction zero for $e=0$.
The mean of $W$ is at most $(A+B)/2+e/6$. Both bounds also hold for
a supremum of functions with the same second derivative bound
and common endpoint bounds. The maximum estimate iterates in
any order of the coordinates.
For an expression in Bernstein form it applies separately to
each control, including after restriction to a subinterval.
\end{lemma}
\begin{proof}
In the unit coordinate $t$, adding $et^2$ gives a convex
function. Thus every function and their supremum lie below
$(1-t)A+tB+et(1-t)$. Completing the square gives
\eqref{common:edge}, and integration gives the mean estimate.
The bound increases in $A,B$, so it can be applied first to
parallel edges and then to the segments joining them. Bernstein
weights are nonnegative and sum to one. Subdivision at $z$
replaces adjacent controls $u,v$ successively by
$(1-z)u+zv$, preserving upper bounds.
\end{proof}

In particular, on $2N$ cells of length $1/N$ covering $[-1,1]$,
the integral of a supremum is bounded by the trapezoidal sum
of the endpoint suprema plus
\begin{equation}\label{common:mean}
 2N\cdot\frac1N\cdot\frac K{12N^2}
 =\frac K{6N^2}.
\end{equation}
The family may vary between cells. With distinct lower bounds
$-K_I$ on cells $I$ of lengths $|I|$, the correction is
$\sum_I K_I|I|^3/12$. In particular, omitting terminal cells
estimated separately does not increase \eqref{common:mean}.

We couple the Coulomb energy to the curvature equation at exponent
$s$. For $1\le s\le2.01$, $a=3-s$, $|E|=V_0$ and $t=t_s$, put
\[
 B_a=\frac{3\cdot 2^a}{a(1+a)(3+a)},\qquad
 Q=\frac{B_a}{t},\qquad
 d=p-1,\qquad \delta=1+t-p-tq_s .
\]

\begin{numericallemma}\label{rc:rad:bounds}
For $1\le s\le2.01$, if $E$ minimizes at $t=t_s$ with $p\le1.26$, then
\[
 0\le\delta<0.00492,\qquad d<D(a).
\]
On $[1,2]$ the right-continuous function $D$ takes the successive values
\[
 0.12,\quad0.11,\quad0.095,\quad0.085,\quad0.075,\quad0.07,\quad0.06,\quad0.055
\]
on the eight equal subintervals, with $D(2)=0.055$.
Extend it by $D(a)=0.12$ for $0.99\le a\le1$.
\end{numericallemma}

\begin{proof}
On the boundary write $h=H(x)$, where $H$ is the sum of the
principal curvatures. The Euler equation reads
\begin{equation}\label{rc:rad:euler}
 \int_E |x-y|^{-s}\,dy
 =\frac{V_0}2\big[(3+a) B_a+Q(2-h-(1+a)d-(3+a)\delta)\big].
\end{equation}
Indeed $D_s(B)=2\pi V_0 B_a$. On $1-82/8192\le a\le2$
we have $-8\le h\le7.1$. For the
upper bound use $\delta\ge0$ and $2+(3+a)t<7.1$.
For the lower bound use
$q_s\ge (1+a/3)(2/3)^a p^{-a}>0.45$, $t>0.7$ and
\[
 \frac{2}{V_0Q}\int_E|x-y|^{-s}\,dy\le
 \frac{6t}{a B_a}=\frac{2t(1+a)(3+a)}{2^a}<10.18.
\]
Here $(3+a)t$ and $t(1+a)(3+a)2^{-a}$ decrease in $a$, by
$t'/t=-(\log\sigma)/(\sigma^a-1)$ with derivative in $a$.

For a bounded connected $C^2$ domain, the flux estimates
\eqref{is:ang:low} and \eqref{is:kappa:low} give
\begin{equation}\label{rc:rad:flux}
 q_1+\frac1{4\pi}\int_{\partial E}\Phi(H)\,dS\ge C_0-C_1p,
 \qquad \Phi(h)=C_2h_++C_3h_+^2,
\end{equation}
with the following two choices of $(C_0,C_1,C_2,C_3)$.
In test 0 choose
$(1.795568,\allowbreak0.746827,\allowbreak0.020605,\allowbreak0.006013)$ and set
$(p_-,p_+,\delta_0)=(1+D(a),1.26,0)$.
In test 1 choose
$(1.877977,\allowbreak0.783188,\allowbreak0.040852,\allowbreak0.00545925)$ and set
$(p_-,p_+,\delta_0)=(1,1.12,0.00492)$.
Only the enclosing-region estimate and the one-dimensional test
functions enter \eqref{rc:rad:flux}. No stationarity with respect to
the inverse-square interaction is used. In each test we exclude
$p_-\le p\le p_+$ and $\delta\ge\delta_0$ simultaneously.
The first test yields $p<1.12$, as required for the second.

Put $R=3.6$, $b=15/(8\pi)$ and take the frequencies $(k_i)=(5.25,9.4)$. Define
\[
 W(r)= A r^{a-1}-br+cr^2-
       \sum_{i=1}^2 g_i r\sin(k_i r)/k_i,\qquad
 F(r)=\int_{\min\{r,R\}}^R W(v)\,dv .
\]
Take $T$ continuous piecewise linear with nodes $j/10$,
$0\le j\le36$, and $T(0)=T(R)=0$, extended by zero for $r>R$.
We use $g_i\ge0$ and $W\ge0$ for $r\ge R$, verified below.
Define both vector fields at once by
\[
 (Z_F,Z_T)(x)=\int_E\frac{x-y}{|x-y|^3}\otimes
              (F(|x-y|),T(|x-y|))\,dy .
\]
Using $F'\ge-W$ in the divergence identity gives
\[
 \frac1{4\pi}\int_{\partial E}Z_F\cdot\nu\,dS
 \ge V_0 F(0)-V_0 A B_a q_s+q_1-V_0 c/3 .
\]
In fact the distributional divergence of the kernel is
$4\pi F(0)$ times the Dirac mass at zero plus $F'(r)/r^2$,
and the identity on $E$ follows by mollification. The sine terms
are nonnegative after integration, by the spherical average of
$|\int_E e^{ik_i\omega\cdot x}\,dx|^2$.
The surface divergence identity gives
$\int_{\partial E}(H Z_T\cdot\nu-\operatorname{div}_{\partial E}Z_T)\,dS=0$,
since the kernel of $Z_T$ has locally integrable first derivatives.
With $r=|x-y|$, $v=(x-y)\cdot\nu(x)/r$ we have
\begin{align*}
 Z_F\cdot\nu+hZ_T\cdot\nu-\operatorname{div}_{\partial E}Z_T
 &=\int_E \frac{G_h(r,v)}{r^2}\,dy,\\
 G_h&=(F+hT)v+(1-3v^2)T/r-(1-v^2)T'.
\end{align*}

On each curvature interval choose constants $\beta,\mu$ with
$\mu\ge0$, $\beta R^{a-1}+\mu R^2\ge0$. Put
\[
 J=2\pi\int_0^R\int_{-1}^1
       (G_h(r,v)-\beta r^{a-1}-\mu r^2)_+\,dv\,dr .
\]
Subtracting these two terms, using \eqref{rc:rad:euler} and bounding the
positive part by its integral over the entire ball of radius $R$
centered at $x$, we obtain from \eqref{rc:rad:flux} and the two
divergence identities
\begin{equation}\label{rc:rad:bracket}
\begin{aligned}
 0&\le\max_h \mathcal B(a,p,h,\delta),\\
 \mathcal B&=p\big(\Phi(h)+V_0\mu+J\big)-C_0+C_1p\\
 &\quad+V_0\left[-F(0)+A(B_a-Q(d+\delta))+c/3\right.\\
 &\qquad\qquad\left.+\frac{p\beta}2\big((3+a)B_a+Q(2-h-(1+a)d-(3+a)\delta)\big)\right].
\end{aligned}
\end{equation}
At a shared endpoint we use both choices. We verify
$A+p_+(3+a)\beta/2\ge0$ and $A>0$, so we may replace $\delta$
by $\delta_0$. Convexity in $h$ on each interval reduces the
maximum to its two endpoints. At fixed $a,h$ the bracket is
quadratic in $p$.

\smallskip
First take $1\le a\le2$. At each of the $33$ knots $a=1+j/32$, $0\le j\le32$, the variables are
\[
 A,\ c,\ (T(i/10))_{i=1}^{35},\ (\beta_i,\mu_i)_{i=1}^{20},\
 g_1,\ g_2 .
\]
The parameters $A,c,T,g_1,g_2$ are the same on the whole boundary.
Only the pair $\beta_i,\mu_i$ depends on the curvature interval $i$.
The curvature intervals have endpoints
\[
\begin{gathered}
 -8,-3,-1,-0.3,0.4,0.9,1.3,1.55,1.75,1.88,2.02,\\
 2.14,2.26,2.4,2.55,2.85,3.25,3.85,4.65,5.65,7.1 .
\end{gathered}
\]
We interpolate linearly in $a$ subject to
\[
\begin{gathered}
 0\le A\le1,\quad 0\le c\le0.12,\quad
 0\le g_1\le0.09,\quad 0\le g_2\le0.04,\quad |T'|\le0.3,\\
 |\beta|\le0.4,\quad 0\le\mu\le0.3,\qquad
 |\partial_a A|\le1,\quad |\partial_a\beta|\le4 .
\end{gathered}
\]
Here and below we take radial derivatives on each interval
of linearity. Since $T-rT'$ is constant between consecutive knots,
we also impose
\[
 2\sum_{j=1}^{35}\left|T-rT'\right|_{r=(2j+1)/20}
       \big[(10/j)^2-(10/(j+1))^2\big]\le2.
\]
These constraints on the knot values and their successive
differences are closed and convex, so they hold between knots.
We also impose the lower bounds at the mesh points specified below
and require $A\ge10^{-9}$ at the knots.

We divide $[1,2]$ at $1.0625$ and $1.25$ and use meshes
on the three successive closed intervals with spacings $\Delta=1/2048$,
$1/1024$ and $1/512$, respectively.
At a shared endpoint we take the larger spacing and the larger range
of $p$. The conditions at every mesh point are
\[
\begin{gathered}
 A+p_+(3+a)\beta/2\ge10^{-4},\qquad \beta R^{a-1}+\mu R^2\ge10^{-4},\\
 W(r)\ge2\cdot10^{-4},\quad r=3.6+j/100,\quad 0\le j\le190,\\
 L\big(A L^{a-2}+cL-b-\textstyle\sum_i g_i/k_i\big)\ge10^{-4},
 \quad c-A(2-a)L^{a-3}\ge10^{-4},\qquad L=5.5.
\end{gathered}
\]
The absolute second derivatives of the five expressions in $a$
are less than $50$ on each mesh interval by the coefficient
bounds. Also $|\partial_{rr}W|\le6$ for $R\le r\le L$.
The total interpolation error is at most
$(50/512^2+6/100^2)/8<10^{-4}$. Beyond $L$ the lower bound
$A r^{a-2}+cr-b-\sum_i g_i/k_i$ for $W(r)/r$ is increasing and
positive by the last two tests.

At fixed $p,h$ the bracket at $\delta_0$ is bounded by the chord
joining its endpoint values plus $2400\Delta^2/8$. To obtain this
constant, note that on $[1,2]$ the functions $B_a,Q$ and their first and
second derivatives in absolute value are bounded respectively by
$(0.75,0.8,1.84)$ and $(0.75,0.225,0.31)$. For $Q$ use
\[
 Q=\frac{3\log\sigma}{\sigma-1}
 \int_0^1 \frac{(2\sigma^{-z})^a}{(a+1)(a+3)}\,dz .
\]
The logarithmic derivative of the integrand has magnitude at most
$0.3$ and derivative at most $0.3125$. Convexity bounds $Q$ by
its endpoint maximum. The corresponding bounds for $R^a/a$ are
$(6.48,5.2,10.6)$. In \eqref{rc:rad:bracket} these bounds give
$|\partial_{aa}(\mathcal B-pJ)|<300$. With
$X=B_a-Q(d+\delta_0)-R^a/a$ and
$Y=(3+a)B_a+Q(2-h-(1+a)d-(3+a)\delta_0)$ we have
$|X'|\le6.1$, $|X''|\le12.6$, $|Y'|\le7.5$, $|Y''|\le15$.
The only nonlinear terms in $\mathcal B-pJ$ are $V_0(AX+p\beta Y/2)$.

For $J$ interpolate inside the positive part, using its convexity
and Lipschitz constant one. The radial moments needed here and
below follow from a single identity. For $0<b_0\le b_1$,
$R\ge1$ and integers $n\ge0$,
\begin{equation}\label{rad:logmom}
 \int_0^R\sup_{b_0\le b\le b_1}r^{b-1}|\log r|^n\,dr
 =\frac{n!}{b_0^{n+1}}+
 \left.\frac{d^n}{db^n}\frac{R^b-1}{b}\right|_{b=b_1}.
\end{equation}
This follows by splitting the integral at one and differentiating
the two power integrals.
With $\ell=|\log r|$ and $0.989\le a\le2$, this gives
\[
 \int_0^R\sup_a r^a(\ell^2+2\ell)\,dr<47,\qquad
 \int_0^R\sup_a r^{a-1}(0.4\ell^2+8\ell)\,dr<54 .
\]
Here $1.28093<\log(3.6)<1.28094$, by summing sixteen terms of
the series for $2\operatorname{arctanh}(13/23)$ with its geometric
tail. The first bound controls $Fv$ after reversing the radial
integrals and using $\int_{-1}^1|v|\,dv=1$. The second controls
$-\beta r^{a-1}$. Thus $300+2\pi\cdot1.26(47+2\cdot54)<2400$,
as claimed.

At a fixed radius the integrand is $q(v)_+$ for a quadratic
$q(v)=A'v^2+B'v+C'$. Partition $[-1,1]$ at its interior
roots, with the zero polynomial contributing zero. Then
\begin{equation}\label{rad:primitive}
 \int_{-1}^1 q(v)_+\,dv
 =\sum_{(l,u):\,q>0}
   \left[\frac{A'v^3}{3}+\frac{B'v^2}{2}+C'v\right]_{l}^{u}.
\end{equation}
Thus only a radial quadrature is necessary. There is also a
one-sided rational bound that avoids locating the roots. Let
the angular step be $1/N$.
On a panel $[x,y]$ the difference between $q$ and its chord is
$-A'(v-x)(y-v)$. Taking positive parts, integrating, and
summing the panels gives
\begin{equation}\label{rad:chord}
 \int_{-1}^1 q_+\,dv\le
 \frac1N\sum_{j=-N}^N{}' q(j/N)_++\frac{(-A')_+}{3N^2},
\end{equation}
where the two endpoint terms have half weight. There is no
angular correction for a convex quadratic.

We apply the trapezoidal rule in $r$ and $v$ with spacings
$\epsilon=1/800$ and $1/N=1/2048$, respectively, using the one-sided
slopes of $T$ on each radial interval. In the first radial interval
we include the additional nodes $\epsilon 2^{-i}$, $1\le i\le18$, taking
$T/r=T'(0+)$ at zero and $0^0=1$. An upper bound for $J$ is the
resulting sum plus $0.00013$. To see this, linear interpolation
of any smooth function $f$ on an interval of length $l$ gives
an integrated absolute error at most $l^2\int |f''|/8$, by the
Green kernel for the second derivative. The same bound from above
applies to the positive part. The integral in $r$ of the absolute
second derivative of $G_h-\mu r^2$ on the open pieces is at most
$13$, since
\[
 \int_0^R |W'|\,dr
 \le AR^{a-1}+bR+cR^2+\sum_i g_i(R/k_i+R^2/2)<8.3 ,
\]
the terms with $T/r$ contribute at most $2$ by the sum involving
$T-rT'$, and $2\mu R\le2.16$.
For $r^{a-1}$ the analogous integral on $[\epsilon,R]$ is at
most $(a-1)\epsilon^{a-2}\le1/(17\epsilon)$, using
$e\log(1/\epsilon)>17$. Each dyadic interval $[l,2l]$ similarly
contributes at most $1/(17l)$ before multiplication by $l^2$.
On the interval at zero use $0\le r^{a-1}\le1$.
The angular second derivative before taking the positive part is
bounded by $2.4$ since $|T'|,|T/r|\le0.3$. By \eqref{rad:chord}
its contribution is at most $4\pi R\cdot2.4/(12N^2)$.
Thus the total upper error for $J$ is at most
\[
 \frac{4\pi}8(13\epsilon^2+0.8\epsilon/17)
 +4\pi\epsilon 2^{-18}+\frac{4\pi R\cdot2.4}{12N^2}<0.00013.
\]

\smallskip
At a mesh point let $\mathcal B^+$ denote the bracket with $J$
replaced by its trapezoidal sum plus $0.00013$. With $\Delta$
the adjacent spacing specified above, the numerical bounds are
\begin{equation}\label{rad:minimax}
 \min_{\text{admissible knots}}\
 \max_{\substack{a\ {\rm on\ the\ mesh},\ 1\le i\le20\\
                 h\ {\rm endpoint\ of\ interval}\ i,\ p_-\le p\le p_+}}
 \big(\mathcal B^+(a,p,h,\delta_0)+300\Delta^2\big)
 \ \le\
 \begin{cases}
 -0.000062 &\text{in test }0,\\
 -0.00045  &\text{in test }1.
 \end{cases}
\end{equation}
Each minimization has $33\cdot79$ coordinates. At fixed $a,h,p$
a nonnegative weighted sum of positive parts is the maximum over
the subsets of summands retained. Each choice of subset and $p$ thus gives
one affine constraint on the unknowns. For given knot values the most
restrictive constraint is obtained by retaining precisely the positive
summands and comparing the endpoint values of the quadratic in $p$
with any interior maximum. Adding these affine constraints successively
gives a convex minimization problem. For an upper bound
we can round the knot values to multiples of $10^{-9}$ and test
the constraints and entire maximum again. The sign comparison
is therefore finite even with the minimum restricted to this lattice.

We round outwards to multiples of $10^{-14}$. The mesh intervals
containing $\pi,\sigma$ have lower endpoints
$3.14159265358979$ and $1.25992104989487$, respectively.
Successive square roots and integer comparisons give the dyadic
powers.
For $F$ the sine terms in a primitive of $W$ are
$-g_i(\sin(k_i r)-k_i r\cos(k_i r))/k_i^3$.
After reduction modulo $2\pi$ to arguments of magnitude less than
$4$, we use the Taylor polynomials through degree $40$ for cosine
and $41$ for sine with error less than $10^{-14}$.

At each radial node we round the quadratic and constant coefficients
in $v$ up to multiples of $10^{-9}$ and the linear coefficient
down, adding the whole possible error of the latter to the constant.
For an upper polynomial $10^{-9}(A'v^2+B'v+C')$ we sum the positive
parts at $v=j/N$ by integer arithmetic, with half weights at
$j=\pm N$. For $A'<0$ the relevant indices satisfy
\[
 (2A'j+B'N)^2\le N^2((B')^2-4A'C').
\]
In the convex case use $z_+=z+(-z)_+$. When $A'=0$ the
positive indices form an interval and one sums an arithmetic
progression. Equivalently, \eqref{rad:primitive} at the radial
nodes with just the radial error gives an upper bound no larger
than this corrected sum, by the angular interpolation estimate.
Increasing the three coefficients of the quadratic in $p$
only increases its maximum, since $p\ge1$. This gives the
one-sided comparisons in \eqref{rad:minimax}. By the chord
and quadrature estimates both contradict \eqref{rc:rad:bracket}.

For $1-82/8192\le a\le1$ the same argument applies with
$D=0.12$, since $r^{a-1}$ is still integrable at zero.
We take three frequencies $(5.25,9.7,13.95)$ in $W$.
Adjoining $g_3$ to the same minimization and retaining only
the two endpoint knots in $a$ gives $2\cdot80$ coordinates per test.
The new curvature endpoints are
\[
\begin{gathered}
 -8,-2,-0.4,0.3,0.9,1.35,1.65,1.82,1.94,2.04,2.14,\\
 2.24,2.35,2.48,2.63,2.8,3,3.35,4.1,5.3,7.1.
\end{gathered}
\]
Under linear interpolation all the coefficient bounds hold
with the frequency bounds replaced by $0\le g_i\le0.12$.
With spacing $\Delta=1/8192$ in $a$ and spacing $1/200$ for
the test of $W$ on $[R,L]$, the five auxiliary tests hold with
the same margins. The second derivative bounds are now $50$ in
$a$ and $22$ in $r$, the latter by
\[
 A|(a-1)(a-2)|R^{a-3}+2c+\sum_i g_i(2+k_i L)<22.
\]
Thus the interpolation error is still less than $10^{-4}$.

We use the chord allowance $3000\Delta^2/8$ for the bracket.
Indeed the bounds for each function and its first two derivatives
can be taken as $(0.76,0.85,2)$ for $B_a$, $(0.61,0.25,0.34)$
for $Q$ and $(3.61,1.08,4.1)$ for $R^a/a$ by the preceding formulas.
Thus $|X'|\le2.1$, $|X''|\le6.5$, $|Y'|\le7.1$, $|Y''|\le14$,
so $|\partial_{aa}(\mathcal B-pJ)|<300$. The two bounds
following \eqref{rad:logmom} already cover this range.

For the radial quadrature we take $\epsilon=1/2400$ and $15$ dyadic
subdivisions at zero, with $\rho=\epsilon 2^{-15}$.
We retain $N=2048$ and substitute $1$ for $r^{a-1}$ only at
the zero node. On $[0,\rho]$ the error before angular
integration is bounded above by $3\rho$. In fact
$\rho^{a-1}<1.21$, so the error from the power term is at most
$0.4\rho(\rho^{a-1}/a+1.21)$. The variation of $F$ on this
interval is at most $\int_0^\rho |W|<2\rho$ and the remaining
terms are affine or quadratic in $r$, with interpolation error
at most $0.3\rho^2$. On $[\rho,R]$ we have
\[
 \begin{gathered}
 \int_\rho^R|W'|\,dr
 \le A\rho^{a-1}+bR+cR^2+\sum_i g_i(R/k_i+R^2/2)<8.3,
 \\
 \int_l^R |(r^{a-1})''|\,dr\le (1-a)l^{a-2}\le1/(60l)
 \end{gathered}
\]
for $\rho\le l\le R$. The total upper error for $J$ is therefore
at most
\[
 \frac{4\pi}8(13\epsilon^2+0.8\epsilon/60)
 +12\pi\rho+\frac{4\pi R\cdot2.4}{12N^2}<0.000018.
\]
With these changes use \eqref{rad:minimax}, replacing $0.00013$
by $0.000018$ and $300\Delta^2$ by $375\Delta^2$. At positive
nodes enclose negative powers by reciprocation. The numerical
upper bounds are $-0.000031$ and $-0.00060$, respectively.
This proves the two exclusions.
\end{proof}

At $s=2$ scaling converts the bound at the crossing into a
product inequality for arbitrary pieces of a drop.

\begin{lemma}
For every set $A$ of positive finite volume and finite perimeter,
\begin{equation}\label{is:lem:gap}
 \frac{P(A)D_2(A)}{8\pi^3}
 \ge \frac{199}{200}\left(\frac{|A|}{V_0}\right)^2 .
\end{equation}
\end{lemma}
\begin{proof}
Set $c=199/200$. Here $t_2=\sigma$ and $D_2(B)=2\pi^2$.
By Lemma~\ref{found:exist} there is a minimizer at $t=\sigma$.
Its perimeter satisfies $p<\sigma<1.26$ by
Lemma~\ref{early:middle}, so Lemma~\ref{rc:rad:bounds} gives
$\delta<0.00492<1-c$. Hence \emph{every} normalized set satisfies
\begin{equation}\label{found:line}
 p+\sigma q_2\ge \sigma+c .
\end{equation}
If $t\le\sigma$, interpolation with $p\ge1$ gives
$p+tq_2\ge1+(1-(1-c)/\sigma)t\ge1+ct$.
If $t>\sigma$, an actual minimizer satisfies $1\le p<\sigma$
by Lemma~\ref{early:middle}, so \eqref{found:line} gives
\[
 p q_2\ge\frac{p(\sigma+c-p)}{\sigma}
       =c+\frac{(\sigma-p)(p-c)}{\sigma}\ge c .
\]
In either case $p+tq_2\ge2\sqrt{ct}$ at every minimizer.

To pass to volumes where attainment is unknown, fix $W>0$.
The continuous function $e_2(V)/V$ diverges at zero by
isoperimetry. Let $V$ be its \emph{smallest} point of minimum
on $(0,W]$. For every $0<u<V$ the quotients at $u$ and $V-u$
are strictly larger, whence $e_2(V)<e_2(u)+e_2(V-u)$.
Lemma~\ref{found:binding} gives a minimizer at $V$. Scaling
with $t=(\pi/2)(V/V_0)^{2/3}$ gives
\[
 \frac{e_2(W)}W\ge\frac{e_2(V)}V
 =3\sqrt{\frac{\pi}{2t}}(p+tq_2)\ge6\sqrt{c\pi/2}.
\]
Apply this at $W=|hA|$ for every $h>0$ and minimize
$\big(h^{-1}P(A)+hD_2(A)\big)/|A|$ in $h$. The result is
$2\sqrt{P(A)D_2(A)}/|A|\ge6\sqrt{c\pi/2}$, which is
\eqref{is:lem:gap}.
\end{proof}

Below we use only the weaker constant $0.96$.

\subsection{Plane cuts, diameter and outer radius}

Consider first $s=2$. A cap of small volume may still have large
height. To bound its contribution to the diameter, we delete one
side of a plane cut and restore the volume by dilation.

\begin{numericallemma}\label{is:proj:support}
Suppose $E$ is a minimizer at $V_*(2)$ and $p-1\le 7/1000$.
After dilation to volume $4\pi/3$ and translation to volume centroid zero,
$E\subset B_{1.32}$.
\end{numericallemma}

\begin{proof}
Put $V_0=4\pi/3$, $d=p-1$, $M=\sup_E|x|$ and
$I=V_0^{-1}\int_E|x|^2\,dx$. The functional at this normalization
is $p+\sigma q_2$ with $\sigma<1.26$. In the next two proofs
we use $t$ for a volume fraction and $s$ for a height on the
unit ball.

Fix a unit vector $e$. For $z$ in the projection of $E$ put
\[
 t(z)=V_0^{-1}|E\cap\{x\cdot e>z\}|,\qquad
 \pi b(t(z))=\mathcal H^2(E\cap\{x\cdot e=z\}).
\]
The section area is bounded below on compact subintervals of the
projection by openness and connectedness. Thus $t$ is strictly
decreasing with locally Lipschitz inverse $z(t)$.
Denote the corresponding inverse for the unit ball by $s(t)$, so
$t=(1-s)^2(2+s)/4$. Write
\[
 b_0=1-s^2,\qquad w=b_0/b=\frac{d}{ds}z(t(s)),
\]
since $-z'(t)=4/(3b)$ almost everywhere.
The centering condition gives
$\int_{-1}^1(z(t(s))-s)b_0\,ds=0$. Integrating the derivative gives
\begin{equation}\label{is:proj:max}
 \sup_E x\cdot e-1=\int_{-1}^1(1-t)(w-1)\,ds.
\end{equation}
For every increasing $C^1$ function $\alpha:[-1,1]\to[-1,1]$,
\begin{equation}\label{is:proj:cost}
 p\ge\frac14\int_{-1}^1
 \left(b_0\alpha'/w+2\sqrt{b_0(1-\alpha^2)w}\right)\,ds .
\end{equation}
To prove this, put $v=\nu\cdot e$ on $\partial E$ and apply
$1\ge\alpha v+\sqrt{1-\alpha^2}\sqrt{1-v^2}$ at $s=s(t(x\cdot e))$.
The first term integrates to $\int_E\alpha'/w\,dx$ by divergence,
first clipping $s$ at $\pm(1-\varepsilon)$ and using monotone
convergence on the volume side. By coarea and planar isoperimetry
the second integrates to at least $\int 2\pi\sqrt{(1-\alpha^2)b}\,dz$.
Changing variables gives \eqref{is:proj:cost}.

For almost every cut we have
\begin{equation}\label{is:proj:width}
 b\ge b_0-2\sqrt d .
\end{equation}
Let $r=\min(t,1-t)$ and $S$ denote the area of the original
surface on the smaller side. For $0<j<2$, the Wulff inequality
for that piece, with a unit spherical cap of height $j$ pointing
into the smaller side, gives
\begin{equation}\label{is:proj:cap}
 S-(1-j)\pi b\ge4\pi (j^2(3-j)/4)^{1/3}r^{2/3}.
\end{equation}
In fact let $n$ point into the smaller side, and take
$K=B_1((j-1)n)\cap\{x\cdot n\ge0\}$. The support function
vanishes at $-n$ and is at most $1-(1-j)n\cdot\nu$ at unit $\nu$.
Its integral on the boundary of the piece lies between
$3|K|^{1/3}(rV_0)^{2/3}$ and $S-(1-j)\pi b$ by the Wulff inequality
and divergence. Translation of $K$ does not affect the integral.

Define $h,k>0$ by $h^3+3bh=8r$, $k^3+3bk=8(1-r)$.
Taking $j=2h^2/(h^2+b)$ in \eqref{is:proj:cap} gives
$S\ge\pi(h^2+b)$, the area of the spherical cap of height $h$
and base radius $\sqrt b$. Similarly $4\pi p-S\ge\pi(k^2+b)$.
Suppose $b\le b_0$. At $b=b_0$ the heights are $1-|s|$ and $1+|s|$,
so $m=(h+k)/2\ge1$, and $0\le l=(k-h)/2<1$. Addition and
subtraction of the equations give
\[
 b=\frac4{3m}-\frac{m^2}3-l^2,\qquad
 p\ge\frac{h^2+k^2+2b}4=\frac{m^2+2/m}3=:P_m,
 \qquad 1-2r=\frac{l(3P_m-l^2)}2 .
\]
Since $1-2r=|s|(3-s^2)/2$ and $P_m\ge1$, we have $l\le|s|$.
Thus
\[
 b_0-b\le\frac{(m-1)(m^2+m+4)}{3m}\le 2\sqrt{P_m-1}
 \le2\sqrt d ,
\]
where the middle inequality follows by squaring and using
$12m(m+2)-(m^2+m+4)^2=(m-1)(16-m^3-3m^2)\ge0$
for $1\le m\le4^{1/3}$. This proves \eqref{is:proj:width}.

Suppose $d\le d_0$ and $m_0>1$ satisfies
$P_{m_0}=(m_0^2+2/m_0)/3\ge1+d_0$. Set
\[
 l_0(v)=v,\qquad l_{i+1}(v)=\frac{v(3-v^2)}{3(1+d_0)-l_i(v)^2},
 \quad 0\le v\le1.
\]
Then for every $n\ge0$,
\begin{equation}\label{is:proj:sharper}
 b\ge \frac4{3m_0}-\frac{m_0^2}3-l_n(|s|)^2.
\end{equation}
To check this let $l_*$ be the root in $[0,1]$ of
$l_*(3P_{m_0}-l_*^2)=|s|(3-s^2)$. Then $l_*\le|s|$ and
$l_*\le l_i(|s|)$ by induction. Replace $l_n$ on the right
of \eqref{is:proj:sharper} by $l_*$, and call the result $b_*$. If
$b_*>0$, the two height equations at $b_*$ are solved by
$m_0-l_*$ and $m_0+l_*$. Both heights decrease strictly with
the section area. Thus $b<b_*$ would imply $m>m_0$ and
$p\ge P_m>P_{m_0}$, a contradiction. Also each $l_i$ increases in $v$.
In this section we use $n=40$.

Put $u=(1-r)^{2/3}$. For $0\le\gamma\le 0.3$ with
$\gamma(M^2+I)\le1$, write
\[
 K(r)=\frac{1-u+1.26(u^{-1}-u)}r-1.12\gamma u^2.
\]
When $K(r)^3 r<1$ we claim
\begin{equation}\label{is:proj:ends}
 b\ge \tfrac43\big(\sqrt{r/K(r)}-K(r)r\big).
\end{equation}
Let $A$ be the smaller piece and put
$\Delta q_2=(D_2(E)-D_2(E\setminus A))/(2\pi^2)$.
For $x\in A$, Cauchy--Schwarz and the centroid identity give
\[
 \int_{E\setminus A}\frac{dy}{|x-y|^2}
 \ge\frac{V_0^2(1-r)^2}{\int_E|x-y|^2\,dy}
 \ge V_0(1-r)^2\gamma .
\]
Thus $\Delta q_2\ge 8r(1-r)^2\gamma/9$. Deleting $A$ and
restoring the volume by dilation yields
\[
 p+\sigma q_2\le \frac1u\left(p-\frac{S-\pi b}{4\pi}\right)
                +\frac{\sigma}{u^2}(q_2-\Delta q_2).
\]
Since $p+\sigma q_2\le1+\sigma$ and $q_2\le1$, it follows that
\begin{align*}
 \frac{S-\pi b}{4\pi}
 &\le p(1-u)+\sigma q_2(u^{-1}-u)-\sigma\Delta q_2/u\\
 &\le 1-u+\sigma(u^{-1}-u)-\tfrac89\sigma r u^2\gamma\le rK(r).
\end{align*}
The last inequality uses $(u^{-1}-u)/r\ge4/3$. Also $K$ is
increasing by convexity of $1-u$ and $u^{-1}-1$ as functions of $r$.
Now use \eqref{is:proj:cap} at
$j=6K(r)^{3/2}\sqrt r/(1+2K(r)^{3/2}\sqrt r)<2$ to
obtain \eqref{is:proj:ends}.

\smallskip
Put $d_0=0.007$ and $m_0=1.086$, so $P_{m_0}>1+d_0$.
Take $\alpha=s+Ax+Bx^2-Jx^3$, $x=(1+s)/2$.
By \eqref{is:proj:max} and \eqref{is:proj:cost},
\begin{align*}
 \sup_E x\cdot e-1&\le d_0Z+\int_{-1}^1 F(s,\sqrt w)\,ds ,\\
 F(s,v)&=(1-t)(v^2-1)+\tfrac Z4
 \left(3b_0-b_0\alpha'/v^2-2v\sqrt{(1-\alpha^2)b_0}\right).
\end{align*}
For $\gamma=0$ take $(Z,A,B,J)=(20.1,0.034,0.292,0.466)$.
This gives $M<1.326$, so $0.27(M^2+I)\le0.54(1.326)^2<1$.
We may therefore repeat the estimate with $\gamma=0.27$ and
$(Z,A,B,J)=(19.4,0.046,0.270,0.456)$ to obtain $M<1.314$.

We have $0.6\le\alpha'\le1.1$,
$|\alpha''|\le0.56$, $|\alpha'''|\le0.35$, $\alpha(-1)=-1$
and $\alpha(1)=0.86$. It suffices to maximize over $v\ge0.2$.
For $s\le0$ we have $1-\alpha^2\le2.2b_0$, giving
$F_v\ge0$ up to $0.2$. For $s\ge0$ the derivative in $v^2$ is
at least $1-t-Zv^2/(16\alpha')>0$ up to $0.2$ by completing
a square in $\sqrt{b_0}$. For $0.2\le v\le4$, $F_{ss}\ge-2800$.
To see this, use $(b_0\alpha')''\le3$ and, by concavity of the
geometric mean,
\[
 (\sqrt{(1-\alpha^2)b_0})''
 \le |\alpha''|\sqrt{b_0/(1-\alpha^2)}\le 1 .
\]
Here $1\pm\alpha\ge0.6(1\pm s)$.

Divide $[-1,1]$ at multiples of $1/N$, $N=2000$.
On a cell $x\le |s|\le y=x+1/N$, take for $W$ the least
of the applicable bounds
\[
 \frac{1-y^2}{1-y^2-2\sqrt{d_0}},\qquad
 \frac{3(1+y)}{2\sqrt{(2+x)/K}-K(1-x)(2+x)},\qquad
 \frac{1-x^2}{4/(3m_0)-m_0^2/3-l_{40}(y)^2}.
\]
Use positive denominators only. For the middle bound put
$r=(1-x)^2(2+x)/4$, $K=K(r)$ and require $K^3r<1$. These
estimates for $w$ follow from \eqref{is:proj:width}, \eqref{is:proj:ends}
and \eqref{is:proj:sharper}, respectively. Round $u$ down and the
successive upper bounds on $l_i$ up to multiples of $10^{-9}$.
On every cell $1\le W<10$. We maximize $F$ at each endpoint
over $[0.2,\sqrt W]$. The trapezoidal sum of the endpoint maxima
plus $2800/(6N^2)$ bounds the integral by \eqref{common:mean}.

After rounding square roots outwards
to multiples of $10^{-9}$, the function in $v$ has the form
a constant plus $L v^2-K/v^2-B_1 v$, with $L,K,B_1\ge0$.
It suffices to test the endpoints
and the first zero of $2Lv^4-B_1v^3+2K$ if it gives a maximum.
For $L>0$ this polynomial decreases up to $3B_1/(8L)$ and
increases thereafter. One may test the two adjacent grid points
of step $10^{-9}$ enclosing its minimum on the interval. If the
polynomial is negative at either point use bisection on the left
to enclose the first zero when present. Otherwise any interior
maximum must lie between these two points. In a final bracket
use the left endpoint for $-B_1v$ and the right endpoint for the
other terms. At $L=0$ the bound is immediate. The two upper bounds on $M$ are at most $1.32552049816$ and $1.313004741312$,
respectively. This proves the lemma.
\end{proof}

\begin{numericallemma}[Projected diameters]\label{is:proj:diam}
Let $E$ be a minimizer at $V_*(2)$, scaled to volume $4\pi/3$
with centroid zero. Write $d=p-1$, $D=\operatorname{diam}(E)$
and $M=\sup_E|x|$. Put $d_0=0$ and define the sequences
\[
 \begin{aligned}
 (d_i)_{i=1}^7&=(0.015,0.03,0.05,0.065,0.08,0.10,0.12),\\
 (R_i)_{i=1}^7&=(2.78,3.07,3.40,3.62,3.83,4.15,4.30),\\
 (M_i)_{i=1}^7&=(1.50,1.71,1.96,2.17,2.34,2.59,2.70).
 \end{aligned}
\]
For every $1\le i\le7$,
\begin{equation}\label{is:proj:sequence}
 d\le d_i\quad\Longrightarrow\quad D<R_i,\qquad M<M_i .
\end{equation}
\end{numericallemma}

\begin{proof}
We use the notation of the preceding proof. For larger perimeter
excess the cut estimate improves if we retain the interaction within
the smaller piece. Set $d_-\le d\le d_+$ and
$0\le\gamma\le0.05$ with $\gamma(M^2+I)\le1$.
For $A$ the smaller piece, put
\[
 z=\frac{P(A)}{4\pi r}
   =\frac{S+\pi b}{4\pi r},\qquad u=(1-r)^{2/3}.
\]
By \eqref{is:lem:gap}, $P(A)D_2(A)/(8\pi^3)\ge0.96r^2$ in the
present normalization. Thus $\sigma D_2(A)/(2\pi^2)\ge1.20r/z$.
Since $\sigma q_2\le \sigma-d$, the deletion comparison gives
\begin{align*}
 \frac{S-\pi b}{4\pi r}
 &=z-\frac{b}{2r}
 \le \frac{(1+d)(1-u)+(\sigma-d)(u^{-1}-u)}r
          -\frac89\sigma\gamma u^2-\frac{1.20}{uz}\\
 &\le K(r)-\frac{1.20}{uz},\qquad
 K(r)=\frac{(1+d_-)(1-u)+(1.26-d_-)(u^{-1}-u)}r
         -1.12\gamma u^2 .
\end{align*}
The first bound decreases in $d$. Its coefficient of $\sigma$
is $(u^{-1}-u)/r-8\gamma u^2/9>0$ because $1-u^2\ge r$.
Thus we may replace $\sigma$ by $1.26$ in both terms together.
Again $K$ is increasing in $r$.

On a cell $x\le |s|\le y$ put
$r_v=(1-v)^2(2+v)/4$, $K_0=K(r_x)$ and
$\beta=1.20/(1-r_y)^{2/3}$. For a proposed upper bound $W\ge1$
we may first test
\[
 W\left(\frac4{3m_0}-\frac{m_0^2}3-l_{40}(y)^2\right)\ge 1-x^2,
\]
which suffices by \eqref{is:proj:sharper} with $d_0=d_+$.
Otherwise suppose $w>W$. If $y<1$ then
\[
 z+\beta/z\le K_0+\frac{b}{2r}
 \le K_0+\frac{2(1+y)}{(1-y)(2+y)W}=:Q,
\]
because $b=b_0/w$ and $2(1+v)/((1-v)(2+v))$ increases in $v$.
If $Q^2<4\beta$ this is impossible. Otherwise the larger root gives
\[
 z\le\frac{Q+\sqrt{Q^2-4\beta}}2,\qquad
 \frac{S-\pi b}{4\pi r}\le C:=K_0-\frac{2\beta}{Q+\sqrt{Q^2-4\beta}} .
\]
For $y=1$ use $C=K_0$ directly. We must have $C>0$
by the spherical cap estimate $S\ge\pi(h^2+b)$. If $C^3r_x<1$,
as in \eqref{is:proj:ends} we have $b\ge\tfrac43(\sqrt{r/C}-Cr)$.
Consequently $w>W$ is also impossible whenever
\[
 W\left(2\sqrt{(2+x)/C}-C(1-x)(2+x)\right)\ge 3(1+y).
\]
Only the stated inequalities on each cell enter these tests.

The width in direction $e$ is $\int_{-1}^1 w\,ds$.
With $L=1$ for $D-2$ and $L=1-t$ for $M-1$, both excesses
have the following upper bound by \eqref{is:proj:max} and \eqref{is:proj:cost},
\[
 d_+Z+\int_{-1}^1\sup_{0<v\le\sqrt W}
 \left[L(v^2-1)+\frac Z4\left(3b_0-\frac{b_0\alpha'}{v^2}
 -2v\sqrt{(1-\alpha^2)b_0}\right)\right]ds .
\]
Here $W$ is the bound on each cell. For $D$ take
$\alpha=s-As-Bs^3$ and for $M$ take $\alpha=s+Ax+Bx^2-Jx^3$,
where $x=(1+s)/2$.

For $1\le i\le7$ take $[d_-,d_+]=[d_{i-1},d_i]$.
We use $\gamma=0$ except in the estimate for $M$ on
$[0.10,0.12]$. There we first obtain $D<4.30$, so that we can
take $\gamma=0.05$. Indeed $M^2+I\le D^2$ by averaging
$|x-y|^2\le D^2$ over $y\in E$, and $0.05(4.30)^2<1$.

Use the $i$th entry of each vector below. For both estimates choose
\[
 10^4m_0=(11274,11829,12396,12756,13081,13476,13837)_i.
\]
For $D$ choose
\[
 \begin{aligned}
 100Z&=(2400,1808,1495,1383,1326,1279,1255)_i,\\
 10^3 A&=(15,22,29,40,69,102,125)_i,\\
 10^3 B&=(123,190,261,293,283,272,263)_i.
 \end{aligned}
\]
For $M$ use instead
\[
 \begin{aligned}
 100Z&=(1378,1038,903,889,886,886,901)_i,\\
 10^3 A&=(43,41,312,292,271,246,225)_i,\\
 10^3 B&=(478,721,14,2,1,1,1)_i,\\
 10^3 J&=(749,1105,723,709,700,692,685)_i.
 \end{aligned}
\]
Since both sequences of bounds in \eqref{is:proj:sequence}
increase, the estimates on these closed intervals imply the
stated estimates on $[0,d_i]$.

Use $N=1600$ and $x=i/N$, $y=(i+1)/N$, $0\le i<N$.
On every cell the tests for $W$ hold at $15$. Starting from
$[1,15]$, we bisect fourteen times. At each step the midpoint
replaces the upper endpoint if it satisfies the tests and the
lower endpoint otherwise. The estimate requires only that the
final upper endpoint satisfy the tests.
We round $(1-r_x)^{2/3}$ down, $(1-r_y)^{2/3}$ and the upper bounds
for $l_i$ up, $\sqrt{Q^2-4\beta}$ up and $\sqrt{(2+x)/C}$ down
to multiples of $10^{-9}$. This increases $K_0$ and $C$, and
decreases $\beta$.

The cubics satisfy $|\alpha|\le1$, $0.08\le\alpha'\le1.4$,
$Z<200\alpha'$ and $|\alpha''|,|\alpha'''|\le2$ by substitution.
The maximization may again be restricted to $v\ge0.2$.
For $D$ or for $M$ with $s\ge0$, use
$L-Zv^2/(16\alpha')>0$ up to $0.2$. For $M$ and $s\le0$
use $1-\alpha^2\le 2.8b_0$. For $0.2\le v\le4$ the pure
second derivative in $s$ of the expression in brackets is at least
$-4000$. Indeed $(b_0\alpha')''\le10$ and
$(\sqrt{(1-\alpha^2)b_0})''\le25$ as $1\pm\alpha\ge0.08(1\pm s)$.
As in the preceding proof, we maximize at the endpoints and apply
the trapezoidal rule with error allowance $4000/(6N^2)$. This gives
the strict upper bounds displayed in the lemma.
\end{proof}

To transfer \eqref{is:proj:sequence} across $s=2$, we compare
the change in dilation cost with the change in self-interaction
of the deleted cap.

\begin{numericallemma}\label{rc:ext:trbound}
Let $1\le s\le2.01$ and let $E$ be a minimizer at $t=t_s$, normalized
to volume $V_0$ and volume centroid zero. Put
$d=p-1$, $D=\operatorname{diam}(E)$ and $M=\sup_E|x|$.
Then the seven implications \eqref{is:proj:sequence} hold
with the same $d_i,R_i,M_i$.
For $s\le2$, $d\le0.007$ implies $M<1.314$.
For $s\ge2$, $d\le0.122$ implies $D<4.26$ and $M<2.68$.
\end{numericallemma}

\begin{proof}
Write $m_s=2D_s(B)/V_0^2$. First suppose $1\le s\le2$
and put $h=a-1$.

For an arbitrary set $F$ of volume $V_0$ let $P_0=P(F)/(4\pi)$.
By \eqref{is:lem:gap},
$D_2(F)/D_2(B)\ge0.96/P_0$. Put $L=0.72/P_0$. The kernel
$(L^h|z|^{-2}-|z|^{-s})_+$ is radial and decreasing.
Thus by the Riesz rearrangement inequality
\[
 \frac{2D_s(F)}{V_0^2}\ge
 L^h\frac{2D_2(F)}{V_0^2}
 -3\int_0^L(L^h-v^h)(1-3v/4+v^3/16)\,dv .
\]
Since $m_2=9/4$, the first term is at least $3L^{1+h}$.
Use $1-3v/4+v^3/16\le 1-0.70v$ for $0\le v\le L$.
After integration we obtain
\begin{equation}\label{rc:ext:capinteraction}
 \frac{D_s(F)}{D_s(B)}
 \ge \frac{(1+a)(3+a)}{3}
 \left(\frac{0.36}{P_0}\right)^a
 \left(1+\frac{0.252\,a h}{(1+a)P_0}\right).
\end{equation}

For almost every plane cut denote by $A$ the smaller piece,
by $S$ the area of the original surface on that side, and by
$\pi b$ the section area. Put
\[
 r=|A|/V_0,\qquad u=(1-r)^{1/3},\qquad
 z=\frac{P(A)}{4\pi r}=\frac{S+\pi b}{4\pi r},\qquad
 I=V_0^{-1}\int_E |x|^2\,dx .
\]
Here $0<r\le1/2$. Let $0\le\gamma\le0.3$ satisfy
$\gamma(M^2+I)\le1$. Jensen's inequality for $v^{-s/2}$ gives
\[
 \int_{E\setminus A}|x-y|^{-s}\,dy
 \ge V_0(1-r)^{1+s/2}\gamma^{s/2}\qquad(x\in A)
\]
because $\int_E|x-y|^2dy=V_0(|x|^2+I)$.
Since $p+t_s q_s\le1+t_s$, comparison with $u^{-1}(E\setminus A)$
gives
\begin{align}
 z-\frac{b}{2r}
 &\le
 \frac{(1+d)(1-u^2)+(t_s-d)(u^{-1-a}-u^2)}r \notag\\
 &\qquad -\frac{2t_s}{m_s}u^{(13-5a)/2}\gamma^{s/2}
 -\frac{t_s}{u^{1+a}}\frac{D_s(A)}{rD_s(B)} .
 \label{rc:ext:deletion}
\end{align}
In fact the dilation factors are $u^{-2}$ and $u^{-3-a}$,
and $t_sq_s\le t_s-d$.

For $0\le d_-\le d$ set
\[
 K(r)=\frac{(1+d_-)(1-u^2)+(1.26-d_-)(u^{-2}-u^2)}r
           -1.12\gamma u^4.
\]
We claim that
\begin{align}
 z-b/(2r)&\le K(r) \qquad (0<r\le1/2),\label{rc:ext:basic}\\
 z-b/(2r)&\le K(r)-\frac{1.20}{u^2\max\{z,100/49\}}
                        \qquad (0<r\le1/8).\label{rc:ext:better}
\end{align}
The first fraction in \eqref{rc:ext:deletion} decreases in $d$.
In the difference of its values at $a=1$ and $a=1+h$, with
$t_2=\sigma$ and $d=d_-$ in both, the terms involving $d_-$
have nonnegative difference. Also $2t_s/m_s\ge 8\sigma/9$.
Indeed $\log(t_s/m_s)$ is concave in $a$, since its second derivative
is
\[
 \left(\frac{\log\sigma}{2\sinh(a\log\sigma/2)}\right)^2
 -\frac1{a^2}-\frac1{(1+a)^2}-\frac1{(3+a)^2}<0 ,
\]
and it suffices to compare the endpoints. Hence the cross term
in \eqref{rc:ext:deletion} is at most $-(8\sigma/9)\gamma u^4$.
Rounding $\sigma$ up to $1.26$ in both the dilation and the cross
terms of the target bound only increases the right hand side,
since $(u^{-2}-u^2)/r\ge4/3$.

To prove \eqref{rc:ext:basic}, subtract the two dilation costs,
multiply by $u^2/t_s$, and put
\[
 P=\sigma/t_s-1=\frac{1-\sigma^{-h}}{\sigma-1},
 \qquad J(u)=\frac{1-u^4}{1-u^3}.
\]
It suffices to have $P J(u)\ge(u^{-h}-1)/(1-u^3)$. This follows
from $P\ge h/\sigma$, $J(u)\ge1$ and
\[
 \frac{u^{-h}-1}{1-u^3}\le\frac{h}{u(1+u+u^2)}<0.54h
 \qquad (h>0).
\]

\smallskip
Suppose $r\le1/8$ and put $v=1/\max\{z,100/49\}$.
Applying \eqref{rc:ext:capinteraction} to $r^{-1/3}A$ with
$P_0=z r^{1/3}\le z/2$ yields
\[
 \frac{D_s(A)}{rD_s(B)}\ge
 0.96 v(1+h/2)(1+h/4)(0.36v)^h(1+hv/4).
\]
We decrease $0.96$ to $0.953$, using $0.953\sigma>1.20$.
After the same subtraction and multiplication, \eqref{rc:ext:better}
will follow from the elementary inequality
\begin{align*}
 &P(J(u)-0.953v)-\frac{u^{-h}-1}{1-u^3}
                 +0.953v(B-1)\ge0,\\
 B&=(1+h/2)(1+h/4)(1+hv/4)(0.36v/u)^h ,
\end{align*}
for $0\le h\le1$, $0<v\le0.49$ and $0.956\le u<1$.

We verify this inequality by reducing it to the corner
$u=0.956$, $v=0.49$. Put $y=-\log u$.
Since $\log(0.36v/u)<-1.69$, we have $B\le1$ and
\[
 \partial_v(vB)
 \le \exp\big[(0.75+1+v/2-1.69)h\big]
 \le 1+0.36h\le1+P .
\]
Here the derivative equals $(1+h/2)(1+h/4)(0.36v/u)^h$
times $1+h+(2+h)hv/4$, and
$1+h+(2+h)hv/4\le(1+h)(1+hv/2)$.
Thus the left side decreases in $v$. Next $J(u)=1+u^3/(1+u+u^2)$
decreases in $y$. The derivative in $y$ of
$(e^{hy}-1)/(1-e^{-3y})$ is at least $h/2$, since
$(e^{hy}-1)/y$ is increasing and at least $h$, and the derivative
of $y/(1-e^{-3y})$ is at least $1/2$ by $\sinh(3y)\ge3y$.
As $0.953v\partial_y B=0.953vh B\le h/2$, this proves the
reduction.

At this corner we have the rational bounds
$J(u)-0.953v>0.837$, $0.231<\log\sigma$, $\sigma-1<0.26$,
$y<0.045$ and $-1.691<\log(0.36v/u)<-1.69$.
These bounds follow, for example, from the exponential series
through degree $20$ with remainder at most $8\cdot2^{21}/21!$.
Taylor's formula bounds the left side from below by
\begin{align*}
 &
 \frac{0.837}{0.26}(0.231h-0.0267h^2+0.00205h^3-0.00012h^4)
 -0.357h-0.0082h^2\\
 &+0.46697\left[(1+h/2)(1+h/4)(1+0.1225h)
             \sum_{j=0}^7\frac{(-1.691h)^j}{j!}-1\right].
\end{align*}
Indeed $e^{0.045h}-1\le0.045h+0.00103h^2$.
On expanding the polynomial we obtain the lower bound
\[
 h(0.0044-0.0142h+0.0486h^2-0.037h^3+0.009h^4)
 \ge h(0.0044-0.0142h+0.0206h^2)\ge0 .
\]
The term $0.009h^5$ uses the bounds
$0.0136,-0.0031,0,-0.0008,-0.0006,-0.00006$
for the coefficients of powers five through ten and $h\le1$.
This proves \eqref{rc:ext:better}.

In Lemma~\ref{is:proj:support} the only dependence of the projection
argument on the interaction is the bound \eqref{rc:ext:basic}
with $d_-=0$ and $u^2$ in place of the variable denoted there by
$u$. Thus its two estimates on $M$ apply unchanged.

For Lemma~\ref{is:proj:diam}, recall the test on a cell
$x\le|\xi|\le y$, where $\xi$ is the height of the corresponding
unit ball section of the same volume fraction. Write
$r_v=(1-v)^2(2+v)/4$, $K_0=K(r_x)$ and
$\beta=1.20/(1-r_y)^{2/3}$. If the geometric test at the final bound $W$ for $(1-\xi^2)/b$
does not suffice, we use deletion. For $y<1$ these cells satisfy
\[
 r_x\le1/8,\quad Q^2\ge4\beta,\quad
 z_+:=\frac{Q+\sqrt{Q^2-4\beta}}2\ge100/49,\qquad
 Q=K_0+\frac{2(1+y)}{(1-y)(2+y)W}.
\]
In this test we allow the same upward rounding of $K_0$ and $z_+$
and downward rounding of $\beta$ as in Lemma~\ref{is:proj:diam}.
The subdivision, parameters and upper bounds for this
comparison are those of Lemma~\ref{is:proj:diam}.

Suppose $(1-\xi^2)/b>W$. By \eqref{rc:ext:better} and monotonicity of
$K$ we obtain
\[
 z+\frac{\beta}{\max\{z,100/49\}}\le Q .
\]
If $z>z_+$ this would imply $z+\beta/z\le Q$, an impossibility.
Hence $\max\{z,100/49\}\le z_+$, and
$z-b/(2r)\le K_0-\beta/z_+$. On the last cell, where $y=1$,
we need only \eqref{rc:ext:basic}. These are precisely the inputs
to the cap and projection calculations in Lemma~\ref{is:proj:diam},
proving \eqref{is:proj:sequence} for $1\le s\le2$.

Now suppose $2\le s\le2.01$. Put $h=s-2$, so $a=1-h$. We use \eqref{rc:ext:deletion} with
$\gamma\in\{0,0.05,0.068\}$ and $d\le0.122$. Since
\[
 t_s<1.2713,\qquad m_s<2.275,\qquad
 0.05^{h/2}>0.985,\qquad u^{5h/2}>0.994 ,
\]
the first two terms there are bounded above by
\[
 \frac{(1+d_-)(1-u^2)+(1.269-d_-)(u^{-2}-u^2)}r
              -1.08\gamma u^4 .
\]
Indeed $1-u^h\ge h(1-u)\ge h(1-u^4)/4$, so
\[
 (t_s-d_-)(u^{-1-a}-u^2)
 \le(t_s-d_-)(1-h/4)(u^{-2}-u^2).
\]
As $t_s-d_->1.12$ and $t_s$ is convex in $h$, we have
$t_s-(t_s-d_-)h/4\le t_s-0.28h<1.269$
by testing $h=0$ and $h=0.01$. We also used
$2\cdot1.259\cdot0.985\cdot0.994>1.08\cdot2.275$.
The numerical bounds follow by taking powers at the endpoints.

For the last term take $F=r^{-1/3}A$. Jensen's inequality applied
to the inverse square kernel and \eqref{is:lem:gap} give
\[
 \frac{2D_s(F)}{V_0^2}\ge
 \left(\frac{2D_2(F)}{V_0^2}\right)^{s/2}
 \ge\left(\frac{2.16}{zr^{1/3}}\right)^{s/2}.
\]
Since $D_s(A)=r^{1+a/3}D_s(F)$, it follows that
\[
 \frac{t_sD_s(A)}{u^{1+a}rD_s(B)}
 \ge \frac{1}{zu^2}
       \frac{t_s(2.16)^{s/2}}{m_s}\,u^h(rz)^{-h/2}
 \ge \frac{1.204}{zu^2}.
\]
Indeed $rz=P(A)/(4\pi)\le p$ by the divergence theorem on the
complementary piece with the constant field normal to the cutting
plane. Thus $u^h>0.997$ and $(rz)^{-h/2}>0.999$. The logarithmic
derivative in $s$ of $t_s(2.16)^{s/2}/m_s$ is
\[
 \frac{\log\sigma}{\sigma^a-1}+\tfrac12\log(2.16)+\log 2
 -\frac1a-\frac1{1+a}-\frac1{3+a}>0,
\]
by $0.99\le a\le1$, and $0.96\sigma\cdot0.997\cdot0.999>1.204$.

Thus in the cap estimate of Lemma~\ref{is:proj:diam} we
replace $1.26,1.12,1.20$ by $1.269,1.08,1.204$, respectively,
for all $0<r\le1/2$. Keep its parameters and subdivision except
for the final range, where $d_+=0.122$ and $m_0=1.3872$.
For $0.10\le d\le0.122$ we first obtain $D<4.35$ with
$\gamma=0$ and then $M<2.70$ with $\gamma=0.05$, since
$M^2+I\le D^2$ and $0.05(4.35)^2<1$.
Repeat both estimates with $\gamma=0.068$, now admissible by
$M^2+I\le2M^2$ and $0.136(2.70)^2<1$. This gives the sharper
bounds above. For $1\le i\le6$ use $\gamma=0$ throughout.
\end{proof}

\begin{numericallemma}\label{rc:ext:small}
For $1\le s\le 2.05$, a minimizer at $t=t_s$ satisfying
$p\le1.007$ is a ball.
\end{numericallemma}
\begin{proof}
We work at volume $V_0$, with the origin at the volume centroid.
Let $d=p-1$, $a=3-s$ and $M=\sup_E |x|$ as above.

For $1\le s\le2$ we have $M<1.32$ by Lemma~\ref{rc:ext:trbound}.
Suppose $2\le s\le2.05$. In this range
\[
 1.259<t_s<1.32,\qquad m_s<2.377,\qquad
 0.27^{s/2}>0.261,\qquad 2^{-1/24}>0.971 ,
\]
as follows by testing the endpoints and taking integer powers.
The deletion estimate \eqref{rc:ext:deletion} holds also here,
as its derivation did not use $a\ge1$. The first fraction decreases
in $d$. Since $u^{-1-a}\le u^{-2}$ and
$u^{(13-5a)/2}\ge u^{4+1/8}\ge0.971u^4$, the estimate implies
\[
 z-\frac b{2r}\le
 \frac{1-u^2+1.32(u^{-2}-u^2)}r-0.98\gamma u^4
\]
for $\gamma=0$ or $0.27$ with $\gamma(M^2+I)\le1$. Indeed
$2\cdot1.259\cdot0.261\cdot0.971/2.377>0.98\cdot0.27$.
Repeat the projection calculation of Lemma~\ref{is:proj:support}
with this upper bound, keeping the same subdivision and cubics.
The bounds for $M$ are $1.329$ and $1.319$, respectively. The second step is justified by
$0.54(1.329)^2<1$. In particular $E\subset B_{1.32}$.

Now $M<1.32$ and $d\le0.007$. Case 1 of
Lemma~\ref{af:pk:local} applies, since $p+t_s q_s\le1+t_s$.
\end{proof}

\subsection{The centroid and two volume moments}

We use both components of the first volume moment in a frame
adapted to the boundary. We interpolate in the exponent while
the expression is still linear in the indicator of $E$.

\begin{numericallemma}\label{rc:cen:end}
Let $0.99\le a=3-s\le2$. Then
a minimizer at $t=t_s$ with $p\le1.26$ satisfies $p-1<0.007$.
\end{numericallemma}

\begin{proof}
Suppose $d=p-1\ge0.007$. Write $t=t_s$,
$\delta=1+t-p-tq_s$, $V_0=4\pi/3$. We normalize $E$ to have volume
$V_0$ and volume centroid zero. Set
\[
 \langle G\rangle=\frac1{4\pi}\int_{\partial E}G\,dS,
 \qquad I=\frac1{V_0}\int_E |x|^2\,dx,\qquad T=I-3/5 .
\]
Thus $\langle1\rangle=p$ and $T\ge0$. Let
$Y=x\cdot\nu$, $Z=|x-Y\nu|$ and $S=Y^2+Z^2$. The divergence theorem gives
$\langle Y\rangle=1$ and $\langle YS\rangle=5I/3$.
In this normalization the curvature equation reads
\[
 H(x)+\alpha\int_E |x-y|^{-s}\,dy=\lambda,\qquad
 \lambda=2+(3+a)t-(1+a)d-(3+a)\delta,
\]
where $\alpha=3t/(2\pi B_a)$ and $B_a=3\cdot2^a/[a(a+1)(a+3)]$.

Put
\[
 \beta=\tfrac{5-a}{2}3^{(a-3)/2},\quad
 \gamma=\tfrac{3-a}{2}3^{(a-5)/2},\quad
 A_*=aB_a-\beta+2\gamma,\quad
 C_*=\frac{2^{a-1}}{a+3}-\tfrac23\beta+2\gamma.
\]

Taking $\rho=\sqrt3$ in \eqref{sc:ex:over} and using
$t(1-q_s)=d+\delta$ gives

\begin{equation}\label{rc:cen:over}
 A_*d+C_*(\langle Y^2\rangle+p-2)+\tfrac23\gamma T-B_a(d+\delta)/t\ge0.
\end{equation}

Let $R,M$ bound the diameter of $E$ and $\sup_E|x|$, respectively.
At each $x\in\partial E$, use an orthonormal frame with first vector
$\nu$ and second vector $e$ such that $x=Y\nu+Ze$. Define
\[
 \chi(r,\omega)=\mathbf 1_E(x-r\omega),\qquad
 \mathcal J(G)=\int_0^R\int_{\mathbb S^2}G\,d\omega\,dr,
\]
where the sphere has area $4\pi$. By the centroid condition,
\begin{equation}\label{rc:cen:mom}
 \mathcal J\big((r^2,r^3\omega_1,r^4/V_0,r^3\omega_2)\chi\big)
  =(V_0,V_0Y,I+S,V_0Z).
\end{equation}
Choose real $b,c,u,v,w,m,k$ and $h\ge0$. Put
\begin{align*}
 F(r)&=b-r^a/a+cr^5/5,\quad G(r)=\alpha r^{a-1},\quad
 f(S)=u+vS+wS^2,\\
 A&=V_0B_a q_s-V_0 b-\tfrac{8\pi}{9}cI+m+\tfrac53kI\\
   &\quad+36h\big(C_*(p-2)+A_*d+\tfrac23\gamma T-B_a(d+\delta)/t\big),\\
 B&=36hC_*Y^2-Y(m+kS)+(2-\lambda Y)f(S)+2Z^2 f'(S).
\end{align*}
Then
\begin{equation}\label{rc:cen:score}
 0\le\big\langle A/p+B+\mathcal J((\omega_1 F+GYf)\chi)\big\rangle .
\end{equation}
The distributional divergence of $z|z|^{-3} F(|z|)$ is
$4\pi b\delta_0-|z|^{-s}+c|z|^2$. Applying this identity with
$z=x-y$, first in $x$ and then integrating in $y\in E$, gives
\[
 \langle\mathcal J(\omega_1F\chi)\rangle
 =V_0b-V_0B_aq_s+\tfrac{8\pi}9 c I .
\]
One can excise a ball around each interior $y$ and use absolute
integrability on $\partial E\times E$. Surface divergence of $xf(S)$
gives
$\langle(2-\lambda Y)f+2Z^2f'+Yf\mathcal J(G\chi)\rangle=0$.
Adding the two identities, the formulas for $\langle Y\rangle$ and
$\langle YS\rangle=5I/3$, and $36h$ times \eqref{rc:cen:over} proves
\eqref{rc:cen:score}.

\smallskip
Write $j=T/d$. For $1\le i\le7$ restrict $d$ to
$[\max\{0.007,d_{i-1}\},d_i]$ and take $R=R_i$, $M=M_i$
as in \eqref{is:proj:sequence}, by Lemma~\ref{rc:ext:trbound}. On each such interval we have
\[
 a\le 2-\frac{(i-4)_+}4,\qquad
 j\le (236,155,109,83,76,77,67)_i.
\]
The first inequality follows from Lemma~\ref{rc:rad:bounds},
the second from $j\le(M^2-3/5)/d$.
For each $i$ split the $j$ interval at
$4$ and $8$. Allow $0\le\delta\le0.0049211$. On each resulting
box take $m,k$ affine in $(d,\delta,T)$ and the other parameters
constant for each choice of $a$. When $a\le1$,
$d\ge0.10$ and $4\le j\le8$, we use the sharper bounds
$R=4.26$, $M=2.68$ from Lemma~\ref{rc:ext:trbound}.

On each exponent subinterval $[a_0,a_1]$ of length
$\Delta$, put $z=(a-a_0)/\Delta$. Use two sets of parameters,
indexed by $i=0,1$. The corresponding expressions in
\eqref{rc:cen:score} at the \emph{same} exponent $a$ are combined
with weights $1-z,z$. Each expression depends linearly on the functions
\[
 B_a,\ B_a/t,\ C_*,\ A_*,\ \gamma,\ \lambda,\ G(r),\ -r^a/a .
\]
For each such scalar function $g$, the cubic in the
Bernstein basis with coefficients
\[
 g(a_0),\quad g(a_0)+\Delta g'(a_0)/3,\quad
 g(a_1)-\Delta g'(a_1)/3,\quad g(a_1)
\]
encloses $g(a)$ at every $z$ after adding
$\frac{\Delta^4}{12}\operatorname{hull}(0,g^{(4)}([a_0,a_1])/4!)$
to both middle coefficients. The Hermite remainder is
$\Delta^4z^2(1-z)^2g^{(4)}(\xi)/4!$ and the middle two basis
functions sum to $3z(1-z)$. The terms in $\lambda$ involving
$d,\delta$ are affine in $a$ and require no remainder.
For the quartic coefficient of index $l=0,\ldots,4$, we combine
the cubic coefficients of index $l$ in the first tuple and $l-1$
in the second. The respective weights are $1-l/4,l/4$.
We omit terms of zero weight. It suffices to prove negativity
at every boundary point for each such coefficient. In the following,
a bar denotes this last weighted sum. Radial remainders may be
chosen pointwise in $r$, independently of $(Y,Z)$.

For a fixed coefficient choose $\ell=(\mu,\zeta,\rho,\eta)$.
Subtract from the radial integrand the moment densities
in \eqref{rc:cen:mom} paired with $(\mu,\zeta,-\rho,-\eta)$ and
add back their integrals. Taking the positive part of the resulting
factor of $\chi$ gives the upper bound
\begin{align*}
 W={}&\overline A/p+\overline B+
 V_0(\mu+\zeta Y-\eta Z)-\rho(I+S)
 +2\pi\int_0^R \mathcal C(C,L)\,dr,\\
 C={}&Y\overline{Gf}-\mu r^2+\rho r^4/V_0,\qquad
 L=\sqrt{(\overline F-\zeta r^3)^2+\eta^2r^6},\\
 \mathcal C(C,L)={}&\int_{-1}^1(C+Lx)_+\,dx.
\end{align*}
The last formula uses rotation invariance. The function $\mathcal C$
is increasing in each argument for $L\ge0$. Its values for
$C\le-L$, $|C|<L$, $C\ge L$ are respectively
$0,(C+L)^2/(2L),2C$.

At fixed $(Y,Z,\ell)$ the first line defining $W$, multiplied by
$p$, has degrees at most $(2,2,1)$ in $(d,j,\delta)$.
We bound $W$ by the largest quotient of corresponding Bernstein
coefficients of $pW$ and $p$, since the latter coefficients are
positive. The estimate outside the integral thus requires eighteen scalar
comparisons.

Divide $[-4,4]\times[0,4]$ into squares and discard any square
on which $S>M^2$. Choose $\ell$ at each vertex and interpolate
bilinearly inside the square. Fix a boundary point in the square
and keep its function $\chi$ fixed throughout the interpolation,
including at the vertices. Before taking positive parts, the only
terms that need not be bilinear are
\[
 H=\overline{B+\phi Yf}+V_0(\mu+\zeta Y-\eta Z)-\rho(I+S),
 \qquad \phi=\mathcal J(G\chi),
\]
where each $G$ is the appropriate cubic coefficient.
If $H_{YY}\ge-K_Y$ and $H_{ZZ}\ge-K_Z$ with $K_Y,K_Z\ge0$,
\eqref{common:edge} with the fraction bounded by $e/4$ gives,
on a square of side $l$, the upper bound
\begin{equation}\label{rc:cen:quad}
 \max_{\text{vertices}} W+l^2(K_Y+K_Z)/8.
\end{equation}
At a vertex the moment identities for the frozen $\chi$ need not
hold. The positive part estimate there uses only $0\le\chi\le1$.

The constants controlling $\phi$ can be taken uniformly
for $0.99\le a\le2$. For $n=0,\ldots,4$,
\[
 \mathcal J\left(r^{a-1}\frac{|\log r|^n}{n!}\chi\right)
 \le 4\pi a^{-n-1}+V_0\le1.06\cdot4\pi+V_0 .
\]
On $r\ge1$ use $|\log r|^n/n!\le r$ and $r^a\le r^2$.
For an endpoint coefficient $0\le\phi\le4\pi\alpha(a_i)/a_i$
by rearrangement. For either interior coefficient enlarge the
corresponding interval on both sides by
\[
 (1.06\cdot4\pi+V_0)\left[
 \frac{\Delta}{3}\big(|\alpha(a_i)|+|\alpha'(a_i)|\big)
 +\frac{\Delta^4}{12}\sum_{n=0}^4
 \sup_{[a_0,a_1]}\frac{|\alpha^{(n)}|}{n!}\right].
\]
This follows by differentiating $G$ with respect to $a$ and applying
the preceding moment estimate term by term.

We truncate at $\epsilon=2^{-40}$ before interpolating in $a$.
When restoring the moments we include the error from the omitted
interval. The combined error at the given boundary point is less
than $10^{-6}$. Indeed the coefficients used satisfy
$|b|,|c|\le10$, $|u|,|v|,|w|\le6$, and all four components of
$\ell$ have modulus less than $100$, also after bilinear interpolation.
We also have $\alpha<2$, since $B_a$ decreases to $2/5$ and $t<1.28$.
Thus $|Y|,|Z|\le4$ give the error bound
\[
 4\pi\int_0^\epsilon
 \left(22+48(1+32+32^2)r^{a-1}
       +100(r^2+2r^3+r^4/V_0)\right)\,dr<10^{-6}.
\]
The bounds on $\phi$ still apply with this cutoff.

Subdivide $[\epsilon,R]$ using $R(i/n)^2$, $1\le i\le n$,
and successive halvings of the first node down to $\epsilon$.
On a subinterval $[v_0,v_1]$ express each polynomial in $r$
in the degree five Bernstein basis. For the power $r^m$ the
coefficient at index $k$ is the elementary symmetric polynomial
of degree $m$ in $k$ copies of $v_1$ and $5-k$ copies of $v_0$,
divided by $\binom5m$. For the nonpolynomial parts of $F,G$,
first omit the Hermite remainder. For each resulting function $g$
take the coefficient enclosure
\begin{equation}\label{rad:bernstein}
 \frac{(5-k)g(v_0)+kg(v_1)}5
 -\frac{(v_1-v_0)^2 k(5-k)}{40}\,g''([v_0,v_1]).
\end{equation}
This is linear interpolation with its second derivative remainder,
using the degree five coefficients of $z(1-z)$ on $[0,1]$.
Then add the interval for the Hermite remainder over the whole
radial subinterval to each coefficient.

As a function of the triple
$(C,\overline F-\zeta r^3,\eta r^3)$, the angular integral is convex
by its positive part representation. At each Bernstein index bound
$C$ from above and take upper bounds on the absolute values of
the other two components. The resulting six bounds on
$\mathcal C(C,L)$, averaged and multiplied by $v_1-v_0$, bound its
integral on the subinterval. Indeed each basis function has integral
$(v_1-v_0)/6$, and convexity applies separately at each radius,
even if the remainders vary with the radius.

\smallskip
For the extremum on the compact set we use the exact
coefficients in $W$ and omit the bars. At fixed $(a,d,j,\delta)$
let the eight coefficients range over
\[
 |b|,|c|\le10,\quad |u|,|v|,|w|\le6,\quad 0\le h\le100,
 \qquad |m|,|k|\le10^5 .
\]
In the exact comparison retain the volume of the frozen
density. More precisely, write $D$ for the factor of $\chi$
after the four moment subtractions, before taking positive
parts. Define $\widehat W$ by replacing $\mu$ in $W$ by
$\mu+\tau$ and minimizing over $|\tau|\le D_*$, where
$D_*=\max_{1/2\le r\le R,\,\omega\in\mathbb S^2}|D|/r^2$.
The elementary threshold identity is
\begin{equation}\label{cen:volume}
 \max_{\substack{0\le\chi\le1\\ \mathcal J(r^2\chi)=V_0}}
 \mathcal J(D\chi)
 =\min_{|\tau|\le D_*}\{\tau V_0+\mathcal J((D-\tau r^2)_+)\}.
\end{equation}
A maximizer fills the superlevel sets of $D/r^2$ in decreasing order,
taking a fraction of the last level if necessary. A threshold
lies in $[-D_*,D_*]$ since $r<1/2$ has volume $V_0/8$ and
$1/2\le r\le R$ has volume greater than $V_0$. Equivalently
one minimizes over $\tau\in D_*[-1,1]$, also when $D_*=0$.
The maximum defining $D_*$ varies continuously, since it stays
away from the singular radius. Dominated convergence in
\eqref{cen:volume} now gives continuity of $\widehat W$ on each
closed parameter box.
Thus the numerical inequality to be used is
\begin{equation}\label{cen:compact}
 \max_{a,d,j,\delta}\min_{b,c,u,v,w,h,m,k}
 \max_{\substack{Y^2+Z^2\le M^2\\ Z\ge0}}
 \min_{\ell\in[-100,100]^4} \widehat W<-2\cdot10^{-6}.
\end{equation}
Take the maximum separately on each closed parameter box
specified above. At the change of radii one may use the larger
radii on the closure of the corresponding range.
For fixed spatial coordinates the bound is convex jointly in
the coefficients and the local multipliers. Thus one can
choose a single global tuple and a separate quadruple at every
vertex by a convex minimization of the largest vertex bound.
The minimum in $\ell$ is taken inside the spatial maximum
because the four local identities hold pointwise.

Only the original four multipliers need to be interpolated.
To see this, fix any density in \eqref{cen:volume}. At the given
exponent we interpolate the two global tuples linearly and combine
the five bilinear local tuples with the degree four Bernstein weights.
Before taking a supremum over densities the expression is
affine in the local tuple. Its value is therefore bounded by
the same combination of the five control bounds, with the
Hermite remainder included. In \eqref{rc:cen:quad} the volume
constraint applies to every frozen density in the derivative
estimates and can be dropped at the vertices. Taking the
supremum last proves the bound for $\widehat W$ throughout
the square, without interpolating an optimizing threshold.

To evaluate \eqref{cen:compact} numerically, we choose the
endpoints of the exponent subintervals in $10^{-4}\mathbb Z$.
At each endpoint we take $b,c,u,v,w,h$ and the affine coefficients
of $m,k$ on $(1,d,\delta,T)$ in $10^{-6}\mathbb Z$
with absolute values at most $100$, retaining the preceding
restrictions. On each candidate interval we use the five controls
above. Starting with two squares of side four, we divide each square
into four whenever the upper bound in \eqref{rc:cen:quad}
is insufficient, to depth at most $15$. We take $n=16,32,\ldots,2048$
by successive doublings. To cover an exponent interval we start at
its left endpoint and adjoin intervals already estimated whose left
endpoints do not exceed the rightmost point reached. The global
coefficients may be chosen independently on different intervals.

We round outwards throughout. For the derivatives in $a$,
we take the hull of the fourth Taylor coefficients over $32$
equal subintervals. For logarithms we reduce the argument by
powers of two and use
$2\sum_{k=0}^{17}z^{2k+1}/(2k+1)$ with $z=(x-1)/(x+1)$,
$|z|\le1/3$, and the geometric remainder. For exponentials we halve
the argument until its modulus is at most $1/4$, apply Taylor's
formula through degree fourteen with the remainder, and recover the
value by repeated squaring. Squaring also verifies the bounds on
square roots.

Numerically the $21$ ranges in $(d,j)$ admit a covering by
$144$ exponent intervals. The bound \eqref{rc:cen:quad} for
the truncated problem is below $-3\cdot10^{-6}$ throughout
($605$ different controls and $544\,574$ accepted squares).
Restoring the omitted integral yields \eqref{cen:compact}.
The bound contradicts \eqref{rc:cen:score} by
Lemma~\ref{num:compact}.
\end{proof}

\begin{lemma}\label{joint:rc}
Let $1.05\le s\le2.01$. The ball is the unique minimizer
at $t=t_s$ up to translations.
\end{lemma}
\begin{proof}
A minimizer exists by Lemma~\ref{found:exist} and satisfies
$p<\sigma<1.26$ by Lemma~\ref{joint:perimeter}. Thus
Lemma~\ref{rc:cen:end} gives $d<0.007$ and
Lemma~\ref{rc:ext:small} gives $d=0$.
\end{proof}

\section{Comparison at a first exponent of failure}\label{sec:first}
We say that uniqueness fails at $s$ if the ball is not the unique
minimizer at $t_s$. This includes the case in which the ball is
not a minimizer.

\begin{lemma}\label{late:first}
If a failure occurs in $2.01<s<3$, there is a least exponent
$s_c$ of failure in this interval. At $s_c$ there is a
nonball minimizer tied with the ball. It satisfies
$0<d<\sigma-1$.
\end{lemma}
\begin{proof}
Let $s_i$ be a sequence of exponents at which uniqueness fails,
converging to the infimum $s_c\ge2.01$ of all such exponents in
the given interval. By Lemmas~\ref{found:exist} and~\ref{rd:pre:reg}
we may choose centered nonspherical minimizers $E_i$ of volume $V_0$
and, after passing to a subsequence, a minimizer $E$ at $s_c$ such that
\[
 \mathbf1_{E_i}\to\mathbf1_E\quad\text{in }L^1,\qquad
 (p_i,M_i)\to(p,M).
\]
If $E=B$, then $(p_i,M_i)\to(1,1)$, contradicting
Lemma~\ref{af:pk:local}. Hence $s_c>2.01$ by Lemma~\ref{joint:rc}.
For each fixed competitor we may pass to the limit in the comparison
with the ball as $s\uparrow s_c$ by dominated convergence. Hence $E$
and $B$ have the same energy. Moreover, $1<p<\sigma$ by the isoperimetric
inequality and Lemma~\ref{joint:perimeter}.
\end{proof}

We fix this minimizer $E$ and write $s=s_c$, $a=3-s\in(0,0.99)$.
For the normalized overlap in \eqref{rd:pre:over} set
\[
 N_y(E)=\int_0^\infty r^{y-1}(g_B-g_E)(r)\,dr,\qquad
 Q_y=\frac{B_y}{t_{3-y}}=
 \frac{3\cdot2^y}{(1+y)(3+y)(\sigma-1)}
              \int_0^{\log\sigma} e^{-yu}\,du .
\]
Thus $N_y=B_y(1-q_{3-y})$ for $0<y<3$. The translation
estimate gives $g_B-g_E=O(r)$ at zero, so $N_0$ is absolutely
convergent. We use
\[
 Q_0=\frac{\log\sigma}{\sigma-1},\qquad
 B_y=\frac1y+\log2-\frac43+O(y)\quad(y\downarrow0).
\]
At $y=0$ we integrate only the difference of the two overlaps.

\begin{lemma}\label{first:power}
At the first failure $N_a=dQ_a$ and $N_y<dQ_y$ for $a<y<3$.
Put
\[
 C=\frac{11}{18}+\frac{(\log\sigma)^2}{24}<0.614 .
\]
For $0\le b\le a$ we have $\log(dQ_b/N_b)\le C(a-b)^2$.
If $\gamma=\log(dQ_0/N_0)\ge0$, then for $a\le A\le1$ and
every $0\le b\le1$,
\begin{equation}\label{eq:transfer}
 \log\frac{dQ_b}{N_b}
 \le\max\left\{C(A-b)_+^2,\,
                 (\sqrt C\,b-\sqrt\gamma)_+^2\right\}.
\end{equation}
\end{lemma}
\begin{proof}
The first two assertions follow from equality of the two energies
and \eqref{main:slope}.
By \eqref{rd:pre:dist} and \eqref{rd:pre:layer},
\[
 \frac{N_y}{3-y}=\int_0^\infty r^{y-4}
   \int_0^r u^2(g_B-g_E)(u)\,du\,dr .
\]
The inner integral is nonnegative, is $O(r^4)$ at zero and vanishes
for $r\ge\max(D,2)$. Thus $N_y/(3-y)$ is positive and, by H\"older's
inequality, logarithmically convex up to and including $y=0$.

For $0\le y\le1$, set $x=y\log\sigma/2$. Direct differentiation gives
\[
 \left(\log\frac{Q_y}{3-y}\right)''
 =\frac1{(1+y)^2}+\frac1{(3+y)^2}+\frac1{(3-y)^2}
  +\frac{(\log\sigma)^2}{4}\left(\frac1{x^2}-\frac1{\sinh^2 x}\right)
 \le 2C .
\]
The sum of the first three terms decreases since $1+y\le3-y$.
The expression in parentheses is bounded above by its limit $1/3$
at zero. Indeed, $(1-x^2/3)\sinh^2x\le x^2$ by the power series for
$(\cosh(2x)-1)/2$, since the ratios of successive coefficients are
$4/((2n+2)(2n+1))\le1/3$ for $n\ge1$.

It follows that $f(y)=\log(N_y/(dQ_y))+Cy^2$ is convex.
Since $f(a)=Ca^2$ and $f'(a)\le2Ca$, its tangent at $a$ gives
$f(b)\ge C(2ab-a^2)$ for $b\le a$. For $b\ge a$ we extend the
secant line through the points with abscissae $0,a$ to obtain
\[
 \log\frac{dQ_b}{N_b}
 \le(b-a)\left(Cb-\frac{\gamma}{a}\right)
 \le(\sqrt C\,b-\sqrt\gamma)_+^2 .
\]
For the last inequality the product is nonpositive if $Cb^2\le\gamma$.
Otherwise we use $Ca+\gamma/a\ge2\sqrt{C\gamma}$.
This proves \eqref{eq:transfer}.
\end{proof}

Near $s=3$ we obtain a second estimate for $b\le a$ by cancelling
the common linear term of the two overlaps before differentiation.
\begin{lemma}\label{crit:cur:transfer}
At the first failure, for $0\le b\le a\le0.26$ we have
\begin{equation}\label{crit:cur:cost}
 \frac{N_b}{Q_b}\ge d-(0.014+0.096d)(a-b)^2,\qquad V_0 Q_b>3.09 .
\end{equation}
\end{lemma}
\begin{proof}
We use \eqref{main:profile} with $0<\theta<1$. By scaling, we have
\[
 F(y):=(1+y)\sigma^{-y}(dQ_y-N_y)
 =(1+y)\int_0^\infty t^{y-1}(g_E-v)(\sigma t)\,dt .
\]
Here we have used $B_y(1-\sigma^{-y})=(\sigma-1)Q_y$ for $y>0$
and the integrability of the difference at zero. Lemma~\ref{first:power}
gives $F(a)=0$ and $F'(a)\ge0$.

On $0<t<1$, since $\sigma^2<2$, the ball formula gives
\[
 (g_E-v)(\sigma t)=u(t)-\tfrac18(1+\theta)t^3,\qquad
 u(t)=g_E(\sigma t)-1+3p\sigma t/4 .
\]
By the triangle inequality for the measure of symmetric differences
of translates, $1-g_E$ is subadditive. Hence $u$ is superadditive. It follows that
$t u(t)\ge 2\int_0^t u(z)\,dz$ and
$Z(t)=t^{-2}\int_0^t u(z)\,dz$ is nondecreasing. It is bounded
by the translation estimate $0\le 1-g_E(r)\le 3pr/4$.
Integration by parts yields
\[
 (1+y)\int_0^1t^{y-1}u(t)\,dt
 =2Z(1)-\int_0^1(1-y)t^{1+y}\,dZ(t).
\]
The integrand against $dZ$ is convex in $y$ on $[0,0.26]$.
Thus the contribution of this interval of radii to $F''(y)/2$
is at most $(1+\theta)/(4(3+y)^3)$.

For $t\ge1$ and $x=\log t$ the differentiated weight satisfies
\[
 0\le \frac{\partial_y^2[(1+y)t^{y-1}]}{2t^2}
 =xe^{-(3-y)x}\big(1+(1+y)x/2\big)
 \le xe^{-(5-3y)x/2}\le\frac{2}{e(5-3y)} .
\]
The cubic term in \eqref{eq:universal-cubic} gives
$g_E(\sigma t)\ge1-3p\sigma t/4+t^3/8$ on $[0,1]$. Hence
\[
 \int_1^\infty t^2g_E(\sigma t)\,dt
 \le\frac16-\int_0^1 t^2(1-3p\sigma t/4+t^3/8)\,dt
 =\frac{3}{16}(p\sigma-1).
\]
Here the total second moment is $1/6$ since $\sigma^3=2$.
On the same interval we also retain the contributions of the two
ball profiles. The inequality $\log t\ge 2(t-1)/(t+1)$ gives
\[
 \tfrac12\partial_y^2[(1+y)t^{y-1}]\ge (\log t+\tfrac12\log^2 t)/t\ge\frac{4(t-1)}{(t+1)^2}\ge(t-1)(2-t).
\]
For $1<R<2$ direct integration yields
\[
 \int_1^R(t-1)(2-t)g_B(2t/R)\,dt
 =\frac{(R-1)^4(4+16R-5R^2)}{120R^3}.
\]
The integral increases with $R$. At $R=\sigma^2$ and $R=\sigma$
it exceeds $0.0041$ and $0.0003$, respectively, by
$\sigma>1.2599$. Consequently
\[
 \tfrac12 F''(y)\le\frac{1+\theta}{4(3+y)^3}
 +\frac{3(p\sigma-1)}{8e(5-3y)}
 -0.0041(1-\theta)-0.0003\theta
 <\tfrac89(0.014+0.096d).
\]
To verify the last inequality, note that the middle expression is
convex in $y$ and affine in $\theta$. At $y=0,0.26$ its product with $9/8$
is less than $0.01393$ for $\theta=0$ and less than $0.03885$
for $\theta=1$, using $e>2.718$ and $1.2599<\sigma<1.26$.

Jensen's inequality in the integral for $Q_b$ gives
\[
 Q_b\ge Q_0\frac{2^{5b/6}}{(1+b)(1+b/3)},\qquad
 Q_0=\frac{\log\sigma}{\sigma-1}>\frac89 ,
\]
where $\log 2>0.693147$ and $\sigma<1.259922$ suffice.
Using $2^{5b/6}\ge1+5b/9$ gives $Q_b>0.74$ on this interval,
and $2^{b/2}\ge1+b/3$ gives $(1+b)\sigma^{-b}Q_b>8/9$.
Since $F(a)=0$, $F'(a)\ge0$ and $b\le a$, Taylor's formula yields
\[
 (1+b)\sigma^{-b}(dQ_b-N_b)
 \le \frac89(0.014+0.096d)(a-b)^2 .
\]
Dividing by $(1+b)\sigma^{-b}Q_b$ proves \eqref{crit:cur:cost}.
\end{proof}

\section{Projection and boundary estimates for \texorpdfstring{$2.01\le s\le2.43$}{2.01 <= s <= 2.43}}\label{part:inter}

Plane cuts give bounds on the diameter and supporting heights
that sharpen the perimeter estimate. When the energy equals that of
the ball, we combine the Euler equation with the first and second
volume moments.

\subsection{Projection bounds and a uniform gap in the perimeter}
\label{rg:sec4}\label{af:sec4}

Comparison with both rescaled pieces of a plane cut bounds the
section area. The projected perimeter then controls the excess
of the width or height over that of the ball. Both arguments
apply to the bounded connected open representative, without any
equality assumption on the energy.

Let $E$ minimize $p+t_s q_s$ at volume
$V_0$ with centroid zero. Write
\[
 d=p-1,\qquad M=\sup_E |x|,\qquad D=\operatorname{diam}(E),\qquad
 T=\frac1{V_0}\int_E|x|^2\,dx-\frac35.
\]
We use the following convention throughout Sections~\ref{part:inter}--\ref{part:angles}.
A triple $(\mathbf u,\mathbf m,\boldsymbol\ell)$ of vectors
gives the simultaneous implications
\begin{equation}\label{common:geom}
 d\le u_i,\quad T\le J_i d
 \quad\Longrightarrow\quad M<m_i,\quad D<\ell_i .
\end{equation}
Omit the moment restriction when no $J_i$ is prescribed.
Equivalently, take separate minima of $m_i$ and $\ell_i$
over the admissible indices. For a closed rectangle in $(d,T/d)$
the indices admissible at its upper right corner are admissible
throughout. Hence it suffices to check the endpoints even when
different estimates give the best bounds for the radius and diameter.
The first seven thresholds are common to all three estimates,
\[
 \mathbf u_*=(0.007,0.015,0.03,0.05,0.065,0.08,0.10).
\]
Parentheses adjoining entries to a vector denote concatenation.

\begin{numericallemma}[Support and diameter]\label{proj:three}
The following bounds hold in the sense of \eqref{common:geom}.
\begin{enumerate}
\item[\textup{(i)}]
For $2\le s\le2.20$ and $\mathbf u=(\mathbf u_*,0.154)$ one may take
\begin{align*}
 \mathbf m&=(1.305,1.48,1.68,1.91,2.05,2.20,2.38,2.74),\\
 \boldsymbol\ell&=(2.52,2.74,3.04,3.36,3.55,3.73,3.97,4.45).
\end{align*}
In addition, $D<4.40$ when $d\le0.129$.
\item[\textup{(ii)}]
For $2.20\le s\le2.35$ we have $M<3.32$ if $d\le0.19$.
At $\mathbf u=\mathbf u_*$ one may take
\begin{align*}
 \mathbf m&=(1.312,1.46,1.66,1.89,2.03,2.17,2.35),\\
 \boldsymbol\ell&=(2.49,2.70,2.99,3.30,3.50,3.69,3.93).
\end{align*}
For $\mathbf u=(0.150,0.152,0.157)$ one may take
\[
 \mathbf m=(2.674,2.691,2.74),\qquad
 \boldsymbol\ell=(4.34,4.359,4.41).
\]
Under $T\le14d$ these last bounds improve to
\[
 \mathbf m=(2.656,2.671,2.72),\qquad
 \boldsymbol\ell=(4.307,4.328,4.39).
\]
\item[\textup{(iii)}]
For $2.35\le s\le2.45$ we have $M<3.24$ if $d\le0.20$
and $M<3.14$ if $d\le0.19$. For $\mathbf u=(\mathbf u_*,0.12,0.13,0.14)$
one may take
\begin{align*}
 \mathbf m&=(1.311,1.45,1.66,1.86,2.00,2.13,2.31,2.47,2.54,2.62),\\
 \boldsymbol\ell&=(2.50,2.70,2.97,3.27,3.45,3.63,3.86,4.06,4.16,4.26).
\end{align*}
For $\mathbf u=(0.150,0.155,0.160,0.165)$ one may take
\[
 \mathbf m=(2.71,2.75,2.79,2.83),\qquad
 \boldsymbol\ell=(4.37,4.42,4.47,4.52).
\]
With $T\le14d$ these bounds improve to
\[
 \mathbf m=(2.685,2.723,2.765,2.82),\qquad
 \boldsymbol\ell=(4.36,4.40,4.45,4.515),
\]
and with $T\le7d$ one may use
\[
 \mathbf m=(2.678,2.716,2.76,2.803),\qquad
 \boldsymbol\ell=(4.345,4.40,4.446,4.498).
\]
If also $s\le2.40$, then at $\mathbf u=(0.150,0.153,0.155)$
we may use
\[
 \mathbf m=(2.662,2.685,2.703),\qquad
 \boldsymbol\ell=(4.327,4.356,4.382).
\]
\end{enumerate}
\end{numericallemma}
\begin{proof}
In a unit direction $\omega$ parametrize height $y$ by
\[
 V_0^{-1}|E\cap\{x\cdot\omega>y\}|=r_v,\qquad
 r_v=\tfrac14(1-v)^2(2+v),\qquad -1<v<1 .
\]
If $\pi b$ is the section area then $w=dy/dv=f/b$, $f=1-v^2$.

On compact subintervals of the projection, $b$ has a positive lower bound,
so the inverse height map is locally Lipschitz in $v$.
The map $v(y)$, continued by constants, is absolutely continuous
by the change of variables in the distribution function.

By taking limits over compact subintervals we can therefore
integrate in either variable up to the endpoints. The
identities and bounds for the section area are understood for
almost every cut.

Use $0\le d_-\le d\le d_+$ and $s_-\le s\le s_0$. Write
$a_0=3-s_0$, $h_0=(1+a_0)/3$ and $e_0=(13-5a_0)/6$.
Use the intervals $[2,2.20]$, $[2.20,2.35]$, $[2.35,2.45]$
and, for the last improvement, $[2.35,2.40]$, in this order.
Thus the values of $a_0$ are $(0.80,0.65,0.55,0.60)$.
The corresponding values of $t_{s_0}$ rounded down to five
decimal places are $1.54016,1.86392,2.17809,2.00789$.
Take $c_0=1.075,1.033,1.0005,1.0173$ and
$r_*=0.24,0.27,0.32,0.32$, respectively.

Let $r=r_{|v|}$, $u=(1-r)^{1/3}$, $\rho=r/(1-r)$, and
$z=P(A)/(4\pi r)$ for the smaller piece $A$ of the cut. Put
\[
 L(s,r)=\frac{(1+d_-)(1-u^2)+(t_s-d_-)(u^{-1-a}-u^2)}r,
 \qquad G(s,r)=L(s,r)-t_s r^{a/3}u^{-1-a}.
\]
Comparison with both rescaled pieces gives
\begin{equation}\label{af:peak:cut}
 z-\frac{b}{2r}-u^{-1}\rho^{a/3}(zr^{1/3}-1)
 \le G(s,r)-C(1-r)^{e_0}.
\end{equation}
One can always take $C=0$. If $M<R$, one can take any
$0\le C\le c_0\gamma^{s_0/2}$ with
\[
 \gamma^{-1}=2R^2,\qquad\text{or}\qquad
 \gamma^{-1}=R^2+3/5+Jd_+\quad\text{if }T\le Jd .
\]
To see this, write $q_A=D_s(A)/D_s(B)$ and let $q_\times$
denote the interaction between $A$ and $E\setminus A$ divided
by $D_s(B)$. The competitors $u^{-1}(E\setminus A)$ and
$r^{-1/3}A$ give
\begin{align*}
 rz-b/2+t_s u^{-1-a}(q_A+q_\times)
 &\le p(1-u^2)+t_s q_s(u^{-1-a}-u^2),\\
 t_s q_A&\ge r^{1+a/3}(p+t_s q_s-zr^{1/3}).
\end{align*}
After substitution but before division by $r$, the coefficient of $1+t_s-p-t_s q_s\ge0$
on the right is $u^{-1-a}(r^{1+a/3}+u^{3+a}-1)\le0$.
The remaining expression on the right decreases with $d$, hence we may take
$d=d_-$. For each $x\in A$ the mean squared distance from $x$ to
points of $E$ is $|x|^2+3/5+T\le\gamma^{-1}$. The mean on the
other piece is bounded by $u^{-3}\gamma^{-1}$. Thus Jensen's
inequality applied there contributes at least
$(2t_s/m_s)\gamma^{s/2}u^{(13-5a)/2}$ in the cut comparison.
Here $2t_s/m_s>c_0$ by log concavity and the two endpoint
values, $\gamma\le1$, $s\le s_0$ and $(13-5a)/6\le e_0$.

To verify concavity we differentiate $\log(t_s/m_s)$ twice to obtain
$(\log\sigma/(2\sinh(a\log\sigma/2)))^2-a^{-2}
 -(1+a)^{-2}-(3+a)^{-2}<0$.

\smallskip
We next control the dependence of $G$ on the exponent. For
$0<a\le1$, $0<r\le0.35$ and $\lambda=-\log(u)/r$,
\begin{equation}\label{af:peak:tangent}
 \frac{u^{1+a}}{t_s}\partial_s G-\frac{d_-\lambda}{t_s}
 >\frac a9\max\{6(0.14-r),-0.85\}.
\end{equation}
Write $h=a/3$, $c=\log2$, $\ell=-\log(1-r)$, $K=-\log r$
and $S=c/(e^{hc}-1)$. Three times the left side equals
\[
 \frac{1-r}{r}\big[S(1-e^{-h\ell})-\ell\big]
 +(S-\ell)(1-e^{-hK})-Ke^{-hK}.
\]
Since $\coth x\ge1/x$ for $x>0$, we have $S\ge1/h-c/2$.
Using $1-e^{-h\ell}\ge h\ell-(h\ell)^2/2$ in the first term
and integrating by parts in the other two gives
\begin{align*}
 \frac9a\left(\frac{u^{1+a}}{t_s}\partial_s G-
                 \frac{d_-\lambda}{t_s}\right)
 &\ge -\frac{(1-r)\ell}r\frac{\ell+c}{2}
        +\int_0^K(x-\ell-c/2)e^{-hx}\,dx .
\end{align*}
For $\ell+c/2\le q\le K$ and $h\le t<1$ we have
\begin{equation}\label{peak:common}
 \int_0^K(x-\ell-c/2)e^{-hx}\,dx
 \ge\frac{1-tq-[1+t(K-q)]r^t}{t^2}-\frac{(t-h)q^3}{6}.
\end{equation}
Indeed replace $\ell+c/2$ by $q$. Replacing $h$ by $t$ then
costs at most $(t-h)\int_0^q(q-x)x\,dx$ since only $x<q$
can contribute a loss. The fraction is the integral of
$(x-q)e^{-tx}$. For affine increasing $q=q(r)$ its derivative
\[
 -q'(1-r^t)/t-(K-q)r^{t-1}
\]
is negative and increasing. This convexity will also give
the more precise estimate in \eqref{ang:geom:derivative}.

Now $(1-r)\ell\le r$, $\ell/r\le-\log(0.65)/0.35<1.24$ and
$c<0.694$. Take $q=0.347+1.24r$, $t=1/3$. Since
$q^3/18<0.027$, the lower bound becomes
\[
 B(r)=-0.374-0.62r+9-3q-3r^{1/3}(K+3-q).
\]
As $K>q$, the derivative
$B'=-0.62-3.72(1-r^{1/3})-(K-q)r^{-2/3}$
is negative and increasing. At $r=0.35$ we have $B>-0.85$,
and at $r=0.175$ we have $B>-0.188$, $|B'+6|<0.04$.
At these two points, respectively, the cube roots lie in
$(0.70472,0.70473)$ and $(0.55934,0.55935)$, while $K$ lies
in $(1.04982,1.04983)$ and $(1.74296,1.74297)$.
These logarithm bounds follow by summing $24$ terms of
$2\operatorname{arctanh}((1-r)/(1+r))$ with a geometric tail.
The tangent at $0.175$ exceeds $6(0.14-r)$ by at least
$0.21-0.188-0.04\cdot0.175>0$ throughout, proving \eqref{af:peak:tangent}.

Integrating \eqref{af:peak:tangent} from $s$ to $s_0$ gives,
for $r\le r_*$,
\begin{equation}\label{af:peak:exponent}
 G(s,r)\le G(s_0,r)+\epsilon(r).
\end{equation}
For $\epsilon(r)$ we may take, in order,
\begin{align*}
 &0.372\left(2(r-0.14)/3-d_-/4.623\right)_+,\\
 &0.341\left(2(r-0.12)/3-d_-/5.6\right)_+,\\
 &2.8(s_0-2.35)\left((r-0.14)/2-d_-/6.54\right)_+
 \quad\text{for the last two}.
\end{align*}
Indeed $\lambda\ge1/3$, and
$t_su^{-1-a}\le t_{s_0}(1-r_*)^{-(4-s_-)/3}$
is bounded by $1.86,2.27,2.8,2.8$ in order.

Let $h^3+3bh=8r$, $h>0$. The spherical cap comparison gives
$z\ge z_0=(h^2+2b)/(4r)\ge r^{-1/3}$. To see this, let $n$ point
into the smaller side and take $K=B_1((j-1)n)\cap\{x\cdot n\ge0\}$
with $j=2h^2/(h^2+b)$. Its support function vanishes at $-n$
and is bounded above at unit vectors $\nu$ by $1-(1-j)n\cdot\nu$.
The Wulff inequality and the flux of $n$ give
\[
 P(A)-\pi b-(1-j)\pi b\ge3|K|^{1/3}(rV_0)^{2/3},
 \qquad |K|=\pi j^2(3-j)/3.
\]

Translation of $K$ to place zero in its interior does not change
its integrated support function on the boundary of $A$.
Substitution gives the claimed bound, using isoperimetry on
the cap itself. With $z=z_0$, the derivative of $z_0$ with
respect to $b$ is $b/(2r(h^2+b))$. Thus the left side of
\eqref{af:peak:cut} decreases strictly with $b$.

On a cell $x\le |v|\le y_1$ fix $W\ge1$ and let $H(t)$
be the positive root of
$(1-t)H^3+3(1+t)H/W=2(2+t)$. We have $H\ge1$, and $H$
is nondecreasing in $t$ since $2+H^3-3H/W\ge0$. For
$r_x\le r_*$ the following condition suffices for $w\le W$.
\begin{align*}
 &\frac{H(x)^2}{2+y_1}
 -\left(\frac{r_x}{1-r_x}\right)^{h_0}\frac{H(y_1)^2}{2+x}
 -\frac{(1+y_1)(1-x)^{2h_0-1}}{2W(1-r_x)^{h_0}}
       \left(\frac4{2+x}\right)^{1-h_0}\\
 &\quad\ge L(s_0,r_x)-(1+t_{s_0})
    \frac{r_{y_1}^{a_0/3}}{(1-r_{y_1})^{h_0}}
      +\epsilon(r_x)-C(1-r_x)^{e_0}.
\end{align*}
If $w>W$, we may decrease $z$ in \eqref{af:peak:cut}
to $(h^2+2b)/(4r)$, $h^3+3bh=8r$, and then decrease $a$
on the left to $a_0$, since
$u^{-1}\rho^{a/3}r^{1/3}=\rho^{(1+a)/3}\le1$ and
$z_0r^{1/3}\ge1$. Increasing $b$ to $f/W$ with $h$ adjusted
strictly decreases that side. Now $h=(1-|v|)H(|v|)$, so the test
contradicts \eqref{af:peak:cut} by \eqref{af:peak:exponent} and the
monotonicity of $H(t)$ and $L(s_0,r)$.

Here $L(s_0,r)$ increases by convexity of $1-u^2$ and
$u^{-1-a_0}-1$.

For the other test apply \eqref{is:proj:sharper} with
$d_0=d_+$ and $n=32$. Since $l_{32}$ is increasing,
\[
 b\ge4/(3m_0)-m_0^2/3-l_{32}(y_1)^2
 \qquad\text{if }m_0>1,\quad m_0^2+2/m_0\ge3(1+d_+).
\]

\smallskip
To use the area of a section at several levels, divide the
$b$-axis at $H_0,2H_0,\ldots,KH_0$ and put
\[
 U(v,b)=\int_0^b \eta(v,t)\,dt,
 \qquad \eta(v,t)=\eta_j(v)
 \quad(jH_0\le t<(j+1)H_0),
\]
with $\eta=\eta_K$ on $[KH_0,\infty)$. The $\eta_j$ are
continuous piecewise affine with values in $[-1,1]$.
Then
\[
 4p\ge\int_{-1}^1 \left(
 U_v(v,b)+2\sqrt{fw}\sqrt{1-\eta(v,b)^2}\right)\,dv.
\]

Extend $b$ by zero outside the projection. By the divergence
theorem $-Db$ is the pushforward of
$(\nu\cdot\omega)dS/\pi$ under projection onto the height axis.
The pushforward of $\sqrt{1-(\nu\cdot\omega)^2}\,dS/\pi$ is
at least $2\sqrt{b}\,dy$ by coarea and planar isoperimetry.
Thus for each Borel $|g|\le1$,
\[
 4p\ge -\int g\,dDb+2\int\sqrt{1-g^2}\sqrt b\,dy .
\]

Decompose $b$ as a sum of the truncations
$\min((b-jH_0)_+,H_0)$ for $j<K$ and $(b-KH_0)_+$.
Their derivatives are $\vartheta_j Db$, with $\vartheta_j\ge0$
and $\sum_j\vartheta_j=1$ almost everywhere for $|Db|$,
by additivity of the variations of successive truncations.

On each interval the variation of $b$ equals the sum of the
variations of its truncations. This follows by taking common
refinements of the partitions and using the monotonicity of
each truncation map. The equality of the variation measures
and the triangle inequality give the asserted common sign.

Use $g=\sum_j\vartheta_j\eta_j$ and integrate the product
rule for $U(v(y),b(y))$ over the whole line. This gives
$-\int g\,dDb=\int U_v(v,b)\,dv$, including jumps at the ends.
For the absolutely continuous part one may take $g=\eta(v,b)$,
since precisely the current truncation varies where $b'\ne0$.
One may choose either adjacent slope where $b$ equals a knot.
Changing variables in the second integral gives the asserted
inequality.

Let $A(v)=1-r_v$ for the upper supporting height and $A(v)=1$
for the width. By the centroid condition their excesses over
one and two, respectively, are $\int_{-1}^1 A(v)(w-1)\,dv$.
With $Z>0$, $\xi=\sqrt w$, each excess is bounded by
$Zd+\int_{-1}^1 F(v,\xi)\,dv$, where on branch $j$
\begin{align*}
 F(v,\xi)&=A(v)(\xi^2-1)+\frac Z4\left(
 3f-J_j-\frac{f\eta_j'}{\xi^2}-2\xi\sqrt{f(1-\eta_j^2)}
 \right),\\
 J_j&=H_0\left(\sum_{i<j}\eta_i'-j\eta_j'\right).
\end{align*}
The width fields are extended by odd symmetry.

For $2.20\le s\le2.45$ we use on each half $N=1600$
or $3200$ equal cells and apply the tests above with $1\le W<49$.
On each cell we use $\xi\le\sqrt W$, together with
\[
 \xi^2\ge\frac{1-y_1^2}{(j+1)H_0}\quad(j<K),\qquad
 \xi^2\le\frac{1-x^2}{jH_0}\quad(j>0).
\]
For $\xi<0.1$ increase $\xi$ to $0.1$ in the fixed branch,
enlarging its upper bound accordingly. We impose
$Z\le30$, $KH_0\le1/2$ and $-6\le\eta_j'\le32$.
We also require $\eta_j'\ge0.048$ on both terminal intervals of
length $1/16$ and everywhere for $j=K$. Thus where $\xi<0.1$
is possible, $\eta_j'\ge0.048$. For $A\ge1/2$ the derivative
of $F$ in $\xi^2$ is at least $1/2-Z\xi^2/(16\eta_j')>0$.
For $A<1/2$, $\eta_j(-1)=-1$ implies $1-\eta_j^2\le64 f$,
so the derivative is at least
$A+Zf(0.048-8\xi^3)/(4\xi^4)\ge0$.
At fixed $0.1\le\xi\le7$ we have $F_{vv}\ge-9200$ inside each
cell by concavity of $\sqrt{f(1-\eta_j^2)}$ and the derivative
bounds. In fact
$F_{vv}\ge -\frac32|\xi^2-1|+\frac Z4(-6+2\eta_j'/\xi^2)$,
using concavity of the geometric mean and of each factor.
The trapezoidal sum of the maxima at the endpoints,
using slopes and constraints of the cell, plus $9200/(6N^2)$
bounds the integral by \eqref{common:mean}. At an endpoint the expression is
a constant plus $A\xi^2-C_1/\xi^2-D_1\xi$. Its possible interior maximum
is at the first positive root of $2A\xi^4-D_1\xi^3+2C_1=0$
if $A,C_1>0$.

For $A,C_1>0$ use the bisection in the proof of
Lemma~\ref{is:proj:support}, now about $3D_1/(8A)$.
For $C_1\le0$ the quartic starts nonpositive and has
at most one change from negative to positive, so only the
endpoints are needed. When $A=0$, also $f=0$ and $F$ is constant.

For $2\le s\le2.20$ the same argument applies with $K=1$, $N=1600$,
$H_0\le0.2$, $|\eta_j'|\le3$, $1\le W<25$ and
$F_{vv}\ge-5000$.

For each cell $I$ let $F_I$ be the maximum over its nonempty
branches. Since $\int_{-1}^1 A(v)\,dv$ equals one for the height
and two for the width, the common upper bound to minimize is
\begin{equation}\label{proj:minimum}
 \int_{-1}^1 A(v)\,dv+Zd_++\sum_{I=[x_1,x_2]}
 \frac{F_I(x_1)+F_I(x_2)}{2N}+
 \frac1{6N^2}
 \begin{cases}5000&\text{in (i)},\\ 9200&\text{in (ii), (iii)}.\end{cases}
\end{equation}
For the strict comparisons we take $m_0$ on the mesh $10^{-5}\mathbb Z$ between the larger
positive root of $m_0^2+2/m_0=3(1+d_+)$ and that root plus
$2\cdot10^{-5}$. On each cell we take the least
of the admissible upper bounds for $w$ from this constraint
and the cap test, increasing it to one if necessary. In the
cap test $W$ ranges over multiples of $10^{-6}$ in the
indicated range. We start with $C=0$ in each exponent range.
Given a strict upper bound on $M$, we round it up to the mesh
$10^{-3}\mathbb Z$ and take this value or any larger mesh value
up to nine as $R$. We then repeat the comparison with an
admissible $C$ rounded down to $10^{-6}$. One may use a bound proved on a
larger interval or under a weaker moment hypothesis.
At most $66$ improvements per exponent range suffice.

We take $1\le K\le56$ and a positive rational $H_0$ of denominator
at most $500$ satisfying the above bounds. The knot spacing is
$1/8$ or $1/16$, with initial value $-1$ at $-1$ for height
and zero at zero for width. In the first range we use only
$K=1$ and spacing $1/8$. Take $Z>0$ and all knot values in
$10^{-5}\mathbb Z$. For fixed $K,H_0$ we can
find trial values by taking $Z\eta_j$ as variables before
rounding. The expression is convex in these variables and $Z$, since
$-\sqrt{Z^2-(Z\eta_j)^2}$ is convex and pointwise maxima
preserve convexity. We need only an upper bound for the minimum.
After rounding we check all slope and range constraints. Rational comparisons enclose the powers, roots
and bisections in $\xi$ to $10^{-11}$. We round the square root in $F$
downwards in units of $10^{-11}$ in the first range and
$1/(10^5 N^2)$ in the other two ranges.

Numerically the minima of \eqref{proj:minimum} are strictly
below the respective bounds in (i)--(iii). The subdivisions
in $d$ start at zero, followed by the entries of $\mathbf u_*$
and then, respectively, by
\begin{align*}
 &(0.125,0.145,0.154),\\
 &(0.125,0.145,0.150,0.152,0.155,0.157,0.16,0.19),\\
 &(0.12,0.13,0.14,0.15,0.155,0.16,0.165,0.19,0.20).
\end{align*}
For $s_0=2.40$ repeat on $[0.14,0.15]$, $[0.15,0.153]$ and
$[0.15,0.155]$ under $T\le7d$. In the first range the
width bound is below $4.25$ on $[0.10,0.125]$. On
$[0.125,0.145]$ the bound is below $4.45$ even with
$Z=10.283$ fixed. Retaining $Zd$ gives
$D<4.45-10.283(0.145-d)$, proving the improvement for $d\le0.129$.
\end{proof}

As $s\uparrow3$, the dilation cost diverges. The two rescalings
in \eqref{af:peak:cut} cancel this divergence, giving a uniform
radius estimate for small perimeter excess.

\begin{numericallemma}\label{af:pk:uniform}
Let $2.35\le s<3$ and $0\le t\le t_s$. Every minimizer of
$p+tq_s$ at volume $V_0$ with $d\le0.004$ is a ball.
\end{numericallemma}
\begin{proof}
By isoperimetry we may take $t>0$. Since
$d\le t(1-q_s)\le t_s(1-q_s)$, the second criterion of
Lemma~\ref{af:pk:local} reduces the proof to showing $M<1.259$
after centering. Retain the notation of Lemma~\ref{proj:three}.

Apply the two rescalings used to prove \eqref{af:peak:cut} with
$t$ in place of $t_s$. Drop the nonnegative cross interaction
and write $e=p+tq_s-1\le t\le t_s$.
After substituting the bound for $tq_A$, the coefficients of
$e,d$ on the right are respectively
$u^{-1-a}[(1-u^{3+a})/r-r^{a/3}]>0$ and
$(1-u^{-1-a})/r\le0$. Use $e\le t_s$, $d\ge0$ and
$zr^{1/3}\ge1$ to obtain
\begin{equation}\label{af:pk:uniform-cap}
 z-\frac b{2r}-\frac{zr^{1/3}-1}{u}
 \le G:=\frac{1-u^2}r+
 t_su^{-1-a}\left(\frac{1-u^{3+a}}r-r^{a/3}\right).
\end{equation}
We dropped a factor $(r/(1-r))^{a/3}\le1$ in the subtracted term.

For $r\le0.04$ the cancellation in this expression gives
\begin{equation}\label{af:pk:uniform-g}
 G\le\frac2{3u}+\frac{1.213+1.126\log(1/r)}{3u^{1+a}}
 \le 1.12+0.385\log(1/r)=:G_*(r).
\end{equation}
Indeed $(1-u^{3+a})/r\le1+a/3$, and $at_s$ is increasing
with value less than $1.213$ at $a=0.65$. By the decrease of
$(1-e^{-x})/x$ on $x>0$, since $r<1/2$,
\[
 t_s(1-r^{a/3})\le\frac{\sigma-1}{3\log\sigma}\log(1/r).
\]
The last inequality of \eqref{af:pk:uniform-g} uses $1/u<1.014$,
$u^{-1-a}<1.023$.

Divide each half of $[-1,1]$ into $N=12800$ equal cells.
On $x\le |v|\le y_1<1$ use the two-height test of
\eqref{is:proj:sharper} with $n=32$, $d_+=0.004$ and $m_0=1.064567$,
which satisfies $m_0^2+2/m_0>3(1+d_+)$. For the other test
suppose $r_x\le0.04$ and use the same root $H$ with $W\ge1$.
A sufficient condition for $w\le W$ is
\[
 \left[1-\left(\frac{r_x}{1-r_x}\right)^{1/3}\right]\frac{H(x)^2}{2+y_1}
 +1-\frac{1+y_1}{2W[(1-r_x)(1-y_1)]^{1/3}((2+x)/4)^{2/3}}
 \ge G_*(r_{y_1}).
\]
In fact the cap comparison gives $z\ge(h^2+2b)/(4r)$ with
$h^3+3bh=8r$, by the spherical cap estimate. Hence the left side
of \eqref{af:pk:uniform-cap} is at least
\[
 (1-r^{1/3}/u)\frac{h^2}{4r}+\frac1u-\frac{b}{2ur^{2/3}}.
\]
This decreases strictly with $b$. If $w>W$, increase $b$ to
$f/W$ so that $h=(1-|v|)H(|v|)$. Monotonicity of $H$ gives
the stated endpoint bounds.

In \eqref{proj:minimum} take $A(v)=1-r_v$, $H_0=0.005$, $K=24$, $Z=28.83151$.
Each $\eta_j$ starts at $-1$ and has knots $-1+i/16$
for $0\le i\le32$. The upper supporting height is at most
\[
 1+0.004 Z+\int_{-1}^1 F(v,\sqrt w)\,dv.
\]

The end cells $|v|\ge1-1/N$ require no uniform upper bound on
$w$. Set $\epsilon=3/(4N^2)$. Here $r\le\epsilon$ and
$r^{1/3}G_*(r)\le\epsilon^{1/3}G_*(\epsilon)<1/20$.
Using $z\ge r^{-1/3}$ in \eqref{af:pk:uniform-cap} gives
$b\ge1.9r^{2/3}$. All the $\eta_j'$ are nonnegative on the
end cells, so $J_j+b\eta_j'\ge0$. Since the weights $1-r_v$
at opposite points sum to one, these two cells together contribute
at most
\[
 \frac{40}{19}\epsilon^{1/3}-\frac1N+\frac{45}{N^2}.
\]
Indeed $w\le f/(1.9r^{2/3})$ and $|dr/dv|=3f/4$ there.

On every other cell the tests give $1\le W<49$. Impose $|\eta_j|\le1$, $-6\le\eta_j'\le32$ and $\eta_j'\ge0.048$
on both terminal knot intervals and for $j=K$ everywhere.
Thus the branch bounds and quadrature apply, including
$\xi\mapsto\max(\xi,0.1)$ and the allowance $9200/(6N^2)$.

We replace the two end cells in \eqref{proj:minimum} by their
joint bound above and minimize over the $25\cdot32$ free knot
values in $[-1,1]\cap10^{-5}\mathbb Z$ subject to the stated
constraints. Numerically this minimum is below $1.258$.
We use the same rational enclosures as in Lemma~\ref{proj:three}.
To bound $\log(1/r)$, we write $r=2^{-j}r'$ with $1/2\le r'\le1$, use
$\log2<0.69315$, and sum the first eight terms for
$2\operatorname{arctanh}((1-r')/(1+r'))$ with the geometric
remainder bound. Since the direction was arbitrary, $M<1.259$
as required.
\end{proof}

\subsection{Perimeter at the crossing for intermediate exponents}
\label{joint:radial}

For $|E|=V_0$ we write $d=p-1$, $a=3-s$,
$\delta=1+t_s-p-t_sq_s$, and $\langle f\rangle=(4\pi)^{-1}
\int_{\partial E} f\,dS$. In particular $\langle1\rangle=p$.
The first angular test improves the upper bound on the perimeter
and hence on the radius. We may then use a second test with a
kernel that decays faster.

\begin{numericallemma}\label{joint:cross}
Let $2.01\le s\le2.45$ and let $E$ minimize $p+t_sq_s$ at
volume $V_0$, with $p\le1.26$. For consecutive closed intervals
$u_{i-1}\le100s\le u_i$ the estimate $1000d<v_i$ holds
with $u_0=201$ and
\begin{align*}
 (u_i)_{i=1}^7&=(205,208,215,220,225,230,235),\\
 (v_i)_{i=1}^7&=(128,134,148,154,136,142,148).
\end{align*}
For $1\le k\le10$ set $u_{7+k}=235+k$ and take
\[
 (v_{7+k})_{k=1}^{10}=(147,149,150,152,153,155,157,159,161,163).
\]
At a shared endpoint both estimates apply.
\end{numericallemma}

\begin{proof}
Use the bounded connected $C^2$ representative, with centroid zero.
Throughout this proof $Q=B_a/t_s$. We use both $\delta\ge0$ and
the Euler equation
\begin{equation}\label{joint:euler}
 \int_E |x-y|^{-s}\,dy
 =\frac{V_0}2\big[(3+a)B_a+Q(2-H(x)-(1+a)d-(3+a)\delta)\big].
\end{equation}
Rearrangement about $x$ and the translation estimate
$q_s\ge(1+a/3)(2/(3p))^a$ give
\[
 2p+(3+a)t_sq_s-6t_s/(aB_a)\le H\le2+(3+a)t_s.
\]
Indeed the translation bound follows by integrating the positive
part of $1-3pr/4$ against $r^{a-1}\,dr$ and dividing by $B_a$.
In particular, the following relaxed bounds suffice. Here $aB_a\ge
3/4$ by logarithmic differentiation, and the bounds on $q_s$ use
the upper endpoints of the $a$ intervals and $p\le1.26$.
For $a$ in $[0.799,1]$, $[0.649,0.801]$, $[0.549,0.651]$,
respectively, the intervals for $t_s$ are
$[1.25,1.55]$, $[1.53,1.87]$, $[1.86,2.19]$.
The corresponding strict lower bounds on $q_s$ are
$0.70,0.75,0.75$. Substituting gives respectively
\[
 H\in[-9,8.5],\qquad H\in[-9,9.5],\qquad H\in[-12,11].
\]

We use five inequalities of the form
\begin{equation}\label{joint:flux}
 \mathcal Y_\kappa(E)+\langle \Phi(H)\rangle\ge C_0-C_1p,
 \qquad
 \mathcal Y_\kappa(E)=\frac{5}{6V_0^2}
 \iint_{E\times E}\frac{e^{-\kappa|x-y|}}{|x-y|}\,dx\,dy,
 \quad \Phi(h)=C_2h_++C_3h_+^2.
\end{equation}
The Newtonian tests $N_1$ and $N_2$ have $\kappa=0$.
For $Y_1$, $Y_2$ and $Y_3$ the values of $\kappa$ are
$0.55$, $0.50$ and $0.57$, respectively. Only $Y_1$ and $Y_3$
require containment in a ball, of radius $3.32$ and $3.24$,
respectively. Put $\mathbf c=10^9(C_0,C_1,C_2,C_3)$.
For the Newtonian tests use
\begin{align*}
 \mathbf c(N_1)&=(1754385614,699214364,27564731,5164017),\\
 \mathbf c(N_2)&=(1712771375,647221031,36783874,4222870).
\end{align*}
For the screened tests use
\begin{align*}
 \mathbf c(Y_1)&=(1190278842,531672300,8837620,3094163),\\
 \mathbf c(Y_2)&=(1151231574,476800954,15117577,2393676),\\
 \mathbf c(Y_3)&=(1169114430,520742688,8838702,2971153).
\end{align*}
For $N_1,N_2$ we have $\mathcal Y_0=q_1$. Apply the Newtonian
flux estimate in the proof of Lemma~\ref{is:hull:lemma}. For the
least-perimeter enclosure at time zero put
$m=(8\pi)^{-1}\int H_0$ and $e=(16\pi)^{-1}\int H_0^2$.
Its inner parallel area at distance $r$, divided by $4\pi$, is
bounded by $B(r)=p-2mr+er^2$ by the normal Jacobian bound.
With $v_r=|E\cap F_r|/V_0$ for the inner parallel sets,
$v_r\ge1-3\int_0^r B(t)\,dt$. Thus the inequality
$v_r^2/B(r)\ge2f(r)v_r-f(r)^2B(r)$ gives, for any
bounded nonnegative $f$ on $[0,L]$,
\[
 q_1\ge\frac56\left[I(p,m)+\int_0^L\!
 \left\{2f(r)\left(1-3\int_0^r B(t)\,dt\right)
             -f(r)^2B(r)\right\}dr\right],
\]
where $I(p,m)=\int_0^\infty dr/(p+2mr+r^2)$.
The possible zeros of $B$ have measure zero. Use the tangent plane of $I$ at $(p_0,m_0)$ and
$f(Lz)=u(1-z)^3+3wz(1-z)^2+3vz^2(1-z)$. For $N_1,N_2$
choose $10^3(p_0,m_0,L,u,w,v)$ respectively equal to
\[
 (1136,1238,606,882,639,488),\qquad (1153,1253,576,870,636,480).
\]
This gives $q_1\ge C_0-C_1p-2C_2m-4C_3e$, hence \eqref{joint:flux}
by the contact property. For the tangent plane use the first
$35$ terms and geometric tail bound of
\[
 I(p_0,m_0)=\frac1{m_0}\sum_{j\ge0}\frac{(1-p_0/m_0^2)^j}{2j+1}.
\]
Use $-I_m=(m_0 I-1)/(m_0^2-p_0)$,
$-I_p=(I+m_0 I_m)/(2p_0)$.

For the screened tests use Lemma~\ref{mid:screenlemma} with
$n=1$, the infinite delay for $Y_1,Y_3$, and zero delay for $Y_2$.
In both cases requiring a radius bound, $\tau$ times the radius
is less than three.
Write $f(t)=\sum c_i e^{-z_i t}$, $f_0=f(0)$. For each pair use
$Z=z_i+z_l$ and $\mu=(z_i z_l+\kappa^2)/Z^2$, replacing
the denominator by $Z^2-2\tau^2/9$ in $Y_2$.
For $Y_1,Y_3$ take $\tau/\kappa=1.62$ and
$(z_i/\kappa)=(1.74,5.7,8)$. For $Y_2$ use
$\tau/\kappa=1.10$ and $(z_i/\kappa)=(2,8)$.
In order $Y_1,Y_2,Y_3$, take $10^5(c_i)$ respectively equal to
\[
 (12826,4124,414),\qquad (13813,3224),\qquad (12841,3803,404).
\]
In each case $Z>\tau$ and $\tau(Z-\tau)\mu\ge\kappa^2$.
In the notation of \eqref{mid:lmt} write
\[
 (L_0,M_0,T_0)=\sum_{i,l} c_i c_l\mu(Z,1,6/Z).
\]
Now write $b_0$ for the length of the interior test, with
the delay already fixed. Take $g(0)=0$, $g'=0$ beyond $b_0$,
$g'(b_0z)=u(1-z)^3+3wz(1-z)^2+3vz^2(1-z)$ for $0\le z\le1$,
with $10^5(b_0,u,w,v)$ equal to
\[
 (55176,27187,19740,14676),\quad (51741,26409,19346,14293),
 \quad(54742,27031,19638,14559)
\]
respectively. Put $G=g(b_0)$, $D_0=\kappa^2(f_0+G)^2$ and
\[
 m_j=\int_0^{b_0}\!t^j\big[g'(t)^2+2(G-g(t))+
 \kappa^2(f_0+g(t))^2-D_0\big]dt.
\]
The bracket is nonnegative since $\kappa^2(f_0+G)<1$.
The inequalities $L_0+m_0>D_0/\tau$ and $M_0-m_1>\tau m_2/4$
hold in all three tests. As $P(E)/|E|=3p$ and
$\mathcal Y_\kappa=5d_\kappa/(4\pi)$, \eqref{mid:quadratic}
gives \eqref{joint:flux} with coefficients
\[
 \left(\tfrac52[2(f_0+G)-T_0-D_0],\ \tfrac{15}2(L_0+m_0),
 \ \tfrac{15}2(M_0-m_1),\ \tfrac{15}8m_2\right).
\]
The first constant is rounded down and the others up.

Set $R=3.6$, $b=15/(8\pi)$, $v=\nu(x)\cdot\omega$,
$\chi=\mathbf1_E(x-r\omega)$ and let $\mathcal J$ denote integration
against $dr\,d\omega$ on $[0,R]\times\mathbb S^2$. For $g_i\ge0$
and a continuous piecewise affine $T$ vanishing at $0,R$, put
\[
\begin{aligned}
 W(r)&=Ar^{a-1}-br e^{-\kappa r}+cr^2-
       \sum_i g_i r\sin(\kappa_i r)/\kappa_i,
 & F(r)&=\int_r^R W(y)\,dy,\\
 G_h(r,v)&=(F+hT)v+(1-3v^2)T/r-(1-v^2)T'.
\end{aligned}
\]
Extend $F,T$ by zero beyond $R$ and require $W\ge0$ there.
The divergence of $zF(|z|)/|z|^3$ is
$4\pi F(0)\delta_0-\mathbf1_{\{|z|<R\}}W(|z|)/|z|^2$.
Consequently
\[
 \langle\mathcal J(vF\chi)\rangle
 \ge V_0(F(0)-AB_a q_s-c/3)+\mathcal Y_\kappa .
\]
Here $b/(4\pi)=5/(6V_0^2)$ and
$\sin(\kappa_i|z|)/(\kappa_i|z|)$ is the spherical average of
$e^{i\kappa_i\omega\cdot z}$, with nonnegative integral on pairs.
Applying the surface divergence theorem to the convolution of
$zT(|z|)/|z|^3$ with $\mathbf1_E$ gives
$\langle\mathcal J((G_H-vF)\chi)\rangle=0$. Indeed its tangential
divergence has density $(3v^2-1)T/r+(1-v^2)T'$ in polar coordinates.
The two calculations follow by mollification, since the first
kernel has a finite measure as its divergence and the second has
locally integrable first derivatives.

For each interval of curvature choose $\beta,\mu$ with
$\mu\ge0$ and $\beta R^{a-1}+\mu R^2\ge0$. The expression
$\beta r^{a-1}+\mu r^2$ stays nonnegative for $r\ge R$.
Subtract it on the whole radial half-line and use the volume
and \eqref{joint:euler}. With
\[
 J=2\pi\int_0^R\int_{-1}^1
   (G_h-\beta r^{a-1}-\mu r^2)_+\,dv\,dr
\]
we obtain from \eqref{joint:flux} the necessary inequality
\begin{equation}\label{joint:bracket}
\begin{aligned}
 0&\le\max_h\mathcal B(a,p,h,\delta),\\
 \mathcal B&=p(\Phi(h)+V_0\mu+J)-C_0+C_1p\\
 &\quad+V_0\big[-F(0)+A(B_a-Q(d+\delta))+c/3\\
 &\hspace{36mm}+p\beta\{(3+a)B_a+Q(2-h-(1+a)d-(3+a)\delta)\}/2\big].
\end{aligned}
\end{equation}
The maximum runs over closed intervals, with both choices allowed
at a shared endpoint. We check $A+p_+(3+a)\beta/2>0$, where
$p_+$ is the upper endpoint of the tested perimeter interval.
As $A>0$, we may use $\delta=0$. By convexity in $h$ within each
interval, we need only test its two endpoints. At fixed $a,h$
the resulting expression is quadratic in $p$.

\smallskip
We exclude $1+D\le p\le p_+$
in seven tests. All intervals below include both endpoints.
We take $p_+=1.26$ unless a preceding test gives a smaller bound.

On $[2.01,2.10]$ we use $N_1$. For $i=0,\ldots,5$ we take
$1000D=128+2i$ on the successive intervals ending at
$s=2.05+0.01i$. On $[2.10,2.15]$ we retain $N_1$ with $1000D=148$,
and on $[2.15,2.20]$ we use $N_2$ with $1000D=154$.

On $[2.20,2.35]$ we take $N_2$ and $1000D=190$.
This gives $p<1.19$ and hence $M<3.32$ by
Lemma~\ref{proj:three}\textup{(ii)}. Now $Y_1$ applies with $p_+=1.19$. At successive right endpoints
$100s=225,230,235$ use $1000D=136,142,148$, respectively.

On $[2.35,2.45]$ we first use $Y_2$ at $1000D=200$.
Thus $p<1.20$ and Lemma~\ref{proj:three}\textup{(iii)} gives $M<3.24$.
Apply $Y_3$ with $p_+=1.20$ and
$1000D=v_{7+i}$ on $235+i-1\le100s\le235+i$ for $1\le i\le10$.

We interpolate linearly in $k=8192(s-2)$. The knots for the first
three tests are, respectively,
\begin{gather*}
 (80,164,246,328,410,492,574,656,738,820),\\
 (818,902,984,1066,1148,1230),\qquad
 (1228,1312,1394,1476,1558,1640).
\end{gather*}
The next two tests share the first sequence below, and the last
two tests share the second.
\begin{gather*}
 (1638,1742,1844,1946,2048,2152,2254,2356,2458,2560,2664,2766,2868),\\
 (2867,2950,3032,3113,3195,3277,3359,3441,3523,3605,3687).
\end{gather*}
At each exponent knot vary $A,c$, the values of $T$ at
spacing $1/20$ from $0$ through $R$, the twenty pairs
$(\beta,\mu)$ and the $g_i$, all in $10^{-9}\mathbb Z$.
In the first two families impose the lattice constraint on $T$
only at spacing $1/10$ and interpolate at the intermediate nodes. For the twenty curvature intervals
use the endpoints from the appropriate curvature bound above and
the nineteen interior knots
\[
\begin{gathered}
 -2,-0.4,0.3,0.9,1.35,1.65,1.82,1.94,2.04,2.14,\\
 2.24,2.35,2.48,2.63,2.8,3,3.35,4.1,5.3.
\end{gathered}
\]
The frequencies are $(5.25,9.7,13.95)$ for $N_1$,
$(5.55,10.2,14.8)$ for $N_2,Y_1,Y_2$, and
\[
 (5.15,6.15,6.65,9.9,11.1,11.7,15.1,16.3,20.1)
\]
for $Y_3$.

We impose the closed constraints
\[
\begin{gathered}
 0<A\le1,\quad 0<c\le0.13,\quad g_i\ge0,\quad\sum_i g_i\le0.45,
 \quad |T'|\le0.3,\quad T(0)=T(R)=0,\\
 |\beta|\le0.4,\quad0\le\mu\le0.3,\quad
 |\partial_a A|\le1/2,\quad |\partial_a\beta|\le8.
\end{gathered}
\]
In the last two tests we also require
$|\partial_a A|,|\partial_a\beta|\le1$.
Writing $T=u_i+v_i r$ on the open pieces starting with $i=0$,
we impose $2\sum_{i=1}^{71}|u_i|[(20/i)^2-(20/(i+1))^2]\le4$.
Take $L=20$. At the knots and at the integer parts of successive
midpoints in $k$ we verify that
\[
 c-A(2-a)L^{a-3},\qquad
 A L^{a-1}+L(cL-b e^{-\kappa L}-\textstyle\sum_i g_i/\kappa_i),
 \qquad W(R+j/1000)\quad(0\le j\le16400)
\]
all exceed $10^{-4}$. For $R\le r\le L$, the absolute second
derivatives in $a$ are at most $12$, using
$r^{a-1}\log r(\log r+1)\le12$ for the last two expressions.
Further,
$|W''(r)|\le0.451\cdot1.451/R^2+2b\kappa+0.26+
 0.45(2+20.1L)<184$.
Since $[12(52/8192)^2+184/1000^2]/8<10^{-4}$, these signs
hold throughout. For $r\ge L$ use the increasing lower bound
$Ar^{a-2}+cr-be^{-\kappa r}-\sum_i g_i/\kappa_i$ for $W(r)/r$.
On each knot interval we take steps of $3$ in $k$, shortening the
last step if necessary to include the right endpoint. The expressions $A+p_+(3+a)\beta/2$, $\beta R^{a-1}+\mu R^2$ exceed
$10^{-4}$ at these nodes and have absolute second derivatives
in $a$ below $22$. Thus their signs persist as well.

Set $\Delta=3/8192$. The upper bound for the interpolation error in
\eqref{joint:bracket} is $3500\Delta^2/8$.
For $0.549\le a\le1$, absolute bounds for the values and
first two derivatives of $B_a,Q,R^a/a$ are respectively
\[
 (1.46,3,12),\qquad(0.67,0.34,0.52),\qquad(3.70,2,14).
\]
For $Q$ use
\[
 Q=\frac3{(\sigma-1)(1+a)(3+a)}
       \int_0^{\log\sigma}e^{a(\log2-u)}\,du .
\]
The integrand including the prefactor has first logarithmic
derivative in $[-0.47,0]$, and second below $0.5$.
Both $-(\log B_a)'$ and $(\log B_a)''$ are positive and decreasing.
For $R^a/a$, use convexity to bound the function by its larger
endpoint value, below $3.681$, and its logarithmic derivative
$\log R-1/a$ in absolute value by $0.541$. The estimates follow using
$0.693147<\log2<0.693148$ and
$1.28093<\log R<1.28094$.
Thus $X=B_a-Qd-R^a/a$ and
$Y=(3+a)B_a+Q(2-h-(1+a)d)$ satisfy
\[
 |X'|\le5.1,\quad |X''|\le27,\quad
 |Y'|\le19,\quad |Y''|\le62.
\]
For $a\le0.621$ the last two bounds improve to $18,58$.
The nonlinear terms of $\mathcal B-pJ$ are $V_0(AX+p\beta Y/2)$,
whose absolute second derivative is below $1050$.
With $l=|\log r|$, \eqref{rad:logmom} for $0.549\le a\le1$ gives
\[
 \int_0^R\sup_a r^a(l^2+l)\,dr<12,\qquad
 \int_0^R\sup_a r^{a-1}(0.4l^2+16l)\,dr<91 .
\]
The first bound applies to $Fv$ by reversal of integration and
$\int_{-1}^1|v|\,dv=1$. The second applies to the $\beta$ term.
Interpolate the integrand before taking the positive part.
Convexity and the Lipschitz bound give the claimed allowance since
$1050+2\pi\cdot1.26(12+2\cdot91)<3500$.

Apply \eqref{rad:chord} first in $v$ with step $1/2048$.
The absolute second derivative in $v$ is at most $2.4$.
At each angular node use the radial error bound
$h^2\int|g''|/8$ on a panel of length $h$, as in
Lemma~\ref{rc:rad:bounds}. The Green kernel argument requires
only that $g'$ be absolutely continuous.
On the open pieces above $r_0=1/20$ use step $1/1800$ with
one-sided endpoint values. The integrated absolute second
derivative in $r$ is at most $36$. In fact the $F$ term contributes
at most $r_0^{-0.451}+bR+cR^2+0.45(R/5+R^2/2)<14$, and
the remaining terms at most $4+2\mu R+0.4\cdot0.451r_0^{-1.451}<22$.

On the first piece set $r=r_0x^4$ and use step $1/1800$ in $x$.
The expression including the Jacobian becomes
\[
 4r_0x^3\big((F+hv_0r)v-2v_0v^2-\mu r^2\big)
                -4\beta r_0^a x^{4a-1}.
\]
Here $4a>2$ and $|F|<11$, $r|W|<0.20$, $r^2|W'|<0.10$.
Since $(x^3F(r))''=x(6F-36rW-16r^2W')$, the integral of
the absolute second derivative is bounded by
\[
 4r_0(33+18\cdot0.20+8\cdot0.10+7\cdot12\cdot0.3r_0+
 6\cdot0.3+11\cdot0.3r_0^2)+1.6r_0^a(4a-1)<10 .
\]
The upper error for $J$ is therefore at most
$4\pi[(36+10)/(8\cdot1800^2)+2.4R/(12\cdot2048^2)]<0.000030$.

The calculation uses integer intervals at scale $10^{14}$. Repeated
square roots, checked by squaring, enclose powers of exponent
$m/8192$. The interval for $\pi$ follows from Machin's formula,
and that for $\sigma$ by cubing. For trigonometric functions
we reduce the arguments modulo $2\pi$ to absolute values at most
four. We use Taylor polynomials through degree $40$ for the cosine and
the negative exponential and through degree $41$ for the sine. The
remainder is at most $4^{41}/41!<10^{-14}$. For arguments
above four apply $e^{-y}=(e^{-y/4})^4$.

The angular sum uses an upper quadratic with coefficients on a
mesh of step $10^{-9}$. Since $|v|\le1$, we increase the constant
term by at least the error in the linear coefficient. For a
concave quadratic, integer square roots determine the nodes where
the quadratic is nonnegative, and we sum over these nodes.
For a convex quadratic we use $u_+=u+(-u)_+$. After radial
summation we maximize the upper quadratic in $p$ by comparing
the endpoint values with any interior maximum. More precisely, let $J^+$ be the upper sum plus $0.000030$,
and $\mathcal B^+$ the expression with $J^+$ replacing $J$.
For each test we minimize
\[
 \max_{a,h,p}\mathcal B^+(a,p,h,0)+3500\Delta^2/8
\]
over the admissible knot values, imposing the stated scalar
signs at their respective nodes. Use the indicated mesh in $a$,
both endpoints of each curvature interval and the closed
interval $[1+D,p_+]$ for $p$. In each knot interval one can use the smallest $D$ required
anywhere on it, ignoring isolated common endpoints covered
by the adjoining interval. Thus in the first test we take
$1000D=128$ on the first four knot intervals and increase by
two at each subsequent interval. In the fifth test use
$136,142,148$ in groups of four consecutive intervals, and
in the seventh use the ten consecutive $v_{7+i}$. Each
transition is at or to the right of the required change of $D$.
The convexity of the positive part permits joint minimization
over all the common fields and the twenty local pairs before
rounding. Numerically the seven minima in units of $10^{-6}$
are strictly below
\[
 -83,\quad -341,\quad -140,\quad -621,\quad -203,\quad -668,\quad -73,
\]
respectively. This proves the lemma.
\end{proof}

\subsection{Exchange identities and a lower bound on the second moment}

In the following boundary estimates we integrate in $dr\,d\omega$
over $[0,R]\times\mathbb S^2$, where $R$ bounds the diameter of
$E$. We write $\mathcal J$ for this integral, and use
$\chi=\mathbf 1_E(x-r\omega)$ and
$\langle\cdot\rangle=(4\pi)^{-1}\int_{\partial E}(\cdot)\,dS$.
At $x\in\partial E$ choose a frame with first vector $\nu$ and
second vector $e_2$ such that $x=Y\nu+Ze_2$, $Z\ge0$. Thus
$Y=x\cdot\nu$ and $S=|x|^2=Y^2+Z^2$. Write
$\omega_1=\omega\cdot\nu$ and $\omega_2=\omega\cdot e_2$.
The following identities change the coefficients of
$1,\omega_1,\omega_2$ without changing the boundary integral.

\begin{lemma}\label{cl:ex:knot}
Let $E$ be a bounded $C^1$ domain. For radial functions $L,K$ set
\begin{align*}
 \mathcal P_L&=2YL-\omega_1\left(rL+3\int_0^r L(v)\,dv\right),\\
 A_K(r)&=rK(r)+5\int_0^r K(v)\,dv,\qquad
 B_K(r)=\int_0^r v A_K(v)\,dv,\\
 \mathcal Q_K&=Y(2S+r^2)K-2YrK(Y\omega_1+Z\omega_2)
                    +(B_K-SA_K)\omega_1 .
\end{align*}
If $L,K$ are linear combinations of powers $r^i$, $i>-1$,
and functions $(r-c)_+$, $c>0$, then
\[
 \left\langle\mathcal J((\mathcal P_L+\mathcal Q_K)\chi)\right\rangle=0 .
\]
\end{lemma}
\begin{proof}
For the first identity set $w=x-y$, $r=|w|$ and
$\psi(r)=L(r)/r^2$. Then
\[
 \operatorname{div}_x\big[(x+y)\psi(r)-3wr^{-3}\int_0^r L(t)\,dt\big]
 = (|x|^2-|y|^2)\psi'(r)/r .
\]
First cut off $L$ smoothly near zero. The divergence integrates to zero
on $E\times E$ by antisymmetry. The boundary integral after
introducing polar coordinates in $y$ is
$4\pi\langle\mathcal J(\mathcal P_L\chi)\rangle$.

For the second identity cut off $K$ near zero and put
$S'=|y|^2$. The vector field
\[
 \frac{x(S+S')}{r^2}K(r)+\frac{w}{r^3}(B_K(r)-S A_K(r))
\]
is locally Lipschitz and vanishes near zero. The symmetric
part under exchange of $x,y$ of its $x$-divergence is
\[
 \frac{S+S'}{2r^2}(6K+rK'-A_K')
          +\frac{B_K'-r A_K}{r^2}=0.
\]
The divergence theorem on the first factor of $E\times E$
and $S'=S+r^2-2r(Y\omega_1+Z\omega_2)$ give the identity.
In both cases use smooth cutoffs equal to one outside $[0,2\epsilon]$
and bounded between zero and one, in all terms including the
primitives. The integrands on the boundary are dominated by
$C(1+r^{i_0})$ with $i_0>-1$ a common lower bound for the exponents,
so dominated convergence removes the cutoff.
For $K=r^i$ we have $A_K=g_i r^{i+1}$,
$B_K=g_i r^{i+3}/(i+3)$ with $g_i=(6+i)/(1+i)$.
For $K=(r-c)_+$ we have $A_K=cK+7K^2/2$ and
$B_K=c^2K^2/2+3cK^3/2+7K^4/8$.
\end{proof}

The next identity involves the product $SS'$ and gives an
additional term of degree five in the boundary coordinates.

\begin{lemma}\label{cl:arc:exchange}
Let $E\subset\R^3$ be a bounded $C^1$ domain. For $i>-1$ with $i\ne0$ put
\[
 \beta_i=\frac{(i+5)(i+6)}{2i(i+1)},\qquad
 \gamma_i=\frac{i+8}{2(i+1)} .
\]
Define
\begin{align*}
 \mathcal X_i=r^i\Big[&
 Y\left(S^2+\left(1-\frac{6}{i(i+1)}\right)Sr^2-\beta_i r^4\right)
 -\gamma_i r S^2\omega_1\\
 &-2Yr(S-\beta_i r^2)(Y\omega_1+Z\omega_2)\Big].
\end{align*}
Then $\langle\mathcal J(\mathcal X_i\chi)\rangle=0$.
\end{lemma}
\begin{proof}
For $x,y\in E$ write $S=|x|^2$, $S'=|y|^2$, $w=x-y$, $r=|w|$.
Consider the vector field
\[
 X_i(x,y)=r^{i-2}\left\{
 x\left[SS'+r^2\left(\beta_i(S-S')-\frac{6S}{i(i+1)}\right)\right]
 -\gamma_i w S^2
 \right\}.
\]
Using $2x\cdot w=S-S'+r^2$ gives
\[
 \operatorname{div}_x X_i=
 \tfrac12(S-S')r^{i-4}\big[(i-2)SS'-i\beta_i(S+S')r^2
                                    +(i+6)\beta_i r^4\big].
\]
This expression integrates to zero on
$\{(x,y)\in E\times E:r>\epsilon\}$ by antisymmetry.
Apply the divergence theorem for almost every $\epsilon>0$
in the first variable, using slicing and Fubini's theorem.
On $r=\epsilon$ the inner flux after exchange involves
$X_i(x,y)-X_i(y,x)=O(\epsilon^{i-1})$ and hence is
$O(\epsilon^{i+1})$ after integration. The boundary flux
$r^2 X_i(x,x-r\omega)\cdot\nu$ equals $\mathcal X_i$ by
$S'=S+r^2-2r(Y\omega_1+Z\omega_2)$.
It is $O(r^i)$ as $r\downarrow0$, so dominated convergence
completes the proof.
\end{proof}

For use in the square interpolation, write
$\mathcal X_i=C_i+D_{1i}\omega_1+D_{2i}\omega_2$. Then
\begin{align*}
 r^{-i}\partial_{YY} C_i&=12YS+8Y^3+6(1-\tfrac6{i(i+1)})Yr^2,\\
 r^{-i}\partial_{ZZ} C_i&=4YS+8YZ^2+2(1-\tfrac6{i(i+1)})Yr^2,\\
 -r^{-i-1}\partial_{YY}D_{1i}
   &=(4\gamma_i+4)S+(8\gamma_i+20)Y^2-4\beta_i r^2,\\
 -r^{-i-1}\partial_{ZZ}D_{1i}
   &=4\gamma_i S+8\gamma_i Z^2+4Y^2,\\
 \partial_{YY}D_{2i}&=\partial_{ZZ}D_{2i}=-12r^{i+1}YZ .
\end{align*}

Prescribing the directional first moment in the angular
comparison of Section~\ref{joint:radial} now gives a lower bound
for the second moment.

\begin{numericallemma}\label{cl:arc:angular}
Let $2.38\le s\le2.45$ and let $E$ of volume $V_0$ minimize
$p+t_s q_s$ with $p\le1.26$ and $p+t_s q_s=1+t_s$.
Put its centroid at the origin and write
\[
 d=p-1,\qquad I=V_0^{-1}\int_E|x|^2\,dx,\qquad T=I-3/5 .
\]
If $d\ge0.14$, then
\[
 T>d\,j_*(a,d),\qquad
 j_*(a,d)=5.12+7\alpha+34z-28\alpha^2-110\alpha z-290z^2.
\]
Here $\alpha=a-0.55$ and $z=d-0.14$.
\end{numericallemma}

\begin{proof}
By Lemma~\ref{joint:cross}, $d<0.163$. Suppose
$0.14\le d\le0.163$ and $T\le d\,j_*(a,d)$.
On this rectangle the two partial derivatives of $j_*$
are bounded below by $0.55$ and $12.96$, respectively, and
$j_*(0.62,0.163)<6$. Thus $T\le7d$, so Lemma~\ref{proj:three}\textup{(iii)} gives
$\operatorname{diam}E<4.5=:R$ and $\sup_E |x|<2.81$.
Use the bounded connected $C^2$ representative. Put
$h=H(x)$, $v=\omega_1$.
The Euler equation and the centroid condition give
\[
\begin{aligned}
 \mathcal J(r^{a-1}\chi)&=\tfrac12 V_0 \mathcal V,\qquad
 \mathcal V=(3+a)B_a+Q(2-h-(1+a)d),\\
 \mathcal J(r^2\chi)&=V_0,\quad
 \mathcal J(vr^3\chi)=V_0Y,\quad
 \mathcal J(r^4\chi)=V_0(S+I),
\end{aligned}
\]
where $B_a=3\cdot2^a/[a(1+a)(3+a)]$, $Q=B_a/t_s$.
As in Section~\ref{joint:radial}, $-12\le h\le11$.
By the ordinary and surface divergence theorems applied to
$x$ and $|x|^2 x$ we also have
\[
 \langle Y\rangle=1,\quad \langle hY\rangle=2p,\quad
 \langle YS\rangle=5I/3,\quad
 \langle4S-2Y^2-hYS\rangle=0.
\]
Use test $Y_3$ of \eqref{joint:flux}, with $\kappa=0.57$,
$b=15/(8\pi)$ and the nine frequencies of that test.
For real coefficients $A,c,e,f,g_i$ with $g_i\ge0$, put
\[
\begin{aligned}
 F(r)&=f-A\frac{r^a-1}{a}-c\frac{r^3}3+e\frac{r^5}5
       +b\int_0^r y e^{-\kappa y}\,dy
       +\sum_i g_i\frac{\sin(\kappa_i r)-\kappa_i r\cos(\kappa_i r)}
                            {\kappa_i^3},\\
 G_h&=(F+hU)v+(1-3v^2)U/r-(1-v^2)U'.
\end{aligned}
\]
Here $U$ is continuous and affine on each interval $[i/20,(i+1)/20]$ and
$U(0)=0$. Take
\[
 L=\sum_{i=1}^9 \ell_i r^{b_i},\qquad
 (b_i)=(-1/4,0,1/2,1,3/2,5/2,3,7/2,9/2).
\]
The surface divergence calculation of Section~\ref{joint:radial}
gives $\langle\mathcal J((G_h-vF)\chi)\rangle=0$.
Lemma~\ref{cl:ex:knot} gives
$\langle\mathcal J(\mathcal P_L\chi)\rangle=0$, since all powers are
greater than $-1$. No boundary condition at $R$ is needed
in either identity, since $R$ exceeds the diameter.

For scalars $m,k,u,w$ put $E_1=-uY+w(4-hY)$.
Take three multipliers $\beta,\mu,\eta$ depending on $h,Y$.
Set
\[
 \begin{aligned}
 J=2\pi\int_0^R\int_{-1}^1
 \Big(G_h+\mathcal P_L+E_1r^4/V_0-\beta r^{a-1}
                      -\mu r^2-\eta vr^3\Big)_+\,dv\,dr .
 \end{aligned}
\]
We claim $0\le\max_{h,Y}\mathcal B$, where
\begin{equation}\label{cl:arc:joint}
\begin{aligned}
 \mathcal B={}&V_0\big[A(B_a-1/a-Qd)-f+c/3-2eI/3\big]\\
 &+m+2pk+5uI/3-C_0+pC_1\\
 &+p\Big[\Phi(h)+J+V_0(\beta \mathcal V/2+\mu+\eta Y)
            -Y(m+kh)-2wY^2-E_1I\Big].
\end{aligned}
\end{equation}
Indeed integrating the divergence of $zF(|z|)/|z|^3$
as in Section~\ref{joint:radial} gives
\[
 \big\langle\mathcal J(vF\chi)\big\rangle
 \ge V_0\big[f+A/a-A(B_a-Qd)-c/3+2eI/3\big]+\mathcal Y_\kappa(E),
\]
since each frequency contributes a nonnegative term.
Apply \eqref{joint:flux} and add the zero
identities for $G_h-vF$ and $\mathcal P_L$. Also add
\[
 m+2pk+5uI/3+
 \big\langle -Y(m+kh)-2wY^2+E_1S\big\rangle=0 .
\]
Use $S=\mathcal J(r^4\chi)/V_0-I$ and the three remaining
identities for $\mathcal J$, then maximize over $0\le\chi\le1$.
This proves the claim.

With $\alpha,z$ as in the statement choose
\[
 m=m_0+u(I-1.3)-(\alpha/5+0.6z),\qquad
 k=k_0+w(I-1.3)+0.39(\alpha/5+0.6z).
\]
Using the definitions of $E_1,m,k$, the coefficient of $I$ in \eqref{cl:arc:joint} becomes
$K=-2V_0e/3+8u/3-2pw>0$. Thus we may use
$I=3/5+d\,j_*(a,d)$. In this substitution the dependence
on $I$ in the boundary integrand has canceled.

Use the three knots $a=1-3687/8192,1-3399/8192,1-3112/8192$,
which span the required interval.
At each knot choose the global coefficients
\[
 A,c,e,f,\quad (g_i)_{i=1}^9,\quad (U(i/20))_{i=1}^{90},
 \quad m_0,k_0,u,w,\quad (\ell_i)_{i=1}^9
\]
and a separate triple $(\beta,\mu,\eta)$ at each vertex of
the following rectangular mesh. The nodes in $1000h$ are
\[
\begin{gathered}
 -12000,-6000,-4500,-3000,-1000,0,600,950,1200,1350,\\
 1500,1600,\ldots,2700,\quad 2850,3000,3250,3550,\\
 4000,4750,6000,8000,11000.
\end{gathered}
\]
The nodes in $1000Y$ are
\[
\begin{gathered}
 -2810,-2200,-1925,-1700,-1475,-1250,-1075,-900,-600,-350,-150,\\
 0,100,\ldots,1000,\quad1150,1300,\ldots,2650,\quad2810 .
\end{gathered}
\]
Use multiples of $10^{-9}$ of absolute value at most $10^4$
subject to the restrictions below, including $K>0$, $g_i\ge0$
and $|\beta|\le7$. Interpolate linearly in each variable separately.

For fixed $h,Y$ nodes and fixed $a$ the second derivative of
$\mathcal B$ in $d$ is bounded in absolute value by $80$.
In fact the only nonlinear terms are
$K I$, the quadratic coming from $p\beta \mathcal V$ and the product
of $p$ with the terms in $\alpha/5+0.6z$. Here $|K|<0.24$,
$|\partial_dK|<0.007$, $|\partial_d I|<12$, $|\partial_{dd}I|<71$,
$|\beta|\le7$, $|h|\le12$ and $|Y|\le2.81$.
The respective contributions to the second derivative are
bounded by $18$, $32$ and $21$.
We therefore add $10^{-5}$ at step $0.001$ in $d$.

For $a$ take steps $\Delta=24/8192$ within each knot interval,
including the right endpoint with a possibly shorter step. Let
$B_0=\max|\beta|$, $B_1=|\partial_a\beta|$ on the knot interval
at the specified $h,Y$. We use the allowance
\[
 (700+450B_0+310B_1)\Delta^2/8 .
\]
To verify it one may work throughout with $0.549<a<0.621$.
As in Section~\ref{joint:radial},
\[
 |\mathcal V'|\le18,\quad |\mathcal V''|\le58,\qquad
 Q\le0.67,\quad |Q'|\le0.34,\quad |Q''|\le0.52 .
\]
For $X=B_a-1/a-Qd$ use
\[
 B_a-1/a=\int_0^2 r^{a-1}
   (1-3r/4+r^3/16-\mathbf1_{(0,1)}(r))\,dr.
\]
This gives $|X'|,|X''|<1$ by bounding the bracket by $3r/4$
in absolute value on $(0,1)$ and by $5/16$ above one.
Require $4<A<4.4$, $|A'|<2.1$,
$0.07<u<0.074$, $-0.0035<w<0$,
$|e|<0.011$, $|e'|<0.16$, $|u'|<0.013$, $|w'|<0.013$,
with primes denoting differentiation in $a$.
The coefficients of $L$, the $g_i$ and the values of $U$
are common to the three knots.
After collecting the terms in $I$, only $V_0AX$, $KI$
and $p V_0\beta \mathcal V/2$ contribute to the second derivative of
$\mathcal B-pJ$. Since $|K'|<0.52$, $|I'|<1.2$ and
$|I''|<10$, its absolute value is below $50+150B_0+90B_1$.

For $R=4.5$ we have
$1.50407<\log R<1.50408$ and $2.5447491<R^{0.621}<2.5447492$
by sixteen terms of the same logarithm series and comparison
of thousandth powers, respectively. Thus \eqref{rad:logmom}
with $\ell=|\log r|$ gives, for $i=1,2$,
\[
 \int_0^1r^{0.549}\ell^i\,dr+
 \int_1^R(R-r)r^{-0.379}\ell^i\,dr<4,\quad
 \int_0^R \sup_a r^{a-1}\ell^i\,dr<
 \begin{cases}6&i=1,\\15&i=2.\end{cases}
\]
The first bound controls derivatives of $(r^a-1)/a$
after reversing integrations. Interpolate the integrand
before taking positive parts, using convexity and the
Lipschitz bound. The resulting contribution from $pJ$, in
units of $\Delta^2/8$, is at most
\[
 2\pi p\big[4(4.4+2\cdot2.1)+2(15B_0+12B_1)\big],
\]
which proves the allowance.

We interpolate the three multipliers bilinearly in $h,Y$. The
preceding error bounds extend to each cell since the absolute value and maximum defining $B_0,B_1$ are convex.
On each $(h,Y)$ cell the integral $J$ is separately convex. The terms $\Phi(h)$ and
$-2wY^2$ are convex. Thus at each $a,d$ node one can first take
the maximum in $h$ by interpolating the two endpoint bounds on
each edge of constant $Y$ and adding, in unit edge coordinate $t$,
\[
 \tfrac12pV_0 Q\,\Delta h\,\Delta_h\beta\ t(1-t).
\]
Each difference is the value at the right endpoint minus that at the left.
In the unit coordinate $t$ along $Y$, interpolate the resulting
maxima and add
\[
 -pV_0\,\Delta Y\,\min_{\text{two edges}}\Delta_Y\eta\ t(1-t),
\]
where the minimum now uses the two edges of constant $h$.
These corrections come from $-h\beta$ and $Y\eta$.
For a nonpositive correction the larger endpoint suffices.
Otherwise \eqref{common:edge} gives the maximum, which we round
outwards.

\smallskip
Use the one-sided trapezoidal estimate for a positive part
as in Section~\ref{joint:radial}, with angular step $1/2048$ and
radial step $1/1600$, taking one-sided limits at the knots of $U$.
On the first interval substitute $r=r_0 y^4$, $r_0=1/20$,
and use step $1/1600$ in $y$.

Require $|U'|<2.8$, $|f|<0.06$, $|c|<0.9$,
$\sum_i g_i<5.6$, $|\mu|<1.6$, $|\eta|<0.33$ and
$|E_1|<0.35$. For $U=u_i+v_i r$ on successive pieces indexed
from zero require
\[
 2\sum_{i=1}^{89}|u_i|\big[(20/i)^2-(20/(i+1))^2\big]<16 .
\]
For the powers in $L$, use
$\int_{r_0}^R |(r^b)''|\,dr=|b||R^{b-1}-r_0^{b-1}|$.
Direct substitution gives
\[
 2\sum_i|\ell_i b_i|\,|R^{b_i-1}-r_0^{b_i-1}|<24,\qquad
 \sum_i|\ell_i|(4+b_i)|R^{b_i}-r_0^{b_i}|<103 .
\]
Hence, on the open pieces above $r_0$, the integral of the
absolute second radial derivative before taking the positive
part is below $640$. In fact the coefficient of $v$,
apart from $hU$ and $-\eta r^3$, contributes at most
\[
 4.4r_0^{-0.451}+0.9R^2+0.011R^4+bR+
        5.6(R/5+R^2/2)+103<211 ,
\]
and the other terms contribute at most
\[
 16+2.81\cdot24+0.35\cdot4R^3/V_0+
 7\cdot0.451 r_0^{-1.451}+3.2R+0.99R^2<410 .
\]
On the first piece the corresponding integral, including the
Jacobian, is below $60$. A term $r^\lambda$ contributes
$D(\lambda)=4r_0^{1+\lambda}(3+4\lambda)$ since
$\lambda>-1/2$. The contribution of $F$ is below $10$, by using
$|F|<8.3$, $r|F'|<0.9$, $r^2|F''|<0.46$ and
\[
 (y^3F(r))''=y(6F+36rF'+16r^2F'').
\]
The other terms are bounded by
\[
\begin{aligned}
 &2.8(12D(1)+2D(0))+7D(a-1)+1.6D(2)+0.33D(3)
       +0.35D(4)/V_0\\
 &\quad+\sum_i|\ell_i|\big[5.62D(b_i)
            +(1+3/(1+b_i))D(b_i+1)\big]<50 .
\end{aligned}
\]
The angular second derivative in the original variables has
absolute value at most $8\cdot2.8$. Applying \eqref{rad:chord}
first, then radial quadrature at fixed angular nodes, gives an
upper error for $J$ below
\[
 4\pi\left(\frac{700}{8\cdot1600^2}+
              \frac{22.4R}{12\cdot2048^2}\right)<0.0007 .
\]

We use the same enclosures of roots, trigonometric functions and
exponentials as in Section~\ref{joint:radial}. To form the linear
and constant coefficients of the angular quadratic, we use
multiples of $10^{-11}$ for the factors and check that each has
absolute value at most $150$ and error at most $10^{-9}$.
There are six products and two single terms across the two
coefficients. Their total error, including conversion to a
mesh of $10^{-9}$, is below $2048\cdot10^{-9}$, which is
added to the constant since $|v|\le1$. The quadratic coefficient
is rounded up. We evaluate the trapezoidal sum by summing the
quadratic over the grid intervals where it is positive. With all allowances
included, we take the largest corrected bound in \eqref{cl:arc:joint}
over the mesh in $a,d$ and every rectangle in $h,Y$. We minimize
this bound over the common coefficients and local triples above.
Numerically the minimum is below $-0.00015$,
contradicting the claim.
\end{proof}

\subsection{Uniqueness at the crossing}

\begin{numericallemma}\label{joint:boundary}\label{cl:ex:cross}
Let $2.01\le s\le 2.43$ and $|E|=V_0$. Suppose that $E$
minimizes $p+t_s q_s$, that $p\le1.26$ and that
$p+t_s q_s=1+t_s$. Then $E$ is a ball.
\end{numericallemma}

\begin{proof}
Take the bounded connected $C^2$ representative and center it.
For $d\le0.007$, Numerical Lemma~\ref{proj:three} gives $M<1.32$. Apply
Lemma~\ref{af:pk:local}. Hence we may suppose that $d\ge0.007$.
We shall contradict a boundary inequality by constructing
fields for which the integrand is strictly negative.

Use $A_*,C_*,\gamma$ from \eqref{rc:cen:over}, given by the
same formulas for every $0<a<3$. At $\rho=\sqrt3$ the overlap
inequality \eqref{sc:ex:over} reads
\begin{equation}\label{cl:ex:over}
 B_a(1-q_s)\le A_* d+C_*\langle(Y-1)^2\rangle+2\gamma T/3.
\end{equation}
Choose $h\ge0$, and let $m,k$ be affine in $(d,T)$.
Set
\begin{align*}
 \lambda&=2+(3+a)t_s-(1+a)d,\qquad
 G=\frac{3t_s}{2\pi B_a}r^{a-1},\qquad F=b-r^a/a+cr^5/5,\\
 f&=u+vS+wS^2+u_3S^3/64+u_4S^4/512,\\
 A&=V_0 B_a(1-d/t_s)-V_0 b-8\pi cI/9+m+5kI/3\\
  &\quad +36h\left[C_*(p-2)+A_* d+2\gamma T/3-B_a d/t_s\right],\\
 B'&=36hC_* Y^2-Y(m+kS)+(2-\lambda Y)f+2Z^2 f'.
\end{align*}
Define $C,D_1,D_2$ by
\begin{equation}\label{cl:ex:integrand}
 C+D_1\omega_1+D_2\omega_2=
 YGf+\omega_1 F+\mathcal P_L+\mathcal Q_K+
      \sum_{i\in\{-1/2,1/2,1,2,3\}}x_i\mathcal X_i .
\end{equation}
We claim
\begin{equation}\label{cl:ex:score}
 0\le \left\langle A/p+B'+
  \mathcal J\big[(C+D_1\omega_1+D_2\omega_2)\chi\big]\right\rangle .
\end{equation}
The calculation of \eqref{rc:cen:score} applies to this quartic
$f$ as well, since the terms involving $f$ use only the surface
divergence of $xf(S)$.
Here $\delta=0$ and $q_s=1-d/t_s$, so before adding
the exchange terms we obtain $36h$ times the right side
of \eqref{cl:ex:over} minus $36hB_a(1-q_s)$. The remaining
integrals vanish by Lemmas~\ref{cl:ex:knot} and~\ref{cl:arc:exchange}.

Use the ten knots
\[
 (c_l)_{l=0}^9=(0.45,0.85,1.25,1.60,1.85,2,2.25,2.6,3,3.5).
\]
Let $H_l=(r-c_l)_+$ for $l=8,9$. For $0\le l\le7$ set
\[
 H_l=\frac{(r-c_l)_+-(r-c_{l+1})_+}{c_{l+1}-c_l}
       -\frac{(r-c_{l+1})_+-(r-c_{l+2})_+}{c_{l+2}-c_{l+1}}.
\]
Use
\begin{align*}
 L&=L_0+\sum_{l=1}^4p_l\binom4l(r/R)^l(1-r/R)^{4-l}
       +l_- r^{-1/2}+l_+ r^{1/2}+\sum_{l=0}^9 u_l^*H_l,\\
 K&=b_0+b_1r+b_-r^{-1/2}+b_+r^{1/2}+\sum_{l=0}^9 v_l^*H_l .
\end{align*}

Count six geometric parameters (the endpoints in $d,j$ and
the upper bounds $R,M$) followed by the coefficients
\[
\begin{gathered}
 b,c,u,v,w,h,m,k,u_3,u_4,p_1,\ldots,p_4,L_0,b_0,b_1,b_-,b_+,l_-,l_+,\\
 (u_i^*,v_i^*)_{i=0}^9,\quad x_{-1/2},x_{1/2},x_1,x_2,x_3 .
\end{gathered}
\]
Here $m,k$ each have four coefficients on $(1,d,0,T)$.
The $N$-component family retains the first $N$ entries,
setting all the others to zero. Use the successive choices of $(N,\ell_0,C_{\log})$
\[
 (22,48,1.8),\ (26,60,3.2),\ (29,60,3.2),\
 (29,72,9),\ (33,84,13)
\]
on the five consecutive closed intervals in $s$ with endpoints
$2.01,2.08,2.15,2.20,2.35,2.38$. For $[2.38,2.43]$ allow the
last choice and $(33,84,20),(58,96,20)$, subject to the
exponent bounds for the cutoff below. Impose the coefficient
bounds in the truncation estimate below and $h\ge0$. Allow
absolute values at most $10^5$ for the affine coefficients
and $30$ for any other free scalar without a smaller bound.

In the formula for $W$ below, use the full integral starting
at zero and the actual coefficients before interpolation.
Write $\widehat W$ for this expression with the volume constraint
retained as in \eqref{cen:volume}. The required numerical inequality
on each of the closed parameter ranges described next is
\begin{equation}\label{cl:ex:compact}
 \max_{a,d,j}\ \min_{\text{global choice}}
 \max_{\substack{Y^2+Z^2\le M^2\\Z\ge0}}
 \min_{(\mu,\zeta,q,\eta)\in[-100,100]^4}
 \widehat W<-2\cdot10^{-6}.
\end{equation}
The global choice may include larger geometric bounds $R\le6$,
$M\le4$ and any one of the indicated families. Enlarging the
radial interval is legitimate because the original density
extends by zero and still has the same volume. Enlarging the
disc of boundary coordinates also preserves an upper bound.
The order of these extrema ensures that the exchange identities
remain valid after averaging.

\smallskip
By Lemma~\ref{joint:cross} on the consecutive closed intervals
for $100s$ with endpoints
\[
 201,205,208,215,220,235,238,242,243
\]
the corresponding upper bounds on $1000d$ are
$129,134,148,154,148,150,157,159$.
For $d$ from $0.007$ to $0.10$ use the six closed intervals
with endpoints $\mathbf u_*$. On each interval take $(R,M)$
equal to $(\ell_i,m_i)$ at its right endpoint from
Numerical Lemma~\ref{proj:three}, according to the range of $s$.
In particular $0\le j\le (M^2-3/5)/d$.

For $2.01\le s\le2.20$ the six verified upper endpoints for
$j$ are $(236,155,109,83,76,77)$. Split at $4,8$, and also
at $2,3$ in the first three intervals. Above $d=0.10$ take
$M=2.74$, with $R=4.40$ for $s\le2.05$ and $R=4.45$ otherwise.
Use the upper bounds on $d$ for the first four exponent intervals
given above. Split $j$ at
\[
 0,3,4,5,6,7,8,10,72
\]
in the first interval. In the second replace $72$ by $84$ and
insert $14$. In the third and fourth retain these changes and
also insert $7.5,9$.

For $2.20\le s\le2.35$ append the interval $[0.10,0.148]$
with $(R,M)=(4.34,2.674)$. The seven upper endpoints for $j$
are $(228,149,102,73,66,64,68)$. Split the first five intervals
at $j=4,8$ and the first three also at $2,3$. In the sixth use
$4,6,8,13$ and in the seventh $3,4,5,5.5,6,7,7.5,8,9,10,14$.
In the seventh interval for $j\le14$ take $(R,M)=(4.307,2.656)$.
Pairing each box with a partition of $[0.65,0.80]$ in $a$
gives $45$ boxes.

For $2.35\le s\le2.38$ append $[0.10,0.150]$ with
$(R,M)=(4.37,2.71)$. The seven upper endpoints for $j$ are
$(220,147,99,71,61,61,68)$. In the last interval take
$(R,M)=(4.36,2.685)$ for $j\le14$ and $(4.327,2.662)$ for
$j\le7$. The cuts in $[4,6]$ there are $4.7,4.92,5.1,5.27,5.5$.

For $2.38\le s\le2.43$ append $[0.10,0.14]$ and $[0.14,0.159]$,
using $(R,M)=(4.26,2.62)$ and $(4.47,2.79)$ respectively.
In the last interval use $(4.45,2.765)$ for $j\le14$,
$(4.446,2.76)$ for $j\le7$, and $(4.345,2.678)$ for $j\le7$
and $d\le0.15$. When $d\le0.15$ the unconditional bound
$(4.37,2.71)$ also applies. For $d\ge0.14$
Lemma~\ref{cl:arc:angular} gives
\[
 j>j_*(a,d)\ge j_*(a,0.14).
\]
Indeed the polynomial increases in both variables on the indicated
rectangle. In particular, for $a\ge0.58$, the lower bound is
$5.3048$, increasing to $5.5828$ for $d\ge0.15$.
For $0.57\le a\le0.58$ the corresponding three bounds
at $d=0.14,0.15,0.157$ are $5.2488,5.5378,5.70559$.
This removes the need for a single comparison over the whole
range $0\le j\le7$ at the largest radii.

To evaluate \eqref{cl:ex:compact}, use boxes with endpoints
in $10^{-6}\mathbb Z$, with $R,M$ on the same mesh. In the
last range split $a$ at $0.58,0.60$ and the last $d$ interval
at $0.15,0.157$. For each rectangle in $a,d$ start at the
lower bound for $j$ from its lower endpoints, or at zero if
$d$ starts below $0.14$. We cover the remaining range of $j$ by
overlapping or adjacent intervals up to the unconditional
upper bound. A conditional geometric estimate
may be used only if valid throughout the box. Adjacent boxes
may be combined when the bounds hold throughout their union.
The global coefficients at both ends of each $a$ interval
are chosen in $10^{-6}\mathbb Z$. We minimize the largest corrected
vertex bound below over these endpoint choices and over the
local quadruples, chosen independently for each vertex and
each exponent control. For fixed boxes and subdivisions the
integrals of positive parts are convex in these variables.

The additional exchange terms are independent of $a$ for a
fixed parameter vector. Thus the same five Hermite controls
as in Lemma~\ref{rc:cen:end} apply, with radial remainders
independent of $Y,Z,d,j$.

We first consider the truncated integral $2^{-\ell_0}\le r\le R$.
We retain the same letters for the coefficients of each
control and use the four local moments in \eqref{rc:cen:mom}.
At each control subtract the densities paired with
$(\mu,\zeta,-q,-\eta)$ and add back their full integrals.
The truncated expression then differs from the full one by
the integral over $0<r<2^{-\ell_0}$ of the modified density.
Here $q$ is a local multiplier, independent of $q_s$.
Maximizing over $0\le\chi\le1$ yields the upper bound
\begin{align*}
 W={}&A/p+B'+V_0(\mu+\zeta Y-\eta Z)-q(I+S)\\
  &+2\pi\int_{2^{-\ell_0}}^R\mathcal C(C-\mu r^2+q r^4/V_0,
                           D_1-\zeta r^3,D_2+\eta r^3)\,dr,\\
 \mathcal C(c,b,e)={}&\int_{-1}^1(c+\sqrt{b^2+e^2}\,v)_+\,dv.
\end{align*}
This is the convex spherical integral used in
Lemma~\ref{rc:cen:end}, with longitudinal and transverse
components $b,e$ combined by the Euclidean norm.
For fixed multipliers
$pW$ has degrees at most $(2,2)$ in $(d,j)$. We take the largest
ratio of corresponding Bernstein coefficients of $pW,p$.
The denominator coefficients are positive. One may form
the degree two coefficients in one variable from values at
the two ends and at the midpoint. The middle coefficient is
twice the midpoint value less half the sum of the endpoint
values.

On radial cells split at every active knot, convert polynomials
of degree at most five directly. Use \eqref{rad:bernstein} for
the remaining terms, including fractional powers and powers
up to seven. As in Lemma~\ref{rc:cen:end}, add the Hermite
remainder for $G,-r^a/a$ before averaging the six bounds for
$\mathcal C$ with the cell length as factor.

On every square of side $l$ in $[-4,4]\times[0,4]$ meeting
$Y^2+Z^2\le M^2$, freeze the density and interpolate the local
quadruples bilinearly, as in \eqref{rc:cen:quad}. A multiplier
shared by all exponent controls at each vertex remains common
throughout the square. For lower bounds $-K_Y,-K_Z$ on the pure
second derivatives, with $K_Y,K_Z\ge0$, this gives
\begin{equation}\label{cl:ex:quad}
 \max_{\rm vertices} W+l^2(K_Y+K_Z)/8.
\end{equation}
The contribution of the local multipliers to the two derivatives
is
\[
 2V_0\zeta_Y-2q-4Yq_Y,\qquad
 -2V_0\eta_Z-2q-4Zq_Z .
\]
Put $\theta=\mathcal J(G\chi)-\lambda$, with the radial
integral truncated as above. For each fixed vector use the
appropriate cubic coefficients in this formula and in the
following two pure derivatives of $B'+Yf\mathcal J(G\chi)$.
\begin{align*}
 &72hC_*-6kY+4\theta Y f'+(2+\theta Y)(2f'+4Y^2 f'')
             +4Z^2 f''+8Y^2Z^2f''',\\
 &-2kY+(2+\theta Y)(2f'+4Z^2 f'')+4f'+20Z^2 f''+8Z^4 f''' .
\end{align*}
For $\mathcal J(G\chi)$ use the enlargement for the two
interior cubic controls in Lemma~\ref{rc:cen:end}, replacing
$1.06\cdot4\pi+V_0$ there by $4\pi C_{\log}+V_0$. Indeed
\[
 \mathcal J(r^{a-1}|\log r|^l\chi/l!)
 \le4\pi a^{-l-1}+V_0\le4\pi C_{\log}+V_0\qquad(0\le l\le4)
\]
on the entire interval. Rearrangement still gives
$\mathcal J(G\chi)\in[0,6t_s/(aB_a)]$ at an endpoint
before enlargement, since the truncation only removes
a nonnegative term.

The terms $\mathcal P_L$ have zero second derivatives.
For $N\le33$ the second derivatives of $\mathcal Q_{r^i}$
in $Y$ and $Z$ are
\[
 r^i(12Y-(4+2g_i)r\omega_1),\qquad
 r^i(4Y-2g_i r\omega_1).
\]
Use $0\le\mathcal J(r^l\chi)\le4\pi/(l+1)$ for $-1/2\le l\le2$
by rearrangement about $x$, and use $|\omega_1|\le1$.
For $N=58$ group the terms of \eqref{cl:ex:integrand} other
than $YGf$ by the following polynomials in the spatial variables,
in the order of the angular factors $1,\omega_1,\omega_2$,
\[
 (Y,YS,YS^2),\qquad (1,Y^2,S,S^2,Y^2S),\qquad (YZ,YZS).
\]
To preserve cancellations we add the radial coefficients of each
polynomial before enclosing its integral. Only the displayed
polynomials need to be differentiated. For example,
$\partial_{YY}(S^2)=4(S+2Y^2)$ and
$\partial_{YY}(Y^2S)=2S+10Y^2$.
To enclose the integrals of the radial coefficients, use the
same radial subdivision rule with parameter $184$. Index the
resulting Bernstein terms by $l$, including the cell index.
Let $v_l$ be the lower endpoint of the coefficient for $r^2$
on the radial cell $I_l$. For a coefficient
$g$ of the angular constant term let $b_l$ be the positive
part of the upper endpoint of its enclosure. For any $L>0$,
\[
 \mathcal J(g\chi)\le
 \frac{2\pi}3\sum_{v_l\le L^2}|I_l| b_l+
 V_0\max_{v_l>L^2}\frac{b_l}{v_l}.
\]
An empty maximum is zero. This follows term by term by
nonnegativity of the basis and $\mathcal J(r^2\chi)\le V_0$.
Apply the same bound to $-g$. For $\omega_i g$ use the
largest absolute value for $b_l$ and divide the first sum by four,
since $\int_{\mathbb S^2}(\omega_i)_+=\pi$.
We may also take the first sum over all terms and omit the
maximum.

\smallskip
We use the logarithmic and exponential enclosures of
Lemma~\ref{rc:cen:end}, checking the two endpoints of each
square root enclosure by squaring. On each radial cell we sum
rational upper bounds for the six spherical integrals with positive
weights. The radial parameter $n$ doubles successively from
$16$ through $2048$ for $N\le33$, and from $32$ through $4096$
for $N=58$. Both endpoint choices use the same partition.
In the absence of half powers and knots the quadratic mesh of
Lemma~\ref{rc:cen:end} suffices. Otherwise we use
the nodes $(i/m)^4/16$, $i=i_0,\ldots,m$, where
\[
 (m,i_0,\rho,\epsilon_*)=
 \begin{cases}
 (\lfloor n/2\rfloor,6,4/5,10^{-9})& N=33,\\
 (\lfloor n/3\rfloor,4,2/3,10^{-10})& N=58 .
 \end{cases}
\]
Below the first node we multiply successive radii by $\rho$,
then by $1/2$ below $\epsilon_*$, stopping at $2^{-\ell_0}$.
Above $1/16$ we use $n$ equal intervals for $N=33$. For $N=58$
we cut at each $c_l$ and divide each resulting interval of length
$l$ into $\lceil nl/R\rceil$ equal parts. Starting from the
two squares of side four, we subdivide each square into four when
\eqref{cl:ex:quad} is insufficient, to depth at most $20$.
We retain the volume constraint during interpolation and
drop it at each vertex, as in \eqref{cen:volume}.

We estimate the truncation error at the given point after
recombining the exponent controls. No derivative bound is needed
for the omitted part. Local multipliers may differ between controls
since each has absolute value at most $100$ and the weights are
nonnegative and sum to one.

For $N\le33$ we have $|u|,|v|,|w|\le6$,
$|u_3|,|u_4|\le2$, so $|f|<11500$ on $0\le S\le32$.
Also $|b|,|c|\le30$. In every family $3t_s/(2\pi B_a)<2$, since
$B_a/t_s>1/2$ by its integral representation and
monotonicity in Section~\ref{joint:radial}.
For $N\le29$ require $|b_0|,|b_1|\le1$, $|L_0|\le4$ and
$|L_0+p_l|\le4$, whence $|L|\le4$ by the Bernstein formula. For $N=33$ use $|L_0|\le2$, $|p_l|\le4$ and
$|b_0|,|b_1|,|b_\pm|,|l_\pm|\le1$. For $N=58$ all
coefficients have absolute value at most $30$, $|x_i|\le1$,
and all $H_l$ vanish below the cutoff. Hence
$|f|\le30(1+32+32^2+32^3/64+32^4/512)$ in this case.
Substitution in \eqref{cl:ex:integrand}, with $|Y|,|Z|\le4$,
gives the following bounds, including omitted moments, on
the absolute value of the integrated remainder.
\[
 4\pi\int_0^{2^{-\ell_0}}\!
 \begin{cases}
 10^4+92000r^{a-1}&N\le29,\\
 10^5 r^{-1/2}+92000r^{a-1}&N=33,\\
 10^6(r^{-1/2}+r^{a-1})&N=58 .
 \end{cases}\,dr
\]
Each is less than $10^{-6}$, using the respective lower
bounds $0.92,0.85,0.80,0.65,0.60,0.55,0.55,0.55$
for $a$ in the eight families.

Numerically $264$ boxes suffice. For all $1320$ controls the bound \eqref{cl:ex:quad} is
strictly below $-3\cdot10^{-6}$ on each accepted square.
Restoring the remainder gives \eqref{cl:ex:compact}, hence
a strictly negative upper bound at every boundary point, contrary to \eqref{cl:ex:score}.
\end{proof}

\section{Boundary identities and moments for \texorpdfstring{$2.43\le s\le2.65$}{2.43 <= s <= 2.65}}

To exclude a first failure in this range, we treat $j=T/d$ as an
independent variable when $d>0$. A narrow section gives a lower bound
for $j$. Conversely, an upper bound for $j$ improves the estimate of the
interaction across a cut and hence the bounds for $M,D$. Combining these
estimates in the boundary integral, we obtain
Lemma~\ref{su:ex:cross}.

\subsection{Bounds on the projections of a minimizer}\label{su:sec2}
Throughout this subsection $E$ minimizes $p+t_s q_s$ at volume
$V_0$, with centroid zero. We use the representative of
Lemma~\ref{rd:pre:reg} and the notation of
\eqref{main:notation}, \eqref{main:ms} and \eqref{joint:geom}.
In particular,
\[
 d=p-1,\quad M=\sup_E|x|,\quad D=\operatorname{diam}E,\quad
 T=\frac1{V_0}\int_E|x|^2\,dx-\frac35.
\]
In \eqref{common:geom} the first knot at or above $d$ gives both strict upper bounds.
Consecutive triples belong to the same list. In each of the four cap
tests $s_0$ denotes the upper endpoint of the exponent
interval, $a_0=3-s_0$ and $h_0=(1+a_0)/3$ as in Section~\ref{af:sec4}.
\begin{numericallemma}\label{su:third:height}
The following triples give upper bounds on $M,D$ in \eqref{common:geom}.
\begin{enumerate}
\item For $2.43\le s\le2.50$,
\begin{align*}
\mathbf u &= (0.007,0.015,0.030,0.050,0.065,0.080,0.100),\\
 \mathbf m &= (1.306,1.444,1.637,1.847,1.990,2.125,2.296),\\
 \boldsymbol\ell &= (2.500,2.701,2.970,3.252,3.446,3.625,3.848).\\[3pt]
\mathbf u &= (0.120,0.130,0.140,0.150,0.155,0.160,0.163),\\
 \mathbf m &= (2.464,2.545,2.629,2.716,2.757,2.800,2.824),\\
 \boldsymbol\ell &= (4.061,4.162,4.267,4.376,4.429,4.482,4.513).\\[3pt]
\mathbf u &= (0.165,0.170,0.175,0.190,0.200,0.205,0.210),\\
 \mathbf m &= (2.843,2.886,2.933,3.093,3.234,3.254,3.318),\\
 \boldsymbol\ell &= (4.535,4.593,4.655,4.881,5.111,5.130,5.240).
\end{align*}
In particular $d\le0.210$ suffices for containment in a ball of
radius $3.21$, with unrestricted center.
\item For $2.50\le s\le2.55$,
\begin{align*}
\mathbf u &= (0.007,0.015,0.030,0.050,0.065,0.080,0.100),\\
 \mathbf m &= (1.311,1.451,1.647,1.860,2.006,2.146,2.321),\\
 \boldsymbol\ell &= (2.508,2.711,2.983,3.267,3.465,3.645,3.870).\\[3pt]
\mathbf u &= (0.120,0.130,0.140,0.150,0.160,0.165,0.170),\\
 \mathbf m &= (2.494,2.579,2.671,2.744,2.841,2.877,2.921),\\
 \boldsymbol\ell &= (4.086,4.191,4.296,4.401,4.513,4.560,4.617).\\[3pt]
\mathbf u &= (0.175,0.180,0.190,0.200,0.205,0.210,0.215),\\
 \mathbf m &= (2.970,3.034,3.126,3.314,3.332,3.351,3.447),\\
 \boldsymbol\ell &= (4.682,4.756,4.890,5.099,5.146,5.263,5.430).
\end{align*}
\item For $2.55\le s\le2.60$,
\begin{align*}
\mathbf u &= (0.004,0.007,0.015,0.030,0.050,0.065),\\
 \mathbf m &= (1.243,1.315,1.455,1.655,1.873,2.025),\\
 \boldsymbol\ell &= (2.429,2.516,2.721,2.994,3.280,3.490).\\[3pt]
\mathbf u &= (0.080,0.100,0.120,0.130,0.140,0.150),\\
 \mathbf m &= (2.181,2.357,2.528,2.632,2.672,2.761),\\
 \boldsymbol\ell &= (3.674,3.913,4.140,4.225,4.314,4.426).\\[3pt]
\mathbf u &= (0.160,0.165,0.170,0.175,0.180,0.190),\\
 \mathbf m &= (2.850,2.893,2.935,2.982,3.035,3.136),\\
 \boldsymbol\ell &= (4.531,4.587,4.641,4.707,4.774,4.911).\\[3pt]
\mathbf u &= (0.200,0.210,0.215,0.220,0.223,0.225),\\
 \mathbf m &= (3.265,3.380,3.448,3.595,3.658,3.707),\\
 \boldsymbol\ell &= (5.098,5.311,5.414,5.718,5.863,5.984).
\end{align*}
\item For $2.60\le s\le2.65$,
\begin{align*}
\mathbf u &= (0.004,0.007,0.015,0.030,0.050,0.065,0.080),\\
 \mathbf m &= (1.247,1.318,1.461,1.665,1.888,2.042,2.210),\\
 \boldsymbol\ell &= (2.438,2.526,2.732,3.008,3.297,3.513,3.720).\\[3pt]
\mathbf u &= (0.100,0.120,0.130,0.140,0.150,0.160),\\
 \mathbf m &= (2.434,2.579,2.665,2.694,2.804,2.891),\\
 \boldsymbol\ell &= (4.088,4.316,4.316,4.336,4.493,4.577).\\[3pt]
\mathbf u &= (0.165,0.170,0.175,0.180,0.190,0.200),\\
 \mathbf m &= (2.936,2.983,3.036,3.065,3.172,3.306),\\
 \boldsymbol\ell &= (4.634,4.700,4.795,4.823,4.953,5.142).\\[3pt]
\mathbf u &= (0.205,0.215,0.225,0.230,0.235,0.240),\\
 \mathbf m &= (3.356,3.517,3.731,3.859,4.133,4.518),\\
 \boldsymbol\ell &= (5.227,5.502,5.976,6.260,6.861,7.674).
\end{align*}
\end{enumerate}
\end{numericallemma}

\begin{proof}
In the four cases we take, respectively,
\begin{align*}
 c_0&=(0.98268,0.96389,0.94413,0.92338),\\
 r_*&=(0.32,0.32,0.32,0.35).
\end{align*}
Comparing integer powers and using log concavity as in Section~\ref{af:sec4}, we
obtain
\[
 0<t_{s_0}-(2.38238,2.63212,2.94436,3.34588)<10^{-5},
 \qquad 2t_s/m_s>c_0.
\]
We apply \eqref{af:peak:cut} with $e_0=(13-5a_0)/6$. For the error in \eqref{af:peak:exponent} on $0<r\le r_*$, one can take
\[
 \epsilon(r)=
 \begin{cases}
 0.36((r-0.14)/2-d_-/7.15)_+,\\
 0.163((r-0.14)/2-d_-/7.90)_+,\\
 0.1825(\min\{0.045,(r-0.13)/2\}-d_-/8.84)_+,\\
 0.2125(\min\{0.050,(r-0.13)/2\}-d_-/10.04)_+ .
 \end{cases}
\]
Indeed $-\log u\ge r/3$, so \eqref{af:peak:tangent} gives
\[
 -\partial_sG\le t_su^{-1-a}\left(
 \min\left\{\frac{0.85a}{9},\frac{2a}{3}(r-0.14)\right\}
 -\frac{d_-}{3t_s}\right).
\]
The stated estimates follow by integration, using $2a/3<1/2$ and the bounds
\[
 s_0-s\le(0.12,0.05,0.05,0.05),\qquad
 t_su^{-1-a}<(3,3.26,3.65,4.25).
\]

In the estimate for the section area in Section~\ref{af:sec4} let
$\varepsilon=1-2h_0=(0,1/30,1/15,1/10)$.
On $x\le t=|v|\le y<1$ we have $(1-t)^{2h_0-1}\le(1-y)^{-\varepsilon}$. In the last two ranges, combining the first two
terms gives
\[
 \frac{H(t,W)^2}{2+t}\left(1-\left(\frac{r_t}{1-r_t}\right)^{h_0}\right)
 \ge\frac{H(x,W)^2}{2+y}\left(1-\left(\frac{r_x}{1-r_x}\right)^{h_0}\right)
\]
by monotonicity. Here $H(t,W)$ is the positive root of
$(1-t)H^3+3(1+t)H/W=2(2+t)$. For $\varepsilon=0$ the original estimate applies on the terminal cells.
Otherwise, on $x=1-1/N\le t<1$ we take $W(t)=4(1-t)^{-\varepsilon}$. Then
\[
 3.95<H(x,4)\le H(t,W(t))\le1.01W(t),\qquad
 r_t\le3(1-t)^2/4.
\]
The estimates for the root follow by substitution for $x\ge1599/1600$, by
monotonicity and by dropping the cubic term, respectively. Thus,
with $r=r_x<10^{-6}$, it suffices to prove
\begin{align*}
 \frac{H(x,4)^2}3
 &-\left(\frac{3}{4(1-r)}\right)^{h_0}
   \frac{4.04^2(1-x)^{2h_0-2\varepsilon}}{2+x}\\
 &-\frac{1}{4(1-r)^{h_0}}\left(\frac4{2+x}\right)^{1-h_0}
 \ge L(s_0,r).
\end{align*}
The left side exceeds
$3.95^2/3-0.032-0.34>4.8$ since $2h_0-2\varepsilon\ge0.7$.
Bounding the divided differences in $L$ by endpoint derivatives gives
\[
 L(s_0,r)\le\frac{2(1+t_{s_0})}{3(1-r)^{1/3}}
 +\frac{t_{s_0}h_0}{(1-r)^{1+h_0}}<4.6 .
\]
Since the slopes of the fields are positive here, the contribution
of the last two cells to the perimeter estimate of Section~\ref{rg:sec4} is at
most
\[
 \frac{3Z}{N^2}+\frac{4N^{\varepsilon-1}}{1-\varepsilon}
 \begin{cases}1&\text{for height},\\2&\text{for width}.\end{cases}
\]
In fact it suffices to integrate $A W+3Z(1-v^2)/4$, where $A(v)+A(-v)$ equals one or two,
respectively.

For the ordinary cells in \eqref{proj:minimum} take
$W<(49,49,100,144)$ and the respective lower bounds
$-9200,-9200,-9300,-9300$ on the second derivative. Indeed
\[
 F_{vv}\ge-\tfrac32|\xi^2-1|-\tfrac{30}4(6+12/\xi^2)>-9047.
\]
Here the middle expression is concave in $\xi^2$ on $[0.01,144]$.

For each pair of consecutive knots $d_-,d_+$, starting at zero, we apply the
cap estimate and the upper sum \eqref{proj:minimum} separately to the height and the
width. The two fields are independent. We minimize the larger of the two
excesses over $m_i,\ell_i$, respectively. We take $N=1600$ or $3200$ cells
per half interval, $1\le K\le45$, $10^{-6}\le H_0\le1/(2K)$,
$0\le Z\le30$ and affine pieces of length $1/8$ or $1/16$ for each $\eta_j$. The slope and trace
bounds are those of Section~\ref{af:sec4}, with initial value $-1$ at $-1$ for the
height and odd extension from zero for the width. One may take $1\le m_0\le2$,
$m_0^2+2/m_0\ge3(1+d_+)$, and use the least admissible
cell bound $W$ in the area test. One may restrict $H_0$ to rationals with
denominator at most $4500$. The remaining scalar parameters and the field
values at the knots may be taken to be multiples of $10^{-6}$. Off the
terminal cells, $W$ may be restricted to multiples of $10^{-22}$ between $1$ and
the respective upper bounds.
For fixed $K,H_0$ we use the convex variables $Z,Z\eta_j$ of Section~\ref{af:sec4} before
rounding.

We include preliminary height estimates in the same minimum. We
start with $C=0$. If the preceding sum is at most $R$, we may take $0\le C\le c_0(2R^2)^{-s_0/2}$ in
the next comparison. We allow up to four such estimates with $1\le R\le9$ and
include each excess over the proposed $R$ in the maximum.
At either endpoint of a cell we include any interior maximum in $\xi$ on
each branch, as in Section~\ref{af:sec4}. In the last two ranges the first two
intervals in $d$ both start at zero.
The maxima of the optimal excesses, including the trapezoidal
correction, are strictly below
\[
 -10^{-7}(3,10,20,20),
\]
respectively.

To estimate the enclosing radius in the first case, note that the
center of the smallest ball containing $\overline E$ lies in the convex hull of
its contact points, by separation. Taking this center as the origin,
we write
$0=\sum_{i=1}^4\lambda_i x_i$ with $\lambda_i\ge0$,
$\sum_i\lambda_i=1$ and $|x_i|$ equal to its radius $R_*$
by Carath\'eodory's theorem. Then
$2R_*^2=\sum_{i,j}\lambda_i\lambda_j|x_i-x_j|^2\le
D^2(1-\sum_i\lambda_i^2)\le3D^2/4$, as required.
\end{proof}

\begin{numericallemma}\label{su:third:euler}
Suppose $T\le8d$. For $2.50\le s\le2.55$ we have
\begin{align*}
\mathbf u &= (0.120,0.130,0.140,0.150,0.170,0.176),\\
 \mathbf m &= (2.376,2.456,2.538,2.744,2.799,2.845),\\
 \boldsymbol\ell &= (3.929,4.028,4.128,4.401,4.453,4.521).
\end{align*}
For $2.55\le s\le2.60$ we have
\begin{align*}
\mathbf u &= (0.120,0.130,0.140,0.150,0.170,0.176,0.187),\\
 \mathbf m &= (2.397,2.478,2.560,2.761,2.826,2.874,2.987),\\
 \boldsymbol\ell &= (3.949,4.049,4.150,4.426,4.480,4.557,4.721).
\end{align*}
\end{numericallemma}
\begin{proof}
To estimate the lateral perimeter of a cap, we use the height
coordinate of Section~\ref{af:sec4} and the normalized surface measure $d\tau=dS/(4\pi)$. Denote
the
direction of projection by $e$. At a regular cut $x\cdot e=y(v)$,
$5/8\le v<1$, put
\[
 A=E\cap\{x\cdot e>y(v)\},\quad r=r_v,\quad
 (P,F)=\int_{\partial E\cap\{x\cdot e>y(v)\}}
 (1,1-(\nu\cdot e)^2)\,d\tau .
\]
We seek an estimate of the form
\begin{equation}\label{su:third:eulerineq}
 F\le U+\beta P+\theta b/4.
\end{equation}
Here $\pi b$ is the area of the section. We may use any
$C\le c_0\gamma^{s_0/2}$ in the cut comparison, where
$\gamma^{-1}=R^2+3/5+8d_+$ for a previously proved $M<R$.
In fact $T\le8d$ implies
$V_0^{-1}\int_E|x-y|^2\,dy\le\gamma^{-1}$ for all $x\in E$.

Write $t=t_s$, $\delta=1+t-p-tq_s\ge0$ and $\kappa=4\pi t/D_s(B)$.
We test the first variation with $x\mapsto (x\cdot e-y(v))_+e$. Writing $L=|x-y|$, $\Delta=(x-y)\cdot e$ and $h=x\cdot e-y(v)$ on $A$, we
obtain
\begin{align}
 F&=\big[2p+(3+a)tq_s\big]r/3-t(I+J)/D_s(B),\label{su:third:variation}\\
 I&=\iint_{A\times A}\left(1-\frac{s\Delta^2}{2L^2}\right)L^{-s}\,dx\,dy,
 \qquad
 J=\iint_{A\times(E\setminus A)}
 \left(1-\frac{sh\Delta}{L^2}\right)L^{-s}\,dx\,dy .\notag
\end{align}
Indeed the multiplier for the functional $P(E)+\kappa D_s(E)$
is $2p+(3+a)tq_s=2+(3+a)t-(1+a)d-(3+a)\delta$, by dilation. The field has
tangential divergence $1-(\nu\cdot e)^2$ on $\partial E\cap\{x\cdot e>y(v)\}$.
Differentiating both the Jacobians and the kernel gives the two
terms above. One can first smooth the field and cut it off
outside a ball containing $\overline E$. By the uniform Lipschitz bound, the
difference quotient of the kernel is dominated by a constant times
$L^{-s}$, and the cut has zero surface measure.

\smallskip\noindent
\emph{An affine competitor.}
Let $S_z$ multiply the component in the direction $e$ by $z$ and the
component in $e^\perp$ by $z^{-1/2}$. For $z=17/10$ we have
\begin{equation}\label{su:third:spectral}
 I\ge z^{a/2}D_s(S_z A).
\end{equation}
To see this, write $X_0=(\xi\cdot e)^2/|\xi|^2$ and let $d\mu$ be a positive constant times
$|\widehat{\mathbf 1_A}(\xi)|^2|\xi|^{-a}\,d\xi$, normalized
to total mass $D_s(A)$. The Fourier formula for the Riesz
kernel follows, for instance, by integrating the Fourier
transform of a Gaussian against $u^{s/2-1}du$.
It gives
\[
 I=\int(1+aX_0)\,d\mu,\qquad
 z^{a/2}D_s(S_z A)
 =\int (1-(1-z^{-3})X_0)^{-a/2}\,d\mu .
\]
For the first identity, we apply the Fourier formula to the image of
$A$ under dilation by $1+\epsilon$ in the direction $e$ alone and differentiate at
zero. Both derivatives are dominated
by integrable functions. The second integrand is convex in
$X_0$, with endpoint values $1$ and $z^{3a/2}\le1+a$.
This last inequality holds up to $a=0.55$ by concavity of
$1+a-z^{3a/2}$ and the two endpoint tests at $0,0.55$.

For $0<\zeta\le1$ put
\[
 c=\tfrac12(\zeta+z^{-3}/\zeta),\qquad
 k=(1-z^{-3})/(2\zeta),\qquad q=z^{1/2}r^{1/3}.
\]
By the area formula and the tangent bound for the square root,
\[
 \frac{P(S_z A)}{4\pi}
 \le \sqrt z(cP+kF)+z^{-1}b/4 ,
\]
where $P(S_z A)$ denotes the full perimeter. Comparing with
$r^{-1/3}S_z A$ in the minimization problem and using
\eqref{su:third:spectral} yields
\begin{equation}\label{su:third:stretch}
 \frac{tI}{D_s(B)}
 \ge r q^a(1+t-\delta)
 -q^{1+a}(cP+kF+z^{-3/2}b/4).
\end{equation}

\smallskip\noindent
\emph{The interaction across a cut.}
Let $W(u)$ denote the preceding upper bound on $dy/du$ and put
\[
 \ell=r^{-1}\int_v^1 r_u W(u)\,du .
\]
By Fubini the mean of $h$ on $A$ is at most $\ell$. For fixed $x\in A$ we estimate
the negative part in $J$ by integrating over the whole opposite
half-space. With $u=\Delta/L$ and $\rho=L/h$ we obtain the upper bound $h^a C_-(s,a)$, where
\[
 C_-(s,a)=2\pi\int_{1/\sqrt{s}}^1\int_{1/u}^{su}
       (su/\rho-1)\rho^{a-1}\,d\rho\,du.
\]
Consequently its total contribution to $tJ/D_s(B)$ in absolute
value is at most $r\kappa C_-(s,a)\ell^a/3$.

For the positive part use
$(1-sh\Delta/L^2)_+=\int_0^1\mathbf 1_{L^2>sh\Delta/u}\,du$.
The excluded region in $y$ is contained in a ball of radius
$sh/(2u)$ cut by the plane $\Delta=h$. Its volume divided by
$V_0$ is $(s/u-1)^2(s/u+2)h^3/4\le (sh/u)^3/4$.
For any subset of $E$ of volume $v_0V_0$, Jensen's inequality gives a lower
bound for the integral of $L^{-s}$ over this subset, namely $V_0\gamma^{s/2}v_0^{1+s/2}$. By
Bernoulli's inequality,
\begin{align*}
 \int_0^1\left(1-\frac{(sh/u)^3}{4(1-r)}\right)_+^{1+s/2}\,du
 &\ge1-\int_0^\infty
      \min\left(1,\frac{(1+s/2)(sh/u)^3}{4(1-r)}\right)\,du\\
 &=1-\frac{3s}2\left(\frac{1+s/2}{4(1-r)}\right)^{1/3}h
 \ge1-3.4h ,
\end{align*}
since $r\le1/10$. Averaging over $A$ gives
\[
 \frac{tJ}{D_s(B)}\ge
 r\left(C(1-r)^{1+s_0/2}(1-3.4\ell)_+
      -\frac{\kappa C_-(s,a)\ell^a}{3}\right).
\]

Combining this with \eqref{su:third:variation} and \eqref{su:third:stretch} eliminates $\delta$ since $q<1$. Thus we can take
\begin{align*}
 B_0&=q^{1+a_0},\qquad
 \beta=\frac{B_0c}{1-B_0 k},\qquad
 \theta=\frac{B_0 z^{-3/2}}{1-B_0 k},\\
 U&=\frac{r}{1-B_0k}
 \bigg[\frac{2-(1+a)d_-+at+\kappa C_-(s,a)\ell^a}{3}
       -q^a+t(1-q^a)\\
 &\hspace{4cm}-C(1-r)^{1+s_0/2}(1-3.4\ell)_+\bigg]_+
\end{align*}
whenever $B_0k<1$. This proves \eqref{su:third:eulerineq}.
To bound $U$ uniformly, we divide the interval in $a$ into subintervals
of length $0.005$. Logarithmic differentiation shows that $at$ increases and
$t(1-q^a)$ decreases on each subinterval since $q<2^{-1/3}$. The function $C_-$ increases in
each argument for $\rho\ge1$ and is given by
\[
 \frac{C_-(s,a)}{2\pi}=
 \frac{s(1-s^{-(3-a)/2})}{(1-a)(3-a)}
 +\frac{1-s^{-(1-a)/2}}{a(1-a)}
 -\frac{s^a(1-s^{-(1+a)/2})}{a(1-a)(1+a)}.
\]
For the other factors the endpoint bounds suffice. To estimate $\ell$, we
integrate the polynomial $r_u$ exactly against each constant bound for
$W$. On a terminal cell of length $1/N$
with $W=4(1-u)^{-\varepsilon}$, the bound for this integral is
$3N^{\varepsilon-3}/(3-\varepsilon)$.

\smallskip\noindent
\emph{A weighted perimeter inequality.}
We assign nonnegative weights $\omega_i$ to selected positive knots $v_i$ in $[5/8,1)$
and reflect the knots and weights for the width estimate. For $v\ge0$
write
\[
 H=1-\sum_{v_i<v}\omega_i\beta_i,\qquad
 \mu=\sum_{v_i<v}\omega_i,\qquad
 \Theta=\sum_{v_i<v}\omega_i\theta_i .
\]
For the width we extend $H,\mu$ evenly and $\Theta$ oddly, whereas for the height
we set $H=1$, $\mu=\Theta=0$ on $v<0$. We require $H>0$. Since $\beta_i\ge\theta_i$ by the arithmetic
and geometric mean inequality, rounding both products
$\omega_i\beta_i,\omega_i\theta_i$ upwards in units of $10^{-6}$
preserves their order. We use the same rounded products throughout.
Since $b_i\ge0$, this decreases the left side of the following inequality
and increases the right side. Writing $n=\nu\cdot e$ and summing \eqref{su:third:eulerineq}, we obtain
\[
 \int_{\partial E}\big(H+\mu(1-n^2)\big)\,d\tau
 \le p+\sum_i \omega_i\left(U_i+\theta_i b_i/4\right),
\]
where the sum includes both sides in the width estimate.
Let $h_j$ be continuous piecewise affine fields, extended oddly for the
width. We put $\eta_j=h_j+\Theta$ and require $|\eta_j|\le H$ on each interval, including both
traces at the endpoints.
Define
\[
 D_{H,\mu}(y)=\inf_{-1<n<1}
       \frac{H+\mu(1-n^2)-yn}{\sqrt{1-n^2}}\qquad(|y|\le H).
\]
For $y=\eta_j$ the pointwise integrand on the left is at
least $yn+D_{H,\mu}(y)\sqrt{1-n^2}$.

Partition the area axis at $0=u_0<u_1<\cdots<u_K<u_{K+1}=\infty$.
On the branch $u_j\le b<u_{j+1}$ use
\[
 J_j=\sum_{l<j}(u_{l+1}-u_l)h_l'-u_jh_j'.
\]
Here $u_j=jH_0$ for $j\le K$ as in Section~\ref{rg:sec4}.
With $\xi=\sqrt{w}$ and $A(v)=1-r_v$ for height, $A(v)=1$
for width, the excess over one or two respectively is bounded by
\begin{align}
 &Z\left(d_++\sum_i \omega_i U_i\right)+\int_{-1}^1
 \mathcal F(v,\xi)\,dv,\notag\\
 &\mathcal F(v,\xi)=A(v)(\xi^2-1)+
 \frac Z4\left(3f-J_j-\frac{fh_j'}{\xi^2}
            -2\xi\sqrt f D_{H,\mu}(\eta_j)\right).
 \label{su:third:lagrangian}
\end{align}
The planar inequality on the sections gives the term $2\sqrt{fw}\,D_{H,\mu}(\eta_j)$
in the estimate for four times the weighted perimeter.
For the normal term, decompose the section area function into
the truncations $\widetilde b_j=\min(b,u_{j+1})-\min(b,u_j)$.
As in Section~\ref{rg:sec4}, we use the projected normal component $-Db$ and take as
our field the convex combination
of the $\eta_j$ with weights $D\widetilde b_j/Db$. On the absolutely
continuous part this is the field of the active branch,
with the same choice permitted where $b'=0$. The product
rule gives
\[
 -\sum_j\int h_j\,D\widetilde b_j-\int\Theta\,Db
 =\int_{-1}^1(J_j+bh_j')\,dv+\sum_i \omega_i\theta_i b_i,
\]
with zero extension of $b$ at the ends. The jumps of $\Theta$
thus cancel all the section terms on the right.
One may first choose regular cuts at continuity points of $b$. A
prescribed knot can then be approached from larger values of $|v|$. On
the intervening strips $H$ increases by at least
the absolute change of $\Theta$, so that $|\eta_j|\le H$
still holds. The original $\beta_i,\theta_i$ remain upper
bounds since the caps shrink. The bounds for $U_i$ vary continuously
with the cut by the integral formula for $\ell$. After cancellation,
dominated convergence gives
\eqref{su:third:lagrangian} at the prescribed locations.

\smallskip\noindent
\emph{Verification of the estimates.}
The square of $D=D_{H,\mu}$ is concave on $[-H,H]$.
For $0<y<H$ the unique minimizing $n$ is positive and solves
$(H-\mu)n+\mu n^3=y$. Then
\[
 D=(H+\mu+\mu n^2)\sqrt{1-n^2},\qquad
 (D^2)''=-2\frac{H+\mu+3\mu n^2}{H-\mu+3\mu n^2}<0.
\]
By evenness and monotonicity the concavity extends across zero.
It follows by concavity of the geometric mean that
$\sqrt f D(\eta_j)$ is concave on each affine interval.
The same cubic gives an exact formula on a closed interval,
\begin{equation}\label{su:weighted:dual}
 D(y)=\max_{\substack{0\le u\le1\\H-\mu u^2\ge|y|}}
 \left(2\mu u+\sqrt{(H-\mu u^2)^2-y^2}\right).
\end{equation}
Replacing $1-n^2$ by $2u\sqrt{1-n^2}-u^2$ in the numerator of the infimum gives the lower
bound for each $u$ by Cauchy's inequality. Equality holds at $u=\sqrt{1-n^2}$ for
the minimizing $n$, since then $y=n(H-\mu u^2)$. At $y=0$
take $u=1$ if $\mu\le H$ and $u=\sqrt{H/\mu}$ otherwise.
At $|y|=H$ take $u=0$ and pass to the limit in the infimum.
Thus a rational choice of $u$ supplies a lower bound without
solving the cubic.

The fields satisfy $-6\le h_j'\le128$, $Z\le15$,
$KH_0\le1/2$ and $\mu\le1.7$. As before, the slopes on
the last branch and both terminal intervals are at least
$0.048$. On each fixed branch one may increase $\xi<0.05$
to $0.05$, enlarging the upper bound accordingly.
To see this, note that $b\le1/2$ on the finite branches. Hence $\xi<0.05$ implies $f=b\xi^2<0.00125$
there, so $v$ lies in a terminal interval of the field. Thus
$h_j'\ge0.048$ in all cases. For $A(v)\ge1/2$ the derivative
of $\mathcal F$ in $\xi^2$ is at least
$1/2-ZD^2\xi^2/(16h_j')>0$. Here $D\le H+\mu\le2.7$ and
we have minimized with respect to $\sqrt f$. For $A(v)<1/2$ we use $h_j(-1)=-1$ and $D^2=1-h_j^2\le256 f$ to obtain
$h_j'\sqrt f\ge D\xi^3$. For $0.05\le\xi\le7$, concavity of
$\sqrt f D(\eta_j)$ gives a lower bound for the second $v$
derivative in the sense of distributions on each cell, namely
\[
 -1.5\,|\xi^2-1|+\frac Z4(-6+2h_j'/\xi^2)\ge-18200 .
\]
Thus we use the same endpoint maximization as in
Section~\ref{af:sec4}, with error $18200/(6N^2)$.
When a terminal cell requires a separate estimate, the preceding
argument applies since all slopes there are positive.

For each of the indicated intervals in $d$ and each choice of $A$ we
minimize the excess in \eqref{su:third:lagrangian}, then take the largest of the minima. In
each case the excess is the corrected upper sum minus the proposed
bound. We minimize over $0\le Z\le15$, the nonnegative weights at $5/8,5/8+1/g,\ldots,1-1/g$ with sum at
most $1.7$, and the values of the affine fields at knots of spacing $1/g$.
We impose the stated
slope and trace restrictions, with $H\ge10^{-6}$ on both sides of each jump,
initial value $-1$ at $-1$ for the height and odd extension from zero for
the width. We take $N=1600$, $g=32$, $K=48$, $H_0=0.0075$, $\zeta=0.95$ and the preceding unconditional
bounds on $M$.
The resulting maximum is below $-10^{-7}$. In
\eqref{su:weighted:dual} one may select $u$ independently at
each endpoint.
The intervals start at $0.10$ and follow the knots, with the
interval from $0.14$ to $0.15$ and all $d\le0.10$ covered by
Lemma~\ref{su:third:height}.
\end{proof}

\begin{numericallemma}\label{su:third:moments}
The excess moment satisfies
\[
 \frac Td<
 \begin{cases}
  15.51,& 2.55\le s\le2.60,\quad 0.10\le d\le0.187,\\
  11.36,& 2.60\le s\le2.65,\quad 0.10\le d\le0.15,\\
  19.62,& 2.60\le s\le2.65,\quad 0.15\le d\le0.20.
 \end{cases}
\]
\end{numericallemma}
\begin{proof}
There is an orthonormal basis $e_i$ with
\[
 \int_{\partial E}(\nu\cdot e_i)^2\,d\tau=p/3,\qquad 1\le i\le3.
\]
The average of this quadratic form over the sphere is $p/3$. By
continuity we may choose one direction attaining the average. On the
orthogonal circle the average is again $p/3$, which gives the second
direction. The trace gives the third.
Fix one basis direction $e$ and use $y(v),w(v),r_v$ as in
Section~\ref{af:sec4}. For $z\in[-1,1]$ set
\[
 K(z,v)=\min(r_z,r_v)-r_zr_v,\qquad
 B(z)=\int_{-1}^1 K(z,v)w(v)\,dv .
\]
If $X$ is uniform on $E$, the representation
\[
 X\cdot e-\mathbb E(X\cdot e)
 =\int_{-1}^1(\mathbf 1_{\{X\cdot e>y(v)\}}-r_v)w(v)\,dv
\]
shows that $B(z)=\mathbb E[(X\cdot e)\mathbf 1_{\{X\cdot e>y(z)\}}]$
and $\operatorname{Var}(X\cdot e)=\int_{-1}^1 B(z)w(z)\,dz$.
In particular, if $M<R$, then $B$ is $R$-Lipschitz in $r_z$ and $0\le B(z)\le Rr_{|z|}$.

We estimate $\int_{-1}^1 A(v)w(v)\,dv$ for two choices of the weight. Taking $A(v)=K(z,v)$ for fixed $z\ge0$
and obtaining the bounds at $-z$ by replacing $e$ by $-e$, we reduce the
estimate to upper bounds for $B(z)$ at finitely many nonnegative knots.
Between successive knots $x<y$, write
$t=(r_z-r_y)/(r_x-r_y)$ for $x\le z\le y$.
Subtracting the secant of the kernel gives
\[
 B(z)-tB(x)-(1-t)B(y)
 =t\int_x^z(r_x-r_v)w(v)\,dv
 +(1-t)\int_z^y(r_v-r_y)w(v)\,dv .
\]
The section bounds $W$ and integration of the polynomial factors give
upper bounds for both terms at the mesh points. From the last
prescribed knot to the tip we use $Rr_z$. On each nonterminal cell $[x,y]$ we
take the smaller endpoint bound plus $R(r_x-r_y)$, truncated above by $Rr_x$. Even
reflection and the choice $A(v)=Rr_{|v|}$ on the two terminal cells give the
second weight $A$, a majorant of $B$.
Thus the second estimate bounds the variance of $X\cdot e$.

For both estimates we take $\mu=0.45$ and $H=1-2\mu/3$. By our choice of basis,
\[
 \int_{\partial E}(H+\mu(1-(\nu\cdot e)^2))\,d\tau=p .
\]
Therefore the weighted perimeter argument of
Lemma~\ref{su:third:euler} applies with constant $H,\mu$,
without jumps. We now allow nonuniform area knots with $u_K\le1.2$.
With $\xi=\sqrt w$, $|h_j|\le H$, we obtain
\begin{align*}
 \int_{-1}^1 A w
 &\le Zd_++\int_{-1}^1\left[
  A\xi^2+\frac Z4\left(3f-J_j-\frac{fh_j'}{\xi^2}
   -2\xi\sqrt f D_{H,\mu}(h_j)\right)\right]dv .
\end{align*}
We apply Lemma~\ref{su:third:height} with $\varepsilon=1/15,1/10$ on the two exponent ranges, respectively.
For the variance estimate we retain $Zd$ in place of $Zd_+$. In both tests $A(v)\le Rr_{|v|}$
on the two terminal cells. Since the slopes there are positive, the
two cells together contribute at most
\[
 \frac{6R}{3-\varepsilon}N^{-3+\varepsilon}+3Z/N^2 .
\]

All other cells have $f\ge1/N$, with $1600\le N\le3200$.
Here $Z\le8$, $-6\le h_j'\le64$ and, as before, both terminal
intervals and the last branch have slopes at least $0.048$.
If $\xi<0.04$, either the last branch is active or $f=b\xi^2<1.2(0.04)^2$, in which case $v$ lies in
a terminal interval.
Thus $h_j'\sqrt f\ge0.048/\sqrt N>0.04^3(H+\mu)$.
We may therefore raise $\xi$ to $0.04$ in the formula for this branch, even
if this extends the branch beyond its original domain.
At fixed $\xi\le10$ the second derivative in $v$ is bounded
below by $-800$ on each cell. Indeed $A''\ge-1.5$ on the
first test, with all knots on cell boundaries. In the second
test the weight is constant on each open cell. Where $h_j'<0$,
we are outside terminal intervals of length at least $1/32$
and $\xi^2\ge(1-(31/32)^2)/1.2$ by the branch restriction.
By the concavity of $\sqrt f D_{H,\mu}(h_j)$, the lower bound in the case of a negative
slope is
\[
 -150-2\left(6+\frac{12\cdot1.2}{1-(31/32)^2}\right)>-800.
\]
The trapezoidal correction is therefore at most $800/(6N^2)$.
At a cell endpoint the same quartic test as in
Section~\ref{af:sec4} maximizes $A\xi^2+B-C/\xi^2-D\xi$.
If $C>0$ and the first positive root of
$(2A\xi-D)\xi^3+2C=0$ lies in $[l,r]$, the value there is
at most $Ar^2+B-C/r^2-Dl$. For $C\le0$ use convexity.

We take $N=1600$ with field spacing $1/16$, $K=58$ and distinct positive area knots
in $10^{-4}\mathbb Z\cap(0,1.2]$. The restrictions are $0\le Z\le8$ and the preceding bounds on the slopes
and heights. In the first test the fields take the value $-H$ at $-1$. In
the second they vanish at zero and are extended oddly. The knots for
the first test are
\[
 z=0,\ 1/8,\ 1/4,\ 3/8,\ 7/16,\ 1/2,\ 0.6,\ 0.7,\ 0.8,
\]
adding $0.9$ only for $[0.176,0.187]$. At each knot we minimize the corrected sum over
the fields, area knots and $Z$, taking the smaller of the resulting
bound and $Rr_z$. Since the secant estimate is nondecreasing in these
bounds, we may substitute them in that estimate and minimize the
second sum independently.

On each interval $x_{i-1}\le d\le x_i$ we fix $Z=Z_i$ in the second test. For $2.55\le s\le2.60$ we take
\begin{align*}
 (x_0,\ldots,x_5)&=(0.100,0.120,0.150,0.170,0.180,0.187),\\
 (I_i)_i&=(0.52880,0.70988,0.89653,1.03515,1.15201),\\
 10^6(Z_i)_i&=(1428210,1931831,2446444,2824814,3140500),
\end{align*}
extending the last interval to $[0.176,0.187]$ in both tests.
For $2.60\le s\le2.65$ use
\begin{align*}
 (x_0,\ldots,x_5)&=(0.100,0.120,0.150,0.170,0.190,0.200),\\
 (I_i)_i&=(0.52931,0.71225,0.90450,1.21470,1.48198),\\
 10^6(Z_i)_i&=(1429840,1935210,2461331,3318926,3996577).
\end{align*}
At $d=x_i$ the minima in the second test are below $I_i-4\cdot10^{-7}$ and $I_i-5\cdot10^{-7}$, respectively.
Summing over the basis and retaining the linear term, we obtain
\[
 \frac{T}{3d}<Z_i+\frac{I_i-1/5-Z_i x_i}{d}
 \le Z_i+\frac{I_i-1/5-Z_i x_i}{x_{i-1}} .
\]
Indeed $I_i-1/5-Z_i x_i>0.15$ in both lists. Substitution
gives the stated bounds.
\end{proof}

\begin{numericallemma}\label{su:third:sharper}
Under the hypotheses of Lemma~\ref{su:third:euler}, when
$2.55\le s\le2.60$ and $d\le0.187$, one has in fact
$M<2.929$, $D<4.654$.
For the same exponents and $d\le0.187$, under the weaker
assumption $T\le Jd$, the same convention with $J$ in place of $d$
gives the implications $J\le u_i\Rightarrow M<m_i,\ D<\ell_i$ for
\begin{align*}
\mathbf u &= (10.1,12.1,17),\\
 \mathbf m &= (2.960,2.966,2.971),\\
 \boldsymbol\ell &= (4.691,4.697,4.700).
\end{align*}
For $2.60\le s\le2.65$ any centered minimizer at the crossing with
$T\le 8d$ satisfies
\begin{align*}
\mathbf u &= (0.130,0.140,0.150,0.170,0.180,0.190,0.200),\\
 \mathbf m &= (2.498,2.573,2.657,2.831,2.916,3.002,3.113),\\
 \boldsymbol\ell &= (4.088,4.188,4.292,4.514,4.624,4.753,4.922).
\end{align*}
For this latter range of exponents, $T\le10d$ suffices for
$M<3.015$, $D<4.765$ if $d\le0.190$, and for $M<3.132$,
$D<4.967$ if $d\le0.200$.
Without a moment hypothesis, for $2.60\le s\le2.65$ one has
\[
 (M,D)<\begin{cases}
 (3.043,4.805)&d\le0.190,\\
 (3.153,4.972)&d\le0.200,
 \end{cases}
\]
componentwise.
\end{numericallemma}
\begin{proof}
For cuts near the middle of the projection we can improve the
comparison. If either piece $A$ has volume fraction $r\le0.35$, let $I_A$ denote
the mean squared distance of its points from its centroid. Write $A'=E\setminus A$.
Taking one point uniformly in each piece, independently, we obtain
by the variance decomposition
\begin{align*}
 \frac{1-r}{|A|\,|A'|}\iint_{A\times A'} |x-y|^2\,dx\,dy
 &=\frac{3/5+T-r^2I_A-(1-r)^2 I_{A'}}{r}\\
 &\le \frac{Jd_++(3/5)(1-r^{8/3}-(1-r)^{8/3})}{r}.
\end{align*}
Indeed $I_A\ge(3/5)r^{2/3}$ by comparison with a ball
and likewise for $A'$. The last expression decreases in $r$
by concavity of the numerator. In the area test we may therefore
use Jensen's inequality on the product of the two pieces
with $\gamma^{-1}$ equal to the smaller of the displayed
upper bound and $R^2+3/5+Jd_+$. Here we take the smallest cap fraction on the
cell. For the positive part in \eqref{su:third:variation} we retain the original pointwise
parameter.

For $2.60\le s\le2.65$ the only further change to the cap
estimates of Lemma~\ref{su:third:euler} is to use $3.5$ in place
of $3.4$ when bounding the positive part across the cut.
Indeed $(3s/2)((1+s/2)/(4(1-r)))^{1/3}\le3.5$ for
$s\le2.65$, $r\le0.1$. This amounts to reducing
the coefficient of $(1-3.4\ell)_+$ by the corresponding ratio
when that positive part is nonzero.

We apply the weighted perimeter argument of Lemma~\ref{su:third:euler} with $T\le Jd$ and the
nonuniform area knots and $J_j$ of Lemma~\ref{su:third:moments}, now allowing $u_K\le1.5$. We allow $\mu\le2.5$,
so $D_{H,\mu}\le3.5$, and raise
$\xi<0.04$ to $0.04$ on each branch. With these constants the same derivative test
gives a positive lower bound. In the trapezoidal estimate we can
take $-2400$ as a lower bound for the second derivative.
In fact a negative slope is possible only on a finite branch
outside terminal intervals of length at least $1/64$,
where $\xi^2\ge (1-(63/64)^2)/1.5$. We retain $\xi\le7$
outside the last cells. As in the proof of Lemma~\ref{su:third:euler}, we minimize the
two upper sums, now with $g=32$ or $64$,
$1\le K\le146$, distinct positive knots in
$10^{-4}\mathbb Z\cap(0,1.5]$ and total weight at most $2.5$.
The initial bounds are the unconditional ones of Lemma~\ref{su:third:height}. A previous
height bound applies on any interval it covers if the present moment
hypothesis implies the earlier one.

For $a_0=0.40$ we take $[0.176,0.187]$ for $J=8$ and $[0.17,0.187]$ for $J=10.1,12.1,17$. Below the respective left
endpoints the previous bounds apply. For $a_0=0.35$ we start at
$0.10$ and use consecutive knots for $J=8$. We split $[0.17,0.20]$ at $0.18,0.19$ for $J=10$. The
comparison for $J=10$ already suffices for $J=8$ on $[0.17,0.18]$.
The numerical upper sums after minimization, including the
correction $2400/(6N^2)$, lie more than $7\cdot10^{-7}$ below
the indicated targets.

For the unconditional bounds use Lemma~\ref{su:third:height}
up to $d=0.17$ and Lemma~\ref{su:third:moments} thereafter.
The same comparison with $J=20$, $g=32$, $K=100$ on
$[0.17,0.19]$ and $[0.19,0.20]$ gives upper sums more than
$5\cdot10^{-5}$ below the respective bounds.
\end{proof}

\subsection{Perimeter at the crossing}\label{su:sec3}
\begin{lemma}\label{su:thp:curvature}
Let $0<a=3-s\le0.65$. Suppose $E$ is a bounded $C^2$ minimizer
of $p+t_s q_s$ at volume $V_0$, with $p\le1.26$.
With $H$ the sum of the principal curvatures, positive on the
unit sphere, set
\[
 A(a)=2(1+a)(3+a)2^{-a},\qquad
 B(a)=(3+a)(1+a/3)(100/189)^a .
\]
Then at every boundary point
\[
 2.52-t_s[A(a)-B(a)]\le H\le 2+(3+a)t_s.
\]
In particular, at $a\ge0.25,0.30,0.35,0.40$, respectively,
$H$ lies in the corresponding interval
\[
 (-15.3,17.1),\quad(-13,14.9),\quad(-11.3,13.3),\quad(-10,12.1).
\]
\end{lemma}
\begin{proof}
Write $B_a=3\cdot2^a/[a(1+a)(3+a)]$.
The Euler equation, the ball comparison and rearrangement of the
potential give
\[
 2p+(3+a)t_s q_s-\frac{6t_s}{aB_a}
               \le H\le 2p+(3+a)t_s q_s\le 2+(3+a)t_s .
\]
In the first bound use $q_s\ge(1+a/3)(2/(3p))^a$,
obtained by integrating $(1-3pr/4)_+$ against $r^{a-1}dr$
and dividing by $B_a$.
The resulting expression decreases with $p\in[1,1.26]$, since
$a t_s>1.12$ and $B(a)>2.9$ give
\[
 2-\frac{a t_s}{p}(3+a)(1+a/3)(2/(3p))^a
 \le 2-\frac{1.12\cdot2.9}{1.26}<0.
\]
Evaluating at $p=1.26$ gives the assertion.

As a function of $a$ the lower bound is increasing and the upper bound
decreasing. Indeed
\[
 -\frac{d}{da}\log t_s=\frac{\log 2}{3(2^{a/3}-1)}>1.42 .
\]
By differentiation, $A(0)=6$, $A''<0$ and $0<A'<3.85$. The bounds $2.9<B<3.07$ follow from logarithmic
concavity and the tangent to $\log B$ at $0$. From
$(\log B)'=2/(3+a)-\log(1.89)$ we obtain $|B'|<0.28$.
Thus $1.42(A-B)>A'-B'$, giving the claimed monotonicity.
The bounds follow by substitution, with powers bracketed by
integer comparisons.
\end{proof}

\begin{numericallemma}\label{su:thp:perimeter}
Let $2.43\le s\le2.55$. Suppose that $E$ of volume $V_0$ minimizes
$p+t_s q_s$ and $p\le1.26$. Then
\[
 p<
 \begin{cases}
  1.159&2.43\le s\le2.45,\\
  1.166&2.45<s\le2.50,\\
  1.176&2.50<s\le2.55 .
 \end{cases}
\]
\end{numericallemma}

\begin{proof}
We iterate \eqref{joint:bracket}. Each improvement in the perimeter bound reduces the
enclosing radius and hence sharpens the screened comparison. Put
\[
 \mathcal Y_\kappa(E)=\frac{5}{6V_0^2}\iint_{E\times E}
      \frac{e^{-\kappa|x-y|}}{|x-y|}\,dx\,dy,\qquad
 \Phi(h)=C_2 h_++C_3 h_+^2 .
\]
We use the bounded connected $C^2$ representative and the estimate
\begin{equation}\label{su:thp:screen}
 \mathcal Y_\kappa(E)+(4\pi)^{-1}\int_{\partial E}\Phi(H)\,dS
                         \ge C_0-C_1p .
\end{equation}
We use $Y_2$ of \eqref{joint:flux} for tests $0,3$ and $Y_3$ for test $1$. Write $\mathbf C_j=10^9(C_0,C_1,C_2,C_3)$ for the
coefficients of test $j$. In the order $j=0,1,2,3,4$, we take
\begin{align*}
 (\kappa_j)_j&=(0.50,0.57,0.64,0.50,0.64),\\
 (\tau_j)_j&=(0.55,0.9234,1.024,0.55,0.885),\\
 \mathbf C_0=\mathbf C_3&=(1151231574,476800954,15117577,2393676),\\
 \mathbf C_1&=(1169114430,520742688,8838702,2971153),\\
 \mathbf C_2&=(1089425898,475172702,9679027,2469093),\\
 \mathbf C_4&=(1067558868,452161036,12459644,2181701).
\end{align*}

Tests $0,3$ require no diameter bound. For tests $1,2,4$ we
require $D=\operatorname{diam}E\le5.28,4.78,5.53$ respectively.
The enclosing ball estimate proved in
Lemma~\ref{su:third:height} gives $r_*\le\sqrt{3/8}\,D$.
Thus $r_*<3.24$ in test $1$ and $\tau r_*<3$ in tests $2,4$.
In the latter two tests we apply Lemma~\ref{mid:screenlemma} at $n=1$ with infinite delay.
In the notation of Section~\ref{joint:radial}, $b_0$ denotes the length of the interior
test. For $j=2,4$ put
$\mathbf z_j=(z_i/\kappa)_i$, $\mathbf c_j=10^5(c_i)_i$
and $\mathbf g_j=10^5(b_0,u,w,v)$. We choose
\begin{align*}
 \mathbf z_2&=(1.74,5.7,8),\qquad \mathbf c_2=(12753,2671,494),\\
 \mathbf z_4&=(1.796,5.7,8),\qquad \mathbf c_4=(13104,1420,1205),\\
 \mathbf g_2&=(52704,26361,19216,14087),\\
 \mathbf g_4&=(51173,26058,19051,13844).
\end{align*}
The interior parameters give $g'(b_0r)=u(1-r)^3+3wr(1-r)^2+3vr^2(1-r)$ on $[0,1]$. For each pair we have $z_i+z_l>\tau$ and
\[
 \tau(z_i+z_l-\tau)(z_i z_l+\kappa^2)
 \ge\kappa^2(z_i+z_l)^2.
\]
Polynomial integration as in that proof gives the remaining
inequalities $\kappa^2(f(0)+g(b_0))<1$, $L_0+m_0>D_0/\tau$ and $M_0-m_1>\tau m_2/4$, as well as the rounded coefficients.

For $2.45\le s\le2.50$, test $0$ excludes $1.206\le p\le1.26$. By Lemma~\ref{su:third:height} we then have $D<5.28$. Test $1$ excludes
$1.170\le p\le1.206$, so the same lemma gives $D<4.78$.
For $2.43\le s\le2.45$ the bounds $p<1.170$, $D<4.78$
already follow from Lemmas~\ref{joint:cross} and~\ref{su:third:height}.
Test $2$ excludes $1.159\le p\le1.170$ up to $s=2.45$ and
$1.166\le p\le1.170$ on $[2.45,2.50]$. In the variable $k=8192(s-2)$ we may extend the first comparison to $k=3687$.
Thus the perimeter range is fixed on each interpolation interval.

For $2.50\le s\le2.55$, test $3$ excludes $1.215\le p\le1.26$. Lemma~\ref{su:third:height} gives $D<5.53$, and test $4$ then excludes
$1.176\le p\le1.215$ throughout.

For the radial estimates we use the notation of Section~\ref{joint:radial}. In
particular $R=3.6$, $b=15/(8\pi)$,
\[
 W(r)=Ar^{a-1}-br e^{-\kappa r}+cr^2
                -\sum_i g_i r\sin(\kappa_i r)/\kappa_i,\qquad
 F(r)=\int_r^R W(y)\,dy .
\]
In test $0$ we use the three frequencies of $Y_2$ and set the last six
coefficients equal to zero. The other tests use the nine frequencies
of $Y_3$.
The angular comparison \eqref{joint:bracket} gives $0\le\max_h\mathcal B$.
With $a=1-k/8192$, we interpolate the coefficients linearly in $k$. For test $j$
the knot vector $K_j$ is given by
\begin{align*}
 K_0=K_1&=(3686,3769,3851,3933,4015,4096),\\
 K_2&=(3522,3605,3687,3769,3851,3933,4015,4096),\\
 K_3=K_4&=(4096,4178,4260,4342,4424,4506).
\end{align*}
The right endpoints in tests $2,4$ are the ceilings of $8192(s-2)$
at the upper exponents in the statement. In particular
$0.449<a<0.571$. Here $2.08<t_s<2.64$, $aB_a>0.79$ and
$q_s\ge(1+a/3)(2/(3p))^a>0.75$, so
\[
 -12<2p+(3+a)t_sq_s-6t_s/(aB_a)
                 \le H\le2+(3+a)t_s<12.
\]
Use the nineteen interior knots of Section~\ref{joint:radial}.
The outer endpoints are $-12$ and $11$ in tests $0,1,2$
and $-12$ and $12$ in tests $3,4$. In the first three tests
the upper bound is below $11$ since $t_s<2.39$.

The following extremum occurs also in the next two perimeter
estimates. At each exponent knot, $A,c$, the values $T(i/20)$ and the frequency
weights $g_i$ are common to all curvature intervals, whereas $\beta,\mu$ may vary
from one interval to another. We minimize the largest corrected
upper bound for \eqref{joint:bracket} over these choices. We evaluate the bounds at the
exponent nodes and curvature endpoints, including the endpoints and
any interior maximum of the quadratic in $p$ on its prescribed
interval. The additional multipliers enter at the knots specified
below. All the following sign conditions constrain the minimum. For
the free coefficients at the knots, multiples of $10^{-9}$ in $[-1,1]$ suffice. We
impose the bounds
\[
\begin{gathered}
 10^{-4}\le A\le1,\quad 10^{-4}\le c\le0.13,\quad g_i\ge0,\quad
 \sum_i g_i\le0.45,\quad |T'|\le0.3,\quad T(0)=T(R)=0,\\
 |\beta|\le0.4,\quad 0\le\mu\le0.3,\quad
 |\partial_a A|\le1,\quad |\partial_a\beta|\le1.2 .
\end{gathered}
\]
Writing $T=u_i+v_i r$ on $i/20<r<(i+1)/20$, we also have
$2\sum_{i=1}^{71}|u_i|[(20/i)^2-(20/(i+1))^2]\le4$.
The step in $k$ is $4$, with a shorter last step if necessary. Write $\Delta=4/8192$.
As in Section~\ref{joint:radial}, we check the signs of
\[
\begin{gathered}
 A+p_+(3+a)\beta/2,\qquad \beta R^{a-1}+\mu R^2,\\
 c-A(2-a)L^{a-3},\qquad
 A L^{a-1}+L\left(cL-be^{-\kappa L}-\sum_i g_i/\kappa_i\right)
\end{gathered}
\]
and of $W$ on $[R,L]$ at intervals of $1/500$, with $L=20$ in tests $0,3$. In tests $1,2,4$, only
the first two signs and the sign of $W$ on $[R,5.53]$ are needed, since this
interval covers all relevant distances above $R$. The margin at the
nodes is $10^{-4}$. The bounds on the absolute second derivatives with
respect to $a$ and $r$ remain $50$ and $184$, respectively. Indeed
\[
 |W''(r)|\le 0.86/R^2+1.28b+0.26+0.45(2+20.1L)<184
                         \quad(R\le r\le L).
\]
Thus $(50\Delta^2+184/500^2)/8<10^{-4}$. As in the cited proof
we may set $\delta=1+t_s-p-t_s q_s$ to zero in the upper estimate
and maximize the resulting quadratic in $p$ on the indicated interval.

Bounds on the absolute values of $B_a,Q=B_a/t_s,R^a/a$
and their first two derivatives are
\[
 (1.83,4.6,21.7),\qquad (0.70,0.37,0.60),\qquad
 (4,3.75,23.2).
\]
For $B_a$ and $R^a/a$ we use the logarithmic derivatives
\[
 \log 2-a^{-1}-(1+a)^{-1}-(3+a)^{-1},\qquad \log R-a^{-1}.
\]
Both are negative and increasing, with positive decreasing
derivatives. Thus the left endpoint gives all six bounds.
For $Q$ we use the integral in Section~\ref{joint:radial}. The first and second
logarithmic derivatives of the integrand, including the prefactor,
have absolute values less than $0.52$ and $0.57$, respectively.
For $X=B_a-Qd-R^a/a$ and $Y=(3+a)B_a+Q(2-h-(1+a)d)$ it follows
that
\[
 |X'|\le8.6,\quad |X''|\le45.5,\quad |Y'|\le24,\quad |Y''|\le96 .
\]
Differentiating $V_0(AX+p\beta Y/2)$ now gives
$|\partial_{aa}(\mathcal B-pJ)|<520$. With $\ell=|\log r|$, the two interpolation integrals satisfy
\[
 \int_0^R\sup_a r^a(\ell^2+2\ell)\,dr<12,\qquad
 \int_0^R\sup_a r^{a-1}(0.4\ell^2+2.4\ell)\,dr<25 .
\]
All the logarithmic integrals below admit a common evaluation. Since
the maximizing exponent changes at $1$, for $0<l\le b$, $R\ge1$ and $k=1,2$ integration by
parts gives
\begin{equation}\label{su:log:closed}
\begin{aligned}
 &\int_0^R\sup_{l\le v\le b}r^{v-1}|\log r|^k\,dr\\
 &\quad=\frac{k!}{l^{k+1}}+
 \begin{cases}
 [R^b(b\log R-1)+1]/b^2,&k=1,\\
 [R^b((b\log R-1)^2+1)-2]/b^3,&k=2 .
 \end{cases}
\end{aligned}
\end{equation}
For the two integrals we take $(l,b)=(1.449,1.571)$ and $(0.449,0.571)$, respectively. Only rational
powers and $\log R$ occur, which we bound as in Section~\ref{sec:compact}. The
interpolation error is at most
$1020\Delta^2/8$, since $520+2\pi\cdot1.26(12+2\cdot25)<1020$.

A single integration rule suffices for this and the next three
comparisons. The angular integral is given by \eqref{rad:primitive}.
For a rational upper bound one may instead apply
\eqref{rad:chord} at step $1/2048$ before radial quadrature.
Let $C_v$ bound the radial integral of the absolute value of the second
angular derivative before taking the positive part. Let $C_r$ bound the
integral of the absolute value of the second radial derivative,
uniformly in $v$ and accounting for the change of variable near zero.
With radial step $1/N$, the one-sided trapezoidal estimate on the open
pieces gives a total correction for $J$ of at most
\begin{equation}\label{su:angular:cost}
 4\pi\left(\frac{C_r}{8N^2}+\frac{C_v}{12\cdot2048^2}\right).
\end{equation}
For exact angular integration the second term vanishes.
Here $C_v=2.4R$ by $|T'|,|T/r|\le0.3$. We take $N=2000$ and put $r=r_0x^5$ on the first piece, with $r_0=1/20$. On the
remaining open pieces the integral of the absolute value of the
second radial derivative before truncation is at most
\[
 r_0^{-0.551}+bR+cR^2+0.45(R/5+R^2/2)+4+2\mu R+
                          0.4\cdot0.551r_0^{-1.551}<42 .
\]
On the first piece $|F|<11$, $r|W|<0.27$ and $r^2|W'|<0.16$.
Since $5a>2$, the transformed term in $x^{5a-1}$ has integrable
second derivative. Its contribution including the Jacobian is below
\[
 \begin{aligned}
 &5r_0(44+20\cdot0.27+(25/3)\cdot0.16+9\cdot12\cdot0.3r_0)\\
 &\qquad +5r_0(8\cdot0.3+14\cdot0.3r_0^2)+2r_0^a(5a-1)<15 .
 \end{aligned}
\]
Thus $C_r=57$ gives a correction below $0.000025$ in
\eqref{su:angular:cost}.
With both errors included, the largest of the five upper bounds for
$\mathcal B$ is below $-2.23\cdot10^{-5}$, proving all five exclusions.
\end{proof}

To retain the negative contribution from points where $H<0$, we refine
the enclosure estimate. On the free boundary the integrand takes its
value at $-\tau$. Subtracting this value before transferring the integrand
to the obstacle gives a convex function on the whole curvature
range.

\begin{lemma}\label{su:thp:fluxsign}
Let $E$ be a bounded connected $C^2$ domain of volume $V_0$.
In the screened comparison of Lemma~\ref{mid:screenlemma}
use the notation of Section~\ref{joint:radial}, writing
$L_0,M_0,T_0$ for the exterior coefficients and $D_0$ for
the constant interior cost. Put
\[
 L=L_0+m_0,\qquad K(h)=(M_0-m_1)h+\tfrac14 m_2h^2,\qquad
 b_*=K(-\tau).
\]
Assume the hypotheses for the exterior and interior tests there,
and suppose
\[
 M_0-m_1\ge \tau m_2/2,\qquad L+b_*\ge D_0/\tau.
\]
Then \eqref{su:thp:screen} holds with the exact coefficients of that
construction and
\[
 \Phi(h)=\tfrac{15}{2}K(\max\{h,-\tau\}).
\]
This function is convex.
\end{lemma}
\begin{proof}
We apply Lemma~\ref{mid:screenlemma} at $n=1$. Write $\Omega=\Omega_0$ for the initial enclosure and $H_0$ for
its mean curvature. The first variation gives $H_0\ge-\tau$ almost everywhere,
as in the proof of Lemma~\ref{scr:hull}.
The interior weight $w\ge0$ allows the replacement of
$(1-ht/2)_+^2$ by $(1-ht/2)^2$ in the upper bound for the
cost. Thus $\psi(h)\le L+K(h)$, with equality at $h=-\tau$.
Take $B_*=L+b_*$, admissible by the second hypothesis.
The first hypothesis gives $K'(-\tau)\ge0$, so $K$ is nondecreasing
on $[-\tau,\infty)$ and the composition $K(\max\{h,-\tau\})$
is convex. It follows that
\[
 \Psi(h)\le L+K(\max\{h,-\tau\}).
\]
Substitution in \eqref{mid:screen} and multiplication by $5/(4\pi)$ give \eqref{su:thp:screen} with $C_0=\tfrac52[2(f(0)+G)-D_0-T_0]$ and $C_1=15L/2$.
Before replacing the enclosure $\Omega$ by $E$, the unused cost in
unnormalized units is at least
\begin{equation}\label{su:thp:unused}
 (L+b_*)[P(E)-P(\Omega)]-D_0(|\Omega|-V_0).
\end{equation}
Indeed $K(H_0)-b_*$ vanishes on the free boundary,
equals $K(H)-b_*$ almost everywhere on the contact set
and is nonnegative there. The difference in \eqref{su:thp:unused}
is nonnegative since $P(E)-P(\Omega)\ge\tau(|\Omega|-V_0)$.
\end{proof}

\begin{numericallemma}\label{su:thp:signed}
Let $2.55\le s\le 2.60$. Under the other hypotheses of
Lemma~\ref{su:thp:perimeter} we have $p<1.187$.
\end{numericallemma}
\begin{proof}
We apply Lemma~\ref{su:thp:fluxsign} three times. Only the first test allows bounded
components of the complement of the enclosure. Thus in test $0$ alone
we replace the exterior denominator $(z_i+z_l)^2$ by $(z_i+z_l)^2-2\tau^2/9$.
In the notation of Lemma~\ref{su:thp:perimeter}, for $j=0,1,2$
take $(\kappa_j)_j=(0.63,0.64,0.64)$ and
$(\tau_j)_j=(0.693,0.810,0.950)$. The exterior parameters are
\begin{align*}
 \mathbf z_0&=(1.971,8,12),&\mathbf c_0&=(13149,1749,53),\\
 \mathbf z_1&=(1.859,5.7,8),&\mathbf c_1&=(13428,24,2032),\\
 \mathbf z_2&=(1.762,5.7,8),&\mathbf c_2&=(12628,2003,905).
\end{align*}
For the interior polynomials use
\begin{align*}
 \mathbf g_0&=(44071,25237,19482,13478),\\
 \mathbf g_1&=(49166,25857,19346,14063),\\
 \mathbf g_2&=(50026,25958,19386,14228).
\end{align*}
In tests $1,2$ we require $D\le6$ and $D\le5.10$, respectively. Then $\tau\sqrt{3/8}\,D<3$, as required for
the unmodified denominator. The coefficients in \eqref{su:thp:screen} with
$h_*=\max\{h,-\tau\}$ and $\Phi(h)=C_2 h_*+C_3 h_*^2$ are
\begin{align*}
 \mathbf C_0&=(987451891,374598675,20926270,1264774),\\
 \mathbf C_1&=(1046393193,432032476,14264249,1921587),\\
 \mathbf C_2&=(1055740683,442658711,12433190,2064410).
\end{align*}

We round as before and add a further $10^{-9}$ to $C_1$,
covering the error in $C_2h_*$ when $-1\le h_*<0$.

Test $0$ excludes $1.225\le p\le1.26$. It follows from Lemma~\ref{su:third:height} that $D<6$. By test $1$ we can
also exclude $1.190\le p\le1.225$ and thus obtain $D<5.10$ from the same lemma. Test $2$ now
excludes $1.187\le p\le1.190$ on the whole exponent interval.
The angular comparison and the nine frequencies are
the same as for test $2$ of Lemma~\ref{su:thp:perimeter}.
For each test use knots
\[
 k=4505,4588,4670,4752,4834,4916,\qquad a=1-k/8192 .
\]
The endpoints of the curvature intervals, in hundredths, are
\[
\begin{gathered}
 -1300,-700,-400,-300,-230,-170,-120,-70,-20,40,90,135,\\
 165,182,196,210,223,236,249,262,275,290,305,322,342,\\
 370,400,440,500,600,750,1000,1500 .
\end{gathered}
\]
They cover the required range by Lemma~\ref{su:thp:curvature}.
Each of the two lists of curvature multipliers therefore has
length $32$.

For the error estimates we take $0.349\le a\le0.451$. We use the coefficient bounds of
Lemma~\ref{su:thp:perimeter} with the stronger conditions $A\le0.7$, $|\beta|,\mu\le0.2$. The sign tests remain
unchanged, with $L=20$ in test $0$ and the stated diameter bounds in the
other two tests. For $W''$, replacing $0.86/R^2$ in the preceding estimate by $1.08/R^2$
still gives $184$.

Bounds on $B_a,Q,R^a/a$ and their first two derivatives, obtained
as before, are
\[
 (2.43,7.8,46.5),\qquad (0.73,0.43,0.73),\qquad
 (4.5,7.1,48.1).
\]
Here the two logarithmic derivative bounds for the integrand
of $Q$ are $0.58$ and $0.64$. Using
$|2-h-(1+a)d|\le15$ gives
$|X'|\le15.1$, $|X''|\le95$, $|Y'|\le36.2$ and $|Y''|\le188$.
The second derivative of $\mathcal B-pJ$ is bounded by
$740$ in absolute value. The two interpolation integrals are less than $12$
and $33$, respectively, with $0.4\ell^2$ replaced in the second integral by $0.2\ell^2$.
Thus $740+2\pi\cdot1.26(12+2\cdot33)<1360$ gives the
allowance $1360\Delta^2/8$ with $\Delta=4/8192$.

We take a radial step of $1/2200$ and put $r=r_0 x^6$ on the first piece. On the
remaining pieces the integral of the absolute value of the second
radial derivative is bounded by
\[
 r_0^{-0.651}+bR+cR^2+0.45(R/5+R^2/2)
      +4+2\mu R+0.2\cdot0.651 r_0^{-1.651}<41 .
\]
On the first piece $|F|<11$, $r|W|<0.36$ and $r^2|W'|<0.24$.
Including the Jacobian, we obtain
\[
\begin{aligned}
 &6r_0(55+22.5\cdot0.36+9\cdot0.24+11\cdot15\cdot0.3r_0)\\
 &\qquad+6r_0(10\cdot0.3+17\cdot0.2r_0^2)
              +1.2r_0^a(6a-1)<22 .
\end{aligned}
\]
With $C_r=63$ and $C_v=2.4R$, \eqref{su:angular:cost} gives
a correction below $0.000023$. With both errors included, the largest upper
bound for $\mathcal B$ in the three tests is below $-1.56\cdot10^{-4}$.
\end{proof}

\subsection{Surface corrections and the moment of inertia}\label{su:sec4}

We refine the screened estimate in two ways. In counting the bounded
components of the complement, we can subtract the area of the outer
boundary first. In the variational formula for the screened energy,
we can also take as a source a surface measure whose sign may vary
along the boundary.

\begin{lemma}\label{su:thl:exterior}
Let $E$ be as in Lemma~\ref{su:thp:fluxsign}. Suppose also that
$0.35\le a\le0.40$, $p\le1.26$ and $E$ minimizes $p+t_s q_s$
at volume $V_0$. Use $\tau=1.07$,
$t_0=0.8$ and $\gamma=2\tau^2/9$. In each exterior pair put
\[
 Z=z_i+z_l,\quad
 \mu=\frac{z_i z_l+\kappa^2}{Z^2},\quad
 \rho=\frac{\gamma e^{-Zt_0}}{Z^2-\gamma},\quad
 \sigma_0=\frac{\gamma e^{-Z/\tau}}{Z^2-\gamma}.
\]
Assume $Z>\tau$ and $\tau(Z-\tau-\tau\sigma_0)\mu\ge\kappa^2$.
For $n=1$, \eqref{mid:exterior} holds with the coefficients
\[
 (L_0,M_0,T_0)=\sum_{i,l}c_i c_l\mu
 \left(Z(1+\rho),1+(1+Zt_0)\rho,\frac6Z-\rho\{3Z+6(1+Zt_0)\}\right).
\]
\end{lemma}
\begin{proof}
We apply Lemma~\ref{hp:refined} with $n=1$, delay $b_0=t_0$ and $m=13.3$. The curvature hypothesis in
\eqref{mid:time} follows from Lemma~\ref{su:thp:curvature}. Also $\tau t_0<1$,
$3p\le3.78$ and
\[
 \tau^2\big[3.78(1+13.3t_0)+3t_0^2\big]<54 .
\]
This verifies the remaining delay conditions, and the rate condition
holds by hypothesis. Substitution in \eqref{su:tf:outer} gives the stated value of $T_0$.
Changing the exterior coefficients affects neither the interior test
nor the transfer to the obstacle in Lemma~\ref{su:thp:fluxsign}.
\end{proof}

\begin{lemma}\label{su:thp:trace}
Let $\Sigma$ be a compact embedded $C^2$ surface without boundary,
let $\kappa>0$
and write
\[
 G_\kappa(z)=\frac{e^{-\kappa|z|}}{4\pi|z|},\qquad
 \Theta_\kappa(h)=|h|+\kappa-\sqrt{\kappa^2+2\kappa |h|}.
\]
Then $\Theta_\kappa$ is convex and
\[
 \sup_{x\in\Sigma}\int_\Sigma G_\kappa(x-y)\,dS_y
 \le A_\kappa:=\frac1{4\pi}\int_\Sigma\Theta_\kappa(H)\,dS .
\]
For any bounded measurable $\alpha$ on $\Sigma$ this gives
\[
 \iint_{\Sigma^2}G_\kappa(x-y)\alpha(x)\alpha(y)\,dS_xdS_y
 \le A_\kappa\int_\Sigma \alpha^2\,dS .
\]
\end{lemma}
\begin{proof}
Fix $x\in\Sigma$, set $r=|y-x|$, $\omega=(y-x)/r$,
$w=\omega\cdot\nu(y)$ and
$g(r)=(1-e^{-\kappa r})/(\kappa r)$. Taking the surface divergence of $g(r)\omega$, we see that the flux at $r=\varepsilon$
tends to zero since the field is bounded and the lengths of the
small sections are $O(\varepsilon)$. Thus, by $rg'+g=e^{-\kappa r}$ and the first variation,
\[
 \int_\Sigma\frac{e^{-\kappa r}}r\,dS
 =\int_\Sigma\left[Hg(r)w-
        (2g(r)-e^{-\kappa r})\frac{w^2}r\right]\,dS .
\]
We have $e^{-\kappa r}\le g(r)\le1/(1+\kappa r/2)$.
The second inequality follows from $2\tanh(u/2)\le u$ for $u\ge0$.
Taking $z=\Theta_\kappa(H)$ gives $|H|=z+\sqrt{2\kappa z}$.
Hence
\[
 H w-\frac{w^2}r\le z|w|+\frac12\kappa z r
                     \le z(1+\kappa r/2).
\]
This proves the first estimate. Differentiation gives the convexity
assertion, and the last estimate follows from $2\alpha(x)\alpha(y)\le\alpha(x)^2+\alpha(y)^2$.
\end{proof}

\begin{lemma}\label{su:thl:measure}
Assume the hypotheses of Lemma~\ref{su:thp:fluxsign}
with $\kappa>0$. We allow any exterior coefficients for
which \eqref{mid:exterior} holds and the unused difference
\eqref{su:thp:unused} is available. Suppose also that
\[
 \tau(L+b_*-G/25)\ge D_0+\|g'\|_\infty/25,\qquad G=\max g.
\]
Set $\Sigma=\partial E$, and let
$\langle\cdot\rangle$ denote integration on $\Sigma$ divided by $4\pi$.
If $A_\kappa\le A_*$ in Lemma~\ref{su:thp:trace}, then for any
measurable $|\alpha|\le0.02$ on $\Sigma$ we may increase the
right hand side of \eqref{su:thp:screen} by
\begin{equation}\label{su:thl:gain}
 \frac{15}{2}\left\langle
 2\alpha\big[(G_\kappa*\mathbf1_E)-f(0)\big]-A_*\alpha^2
 \right\rangle .
\end{equation}
\end{lemma}
\begin{proof}
Let $\Omega=\Omega_0$, $d_\Omega=\operatorname{dist}(\cdot,\Omega^c)$.
For almost every $r>0$, comparison of $\Omega$ with $E\cup\{d_\Omega>r\}\subset\Omega$ gives
\[
 \mathcal H^2(\Sigma\cap\{d_\Omega>r\})\le
 P(E)-P(\Omega)+P(\{d_\Omega>r\};\mathbb R^3\setminus\overline E).
\]
In fact the volume term has the required sign, and the intersection
of the level set with $\Sigma$ has zero area for almost every $r$.
Integrating against $g'(r)\ge0$ and applying the coarea formula, we obtain
\[
 \int_\Sigma g(d_\Omega)\,dS
 \le G[P(E)-P(\Omega)]+\|g'\|_\infty(|\Omega|-V_0).
\]
The test function $F=f(\xi)+g(d_\Omega)$ in the screened comparison satisfies $F|_\Sigma=f(0)+g(d_\Omega)$. We
replace $F$ by $F+G_\kappa*(\alpha\,dS)$ in the variational inequality with prefactor $5/(2V_0)$. The
added potential belongs to $H^1$
and solves $(-\Delta+\kappa^2)u=\alpha\,dS$ weakly by the trace
theorem and the fundamental solution. Its squared energy is
the double integral in Lemma~\ref{su:thp:trace}. Thus expansion gives
\eqref{su:thl:gain} up to an error of at most $2\int_\Sigma|\alpha|g(d_\Omega)\,dS$ before multiplication by the
prefactor. The unused difference in \eqref{su:thp:unused} bounds this error by the
hypothesis and the inequality $P(E)-P(\Omega)\ge\tau(|\Omega|-V_0)$.
\end{proof}

\begin{numericallemma}\label{su:thl:perimeter}
Let $2.60\le s\le2.65$. Under the other hypotheses of
Lemma~\ref{su:thp:perimeter}, we have $p<1.200$.
\end{numericallemma}
\begin{proof}
We index the screening parameters by $\kappa$. With $(z_i/\kappa)=(z,5.7,8)$ and the same
convention for the coefficient vectors, we take
\begin{align*}
 z(0.70)&=1.756,\qquad \mathbf c(0.70)=(12361,1525,779),\\
 z(0.74)&=1.776,\qquad \mathbf c(0.74)=(12444,642,1107),\\
 \mathbf g(0.70)&=(45152,25313,19486,13516),\\
 \mathbf g(0.74)&=(45153,25098,19290,13373).
\end{align*}
Use the interior polynomials of Lemma~\ref{su:thp:perimeter}.
For $h_*=\max\{h,-1.07\}$ and $\Phi(h)=C_2h_*+C_3h_*^2$,
Lemmas~\ref{su:thl:exterior} and~\ref{su:thp:fluxsign} give
\eqref{su:thp:screen} with
\begin{align*}
 \mathbf C(0.70)&=(975141826,382257674,18887915,1367090),\\
 \mathbf C(0.74)&=(947528748,374152697,16962107,1340124).
\end{align*}
All the conditions, including the coefficient hypothesis of Lemma~\ref{su:thl:measure},
follow by estimating the exponentials by alternating series after
dividing the argument by 16. In rounding $C_1$ we include two additional
units for negative $h_*$.

Test $0$ uses $(\kappa,R)=(0.70,3.6)$ and excludes
$1.215\le p\le1.26$ unconditionally by the angular comparison
of Lemma~\ref{su:thp:signed}. Lemma~\ref{su:third:height}
then gives $D<5.6$. For $1.200\le p\le1.215$ we set $R=5.6$ and distinguish two cases according to
the trace bound. In test $1$ we take $\kappa=0.74$ when $A_{0.74}\le2.65$, and in test $2$ we take $\kappa=0.70$
when $A_{0.70}\ge2.65$.
These alternatives cover all cases because
$\Theta_\kappa(h)$ decreases with $\kappa$. In tests $1$ and $2$ we take $F(r)=f_R+\int_r^R W(y)\,dy$. The constant $f_R$ and
the last value of the piecewise affine field $T$ are unrestricted
since $R>D$. Likewise $c,\mu$ may have either sign. The coefficient $A+p\beta(3+a)/2$ remains
positive, so we may again set the energy gap equal to zero in the
upper estimate.

In test 1 we apply \eqref{su:thl:gain} with $A_*=2.65$ and take $\alpha$ constant on each curvature
interval. In the integral $J$ we add
\[
 -2b\alpha r e^{-\kappa r}
\]
inside the positive part, since $15/(4\pi)=2b$ and
$(G_\kappa*\mathbf1_E)(x)=\mathcal J(r e^{-\kappa r}\chi)/(4\pi)$.
Here $\mathcal J$ integrates in $dr\,d\omega$ on $[0,R]\times\mathbb S^2$
and $\chi=\mathbf1_E(x-r\omega)$.
The corresponding term added to $\mathcal B$ is $p(2.12895\alpha+19.875\alpha^2)$, where $f(0)=0.14193$. In test 2 we take a
nonnegative multiplier $\eta$ and add $\eta(p\,\Theta_\kappa(h)-2.65)$ to $\mathcal B$. The integral of this term
is nonnegative by the condition in that test. These changes preserve
convexity in $h$ on each interval and leave the score quadratic in $p$.

All three tests use the curvature intervals and frequencies of
Lemma~\ref{su:thp:signed}. At the knots
\[
 k=4915,4997,5079,5161,5243,5325,\qquad a=1-k/8192,
\]
the free variables are
\[
 A,c,\quad (T(i/20))_{i=0}^{20R},\quad
 (\beta_i)_{i=1}^{32},\quad(\mu_i)_{i=1}^{32},\quad (g_i)_{i=1}^9 .
\]
In tests 1 and 2 the additional variables are $f_R,(\alpha_i)_{i=1}^{32},\eta$, with the unused
multipliers set equal to zero. We impose $|\alpha_i|\le0.02$ and interpolate linearly
in $k$.

We impose the bounds on $A,\beta,\mu,T'$ from Lemma~\ref{su:thp:signed}, taking the absolute value of
$\mu$ and retaining the bound $4$ on the weighted sum of the intercepts of
$T$. We also require $|c|\le0.02$, $|f_R|\le0.5$, $\sum g_i\le0.5$, $|\partial_a A|\le7$ and $|\partial_a\beta|\le3$.
In test 0 the stronger bounds $\sum g_i\le0.45$ and
$|\partial_a A|\le1$ apply and the four sign tests are unchanged,
with $1.4b$ replacing $1.28b$ in the bound for $W''$.
In the last two tests only the sign of the coefficient of the energy
gap needs to be checked between nodes. Its second derivative has
absolute value at most $3p$, so the same margin $10^{-4}$ suffices.

We take steps of length $\Delta=4/8192$, with a possibly shorter last step.
For $0.349\le a\le0.401$ we retain the bounds on $B_a,Q$ and
their derivatives in Lemma~\ref{su:thp:signed}. The corresponding
triple for $R^a/a$ can be taken as $(5.3,7.1,52)$.
Thus $|X'|<15.1$, $|X''|<100$, $|Y'|<36.2$, $|Y''|<188$.
Apart from $pJ$, the term in $\alpha^2$ is convex and the other nonlinear terms
contribute at most
\[
 V_0[0.7\cdot100+14\cdot15.1+
              0.63(0.2\cdot188+6\cdot36.2)]<1900
\]
in units of $\Delta^2/8$. In $J$, writing $l=|\log r|$, we use
\[
 \int_0^R\sup_a r^a(l^2+14l)\,dr<140,\qquad
 \int_0^R\sup_a r^{a-1}(0.2l^2+6l)\,dr<74 .
\]
Indeed \eqref{su:log:closed} at $R=5.6$ with exponent pairs
$(1.349,1.401)$ and $(0.349,0.401)$ gives upper bounds
$139.77$ and $73.55$. Since $1900+2\pi\cdot1.26(140+2\cdot74)<4200$,
we add $4200\Delta^2/8$.

We use the quadrature formula of Lemma~\ref{su:thp:signed} with radial step $1/1800$. Above $r_0=1/20$
the integral of the absolute value of the second radial derivative
is bounded by
\[
\begin{aligned}
 &r_0^{-0.651}+bR+0.02R^2+0.5(R/5+R^2/2)\\
 &\qquad+4+0.4R+0.2\cdot0.651r_0^{-1.651}
                  +0.08b\kappa R<45 .
\end{aligned}
\]
On the first piece we still have $|F|<11$, $r|W|<0.36$ and $r^2|W'|<0.24$. The new term
contributes less than $0.1$ to the bound on this piece, as one sees by
differentiating $12b\alpha r_0^2 x^{11}\exp(-\kappa r_0 x^6)$ twice.
Now $C_r=68$, $C_v=2.4R$ in \eqref{su:angular:cost} give
a correction below $0.000037$.
With these errors included, the maximum of the score over the three
tests is below $-1.14\cdot10^{-4}$. This proves the perimeter bound.
\end{proof}

For a lower bound on the moment of inertia we use the second moment
in the normal direction. The covariance matrix controls the dependence of
this moment on the normal.

\begin{numericallemma}\label{su:thj:inertia}
Suppose $0.40\le a\le0.50$ and $E$ of volume $V_0$ minimizes
$p+t_s q_s$ with $p\le1.26$ and $p+t_s q_s=1+t_s$. With the centroid at
the origin put $d=p-1$, $I=V_0^{-1}\int_E|x|^2\,dx$ and $T=I-3/5$.
If $d\ge0.12$, then
\[
 \frac{T}{d}>
 \begin{cases}
 J_1(d)+10(a-0.40),&0.40\le a\le0.45,\\
 J_0(d)+5(a-0.45),&0.45\le a\le0.50.
 \end{cases}
\]
Both inequalities hold at $a=0.45$.
On the knots $\mathbf d=(0.12,0.14,0.16,0.187)$ prescribe
\begin{align*}
 J_1(\mathbf d)&=(2.55,3.10,3.45,3.65),\\
 J_0(\mathbf d)&=(3.55,4.10,4.35,4.50)
\end{align*}
componentwise and interpolate linearly between consecutive knots.
\end{numericallemma}
\begin{proof}
By Lemmas~\ref{su:thp:perimeter} and~\ref{su:thp:signed}, $d<0.187$.
We use the representative of Lemma~\ref{rd:pre:reg}. By
Lemmas~\ref{su:third:height} and~\ref{su:thp:curvature}
we may use
\[
 \operatorname{diam}E<5=:R,\quad
 |x|\le3.14,\quad -10.2\le H(x)\le12.2\qquad(x\in\partial E).
\]
If either lower bound in the statement fails, then $T/d\le4.75$ and $I\le3/5+0.187\cdot4.75<1.5$. The
covariance matrix $C=V_0^{-1}\int_E x\otimes x\,dx$ is positive definite. Applying the
volume-preserving transformation $(\det C)^{1/6} C^{-1/2}$ and using the minimality of the
inertia of the unit ball, we obtain $3(\det C)^{1/3}\ge3/5$. Thus the sum of the two
smaller eigenvalues is at least
$2\sqrt{(1/5)^3/I}>0.13$.

At a boundary point write $h=H(x)$, $Y=x\cdot\nu(x)$, $S=|x|^2$.
For $\omega\in\mathbb S^2$ write $v=\nu(x)\cdot\omega$ and
$\chi=\mathbf1_E(x-r\omega)$. Let $\mathcal J$ denote integration in
$dr\,d\omega$ on $[0,R]\times\mathbb S^2$ and $\langle\cdot\rangle$
boundary integration divided by $4\pi$. The preceding eigenvalue
estimate gives the pointwise inequality
\[
 \mathcal J(v^2 r^4\chi)=V_0(Y^2+\nu^t C\nu)\le V_0(Y^2+I-0.13).
\]
Equation \eqref{late:euler}, the moment identities and the divergence
theorems give
\[
\begin{aligned}
 \mathcal J(r^{a-1}\chi)&=V_0 Z/2,&
 Z&=(3+a)B_a+Q(2-h-(1+a)d),\\
 \mathcal J(r^2\chi)&=V_0,&
 \mathcal J(vr^3\chi)&=V_0Y,\qquad
 \mathcal J(r^4\chi)=V_0(S+I),\\
 \langle Y\rangle&=1,&
 \langle hY\rangle&=2p,\qquad\langle YS\rangle=5I/3,\\
 \langle4S-2Y^2-hYS\rangle&=0.
\end{aligned}
\]
Here $B_a=3\cdot2^a/[a(1+a)(3+a)]$ and $Q=B_a/t_s$.

We denote the nine frequencies $(5.15,6.15,6.65,9.9,11.1,11.7,15.1,16.3,20.1)$ by $\kappa_i$. For $g_i\ge0$ define
\[
\begin{aligned}
 F(r)&=f-\frac{r^a-1}{a}
     +\sum_i g_i\frac{\sin(\kappa_i r)-\kappa_i r\cos(\kappa_i r)}
                          {\kappa_i^3},\\
 G_h&=(F+hU)v+(1-3v^2)U/r-(1-v^2)U',\\
 P_L&=2YL-v\left(rL+3\int_0^r L(y)\,dy\right).
\end{aligned}
\]
We take $U(0)=0$ and choose $U$ continuous and affine between successive
multiples of $1/10$. In the exchange field we take
$L=\sum_i \ell_i r^{b_i}+\sum_i e_i(r-\rho_i)_+$, where
\[
\begin{aligned}
 (4b_i)&=(-1,0,2,4,6,10,12,14,16,18),\\
 (20\rho_i)&=(6,12,18,23,26,29,32,35,38,41,44,48,52,57,62,67,72,77,82).
\end{aligned}
\]
Combining the flux calculation in the proof of Lemma~\ref{cl:arc:angular}, restricted
to the power and frequency terms, with the exchange identity of
Lemma~\ref{cl:ex:knot}, we obtain
\[
 \big\langle\mathcal J((G_h+P_L)\chi)\big\rangle
 \ge V_0\,[ f+1/a-B_a+Qd ] .
\]
Indeed $\langle \mathcal J((G_h-vF+P_L)\chi)\rangle=0$,
and the divergence of $z F(|z|)/|z|^3$ contributes nonnegative
frequency integrals by Fourier positivity.

Set $E_1=-uY+w(4-hY)$ with $10^{-9}\le u\le0.024$,
$10^{-9}\le-w\le0.0052$. Use real multipliers
$\beta,\mu,\eta$ and a nonnegative multiplier $\lambda$, all
depending on $a,h,Y$. Define
\[
\begin{aligned}
 J=2\pi\int_0^R\int_{-1}^1
 \big(G_h+P_L+E_1r^4/V_0-\beta r^{a-1}
            -\mu r^2-\eta v r^3-\lambda v^2r^4\big)_+\,dv\,dr .
\end{aligned}
\]
Then $0\le\max_{h,Y}\mathcal B$, where
\begin{equation}\label{su:thj:score}
\begin{aligned}
 \mathcal B={}&V_0[B_a-1/a-Qd-f]+m+2pk+5uI/3\\
 &+p\big[J+V_0\{\beta Z/2+\mu+\eta Y+\lambda(Y^2+I-0.13)\}\\
 &\hspace{37mm} -Y(m+kh)-2wY^2-E_1 I\big].
\end{aligned}
\end{equation}
Indeed one may add to the flux inequality the vanishing expression
\[
 m+2pk+5uI/3+\langle -Y(m+kh)-2wY^2+E_1 S\rangle
\]
and substitute $S=\mathcal J(r^4\chi)/V_0-I$. The four remaining moment conditions give the
stated multipliers, and maximization over $0\le\chi\le1$ gives $J$. Finally $\langle1\rangle=p$.
With $m=m_0+u(I-1.3)$ and $k=k_0+w(I-1.3)$ the coefficient of
$I$ in \eqref{su:thj:score} is
\[
 K=8u/3-2pw+pV_0\lambda>0.
\]
Consequently we may assume equality in the bound under consideration
and use $I=3/5+T$ throughout.

For $J_1$ we take $a=n/8192$ with $n=3276,3481,3687$, and for $J_0$ we take $n=3686,3891,4096$. In \eqref{su:thj:score} the common
coefficients are
\[
 (g_i)_{1\le i\le9},\quad f,\quad u,w,\quad
 (U(i/10))_{1\le i\le50},\quad (\ell_i),\quad(e_i).
\]
We choose the values of $m_0,k_0$ on the product of the three exponent knots
and the four knots of $\mathbf d$. We allow $(\beta,\mu,\eta,\lambda)$, with $\lambda\ge0$, to vary on the product
of the exponent knots and a rectangular grid in $[-10.2,12.2]\times[-3.14,3.14]$ for $(h,Y)$. We take at
most $62$ and $39$ nodes, respectively, including the endpoints, with
spacing at least $10^{-3}$. One may take the nodes and the free coefficient
values in $10^{-9}\mathbb Z$. After interpolating separately in each variable, we
minimize the largest upper bound for \eqref{su:thj:score} over this domain and the
prescribed $(a,d)$ intervals, subject to the coefficient bounds below. It
suffices to evaluate the maximum at the nodes and include the
following interpolation errors.

For fixed $a,h,Y$ the second derivative in $d$ on each piece of
\eqref{su:thj:score} is bounded by $120$ in absolute value.
Under the restrictions $|m_0'|\le0.3$, $|k_0'|\le0.2$, $|\beta|\le1.3$ and $0\le\lambda\le0.13$, we have $0<K<0.73$, $0<K'<0.56$, $|I'|<10$, $|I''|\le55$.
Apart from $KI$ only terms from $p\beta Z$, $pm_0$ and $pk_0$
contribute. With step $0.002$ and a shorter last interval we allow an
error of $0.00006$.

On each knot interval we take steps of length $\delta=24/8192$ in $a$ and include the
right endpoint. For fixed $h,Y$ the error is bounded by
\[
 \big(40+800\max|\beta|+420|\partial_a\beta|+
        20|\partial_a\lambda|\big)\delta^2/8
\]
on each knot interval. To prove this bound, it suffices to consider
$0.399\le a\le0.5$. We have $Q<0.85$, $|Q'|<0.5$, $|Q''|<0.8$ by differentiating
\[
 Q=\frac{3\int_{(2/3)\log 2}^{\log 2}\exp(at)\,dt}
 {(2^{1/3}-1)(1+a)(3+a)}.
\]
With $X=B_a-1/a$ we have $|X|<0.86$, $|X'|<0.61$, $|X''|<0.71$,
by integrating $r^{a-1}(1-3r/4+r^3/16-\mathbf1_{(0,1)}(r))$
on $(0,2)$ and bounding the bracket by $3r/4$ below one and
$5/16$ above one. Thus $|Z'|<30$ and $|Z''|<110$.
The second derivative of $\mathcal B-pJ$ involves only
$V_0(X-Qd)$, $pV_0\beta Z/2$ and $KI$, the latter contributing
at most $2pV_0|\partial_a\lambda|\cdot1.87$.

By \eqref{su:log:closed} for $(l,b)=(0.399,0.5)$ and $R=5$,
the first two absolute logarithmic moments are below $9,35$.
For the second moment with the extra weight $r$ below one
and $5-r$ above one the same formula gives
\[
 \frac2{1.399^3}+\int_1^5(5-r)r^{-1/2}\log^2r\,dr<4.3.
\]
Reversing the order of integration, we thus bound the integral of
the second derivative of $(r^a-1)/a$. Interpolation before taking the positive
part shows that $pJ$ contributes at most $2\pi p(4.3+70\max|\beta|+36|\partial_a\beta|)$ in units of $\delta^2/8$. Adding the
preceding bounds gives the stated error estimate.

On each cell the preceding error bounds are majorized by their
bilinear interpolants. At a node in $a,d$, $J$ is separately convex in $h,Y$.
On each edge of constant $Y$ we first interpolate the endpoint
estimates, adding
\[
 \tfrac12pV_0 Q\,\Delta h\,\Delta_h\beta\,t(1-t)
\]
in the fractional coordinate $t$. We maximize on each of the two edges
with respect to $t$ and interpolate these maxima in $Y$. In the
corresponding fractional coordinate $z$ the correction to be added is
\[
 p\max_{\text{edges of constant }h}
 \left[2w(\Delta Y)^2-
 V_0\big(\Delta Y\,\Delta_Y\eta+\Delta(Y^2)\,\Delta_Y\lambda\big)\right]
 z(1-z).
\]
Each difference is the right endpoint value minus the left endpoint
value. In the term $\lambda Y^2$ we have dropped the nonpositive correction $-\lambda(z)(\Delta Y)^2z(1-z)$.
Both quadratic maxima are rounded outwards.

We apply \eqref{su:angular:cost} with $N=1140$ and one-sided values at the knots. On $[0,r_0]$, $r_0=1/10$, we set
$r=r_0 y^8$ and use the same step in $y$. Before taking the positive part, the
integral of the supremum over $v$ of the absolute value of the second
angular derivative is bounded by
\[
 8R\|U'\|_\infty+2\lambda R^5/5<240
\]
where we impose $\|U'\|_\infty\le1.8$.

For the radial estimate we impose $\sum g_i\le0.4$, $|f|\le0.05$, $|\mu|\le2.5$, $|\eta|\le1$. The restrictions on $u,w$
give $|E_1|<0.31$. Writing $U=u_i+v_i r$ on the successive open pieces, we have
\[
 2\sum_{i=1}^{49}|u_i|[(10/i)^2-(10/(i+1))^2]\le4.
\]
On the open pieces above $r_0$ direct interval evaluation with
step $1/500$ gives
\[
 \int |L''|\,dr\le5.5,\qquad \int |rL''+5L'|\,dr\le60 .
\]
Thus the integral of the supremum over $v$ of the absolute value of
the second radial derivative above $r_0$ is bounded by
\[
\begin{aligned}
 4+6.28\cdot5.5+60+4R^3(0.13+0.31/V_0)+1.3\cdot0.601r_0^{-1.601}\\
 {}+5R+3R^2+0.4(R/5+R^2/2)+r_0^{-0.601}<350 .
\end{aligned}
\]
On the first piece each power $r^\gamma$ occurring here contributes $D(\gamma)=8r_0^{1+\gamma}(7+8\gamma)$,
including the Jacobian. The contribution from $L$ is bounded by
\[
 \sum_i|\ell_i|\big[6.28D(b_i)
       +(1+3/(1+b_i))D(1+b_i)\big]\le86 .
\]
The contribution from $F$ is less than $27$, since $|F|<2.6$, $r|F'|<0.41$, $r^2|F''|<0.26$ and
\[
 (y^7F(r))''=y^5(42F+168rF'+64r^2F'').
\]
For $|v_0|\le0.21$, the remaining terms contribute at most
\[
\begin{aligned}
 &0.21[12.2D(1)+2D(0)]+1.3D(a-1)+2.5D(2)\\
 &\qquad +D(3)+(0.13+0.31/V_0)D(4)<22 .
\end{aligned}
\]
Thus one may take $C_r=510$, $C_v=240$ in
\eqref{su:angular:cost}, giving a correction below $0.00068$.

To bound the angular quadratic from above, we replace the
coefficients by the midpoints of their intervals and add the sum of
the radii to the constant term. This gives a polynomial majorant on
$[-1,1]$. For radii at most $10^{-10}$, the increase at any node is at most $6\cdot10^{-10}$, even
after taking positive parts. The resulting upper bound in \eqref{su:thj:score} is below
$-9.55\cdot10^{-4}$ in both cases, contradicting the nonnegativity of the maximum.
\end{proof}

\subsection{Boundary identities at the transition}\label{su:sec:boundary}\label{su:sec6}

To exclude a nonball minimizer tied with the ball, we consider
closed ranges of $a,d,j$, with a diameter bound $R$ and a radius bound $M$ in
the normalization $|E|=V_0$. The coefficient bounds and the order of
optimization are as in Section~\ref{sec:compact}. Hereafter $M$ may also denote an
upper bound for $\sup_E|x|$.

Fix a minimizer tied with the ball. We use the notation
$p=1+d$, $a=3-s$, $T=I-3/5=dj$ and $V_0=4\pi/3$.
We take the barycenter as the origin and write $x=Y\nu+Ze$ on $\partial E$, where $\nu$ is
the outer normal, $e$ is a unit tangent vector and $Z\ge0$. Then $S=|x|^2=Y^2+Z^2$.
Put $\omega_1=\omega\cdot\nu$, $\omega_2=\omega\cdot e$ and
$\chi=\mathbf 1_E(x-r\omega)$. We use the conventions
\[
 \langle v\rangle=\frac1{4\pi}\int_{\partial E}v\,d\mathcal H^2,
 \qquad \mathcal J v=\int_0^R\int_{\mathbb S^2}v\,d\omega\,dr ,
\]
where $R$ bounds the diameter. In each of the two constructions the
identities give a nonnegative boundary integral, whereas a pointwise
estimate gives a strictly negative upper bound. All multipliers in
the boundary integral are fixed unless we explicitly use a pointwise
identity.

In both cases we use \eqref{num:feasible} with $\xi=(a,d,j)$. The components of $v$ are the integrals
against $\chi$ of the functions multiplying the global coefficients in
the boundary integrand. The local variables $Y,Z$, together with $h$ when
we retain the curvature, satisfy
\[
 S\le M^2,\quad Z\ge0,\quad 0\le\chi\le1,\qquad
 \chi=0\quad\text{if } S+r^2-2r(Y\omega_1+Z\omega_2)>M^2 .
\]
We prescribe the four moments \eqref{su:mc:vol} below and, when $h$ is retained, also
\eqref{su:mc:euler}. These constraints have compact graphs by Lemma~\ref{num:moment}, since the
moving sphere has measure zero and the radial powers have a common
integrable majorant on each closed range. One can
always increase $R$ or $M$ in an upper bound, extending the
density by zero if necessary.

\begin{numericallemma}\label{su:mc:two}
No tied minimizer with $d>0$ satisfies any of the following
conditions. For the five consecutive $a$ intervals with endpoints
\[
 0.35,\ 0.40,\ 0.45,\ 0.50,\ 0.55,\ 0.57
\]
use the four projection bounds of Lemma~\ref{su:third:height}
in reverse order, followed by Lemma~\ref{proj:three}\textup{(iii)}.
For $d\le0.10$ take each consecutive pair $l,u$ of projection
knots starting at $0.004$ on the first two intervals and $0.007$
on the others. The excluded conditions are $l\le d\le u$ and
$0\le j\le(m_i^2-3/5)/l$ with $u=u_i$.

For $d\ge0.10$ the exclusions are as follows.
\begin{itemize}
\item For $0.55\le a\le0.57$ take consecutive intervals with
endpoints $0.10,0.14,0.15,0.155,0.159$. The respective lower
bounds on $j$ are $0,5.12,5.43,5.56$. Use the same upper
bound $(m_i^2-3/5)/l$ at the first projection knot at or above $u$.
\item For $0.50\le a\le0.55$ take $0.10\le d\le0.14$, $0\le j\le6$,
or $0.10\le d\le0.166$, $8\le j\le24$.
\item For $0.45\le a\le0.50$ take $0.10\le d\le0.14$,
$0\le j\le4.45$, or $0.14\le d\le0.176$, $0\le j\le3$.
\item For $0.40\le a\le0.45$ take $0.10\le d\le0.14$, $0\le j\le3.5$.
\item For $0.35\le a\le0.40$ take $0.10\le d\le0.20$, $0\le j\le3$.
\end{itemize}
\end{numericallemma}
\begin{proof}
We use the pointwise majorant in the proof of Lemma~\ref{cl:ex:cross} with the
radial fields for $N=58$. Indeed the derivation of
\eqref{cl:ex:score} from \eqref{cl:ex:over}, the Euler equation
\eqref{late:euler} and Lemmas~\ref{cl:ex:knot}
and~\ref{cl:arc:exchange} remains valid for $0<a<1$. Only the estimates for smaller values of
$a$ require modification.

On each closed subinterval the bounds $R,M$ are given by the first
projection knot at or above the right endpoint. For $d\ge0.10$ we refine
these bounds in the five cases as follows. In the first case we
split at $j=7,14$ and apply the improvements of Lemma~\ref{proj:three}\textup{(iii)} up to the
respective endpoints. In the second case we split at $d=0.12$ when $j\le6$ and
take $(R,M)=(4.60,2.89)$ when $j\ge8$. In the third and fourth cases we apply Lemma~\ref{su:third:euler}. In
the fifth case we split at $d=0.14,0.17$ and apply Lemma~\ref{su:third:sharper} with $J=8$.

We take the integrand of \eqref{cl:ex:score} in \eqref{num:feasible}, with four pointwise multipliers for
the volume moments at the vertices. Let $2^{-\ell_0}$ be the radial cutoff and $a_0$
the left endpoint of the exponent interval. For $N=58$ we take $\ell_0=128$, with $C_{\log}=136$
for $a_0\ge0.375$
and $C_{\log}=191$ otherwise. For $a_0\ge0.55$ one may also
use $(N,\ell_0,C_{\log})=(33,84,20)$ or $(58,96,20)$.
In the former case retain the smaller coefficient bounds and
the remainder $<10^{-6}$ of Lemma~\ref{cl:ex:cross}.
For $0\le l\le4$ the estimate
\[
 \mathcal J(r^{a-1}|\log r|^l\chi/l!)
 \le 4\pi a_0^{-l-1}+V_0\le 4\pi C_{\log}+V_0
\]
justifies the same enlargement of the interior Hermite controls. In
fact, for $r\ge1$ we have $r^{a-1}(\log r)^l/l!\le r^a\le r^2$, so only the volume is needed there. The
radial enclosures of degree five apply unchanged on the truncated
interval since the powers down to $r^{-0.65}$ are smooth there. We retain all
the hinges and subdivide only at knots in $(0,R)$.

Throughout we have $M<4$. For $N=58$ the four local multipliers may have
absolute values up to $200$. The arithmetic error bounds in the proof of
Lemma~\ref{cl:ex:cross} still apply. We check the same bounds of $10^{10}$ and $10^{40}$ on the
factors and $60000$ on the number of summands. For $N=58$ we bound the global
coefficients by $30$ in absolute value and impose $|x_i|\le1$. We have $3t_s/(2\pi B_a)<2$
by the integral formula for $Q$ in Section~\ref{joint:radial},
which gives $Q\ge\log 2/((\sigma-1)(1+a)(3+a))$.
Thus the estimate for $N=58$ remains valid. More precisely, $|f|\le30(1+32+32^2+32^3/64+32^4/512)$ and the
additional local terms contribute at most $200(r^2+2r^3+r^4/V_0)$. After recombination,
substitution in \eqref{cl:ex:integrand} bounds the total omitted contribution by
\[
 4\pi\int_0^{2^{-\ell_0}}10^6(r^{-1/2}+r^{a-1})\,dr
 <2\cdot10^{-6}.
\]
For this comparison $178$ parameter boxes suffice, $35$ with
$N=33$ and $143$ with $N=58$. The largest upper bound from
\eqref{cl:ex:quad} on the five controls of each box is below
$-3\cdot10^{-6}$ before restoring the remainder. Thus
\eqref{num:feasible} is below $-10^{-6}$, contradicting
\eqref{cl:ex:score}.
\end{proof}

We next retain $h=H(x)$, the sum of the principal curvatures, as a local
variable. We may then multiply the curvature term in the surface
divergence by a potential without losing affine dependence on the
angular variables.

\begin{lemma}\label{su:mc:identity}
Suppose $E$ has $C^2$ boundary and $w,v$ are smooth on $[0,M^2]$.
Let $\phi,\psi$ be finite linear combinations of hinges $(r-c)_+$,
$c>0$, and powers $r^i$, with $i>-2$ for $\phi$ and $i>-3$ for
$\psi$. Then
\[
\begin{aligned}
0=\bigg\langle\mathcal J\bigg(r^2\chi\Big[&
   ((2-hY)w+2Z^2w')\phi+Zw\phi'\omega_2\\
 &+v\big((2-hr\omega_1)\psi+r(1-\omega_1^2)\psi'\big)
         +2Zr v'\psi\omega_2\Big]\bigg)\bigg\rangle ,
\end{aligned}
\]
where $w,v$ are evaluated at $S$ and $\phi,\psi$ at $r$.
\end{lemma}
\begin{proof}
For fixed $y\in E$ we apply the surface divergence formula on $\partial E$ to
\[
 xw(|x|^2)\phi(|x-y|)+(x-y)v(|x|^2)\psi(|x-y|).
\]
The tangential projections of $x$ and $x-y$ are $Ze$ and
$r(\omega-\omega_1\nu)$. Thus differentiation of the weights
gives the four terms with primes. Each vector factor has tangential
divergence two. We subtract $h$ times its normal component, integrate
in $y$ and use the polar Jacobian $r^2$. For a power we first cut off the
field below $\epsilon$, leaving it unchanged above $2\epsilon$. Differentiation of the
cutoff contributes $O(\epsilon^{i+2})$ for the first field and $O(\epsilon^{i+3})$ for the second. For a
hinge we use smooth approximations with uniformly bounded
derivatives, since $r=c$ has measure zero in the polar integral.
\end{proof}

For the exchange identity let $X$ be a finite linear combination
of powers $r^i$ with $i>-1$, $i\ne0$, and functions
$r(r-q)_+$ with $q>0$. Define $G_X=r^i/i$ for a power
and $G_X=\int_0^r X(v)/v\,dv$ for a hinge multiplied by $r$, and extend by linearity. With $H_X=r^{-1}\int_0^r X(v)\,dv$
the expression
\begin{align*}
 \mathcal X[X]={}&Y\big[S^2X+Sr^2(X-6G_X+6H_X)\big]
 -\tfrac12 rS^2(X+7H_X)\omega_1\\
 &-2YrSX(Y\omega_1+Z\omega_2)\\
 &+Yr^3\big[2(Y\omega_1+Z\omega_2)-r\big](X/2+15G_X-10H_X)
\end{align*}
satisfies $\langle\mathcal J(\mathcal X[X]\chi)\rangle=0$.
For $X=r^i$ this is the identity for $\mathcal X_i$ in
Lemma~\ref{cl:arc:exchange}. For $X=r(r-q)_+$ we approximate $(r-q)_+$ uniformly on $[0,R]$ by polynomials.
Multiplication by $r$ leaves only positive integer powers, and the
corresponding $G_X,H_X$ converge uniformly. The identity follows by passage
to the limit.

Let $m,k$ be affine in $d,T$ and let $f$ be smooth on $[0,M^2]$.
We take $\mathcal P_L,\mathcal Q_K$ as in Lemma~\ref{cl:ex:knot} and use the weights
\[
 (w_0,w_1,w_2,w_3,w_4)=
 (1,S,S^2,(S+1/5)^{-1},(S+1)^{-1}).
\]
Set
\begin{align*}
 A&=-V_0b-8\pi c I/9+m+5kI/3,\\
 B&=-Y(m+kS)+(2-hY)f(S)+2Z^2f'(S).
\end{align*}
Define the angular coefficients by
\begin{align*}
 &C+D_1\omega_1+D_2\omega_2-\Lambda\omega_1^2\\
 &\quad=\omega_1(b+cr^5/5)+\mathcal P_L+\mathcal Q_K+\mathcal X[X]\\
 &\qquad +r^2\sum_{i=0}^4
   \big[((2-hY)w_i+2Z^2w_i')\phi_i+Zw_i\phi_i'\omega_2\big]\\
 &\qquad +r^2\big[(2-hr\omega_1)\psi+r(1-\omega_1^2)\psi'\big].
\end{align*}
Here $\Lambda=r^3\psi'$ is independent of the spatial variables.

For every choice of coefficients used below,
\begin{equation}\label{su:mc:average}
  \left\langle A/p+B+
       \mathcal J[(C+D_1\omega_1+D_2\omega_2-\Lambda\omega_1^2)\chi]\right\rangle=0.
\end{equation}
Indeed $\langle1\rangle=p$, $\langle Y\rangle=1$ and
$\langle YS\rangle=5I/3$. Surface divergence of $xf(S)$
accounts for the last two terms of $B$.
The field $z|z|^{-3}(b+c|z|^5/5)$ has divergence
$4\pi b\delta_0+c|z|^2$, whence
$\langle\mathcal J[\omega_1(b+cr^5/5)\chi]\rangle
=V_0 b+8\pi cI/9$ by the barycenter condition.
The remaining terms vanish by the identities above and the
exchange identities of Lemma~\ref{cl:ex:knot}.

The Euler equation and the first three volume moments give
\begin{align}
 \mathcal J[(r^2,r^3\omega_1,r^3\omega_2,r^4)\chi]
   &=V_0(1,Y,Z,S+I),\label{su:mc:vol}\\
 \mathcal J(r^{a-1}\chi)&=L_a+D_a d-H_a h,\label{su:mc:euler}\\
 H_a&=\frac{2\pi B_a}{3t_s},\qquad D_a=-(1+a)H_a,
 \qquad L_a=\frac{2\pi}{3}(3+a)B_a+2H_a.\nonumber
\end{align}
Here $L_a$ is a scalar unrelated to the radial weight $L$.
By rearrangement the left side of \eqref{su:mc:euler} lies in
$[0,4\pi/a]$. Hence
\[
 2-(1+a)d-(3+a)t_s(2(1+a)2^{-a}-1)
 \le h\le 2+(3+a)t_s .
\]
Here $2(1+a)2^{-a}\le 4/(\mathrm e\log2)<2.13$, and $(3+a)t_s$
is decreasing by the proof of Lemma~\ref{su:thp:curvature}.
Its values at $0.35,0.40,0.50$ are less than $11.21,10.02,8.34$, respectively, as one sees by
raising to integer powers. Thus for $0.35\le a\le0.55$, $d\le0.20$, we may take $-12\le h\le14$. This
improves to $h>-10$ for $a\ge0.40$ and to $-8\le h\le12$ for $a\ge0.50$.

The angular integrals are convex and positively homogeneous. Put
\begin{align*}
 \mathcal D(c,b,d,\lambda)&=\frac1{2\pi}\int_{\mathbb S^2}
       (c+b\omega_1+d\omega_2-\lambda\omega_1^2)_+\,d\omega,\\
 \mathcal C(c,b,d)&=\mathcal D(c,b,d,0)
                  =\int_{-1}^1(c+u\sqrt{b^2+d^2})_+\,du .
\end{align*}
The same estimate applies to both signs. For $0\le\rho\le1$ on the sphere, let $A_0,U_0,V_2,W_0$
be the moments of $1,\omega_1,\omega_1^2,\omega_2$, respectively, with respect to $d\omega/(2\pi)$.
For every real $g$ one has
\begin{equation}\label{su:scd:var}
 V_2-2gU_0+g^2A_0\ \ge \frac{A_0^3}{12}+\frac25 A_0 W_0^2 .
\end{equation}
To prove this, set $z=\omega_1$, $\omega_2=\sqrt{1-z^2}\cos\phi$ and extend $\rho$ by zero to the cylinder $\mathbb R\times\mathbb S^1$ with
measure $dz\,d\phi/(2\pi)$. For $b=A_0/2$ and $J=[g-b,g+b]$ we have
\[
 W_0=\int(\rho-\mathbf1_J)\sqrt{(1-z^2)_+}\cos\phi\,
             dz\,\frac{d\phi}{2\pi}.
\]
Subtracting $A_0^3/12$ on the left of \eqref{su:scd:var}
leaves precisely
\[
 D=\int |\rho-\mathbf1_J|\,\big|(z-g)^2-b^2\big|\,
             dz\,\frac{d\phi}{2\pi}.
\]
For fixed $\phi$, consider each of the two half-lines separated by $g$. Let
$o$ denote the occupied length outside $J$ and $i$ the missing length
inside, with densities $\rho$ and $1-\rho$, respectively. The cost is least when
the occupied and missing intervals are adjacent to the endpoint of
$J$.
The two contributions to $D$ are therefore at least
$b o^2+o^3/3$ and $b i^2-i^3/3\ge 2b i^2/3$.
Write $\int_* $ for the sum over both half-lines followed
by integration against $d\phi/(2\pi)$.
After reversing the angular axis if necessary, we may suppose $W_0\ge0$.
Since $\sqrt{(1-z^2)_+}\le1$, Cauchy--Schwarz gives
\begin{align*}
 W_0^2&\le
 \left(\int_*\!\big[o(\cos\phi)_++i(-\cos\phi)_+\big]\right)^2\\
 &\le \left(\int_*\! [o^2+2 i^2/3]\right)
       \left(\int_*\! [(\cos\phi)_+^2+\tfrac32(-\cos\phi)_+^2]\right)
 \le \frac{5D}{4b}.
\end{align*}
This gives \eqref{su:scd:var}, the case $b=0$ being immediate.

A convex lower bound follows from
\[
 \frac{A_0^3}{12}+\frac25 A_0 W_0^2\ge
 \frac{(A_0+5W_0/4)_+^3+(A_0-5W_0/4)_+^3}{24}.
\]
Without the positive parts the coefficient of $A_0 W_0^2$ on the right is $25/64$.
For $|W_0|>4A_0/5$ the positive parts increase the right side by at most $A_0^3/1536$ since
$|W_0|\le A_0$. This increase is bounded by the difference $(2/5-25/64)A_0 W_0^2$.
We use the two tangent inequalities $x_+^3\ge3\theta_\pm^2x-2\theta_\pm^3$, where $0\le\theta_\pm\le2$. Substitution in \eqref{su:scd:var}
and maximization of the remaining affine expression over $\rho$ give
\begin{equation}\label{su:mc:spread}
\begin{aligned}
 \mathcal D(c,b,d,\lambda)
 &\le \mathcal C\left(c+\lambda\left(g^2-\frac{\theta_+^2+\theta_-^2}{8}\right),
 b-2\lambda g,d-\frac{5\lambda}{32}(\theta_+^2-\theta_-^2)\right)\\
 &\quad+\begin{cases}
      \lambda(\theta_+^3+\theta_-^3)/12,&\lambda\ge0,\\
      |\lambda|\displaystyle\left(2g^2+
        \sum_{\sigma\in\{+,-\}}\frac{(2-\theta_\sigma)^2(1+\theta_\sigma)}{12}\right),
       &\lambda<0 .
       \end{cases}
\end{aligned}
\end{equation}
For the negative sign we use the tangents for $1-\rho$, whose moments are
$2-A_0,-U_0,2/3-V_2,-W_0$. The simpler bound $\mathcal C(c-\lambda,b,d)$ also holds in this case. Equal points of
tangency leave the transverse coefficient unchanged. All choices may
be made independently at each radial control.

We subtract the moments \eqref{su:mc:vol} and \eqref{su:mc:euler} inside $\mathcal J$ and add their values
outside. Taking the positive part then bounds the integrand of \eqref{su:mc:average} by
\begin{equation}\label{su:mc:bound}
\begin{aligned}
 &A/p+B+V_0(\mu+\zeta Y+\eta Z+\tau(S+I))+\beta(L_a+D_a d-H_a h)\\
 &\quad+2\pi\int_0^R\!\mathcal D\big(C-\mu r^2-\tau r^4-\beta r^{a-1},
                   D_1-\zeta r^3,D_2-\eta r^3,\Lambda\big)\,dr .
\end{aligned}
\end{equation}
The five multipliers may vary from point to point.

\begin{numericallemma}\label{su:mc:exclusion}
No tied minimizer satisfies one of the following systems.
We write $(I,J,r,m)$ for $d\in I$, $j\in J$, $D\le r$,
$M\le m$. For the shorter family take $0.50\le a\le0.55$ and
\begin{gather*}
 ([0.10,0.166],[7,8.2]\cup[16.8,80],4.60,2.89),\\
 ([0.14,0.166],[0,7],4.65,2.92),\qquad
 ([0.10,0.14],[5.9,8],4.27,2.63),
\end{gather*}
or $0.45\le a\le0.50$ and
\begin{gather*}
 ([0.10,0.14],[4.3,6.3],4.18,2.58),\qquad
 ([0.10,0.14],[5.85,8.3],4.30,2.675),\\
 ([0.10,0.176],[8,90],4.76,3.04).
\end{gather*}
For the longer family take $0.45\le a\le0.50$ and
$([0.14,0.176],[3,8],4.53,2.85)$, or $0.40\le a\le0.45$
and $([0.10,0.14],[3,8],4.15,2.56)$.
\end{numericallemma}
\begin{proof}
In each case we set $R=r$, $M=m$ and use the integrand of \eqref{su:mc:average} in \eqref{num:feasible}, with $h$ in
the range just proved and the stated family of global fields. The
five local multipliers in \eqref{su:mc:bound} give bounds at the vertices. The
subsequent lemmas involve the same extremum with additional fields
and constraints as specified there. A negative upper bound
contradicts \eqref{su:mc:average}.

\smallskip\noindent\emph{The longer family.}
The $136$ global coefficients are $b,c,m_0,k_0$, the six
coefficients in the polynomial part of $f$ in ascending powers
of $S$, and the coefficients of the following fields. We expand $L,K,X$ in
the respective powers
\begin{align*}
 &(-1/2,0,1/2,1,3,-3/4,-1/4),\\
 &(-1/2,0,1/2,1,-3/4,-1/4),\\
 &(-1/2,1/2,1,2,3,-3/4,-1/4).
\end{align*}
To each of $L,K,X$ we add ten terms in the hinge basis with knots
\[
 (0.45,0.85,1.25,1.60,1.85,2,2.25,2.6,3,3.5).
\]
For knots $q_1<\cdots<q_n$, this basis uses $u_i=(r-q_i)_+$
and consists of
\[
 \frac{u_i-u_{i+1}}{q_{i+1}-q_i}
 -\frac{u_{i+1}-u_{i+2}}{q_{i+2}-q_{i+1}}
 \quad(1\le i\le n-2),\qquad u_{n-1},\quad u_n.
\]
For $X$ we multiply the basis functions by $r$. For each of $\phi_0,\phi_1,\phi_2$, in this
order, we take seven coefficients of the powers
\[
 \mathcal I=(-3/2,-1,-1/2,1,3,-7/4,-5/4),
\]
followed by six coefficients for the knots $(0.6,1,1.5,2,2.5,3)$. The four coefficients
$m_d,k_d,m_T,k_T$ determine
\[
 m=m_0+m_d(d-d_m)+m_T(T-d_mj_m),\qquad
 k=k_0+k_d(d-d_m)+k_T(T-d_mj_m),
\]
where $d_m,j_m$ are the midpoints of the respective intervals.
We add to $f$ the functions $(S+c')^{-1}$
for $c'=0.09,0.36,1,2,4$ and take each of $\phi_3,\phi_4$ in the span of the powers with exponents in
$\mathcal I$. For $\psi$ the seven coefficients of $\operatorname{sgn}(i)r^i$ are taken in the order $(-2,-3/2,-1,-1/2,1/2,1,2)$. We
also include the seven differences $u_i-u_{i+1}$ for the eight knots $(0,0.6,1,1.5,2,2.5,3,4)$.

Let $a=a_0+t\Delta$, $\Delta=a_1-a_0$, $0\le t\le1$.
We represent the global fields by four vectors of cubic Bernstein
coefficients in $t$. In all the curvature comparisons it suffices to
take each entry in $10^{-11}\mathbb Z\cap[-10^4,10^4]$. We interpolate the first four local
multipliers in the same way and bound each of the five multipliers
by $1200$ in absolute value. The multiplier $\beta$ must be common to all four
vectors since $\beta$ multiplies the Euler relation, which itself depends
on $a$.

For each scalar function $v=L_a,D_a,H_a,r^{a-1}$ use the
cubic Hermite controls
\[
 v(a_0),\qquad v(a_0)+\tfrac{\Delta}{3}v'(a_0),\qquad
 v(a_1)-\tfrac{\Delta}{3}v'(a_1),\qquad v(a_1).
\]
For the Euler residual in \eqref{su:mc:euler} with $\chi$ fixed, write the Hermite error
bound as $\Delta^4t^2(1-t)^2 E$. To bound $E$ we divide the exponent interval into 64 equal
subintervals $[l,r']\subset[a_0,a_1]$. On each subinterval the fourth derivative of the
Euler residual divided by $24$ belongs to
\[
 \frac{\partial_a^4(L_a+dD_a-hH_a)}{24}
     - [0,4\pi(l^{-5}+3)] .
\]
Indeed the fourth derivative of $r^{a-1}$ is nonnegative,
and integrating $r^{a-1}(\log r)^4/24$ separately over $(0,1)$
and $(1,R)$ gives the stated upper bound since $R\le5$.
We take the largest absolute value of the endpoints of these
intervals, using interval Taylor arithmetic for the scalar term.
Since $t^2(1-t)^2\le (B_1^3(t)+B_2^3(t))/12$ for the cubic Bernstein polynomials $B_i^3$, adding $|\beta|\Delta^4 E/12$ to each
interior control bounds the error for the actual $\chi$ before we take
any positive parts.

For fixed $Y,Z,h$ and each vector, multiplication by $p$ gives a polynomial
in $(d,j)$ of degree at most two in each variable. Its nine tensor
Bernstein coefficients are determined by the values on the grid of
endpoints and midpoints. In one variable the middle coefficient is
twice the midpoint value minus the average of the endpoint values.
Dividing each coefficient by the corresponding strictly positive
coefficient of $p$ gives nine ratios whose maximum is an upper bound.
Only the terms outside the radial integral depend on $(d,j)$. After
division, the coefficients of $pk$ lie between the corner values of $k$.
Indeed the middle coefficient of the product of two affine
functions, divided by the middle coefficient of the positive
factor $p$, is a weighted mean of the endpoint values of the
other factor. In $j$ the division is constant.

The same estimate applies to both families. We put $r=u^n$ with $n=4$ for the
longer family and $n=2$ for the shorter one, in which $\Lambda=0$ and $\mathcal D=\mathcal C$. By
homogeneity, incorporating $u^{n-1}$ into each argument leaves the factor $2\pi n$.
Apart from the
Euler term the resulting arguments are polynomials of degree
at most $8n-1$ between knots. On any such interval the integral of $\mathcal D$ is
bounded by the interval length times the mean of its values at the $8n$
Bernstein controls. This follows from convexity and the equality of
the integrals of the basis polynomials. At these controls we apply
\eqref{su:mc:spread}, initially with $\theta_+=\theta_-=\theta$.

For an exponent endpoint $b'$ the Euler kernel becomes
$G(u)=u^{nb'-1}(1+n\sigma\log u)$ with $\sigma=0$ or $\pm\Delta/3$. Away from the origin we raise the degree of its cubic
Hermite interpolant to $8n-1$. The interpolation is exact for $nb'=1$, $\sigma=0$. On a
cell of length $l$ the integral of the absolute error is at most
\[
 \frac{\sup |G^{(4)}|}{24}\int_0^l v^2(l-v)^2\,dv
 =\frac{l^5}{720}\sup |G^{(4)}|.
\]
On the initial interval we omit the Euler kernel and integrate the
majorant
\[
 |G(u)|\le
 \begin{cases}
 u^{1/2}(1+|\log u|/5),& n=4,\quad 0<u<2^{-18},\\
 u^{-1/5}(1+|\log u|/10),& n=2,\quad 0<u<2^{-35}.
 \end{cases}
\]
Indeed $b'\ge0.40$ and $\Delta\le0.05$ for both families. The total error is multiplied by $4\pi n|\beta|$
since $\mathcal D$ is $2$-Lipschitz in its first argument.
For the mesh one may start at the indicated cutoff and increase
$u$ by a factor between $1.09$ and $1.9$ until $u\ge0.3$.
Thereafter we subdivide at the transformed knots and use at most $512$
equal pieces on each remaining interval. For the constant kernel the
geometric subdivision can be omitted.

At each vertex of a rectangular box in $(Y,Z,h)$ and for each of the four
vectors, we choose five local multipliers with the prescribed common
fifth component. The preceding estimate for any admissible choice
bounds the minimum from above. We interpolate the multipliers
trilinearly between vertices. To justify interpolation at an
interior point, we fix the actual density $\chi$ at that point. In \eqref{su:mc:bound}
replace the positive part in $\mathcal D$ by its argument
times this same $\chi$, with the Euler terms replaced by their
controls. The vertex majorants apply because they hold for
every $0\le\chi\le1$.
The extra allowance proportional to $|\beta|$ is convex
along each coordinate line and is bounded by interpolation
of its endpoint values.

To apply Lemma~\ref{common:box}, we integrate in the angular variables against the
fixed density. Each term is then the product of a polynomial $P$ in
the coordinates and a function $g(S)$. For $t=Y,Z$ we have
\[
 \partial_{tt}(Pg)=g\partial_{tt}P+
   4t g'\partial_tP+P(2g'+4t^2g'').
\]
We combine like radial terms before estimating the derivatives. In
particular, for $f$ and the terms with weights $w_i$ we apply the formula
to
\[
 (2-hY)g(S)+2Z^2g'(S)+
 Z\sum_i w_i(S)\mathcal J(r^2\phi_i'\omega_2\chi),
 \qquad
 g=f+\sum_i w_i\mathcal J(r^2\phi_i\chi).
\]
In $\mathcal P_L+\mathcal Q_K+\mathcal X[X]$ only the monomials
$YS,YS^2,Y^2\omega_1,S\omega_1,S^2\omega_1,Y^2S\omega_1,YZS\omega_2$
contribute. Combine the coefficient of $YS$ with $-k$.
For example $YZS$ contributes $6YZ$ in either derivative.
The local multipliers add respectively
$V_0(2\tau+2\partial_Y\zeta+4Y\partial_Y\tau)$ and
$V_0(2\tau+2\partial_Z\eta+4Z\partial_Z\tau)$. The only second
derivative in $h$ is $-2H_a\partial_h\beta$, with $H_a$ replaced
by its current control.

For a radial coefficient $Q$ of either sign, \eqref{su:mc:vol}
gives the bounds
\begin{align*}
 \mathcal J(Q\chi)&\le V_0(u+v(S+I))+
        4\pi\int_0^R(Q-ur^2-vr^4)_+\,dr,\\
 \mathcal J(Q\omega_1\chi)&\le V_0(u+vY)+
        2\pi\int_0^R\mathcal C(-ur^2,Q-vr^3,0)\,dr .
\end{align*}
For $\omega_2$ we replace $Y$ by $Z$. We minimize the upper bounds with respect
to $u,v$, using the full ranges of $S,Y,Z$ on the box since the moments refer
to the actual point.

We apply Lemma~\ref{common:box} successively in the three coordinates. The initial
boxes have sides $1,1,2$ on the integer grid, with even curvature
endpoints. We bisect each box meeting $S\le M^2$ until all four bounds are
negative or a pointwise restriction excludes the box. At most $58$
successive bisections on any branch suffice in all the curvature
comparisons.

All bounds can be evaluated by rational interval arithmetic. For $\pi,2^{1/3},\log 2$
we use Machin's formula with the alternating series, cubing and the
series for $2\operatorname{arctanh}(1/3)$, respectively. For logarithms we scale the argument by
powers of two so that $|z|<0.34$ in the expansion of $2\operatorname{arctanh}z$.
Terms through degree 35 leave an error below $10^{-17}$.
The Taylor series of the exponential through degree 14
on $[-1/4,1/4]$ has error below $10^{-18}$.

For the angular sum, let the interval vector have midpoint $x$ and
radii $\epsilon_i$. Then
\[
 \sup_{|v_i-x_i|\le\epsilon_i}\mathcal D(v)
 \le\mathcal D(x)+2\sum_i\epsilon_i .
\]
In fact the four coefficients multiply functions bounded in absolute
value by one and the normalized measure has mass two. In \eqref{su:mc:spread} at $x$ we
allow $|g|\le1$, $0\le\theta\le2$ and minimize the right side separately at each radial
control.
The function $\mathcal C(c,b,d)$ is nondecreasing in
$\sqrt{b^2+d^2}$ by pairing antipodal directions.
Thus for any positive rational $M'$ with $(M')^2\ge b^2+d^2$, the upper bound is $0,2c$ or $(c+M')^2/(2M')$
according as $c\le-M'$, $c\ge M'$ or $|c|<M'$. These rational upper bounds can be summed
without cumulative rounding error.

\smallskip\noindent\emph{The shorter family.}
With $\psi=0$ and only the weights $w_0=1,w_1=S$, the function $\mathcal D$ reduces to $\mathcal C$. The
first entries are $b,c,m_0,k_0$, followed by the five coefficients of $f$ in
ascending powers of $S$. For $L,K,X$ we take the first $5,4,5$ powers of the
respective lists above. The next ten pairs specify $L,K$ in the same
ten-knot hinge basis.
For $\phi_0$ and then $\phi_1$ we use the first five powers in $\mathcal I$ and the same six
hinges as before. The last four entries $m_d,k_d,m_T,k_T$ again give the
coefficients of $d-d_m$ and $T-d_m j_m$ in $m,k$.

We use the same Bernstein interpolation, now bounding the
fourth-order Taylor coefficient of the Euler residual by
\[
  \max_{a_0\le a\le a_1}
  |\partial_a^4(L_a+dD_a-hH_a)|/24+4\pi(a_0^{-5}+3).
\]
The preceding spatial and radial estimates apply with $n=2$.

These enclosures give numerical upper bounds for the two extrema
strictly below $-1.42\cdot10^{-8}$ for the shorter family and $-2.23\cdot10^{-8}$ for the longer family.
This contradicts \eqref{su:mc:average}.
\end{proof}

The volume missing from the unit ball equals the excess volume
outside it. We estimate the loss inside by means of the enclosing
ball and the loss outside by means of the centroid. Both estimates
use only the moments retained during interpolation.

\begin{lemma}
Let $0<a\le1/2$, $1<R\le5.2$ and let $\chi$ satisfy
\eqref{su:mc:vol} and the support restriction of
Section~\ref{su:sec:boundary}. Write $m=\sqrt S>0$. For
\[
 \min\{1,(M^2-m^2)/(2m)\}\le t\le1,\qquad
 0\le f\le\frac{(m-3/16)_+^2}{m^2+I}
\]
we have
\begin{equation}\label{su:loss:ineq}
\begin{aligned}
 \frac{4\pi}a-\mathcal J(r^{a-1}\chi)
 &\ge 2\pi\int_t^1 (r^{a-1}-r^2)
                 \left(1+\frac r{2M}-\frac tr\right)dr\\
 &\quad+V_0\max\left\{0.23(m-1),\
        f-\frac3a\big[(1+f)^{a/3}-1\big]\right\}.
\end{aligned}
\end{equation}
A lower bound for the same loss divided by $V_0$, uniform in $a$, is
\begin{equation}\label{su:loss:rational}
 \frac{(1-\sqrt t)^3}4\big(10+6\sqrt t+3t+t^{3/2}\big)
 +\max\left\{0.23(m-1),\,\frac{15f^2}{36+22f}\right\}.
\end{equation}
\end{lemma}
\begin{proof}
By equality of volumes the left side is
$\mathcal J((r^{a-1}-r^2)(\mathbf1_{r<1}-\chi))$.
For $t<r<1$ the occupied directions satisfy
\[
 (Y\omega_1+Z\omega_2)/m\ge r/(2M)-t/r.
\]
Since $M\ge1$, integration over the missing cap gives the
first term of \eqref{su:loss:ineq}.

On $r\ge1$ we integrate $1-r^{a-3}$ against $r^2\chi\,dr\,d\omega$. Concavity gives $1-r^{a-3}\ge0.23(r-1)$ on $[1,5.2]$. Also $\mathcal J(r^3\chi)\ge V_0m$ by
projection onto $x/m$ in \eqref{su:mc:vol}. Hence the exterior integral is at least $0.23V_0(m-1)$.
For a bound using the second moment, note that $r<1$ contributes at most
$\int_{B_1}(z\cdot x/m)_+\,dz=3V_0/16$ to the projected moment. Cauchy's inequality gives
\[
 V_0^2(m-3/16)_+^2
 \le\mathcal J(\mathbf1_{r\ge1}r^2\chi)\,V_0(m^2+I).
\]
Hence the exterior mass is at least $fV_0$. Since the integrand
is increasing, filling $1\le r\le(1+f)^{1/3}$ minimizes its
integral for this mass. Integration gives the second alternative.

Both integrands decrease in $a$. At $a=1/2$ we omit $r/(2M)$ and integrate the
first term to obtain the factored polynomial in \eqref{su:loss:rational}. For the shell
term we have
\[
 \frac{d^2}{df^2}\big[f-6((1+f)^{1/6}-1)\big]
 =\frac{5/6}{(1+f)^{11/6}}
 \ge\frac{5/6}{(1+11f/18)^3}
 =\frac{d^2}{df^2}\frac{15f^2}{36+22f}.
\]
The inequality follows from the concavity of $x^{11/18}$. Since the values and
first derivatives agree at zero, integration gives the rational
bound, which dominates $\frac5{12}f^2-\frac{55}{216}f^3$ for all $f\ge0$.
\end{proof}

\begin{numericallemma}\label{su:scd:exclude}
Suppose $0.40\le a\le0.45$ and $0.10\le d\le0.187$. A tied
minimizer cannot satisfy any of the following conditions.
\begin{align*}
 3\le j\le8,\quad &D\le4.730,\quad M\le3.000,\quad d\ge0.14,\\
 8\le j\le10.1,\quad &D\le4.915,\quad M\le3.140,\\
 10\le j\le12.1,\quad &D\le4.701,\quad M\le2.972,\\
 12\le j\le17,\quad &D\le4.915,\quad M\le3.140.
\end{align*}
\end{numericallemma}
\begin{proof}
We use the longer family of Lemma~\ref{su:mc:exclusion}. In the first two comparisons we
allow an additional surface field and apply \eqref{su:mc:spread} with $\theta_+=\theta_-$ for both signs.
In Lemma~\ref{su:mc:identity} we take $w=0$, $v(S)=S$ and replace $\psi$ by $\xi$. Thus we may add
\[
 S(U_*-L_*\omega_1^2)+r^3\xi(2Z\omega_2-Sh\omega_1),
 \qquad U_*=r^2(2\xi+r\xi'),\quad L_*=r^3\xi',
\]
to the angular integrand in \eqref{su:mc:average}. We use the
seven signed powers specified for $\psi$ with nonnegative
coefficients, so $\xi'\ge0$ and $L_*\ge0$.
Both the $YY$ and $ZZ$ second derivatives of the corresponding
integral are bounded below by
\[
 2\mathcal J\big[(U_*-L_*-hr^3\xi\omega_1)\chi\big] .
\]
The second derivative in $h$ is unchanged. In the angular estimates we
replace $\Lambda+SL_*$ by $\Lambda$. All interpolation bounds of Lemma~\ref{su:mc:exclusion} still apply. To
the $136$ coefficients of the longer family we adjoin the seven
coefficients of $\xi$.
After multiplication by the Jacobian, the fields are still
polynomial in $u=r^{1/4}$ on each radial interval, apart from the Euler term
already treated. At negative angular controls we evaluate the new
correction as the displayed sum of nonnegative terms. The upper
bound in both comparisons is strictly below $-3.79\cdot10^{-8}$.

In the last two comparisons we keep the original family.
By \eqref{su:mc:euler} the lower bound $h>-10$ increases by
at least two thirds of the potential loss, since $H_a<1.5$.
Indeed the integral formula for $B_a/t_s$ gives
\[
 (\log H_a)'\le\log 2-\frac1{1+a}-\frac1{3+a}<0,\qquad
 H_a\le H_{0.4}<
 \frac{2(22/7)\cdot1.32\cdot0.0885}
 {0.4\cdot1.4\cdot3.4\cdot0.2599}<1.5
\]
by $2^{0.4}<1.32$, $2^{-2/15}>0.9115$ and $2^{1/3}>1.2599$.
In \eqref{su:loss:rational} we take the lower bound on $m$ when it is at least $0.2$ and the
upper bound $3/5+d_+j_+$ for $I$. The resulting least $t$ and greatest $f$ are
admissible by monotonicity. One may increase $t$ to $10^{-4}$ if it is
smaller. The improved curvature bound excludes all boxes strictly
below it.

One may also take constant local multipliers on a spatial box,
eliminating all terms involving their derivatives. Taking the
better estimate gives upper bounds below $-4.19\cdot10^{-7}$
and $-2.34\cdot10^{-7}$, respectively. Each of the four
comparisons contradicts \eqref{su:mc:average}.
\end{proof}

\begin{numericallemma}\label{su:scd:furthest}
For $0.35\le a\le0.40$ and $0.10\le d\le0.20$, there is no
tied minimizer under any of the following bounds.
\begin{itemize}
\item For $3\le j\le8$, bound $(D,M)$ componentwise by
$(4.188,2.573)$, $(4.514,2.831)$, $(4.922,3.113)$ on the
successive closed $d$ intervals cut at $0.14,0.17$.
\item For $8\le j\le10$ or $10\le j\le12.1$, bound $(D,M)$
by $(4.97,3.14)$ or $(5,3.16)$, respectively.
\item For $12\le j\le20$ and $d\ge0.15$, bound $(D,M)$
by $(4.973,3.154)$.
\end{itemize}
\end{numericallemma}
\begin{proof}
We use \eqref{su:mc:average} with the additional field of Lemma~\ref{su:scd:exclude} and make two changes.
First, we allow both signs for the seven coefficients of $\xi$. In the
lower bounds for the pure spatial second derivatives we replace $U_*-L_*$ by
$U_*-(L_*)_+$.
At each radial control the corresponding replacement is
$U_{*,i}-\max(0,L_{*,i})$. By convexity of the positive part this remains a lower bound
after interpolation. Thus to bound the negative of the moment from
above, we use $-U_{*,i}+\max(0,L_{*,i})$ in the scalar positive part.
For the angular sum use the preceding two-tangent bound with
$\lambda$ given by the control of $\Lambda+SL_*$. The
same Lipschitz estimate applies, with $g,\theta_+,\theta_-$
chosen separately at each radial control.

Second, we reduce the number of radial controls. On an
interval $u=l+hv$ write
\[
 u^m=\sum_{j=0}^m b_{mj}v^j,\qquad
 b_{mj}=\binom{m}{j}l^{m-j}h^j\ge0.
\]
We choose the degree $k\in\{6,8,10,13\}$ according to the interval and the mesh. For $m>k$
we retain the terms through degree $k$ and replace the coefficient $b_{mk}$
by the interval
\[
 \left[b_{mk},\sum_{j=k}^m b_{mj}\right].
\]
At every $v$ the exact choice
$b_{mk}+\sum_{j>k}b_{mj}v^{j-k}$ lies in this interval.
Only the last Bernstein coefficient changes. Since the bounds for
the controls hold uniformly for all choices of this coefficient,
convexity still gives the interval length times the mean of the $k+1$
upper bounds. We raise the degree of the cubic approximation of the
Euler kernel to $k$. On the initial interval we bound the absolute
integral by means of
$u^{1/3}(1+|\log u|/5)$, valid also for $a\ge0.35$
and the steps occurring here. At the other end the fourth
derivative bound for the Euler residual is unchanged even
for $R\le5.2$, since
$4.2(\log 5.2)^4/24<3$.
All remaining checks are the same as for
Lemma~\ref{su:scd:exclude}.

Applying \eqref{su:mc:euler} together with \eqref{su:loss:ineq} at $f=0$ and writing $m=\sqrt S$, we see that $t<1$ implies
$m\ge M-t$. Thus the centroid term may be bounded below by $0.23V_0(M-t-1)$. The integral in
\eqref{su:loss:ineq} equals
\[
 \frac{1-t^a}{a}-\frac{t^a-t}{1-a}
 -\frac{1-t^3}{3}+\frac{t(1-t^2)}2
 +\frac1{2M}\left(\frac{1-t^{1+a}}{1+a}-\frac{1-t^4}4\right).
\]
On each spatial box the lower bound for $S$ gives an upper bound for
$(M^2-m^2)/(2m)$. We round this bound up to an available $t\in\{1,5/4,3/2,7/4\}\,2^{-k}$, $2\le k\le15$. As before we use
interval arithmetic to bound $h$ from below with $0\le d\le0.2$ on each of $256$ equal
subdivisions of the exponent interval. We may omit a box if its
entire curvature interval lies strictly below this bound.

We obtain a further estimate by excluding directions outside the
enclosing ball. Recall that $|x-r\omega|^2=S+r^2-2r(Y\omega_1+Z\omega_2)$. For a fixed spatial box let $y,z$ be the
midpoints of its first two coordinate intervals and choose $e\ge|Y-y|+|Z-z|$ and $D\ge\max(0,M^2-S)$
throughout the box. For every occupied direction on any radial
interval with left endpoint in $r$ at least $l>0$, we have
\[
 y\omega_1+z\omega_2\ge l/2-D/(2l)-e=:t .
\]
Indeed $r/2-D/(2r)$ is increasing.
After applying the tangents to the occupied or complementary
density, we may therefore replace $(c,b,d)$ in $\mathcal C$ by $(c-\eta t,b+\eta y,d+\eta z)$ for any $\eta\ge0$. This change
increases the affine expression on occupied directions. Taking the
positive part then bounds the integral.
This argument uses the restricted density in \eqref{num:feasible}.

In spatial interpolation we fix the density at an actual point of
the box. The restriction on directions thus holds for the density
used at every vertex, even if the vertex lies outside the enclosing
ball. On each radial interval we apply the bound to the Bernstein
controls of the original fields. Since the constraint holds
throughout the interval, we can choose $\eta$ independently for each
control. The constants $e,D,t$ are rounded outwards. For the affine shift
we use interval arithmetic and add the radii of the modified linear
coefficients to the upper bound for the constant term, since $|\omega_i|\le1$.

For $8\le j\le10$ we split the exponent interval at $a=0.375$. The two ranges $[10,12.1]$, $[12,20]$
require no subdivision in $a$, and the former may start at $9.98$. For $3\le j\le8$ we
use the three consecutive intervals in $d$ from the statement, with
the following cover.
\begin{itemize}
\item For $a\ge0.375$ use $3\le j\le8$ throughout.
One may enlarge $(D,M)$ to $(4.19,2.575)$, $(4.52,2.84)$,
$(4.925,3.115)$, respectively.
\item For $a\le0.375$ a single comparison covers $6\le j\le8$
with $(D,M)\le(4.925,3.115)$. For $3\le j\le6$ on the first two
$d$ intervals cut at $a=0.36,0.365$. For $a\ge0.36$ one may extend
up to $j=8$. On $[0.365,0.375]$ relax the bounds to $(4.19,2.575)$
and $(4.52,2.831)$, respectively. In the second case use $M=2.84$
on $-3\le Y\le2$ and treat the three unit intervals of $Z$
separately on $2\le Y\le3$, keeping $M=2.831$ there.
\item On the third $d$ interval with $a\le0.375$ use one comparison
for $3\le j\le5.5$. For $5.5\le j\le6$ cut at $a=0.36,0.365$.
On $[0.365,0.375]$ in $a$ use $3\le j\le6$ with $[3,8]$ as
reference interval for centering the affine fields, so that
$d_mj_m=0.185\cdot5.5$ throughout.
\end{itemize}
In the last item and for $12\le j\le20$ split $[-4,4]$ in
$Y$ into four closed sectors of length two. Only pointwise
multipliers may differ between sectors. For the last item one
can also use \eqref{su:loss:ineq} at $t=1$ with $m$ rounded
down to a tenth in the centroid term.

On $[0.36,0.365]$ in the third interval in $d$ with $5.5\le j\le6$, we form the cubic controls
on $[0.35,0.375]$ with $5.5\le j\le8$. After adding the interpolation errors we apply de
Casteljau subdivision, retaining the right piece at $2/5$ and then the
left piece at $1/3$ of the retained interval. The two cuts give exactly
$0.36$ and $0.365$. In the first sector the preliminary curvature estimate also
uses the restricted interval. In the other sectors the second cut
can be omitted.

With these choices \eqref{num:feasible} is below
$-6.31\cdot10^{-10}$ on this last comparison and below
$-3.74\cdot10^{-9}$ on all the others.
Thus the modified boundary integrand has strictly negative
average, contradicting \eqref{su:mc:average}.
\end{proof}

\begin{lemma}\label{su:ex:cross}
Let $2.43\le s\le2.65$. If $E$ is a tied minimizer with
$p\le1.26$, it is a ball.
\end{lemma}
\begin{proof}
Assume otherwise. Then $d>0$. By
Lemmas~\ref{su:thp:perimeter}, \ref{su:thp:signed} and~\ref{su:thl:perimeter},
on the five consecutive intervals from $2.43$ with right endpoints
$2.45,2.50,2.55,2.60,2.65$, the respective strict upper bounds
for $d$ are $0.159,0.166,0.176,0.187,0.200$.
For $s\le2.55$ and $d\le0.007$, Lemma~\ref{su:third:height}
gives $M<1.32$. Hence
Lemma~\ref{af:pk:local} implies that $E$ is a ball.
For $s>2.55$ and $d\le0.004$ we apply Lemma~\ref{af:pk:uniform}. It therefore suffices to consider
closed intervals bounded away from $d=0$.

On each interval $l\le d\le u$ with radius bound $M_0$ we have
\[
 0\le j\le (M_0^2-3/5)/l .
\]
Thus Lemma~\ref{su:mc:two} suffices up to $d=0.10$. For larger $d$ we consider the
intervals in decreasing order of $a$. On $0.55\le a\le0.57$, when $d_-\ge0.14$, Lemma~\ref{cl:arc:angular} gives the
stronger lower bound
\[
 j>5.12+34(d_--0.14)-290(d_--0.14)^2.
\]
Here the two-variable lower bound of that lemma increases
in both variables on the rectangle in question.
At $d_-=0.14,0.15,0.155$ the right side is at least
$5.12,5.43,5.56$, respectively, as required in Lemma~\ref{su:mc:two}.

For $0.50\le a\le0.55$, Lemma~\ref{su:third:height} gives
$M<2.886$, $D<4.593$, so $j<80$. Up to $d=0.14$ use
$[0,6]\cup[5.9,8]$ from Lemmas~\ref{su:mc:two}
and~\ref{su:mc:exclusion}, since $M<2.629$, $D<4.267$ there.
Above $0.14$ the second lemma excludes $[0,7]$. In both cases the same two
lemmas also exclude $[7,8.2]\cup[8,24]\cup[16.8,80]$.

For $0.45\le a\le0.50$, Lemma~\ref{su:third:height} gives
$M<3.034$, $D<4.756$ and $j<90$. We apply the same two lemmas. Up to $d=0.14$ we exclude $[0,4.45]$, $[4.3,6.3]$
using $D<4.128$, $M<2.538$ from Lemma~\ref{su:third:euler}. On $[5.85,8.3]$ the unconditional bounds $D<4.296$, $M<2.671$ suffice.
Above $d=0.14$ we exclude $[0,3]\cup[3,8]$ using $D<4.521$, $M<2.845$ from Lemma~\ref{su:third:euler}. In either case $[8,90]$
completes the cover.

For $0.40\le a\le0.45$ one has $j<15.51$ by
Lemma~\ref{su:third:moments}. Up to $d=0.14$ the exclusion of $[0,3.5]\cup[3,8]$ follows from Lemmas~\ref{su:mc:two} and~\ref{su:mc:exclusion},
since Lemma~\ref{su:third:euler} gives $D<4.150$, $M<2.560$ for $j\le8$ there.
For $d\ge0.14$ one has $j>3.10$ by Lemma~\ref{su:thj:inertia}.
Lemma~\ref{su:scd:exclude} covers $[3,8]$ there and
$[8,10.1]\cup[10,12.1]\cup[12,17]$ throughout. For the first
two comparisons use Lemmas~\ref{su:third:euler} and~\ref{su:third:height},
respectively, and for the last two use Lemma~\ref{su:third:sharper}.

For $0.35\le a\le0.40$, Lemma~\ref{su:third:moments}
gives $j<20$, and $j<11.36$ through $d=0.15$.
Lemma~\ref{su:mc:two} excludes $[0,3]$. To apply
Lemma~\ref{su:scd:furthest}, take $J=8,10$ in
Lemma~\ref{su:third:sharper} for $[3,8]$ and $[8,10]$,
respectively. Its unconditional estimate supplies
the bounds for $[10,12.1]$ and $[12,20]$, since $j\ge12$
requires $d>0.15$.
This exhausts all cases.
\end{proof}

\section{Solid angles and rigidity for \texorpdfstring{$2.65\le s\le2.74$}{2.65 <= s <= 2.74}}\label{part:angles}

The solid angles of the two phases are complementary. A single radial moment of their common lower bound controls the curvature of either
sign. In the first boundary comparison we eliminate the curvature, and in the
second we retain it.

\subsection{Projections and second moments at the crossing}\label{bd:sec2}

We retain \eqref{joint:geom} and normalize $|E|=V_0$.
At a first failure $t_s q_s=t_s-d$ and $d>0.004$ by
Lemma~\ref{af:pk:uniform}.
We use \eqref{common:geom} in thousandths, so the triple
$(\mathbf u,\mathbf m,\boldsymbol\ell)$ bounds
$1000d,1000M,1000D$, respectively. The moment cutoff $J_i$
is unchanged. The two subdivisions used throughout are
\[
 \mathbf u^\circ=(4,7,15,30,50,65,80,100),\qquad
 (E^*_0,\ldots,E^*_5)=(100,120,150,170,190,200).
\]

For $0<r\le0.35$ and $0\le d_-\le d$ use
$u,G,\lambda$ from \eqref{af:peak:tangent}. Throughout
$0.26\le a\le0.35$ we have
\begin{equation}\label{ang:geom:derivative}
 \frac{u^{1+a}}{t_s}\partial_sG-\frac{d_-\lambda}{t_s}
 >\frac a9\max\{-0.73,\min(0,6.6(0.18-r))\}.
\end{equation}
For $r\le0.14$ this follows directly from \eqref{af:peak:tangent}. On $[0.14,0.35]$ the endpoint values and convexity give $-\log(1-r)\le4r/3-0.035$.
The logarithmic series gives $-(1-r)\log(1-r)/r\le1-r/2$.
In \eqref{peak:common} take $q=4r/3+0.312$, $t=0.117$.
The error $(t-a/3)q^3/6$ is less than $0.0025$.
Thus the left side of \eqref{ang:geom:derivative} is at least
$aB(r)/9$, where
\[
 B(r)=-\frac{(1-r/2)(q+0.347)}2+
       \frac{1-tq-[1-t(\log r+q)]r^t}{t^2}-0.0025 .
\]
Both terms depending on $r$ are decreasing and convex by
the derivative calculation following \eqref{peak:common}.
We have
\[
 B(0.35)>-0.73,\quad B(0.20)>-0.125,\quad
 |B'(0.20)+6.6|<0.01 .
\]
These bounds and the logarithms at the endpoints follow from $35$ terms of $2\operatorname{arctanh}((1-r)/(1+r))$ with a
geometric tail estimate and the alternating exponential series through degrees $11,12$. The tangent at $0.20$ exceeds $6.6(0.18-r)$ by at
least $0.007-0.15\cdot0.01>0$. Hence
$B(r)>\max\{-0.73,6.6(0.18-r)\}$, which proves
\eqref{ang:geom:derivative}.

On a subinterval $a_0\le a\le a_1$ of this range,
put $s_0=3-a_0$. Since $\lambda\ge1/3$, integration under the assumption that $t_su^{-1-a}\le L$ on the whole subinterval gives
\[
 G(s,r)\le G(s_0,r)+(a_1-a_0)L\,
 \left(\frac{a_1}{9}\min\{0.73,6.6(r-0.18)\}
                  -\frac{d_-}{3t_{s_0}}\right)_+ .
\]
In the estimates below we round this last correction upwards.

\begin{numericallemma}\label{bd:geom:limits}
Let $E$ minimize $p+t_s q_s$ at volume $V_0$, with centroid
zero. For each exponent range the first pair of bounds uses
$\mathbf u^\circ$. The next triple extends the unconditional
bounds to larger $d$. The remaining bounds require $T\le J_i d$
at the corresponding knots.

\noindent\textup{(i)} For $0.34\le a\le0.35$ we have
\begin{align*}
 \mathbf m&=(1245,1316,1459,1663,1888,2042,2208,2431),\\
 \boldsymbol\ell&=(2434,2523,2728,3005,3295,3511,3720,4085),\\[3pt]
 \mathbf u&=(170,200,205,215,225,230,235,240),\\
 \mathbf m&=(2984,3283,3340,3488,3648,3749,3923,4155),\\
 \boldsymbol\ell&=(4702,5109,5193,5444,5794,6023,6420,6924),\\[3pt]
 \mathbf u&=(170,200,130,140,150,170),\qquad \mathbf J=(6,6,8,8,8,8),\\
 \mathbf m&=(2820,3072,2498,2566,2659,2831),\\
 \boldsymbol\ell&=(4499,4860,4086,4177,4294,4512),\\[3pt]
 \mathbf u&=(190,200,190,200,190,200),\qquad \mathbf J=(8,8,10,10,20,20),\\
 \mathbf m&=(2995,3093,3007,3109,3033,3131),\\
 \boldsymbol\ell&=(4737,4879,4748,4903,4777,4929).
\end{align*}

\noindent\textup{(ii)} For $0.28\le a\le0.34$ we have
\begin{align*}
 \mathbf m&=(1250,1322,1467,1676,1855,1988,2120,2312),\\
 \boldsymbol\ell&=(2445,2536,2743,3023,3285,3458,3617,3877),\\[3pt]
 \mathbf u&=(170,200,205,210,215,225,230),\\
 \mathbf m&=(3074,3181,3409,3512,3557,3744,3860),\\
 \boldsymbol\ell&=(4900,4978,5308,5449,5531,5903,6172),\\[3pt]
 \mathbf u&=(100,130,140,140,140,150,170),\qquad \mathbf J=(4,6,3,4,6,6,3),\\
 \mathbf m&=(2272,2537,2597,2603,2611,2700,2853),\\
 \boldsymbol\ell&=(3796,4125,4214,4218,4218,4330,4542),\\[3pt]
 \mathbf u&=(170,190,190,200,200,200),\qquad \mathbf J=(6,6,22,3,6,10),\\
 \mathbf m&=(2871,3047,3087,3108,3124,3150),\\
 \boldsymbol\ell&=(4547,4792,4900,4904,4909,4943).
\end{align*}

\noindent\textup{(iii)} For $0.26\le a\le0.28$ we have
\begin{align*}
 \mathbf m&=(1252,1324,1469,1680,1865,2009,2144,2348),\\
 \boldsymbol\ell&=(2449,2540,2748,3030,3295,3513,3668,3968),\\[3pt]
 \mathbf u&=(200,210,215,225,230),\\
 \mathbf m&=(3204,3512,3625,3818,3933),\\
 \boldsymbol\ell&=(5002,5459,5621,5980,6248),\\[3pt]
 \mathbf u&=(130,140,140,150,170,170),\qquad \mathbf J=(6,3,6,6,3,6),\\
 \mathbf m&=(2556,2613,2633,2719,2867,2892),\\
 \boldsymbol\ell&=(4154,4237,4242,4350,4562,4569),\\[3pt]
 \mathbf u&=(200,200,200,200),\qquad \mathbf J=(3,6,10,12),\\
 \mathbf m&=(3123,3142,3169,3174),\\
 \boldsymbol\ell&=(4921,4927,4963,4971).
\end{align*}

Independently of the moment restrictions, for
$E^*_{i-1}\le1000d\le E^*_i$, $1\le i\le5$, we have
\[
 j=\frac{T}{d}<
 \begin{cases}
 (9.03,11.36,13.11,16.53,19.00)_i &\textup{in (i)},\\
 (9.13,11.49,13.60,16.97,19.87)_i &\textup{in (ii)},\\
 (10,12,15,19,20.6)_i &\textup{in (iii)}.
 \end{cases}
\]
In \textup{(i)}, in particular, $M<3.131$ and $D<4.929$
for $d\le0.200$.
\end{numericallemma}

\begin{proof}
We apply Section~\ref{su:sec2}, listing the constants in the order \textup{(i)}--\textup{(iii)}. The exponents in the
cut estimate are $h_0=(1+a_0)/3$
and $(13-5a_0)/6$, with $\varepsilon=1-2h_0$.
Since $at_s$ and $(1+a)(3+a)2^{-a}$ increase with $a$,
the lower endpoint gives, in the three cases respectively,
\[
 \frac{2t_s}{m_s}=\frac29(at_s)(1+a)(3+a)2^{-a}>
 (0.919120,0.892673,0.883536).
\]
Raising to integer powers gives
\[
 0<t_{s_0}-(3.440369,4.149077,4.458032)<10^{-6}.
\]
Consequently $3t_s<(10.33,12.45,13.38)$ and
$t_su^{-1-a}<(4.25,5.04,5.42)$ for $r\le0.35$.
The integrated form of \eqref{ang:geom:derivative} now gives
\[
 G(s,r)-G(s_0,r)\le
 \begin{cases}
 0.0425(\min\{0.050,(r-0.13)/2\}-d_-/10.33)_+,&\textup{(i)},\\
 0.3024(\min\{0.028,(r-0.18)/4\}-d_-/12.45)_+,&\textup{(ii)},\\
 0.1084(\min\{0.028,(r-0.18)/4\}-d_-/13.38)_+,&\textup{(iii)} .
 \end{cases}
\]
Here $0.73a_1/9<0.028$ and $6.6a_1/9<1/4$ in the last two
cases. In the first case the unrounded correction vanishes below $r=0.18$.

In a fixed direction let $y(v)$ be the cutting height with
volume fraction $r_v=(1-v)^2(2+v)/4$ above the cut.
For the bound $W$ on $dy/dv$ in Lemma~\ref{su:third:height}
use
$N=1600,3200$ or $6400$. On ordinary cells $x\le|v|\le y<1$
replace $(1-|v|)^{2h_0-1}$ by $(1-y)^{-\varepsilon}$.
The trapezoidal estimate still uses $W<144$ and the lower bound $-9300$ for the second
derivative. On the two terminal cells take
\[
 W=b(1-|v|)^{-\varepsilon},\qquad b=(4,4.5,4.5).
\]
The integral on either cell is $bN^{\varepsilon-1}/(1-\varepsilon)$.
In the terminal test of that lemma replace $4,4.04$ by $b,1.01b$
and use exponent $2h_0-2\varepsilon$ on $1-x$.

For the field in Lemma~\ref{su:third:height} take $A=1$ for $D$
and $A=1-r_v$ for $M$. On each closed $d$ interval $I$ let $U(I,g)$
denote the sum of the constant and the upper bounds for the cell integrals,
including both terminal cells.
The unweighted estimates for the stated bounds $B$ give
\[
 \max_I\min_g \{U(I,g)-B\}<0 .
\]
Here $g$ comprises $N$, the perimeter multiplier $10^{-12}\le Z\le10^{12}$
and the nodal values on each area branch. We use the area partition of that lemma and allow breaks at multiples of $1/N$ in $v$.
For the weighted and moment estimates we allow up to $128$ area intervals on $[0,5/2]$ with
breakpoints of denominator at most $10^8$. All endpoint, slope and trace conditions
remain in force. Take the least permissible bound $W$ on
each ordinary cell, allowing upward rounding within the stated bound.
One may split $I$ at multiples of $10^{-3}$ and at the displayed
endpoints. To bound the minimum from above it suffices to consider piecewise affine fields on
meshes $1/8,1/16,1/32,1/64$ refined near the endpoints.

Apply Lemmas~\ref{su:third:euler} and~\ref{su:third:sharper}
with stretching factor $1.7$ and $\zeta=0.9$ in \textup{(i)},
allowing $1/2\le\zeta\le1$ in \textup{(ii)}, \textup{(iii)}.
The Fourier comparison applies since $1.7^{3a/2}\le1+a$
on $[0,0.35]$ by concavity of the difference. The hypothesis
$T\le Jd$ enters only through the mean squared distances and
Jensen's inequality across the cut. Estimate the factors depending
on $a$ on subintervals of length $0.005$, using monotonicity
of $at_s$ also in the negative term. For $r=r_v\le0.1$
the positive part may use the coefficients
\[
 \frac{3s}{2}\left(\frac{1+s/2}{4(1-r)}\right)^{1/3}
 \le \frac{3s_0}{2}\left(\frac{1+s_0/2}{3.6}\right)^{1/3}
 <(3.5,3.56,3.58).
\]
In minimizing the weighted bound we vary the nonnegative cap weights as well. We
first omit the radius constraint and then use any radius bound already proved on
the whole interval under the same or a weaker assumption on $T$. This gives the
conditional bounds in \textup{(i)}.

For \textup{(ii)} and \textup{(iii)} we sharpen the first variation
by conditioning on smaller portions of the cap.
Under the uniform
probability measure on the cap, the height $h$ above the cut has the same distribution as $y(q)-y(v)$ when the parameter has law $-dr_q/r$ on $[v,1]$.
Divide this interval into twenty equal subintervals, with endpoints
on the mesh. For each such interval $[x,z]$ write
$\delta=r_x-r_z$ and put
\[
 \ell_{xz}=\int_v^x W(q)\,dq
      +\frac1\delta\int_x^z(r_q-r_z)W(q)\,dq .
\]
Fubini's theorem and $dy/dv\le W$ bound the conditional mean of $h$ on this subinterval by $\ell_{xz}$. On the last mesh cell we use
\[
 \int_{1-1/N}^1 r_q W(q)\,dq
 \le \frac{3.375}{3-\varepsilon}N^{-3+\varepsilon}
\]
by $r_q\le 3(1-q)^2/4$. All other integrations use the polynomial
$r_q$ and a constant bound for $W$ on each cell.
For the negative and positive parts of the interaction estimate across the cut we
use, respectively, \begin{align*}
 \mathbb E[h^a]
 &\le r^{-1}\sum_{[x,z]}\delta
        \max\{\ell_{xz}^{0.28},\ell_{xz}^{0.34}\},\\
 \mathbb E[(1-3.56h)_+]
 &\ge r^{-1}\sum_{[x,z]}\delta(1-3.56\ell_{xz})_+ .
\end{align*} These bounds follow since the first integrand is concave and
increasing, whereas the second is convex and decreasing. These changes affect only the
constant in the upper bound for the lateral perimeter of a cap.
For regular cuts approaching a prescribed knot the averages vary
continuously, since $W$ is integrable. The limiting argument of
Lemma~\ref{su:third:euler} therefore still applies.

In \textup{(iii)} replace the exponents $0.28,0.34$ by
$0.26,0.28$ and the coefficient $3.56$ by $3.58$.

In \textup{(ii)} the unweighted estimate first gives the bounds for
$d\le0.030$ and $d\le0.170$ and the four bounds for
$d\le0.205,0.215,0.225,0.230$. It also gives \[
\begin{aligned}
 \mathbf u&=(50,65,80,100,200),\\
 \mathbf m&=(1910,2068,2237,2468,3369),\\
 \boldsymbol\ell&=(3321,3546,3765,4148,5256)
\end{aligned}
\], which we use in the sharper estimates. For the bound at
$d=0.210$ refine $[0.205,0.210]$ at multiples of $0.001$.

Minimizing the weighted perimeter bound gives the conditional
bounds, as well as $M<3.181$, $D<4.978$ for $T\le22d$ and
$d\le0.200$. These bounds yield the four improvements for $d\le0.050,0.065,0.080,0.100$. On the successive intervals
starting at $0.030$, the preliminary radius bounds $R$
give $T<R^2-3/5\le Jd_-$ with $J=105,80,70,70$, respectively.
Thus these four improvements are unconditional.

In \textup{(iii)} for the four intervals from $0.030$ to $0.100$ the preliminary
radius bounds are $1.924$, $2.085$, $2.261$ and $2.493$. They imply
$T\le Jd$ with $J=130$, $100$, $90$ and $80$, respectively. The sharper
tests with these values give the unconditional estimates in the
range $0.030\le d\le0.100$. Use $J=22$ for the final support estimate on $0.100\le d\le0.200$.

Use Lemma~\ref{su:third:moments}
in a basis with equal directional second moments. For an input
radius $R$ and multiplier $Z$, since $r_v\le3(1-v)^2/4$,
the two terminal cells together contribute at most
\[
 \frac{3bR}{2(3-\varepsilon)}N^{-3+\varepsilon}+\frac{3Z}{N^2}.
\]
If $U$ bounds a directional variance at perimeter cost $Zd_+$, the bound at the actual
cost is $T<3U+3Z(d-d_+)-3/5$.
The maximum of $3U+3Z(d-d_+)-3/5-Jd$ is attained at an endpoint.
Minimization of this two-point maximum gives a negative value
on each of the stated intervals. In particular $j<20$ in
\textup{(i)} and $j<22$ in \textup{(ii)}, \textup{(iii)}
on $[0.100,0.200]$, justifying the last support estimates
without any moment hypothesis.

In \textup{(iii)} the following refinements suffice.
For intermediate radii one may replace an upper sum $U$ by
$10^{-7}(1+\lceil10^7 U\rceil)$. Use $N=6400$ for the last
height estimate on $[0.015,0.030]$. For the first moment
interval split at $0.102$, using the affine bound separately on
$[0.100,0.102]$ and $[0.102,0.120]$. The same comparison at the
other end improves $22$ to $20.6$.
On $0.190\le d\le0.200$ the variance estimate has
$U<1.541259$ and $Z=3.996577$, and at both endpoints
$3U+3Z(d-0.200)-3/5<20.6d$.
In all these estimates rational powers may be bounded by
integer powers and reciprocation.
\end{proof}

\subsection{An upper bound for the perimeter}

For the screened estimate let $\Omega_t$ be the largest enclosure minimizing
$P+\tau|\cdot|$ above $E+B_t$, as in Section~\ref{su:sec4},
with obstacle $E$ at $t=0$. We use the same open representatives.

\begin{lemma}\label{bd:adv:hull}
Every bounded component of $\mathbb R^3\setminus
\overline{\Omega_t}$ lies in the closed convex hull of $E$.
In particular there are no such components when
$\tau\operatorname{diam}E<6$.
\end{lemma}

\begin{proof}
Let \(U\) be a closed half-space containing \(E\), and let
\(S\) be the reflection in its boundary. The polarization
argument in the proof of Lemma~\ref{mid:screenlemma} for
\(b_0=\infty\) gives
\[
 S(\overline{\Omega_t}\setminus U)\subset\overline{\Omega_t}.
\]
The only hypothesis on the obstacle in this argument is invariance under
polarization toward \(U\). This holds for each ball centered in \(E\).
If $x$ is outside the closed convex hull of $E$, choose a unit
vector $v$ with $x\cdot v>\sup_{y\in E}y\cdot v$. For each $r>0$
apply the inclusion to the bisector of $x$ and $x+rv$.
If $x\notin\overline{\Omega_t}$ the entire ray $x+rv$ avoids
$\overline{\Omega_t}$. Thus each bounded component $C$ lies in the closed convex hull. Since convexification
preserves diameter, the isodiametric inequality gives $|C|\le V_0(D/2)^3$. Comparison with the filling of $C$ gives
\[
 \tau\ge\frac{P(C)}{|C|}
 \ge 3\left(\frac{V_0}{|C|}\right)^{1/3}\ge\frac6D .
\]
\end{proof}

The angular deficit from the inward half-space is
\[
 \delta(r)=1-\frac1{\pi P(E)}\int_{\partial E}\int_{\mathbb S^2}
       \mathbf1_E(x-r\omega)\,\nu(x)\cdot\omega\,d\omega\,dS_x .
\]
It is nonnegative since $\int_{\mathbb S^2}(\nu\cdot\omega)_+\,d\omega=\pi$.

\begin{numericallemma}\label{ang:per:heat}
Let $1/4\le a\le0.34$ and let $E$ minimize $p+t_s q_s$ at
volume $V_0$. Then
\[
 \frac1\ell\int_0^\ell\delta(r)\,dr<65\ell^2,\qquad
 \ell=x^8/20,\quad x\in\{0.45,0.56,0.67,0.77\}.
\]
\end{numericallemma}

\begin{proof}
Set
\[
 \lambda=\frac{4\pi t_s}{D_s(B)},\qquad
 \mathcal F=P+\lambda D_s,\qquad S=\frac{\mathcal F(E)}{V_0}.
\]
Here $S\le3(1+t_s)<18$ and $at_s<1.2$, by monotonicity of
$t_s$ and $at_s$ in opposite directions and evaluation at the
endpoints. We compare $\mathcal F(E)$ with the energy of the
random set $A$ in \eqref{su:tl:levels}, constructed with smoothing
length $\epsilon$ and correlation length $L$. Write $z=|A|/V_0$,
$b_1=(1+a)/3$, and $\eta(z)=b_1(1-1/\max(z,1/2))$. We have
\[
 \mathcal F(A)\ge
 V_0 S\left(1+\tfrac23(z-1)-3(z-1)^2\right)+\eta(z)\lambda D_s(A).
\]
To see this, observe that for $z\ge1/2$ dilation to volume $V_0$ gives the lower bound $V_0 S z^{2/3}+(1-z^{-b_1})\lambda D_s(A)$. We
then apply Taylor's formula on $[1/2,\infty)$ to $z^{2/3}$ and bound the concave power function with
exponent $b_1$ by its tangent at one. For $z<1/2$ the displayed
right hand side is nonpositive.

To apply the positive association argument of Section~\ref{su:sec8} to $\eta(z)$ and $D_s(A)$, we first
truncate the kernel from above at a constant and then let the constant tend to
infinity. Integrability follows from
$D_s(A)\le D_s(B)z^{1+a/3}$ and the second moment of $z$.
Since $\mathbb E z=1$ and
$\eta(z)\ge b_1(z-1)-2b_1(z-1)^2$, it follows that
\[
 \mathbb E\mathcal F(A)\ge V_0 S-72\frac{\operatorname{Var}|A|}{V_0}.
\]
Here one may assume $\mathbb E\mathcal F(A)\le V_0 S$, in which
case $\mathbb E[\lambda D_s(A)]\le V_0 S$ and
$(3+2b_1)S<72$.

Let $\zeta(\epsilon)=1-\|\nabla G_\epsilon*\mathbf1_E\|_1/P(E)$ for
the Gaussian density with covariance $\epsilon^2\mathrm{Id}$.
Use $D=L/\epsilon>1.6$ in this proof only. The argument for
\eqref{su:tf:iterate}, with the preceding volume estimate, gives
\[
\begin{aligned}
 (1-1.6/D)\zeta(\epsilon)
 &\le D^{-2}+72\frac{\operatorname{Var}|A|}{V_0P(E)}\\
 &\quad+4\int_0^D(2^{3/2}\epsilon y)^a(1-y^2/D^2)^{1/4}
                    R_\epsilon(\epsilon y)\frac{dy}{y},
\end{aligned}
\]
where $R_\epsilon$ is as in \eqref{su:tl:translation}.
In the Hermite expansion of Section~\ref{su:sec8} the inequality $s>2$ allows us to increase the
spectral factors to $(1-y^2/D^2)^{(s-2)/2}$, which are bounded here by $(1-y^2/D^2)^{1/4}$. The translation, projection and
interval bounds \eqref{su:tl:translation}, \eqref{su:tl:subtract}, \eqref{su:tl:projection}, \eqref{su:tl:band} and
the variance bound \eqref{su:tf:variance} are independent of $a$.
We have
\[
 \frac{\lambda\pi^{3/2}2^{a/2}}{\Gamma((3-a)/2)}\le4\cdot 2^{3a/2}.
\]
In fact $\Gamma((3-a)/2)\ge\frac12\sqrt\pi\,e^{-0.011}$ by
log convexity and $\psi(3/2)<0.06$ as in Section~\ref{su:sec9},
and $(1+a)(1+a/3)\le e^{4a/3}\le2^{2a}$.

The recurrence of Section~\ref{su:sec9} bounds $\zeta(q^{-i})$ by $U_i/10^{37}$ with $q=2^{1/32}$, starting from the upper bound one
for $i<96$. We use the subdivision and directed
rounding in the proof of \eqref{su:tf:loss} through index $481$.
For $D=q^p$ we use the intervals $[q^{j-1},q^j]$ for $1\le j\le p$, evaluating the weight of exponent $1/4$ at the left
endpoint and taking the maximum of $4(2^{3/2}q^{j-i})^a$ at $a=1/4$ or $0.34$.
On $(0,1)$ use $j=0$ in this factor and
$R_\epsilon(\epsilon y)\le0.665\epsilon y\,\zeta(q^{10-i})$.
The variance term uses $72(2\pi)^{3/2}/V_0<280$.
For $100x=(45,56,67,77)$ take $i=(481,400,334,282)$,
respectively. Then $\ell/\sqrt8\le q^{-i}$ and rounding
the four bounds upwards gives, componentwise,
\[
 \frac{2410\,U_i}{10^{37}\ell^2}\le(54651,55461,55426,58230).
\]
Finally the line-averaging inequality used in \eqref{su:tf:gauss}
gives
\[
 \frac1\ell\int_0^\ell\delta(r)\,dr
 \le \frac e\ell\int_0^\infty e^{-r^2/\ell^2}\delta(r)\,dr
 \le\frac{e\sqrt\pi}2\,\zeta(\ell/\sqrt8)
 \le 2.41\,U_i/10^{37}.
\]
We used monotonicity of $\zeta$ in the last step.
\end{proof}

\begin{numericallemma}\label{ang:per:bound}
For $0.26\le a\le0.35$, a minimizer tied with the ball at
$t_s$ with $p<\sigma$ satisfies $p<1.200$.
\end{numericallemma}
\begin{proof}
We apply the angular estimate of Lemmas~\ref{su:thp:perimeter} and~\ref{su:thl:perimeter} with five choices of coefficients. The normalization of the
screened energy, the upper bound $\mathcal B$ and the
curvature multipliers are those of that proof. Write
\[
 \Theta_\kappa(h)=|h|+\kappa-\sqrt{\kappa^2+2\kappa|h|},
 \qquad A_\kappa=\frac1{4\pi}\int_{\partial E}
                                  \Theta_\kappa(H)\,dS .
\]
In comparisons $1,3$ we impose $A_\kappa\le2.80$ and use the surface
measure correction of Lemma~\ref{su:thl:measure}. In comparisons $2,4$
we impose $A_\kappa\ge2.80$ and add
$\eta(p\Theta_\kappa(h)-2.80)$ to the score, with $\eta\ge0$.
Since $\Theta_\kappa(h)$ decreases in $\kappa$, the comparisons in
each pair cover all possibilities. Comparison $0$ has no condition.

On $0.34\le a\le0.35$ index the five comparisons by $j=0,\ldots,4$.
For $j=0$ take $p\in[1.230,1.260]$, for $j=1,2$ take
$p\in[1.200,1.215]$ and for $j=3,4$ take $p\in[1.215,1.230]$.
The parameter vectors are
\[
\begin{aligned}
 (R)_j&=(3.60,5.45,5.45,6.05,6.05),\\
 (\tau)_j&=(1.07,1.10,1.10,0.99,0.99),\\
 (\kappa)_j&=(0.70,0.76,0.70,0.74,0.70),\\
 (z_1/\kappa)_j&=(1.756,1.772,1.749,1.839,1.815),\\
 (z_2/\kappa)_j&=(5.700,7.287,5.700,7.100,5.700).
\end{aligned}
\]
Take $z_3=8\kappa$ throughout. For the exterior and interior
parameters use, in order for $j\in\{0,2,4\}$, $j=1$ and $j=3$,
\[
 10^5(c_1,c_2,c_3,b_0,u,w,v)=
 \begin{cases}
 (12361,1525,779,45152,25313,19486,13516),\\
 (12318,1569,1,43715,24988,19530,13209),\\
 (12305,1534,1,44572,25096,19736,13616).
 \end{cases}
\]

In comparison $0$ the delayed exterior comparison of
Lemma~\ref{su:thl:exterior} applies with $t_0=0.8$.
The proof uses the exponent interval only to bound $H$ from above. Here $-13<H<13.5$ by
Lemma~\ref{su:thp:curvature}, using the decrease of $2+(3+a)t_s$
in $a$ and $t_{2.66}<3.441$ by integer powers. We have
$3.78(1+13.5t_0)+3t_0^2<54/\tau^2$.

In the other comparisons Lemma~\ref{bd:geom:limits} gives $D<R$,
and $\tau R<6$. By Lemma~\ref{bd:adv:hull} the complement therefore has no bounded component. The enclosure is connected
because the obstacle is connected and any disjoint component
could be removed. The Gauss--Bonnet estimate in the exterior
comparison now holds with $\gamma=0$ for every $t$. In the
notation of Lemma~\ref{su:thl:exterior}, we can therefore take
$\rho=\sigma_0=0$ in each pair. Substituting the five pairs
in the exterior and boundary correction inequalities gives
the following coefficients for the screened estimate with
curvature cost $C_2\max(h,-\tau)+C_3\max(h,-\tau)^2$,
\[
\begin{aligned}
 10^9(C_0)_j&=(975141826,921572694,972988756,932310791,974618922),\\
 10^9(C_1)_j&=(382257674,357812495,381364756,367390315,384352228),\\
 10^9(C_2)_j&=(18887915,17165186,18250736,14432862,17721224),\\
 10^9(C_3)_j&=(1367090,1188052,1367090,1311868,1367090).
\end{aligned}
\]

On $0.26\le a\le0.34$, for each length in
Lemma~\ref{ang:per:heat} we may add
\[
 \pi p w_\ell\left(65\ell^2-\frac1\ell\int_0^\ell\delta(r)\,dr\right),
 \qquad w_\ell\ge0 ,
\]
before estimating the angular integral by the positive part.
In the notation of Lemma~\ref{su:thl:perimeter} this changes the term
$F(r)\nu\cdot\omega$ in the integrand to
\[
 \left(F(r)+\sum_{\ell>r}w_\ell/\ell\right)\nu\cdot\omega
\]
and subtracts $\pi p\sum_\ell w_\ell(1-65\ell^2)$ from the
score $\mathcal B$. All other occurrences of $F$ are unchanged.

For the five comparisons, use the parameter vectors below
and take $z_3=8\kappa$. The coefficients $c_i$ of the exterior
test, the four parameters of the interior polynomial and the
threshold $2.80$ for $A_\kappa$ are as in
the first range, except that comparison $1$ uses
\[
\begin{aligned}
 10^5(c_1,c_2,c_3)&=(12469,1287,1),\\
 10^5(b_0,u,w,v)&=(47922,24910,18352,13031).
\end{aligned}
\]
We retain all five comparisons, shifting the common endpoint from $1.215$ to $1.210$ and taking
\[
\begin{aligned}
 (R)_j&=(3.60,5.50,5.50,6.60,6.60),\\
 (\tau)_j&=(1.07,1.09,1.09,0.90,0.90),\\
 (\kappa)_j&=(0.70,0.78,0.70,0.74,0.70),\\
 (z_1/\kappa)_j&=(1.756,1.790,1.749,1.895,1.846),\\
 (z_2/\kappa)_j&=(5.700,7.750,5.700,7.100,5.700).
\end{aligned}
\]
The alternatives for $A_\kappa$ still cover all cases by
monotonicity. For $j=1,\ldots,4$ the preceding projection
estimates give $\operatorname{diam}E<R$. Since $\tau R<6$,
the comparison of Lemma~\ref{bd:adv:hull} permits $\gamma=0$.

For comparison $0$ use the delay $t_0=0.61$ in the proof of
Lemma~\ref{su:thl:exterior}. In every comparison the estimate
$a\ge0.25$ of Lemma~\ref{su:thp:curvature} gives
$-15.3<H<17.1$, so $m=18$ suffices in \eqref{mid:time}.
Thus $\tau t_0<1$ and $3.78(1+18t_0)+3t_0^2<54/\tau^2$.
With the same form of the curvature cost, the coefficients become
\[
\begin{aligned}
 10^9(C_0)_j&=(975979317,932625609,972988756,933444296,975325627),\\
 10^9(C_1)_j&=(382607379,382584205,381364756,369789595,385769546),\\
 10^9(C_2)_j&=(19131808,11275265,18250736,14021408,17495076),\\
 10^9(C_3)_j&=(1367090,1576633,1367090,1311868,1367090).
\end{aligned}
\]

We retain the curvature intervals, the nine Fourier frequencies
and the angular estimate of Lemmas~\ref{su:thp:signed} and~\ref{su:thl:perimeter}.
In comparison $0$ the tail conditions are those of the first comparison of
Lemma~\ref{su:thl:perimeter}. In the other four comparisons $R>D$. Thus no tail test is needed and $F(R)$ and $T(R)$ are free.
Here $T(r)$ denotes the radial profile of the vector field.
For each $j$ minimize the largest upper score over the following
unknowns at each exponent knot, taken in $10^{-9}\mathbb Z\cap[-1,1]$,
\[
 A,c,\ (T(i/20))_{i=0}^{20R},\
 (\beta_i)_{i=1}^{32},\ (\mu_i)_{i=1}^{32},\
 (g_i)_{i=1}^{9},\ F(R),\ (\alpha_i)_{i=1}^{32},\ \eta .
\]
Unused entries vanish. We interpolate linearly at
$a=1-k/8192$ with knots
\[
 k=5324,5337,5347,5357,5367,5377,5387,5397,5407 .
\]
These cover $[0.34,0.35]$ and lie in $[0.3398,0.3502]$ in
the variable $a$.

In addition to the coefficient bounds of Lemma~\ref{su:thl:perimeter} we impose $|\partial_a A|\le1$ and $|\partial_a\beta|\le0.2$ in every
comparison. Positivity of $A+p(3+a)\beta/2$, checked in each case, allows us to set the energy gap
to zero. For comparison $0$ we keep the four sign tests
of that lemma with margin $10^{-4}$, since the same second
derivative bounds $50,184$ apply in $a,r$. In particular on
$3.6\le r\le20$,
\[
 |W''(r)|\le\frac{0.86}{3.6^2}+1.4b+0.04
                     +0.45(2+20.1\cdot20)<184,\qquad b=\frac{15}{8\pi}.
\]
To bound the score we subdivide each interval between successive knots with step $\Delta=4/8192$
in $a$, shortening the final step when necessary.

For $0.26\le a\le0.34$ adjoin the four variables $w_\ell$
with $\sum_\ell w_\ell\le0.2$, move the outer curvature
endpoints to $-18,18$ and use instead the knots
\[
 k\in\{5406\}\cup\{5407+16i:0\le i\le41\}.
\]
The same slope bounds and tail tests apply. In particular
$A(1-a)(2-a)<0.91$. Use step $1/500$ in $r$ on the tails.

All ten comparisons use $0.259<a<0.351$ and $3.6\le R\le6.6$.
Bounds on the absolute values and first two derivatives of
$B_a$, $Q=B_a/t_s$ and $R^a/a$ are, respectively,
\[
 (3.5,16,125),\qquad(0.8,0.55,1),\qquad(6.5,17,145).
\]
To obtain these estimates, write $(1-\sigma^{-a})/a=\int_0^{\log\sigma}e^{-av}\,dv$ in $Q$. The first two logarithmic derivatives of
the integrand, including the prefactor, have absolute values below $0.64,0.73$.
For $B_a$ they are bounded by $4.28,15.65$, and for $R^a/a$
by $2.59,14.91$. All three functions decrease, giving the
stated bounds at the lower endpoint in $a$. Consequently
the first and second derivatives of $B_a-Qd-R^a/a$
are bounded in absolute value by $34,271$ and those of
$(3+a)B_a+Q(2-h-(1+a)d)$ by $70,480$.
The added terms are affine before taking positive parts and the
quadratic term in $\alpha$ is convex. Splitting at $r=1$ and
using $\log R<1.89$ above it gives
\[
 \int_0^R\sup_a r^a(\log^2r+2|\log r|)\,dr<82,\qquad
 \int_0^R\sup_a r^{a-1}(0.2\log^2r+0.4|\log r|)\,dr<39 .
\]
Thus the interpolation cost is at most $3400\Delta^2/8$, since
\[
 V_0[0.7\cdot271+68+0.63(0.2\cdot480+0.4\cdot70)]
           +2\pi\cdot1.26(82+2\cdot39)<3400.
\]

For the quadrature we take angular step $1/2048$, radial step $1/1800$ and $r_0=1/20$.
Above $r_0$ the integral bound for the absolute second
radial derivative on the open pieces becomes
\[
\begin{aligned}
 &r_0^{-0.741}+bR+0.02R^2+0.5(R/5+R^2/2)\\
 &\qquad +4+0.4R+0.2\cdot0.741r_0^{-1.741}
                       +0.08b\kappa R<60 .
\end{aligned}
\]
For $a\ge0.34$ in the first range use $r=r_0x^6$ on
the first piece. As in Lemma~\ref{su:thl:perimeter},
$|F|<11$, $r|W|<0.36$, $r^2|W'|<0.24$ and $6a>2$ give
a bound of $23$ including the Jacobian and the surface term.
In the second range write $r=r_0 x^8$, $J=8r_0 x^7$
and $v=\nu\cdot\omega$. The smooth part before
truncation and multiplication by $J$ is
\[
 f(r)=(F(r)+hT'(0+)r)v-2T'(0+)v^2-\mu r^2-2b\alpha r e^{-\kappa r}.
\]
The coefficient bounds give $|F|<9$, $r|F'|<0.33$,
$r^2|F''|<0.25$ by the formula $F'=-W$. Hence
$|f|<11$, $r|f'|<0.61$, $r^2|f''|<0.26$. The integral of
$|(Jf)''|$ in $x$ is bounded by
\[
 (8r_0/6)(42\cdot11+168\cdot0.61+64\cdot0.26)<42 .
\]
The singular term $-\beta r^{a-1}J$ costs at most
$8|\beta|r_0^a(8a-1)<2$, since $8a>2$.
At each of the four jumps the trapezoidal rule uses the two one-sided values
separately. Integration of the second derivative on each open interval bounds the
contribution of the new terms by $56\sum_\ell w_\ell/(20\ell)^{1/4}<56$. Thus $0.000090$
suffices for the angular integral, since
\[
 \frac{4\pi}{8}\left(\frac{60+42+2+56}{1800^2}
                         +\frac{2.4R}{2048^2}\right)<0.000090.
\]
We use the same integer quadratic sums as in
Lemma~\ref{su:thl:perimeter}. With the two common allowances
the largest of the ten minimized upper scores is less than
$-10^{-5}$. This excludes every $1.200\le p<\sigma$.
\end{proof}

\subsection{Solid angles at a boundary point}
For a regular boundary point $x$ define
\[
 \chi_x(r,\omega)=\mathbf1_E(x-r\omega),\qquad
 A_x(r)=\frac1{2\pi}\int_{\mathbb S^2}\chi_x(r,\omega)\,d\omega.
\]
Thus a hemisphere has mass one. We need bounds at almost
every radius since the radial coefficients in the boundary integral can
change sign within the range of integration.
Let $0<a\le0.35$ and let $E$ be a minimizer
tied with $B$ at the crossing, in the normalization $|E|=V_0$,
with $0\le d\le0.26$. Put $\kappa=4\pi t_s/D_s(B)$.
The function $a t_s=(\sigma-1)a/(1-\sigma^{-a})$ increases.
At $a=0.35$ we have $t_s<3.346$ by integer powers, so
$a t_s<1.1711$ throughout.
For $v=|A|/V_0\le1$, scaling to volume $V_0$ and using
rearrangement give
\begin{equation}\label{ang:dens:F}
 P(A)+\kappa D_s(A)\ge 4\pi(v^{2/3}+t_s v^{1+a/3}).
\end{equation}
Here we have used the minimality of the ball for the normalized functional at every
coupling between $0$ and $t_s$, in particular at $t_s v^{(1+a)/3}$.

Fix $x\in\partial E$. For either $A=E\cap B_r(x)$ or
$A=B_r(x)\setminus E$ put $m=m(r)=|A|$, $P_r=P(E;B_r(x))$.
All estimates involving $m'$ hold at almost every radius.
In particular, $P(A)=P_r+m'$ and $Z=m'/(2\pi r^2)$ equals either
$A_x(r)$ or $2-A_x(r)$.

\begin{lemma}\label{ang:dens:cap}
For $0<r\le1/2$ and $0<a\le0.35$ both phases satisfy
\begin{equation}\label{ang:dens:ret}
 P_r-m'+\kappa D_s(A)\le 3(t_s+1.072)m.
\end{equation}
\end{lemma}
\begin{proof}
Here $v=m/V_0\le1/8$. In the first case apply \eqref{ang:dens:F} to
$E\setminus A$ and retain the interaction inside $A$ in the
energy difference. This gives
\[
 \frac{P_r-m'+\kappa D_s(A)}{4\pi}
 \le 1-(1-v)^{2/3}+t_s[1-(1-v)^{1+a/3}]
 \le v(t_s+0.6814+a t_s/3).
\]
The last step follows by bounding the convex function $1-(1-v)^{2/3}$ on $[0,1/8]$ by its chord. The chord has slope at most $0.6814$
and $0.6814+1.1711/3<1.072$.

In the second case let $b=1+v$, $\gamma=(1+a)/3$. We compare with $b^{-1/3}(E\cup A)$. Before contraction the increase in interaction is at most \[
 D_s(E\cup A)-D_s(E)
 =\int_A\int_{E\cup A}|y-z|^{-s}\,dy\,dz-D_s(A)
 \le \frac{4\pi}{a}b^{a/3}m-D_s(A).
\]
Multiplying the comparison by $b^{2/3}$, using $\kappa D_s(E)/(4\pi)=t_s-d$ and applying rearrangement to the
remaining $(1-b^{-\gamma})D_s(A)$, we obtain \begin{align*}
 \frac{P_r-m'+\kappa D_s(A)}{4\pi}
 &\le 1-b^{2/3}+d(1-b^{-\gamma})\\
 &\quad+t_s\left[b^{-\gamma}-b^{2/3}
       +L v b^{-1/3}+(1-b^{-\gamma})v^{1+a/3}\right],
 \quad L=\frac{2(1+a)(3+a)}{3\cdot2^a}.
\end{align*}
By convexity $b^{-\gamma}-b^{2/3}\le-(1+a/3)v b^{-\gamma}$.
Hence the bracket divided by $v$ is at most
\[
 1+(L-2)b^{-1/3}+2(b^{-1/3}-b^{-\gamma})-a b^{-\gamma}/3.
\]
We have $L\le2+1.30a$ by $2^a\ge1+0.69a$,
$2(b^{-1/3}-b^{-\gamma})\le(2a/3)\log(9/8)<0.08a$,
$b^{-\gamma}>0.94$ and $(2/3)b^{-1/3}>0.64$. The claimed
bound follows since
$-0.64+0.26\cdot0.45+1.18(1.30+0.08-0.94/3)<1.072$.
\end{proof}

\begin{lemma}\label{ang:dens:uniform}
For $0<r\le R\le1/2$ both phases satisfy
\[
 Z\ge\min\{\ell(R)^2 f(R\ell(R)),f(R)\},
\]
where
\[
 f(u)=1-u(1.10+1.17\log(1/u)),
\quad
 \ell(R)=\frac12-\frac R8[1.10+1.17(\log(2/R)+1/2)] .
\]
In particular, if $0<r\le i/10$ and $1\le i\le5$, then
\[
 Z(r)\ge 10^{-3}(149,103,75,56,43)_i
\]
for almost every such $r$.
\end{lemma}
\begin{proof}
Write $u=(m/V_0)^{1/3}\in(0,r]$. By \eqref{ang:dens:F} and
\eqref{ang:dens:ret},
\[
 2(u/r)^2u'=Z\ge (u/r)^2
 [1-u(1.10+t_s(1-u^a))]\ge(u/r)^2 f(u).
\]
To see this, note that $u\le1/2$ and that $(1-e^{-x})/x$ decreases for $x>0$, whence \[
 \frac{t_s(1-u^a)}{\log(1/u)}
 \le \frac{\sigma-1}{\log\sigma}<1.17.
\]
The function $f$ is decreasing and positive up to $1/2$.
On each component of $\{r:u(r)<r/2\}$ we have
$u'\ge f(r/2)/2$. Integrating from the left endpoint, where
$u=r/2$, gives $u(r)\ge r\ell(r)$, also valid off these
components. Thus $z=u/r\in[\ell(R),1]$. The function $z^2 f(Rz)$
attains its minimum on this interval at an endpoint, since its
derivative divided by $z$ equals
$2-Rz(2.13+3.51\log(1/(Rz)))$, decreasing there. This proves the
estimate. The five bounds follow by substitution, for instance using
the series for $2\operatorname{arctanh}((x-1)/(x+1))=\log x$
with a geometric bound on the tail.
\end{proof}

The following local estimate treats both phases and all exponents.
Its scaling gives the required curvature estimate in a single step.

\begin{lemma}\label{ang:dens:surface}
Suppose $P_r\le U m'+Cm$, $U>0$, $C\ge0$, and
$|H|\le4\sqrt B$ on $\partial E\cap B_r(x)$. If $0<K\le B\le2K$
and
\begin{equation}\label{ang:dens:admissible}
 \frac{(1+Kr^2)C}{6}\le
 \min\left\{\frac{K-(B-K)Br^2}{\sqrt B},\,\sqrt{2K-B}\right\},
\end{equation}
then
\begin{equation}\label{ang:dens:basic}
 Z\ge\frac1{2(1+Kr^2)(U+Cr/3)}.
\end{equation}
For $K=B=h^2/16$ the condition reduces to
$2(1+Kr^2)C/3\le h$.
If $|H|\le4L\sqrt B$ with $L\ge1$, it suffices to replace $r$
by $Lr$ in \eqref{ang:dens:admissible} and on the right
of \eqref{ang:dens:basic}.
\end{lemma}
\begin{proof}
Write $z=y-x$, $t=|z|^2/r^2$, $w=z\cdot\nu/|z|^2$ and
integrate on $\partial E\cap B_r(x)$. The divergence theorem
gives $3m=rm'\pm r^2\int tw\,dS$. Thus
\[
 \frac{P_r}{2\pi r^2}\le (U+Cr/3)Z\pm\frac{C}{6\pi}\int tw\,dS .
\]
Put $\alpha=(B-K)r^2$, $g(t)=(1-t)_+(1+\alpha t)$. Integrating
the surface divergence of $z|z|^{-2}g(t)$ gives
\[
 \frac12=\frac1{4\pi}\int\left[
 -\frac{2g'(t)}{r^2}+H g(t)w-2(1+\alpha t^2)w^2\right]dS .
\]
Here $g-tg'=1+\alpha t^2$ for $0<t<1$, the outer flux vanishes and the inner conormal flux tends to $-2\pi$.

We subtract $2(1+Kr^2)/r^2$ in the integrand and estimate the resulting correction by the
perimeter bound above. With
$\lambda=(1+Kr^2)C/(6\sqrt B)$ the linear term in $w$ is
at most $4\sqrt B(g+\lambda t)|w|$. Completing the square
against $-2w^2$, it suffices that
\[
 (g(t)+\lambda t)^2\le
 \frac{1+Kr^2+g'(t)}{Br^2}=1-\frac{2(B-K)}B t.
\]
The right side minus the left side, divided by $t$, equals
\[
 2(1-\lambda-\alpha)-2(B-K)/B
    +2\alpha t-t(1-\lambda-\alpha+\alpha t)^2 .
\]
The two conditions in \eqref{ang:dens:admissible} say precisely
that this cubic is nonnegative at zero and one. The first also
gives $1-\lambda-\alpha\ge(B-K)/B\ge0$, so it is concave.
Finally replace $(B,K)$ by $(L^2B,L^2K)$, observing that the
right side of \eqref{ang:dens:admissible} gains a factor $L$
relative to its value at $Lr$.
\end{proof}

\begin{lemma}\label{ang:dens:strong}\label{ang:angular:curv}
For $0.26\le a\le0.35$ we have $-10<H<12$ and
$\eta(r)\le A_x(r)\le2-\eta(r)$ almost everywhere. Write
\[
 Z_{R,K,U,C}(r)=
 \frac{\mathbf1_{\{r\le R\}}}{2(1+Kr^2)(U+Cr/3)}.
\]
We can take the maximum of $0.043\,\mathbf1_{\{r\le1/2\}}$,
$Z_{0.16,19,1,17}$ and the five functions $Z_{R_i,K_i,U_i,C_i}$
with
\[
\begin{aligned}
 (R_i)&=(0.10,0.20,0.30,0.40,0.47),\qquad (K_i)=(7,7,8,9,9),\\
 (U_i)&=(1.011,1.05,1.14,1.28,1.90),\\
 (C_i)&=(11.25,9.45,8.10,7.20,6).
\end{aligned}
\]
For $a\ge0.28$ one may also include $Z_{1/6,16,1,16}$.
\end{lemma}
\begin{proof}
We first prove $P_r\le U_i m'+C_i m$ for all five choices.
Averaging the directional BV translation bound gives $\operatorname{Av}_\omega|A\cap(A+\rho\omega)|
\ge(m-\rho P(A)/4)_+$, since the mean absolute
normal component is $1/2$ and the intersection loses half the measure of the symmetric
difference.
Radial integration yields
\[
 \kappa D_s(A)\ge K_a m(4m/P(A))^a,\qquad K_a=(3+a)t_s/2^a.
\]
Minimizing over $P(A)/m$ gives for $0<\varepsilon<1$
\[
 \kappa D_s(A)+\varepsilon P(A)
 \ge m(1+a)K_a\left(\frac{4\varepsilon}{aK_a}\right)^{a/(1+a)}.
\]
Since $P(A)=P_r+m'$, \eqref{ang:dens:ret} gives
$P_r\le U m'+Cm$ with
\[
 U=\frac{1+\varepsilon}{1-\varepsilon},\qquad
 C=\frac{3.216+t_s[3-\Phi(a)(4\varepsilon/(aK_a))^{a/(1+a)}]}
         {1-\varepsilon},\qquad
 \Phi(a)=(1+a)(3+a)2^{-a}.
\]

We have $3.34<t_s<4.459$ by integer powers.
The logarithmic derivative of $aK_a$ is at most
$\log\sigma+1/3-\log2<0$, using
$1-e^{-a\log\sigma}\le a\log\sigma$. Hence
$aK_a\le0.26\cdot4.459\cdot3.26/1.197<3.165$.
For $\varepsilon$ equal to any of
$0.005468,0.024,0.065,0.1227,0.31$, put
$q=4\varepsilon/3.165$ and $G(a)=\Phi(a)q^{a/(1+a)}$.
For every $0<q\le0.4$, $G$ is strictly convex in $1-\sigma^{-a}$
throughout $[0,0.35]$. Indeed
\[
 (\log G)''=\frac{-2\log q-(1+a)-(1+a)^3/(3+a)^2}{(1+a)^3}
 >\frac{1.8-1.35-1.35^3/9}{1.35^3}>0.07 .
\]
Consequently
$(G''+G'\log\sigma)/G\ge(\log G)''-(\log\sigma)^2/4>0$.
Since $G(0)=3$, comparison of secant slopes shows that
$t_s(3-G(a))=(\sigma-1)(3-G(a))/(1-\sigma^{-a})$ decreases. Thus
\[
 C\le \frac{3.216+4.459\,(3-G(0.26))_+}{1-\varepsilon}.
\]
Since $\Phi(0.26)>3.43$ by taking fiftieth powers,
$U\le U_i$ and $C\le C_i$ reduce to the rational comparisons
\[
 1+\varepsilon\le(1-\varepsilon)U_i,\qquad
 3.43^{63}q^{13}>
 \left(3-\frac{(1-\varepsilon)C_i-3.216}{4.459}\right)^{63}.
\]
They hold by substitution for all five indices.
Condition
\eqref{ang:dens:admissible} holds for $B=9$, $K=K_i$ and
$C=C_i$ up to $r=R_i$. The two sides vary monotonically in opposite directions, so we need only compare
their squares at the right endpoints.

Take $L=\max(1,\|H\|_\infty/12)$ and let
$\zeta=\max_i Z_{R_i,K_i,U_i,C_i}$. By
Lemma~\ref{ang:dens:surface} the density of either phase
is at least $\zeta(Lr)$. Put
\[
 W(a)=a\int_0^{1/2}\zeta(r)(r^{a-1}-r^2)\,dr .
\]
The same moment for $\zeta(Lr)$ is at least $L^{-a}W(a)$ by
dilation. The potential at $x$ is therefore at least
$2\pi L^{-a}W(a)/a$. Subtracting one from the kernel when
comparing with $B_1(x)$ gives by equality of volumes
\[
 \frac{4\pi}a-\int_E |x-y|^{-s}\,dy
 \ge 2\pi\int_0^{1/2}\zeta(Lr)(r^{a-1}-r^2)\,dr
 \ge \frac{2\pi}a L^{-a}W(a).
\]
The same upper bound applies to both $H$ and $2-H$. To see this, use the concavity of $(1+a)2^{-a}$
to obtain \[
 \frac{(1+a)2^{-a}-1}{a}\le
 \frac{1.26\cdot2^{-0.26}-1}{0.26}<0.205
\] by taking fiftieth powers. Thus
\[
 t_s(2\Phi(a)-6-2a)+(1+a)d
 \le 2\cdot1.1711\cdot3.35\cdot0.205+1.35\cdot0.26<2 .
\]
Hence the Euler equation
$H=2+(3+a)t_s-(1+a)d-\kappa\int_E |x-y|^{-s}\,dy$,
with $2\pi\kappa/a=t_s\Phi(a)$, gives
\[
 \max\{H,2-H\}\le 2+t_s(3+a-\Phi(a)L^{-a}W(a)).
\]
The right side increases by at most $3(L-1)$ from its value at
one, since $1-L^{-a}\le a(L-1)$, $\Phi<4$ and $W\le1/2$.
Thus if
\begin{equation}\label{ang:dens:threshold}
 \Phi(a)W(a)>3+a-10/t_s ,
\end{equation}
then $L>1$ would imply $\|H\|_\infty<12L$. We obtain $L=1$
and $-10<H<12$.

It suffices to test \eqref{ang:dens:threshold} at $a=0.26$.
Since $(1/t_s)'=\sigma^{-a}\log\sigma/(\sigma-1)>0.7$,
the derivative on the right is below $-6$. On the left,
integration by parts gives
\[
 W(a)=\int_{(0,1/2]}(r^a-ar^3/3)\,d(-\zeta)(r),\qquad
 |W'(a)|\le\frac1{2\mathrm e a}+\frac1{48}<0.73.
\]
Here $-d\zeta$ has mass at most $1/2$. Since $\Phi$ is
increasing, $(\Phi W)'>-3$.

On any interval $[x,y]$ with $\zeta\ge1/(2P)$,
$P(r)=\sum_{k=0}^3 p_kr^k>0$, weighted Cauchy--Schwarz gives
\begin{equation*}
 a\int_x^y \zeta(r)r^{a-1}\,dr
 \ge\frac{(y^a-x^a)^2}
 {2\displaystyle\sum_{k=0}^3\frac{a p_k}{a+k}
                (y^{a+k}-x^{a+k})}.
\end{equation*}
Take successive endpoints $0,0.06,0.20,0.40$ and
$P(r)=(1+K_i r^2)(U_i+C_ir/3)$ with $i=1,2,4$.
At $a=13/50$ the three contributions exceed
$0.2267,0.0553,0.0180$. At the three nonzero endpoints we have $\lfloor 10^5r^{13/50}\rfloor=48119,65806,78801$, respectively, by taking fiftieth powers.
We use lower bounds for the differences in the numerator and upper bounds for those
in the denominator. Thus
\[
 W(0.26)>0.300-0.26\cdot0.40^3/6>0.297 .
\]
Now $3.26-10/4.459<3.43\cdot0.297$, proving
\eqref{ang:dens:threshold} and the five density bounds.

The constant $0.043$ follows from Lemma~\ref{ang:dens:uniform}.
By \eqref{ang:dens:ret} we may also take $U=1$, $C=17$,
or $C=16$ if $a\ge0.28$ since $t_{2.72}<4.15$. In
Lemma~\ref{ang:dens:surface} use $B=K=19$ up to $r=0.16$
or $B=K=16$ up to $r=1/6$, respectively.
\end{proof}

\begin{lemma}\label{ang:lem:cost}
Suppose $0\le\rho\le1$ on $\mathbb S^2$ and
$\eta\le\int\rho\,d\omega/(2\pi)\le2-\eta$, with $0\le\eta\le1$.
For $u\ge\sqrt{b_1^2+b_2^2}$,
\[
 \int_{\mathbb S^2}(c+b_1\omega_1+b_2\omega_2)\rho\,
 \frac{d\omega}{2\pi}
 \le c+\frac u2+\int_0^{1-\eta}(|c|-ut)_+\,dt .
\]
Equality is attained by a spherical cap if $u=\sqrt{b_1^2+b_2^2}$.
\end{lemma}
\begin{proof}
Project onto the direction of the linear part. At fixed mass $z$
the largest first moment is $\int_{1-z}^1 t\,dt=z(2-z)/2$.
It is nonnegative. Hence we may replace the length of the
linear part by $u$. In maximizing $cz+uz(2-z)/2$ on
$[\eta,2-\eta]$, write $z=1\pm t$, $0\le t\le1-\eta$.
The larger of the two values is $c+u/2+|c|t-ut^2/2$.
Integrating the positive part of its derivative gives the
asserted maximum, including $u=0$.
\end{proof}

\subsection{Boundary comparisons and exclusion of ties}\label{ang:sec4}
In the comparisons of Section~\ref{su:sec6} we now constrain
the angular mass at each radius before radial integration.

For $x\in\partial E$ we use coordinates in which $\omega_1=\nu\cdot
\omega$ and $x=Y\nu+Z e_2$ with $e_2\perp\nu$ a unit vector,
$Z\ge0$ and $\omega_2=e_2\cdot\omega$. Set $S=Y^2+Z^2$ and
$h=H(x)$. In this subsection
\[
 \langle f\rangle=\frac1{4\pi}\int_{\partial E} f\,dS,\qquad
 \mathcal J(F)=\int_0^{R_0}\int_{\mathbb S^2}F\,d\omega\,dr ,
\]
where $R_0$ is an upper bound on the diameter. We write
$\chi=\chi_x(r,\omega)$.

Divide $[0.26,0.35]$ at $0.28,0.30,0.32,0.34$. For each of
these five intervals use the following $33$ rectangles in $(d,j)$.
Write $\mathbf u^\circ=(u_0,\ldots,u_7)$ and set
\[
  d_-=u_{i-1}/1000,\quad d_+=u_i/1000,\quad
  J_*=(303,233,157,109,83,71,70)_i,\quad 1\le i\le7.
\]
On $[d_-,d_+]$ cut $[0,J_*]$ at $3,8,15$ for $i\le4$,
at $4,9,15$ for $i=5,6$, and at $3,4,7,11,17$ for $i=7$.
For the last three rectangles take $0\le j\le3$ and split
$[0.10,0.20]$ at $0.14,0.17$. For $D,M$ at $d_+$ we use the corresponding part of Lemma~\ref{bd:geom:limits}, taking the least bounds valid
up to the upper endpoint in $j$. In particular for the last three rectangles one may use
$J=3$ if $a\le0.34$ and $J=8,6,6$, respectively, otherwise.

\begin{numericallemma}\label{ang:lem:polar}
On each of the five exponent intervals covering $0.26\le a\le0.35$,
a tied minimizer with $d>0$ cannot lie in any of the corresponding
$33$ rectangles.
\end{numericallemma}
\begin{proof}
We use the integrand of \eqref{cl:ex:score} and the $58$-component family of Lemma~\ref{cl:ex:cross}. Let $R_0,M_0$ denote the
preceding bounds on $D,M$. As in Section~$K_{a,d,j}$, we form \ref{su:sec6} with support in $|x-r\omega|\le M_0$ and the four
prescribed moments \eqref{su:mc:vol}. We also impose the angular mass bounds of Lemma~\ref{ang:dens:strong} valid on
the whole exponent interval $[a_0,a_1]$ and include the fixed radial term with coefficient
one. In the notation
of \eqref{num:feasible} the numerical comparison on each box $P$ is
\begin{equation}\label{ang:twod:min}
 \max_{(a,d,j)\in P}\ \min_g\
 \max_{(Y,Z,v)\in K_{a,d,j}}
 \big(A/p+B'+g\cdot v\big)<-2\cdot10^{-6}.
\end{equation}
Here $g$ is common to the entire boundary. Of the $58$ entries
the first six specify the rectangle and the two size bounds.
The other $52$ lie in $[-30,30]$, subject to $|x_i|\le1$ and
nonnegativity of the multiplier in \eqref{cl:ex:over}.
Thus \eqref{num:dual} expresses the left side as a single maximum
over at most $53$ points of the same fibre and their convex
weights, together with $(a,d,j)$. For the upper estimate use
coefficients affine in $a$ with admissible values at both ends.
At fixed $a$ these fill exactly the same box, since one can
take the two vectors equal.

One can enlarge $R_0,M_0$ in steps of $0.001$ up to $5.2,4$,
respectively, extending the density by zero. The degree four
Bernstein part of $L$ on an enlarged interval restricts to one
with the same coefficient bounds on $[0,R_0]$. This follows because subdivision takes convex combinations of the coefficients $0,p_1,\ldots,p_4$
and preserves the initial zero.
The four local multipliers in $[-200,200]^4$ estimate the vertex
integrals as in Lemma~\ref{num:moment}. Use the nine
biquadratic controls in $(d,j)$ and the quartic Bernstein
estimate in $a$ of Lemma~\ref{su:mc:two}. On each spatial square
freeze a density with the prescribed moments at the point being
estimated.

Write
$z=(2\pi)^{-1}\int_{\mathbb S^2}\chi_x(r,\omega)\,d\omega$.
For a cell of right endpoint $t$ use a nonnegative lower
bound $\delta$ on $\eta(t)$ of Lemma~\ref{ang:dens:strong}.
For $a_0=0.26$ use the bounds with $i=2,3,4$ and the
constant bound through $0.50$. For $a_0=0.28$ include also
$Z_{1/6,16,1,16}$. For $a_0=0.30,0.32$ use only this last
bound. For $a_0=0.34$ even $\delta=0$ suffices.
As each bound is nonincreasing,
$\delta\le z\le2-\delta$ almost everywhere in the cell.
With $L=(b^2+e^2)^{1/2}$, replacing the density by a
spherical cap of fixed area gives the upper bound
\begin{equation}\label{ang:cap:maximum}
 \max_{\delta\le z\le2-\delta}
 \bigl(cz+Lz(2-z)/2\bigr)
  =\mathcal C(c,b,e)-\int_{1-\delta}^1(|c|-Lt)_+\,dt,
\end{equation}
by Lemma~\ref{ang:lem:cost}, with $\mathcal C$ the unrestricted
maximum. As a supremum of linear forms, the constrained maximum is convex and $2$-Lipschitz in
$(c,b,e)$ with respect to the sum norm. It
increases with $L$ since $z(2-z)\ge0$. Thus the same Bernstein
and norm bounds as in Lemma~\ref{su:mc:two} apply, including
the absolute allowance $10^{-76}$ for underflow. Either maximize
the quadratic directly, including $L=0$, or subtract a lower
bound on the last integral. Freezing the density preserves the
mass restriction at every vertex of the spatial square.

We allow powers down to $a_0-1\ge-0.74$. Put
$\alpha=3t_s/(2\pi B_a)$. For $0\le n\le4$ use
\[
 L_n=4\pi a_0^{-n-1}+V_0
 \ge \mathcal J\!\left(
     \sup_{a_0\le a\le a_1} r^{a-1}\frac{|\log r|^n}{n!}\chi_x
                         \right).
\]
This follows by splitting at $r=1$ and using $|\log r|^n/n!\le r$ for $r\ge1$.
Thus, in the pure second derivative estimates of
Lemma~\ref{su:mc:two}, a cubic interior control of
$\mathcal J(\alpha r^{a-1}\chi_x)$ at endpoint $b\in\{a_0,a_1\}$ lies in
$[-e,4\pi\alpha(b)/b+e]$, where $\Delta=a_1-a_0$ and
\[
 e=\frac{\Delta}{3}
       \bigl(L_1\alpha(b)+L_0|\alpha'(b)|\bigr)
    +\frac{\Delta^4}{12}\sum_{i=0}^4 L_{4-i}
           \sup_{[a_0,a_1]}\frac{|\alpha^{(i)}|}{i!} .
\]
This follows from the product rule in the Hermite enclosure.
For $a_0=0.30,0.32$ one may replace all $L_n$ by
$420\cdot4\pi+V_0$, and for $a_0=0.34$ by $230\cdot4\pi+V_0$.

Truncate at $2^{-m}$ with $m=195,184,166,166,144$ in
increasing order of $a_0$. By the coefficient bounds in
Lemma~\ref{su:mc:two} and $\alpha<2$, the omitted contribution
in absolute value is bounded by
\[
  4\pi\cdot10^6\int_0^{2^{-m}}(r^{-1/2}+r^{a-1})\,dr
  \le4\pi\cdot10^6\,2^{-m a_0}(1/128+1/a_0)<10^{-7}.
\]
Here $m(1/2-a_0)\ge8$ and the last comparisons follow by
integer powers with $\pi<3.142$. Including the interpolation errors, the vertex estimates give upper bounds below $-3\cdot10^{-6}$
on all $5\cdot33$ rectangles before the omitted interval is restored. This proves \eqref{ang:twod:min} and contradicts
\eqref{cl:ex:score}.
\end{proof}

\begin{numericallemma}\label{ang:lem:eight}
For a tied minimizer, none of the following eight conditions can
hold on any of the indicated exponent intervals,
\[
 d\in I_i,\qquad j\in K_i,\qquad
 1000D\le D_i,\qquad 1000M\le M_i\qquad(1\le i\le8).
\]
For every exponent interval the first six rectangles are given by
\[
\begin{aligned}
 I_1&=[0.10,0.14],\quad I_2=[0.14,0.17],\quad I_3=I_4=[0.17,0.20],\\
 I_5&=I_6=[0.10,0.20],\quad K_1=K_2=[3,6],\\
 K_3&=[3,5.5],\quad K_4=[5.5,6],\quad K_5=[6,8],\quad K_6=[8,10].
\end{aligned}
\]
In all cases $I_8=[0.15,0.20]$.

\noindent\textup{(i)} For $0.34\le a\le0.35$ take
\[
 I_7=[0.10,0.20],\qquad K_7=[9.98,12.10],\qquad K_8=[12,20],
\]
and, in order of increasing index,
\[
\begin{aligned}
 (D_i)&=(4178,4500,4861,4861,4880,4904,4930,4930),\\
 (M_i)&=(2567,2821,3073,3073,3094,3110,3132,3132).
\end{aligned}
\]

\noindent\textup{(ii)} For $0.26\le a\le0.28$ use
\[
 I_7=[0.12,0.20],\qquad K_7=[10,12],\qquad K_8=[12,20.6],
\]
with
\[
\begin{aligned}
 (D_i)&=(4245,4575,4940,4940,4976,4976,4971,5010),\\
 (M_i)&=(2633,2895,3142,3148,3176,3176,3174,3205).
\end{aligned}
\]
For each of $[0.28,0.30]$ and $[0.30,0.34]$ use
\[
 I_7=[0.10,0.20],\qquad K_7=[9.98,12.1],\qquad K_8=[12,20.1],
\]
with
\[
\begin{aligned}
 (D_i)&=(4224,4548,4910,4910,4944,4944,4978,4978),\\
 (M_i)&=(2616,2872,3125,3125,3151,3151,3182,3182).
\end{aligned}
\]
\end{numericallemma}
\begin{proof}
We now impose the density constraint in the identities of Lemmas~\ref{su:mc:identity}--\ref{su:scd:furthest}. Put $h=H(x)$.
For each choice of global coefficients in that construction
we have
\begin{equation}\label{ang:eq:av}
 \left\langle A/p+B'+
 \mathcal J[(C+D_1\omega_1+D_2\omega_2-\Lambda\omega_1^2)\chi]
 \right\rangle=0 .
\end{equation}
Here $B'$ denotes the term called $B$ in \eqref{su:mc:average},
and we include the extra field $S(x-y)\xi(|x-y|)$ of
Lemma~\ref{su:scd:exclude}. Its integral vanishes by surface
divergence. As in Lemma~\ref{su:scd:furthest}, the coefficients of
$\xi$ can have either sign.
In group \textup{(ii)} alone, we
add to the expression inside the average in \eqref{ang:eq:av} the term
\begin{equation}\label{ang:eq:heat}
 -\pi\sum_\ell w_\ell(1-65\ell^2)
  +\mathcal J\left[\sum_{\ell>r}
               \frac{w_\ell}{\ell}\,\omega_1\chi\right],
 \qquad
 (w_\ell)_\ell=\frac1{1000}(35,30,20,12),
\end{equation}
where the lengths in Lemma~\ref{ang:per:heat} are in increasing
order. The resulting average is nonnegative, since the average
of \eqref{ang:eq:heat} is
\[
 \pi p\sum_\ell w_\ell
       \left(65\ell^2-\frac1\ell\int_0^\ell \delta(r)\,dr\right).
\]
For fixed $\chi$, \eqref{ang:eq:heat} is independent of $Y,Z,h$,
so the spatial interpolation errors do not change.

Take $R_0=D_i/1000$, $M_0=M_i/1000$. On the parameter box $P_i$
use the same moment set as in \eqref{ang:twod:min}, adjoining
$-10\le h\le12$ and the Euler constraint
\[
 \mathcal J(r^{a-1}\chi)=\frac{2\pi B_a}{3t_s}
       [2+(3+a)t_s-(1+a)d-h].
\]
Thus $K_{a,d,j}$ has five prescribed moments, with five local
multipliers. The support, $Z\ge0$, $S\le M_0^2$ and the mass
bounds of Lemma~\ref{ang:dens:strong} on the whole exponent
interval remain in force. Compactness follows from
Lemma~\ref{num:moment}.
For \textup{(i)} put $c=0$. For \textup{(ii)} take
$c=-\pi\sum_\ell w_\ell(1-65\ell^2)$ and include the integral
in \eqref{ang:eq:heat} with coefficient one. We bound
\begin{equation}\label{ang:three:finite}
 \max_{(a,d,j)\in P_i}\ \min_G\
 \max_{(Y,Z,h,v)\in K_{a,d,j}}
            \big(A/p+B'+c+G\cdot v\big),
\end{equation}
where $G\cdot v$ denotes the integral terms of
\eqref{ang:eq:av} and the indicated addition.
Use the $143$ fields of family $\mathrm I$ in
Lemma~\ref{su:scd:furthest}, with four global coefficient
vectors as cubic Bernstein coefficients on the exponent
interval. Their entries lie in $[-10^4,10^4]$. They are
independent of the spatial coordinates, including the choice
of sector.

This test has a geometric interpretation. At fixed
$(a,d,j)$ write the pointwise expression as
$b_0(X)+g\cdot b(X)$, with $X=(Y,Z,h,v)$, where $b_0$ is
zero in \textup{(i)} and the heat contribution in \textup{(ii)}.
The vector $g$ of $143$ field coefficients ranges over the
entire box, since the four Bernstein vectors may be equal.
By \eqref{num:dual} the inner two extrema are precisely
\[
 \max_{\substack{X_1,\ldots,X_{144}\in K_{a,d,j}\\
                  w_k\ge0,\ \sum_k w_k=1}}
 \left(\sum_k w_k b_0(X_k)
          -10^4\left\|\sum_k w_k b(X_k)\right\|_1\right).
\]
In particular, in \textup{(i)} negativity is equivalent to
separation of the convex hull of the feasible vectors $b(X)$
from the origin. A single choice of global fields bounds
this maximum for all the convex weights at once.

For $i=3$ and
$0.26\le a\le0.28$ the bound $M\le3.142$ also follows from
Lemma~\ref{bd:geom:limits}\textup{(iii)} since $j\le5.5$.
Multiply by $p$ to remove the denominator in \eqref{ang:eq:av},
take the nine biquadratic controls in $(d,j)$ and divide by
the corresponding positive controls of $p$. The quotient is a convex combination of the resulting ratios, with weights
proportional to the products of the controls of $p$ and the corresponding basis
functions.
For the Euler equality we use cubic Hermite interpolation
in $a$, with the same fifth multiplier at all four controls.
The fourth derivative divided by $24$ of the potential on
a subinterval with lower endpoint $l$ is between zero and
$4\pi(l^{-5}+3)$, since $R_0\le5.2$ and
$4.2(\log5.2)^4/24<3$. The scalar factor on the right is
differentiated by interval arithmetic on $64$ subintervals.

On an interval of length $\Delta$ with unit coordinate $\tau$,
\[
 \tau^2(1-\tau)^2\le
 \frac{3\tau(1-\tau)^2+3\tau^2(1-\tau)}{12}.
\]
Thus the correction to each inner control is $\Delta^4/12$ times the bound on the fourth Taylor
coefficient multiplied by the absolute value of the fifth multiplier.

After $r=u^4$ the radial Euler controls, apart from the
common factor $4$, are $u^{4a_i-1}(1+4\delta_i\log u)$ where
\(a_i\) is an endpoint and \(|\delta_i|\le\Delta/3\).
In group \textup{(i)} set \(\epsilon=2^{-18}\) and \(m=1/3\).
In group \textup{(ii)} set \(\epsilon=2^{-25}\), with \(m=3/25\)
for lower endpoints at least \(0.28\) and \(m=1/25\) otherwise.
Then \(m\le4a_i-1\) and \(\Delta\le0.04\). On the initial cell
\[
 \int_0^\epsilon u^m(1+|\log u|/5)\,du
 \le \epsilon^{1+m}(1-\log(\epsilon)/5+1/5).
\]
Multiplication by $16\pi$ bounds the omitted Euler contribution
before application of the local multiplier. All other powers
are retained. In group \textup{(ii)} the subdivision includes
every \(\ell^{1/4}\) from \eqref{ang:eq:heat}. In particular
the new radial term is represented exactly by a multiple of
\(u^3\) on each cell.
On subsequent cells we retain the cubic radial error estimate
and the degree reduction for monomials in
Lemma~\ref{su:scd:furthest}. For the curvature estimate near $M$
we use the same spherical cap and centroid inequalities,
with $s\ge5/2$, $R_0\le5.2$ and $d\le0.2$.

Freeze the density at a feasible point of each $(Y,Z,h)$ box
and interpolate the multipliers trilinearly. The pure second
derivative bounds of Lemmas~\ref{su:mc:exclusion} and~\ref{su:scd:furthest}
apply before angular maximization. For a radial interval ending
at $r_+$, round $\eta(r_+)$ down to $\delta\ge0$. The frozen
density has normalized mass in $[\delta,2-\delta]$ even when
evaluated at a vertex outside the enclosing ball. In group \textup{(i)} it
suffices to retain $(1/2-7r_+)_+$, since
$Z_{1/6,16,1,16}(r)\ge 1/2-8r^2-8r/3$ for $r\le1/6$.

For a radial control $c+b_1\omega_1+b_2\omega_2-\lambda\omega_1^2$
apply \eqref{su:mc:spread} with $|g|\le1$, $0\le\theta_\pm\le2$.
Replace $\mathcal C$ there by the restricted maximum
\eqref{ang:cap:maximum} at the resulting affine coefficients.
This is legitimate because both tangent inequalities hold before maximization over
densities. For $\lambda<0$ the argument uses $1-\chi$,
which satisfies exactly the same two mass bounds.
One may also add a multiple in $[0,10^{12}]$ of the affine
cap constraint of Lemma~\ref{su:scd:furthest}, since it is
nonnegative on occupied directions throughout the spatial box.
Minimize over this multiplier and the three tangent parameters.
All radial Bernstein weights are nonnegative, so these choices
can be made separately at each control. The norm and error
estimates for \eqref{ang:cap:maximum} apply unchanged.

Let $v_0,\ldots,v_3$ bound the four controls on a spatial box,
including all errors. The fifth multiplier is common to them at
each vertex, so an upper bound on the box is
\[
 \max_{0\le\tau\le1}\sum_{i=0}^3\binom3i\tau^i(1-\tau)^{3-i}v_i.
\]
Unless the cubic is constant, we need only test the endpoints and the roots in $(0,1)$ of
\[
 (v_1-v_0)(1-\tau)^2+2(v_2-v_1)\tau(1-\tau)
                +(v_3-v_2)\tau^2=0
\]. Alternatively, bound
by the largest control after at most four midpoint subdivisions,
rounding each pairwise average upwards.

In case \textup{(i)} start with $|Y|\le4$, $0\le Z\le4$ and
$-12\le h\le14$. In case \textup{(ii)} use $|Y|,Z\le\lceil M_0\rceil$,
$Z\ge0$, $-10\le h\le12$,
by Lemma~\ref{ang:angular:curv}. In either case cut the
$Y$ interval at $-2,0,2$, and start each sector with boxes
of side lengths $1,1,2$ in $Y,Z,h$, respectively.
Omit only boxes disjoint from
the radius or curvature constraints above.

For \eqref{ang:three:finite} choose local multipliers in
$[-1200,1200]^5$ at the eight vertices, keeping the fifth
common to the four controls. Since the interpolation error involves differences of these multipliers along the
edges, we bound it jointly over the vertices. After bisection we take the larger of
the two bounds and keep the same global fields on both halves and in all sectors. At most $41$
successive bisections per branch suffice.

In \textup{(i)} the eight maxima in \eqref{ang:three:finite}
are strictly below the corresponding entries of
\[
 -10^{-9}(990,380,30,2900,130,240,49,1200).
\]
For \textup{(ii)}, taking the largest value over the eight
indices in each of the three successive exponent intervals,
the bounds are $-10^{-9},-10^{-8},-10^{-8}$, respectively.
All upper bounds are strictly negative. This contradicts
\eqref{ang:eq:av} in group \textup{(i)} and the nonnegativity
of the average after adding \eqref{ang:eq:heat} in group
\textup{(ii)}.
\end{proof}

\begin{lemma}\label{late:mid}
A nonball cannot be tied with the ball as a minimizer at the
first failure for \(0.26\le a\le0.35\).
\end{lemma}
\begin{proof}
Lemma~\ref{af:pk:uniform} gives \(d>0.004\).
Lemma~\ref{ang:per:bound} gives
\(d<0.20\), since \(p<\sigma\).

On the first seven $d$ intervals of Lemma~\ref{ang:lem:polar},
the three unconditional lists of Lemma~\ref{bd:geom:limits}
give, by squaring their radius bounds,
\[
 0\le T<M^2-3/5<d_- J_* .
\]
Hence $0\le j<J_*$, as required.

For $0.10\le d\le0.20$ split at $0.14,0.17$.
The last three rectangles cover these intervals up to $j=3$ by the conditional
geometric estimates with $J=3$ for $a\le0.34$ and with $J=8,6,6$, respectively, for $a\ge0.34$.
The first four rectangles in each group of Lemma~\ref{ang:lem:eight}
cover the same intervals for $3\le j\le6$, with an extra cut
at $5.5$ on the last interval. Here we use $J=6$ except on
the first interval for $a\ge0.34$, where $J=8$ suffices.
The next two rectangles cover $6\le j\le10$ by the estimates for
$J=10$ (use $J=8$ up to $j=8$ when $a\ge0.34$).
Finally Lemma~\ref{bd:geom:limits} gives
\[
 j\ge10\ \Longrightarrow\ d>0.12,\qquad
 j\ge12\ \Longrightarrow\ d>0.15.
\]
The seventh rectangle covers $10\le j\le12$, using $J=12$ for
$a\le0.28$, the unconditional bounds for $0.28\le a\le0.34$
and $J=20$ for $a\ge0.34$. The last rectangle applies above $12$
since the three respective upper bounds on $j$ are
$20.6,19.87,19$. This exhausts the possibilities.
\end{proof}

Thus at the first failure we would have \(0<a<0.26\).

\section{The logarithmic interaction and the remaining geometry}\label{part:log}

For $2.74<s<3$ we compare the same set at two fixed
exponents using Lemma~\ref{first:power}. The comparison yields
lower bounds on $d$ and, for small $d$, on $T/d$. Projection
estimates then bound $T/d$ from above.

\subsection{The perimeter excess at the singular end}\label{ang:sec5}

Both overlap tests remain valid without the Euler equation at the exponent of the
minimizer. They therefore apply even as $s\uparrow3$.
\begin{lemma}\label{ang:bridge:prop}
Let \(E\) be a nonball tied minimizer at the first failure,
with \(0<a<0.26\). Then \(d>0.065\). If \(d\le0.080\)
then \(3d<T\).
\end{lemma}

Throughout the proof we have \(d>0.004\) by
Lemma~\ref{af:pk:uniform}. We use the connected regular
representative as in Lemma~\ref{rd:pre:reg}.

For every direction $e$ write the increasing transport of the
projected ball measure as $v\mapsto y(v)$, where
\[
 |E\cap\{x\cdot e>y(v)\}|=V_0 r_v,\qquad
 r_v=(1-v)^2(2+v)/4,\qquad -1<v<1.
\]
Let $\pi b$ be the area of the section and $f=1-v^2$. Then
$w=y'=f/b$ a.e. Local absolute continuity follows from connectedness as in Section~\ref{rg:sec4}. Set
$1000(d_i)_{i=0}^6=(4,7,15,30,50,65,80)$.
For $d_{i-1}\le d\le d_i$ the bounds $M<M_i$, $D<D_i$ hold
with
\begin{equation}\label{ang:bridge:bounds}
\begin{aligned}
 (M_i)&=(1.353,1.519,1.778,2.122,2.283,2.501),\\
 (D_i)&=(2.606,2.836,3.208,3.652,3.870,4.190),\\
 j&\le(308,244,171,131,13)_i\qquad(1\le i\le5).
\end{aligned}
\end{equation}

For the smaller piece $A$ of a cut, let
$r=r_{|v|}$, $u=(1-r)^{1/3}$, $\rho=r^{1/3}/u$
and $z=P(A)/(4\pi r)$. We isolate the dependence of the cap
estimate on the exponent. For $0<r\le1/2$ put
$\ell=-\log(1-r)$, $L=\log((1-r)/r)$, $c=\log2$, $\tau=a/3$.
Then
\begin{equation}\label{ang:cut:quotient}
 \begin{aligned}
 \mathcal C(\tau,r)
 &=\frac{t_s}{r u^a}\big[1-r^{1+\tau}-(1-r)^{1+\tau}\big]\\
 &=(\sigma-1)
 \frac{r^{-1}\int_0^\ell e^{\tau t}\,dt+\int_0^L e^{-\tau t}\,dt}
 {\int_0^c e^{-\tau t}\,dt}.
 \end{aligned}
\end{equation}
At zero the quotient of integrals is understood by continuity.

\begin{lemma}\label{ang:cut:shape}
For $0<r\le1/2$, the quotient in \eqref{ang:cut:quotient} is
convex in $\tau\ge0$. If $r\le0.15$ it decreases on
$[0,0.26/3]$. Both assertions hold with any larger upper
limit in the second integral of the numerator.
\end{lemma}
\begin{proof}
Allow the upper limit $L\ge\log((1-r)/r)$. Write
$B(\tau)=\tau/(1-e^{-c\tau})$ with $B(0)=1/c$.
The functions $B$ and $B-\tau$
are reciprocals of $\int_0^c e^{\mp\tau t}\,dt$, respectively,
so the first increases and the second decreases. Both are
convex, since for $h=c\tau>0$ the sign of $B''$ is that
of $h-2+(h+2)e^{-h}$, which vanishes at zero and has
derivative $1-(h+1)e^{-h}>0$.
If $L\ge c$, the quotient divided by $\sigma-1$ is
\[
 1+\frac1r\int_0^\ell B(\tau)e^{t\tau}\,dt+
 \int_0^{L-c}(B(\tau)-\tau)e^{-t\tau}\,dt ,
\]
a sum of convex functions. If $L<c$, differentiation in
\eqref{ang:cut:quotient} gives the lower bound
$B'(\tau)(\ell^2/r-L^2)$ for the second derivative after
division by $\sigma-1$. This is positive since $r>1/3$,
$\ell^2/r$ increases and $3\log^2(3/2)>\log^2 2$.

For $r\le0.15$, $L>c+1$ and $\ell<0.163$. The common integral over $[0,c]$ cancels when we subtract $\sigma-1$. The logarithmic
derivative of the denominator is at least $-c/2$ by symmetry.
That of the remaining numerator is less than $-c/2$, since
\[
 \int_c^L(t-c/2)e^{-\tau t}\,dt
 \ge e^{-\tau(c+1)}(1+c)/2>0.70,\qquad
 \frac1r\int_0^\ell(t+c/2)e^{\tau t}\,dt
 \le \frac{e^{\tau\ell}(\ell+c)}{2(1-r)}<0.52 .
\]
\end{proof}

Suppose now that $r\le0.15$. We multiply the inequalities for the two rescaled pieces by $r^{1+\tau}$ and $(1-r)^{1+\tau}$, respectively,
and drop the positive interaction between the pieces. Their normalized perimeters sum to
$p+b/2$, so $p+t_s q_s\le1+t_s$ gives
\[
 (1-\rho^{1+a})rz\le\frac b2+
  (1+t_s)\frac{1-r^{1+\tau}-(1-r)^{1+\tau}}{u^{1+a}}
     -p(u^{-1-a}-1).
\]
Use $zr^{1/3}\ge1$, $d\ge d_-$ and
$\mathcal C(\tau,r)\le(\sigma-1)(\ell/r+L)/c$.
Since $(\sigma-1)/c<3/8$, dropping
$d(u^{-1}-u^{-1-a})/r\le0$ gives
\begin{equation}\label{ang:bridge:cap}
 (1-\rho)z-\frac b{2r}\le
 \frac1u\left(\frac38(\ell/r+L)
               -\frac{1+d_-}{1+u+u^2}\right).
\end{equation}

On $x\le t=|v|\le y_*<1$ put $r_1=r_x$, $r_2=r_{y_*}$.
For a trial bound $W\ge1$ denote by $H_W(t)$ the positive
solution of
\[
 (1-t)H_W^3+3(1+t)H_W/W=2(2+t).
\]
As in Section~\ref{rg:sec4}, $z\ge(h^2+2b)/(4r)$ with
$h^3+3bh=8r$. The left side of \eqref{ang:bridge:cap} with this
substitution decreases strictly in $b$. Hence $w>W$ implies
that the left side of \eqref{ang:bridge:cap} exceeds
\[
 \frac{(1-\rho)H_W(t)^2}{2+t}
       -\frac{2(1+t)\rho}{(2+t)(1-t)W}.
\]
The function $H_W$ is increasing in $t$, since $H_W\ge1$
and $H_W^3-3H_W/W+2\ge0$. Thus a sufficient condition for $w\le W$ when $r_1\le0.15$ is \begin{align*}
 &\frac{(1-(r_1/(1-r_1))^{1/3})H_W(x)^2}{2+y_*}
 -\frac{2(1+y_*)}{(2+x)W}
      \left(\frac{2+y_*}{4(1-y_*)(1-r_1)}\right)^{1/3}\\
 &\qquad\ge
 \frac{1}{u_1}
 \left[\frac38\left(256(r_2^{-1/256}-1)+1-
      \frac{r_2}2-\frac{r_2^2}6-\frac{r_2^3}{12}\right)
      -\frac{1+d_-}{1+u_2+u_2^2}\right],
\end{align*} where $u_i=(1-r_i)^{1/3}$. Here we have used the power
series for $-(1-r)\log(1-r)/r$ and $\log z\le256(z^{1/256}-1)$.

For the second test take $m_0>1$ with $m_0^2+2/m_0\ge3(1+d_+)$.
By \eqref{is:proj:sharper} with $d_0=d_+$ and $n=32$,
\begin{equation}\label{ang:bridge:twoheight}
 w\le\frac{1-x^2}{4/(3m_0)-m_0^2/3-l_{32}(y_*)^2}
\end{equation}
whenever the denominator is positive. We take the smaller of the valid bounds and truncate it below at $1$. Since the left
side in the first test increases with $W$, bisection suffices.

The terminal estimate can be used on a coarser mesh. If
$\varepsilon=1-|v|\le1/100$, take $W=5\varepsilon^{-1/9}$.
Then $H_W(|v|)\ge2W/3$ since
$(10/3)^3\varepsilon^{2/3}+4<6-2\varepsilon$.
Substituting $\rho\le\varepsilon^{2/3}<0.05$ in the pointwise estimate above gives a lower bound greater than $3\varepsilon^{-2/9}$
if $w>W$. But the right side of
\eqref{ang:bridge:cap} is at most
$0.376(1+\log 2+2\log(1/\varepsilon))<2\varepsilon^{-2/9}$.

The bounds for $M,D$ in \eqref{ang:bridge:bounds} follow by applying the piecewise affine fields of Section~\ref{rg:sec4}
with the preceding bounds for $w$. We describe the changes in the estimates.
Each half of the projection has $N=1600$ or $3200$ cells.
On nonterminal cells we keep $1\le W<144$ and the lower second
derivative bound $-9300$ of Section~\ref{bd:sec2}. By
\eqref{common:mean} the trapezoidal correction is at most
$9300/(6N^2)$.
On the two terminal cells together, the positive terminal
slopes allow the upper bound
\[
  \frac{45}{8}\big(A(v)+A(-v)\big)N^{-8/9}+\frac{3Z}{N^2}
\]
by integrating $A W+3Zf/4$ there, with $A(v)=1-r_v$ for the
height and $A(v)=1$ for the width, and
$Z$ the perimeter multiplier. We minimize the resulting upper sum as in Lemma~\ref{bd:geom:limits}, omitting the interaction across
the cut and using no prior radius bound. For $m_0$ in the two-cap estimate
one can take, successively,
$10^{-5}(108597,112737,118289,123958,127557,130806)$.
The minima for height and width lie strictly below $M_i,D_i$.

For $i=1,\ldots,4$, use $j=T/d\le(M_i^2-3/5)/d_{i-1}$.
Only $0.050\le d\le0.065$ requires a sharper estimate.
We prove $j\le13$ there by a weighted variance inequality.

Choose an orthonormal basis with
$\int_{\partial E}(\nu\cdot e)^2\,dS/(4\pi)=p/3$ in each
basis direction $e$, as in Lemma~\ref{su:third:moments}.
Fix one such direction. Take $\mu=9/52$ and put
\[
 \eta(v)=v[1+\mu(v^2-5/3)],\qquad
 L(v)=1+\mu(v^2+1/3).
\]
With $h=\nu\cdot e$,
\[
 1+\mu(1/3-h^2)
 \ge \eta(v)h+L(v)\sqrt{(1-v^2)(1-h^2)} .
\]
The difference equals
$L(v)(1-vh-\sqrt{(1-v^2)(1-h^2)})-\mu(h-v)^2$,
which is nonnegative since the first parenthesis is at least
$(h-v)^2/2$. We integrate over the boundary, evaluating $v$ by the inverse transport at the given
height. Applying the divergence theorem to the first term and the coarea formula
followed by planar isoperimetry to the second, we obtain
\[
 p\ge\frac14\int_{-1}^1 f
 \left(\frac{\eta'}w+2L\sqrt w\right)dv .
\]
For the first term this follows by integrating the section
area against the derivative of $\eta$ in height. One can
truncate the inverse transport to compact subintervals of
$(-1,1)$ and then pass to the endpoints, since $\eta'>0$.
Writing $\delta=w-1$ and using $\int f(\eta'+2L)=4$ gives
\begin{equation}\label{ang:bridge:energy}
 d\ge\frac{\mu}2\int f^2\delta
     +\frac14\int f\delta^2
          \left(\frac{\eta'}w-\frac{L}{(1+\sqrt w)^2}\right).
\end{equation}
In this estimate for the moment of inertia, integrals without limits are taken over
$[-1,1]$.

Set $K(v,z)=\min(r_v,r_z)-r_vr_z$. For a uniform point
$X$ of $E$, the variance formula of Lemma~\ref{su:third:moments} gives
\begin{align*}
 \operatorname{Var}(X\cdot e)
 &=\iint K(v,z)w(v)w(z)\,dv\,dz\\
 &=\frac15+\frac38\int f^2\delta+
       \iint K(v,z)\delta(v)\delta(z)\,dv\,dz ,
\end{align*}
since $\int K(v,z)\,dz=3f(v)^2/16$. We bound the double
integral by $\int A\delta^2$, where
\[
 A=\frac{3 f}{16\mu W}
   \left(\eta'-L\frac{W}{(1+\sqrt W)^2}\right)>0 .
\]
It suffices to find a positive even function $q$ with
$\int K(v,z)q(z)\,dz\le A(v)q(v)$. To see this, apply $2\delta(v)\delta(z)\le\delta(v)^2q(z)/q(v)
+\delta(z)^2q(v)/q(z)$. Since $w\le W$, the second term in \eqref{ang:bridge:energy} is at least $(4\mu/3)\int A\delta^2$. Thus the variance is at most
$1/5+3d/(4\mu)$. Summing the three variances gives
$j\le9/(4\mu)$.

Take
\[
 q(v)=\frac{\int_{-1}^1 K(v,z)\,dz}{A(v)}
 =\frac{\mu(1-v^2)W}{\eta'-L W/(1+\sqrt W)^2}.
\]
It suffices to check $\int_0^t q(z)\,dz\le t$ for $0\le t\le1$.
Indeed $K(v,z)+K(v,-z)=r_{\max(v,z)}$ for $v,z\ge0$.
This is decreasing in $z$, so integration by parts gives
$\int K(v,z)q(z)\,dz\le\int K(v,z)\,dz=A(v)q(v)$.

Use $100$ equal cells on $[0,1]$ with $m_0=1.27557$,
$d_-=0.050$ and $d_+=0.065$ in the section bounds.
For $v\ge0.99$ the denominator is at least
$-4\mu(1-v)+3/(4\sqrt W)>0.32(1-v)^{1/18}$,
so $q(v)<1/4$. On each other cell $[x,y]$ take the least
multiple of $10^{-4}$ in $[1,12]$ whose square passes either
section test for $W$. In the numerator use
$v=x$, and in the denominator use $\eta'(x)$ and $L(y)$.
All denominators are positive. If we round the quotients up to multiples of $10^{-4}$, the largest mean of any initial
segment of the $99$ values is less than $0.986$.
In units of $10^{-4}$ compare the sum of the first $k$
values with $9860k$ for $1\le k\le99$, enclosing the roots
in the section tests by integer powers. Linear interpolation gives the claimed
integral inequality, completing the proof of $j\le13$.

Use $N_\alpha$, $B_\alpha$ and $Q_\alpha$ from Section~\ref{sec:first}
for sets centered at the origin with volume $V_0$. Put
\[
 c_0=0.883,\qquad c_{0.17}=0.98\,Q_{0.17}.
\]

\begin{numericallemma}\label{ang:bridge:angular}
Suppose $E$ is bounded with $C^2$ boundary and satisfies
the bounds of \eqref{ang:bridge:bounds} for one of the first five
intervals, or for the sixth with $j\le3$. Then
\[
 N_0(E)<c_0d,\qquad N_{0.17}(E)<c_{0.17}d.
\]
\end{numericallemma}

\begin{proof}
Fix $\alpha\in\{0,0.17\}$ and write \[
 \Psi_\alpha(r)=
 \begin{cases}
 (r^\alpha-1)/\alpha,&\alpha>0,\\
 \log r,&\alpha=0 ,
 \end{cases}
 \qquad
 \bar B_\alpha=
 \begin{cases}
 B_\alpha-1/\alpha,&\alpha>0,\\
 \log 2-4/3,&\alpha=0 .
 \end{cases}
\] We use the notation of Section~\ref{su:sec6}, with $R$ an upper bound for $D$. On $\partial E$ write $x=Y\nu+Ze$ with $Z\ge0$
and $e$ a unit tangent, $S=Y^2+Z^2$, $\omega_1=\omega\cdot\nu$,
$\omega_2=\omega\cdot e$. Put
\[
 \chi=\mathbf1_E(x-r\omega),\qquad
 \langle v\rangle=\frac1{4\pi}\int_{\partial E}v\,dS,\qquad
 \mathcal J v=\int_0^R\int_{\mathbb S^2}v\,d\omega\,dr .
\]
For any constants $b,c$ we have
\begin{equation}\label{ang:bridge:logflux}
 \left\langle\mathcal J\big[
  \omega_1(b-\Psi_\alpha(r)+cr^5/5)\chi\big]\right\rangle
 =V_0(b-\bar B_\alpha+N_\alpha)+8\pi c I/9 .
\end{equation}
For $\alpha>0$ this is the radial divergence identity in
Section~\ref{su:sec6}, with the constant changed by $1/\alpha$.
It extends to zero since $|\Psi_\alpha(r)|\le|\log r|$ below
one and the other factors are bounded.

Combining the two powers of $3$ in \eqref{af:pk:over} gives
\[
 A_*=\alpha B_\alpha-\tfrac{9-\alpha}2\,3^{(\alpha-5)/2},
 \qquad C_*=\frac{2^{\alpha-1}}{3+\alpha}-2\cdot3^{(\alpha-5)/2}.
\]
At $\alpha=0$ take $\alpha B_\alpha=1$. The overlap
inequality \eqref{af:pk:over} gives, by continuity
also at zero,
\[
 N_\alpha\le A_*d+C_*\langle(Y-1)^2\rangle+(3-\alpha)3^{(\alpha-7)/2}T .
\]
Let $h\ge0$ and let $m,k$ be affine in $d,T$. Define
\begin{align*}
 A={}&V_0(\bar B_\alpha-c_\alpha d-b)-8\pi c I/9
                 +m+5kI/3\\
     &+36h\big[C_*(p-2)+(A_*-c_\alpha)d+(3-\alpha)3^{(\alpha-7)/2}T\big],\\
 B'={}&36hC_*Y^2-Y(m+kS),\\
 C+D_1\omega_1+D_2\omega_2
 ={}&\omega_1(b-\Psi_\alpha(r)+cr^5/5)
       +\mathcal P_L+\mathcal Q_K+\sum_i x_i\mathcal X_i .
\end{align*}
Here $\mathcal P_L,\mathcal Q_K,\mathcal X_i$ are the
exchange fields in Section~\ref{su:sec6}, with zero averaged
integral against $\chi$ and $i\in\{-1/2,1/2,1,2,3\}$.
If $N_\alpha\ge c_\alpha d$, then
\begin{equation}\label{ang:bridge:average}
 0\le\left\langle A/p+B'
        +\mathcal J\big[(C+D_1\omega_1+D_2\omega_2)\chi\big]
     \right\rangle .
\end{equation}
The right side is the sum of $V_0(N_\alpha-c_\alpha d)$ and $36h$ times the difference between the preceding
upper bound for the overlap and $c_\alpha d$, by \eqref{ang:bridge:logflux}, $\langle Y\rangle=1$ and $\langle YS\rangle=5I/3$.

To make the integrand in \eqref{ang:bridge:average} negative
use the $58$-component family of Lemma~\ref{cl:ex:cross}
for $L,K$ and the $x_i$, including the ten piecewise affine
functions. We set the Euler multiplier to zero. For each exponent we divide the $j$ range over $[d_{i-1},d_i]$
at $3$ for $i=1,2$, at $3,7$ for $i=3,4$ and at $3,4,5,6,7$ for $i=5$, using the upper endpoints in \eqref{ang:bridge:bounds}.
The sixth interval uses only $0\le j\le3$.
Thus there are $17$ rectangles for each of the two exponents.

We give the details for the logarithmic kernel. For each $Y,Z$, the four moment identities
\[
 \mathcal J\big[(r^2,r^3\omega_1,r^4/V_0,r^3\omega_2)\chi\big]
  =(V_0,V_0Y,I+S,V_0Z)
\]
and maximization over $0\le\chi\le1$ bound the integrand in
\eqref{ang:bridge:average} from above by
\begin{align*}
 W={}&A/p+B'+V_0(\mu+\zeta Y-\eta Z)-q(I+S)\\
 &+\mathcal J\left[(C-\mu r^2+qr^4/V_0
           +(D_1-\zeta r^3)\omega_1+(D_2+\eta r^3)\omega_2)_+\right] ,
\end{align*}
for arbitrary real $\mu,\zeta,q,\eta$. Let $g$ collect $b,c,h$,
the coefficients of $m,k$ and
the coefficients in the exchange fields. On each rectangle $P$
take $M_i,D_i$ from \eqref{ang:bridge:bounds} and use $R=D_i$.
Let $K_P$ be the compact set of Lemma~\ref{num:moment}, with
spatial parameters $(d,j)\in P$, $Z\ge0$, $Y^2+Z^2\le M_i^2$,
the four displayed moments and the integrands of
\eqref{ang:bridge:average} as the components of $F$. With the coefficient $1$ for the fixed term adjoined, $v=\mathcal J(F\chi)$ is paired with $(1,g)$. The numerical inequality is
\[
 \min_{\substack{|g|_\infty\le10^3\\h\ge0}}
 \max_{(d,j,Y,Z,v)\in K_P}
     \big(A/p+B'+(1,g)\cdot v\big)<-3\cdot10^{-6}.
\]
We bound this quantity by vertex evaluations of $W$ with
$\mu,\zeta,q,\eta\in[-200,200]$, keeping the prescribed moments at
the point being estimated.
Use Lemma~\ref{num:compact} with the Bernstein controls of
degree $(2,2)$ in $(d,j)$ for $pW$, divided by the corresponding
controls of $p$. No interpolation in exponent is needed. For
the radial integration the degree five enclosure on
$[r_0,r_1]$ at index $l$ for $-\Psi_\alpha$ is
\[
 -\frac{(5-l)\Psi_\alpha(r_0)+l\Psi_\alpha(r_1)}5
 -\frac{l(5-l)(r_1-r_0)^2}{40}
                      (1-\alpha)[r_0,r_1]^{\alpha-2}.
\]
This follows from linear interpolation by inserting the bounds for $-\Psi_\alpha''$ in the
remainder. Convexity of
the positive part gives the radial upper bound by taking the
mean of the six angular bounds times the cell length. Rotation
reduces each angular integral to
$2\pi\int_{-1}^1(c+\sqrt{b^2+e^2}\,z)_+\,dz$ for coefficients
$(c,b,e)$ of $(1,\omega_1,\omega_2)$.

The interpolation on squares in $(Y,Z)$, the enclosures of
the pure second derivatives and the integration rule are as
in Section~\ref{su:sec6}. In particular, before maximizing over densities we interpolate the four local
multipliers bilinearly, keeping $\chi$ fixed at the actual boundary point. The discarded radial interval is
$(0,2^{-166})$. All global coefficients are at most $10^3$
in absolute value and the local multipliers at most $200$.
The hinges vanish there. Since $R>2$, $|Y|,|Z|\le4$ and
$S\le32$, the omitted density is bounded in absolute value
by $10^{12}(r^{-1/2}+|\log r|)$ directly from the fields,
giving an error below $10^{-10}$ after integration. Its
two pure second derivatives admit the same bound for the
global fields. The local multipliers contribute affine
functions of $Y,Z$ in the density on each coordinate line.
The largest upper bound on the $34$ rectangles before
restoring the omitted integral is less than
$-3.002\cdot10^{-6}$. This proves the displayed bound and
contradicts \eqref{ang:bridge:average}.
\end{proof}
\begin{proof}[Proof of Lemma~\ref{ang:bridge:prop}]
If the conclusion fails, \eqref{ang:bridge:bounds}
puts $E$ in one of the cases of Lemma~\ref{ang:bridge:angular}.
Since $N_0<0.883d$ and $Q_0>8/9$,
\[
 \gamma=\log\frac{dQ_0}{N_0}
 \ge1-\frac{N_0}{dQ_0}>1-0.883\cdot\frac98>0.08^2 .
\]
Apply \eqref{eq:transfer} with $A=0.26$, $b=0.17$. Using
$C<0.614<0.784^2$ gives
\[
 \log\frac{dQ_{0.17}}{N_{0.17}}\le
 \max\{0.614(0.09)^2,(0.784\cdot0.17-0.08)^2\}<0.005 .
\]
Thus $N_{0.17}>0.995\,dQ_{0.17}$, contradicting the upper
bound $0.98\,dQ_{0.17}$ in Lemma~\ref{ang:bridge:angular}.
\end{proof}

\begin{numericallemma}\label{ang:cap:bound}
For \(0<a\le0.26\) every minimizer at the crossing satisfies
\(p<5/4\).
\end{numericallemma}
\begin{proof}
Use the units and notation of Section~\ref{su:sec9}.
Set $\rho=(at_s)^{1/(1+a)}$, $n=\rho^3$. Then $\rho E$
minimizes $P+\alpha D_s$ at volume $nV_0$ with
$\alpha=(1+a)(3+a)/(2^{1+a}\pi)$. Put
$u=3p/\rho$ and $w=3\sigma/\rho$. We have
$1.124<\rho<1.125$.
It suffices to prove the bound on $0<a\le0.265$, the range used below. For $x=(\log\sigma)/2$ and $f(y)=\sinh(y)/y$, the
function \[
 \rho=\sqrt\sigma\,\big(f(x)/f(ax)\big)^{1/(1+a)}
\] decreases on this interval. At zero its limiting value
$(\sigma-1)/\log\sigma$ is below $1.125$ using
$\sigma<1.259922$ and $\log2>0.69314$. At $a=0.265$ use
$0.1155<x<0.116$ and
$1+y^2/6\le f(y)\le1+y^2/(6\cdot0.999)$ for $0<y\le x$
from the power series. These bounds imply $n>\sqrt2$.
By Lemma~\ref{hp:joint} we have \(p<\sigma\).
If $p\ge5/4$, it therefore suffices to exclude
\[
 w_0\le w\le3.363,\qquad
 \frac{5}{4\sigma}w\le u\le w ,
\]
where $w_0$ equals $3.316$, $3.284$ and $3.254$ on the three intervals with endpoints $0$, $0.03$, $0.07$ and $0.265$, respectively. At a shared endpoint take the smaller value.
To check the upper endpoint use $3\sigma/1.124<3.363$.
For the lower endpoint it suffices to note that
\(3\sigma/1.125>3.316\).

We apply \eqref{su:tf:test} with $u\le w$. Its derivation
uses minimality, $n\ge\sqrt2$, \eqref{su:tl:bal} and, for
positive delay, \eqref{su:tf:mean}. The relative order of $u$ and $w$ was used only to choose the earlier parameter
intervals.
Here \eqref{su:tf:mean} follows from Lemma~\ref{hp:joint}.
With the notation of
\eqref{su:tf:balls} we use $S_0\le B_a(w)$.
The screening parameters are
\[
\begin{aligned}
 &\kappa=1.04,\quad R=2.428,\quad \tau=1.31\kappa,\quad
 b_0=0.73173077,\quad (z_i)=\kappa(1.833,4.5,10.5),\\
 &10^8(c,b,e)=(24422655,48222023,7725764),\qquad
 10^8(c_i)=(12655875,0,0).
\end{aligned}
\]
We use the exterior estimate \eqref{su:tf:outer}, proved there
for every pair meeting the stated delay and rate conditions.
After factoring out $1/n$ from the numerator we replace $n^{1/3}$ by $1.124$ in the two terms being
subtracted. Thus in the notation
of Section~\ref{su:sec9} we use
\[
 T=\sum_{i,j}c_i c_j\mu_{ij}
 \left[\frac6Z-d_{ij}e^{-b_0Z}\big(3Z(1.124)^2+6(1.124)(1+b_0Z)\big)\right].
\]
This enlarges the upper bound for the exterior energy at the
actual volume. In particular $T$ is now constant on the
strip and is positive by direct substitution. As in
Section~\ref{su:sec9}, the expression to be bounded above
increases in $S_0$ since $2A/\alpha>0.6$ and $q\ge-0.08$,
where $q$ denotes the Euler multiplier in \eqref{su:tf:q}.

At fixed $w$, the width of the interval in $u$ is less than
$0.030$. Hence we use its two endpoints with the correction
$(1+a)q_+(0.030)^2/12$ of Section~\ref{su:sec9}. At either
endpoint $u=Lw$ with $0.99<L\le1$. After substitution of
$B_a(w)$ the terms depending on $w$, up to affine terms, are
\[
 \left(\frac{2A}{\alpha}+\frac{3+a}3 Lwq\right)B_a(w)
 -\frac{1+a}3 qL^2w^2 + \frac{2\pi T}{54}w^3
                 +72\pi\beta Lw^{-2}.
\]
The first two terms are convex by Lemma~\ref{mid:edge} with
$k=1$, $c=2A/\alpha$ and the present $L$. The remaining terms
are convex since $T>0$ and $\beta\ge0$, so it suffices to
test the endpoints.

We use the first family of Lemma~\ref{su:tl:large}, with $26$ interior radii and seven Gaussian
kernels, and split the exponent range at the following values of $10^4a$, \[
 \begin{gathered}
 0,25,50,100,150,225,300,450,700,900,\\
 1100,1300,1500,1800,2100,2400,2650 .
 \end{gathered}
\] On each
interval we minimize over this family the largest upper bound at the four vertices
determined by the two $w$ endpoints and the two edges above. Use $3.2\le u\le3.363$ in estimating
the error.
For $a\le0.03$ the bounds on the integrals of these kernels
against the angular deficit are those of \eqref{su:tl:endgauss}.
For $a\ge0.03$ use $211\ell^2$ at the smallest length and
$24\ell^2$ elsewhere by \eqref{su:tf:loss}--\eqref{su:tf:gauss}.
The two conditions on the extreme curvature nodes guarantee
the upper estimates for every real curvature. Between nodes we
use the quadratic chord test of Section~\ref{su:sec9}.

The radius calculation uses logarithmic cells of width at
most $1/600$ for intervals starting at $a<0.015$, and $1/350$
otherwise, reduced to at most $1/500$ on linear pieces
starting at $r\le0.0002$. The analytic tail on $(0,10^{-7})$
is that of Section~\ref{su:sec9}. For the exponent mesh the
step in units of $10^{-4}$ is $4,8,12$ according as the interval
starts below $0.015$, in $[0.015,0.03)$ or at or above $0.03$.
The estimate \eqref{su:tf:aerror} applies on all these intervals, including the first, since $3.254\le w\le3.363$, $|q|\le0.25$ and
$R=2.428$ lie in the required ranges. The changed exterior constant and the correction
for the width in $u$ are independent of $a$ or affine in $a$.
The largest of these minima on the sixteen closed
subintervals of $[0,0.265]$ is less than $-3\cdot10^{-4}$,
contradicting the necessary angular inequality.
\end{proof}

Consequently a first failure must satisfy
\[
 0<a<0.26,\qquad 0.065<d<0.25 .
\]
For $d\le0.080$ we also have $j>3$. Upper bounds for $j$
through $d=0.100$ follow from the next projection estimate.

\subsection{Projection estimates at the crossing}

We work with the centered minimizer of
Lemma~\ref{late:first}, for which $0.065<d<0.25$ by
Section~\ref{ang:sec5}. We combine the two logarithms arising from a cut into a single convex function of
$a$.

\begin{numericallemma}\label{crit:lem:projections}
Let $0<a\le0.26$ and let $E$ be a minimizer tied with the ball
at the crossing, with $0.065\le d\le0.25$.
For the parameters $(a_0,d_+,J,D_0,M_0)$ specified below,
\[
 a\ge a_0,\quad d\le d_+,\quad j\le J
 \quad\Longrightarrow\quad
 D<D_0,\qquad M<M_0 ,
\]
where $J=0$ indicates that no restriction on $j$ is imposed.
At $a_0=0$ the unrestricted bounds for
$d_+=0.080,0.100$ are respectively $(3.701,2.223)$ and
$(3.935,2.408)$. For the successive values
\[
 1000d_+=140,170,200,210,220,230,240,250
\]
write $\mathbf D_J$ and $\mathbf M_J$ for the lists of bounds
$D_0$ and $M_0$ under restriction $J$. Then
\[
\begin{aligned}
 10^3\mathbf D_{0}&=(4435,4789,5175,5384,5677,5677,5705,9314),\\
 10^3\mathbf M_{0}&=(2830,3085,3395,3516,3516,3594,3764,5456),\\
 10^3\mathbf D_{6}&=(4388,4744,5085,5244,5258,5350,5493,5817),\\
 10^3\mathbf M_{6}&=(2802,3076,3147,3299,3299,3368,3490,3840),\\
 10^3\mathbf D_{10}&=(4406,4766,5119,5304,5397,5397,5493,5817),\\
 10^3\mathbf M_{10}&=(2803,3081,3347,3418,3418,3418,3490,3840).
\end{aligned}
\]
For $J=15$ and $d_+=0.230,0.250$ take $(5.661,3.594)$
and $(5.817,3.840)$, respectively. Two further families use
the same implication. For the seven intervals in each of the
two exponent ranges immediately preceding Lemma~\ref{crit:pol:req}
and the boxes of Lemma~\ref{crit:cover}, use the displayed
diameter and radius bounds there. In each case $a_0$ is the
lower endpoint, $d_+$ and $J$ are the upper endpoints of the
required $d,j$ ranges, and $J=0$ when $j$ is unrestricted.
In boxes $7,8$ take $d_+=0.215$. These specifications concern
only the endpoints, independently of the conclusions of
those lemmas.

Moreover $j<8.528$ for $0.065\le d\le0.080$ and
$j<9.083$ for $0.080\le d\le0.100$.
\end{numericallemma}

\begin{proof}
We write $a_0\le a\le a_1=0.26$, $a>0$ and
$d_-\le d\le d_+$. With the cut parametrization
$w=y'=f/b$ of Section~\ref{ang:sec5}, the width and upper
supporting height are respectively
$\int_{-1}^1 w$ and $\int_{-1}^1(1-r_v)w(v)\,dv$.
It suffices to work in directions for which the restriction
of $x\cdot e$ to the boundary has only nondegenerate critical
points. Such directions are dense by Sard's theorem applied
to the Gauss map. For such directions $b$ is continuous and locally absolutely continuous on the open
interval. Its derivative in height coordinates is the projection of $-(\nu\cdot e)\,dS/\pi$, which has a
density by the coarea formula away from the finite critical set.
The sections tend to zero at both endpoints.
Support and directional moments pass to the limit by continuity.
In the variance estimates below one may therefore allow an
error tending to zero in the normal moment condition.

For the smaller piece $A$ of a cut, put $r=r_{|v|}$,
$z=P(A)/(4\pi r)$, $u=(1-r)^{1/3}$ and $\tau=a/3$.
Retain $c,\ell,L$ and $\mathcal C$ from \eqref{ang:cut:quotient}.
The comparison with the rescaled pieces in Section~\ref{af:sec4}
gives
\begin{equation}\label{crit:eq:proj-cut}
 \begin{aligned}
 z-\frac{b}{2r}-\frac{e^{-\tau L}}u(zr^{1/3}-1)
 &\le\frac{1+u}{1+u+u^2}
   +\frac{\mathcal C(\tau,r)}u-C(1-r)^{(13-5a_0)/6}\\
 &\quad-\frac{d_-}u\left(\frac{e^{\tau\ell}-1}{r}
                +\frac1{1+u+u^2}\right).
 \end{aligned}
\end{equation}
One may take $C=0$. More precisely, let
\[
 c_0=\min_{\alpha\in\{a_0,a_1\}}
 \frac{2\alpha t_{3-\alpha}(1+\alpha)(3+\alpha)}
 {9\cdot2^\alpha},
 \qquad \left.\alpha t_{3-\alpha}\right|_{\alpha=0}
 =\frac{3(\sigma-1)}{\log2}.
\]
The expression under the minimum is log-concave,
since $(1-e^{-\alpha\log\sigma})/\alpha$ is the integral of
$e^{-\alpha t}$ on $[0,\log\sigma]$. If $M<R$ has been proved,
we may take $C=C_R=c_0(2R^2)^{-(3-a_0)/2}$, replacing $2R^2$
by $R^2+3/5+Jd_+$ when $T\le Jd$. If no radius is used
put $C_R=0$. Under the moment assumption we may also take the
larger of $C_R$ and
\[
 c_0\min\left(1,
 \left[\frac{r}{Jd_++(3/5)(1-r^{8/3}-(1-r)^{8/3})}
 \right]^{(3-a_0)/2}\right).
\]
These follow by Jensen's inequality across the cut, as in
Lemma~\ref{su:third:sharper}. For the last bound, the two pieces have
mean squared radii about their own centroids at least
$(3/5)r^{2/3}$ and $(3/5)(1-r)^{2/3}$. The variance decomposition
then bounds the mean squared distance across the cut, multiplied
by $1-r$, by the reciprocal of the fraction in brackets.

Consider a cell $x\le |v|\le y_*<1$. Put $r_-=r_{y_*}$, $r_+=r_x$,
$u_-=(1-r_+)^{1/3}$, $u_+=(1-r_-)^{1/3}$,
$\ell_\pm=-\log(1-r_\pm)$ and $L_-=\log((1-r_-)/r_-)$.
In $\mathcal C$ replace $\ell,r$ in the first term by
$\ell_+,r_+$ and $L$ in the second by $L_-$. This gives an
upper bound $\widehat{\mathcal C}(\tau)$ since
$((1-r)^{-\tau}-1)/r$ increases in $r$.

Set $\tau_i=a_i/3$ for $i=0,1$. We use $zr^{1/3}\ge1$ to
decrease $\tau$ to $\tau_0$ on the left of \eqref{crit:eq:proj-cut}.
Moving the last constant on that side to the right, we obtain
\[
 (1-e^{-(1/3+\tau_0)L})z-b/(2r)\le K
\]
where \begin{align*}
 K={}&\frac{1+u_-}{1+u_-+u_-^2}
      -\frac{e^{-\tau_0 L_-}}{u_+}
      -C(1-r_+)^{(13-5a_0)/6}\\
 &+\max_{i=0,1}\left[
 \frac{\widehat{\mathcal C}(\tau_i)}{u_-}
 -\frac{d_-}{u_+}\left(
 \frac{e^{\tau_0\ell_-}-1}{r_-}+\frac1{1+u_++u_+^2}
        +(\tau_i-\tau_0)(1+r_-/2)\right)\right].
\end{align*} Here $(e^{\tau\ell}-1)/r$ is bounded below by $(e^{\tau_0\ell_-}-1)/r_-+(\tau-\tau_0)(1+r_-/2)$, in view of $\ell_-/r_-\ge1+r_-/2$.
Lemma~\ref{ang:cut:shape} gives the maximum at an endpoint,
necessarily $i=0$ if $r_+\le0.15$.
In $C$ we use $r_-$, as the reciprocal of the fraction in the
moment bound is decreasing by concavity.

Use the positive root $H_W(t)$ from Section~\ref{ang:sec5}
for $W\ge1$. Set $\gamma=1/3+\tau_0$. A sufficient test for $w\le W$ on
the cell is
\[
 \frac{1-(r_+/(1-r_+))^\gamma}{2+y_*}\,H_W(x)^2
 -\frac{1+y_*}{2W}\left(\frac{2+x}4\right)^{\gamma-1}
 \frac{(1-y_*)^{2\gamma-1}}{(1-r_+)^\gamma}\ge K .
\]
In fact $4rz\ge h^2+2b$ for $h^3+3bh=8r$ by the cap inequality.
After this substitution the expression bounded above by $K$ decreases strictly with
$b$. If $w>W$, increase $b$ to $f/W$ and use
$h=(1-|v|)H_W(|v|)$ together with monotonicity of $H_W$.
This gives the stated test, since $2\gamma-1<0$.
It only requires a lower bound on $H_W(x)^2$, checked by
substitution into the increasing cubic.

Use \eqref{ang:bridge:twoheight} on the same cells whenever
its denominator is positive.
The terminal cells
$1-1/N\le |v|<1$ use $W(v)=5(1-|v|)^{-1/9}$ from
Section~\ref{ang:sec5}, valid for $N\ge1600$.

For $5/8\le v<1$ put $r=r_v$ and let $P$ be the lateral
perimeter of the cap in units of $4\pi$. For $n=\nu\cdot e$
and the lateral surface $\Sigma$, we use
\[
 \frac1{4\pi}\int_\Sigma (1-n^2)\,dS
 \le U+\beta P+\theta b/4 .
\]
We apply the proof of Lemma~\ref{su:third:euler} with stretching factor $z_0=1.8$. This is permissible since $z_0^{3a/2}\le 1+a$
by concavity of the difference and $1.8^{39}<1.26^{100}$.
Put
\[
 q=\sqrt{z_0} r^{1/3},\quad
 L_0=1-\frac{1-z_0^{-3}}{2\zeta}q^{1+a_0},\quad
 \beta=\frac{q^{1+a_0}}{2L_0}(\zeta+z_0^{-3}/\zeta),
 \quad\theta=\frac{q^{1+a_0}}{L_0}z_0^{-3/2}.
\]
Here $1/2\le\zeta\le1$ and $L_0>0$.
Writing $l=r^{-1}\int_v^1r_t W(t)\,dt$ and
\[
 C_-(s,a)=2\pi\int_{1/\sqrt{s}}^1\int_{1/u}^{su}
        (su/\lambda-1)\lambda^{a-1}\,d\lambda\,du,
\]
we may use for $U$ any upper bound on
\begin{equation}\label{crit:eq:proj-lateral}
 \begin{aligned}
 \frac{r}{L_0}\bigg[&
 \frac{2-(1+a)d_-+at_s+4\pi t_s C_-(s,a)l^a/D_s(B)}{3}\\
 &{}+t_s-(1+t_s)q^a-C_R(1-r)^{(5-a_0)/2}(1-4l)_+
 \bigg]_+ .
 \end{aligned}
\end{equation}
Indeed the coefficient of $l$ in the positive part of the
estimate across the cut is bounded by
\[
 \frac{3s}{2}\left(\frac{1+s/2}{4(1-r)}\right)^{1/3}
 \le\frac92\left(\frac{5}{7.2}\right)^{1/3}<4.
\]
We partition $[a_0,0.26]$ into intervals of length $1/200$.
On each interval $at_s$ increases and $t_s(1-q^a)$ decreases,
as $q<2^{-1/3}$. Their limits at zero are
$3(\sigma-1)/c$ and $-3(\sigma-1)\log(q)/c$.
In the remaining factors we bound $C_-$ by evaluating it
with both arguments replaced by their upper bounds, using
$\lambda\ge1$. The elementary integral is evaluated as in
Lemma~\ref{su:third:euler}. In computing $l$ we integrate $r_t$
exactly on cells with constant $W$ and use
$\int_{1-1/N}^1r_tW(t)\,dt\le(135/104)N^{-26/9}$
on the terminal cell.

We derive the endpoint estimates with the modified constants. By the divergence theorem both pieces
have lateral area at least $\pi b$, so that $b\le 2p\le 5/2$.
Thus we may use a finite partition
$0=b_0<b_1<\cdots<b_k=5/2$. Let $h_j$ be continuous
piecewise affine functions of $v$, one for each branch
$b_j\le b\le b_{j+1}$, $0\le j<k$.
For the width estimate we use odd fields. Use nonnegative weights
$\omega_i$ on knots $v_i\ge5/8$ and set
\[
 H=1-\sum_{v_i<v}\omega_i\beta_i,\qquad
 \mu=\sum_{v_i<v}\omega_i,\qquad
 \Theta=\sum_{v_i<v}\omega_i\theta_i .
\]
In the width estimate we reflect the knots to the other side and extend $H,\mu$ evenly
and $\Theta$ oddly. The products with
$\beta_i,\theta_i$ are rounded upwards, retaining
$\omega_i\beta_i\ge\omega_i\theta_i$. We require $H>0$ and
$|h_j+\Theta|\le H$ on each interval with both endpoint traces.
Set
\[
 L_{H,\mu}(u)=\inf_{-1<n<1}
 \frac{H+\mu(1-n^2)-un}{\sqrt{1-n^2}},\quad
 J_j=\sum_{l<j}(b_{l+1}-b_l)h_l'-b_jh_j'.
\]
With $A=1-r_v$ for height and $A=1$ for width, for $Z>0$ we have
\begin{align}
 \int_{-1}^1 A w
 &\le Z\left(1+d_++\sum_i\omega_iU_i\right)
       +\int_{-1}^1\mathcal L(v,\sqrt w)\,dv,\label{crit:eq:proj-L}\\
 \mathcal L(v,\xi)
 &= A\xi^2-\frac Z4
 \left(J_j+\frac{f h_j'}{\xi^2}
       +2\xi\sqrt f\,L_{H,\mu}(h_j+\Theta)\right).\notag
\end{align}
Here the sum includes both sides for the width. This is the
weighted perimeter inequality of Lemmas~\ref{su:third:euler} and~\ref{su:third:sharper}.
In brief, one bounds $H+\mu(1-n^2)$ below by
$(h_j+\Theta)n+L_{H,\mu}(h_j+\Theta)\sqrt{1-n^2}$.
The coarea formula and planar isoperimetry give the square-root
term. Integrating the normal term by parts on the successive
truncations of $b$ gives $J_j+b h_j'$ and cancels the section
terms from the cap inequalities. Regular cuts approaching the
knots from larger $|v|$ give the same estimate, since the bounds
on $U_i$ are continuous in the cut and $\beta_i\ge\theta_i$.

We use Lemma~\ref{su:third:moments} for the two bounds on $j$.
Choose a basis with
$\int_{\partial E}(\nu\cdot e)^2\,dS/(4\pi)=p/3$
in each direction $e$.
For these tests take $\mu=0.39$, $H=1-2\mu/3$, $\Theta=0$,
and no cap weights. Then the integral of
$H+\mu(1-n^2)$ against $dS/(4\pi)$ is $p$.
Put
\[
 K(v,t)=\min(r_v,r_t)-r_v r_t,\qquad
 B(v)=\int_{-1}^1K(v,t)w(t)\,dt .
\]
The directional variance is $\int_{-1}^1B(v)w(v)\,dv$,
and $B$ is $R$-Lipschitz in $r_v$ with $B(v)\le Rr_{|v|}$
when $M<R$. We apply \eqref{crit:eq:proj-L} first to $A(t)=K(v,t)$
at $v=0,1/5,2/5,3/5,4/5$ and use reflection for $-v$.
Between consecutive knots $x,y_*$ write
$\lambda=(r_v-r_{y_*})/(r_x-r_{y_*})$. Then
\begin{align*}
 B(v)-\lambda B(x)-(1-\lambda)B(y_*)
 &=\lambda\int_x^v (r_x-r_t)w(t)\,dt\\
 &\quad+(1-\lambda)\int_v^{y_*}(r_t-r_{y_*})w(t)\,dt .
\end{align*}
Replacing $w$ by $W$ gives a bound at each mesh point. The Lipschitz estimate then
gives a uniform upper bound on each cell.
Use the latter as $A$ in \eqref{crit:eq:proj-L}. If $U$ is the
result at $d_+$, retaining the actual $d$ gives
$T\le3U+3Z(d-d_+)-3/5$. Comparing at both endpoints gives
the bounds for $j$.

Each half-interval has $N=1600$ or $3200$ equal cells. On a
nonterminal cell $x\le|v|\le y_*$ the branch $j$ only requires
\[
 \frac{1-y_*^2}{b_{j+1}}\le \xi^2\le
 \min\left(W,\frac{1-x^2}{b_j}\right)
\]
with the quotient by zero interpreted as $+\infty$.
The interval is independent of $v$. The square of $L_{H,\mu}$
is concave by Lemma~\ref{su:third:euler}, so that
$\sqrt f\,L_{H,\mu}(h_j+\Theta)$ is concave.
For fixed $\xi$ in this interval, since $|h_j'|\le128$,
\[
 \partial_v^2\mathcal L
 \ \ge\ -\frac32 W_*-\frac{160Z}{1-y_*^2},
\]
where $W_*$ bounds $W$ on all nonterminal cells. Here we have used $A''\ge-3/2$ on each cell, together with $f''=-2$ and $b_{j+1}\le5/2$.
Use the true branch interval before rounding outwards for
endpoint evaluations. The lower bound for the second derivative persists in the distributional sense
under maximization over $\xi$ and $j$, as is seen by adding the same quadratic to each
function.
The trapezoidal upper estimate thus needs a total correction
of at most
\[
 \frac{3W_*/2+160Z(1+\lfloor\log_2 N\rfloor)}{6N^2}.
\]
Here we used $(1-y_*^2)^{-1}\le(1-y_*)^{-1}$ and the harmonic
sum grouped by powers of two.
On each terminal cell we bound $-(J_j+b h_j')$ above by
$\sum_j(b_{j+1}-b_j)(-h_j')_+$. For $Aw$ on the two
terminal cells together we use
$(45/8)N^{-8/9}$ for the height, twice this amount for width,
and $(135/52)R N^{-26/9}$ for the variance tests.

Both the normal direction and the section width can be
eliminated analytically. For $H>0$, $\mu\ge0$ and $|\eta|\le H$,
\begin{equation}\label{crit:proj:normal}
 \begin{aligned}
 L_{H,\mu}(\eta)
 &=\max_{\substack{0\le u\le1\\ H-\mu u^2\ge|\eta|}}
   \left(2\mu u+\sqrt{(H-\mu u^2)^2-\eta^2}\right)\\
 &=(H+\mu+\mu n^2)\sqrt{1-n^2},
 \qquad (H-\mu)n+\mu n^3=|\eta|,
 \end{aligned}
\end{equation}
where $n$ is the largest root in $[0,1]$. To obtain the lower bound in the first line, replace $1-h^2$ by $2u\sqrt{1-h^2}-u^2$ in the defining
quotient and apply Cauchy--Schwarz. The root satisfies $H-\mu+\mu n^2\ge0$. Take
$u=\sqrt{1-n^2}$ and $|h|=n$ with the sign of $\eta$.
Both inequalities become equalities, by a limit if $n=1$.
Thus any admissible rational $u$ gives a certified lower bound,
with admissibility and the square root checked by squaring.

The remaining maximization is that of
$A\xi^2+B-C/\xi^2-D\xi$ on a positive interval, with
$A,D\ge0$. For $C\le0$ the function is convex. Otherwise
its derivative has the sign of $(2A\xi-D)\xi^3+2C$. We need
only the endpoints and a possible zero on the decreasing
part, where $8A\xi\le3D$. Bisection with outward rounding encloses this zero. The same argument covers $A=0$ or
$D=0$.
All bounds involving rational powers are checked by raising
to integer powers. For logarithms, reduce to $1\le x\le2$ by
powers of two, then use the series for $2\operatorname{arctanh}u$
with $u=(x-1)/(x+1)$ through degree $27$ and remainder at
most $2u^{29}/(29(1-u^2))$.

For a sharper bound on the projection fix
$0<\delta<1$ and $0<r_*\le3/4$.
If $b(v)\ge\delta$ for $|v|\le r_*$, we may replace $W$
there by the smaller of its current value and
$(1-x^2)/\delta$ on the cell $x\le|v|\le y_*$.
Otherwise choose a point $c\in[-r_*,r_*]$ of least absolute
value with $b(c)\le\delta$. The minimum exists by continuity.
For the width we may reverse the direction to ensure $c\ge0$.
If $c$ lies in a given closed interval $I$, the preceding
improvement of $W$ is still available on
$|v|<\operatorname{dist}(0,I)$.

In the second case we use two independent fields $h_j^-,h_j^+$ in \eqref{crit:eq:proj-L}, one to the left of $c$ and
the other to its right. No symmetry is imposed.
Let $L^\pm(v,b)=\int_0^b h^\pm(v,t)\,dt$, with the branch
selected by the area variable $t$. The extra term on the right
of \eqref{crit:eq:proj-L} from integration by parts is
\[
 \frac Z4\left(L^-(c,b(c))-L^+(c,b(c))\right).
\]
When no cap weights are used this is at most $Z\delta/2$,
since $|h_j^\pm|\le1$. Otherwise the weights are common to
the two fields and we bound the displayed term by its maximum
on $I\times[0,\delta]$, testing the corners of the rectangles
formed by the two partitions. This suffices by bilinear
interpolation. We take the maximum of the two integrands on
$I$. Its endpoints are on the mesh, so the same trapezoidal
correction applies. Both terminal errors are bounded by summing
the corresponding errors of the fields. Each estimate covers
the first alternative and every possible location of the cut.

In this variant place cap weights only at positive
knots, with $\zeta=7/10$ or $9/10$ at each knot.
For width this means that we apply
\eqref{crit:eq:proj-L} over the full interval with $A=1$,
$H=1$, $\mu=\Theta=0$ on the negative half, and count
$\sum_i\omega_i U_i$ once, just as for height.
We now sharpen the constant term in \eqref{crit:eq:proj-lateral}. On each exponent subinterval
with left endpoint $a'$ compute $L_0,\beta,\theta$ using
$a'$ instead of $a_0$, obtaining $L',\beta',\theta'$.
Let $U'$ be the upper bound there with denominator $L'$.
Choose $(\eta,\alpha)=(4/5,0.99)$ when $\zeta=7/10$ and
$(\eta,\alpha)=(3/4,0.985)$ when $\zeta=9/10$.
To keep the common coefficients $\beta,\theta$ we may
replace $U'$ by
\[
  \max\{0,U'-\alpha(\beta-\beta')r^{2/3}\}
\]
before taking the maximum over subintervals.
Indeed $\beta'\le\beta$ and
$\theta-\theta'\ge\eta(\beta-\beta')$ by the formulas
for the coefficients. The cap inequality with $h^3+3bh=8r$
and the arithmetic--geometric mean inequality give
\begin{align*}
 4P+\eta b &\ge h^2+(1+\eta)b\\
 &=\tfrac13\left((2-\eta)h^2+8(1+\eta)r/h\right)
 \ge4\alpha r^{2/3},
\end{align*}
since $(2-\eta)(1+\eta)^2>4\alpha^3$.
The verification uses the same rational upper approximation
to $q^{1+a'}$ for all three coefficients on this subinterval.

In the numerical comparison we subdivide the required $d$ ranges at multiples of $0.001$,
allowing adjacent intervals to be treated together. Use
$S=16,32,64$, $S\mid N$, and take field values at $v=i/S$,
with the cap weights at $5/8+i/S<1$, $i\ge0$. Use at most
$96$ area branches with endpoints in units of $10^{-4}$.
The nodal values, nonnegative weights and $Z$ can be taken
in units of $10^{-8}$, with $10^{-8}\le Z\le40$.
Require $H\ge10^{-12}$, both trace inequalities and the slope
bounds above. Take $m_0$ in $[1+10^{-7},2]$ in units of
$10^{-7}$ subject to its cubic inequality. The cut test
allows $r_*$ a positive multiple of $1/S$ up to $3/4$ and
$\delta$ a multiple of $0.001$ in $[0.001,0.999]$.

Write $U$ for the right side of \eqref{crit:eq:proj-L} after
the cell estimates and, when applicable, the jump correction.
For a fixed pair $r_*,\delta$ take the larger of the
minimum in the no-cut alternative and the largest of the
minima on the closed cut intervals of length $1/S$.
Several consecutive intervals may be enclosed in a single
interval, using its distance from zero and taking the jump
maximum over the entire interval. For the height estimate we include both signs of $c$. We also minimize over $r_*,\delta$ and
compare the result with the bound obtained without splitting. Thus distinct
fields can be used for distinct locations of the cut. Within
one cut interval all cap weights are shared by its two fields.

For each proposed pair $(D_0,M_0)$ the numerical inequality is
\[
 \max_{I}\max\big\{\min U_{\rm width}(I)-D_0,\
                       \min U_{\rm height}(I)-M_0\big\}<0 ,
\]
where $I$ runs over the closed $d$ intervals. Initially omit
the radius constraint. A resulting radius, rounded upwards in
units of $10^{-7}$, may be used in a subsequent test only on
a covered interval under the same or a weaker prior moment
assumption. For the two moment bounds replace the objective
by the larger endpoint difference $3U+3Z(d-d_+)-3/5-Jd$
in the variance test. Its minimum is again strictly negative.
\end{proof}

\subsection{Variance bounds from a narrow section}

At a narrow section we allow a jump in the field. Its cost
is proportional to the section area. When all central sections are large, we obtain a sharper bound on $w$.

\begin{numericallemma}\label{crit:pin:variance}\label{crit:pin:sharper}
Let $0<a\le0.26$ and let $E$ be a minimizer tied with the ball
at $t_s$. The ratio $j=T/d$ satisfies
\[
 j<
 \begin{cases}
 8.6 & 0.100\le d\le0.165,\\
 9.2 & 0.165<d\le0.230,\\
 10  & 0.230<d\le0.240,\\
 15  & 0.240<d\le0.250 .
 \end{cases}
\]
\end{numericallemma}

\begin{proof}
As in Lemma~\ref{su:third:moments}, take an orthonormal basis in which
$\int_{\partial E}(\nu\cdot e)^2\,dS/(4\pi)=p/3$ for each
basis vector $e$. Use the same $y,r_v,f,b,w$ as in
Lemma~\ref{crit:lem:projections}.
Apply the divergence theorem on both sides of the cut and
then Cauchy--Schwarz to get
\[
 2\pi b\le \int_{\partial E}|\nu\cdot e|\,dS
 \le 4\pi p/\sqrt3 .
\]
Since $p\le1.25$, we have
\[
 b\le\frac{5}{2\sqrt3}<\frac{100}{69}<1.45 .
\]
For sufficiently close generic directions the strict bound
$b<100/69$ persists by continuity of the normal moment.
Consequently $w\ge0.69 f$ in those directions as well. We approximate $e$ by generic directions and then
let the normal moment error tend to zero, as justified at
the start of the proof of Lemma~\ref{crit:lem:projections}.
Connectedness gives $b>0$ in the open projection interval.
We work first on compact subintervals of $(-1,1)$. Passage to the endpoints is justified
since $b$ tends to zero, $w$ is integrable and the fields are bounded.

For $0\le\mu<0.6$ put $H_0=1-2\mu/3$ and
$D_\mu(t)=L_{H_0,\mu}(t)$ for $|t|\le H_0$. By
\eqref{crit:proj:normal} the determining cubic now has a
unique root $n$ in $[0,1]$, since $H_0>\mu$. Thus
\[
 H_0+\mu(1-h^2)\ge th+D_\mu(t)\sqrt{1-h^2}
 \qquad (|h|\le1).
\]
Let $\eta(v,b)$, $|\eta|\le H_0$, be piecewise constant in $b$
and piecewise affine in $v$ with a possible jump at $v=c$.
Write $L(v,b)=\int_0^b\eta(v,z)\,dz$.
Integrate the last inequality for $h=\nu\cdot e$,
$t=\eta(v,b(v))$. The integral of the left side is
$p+o(1)$ as the direction approaches $e$. The integral of
$th$ is $-\tfrac14\int\eta b'\,dv$, and the term with the
square root is bounded from below by planar isoperimetry
and coarea. Integration by parts gives
\begin{align}
 4p+o(1)&\ge
 \int_{-1}^1\left[L_v(v,b(v))+2\sqrt{fw}\,D_\mu(\eta(v,b(v)))\right]dv
   -J,\label{crit:pin:area}\\
 J&=L(c-,b(c))-L(c+,b(c)).\notag
\end{align}
The chain rule is valid also on level sets at the area knots,
where $b'=0$ almost everywhere. Either adjacent branch can be used.
In the absence of a jump take $J=0$.

Put $t_* =\min_{|v|\le5/8} b(v)/f(v)^2$ and choose the sign
of the projection so that the minimum is attained at $c\ge0$.
When $t_0\le t_*\le t_1$, $c_0\le c\le c_1$, we have
\begin{equation}\label{crit:pin:cut}
 w(v)\le\frac1{t_0 f(v)}\quad (|v|\le5/8),\qquad
 t_0 f(c_1)^2\le b(c)\le t_1 f(c_0)^2 ,
\end{equation}
omitting the first bound when $t_0=0$.
When only the inequality $t_*\ge t_0$ is used, retain the
first bound with $J=0$.

Fixing a cut also gives a stronger perimeter estimate. For $v$ outside
$[c_0,c_1]$, let $x=\min(r_v,r_c)$ and $y=\max(r_v,r_c)$.
The two cuts give a partition of $E$ into three sets. Their
perimeters sum to $4\pi p+2\pi(b(v)+b(c))$. Hence
\begin{equation}\label{crit:pin:three}
 b(v)\ge 2\big(x^{2/3}+(y-x)^{2/3}+(1-y)^{2/3}-p\big)
            -t_1 f(c_0)^2 .
\end{equation}
The same inequality holds at $v=c$ by continuity. On a cell
disjoint from the interior of $[c_0,c_1]$, the sum of powers
is concave in $(r_v,r_c)$ on the corresponding rectangle.
We take its minimum over the four corners. For the continuous
field without a specified cut, omit \eqref{crit:pin:three}.

For any weight $A\ge0$ and any $Z>0$,
\eqref{crit:pin:area} yields
\begin{equation}\label{crit:pin:dual}
 \int_{-1}^1 A w\,dv\le
 Z(p+J/4)+\int_{-1}^1
 \left(Aw-\frac Z4 L_v-\frac Z2\sqrt{fw}\,D_\mu(\eta)\right)dv+o(1).
\end{equation}
On $[c_0,c_1]$ we take the larger upper bound from the two
fields. For $J$ we take the maximum over the second rectangle
in \eqref{crit:pin:cut}, using the field knots in $c$ and the area
knots in $b$, as well as the endpoints. This suffices by
bilinear interpolation.

Use the same kernel $K$ and function $B$ as in the variance
tests of Lemma~\ref{crit:lem:projections}.
The mean of $(x\cdot e)^2$ over $E$ equals $\int_{-1}^1 B w$
by Lemma~\ref{su:third:moments}. We interpolate affinely in $r_z$ in such a way as to avoid an error proportional to the
largest admissible $w$.

Take $z_i=i/n$, $-n\le i\le n$. On $[z_i,z_{i+1}]$ write
$x=r_{z_i}$, $y=r_{z_{i+1}}$, $q=r_v$, and
$\theta=(r_z-y)/(x-y)$. For $v$ outside this interval,
$K(z,v)$ is affine in $r_z$. For $v$ in it we have
\begin{align*}
 K(z,v)-\theta K(z_i,v)-(1-\theta)K(z_{i+1},v)
 &=\min\{\theta(x-q),(1-\theta)(q-y)\}\\
 &\le (x-q)(q-y)/(x-y).
\end{align*}
On each interior interval we add the last function, supported on that interval, to
both endpoint weights. On the first interval we add $q-y$ only to the right weight and
on the last we add $x-q$ only to the left weight. Thus the two exterior weights
remain zero. Denote the resulting weights by $A_i$.
If $U_i$ are upper bounds for $\int A_i w$, with $U_{\pm n}=0$,
then $B(z)\le\theta U_i+(1-\theta)U_{i+1}$. We use
\eqref{crit:pin:dual} first for $A_i$. For the final test, write
$U$ for the resulting continuous interpolant and let
$\ell=0.69 f$.
Since $w\ge\ell$, symmetry of $K$ gives
\begin{align*}
 \int B w &\le \int U(w-\ell)+\int B\ell
 =\int (U+B_\ell)w-\int U\ell,\\
 B_\ell(v)&=\int K(z,v)\ell(z)\,dz
 =0.69 f(v)^2(4-v^2)/24,\\
 \int U\ell&=0.46\sum_i(r_{z_i}-r_{z_{i+1}})
 (U_i+U_{i+1}).
\end{align*}
Thus the final weight in \eqref{crit:pin:dual} is $U+B_\ell$.
The finitely many errors from the normal moment
condition disappear upon passage to the chosen direction.
The sign of the direction does not affect the second moment.

Since $t_*\le b(0)<1.45$, the full domain for $(c,t_*)$ is
contained in $[0,5/8]\times[0,1.45]$. Divide at multiples
of $1/32$ and $0.001$, respectively. A continuous field uses
only the lower endpoint for $t_*$. A field with a jump may
use any enclosing interval with endpoints at multiples of
$1/S$, $S=16,32$, for the position. In either case take
$n=10$ or $16$, $\mu$ in thousandths between $0$ and $0.525$
and the following common area knots in hundredths,
\[
 0,3,5,8,12,18,25,35,45,55,65,75,85,95,105,125,165,250 .
\]
The variables of each of the $2n$ tests are $0<Z\le50$
in millionths and the values of $\eta$ at multiples of $1/S$
on the appropriate side of the cut. Use units of $1/(3\cdot10^6)$
for these values and impose $|\eta|\le H_0$ and the terminal
slope conditions below. At $d_+$ require the first upper bounds
$U_i$ to be at most $1$. Since the slope in $d$ is positive, a negative value excludes the whole cell. At $d_-$ subtract
$Z(d_+-d_-)$ from the corresponding upper bound and use the
larger of the result and zero.
Interpolation in $d$ is valid since the first bounds are affine
before taking the maximum with zero. In the last test the expression
on the right of \eqref{crit:pin:dual} with these interpolated weights
is affine in $d$ for fixed $w,b$. Thus the two endpoint checks
suffice.

Use $N=1600$ cells on each half
and the section bounds of the preceding projection calculation
with lower exponent parameter zero. We first omit the
interaction term across the cut. This gives $j<8.6,9.8,10$
on $[0.100,0.165]$, $[0.160,0.210]$, $[0.210,0.220]$
respectively. In $[0.220,0.230]$ this
gives $j<11$. We then take $J=11$ in the section bounds to
obtain $j<10$. In $[0.230,0.240]$ the same argument improves the initial bound $j<13$ to $j<10$.
In $[0.240,0.250]$ the successive upper bounds
are $27,18,15$, each used in the section estimates in the
next step. We use no radius bound in these tests. For a cell in the central interval take also the lower
bound $b\ge t_0\min f^2$. We also impose \eqref{crit:pin:three}
where applicable, replacing $p$ by its upper bound. The
two-thirds powers are rounded down in units of $10^{-5}$,
with each lower bound verified by cubing. Put $u=\sqrt{w}$.
If $b_-\le b\le b_+$ is a branch intersected with this
restriction, we have $\min f/b_+\le u^2\le\max f/b_-$,
omitting the last bound if $b_-=0$. Also $u^2\le W$ by the
section bound. On the branch starting at the area knot $b_j$,
\[
 L_v(v,f/u^2)=\int_0^{b_j}\eta_v(v,z)\,dz+
                  \eta_v(v,f/u^2)(f/u^2-b_j).
\]

We interpolate the integrand in \eqref{crit:pin:dual} in $v$ at
fixed $u$ and fixed branch. The function $D_\mu^2$ is concave,
since its second derivative on the open interval is
$-2(H_0+\mu+3\mu n^2)/(H_0-\mu+3\mu n^2)$. Thus
$\sqrt f\,D_\mu(\eta)$ is concave by concavity and
monotonicity of the geometric mean. In the term proportional to $-\eta_v f$
replace $f$ by $f+1/(4N^2)$ at the endpoints if $\eta_v<0$.
For $A_i$ add
\[
 \frac{3}{8N^2}+\frac{9}{64N^2(x-y)}
\]
at both endpoints, using the second term only on an interval
with the quadratic addition above. Here $|r'|\le3/4$, $|r''|\le3/2$, and the weight has first derivative in $q$ bounded by $2$ and second
derivative bounded in absolute value by $2/(x-y)$. For the interpolant add
$3|U_i-U_{i+1}|/(16N^2(x-y))$. Also add
$3/(40N^2)$ since $B_\ell''\ge-3/5$. All changes of formula in the
weights are at cell boundaries. Use \eqref{crit:proj:normal} to bound $D_\mu$ from below
and the same one-variable maximization as above to bound
each branch from above. The unit for $u$ is $1/(5\cdot10^5)$.
All square roots are enclosed by integer squaring.
The resulting upper bounds are integrated by the trapezoidal rule.

On the two terminal cells all slopes are nonnegative. The original
kernels $K$ and the final weight are at most $1000r_{|v|}$
there, since $n\le20$ and $0\le U_i\le1$.
With $w\le5(1-|v|)^{-1/9}$ their total contribution is
at most $7500(9/26)N^{-26/9}<10^{-5}$. For $i=\pm(n-1)$
add $r_{1-1/n}/100$ for the extra linear weight on one tip,
using $(45/8)N^{-8/9}<1/100$.
For each position cell $i/N\le c\le(i+1)/N$ retain only
$t_*$ intervals meeting
$[1/(f(i/N) W_i),1.45]$, where $W_i$ is the upper bound for
$w$ on that cell. This follows from $t_*=1/(w(c)f(c))$,
with $w=f/b$ at the cut.

Write $V(d)$ for the final upper sum including $-\int U\ell$,
and $J_*$ for the asserted upper bound on $j$ at the given
step. The numerical inequality on each $d$ interval is
\[
 \max_{\text{remaining cut cells}}
 \min_{\text{admissible fields and meshes}}
 \max_{d\in\{d_-,d_+\}}
    \big(V(d)-1/5-J_*d/3\big)<-2\cdot10^{-4}.
\]
More explicitly, on the successive intervals with endpoints
$100,165$ and $160,210,220,230,240,250$ in thousandths, the
largest upper bounds for $3(V(d)-1/5)/d$ at the two endpoints
in the final step are, respectively,
\[
 8.512,\quad9.614,\quad9.852,\quad9.904,\quad9.992,\quad14.449 .
\]
The $d$ ranges may be split at successive thousandths.
A bound obtained under a weaker moment restriction remains valid under the stronger
one. Summing over the
orthonormal basis gives the stated intermediate bounds.

We can now take $J=10$ in the section
estimates on each of the intervals $[0.160,0.210]$,
$[0.210,0.220]$ and $[0.220,0.230]$. With this input the
same minimization with $J_*=9.2$ gives the upper bounds
$9.166,9.121,9.194$ on $j$ in the indicated order.
On the last interval we allow $n=16$ and use both endpoints $0.220,0.230$ at each stage.
\end{proof}

\section{Boundary density, curvature and perimeter}
We estimate the two solid angles at a boundary point. A harmonic
filling bounds their deviation from a hemisphere at arbitrarily
small radii. Averaging these estimates over the boundary gives
the weighted inequalities needed to bound the perimeter.

\subsection{Solid angles and curvature at a boundary point}

For $x\in\partial E$ write
\[
 A_x(r)=\frac{1}{2\pi}\int_{\mathbb S^2}
     \mathbf1_E(x-r\omega)\,d\omega.
\]
With this normalization a hemisphere has mass one. Scaling the
test fields by the maximum of the absolute mean curvature gives
a pointwise estimate without successive a priori curvature bounds.

We first optimize the radial comparison for a given curvature bound $h$.
Write $\sigma=2^{1/3}$ and
\[
 \Phi(a)=(1+a)(3+a)2^{-a},\quad J(a)=at_{3-a}\Phi(a)/(1+a).
\]
For $0\le b\le0.26$ take
\[
 e\in\{0,0.00048,0.005468,0.01,0.024,0.065,0.10,0.1227,0.20,0.31\},
\]
omitting $e=0$ if $b=0$. Define
\[
 C_e(b)=
 \frac{3.216+t_{3-b}\big[3-\Phi(b)(4e/J(b))^{b/(1+b)}\big]}{1-e}.
\]
At $b=0$ take the right limit, evaluated below. For $0<r\le1/2$ set
\begin{equation}\label{crit:cap:family}
 \eta_{b,h}(r)=\max\left\{\eta_0(r),\
 \max_{e,K}\frac1{2(1+Kr^2)((1+e)/(1-e)+C_e(b)r/3)}\right\}.
\end{equation}
The first term takes the values
$0.149,0.103,0.075,0.056,0.043$ on the five intervals
$((i-1)/10,i/10]$, $1\le i\le5$. For each $e$ take the least
integer $1\le K\le1000$ satisfying, with $B=\max(K,h^2/16)$,
\begin{equation}\label{crit:cap:admissible}
 \frac{(1+Kr^2)C_e(b)}6\le
 \min\left\{\frac{K-(B-K)Br^2}{\sqrt B},\ \sqrt{2K-B}\right\},
 \qquad 2K\ge B .
\end{equation}
We omit $e$ if no such $K$ exists. For fixed $K$ both terms on
the right decrease as $B$ increases above $K$, so this choice
of $B$ is optimal. Since admissibility persists at smaller
radii, the lower bound is nonincreasing in $r$. We extend it
by zero for $r>1/2$.

The admissible real values of $K$ form a possibly empty closed
interval. Writing $D=h^2/16$ and $c=C_e(b)/6$, we obtain
\begin{equation*}
 \begin{aligned}
 c^2(1+Kr^2)^2&\le\min\{K,2K-D\},\\
 c\sqrt D(1+Kr^2)&\le K+(K-D)Dr^2 .
 \end{aligned}
\end{equation*}
For $K\le D$ these inequalities are precisely \eqref{crit:cap:admissible}.
For $K\ge D$ the first implies the second, since $\sqrt{KD}\le K$.
The admissible interval is therefore the intersection of the
prescribed range with the solution sets of two quadratic
inequalities and one linear inequality. Its least integer, if
any, maximizes the bound in \eqref{crit:cap:family}.

\begin{numericallemma}\label{crit:cap3:lemma}
Suppose $0<a\le0.26$ and $E$ is tied with the ball at
the crossing in the normalization $|E|=V_0$, with $d\le0.26$.
If $b\le a$ and $\|H\|_\infty\le h$, both $A_x(r)$ and
$2-A_x(r)$ are at least $\eta_{b,h}(r)$ almost everywhere.
For any $b\le a$ with
\[
 100b=5,6,8,10,12,14,15,16,17,18,19,20,21,22,23,24,25
\]
take the corresponding $h$ in
\[
 41,35,28,24,21,18,18,17,16,16,15,15,14,14,13,13,13.
\]
Then $-m<H<h$ with $m=h-2+\mathbf1_{\{100b=6\}}$.
\end{numericallemma}

\begin{proof}
The estimate for $\eta_0$ follows from Lemma~\ref{ang:dens:uniform}.
For the other bounds we use the comparison in
Lemmas~\ref{ang:dens:cap} and~\ref{ang:dens:strong}.
For either part $A$ of $B_r(x)$ cut out by $\partial E$, write
$\mu=|A|$ and $Z=A_x(r)$ or $2-A_x(r)$ according to the phase.
If $r\le1/2$, then
\[
 P(E;B_r(x))\le U\mu'+C\mu,\qquad \mu'=2\pi r^2Z
\]
provided
\begin{equation}\label{crit:cap3:comp}
 U\ge\frac{1+e}{1-e},\qquad
 C\ge\frac{3.216+t_s[3-\Phi(a)(4e/J(a))^{a/(1+a)}]}{1-e}.
\end{equation}
By the averaged translation inequality,
$4\pi t_s D_s(A)/D_s(B)\ge\mu(J(a)/a)(4\mu/P(A))^a$.
Adding $eP(A)$ to this lower bound, minimizing over $P(A)$
and using $P(A)=P(E;B_r(x))+\mu'$ gives the assertion.
For $e=0$ the nonnegativity of the interaction suffices.
The argument applies throughout $0<a\le0.26$.

For $a\ge b$, $C_e(b)$ suffices in \eqref{crit:cap3:comp}.
This follows at once for $e=0$. Otherwise put $l=\log\sigma$.
Since $-\partial_a\log t_{3-a}=l/(\sigma^a-1)\ge1/a-l$,
$J'/J\le l+1/3-\log2<0$. Thus $q=4e/J(b)\le4e/J(a)<0.4$
by $J(0.26)>3.1$. As shown in the proof of
Lemma~\ref{ang:dens:strong}, $G(a)=\Phi(a)q^{a/(1+a)}$ is
convex in $1-\sigma^{-a}$. Since $G(0)=3$ and $G(0.26)<3$,
$t_{3-a}(3-G(a))$ is positive and decreasing.
At $b=0$ we have $J(0)=3(\sigma-1)/l$, and the product in
$(1-e)C_e(0)$ has limit $(\sigma-1)(3\log(1/q)-4+3\log2)/l$.

Condition \eqref{crit:cap:admissible} is precisely the hypothesis
of Lemma~\ref{ang:dens:surface}. Its scaling assertion gives,
for $\|H\|_\infty\le Lh$, $L\ge1$, and either phase,
\begin{equation}\label{crit:cap3:rescale}
 Z\ge\eta(Lr),\qquad \eta=\eta_{b,h} .
\end{equation}
In particular $L=1$ proves the first assertion.

For both signs of the curvature we use the moment
\[
 W(a)=a\int_0^{1/2}\eta(r)(r^{a-1}-r^2)\,dr .
\]
The moment with $\eta(Lr)$ is at least $L^{-a}W(a)$ by dilation.
Applying the Euler equation first to the occupied and then
to the vacant directions gives
\begin{align*}
 H(x)&\le2+t_s(3+a-\Phi(a)L^{-a}W(a)),\\
 -H(x)&\le-2+0.26(1+a)+t_s(\Phi(a)(2-L^{-a}W(a))-3-a).
\end{align*}
In the first inequality we omit a nonnegative $r^2$ term
in the lower bound for the potential. The second follows by
comparison with $B_1(x)$ after subtracting one from the kernel,
as in Lemma~\ref{ang:angular:curv}.

For $L=1$ both bounds decrease with $a$ for fixed $\eta$.
To see this, write $\eta$ as a superposition of indicators
of initial intervals. Its right limit at zero is $1/2$ for the
listed $b,h$, by taking $e=0$, $K=B=200$ near zero. Hence
\[
 W(a)=\int_{(0,1/2]}(r^a-ar^3/3)\,d(-\eta)(r),\quad
 0\le W\le\tfrac12,\quad |W'|\le1/(2\mathrm e a)+1/48 .
\]
The measure includes the jump to zero at $1/2$. We have
$t_s>4$, $-t_s'/t_s\ge1/a-0.232$, $3+1.6a\le\Phi(a)\le3.44$
and $0<\Phi'(a)\le2$ by concavity of $\Phi$ and evaluation at
the endpoints. Differentiating the two bounds in $a$ and
dividing by $t_s$, we obtain the respective upper bounds
\begin{align*}
 &1+0.634/a+3.44/48-(1.28+a)(1/a-0.232)<0,\\
 &0.065+3+0.634/a+3.44/48-(1/a-0.232)(1.5+1.4a)<0 .
\end{align*}

The same moment estimate applies to logarithmic weights.
We partition the interval at the points
\begin{equation}\label{crit:cap:knots}
 800r\in\{0,1,4,8,16,40,60,80,112,144,160,168,240,320,400,800\}.
\end{equation}
On $I=(u,v]$ let $m_j=\int_I r^j\,d\mu(r)$ for a positive measure $\mu$.
By Cauchy--Schwarz applied to the square root of
$(1+Kr^2)(U+Cr/3)$ and its reciprocal,
\begin{equation}\label{crit:cap:moments}
 \int_I\eta\,d\mu\ge
 \max\left\{\eta_0(v)m_0,\
 \max_{K,U,C}\frac{m_0^2}{2[U(m_0+Km_2)+(C/3)(m_1+Km_3)]}\right\}.
\end{equation}
One may use any bound in \eqref{crit:cap:family} valid at $v$,
increasing $U,C$ if desired. The right side is taken to be zero
if $v>1/2$. For $W(b)$ we need only the intervals with
$v\le1/2$, on which
\[
 m_j=b\left(\frac{v^{b+j}-u^{b+j}}{b+j}
             -\frac{v^{3+j}-u^{3+j}}{3+j}\right).
\]
For $e=0,0.01,0.1$ we take $U=(1+e)/(1-e)$ and round $C_e(b)$
up to tenths before applying the interval criterion at $v$
with $1\le K\le200$. Denoting by $w$ the sum of the resulting
right sides of \eqref{crit:cap:moments}, we obtain numerically
\[
 \begin{aligned}
 \max_b\{2+t_{3-b}(3+b-\Phi(b)w)-h\}&<-0.13,\\
 \max_b\{-2+0.26(1+b)+t_{3-b}(\Phi(b)(2-w)-3-b)-m\}&<-0.06 .
 \end{aligned}
\]
Both maxima are over the seventeen values of $b$ in the statement.
For each power $x^{i/j}$ the bounds $k/10^{12}$ and
$(k+1)/10^{12}$ follow from $k^j\le10^{12j}x^i<(k+1)^j$.
We use lower bounds for the moments in the numerator and upper
bounds in the denominator. Both margins are smallest at $b=0.14$,
where they exceed $0.1322$ and $0.0629$, respectively.

Finally choose $L=\max(1,\|H\|_\infty/h)$, finite by regularity.
If $L>1$, either upper bound increases by at most
\[
 \tfrac12 t_s\Phi(a)(1-L^{-a})\le
 \tfrac12\cdot1.16\cdot3.44(L-1)<2(L-1).
\]
Since $m\le h$ and $h\ge13$, this contradicts $\|H\|_\infty=Lh$.
\end{proof}

To estimate the logarithmic moment of $|A_x-1|$, we use all the
trace curves on each sphere.

\begin{lemma}\label{crit:hf:main}
Suppose $0<a\le0.26$ and $E$ is tied with the ball at the
crossing, with $|E|=V_0$ and $d\le0.26$. Then
\[
 |H|<30,\qquad
 \int_0^1 |A_x(r)-1|\,\frac{dr}{r}<8.28\quad (x\in\partial E).
\]
In addition to the bounds in Lemma~\ref{crit:cap3:lemma}, for
$Z=A_x(r)$ and $Z=2-A_x(r)$ we have, almost everywhere,
\[
 Z\ge \frac{1}{2(1+57r^2)(U+Cr/3)}
 \qquad (0<r\le R)
\]
for the following ordered list of triples $(R,U,C)$
\[
 (0.10,1.011,18.8),\quad (0.18,1.05,13.8),\quad (0.21,1.14,10.7).
\]
\end{lemma}

\begin{proof}
Center all balls at $x\in\partial E$. For
$0<r\le R_0=1/250$ put
\[
 p_r=\frac{P(E;B_r)}{\pi r^2},\qquad
 L_r=\log(1/r),\qquad e_r=r(14+5L_r),\qquad \mu=p_r-e_r.
\]
At a regular value of the radial distance restricted to
$\partial E$ we claim that
\begin{equation}\label{crit:hf:comp}
 \mu\le \frac{P(F;\overline B_r)}{\pi r^2}
\end{equation}
for every $F$ of finite perimeter agreeing with $E$ outside
$\overline B_r$. The perimeter on the right includes a possible
jump at the sphere.

Write $b=|F|/V_0$, $w_+=|F\setminus E|$, $w_-=|E\setminus F|$.
Thus $w_++w_-\le V_0r^3$ and $|b-1|\le r^3$. Set
$\gamma=(1+a)/3$, $t=t_s$, $\kappa=4\pi t/D_s(B)$,
$\Phi=\Phi(a)$ as in \eqref{crit:cap3:comp}.
Comparing $E$ with $b^{-1/3}F$ and multiplying by $b^{2/3}$, we obtain
\begin{align*}
 P(E)-P(F) &\le4\pi[1-b^{2/3}+d(1-b^{-\gamma})
                  +t(b^{1-\gamma}-b^{2/3})]\\
 &\quad+b^{-\gamma}[\kappa(D_s(F)-D_s(E))-3t(w_+-w_-)].
\end{align*}
The first line is nonpositive for $b\ge1$ and bounded by
$3.18w_-$ for $b\le1$. The former follows since the first two terms
in brackets have negative derivative on $[1,1+R_0^3]$. For $b\le1$ we use
$1-b^{2/3}\le0.667(1-b)$,
$b^{1-\gamma}-b^{2/3}\le a|\log b|/3$ and $at\le1.16$.

We split the interaction at distance $r$. For a set $D$, the
contribution from distances below $r$, including the factor $\kappa$, is
\[
 t\Phi r^a|D|-\frac\kappa2
 \int_{D\times D^c}\mathbf1_{\{|y-z|<r\}}|y-z|^{a-3}\,dy\,dz.
\]
In the difference of these integrals it suffices to consider
pairs for $E$ with at least one point in $B_r$. Applying the
averaged translation bound to $E\cap B_r$ and $B_r\setminus E$,
whose perimeters sum to $2P(E;B_r)+4\pi r^2$, we see that the
excess over the volume term is at most
\[
 \frac{\kappa\pi r^{1+a}}{2(1+a)}
           (2P(E;B_r)+4\pi r^2)
 \le r(2P(E;B_r)+4\pi r^2)
\]
since $\kappa\pi/(2(1+a))=J(a)/4<1$.

For distances above $r$ we apply the bilinear form to
$\mathbf1_F-\mathbf1_E$ and $(\mathbf1_F+\mathbf1_E)/2$.
Dropping the negative part of the former and filling the shell
from $r$ to $(1+2r^3)^{1/3}$ for the latter gives the upper bound
$2t\Phi((1+2r^3)^{a/3}-r^a)w_+$.
After subtracting $3t(w_+-w_-)$, the coefficient of $w_+$
is at most
\[
 t\big[\Phi-3+\Phi(1-r^a)+4a\Phi r^3/3\big]
 \le 2.33+3.48L_r .
\]
Indeed $\Phi\le3+2a$ and
$1-\exp(-z)\le z/(1+z/2)$ for $z\ge0$, so
$\Phi(1-r^a)\le3a L_r$. The coefficient of $w_-$
is at most $t(3-\Phi r^a)\le3.48L_r$ before adding
the estimate for the first line. Since $b^{-\gamma}<1.000001$,
\[
 (1-2.01r)p_r\le
 \frac{P(F;\overline B_r)}{\pi r^2}+ r(8.4+4.7L_r).
\]
Filling or emptying the ball gives a minimum quotient of
$2\min(A_x(r),2-A_x(r))\le2$. Substitution first yields
$p_r<2.2$, whence the last inequality implies \eqref{crit:hf:comp}.

At the same regular radius, dilate by $1/r$ about $x$.
The trace on the unit sphere has boundary consisting of
finitely many closed $C^2$ curves $\gamma_i$ of lengths
$2\pi l_i$. Set $\lambda=\sum_i l_i$.
Parametrize each curve at constant speed on $[0,2\pi]$.
In its Fourier expansion denote by $c_{in}$ the mean square
of the component of frequency $n\ge0$, counting the sine
and cosine together. Then
\begin{equation}\label{crit:hf:fourier}
 \sum_{n\ge0}c_{in}=1,\qquad
 \sum_{n\ge1}n^2c_{in}=l_i^2,\qquad
 \mu\le\sum_i m_i,\quad m_i=\sum_{n\ge1}n c_{in}.
\end{equation}
For the last inequality extend $\gamma_i$ harmonically to
the disk. The area of the parametrized surface is at most
half the Dirichlet integral, which equals $\pi m_i$
by orthogonality.

The disks can be used simultaneously even when their images
intersect. To see this, orient the spherical phase as part of
the boundary of the unit ball and orient the disks so that the
boundary curves cancel. Cone each parametrized piece $Y$
to zero by the map $(t,z)\mapsto tY(z)$, $0\le t\le1$.
The signed multiplicity of the sum of these maps is an
integrable integer-valued function by the area formula.
Its distributional derivative is the oriented surface measure
up to sign, by Stokes' theorem applied to the pullback of
the flux form of a smooth vector field. The side terms cancel.
Inside the open ball the total variation is therefore at most
the sum of the disk areas. By the strict maximum principle,
each harmonic map takes the interior of its disk into the
open ball. Thus near every point of the sphere off the trace
curves, the inner multiplicity equals the indicator of the
spherical phase. Truncating the multiplicity to $[0,1]$ gives a
set with the prescribed trace and no greater variation.
This proves \eqref{crit:hf:fourier} by \eqref{crit:hf:comp}.

We have $m_i\le\min(l_i,l_i^2,(l_i^2+2)/3)$ by Cauchy--Schwarz,
$n\le n^2$ and $3n\le n^2+2$ for integer $n\ge0$. In particular
\begin{equation}\label{crit:hf:trace}
 \mu\le \min\{\lambda,\lambda^2,(\lambda^2+2)/3,2-2|A_x(r)-1|\}.
\end{equation}
For the third bound, $\lambda\ge2$ is immediate from $\mu\le2$.
If all $l_i\le1$, the sum of their squares is at most $\lambda^2$
for $\lambda\le1$ and at most $1+(\lambda-1)^2$ for
$1\le\lambda\le2$, which gives the bound in both cases.
If $l_1>1$ and $\lambda<2$, we use
$(l_1^2+2)/3+(\lambda-l_1)^2\le(\lambda^2+2)/3$.

Write $D=\lambda-\mu\ge0$. We show that
\begin{equation}\label{crit:hf:disk}
 0.45\le\mu\le1.10,\quad D\le0.04
 \quad\Longrightarrow\quad |A_x(r)-1|\le2\sqrt D .
\end{equation}
We have $0.9<\lambda\le1.14$ since
$\lambda\ge\sqrt{0.45}$ and $\lambda-\lambda^2\le D$.
For $\lambda\le1$ this also yields $1-\lambda\le D/0.9$.
For $\lambda>1$, \eqref{crit:hf:trace} gives
$(\lambda-1)(2-\lambda)\le3D$.
Hence $|\lambda-1|\le3.49D$.

Take $l=l_1=\max_i l_i$ and $v=\lambda-l$.
From $\mu\le l\lambda$ we have $l\ge1-D/\lambda>0.955$.
Thus $v\le0.185$ and $v-v^2\le D$, so $v\le1.23D$.
For the first curve suppress the index $1$ and put
$Q=l^2-m_1=\sum_{n\ge2}n(n-1)c_n$. Then
\[
 c_0+Q/2\le1-2m_1+l^2
 \le1-2\mu+2v^2+l^2
 \le 2D+(\lambda-1)^2\le2.49D .
\]
The first inequality follows termwise from
$(n-1)^2\ge n(n-1)/2$ for $n\ge2$.
Let $Y$ be the first Fourier mode. By Cauchy--Schwarz and
$\sum_{n\ge2}(n(n-1))^{-1}=1$,
\[
 \|\gamma_1-Y\|_{\infty}^2
 \le(\sqrt{c_0}+\sqrt{2Q})^2\le5(c_0+Q/2)<1/2 .
\]
In particular $Y$ is a nondegenerate ellipse centered at zero.
The projection of $\gamma_1$ on its plane has winding number
$\pm1$ about zero, since $\gamma_1\cdot Y>0$.
In the corresponding spherical coordinates write $z$ for
height and $\varphi$ for longitude. With bars denoting
averages over the parameter circle,
\[
 \overline{z^2}\le c_0+Q/2\le2.49D,\qquad
 \overline{(\varphi')^2}\le l^2\overline{(1-z^2)^{-1}}
     \le(1.14)^2(1+2\overline{z^2})<1.56 .
\]
The area of either side of $\gamma_1$, divided by $2\pi$,
differs from one by $|\overline{z\varphi'}|$.
Indeed the curve separates the poles and the area primitive
regular at the north pole is $(1-z)\,d\varphi$ up to sign.
Each remaining curve bounds a smaller spherical region of
normalized area at most $1-\sqrt{1-l_i^2}\le l_i^2$ by
spherical isoperimetry. Taking symmetric differences with
these regions, and taking the complement if necessary,
recovers the trace. Thus
\[
 |A_x(r)-1|\le\sqrt{1.56\cdot2.49D}+(1.23D)^2\le2\sqrt D .
\]
This proves \eqref{crit:hf:disk}.

Let a dot denote differentiation with respect to $\log r$.
By the coarea formula,
$\dot p_r\ge2(\lambda-p_r)=2D-2e_r$ as measures,
since the singular part of the derivative of $P(E;B_r)$
is nonnegative. The limit of $p_r$ at zero is one. Hence
\[
 p_r\ge1-2(e_r+5r),\qquad \mu>0.45
\]
using $e_r<0.167$ on the interval. Set
$u=p_r-1+13e_r$ and $y=\mu-1=u-14e_r$.
Then $0<u<3.34$, $-0.55<y\le1$ and
\begin{equation}\label{crit:hf:der}
 \dot u\ge2(D+(u-y)/3).
\end{equation}
Indeed $13(e_r-5r)-2e_r\ge28e_r/3$ for $r\le R_0$.
In particular $u$ increases. For $0\le y\le1$ we have
\[
 D\ge f(y)=\sqrt{1+3y}-1-y
   =\frac{y(1-y)}{1+y+\sqrt{1+3y}}.
\]

We claim that $|A_x(r)-1|\le g(u)\dot u$ almost everywhere,
where
\[
 g(u)=\begin{cases}
 \sqrt{3/u}&0<u\le0.09,\\
 3/(4u)&0.09<u\le0.45,\\
 1/u&0.45<u\le1,\\
 3\cdot1.55/(4(u+0.55))&1<u\le3.34.
 \end{cases}
\]
For $u\le0.09$ we have $D+(u-y)/3\ge u/3$,
since $f(y)\ge y/3$ for $0\le y\le0.09$.
If $D\le0.04$, apply \eqref{crit:hf:disk} and \eqref{crit:hf:der}.
If $D>0.04$, use \eqref{crit:hf:trace} to bound the quotient by
\[
 \frac{1-y}{4(0.04+(u-y)/3)}
 \le\frac{1-u}{0.16}\le\sqrt{3/u}.
\]
For $0.09<u\le1$ and $y\le0$, the same quotient with
$D\ge0$ is at most $3/(4u)$. For $0\le y\le u\le1$,
use $f(y)\ge yf(u)/u$ by concavity. A quotient of affine
functions takes its maximum at an endpoint, so the bound is
\[
 \max\left\{\frac3{4u},\frac{1+u+\sqrt{1+3u}}{4u}\right\}.
\]
This proves the bound on the two middle intervals. Finally, for
$u>1$ we use $(1-y)/(u-y)\le1.55/(u+0.55)$.

Integrating $g(u)\dot u$ against $dr/r$ gives at most the
integral of $g$ over the range of $u$, by the change of variables
inequality for monotone functions. Any singular increase can only
enlarge the latter integral. Thus
\begin{align*}
 \int_0^{R_0}|A_x(r)-1|\,\frac{dr}{r}
 &\le 2\sqrt{0.27}+\frac34\log5+\log(1/0.45)
       +\frac{3\cdot1.55}4\log(3.89/1.55)\\
 &<4.12 .
\end{align*}

By the estimate $Z\ge\eta_0$ in Lemma~\ref{crit:cap3:lemma},
the integral above $R_0$ is at most
\[
 \log250-0.149\log25-0.103\log2-0.075\log(3/2)
             -0.056\log(4/3)-0.043\log(5/4)<4.92 .
\]
Subtracting the potential of a hemisphere of radius one in
the Euler equation, we obtain
\begin{align*}
 H(x)&=2-(1+a)d+t(3+a-\Phi)\\
 &\quad-at\Phi\left(\int_0^1(A_x(r)-1)r^{a-1}\,dr+
                     \int_1^\infty A_x(r)r^{a-1}\,dr\right).
\end{align*}
The first line lies between $0.50$ and $1.33$, since
$3+1.6a\le\Phi\le3+2a$ and $1.12<at<1.16$.
By the volume constraint the last integral is bounded above
by $\int_0^1(2-A_x(r))r^2\,dr$.
Hence the expression in parentheses lies between $-I$ and $I+1/3$,
where $I=\int_0^1|A_x(r)-1|r^{a-1}\,dr$.
Also $at\Phi<4$ and $(\log(at\Phi))'\le0.232+2/3<1$
with differentiation in $a$. Thus $at\Phi r^a\le3.38$
on $0<r\le e^{-1}$, by the limit as $a\downarrow0$.
We conclude that
\begin{equation}\label{crit:hf:H}
 |H(x)|\le1.95+3.38\int_0^1|A_x(r)-1|\,\frac{dr}{r}
 <1.95+3.38(4.12+4.92)<33.
\end{equation}

We now improve the second integral using \eqref{crit:cap3:comp}.
For the three triples in the statement take
$e=0.005468,0.024,0.065$, respectively.
By convexity as in the proof of Lemma~\ref{crit:cap3:lemma},
it suffices to check
\[
 (1-e)C\ge3.216+1.16\left(
   3\log\frac{3.375}{4e}-(4-3\log2)\right),
\]
using $J(0)<3.375$ and the derivative of $G$ at zero.
All three inequalities hold. Apply Lemma~\ref{ang:dens:surface}
with $4\sqrt{69}$ in place of $h$, since
$2(1+69R^2)C/3\le4\sqrt{69}$ for these triples.
For the triple with $R=0.10$ we obtain
\[
 \int_{R_0}^{0.10}
   \frac{dr}{2r(1+69r^2)(U+Cr/3)}
 \ge\frac{1}{2U}\left(\log\frac{25(3U+CR_0)}{3U+0.10C}
   -\frac12\log\frac{1+0.69}{1+69R_0^2}\right)>1.235 .
\]
Here we used $(1+69r^2)^{-1}=1-69r^2/(1+69r^2)$ and
replaced $U+Cr/3$ by $U$ in the subtracted term.
Replacing $0.149\log25$ by $1.235$ in the estimate for the
integral above $R_0$ reduces the upper bound to less than $4.16$.
Thus the logarithmic integral is less than $8.28$, and
\eqref{crit:hf:H} yields $|H|<30$. The last three estimates follow
by using $4\sqrt{57}$ in Lemma~\ref{ang:dens:surface}.
\end{proof}

We now combine $|H|<30$ with coarea and the first variation
on the same spherical section.

\begin{numericallemma}\label{crit:extra:lemma}
Under the hypotheses of Lemma~\ref{crit:hf:main},
\[
 \int_0^1 |A_x(r)-1|\,\frac{dr}{r}<6.78 .
\]
Let $(100b_i)_{i=0}^{11}=(0,2,3,5,7,8,11,13,15,18,21,25)$.
Then
\[
 |H|<24-\max\{i:b_i\le a\}.
\]
\end{numericallemma}

\begin{proof}
We retain the notation $p_r,\mu,e_r,\lambda,D$ from the proof of
Lemma~\ref{crit:hf:main} and restrict attention to $0<r\le R_1=1/800$.
At a regular radius set
\[
 (A,B)=\frac1{2\pi r}\int_{\partial E\cap\partial B_r(x)}
 \big(\lvert\nabla_{\partial E}|z-x|\rvert^{-1},
      \lvert\nabla_{\partial E}|z-x|\rvert\big)\,ds_z .
\]
Applying the surface divergence theorem on $\partial E\cap B_r(x)$
to the vector field $z-x$ and using $|H|<30$, we obtain $|B-p_r|\le15rp_r$.
Also $A\ge B$ and $A+B\ge2\lambda$. The coarea formula now gives
\[
 \dot p_r\ge2(A-p_r)
 \ge\max\{-30rp_r,4(\lambda-p_r)-30rp_r\}
\]
with the same convention for the singular part as before.
Thus $p_r\ge e^{-30r}$. By \eqref{crit:hf:trace},
$p_r\le2+e_r<2.06$.

Set $y=\mu-1$ and now put $u=y+23e_r$, $\beta=0.156$.
Then
\[
 -0.10<y\le1,\qquad 0<u<2.37,\qquad
 u-1.37\le y\le u,\qquad
 \dot u\ge4(D+\beta(u-y)).
\]
Indeed $e_r/r\ge47.42$ and
$22(1-5/47.42)-4-30\cdot2.06/47.42>4\cdot23\beta$.

We bound $|A_x(r)-1|/\dot u$ from above by the following
function of $u$.
\[
 g_1(u)=\begin{cases}
 0.814/\sqrt u&0<u\le0.08,\\
 0.89/\sqrt u&0.08<u\le0.10,\\
 \displaystyle\max_{y=\pm0.10}
 \frac{1-y}{8(0.04+\beta(u-y))}&0.10<u\le1.47,\\
 (2.37-u)/(8\cdot1.37\beta)&1.47<u<2.37.
 \end{cases}
\]
For $y\le0.10$ and $D\le0.04$, combining \eqref{crit:hf:disk}
with $D\ge0.4y$ bounds the quotient by
\[
 \frac{\sqrt D}{2(0.61D+\beta u)}\le\frac{0.811}{\sqrt u}.
\]
For $0.10\le u\le0.16$ the latter expression is at most the
value at $y=0.10$. This follows by checking the endpoints and
using the concavity of $\sqrt u$. For $u\ge0.16$ the first
expression increases with $D$ up to $0.04$, where its value
is below the same bound.

If $y\le0.10$ and $D>0.04$, use \eqref{crit:hf:trace} to bound
the quotient by
\[
 \frac{1-y}{8(0.04+\beta(u-y))}.
\]
For $u\le0.10$ this expression increases with $y$ up to $y=u$,
where it equals $(1-u)/0.32$. Multiplying by $\sqrt u$ gives
upper bounds of $0.814$ and $0.89$ on the first two intervals,
respectively. For $u>0.10$ we take the larger of the two values
at $y=\pm0.10$.

For $0.10<y\le\min(1,u)$ we have $D\ge f(y)$ as in Lemma~\ref{crit:hf:main}.
Replacing $0.04$ by $f(y)$ in the preceding quotient makes the
denominator concave in $y$, so it suffices to check the endpoints.
At $y=0.10$ we have $f(y)>0.04$.
At $y=u\le1$ the quotient is bounded by
\[
 \frac{1+u+\sqrt{1+3u}}{8u}\le
 \frac{0.9}{8(0.04+\beta(u-0.10))}.
\]
For the latter inequality use $\sqrt{1+3u}\le1+1.5u$ and
check the quadratic inequality at $0.10$ and $1$ by convexity.
At $y=1$ use zero if $u>1$, or the preceding bound by passage
to the limit. Finally for $u>1.47$ use $D\ge0$ and $y\ge u-1.37$,
since $(1-y)/(u-y)$ then decreases in $y$.

Integrating as in Lemma~\ref{crit:hf:main}, and splitting
the maximum at $1-0.04/\beta$, we obtain
\[
 \int_0^{R_1}|A_x(r)-1|\,\frac{dr}{r}
 \le\int_0^{2.37} g_1(u)\,du
 <0.520+1.353+0.237=2.11 .
\]
Let $\eta_*(r)$ be the maximum of $\eta_0$ in
Lemma~\ref{crit:cap3:lemma} and the three lower bounds of
Lemma~\ref{crit:hf:main}, extended by zero beyond their
specified radii. Then
\[
 \int_0^1 |A_x(r)-1|r^{a-1}\,dr
 \le I(a)=2.11R_1^a+\int_{R_1}^1(1-\eta_*(r))r^{a-1}\,dr.
\]
The factor $at_s\Phi(a)$ in the Euler equation is at most
$K(a)=3.375(1+a)(1+a/3)2^{-5a/6}$ by $2\sinh(z/2)\ge z$
for $z=a\log\sigma$. Since $(\log K)'<1$, $K I$ decreases
on $[0,0.26]$. In fact
\[
 I'(a)+I(a)\le -5.68\cdot2.11 R_1^{0.26}
  +\int_{1/\mathrm e}^1 (1+\log r)\,\frac{dr}r<0 .
\]
As in the derivation of \eqref{crit:hf:H} this gives
$|H|\le C+K(a)I(a)$, with $C=1.04,1.11,1.22,1.29$ on
successive intervals separated at $0.04,0.10,0.18$.
Indeed on these intervals $\Phi(a)\ge3+ca$ with respectively
$c=1.86,1.80,1.70,1.64$ by concavity and endpoint evaluation.
Use $2-(c-1)\cdot1.12$ for the upper bound on the constant
part of $H$ and $4/3-0.50$ for the constant part of $-H$.

We return to the partition \eqref{crit:cap:knots}, omitting zero.
For each $k=0,\ldots,26$ we apply \eqref{crit:cap:moments} at $a=k/100$
with $m_j=(v^{a+j}-u^{a+j})/(a+j)$ and $m_0=\log(v/u)$ if $a=0$.
We retain only $\eta_0$ and those of the three bounds in
Lemma~\ref{crit:hf:main} that hold throughout $(u,v]$. Denoting the
right side of \eqref{crit:cap:moments} by $M(u,v)$, we obtain
\[
 I(a)\le I_k^+=2.11R_1^a+\sum_{(u,v]}[m_0-M(u,v)].
\]
For $100b_i=0,2,3,5,7,8,11,13,15,18,21,25$, $i=0,\dots,11$,
direct substitution gives
\[
 I_0^+<6.775,\qquad
 \max_{i,j}\left\{i+C_j+K(k/100)I_k^+\right\}<23.996,
 \quad k=\max(100b_i,j),
\]
where $j=0,4,10,18$ and $C_j$ is the corresponding constant
above. The bounds for the powers are those used in
\eqref{crit:cap:moments}. After reduction to $1\le x\le2$, we bound
the logarithms by summing $18$ terms of the series for $2\operatorname{arctanh}((x-1)/(x+1))$
and estimating the tail by a geometric series. For $a\ge b_i$ in
the $j$th range we have $a\ge k/100$, so the monotonicity of $KI$
gives $|H|<24-i$.
\end{proof}

Consequently for each $b\in\{0,0.01,\ldots,0.14\}$ with $b\le a$,
\begin{equation*}
 \min\{A_x(r),2-A_x(r)\}\ge\eta_{b,h}(r),\qquad
 h=24-\max\{i:b_i\le b\}.
\end{equation*}
This is \eqref{crit:cap3:rescale} with $L=1$.

\subsection{Angular deficit at every scale}

For $x\in\partial E$ put
\[
 \delta_x(r)=1-\frac1\pi\int_{\mathbb S^2}
    \mathbf1_E(x-r\omega)\nu(x)\cdot\omega\,d\omega,
 \qquad
 \delta(r)=\frac1{P(E)}\int_{\partial E}\delta_x(r)\,dS_x.
\]
Both functions are nonnegative. We estimate the singular part
of the potential in the norm
$\|f\|_2^2=P(E)^{-1}\int_{\partial E}|f|^2\,dS$.

For the dilation $F=\varrho E$, $\varrho=(at_s)^{1/(1+a)}$,
let $G_t$ denote the centered Gaussian density with covariance
$t^2\mathrm{Id}$, and set
\[
 \zeta(t)=1-\|\nabla G_t*\mathbf1_F\|_1/P(F),\qquad
 \Lambda(t)=\max\{1,(10^{-9}/t)^{1/2}\}.
\]

\begin{numericallemma}\label{crit:heat3:lemma}\label{crit:six}
Let $0<a\le0.26$ and suppose $E$ is a minimizer at the crossing,
with $|E|=V_0$ and $d\le0.26$. For $\ell>0$ we have
\begin{equation}\label{crit:heat3:delta}
 \int_0^\ell\delta(r)\,dr
 \le42\ell^3\max\{1,(4\cdot10^{-9}/\ell)^{1/2}\}.
\end{equation}
If $R\ge10^{-7}$ and $0\le b\le2$, then
\begin{equation}\label{crit:heat3:tail}
 \left\|\int_0^R |A_x(r)-1| r^{b-1}\,dr\right\|_2
 \le \frac{11.5}{1+b}R^{1+b}.
\end{equation}
Moreover for $z=2^{-13/8}$ and $\ell=2^{-n}$,
$n=7,9,11,13,16,18$, we have
\begin{equation}\label{crit:cur:zeta}
 \zeta(t)\le95t^2\quad(2^{-22}\le t\le1),\qquad
 \zeta(z\ell)\le90(z\ell)^2 .
\end{equation}
\end{numericallemma}

\begin{proof}
As in Section~\ref{ang:sec5},
$1.124<\varrho<1.125$ and $\varrho^3>\sqrt2$.
Then $F$ minimizes $\mathcal F=P+\alpha D_s$ at volume
$v=\varrho^3V_0$, with
$\alpha=(1+a)(3+a)/(2^{1+a}\pi)$.
Let $P_F=P(F)$, $u=P_F/v>2.66$, $S=\mathcal F(F)/v$.
By \eqref{su:tl:bal}, $S\le3/a+3.04$.
We claim
\begin{equation}\label{crit:heat3:zeta}
 \zeta(\sigma)\le120\sigma^2\Lambda(\sigma).
\end{equation}

The initial estimate in both cases follows from the Gaussian
isoperimetric profile $I(w)=\phi(\Phi_{\rm n}^{-1}(w))$, where
$\phi,\Phi_{\rm n}$ are the standard normal density and distribution function.
The elementary inequality
\[
 w-w^{3/2}\le I(w)/2\qquad(0\le w\le1)
\]
follows from concavity of $I(w)-2w+2w^{3/2}$ and its zero
endpoint values. Indeed $I''=-1/I$, so we need only show
$I(w)/\sqrt w\le2/3$. Write $w=\Phi_{\rm n}(-x)$.
The logarithmic derivative in $x$ of $\phi(x)/\sqrt w$ is
$-x+\phi(x)/(2w)$. For $x>0$,
\[
 2xw/\phi(x)=2\int_0^\infty e^{-u-u^2/(2x^2)}\,du
\]
increases from zero and exceeds one at $x=2/3$. For the
last assertion, the bound $e^{-t^2/2}\le1-t^2/3$ on $0\le t\le2/3$ gives
$\Phi_{\rm n}(-2/3)\ge1/2-(2/5)(2/3-8/243)$, while
$\phi(2/3)<(2/5)/(1+2/9)$. Hence the maximum occurs at
$0<x<2/3$ with $\phi(x)=2xw$. Its square is
$2x\phi(x)\le(4/3)\phi(2/3)<4/9$, as claimed.

For $f=G_\sigma*\mathbf1_F$ we have
$\int I(f)\le\sigma P_F$ by \eqref{su:tl:bv}. Thus
$\int f^{3/2}\ge v-\sigma P_F/2$. Coarea, isoperimetry and
the triangle inequality in $L^{3/2}$ give
\begin{equation}\label{crit:heat:initial}
 1-\zeta(\sigma)\ge\frac{(1-u\sigma/2)_+^{2/3}}{1+d}
 \ge\frac{(1-1.682\sigma)_+^{2/3}}{1.26}
\end{equation}
since $u=3(1+d)/\varrho$. This also gives
$\zeta(\sigma)\le\min(1,0.21+1.51\sigma)$.

We use the Gaussian level set $A$ in \eqref{su:tl:levels}, now
with $0<\sigma\le1/8$, correlation length $L>1.6\sigma$,
$\epsilon=0.15\sigma$, $l=|\log\epsilon|$.
Adapting \eqref{su:in:associate} to the present volumes, for
$0<a\le0.26$ we obtain
\begin{align}
 \frac{Sv-\mathbb E\mathcal F(A)}{P_F\sigma^2}
 &\le0.30+\Gamma_l\frac{\operatorname{Var}|A|}{vP_F\sigma^2},
 \label{crit:heat3:volume}\\
 \Gamma_l&=3.25+1.26l+0.0031(1.02+l)^2.\notag
\end{align}
To prove this estimate, put $x=|A|/v$,
$\beta=(1+a)/3$, $c=2\pi\alpha\epsilon^a/a$ and
\[
 J=2\pi\alpha\,1.5^{a/3}/a,\qquad G(t)=Jt^{a/3}-c.
\]
The annulus estimate in the proof of \eqref{su:in:gain} holds
with $G(\max(1,x))$, since $\varrho^3+\epsilon^3<1.5$.
We have
\[
 3/a+1.95<J<3/a+2.34,\quad aJ<3.62,\quad
 G(1)>7,\quad (S-c)/G(1)<1.17.
\]
Indeed $aJ/3=(1+a)(1+a/3)\exp(-\theta a)$ with
$0.55<\theta=\log2-\tfrac13\log(1.5)<0.56$.
The lower bound follows by replacing the exponential by
$1-0.56a$. For the upper bound, concavity gives the tangent
line at zero as a majorant of the product. Also
$G(1)\ge3(1-e^{-al})/a>7$ for $l\ge3.97$.

Apply positive association to the increasing function
$\beta(x-1)G(1)/G(\max(1,x))$. By \eqref{su:in:gain} and
dilation we obtain, as in the proof of \eqref{su:in:associate},
\begin{align*}
 S-\mathbb E\mathcal F(A)/v
 &\le\left(\beta G(1)+\frac{(S-J)_++aJ}3
          +1.17\beta G'(1)\right)\operatorname{Var}x+\mathbb E D_1(x),\\
 D_1(x)&=\frac{\epsilon(1-x^{-\beta})}{1-\epsilon x^{-\beta}}
    (Sx^{2/3}-cx^{1-\beta})\quad(x>1),
\end{align*}
where $D_1=0$ for $x\le1$. Here one may assume
$\mathbb E\mathcal F(A)\le Sv$. The power estimates remain valid
since $1/2\le1-\beta\le2/3$.
As $S-c\le3.04+3l$, $ac\le3.62$ and $\beta\le0.42$, we have
\[
 D_1(x)\le0.065\sigma\left[(3.04+3l)(x-1)_+
             +(2.23+l)(x-1)^2\right]
\]
by $x^\beta-1\le\beta(x-1)$,
$x^{2/3-\beta}\le1+(x-1)/3$ and
$x^{2/3-\beta}\log x\le x-1$ for $x>1$.
The quadratic coefficient is at most $0.051$.
Since $G(1)\le2.34+3l$ and $G'(1)<1.21$, the total
coefficient of $\operatorname{Var} x$ is at most $3.25+1.26l$.
For the linear term use $\mathbb E(x-1)_+\le\sqrt{\operatorname{Var}x}/2$.
After dividing by $u\sigma^2$ it is at most
\[
 0.098(1.02+l)\sqrt{\frac{\operatorname{Var}|A|}{uvP_F\sigma^2}}
 \le0.30+0.0031(1.02+l)^2
            \frac{\operatorname{Var}|A|}{vP_F\sigma^2}
\]
by $u>2.66$. This proves \eqref{crit:heat3:volume}.

Let $C_\sigma,R_\sigma$ be as in Section~\ref{su:sec8}, namely the
covariance integral and the change in averaged overlap under
convolution, both divided by $P_F$. Combining the Hermite comparison
\eqref{su:tl:heatcomp} with \eqref{crit:heat3:volume}, we obtain
\begin{align}
 (1-1.6\sigma/L)\zeta(\sigma)
 &\le(\sigma/L)^2+0.30\sigma^2
    +\Gamma_l\frac{\operatorname{Var}|A|}{vP_F}\notag\\
 &\quad+\int_0^L k(a)r^a(1-r^2/L^2)^{(1-a)/2}
                   R_\sigma(r)\,\frac{dr}{r},\label{crit:heat3:test}
\end{align}
where $k(a)=\alpha\pi^{3/2}2^{a/2}/\Gamma((3-a)/2)$.
The spectral argument and \eqref{su:tl:translation}, \eqref{su:tl:subtract}, \eqref{su:tl:projection}, \eqref{su:tl:band}
hold on this entire interval. We have
$k(a)\le3\exp(1.02a)\le3\cdot2^{3a/2}$ by logarithmic
differentiation as in Section~\ref{su:sec8}.

For $\sigma\ge2^{-22}$ a single iteration gives both
\eqref{crit:heat3:zeta} and \eqref{crit:cur:zeta}. We follow the proof
of \eqref{su:tf:loss} with three modifications. At each step we
retain \eqref{crit:heat:initial} and replace the volume and
additive errors by those in \eqref{crit:heat3:test}.
For $R_\sigma(r)$ we sharpen the first bound to
$0.465r\zeta(\sqrt{\sigma^2+0.36r^2})$ and take the smaller
of $0.90\zeta(\sqrt{r^2+2\sigma^2})$ and
$1.16\zeta(\sqrt{r^2/2+\sigma^2})$.

More precisely, let $q=2^{1/32}$, $\sigma=q^{-i}$ and
$L=\sigma q^p$, $32\le p\le i$. In the variable $y=r/\sigma$
we use the same intervals $(0,1)$ and $[q^{j-1},q^j]$,
$1\le j\le p$. On each interval we evaluate the upper bound
$k(a)r^a\le3\max(1,(2^{13/8}r)^{0.26})$ at the right endpoint
and the weight $(1-y^2/q^{2p})^{0.37}$ at the left endpoint.
For $y<1$ we have $\sqrt{1+0.36y^2}\le q^8$. Rounding the scales
in the bounds for $\zeta$ upwards gives indices strictly less
than $i$. The variance estimate follows from \eqref{su:tf:variance}
and $(2\pi)^{3/2}/v<2.67$. Denote the successive upper bounds for
$\zeta(q^{-i})$ by $Z_i$, starting with \eqref{crit:heat:initial}.
For $96\le i\le704$ we take the minimum of this initial bound and
the bound in \eqref{crit:heat3:test} with
\[
 p=i-\min\{8+\lfloor i/3\rfloor,\,67+\lfloor i/120\rfloor\}.
\]
Using $\log2<0.6932$ and $l<1.90+0.6932i/32$, with integer
roots and division rounded outwards in units of $10^{-37}$,
we obtain for this single choice
\[
 \max_{0\le i<704} Z_i q^{2(i+1)}<94.51,\qquad
 \max_{i=32n+52} Z_i q^{2i}<89.88
\]
for the six listed $n$. Monotonicity of $\zeta$ gives the bounds
at intermediate scales, and $\zeta\le1$ suffices above one.
In subsequent applications one may minimize over all admissible
$p$ at each step.

Suppose $0<\sigma\le2^{-22}$ and that \eqref{crit:heat3:zeta}
holds at every larger scale. By continuity it is enough to
prove a strict inequality at $\sigma$. Write $\Lambda=\Lambda(\sigma)$.
At larger scales $t$ use $\zeta(t)\le\Lambda U(t)$, where
\[
 U(t)=\min(120t^2,0.2245+1.51t,1).
\]
The first two terms agree at $1/20$. In the proof of
\eqref{su:tl:super} we use this $U$ and
\[
 \mathcal H(b)=\frac{U(b)}b+\int_0^b\frac{U(t)}{t^2}\,dt
 =\begin{cases}
 240b & b\le1/20,\\
 12+1.51\log(20\min(b,0.7755/1.51))& b>1/20.
 \end{cases}
\]
Thus $\mathcal H<15.53$ and $U(\sqrt t)$ has Lipschitz
constant $120$. The proof of \eqref{su:tl:vbound} gives
\[
 \frac{\operatorname{Var}|A|}{vP_F\sigma^2}
 \le 2.67 L^2 (0.94+12.5\Lambda L)
\]
since $0.798\cdot15.53+151\sigma<12.5$. Take
$L=L_0/\sqrt\Lambda$, $L_0=0.18$. Write
$z=\max\{0,\log(10^{-9}/\sigma)\}$, so $\Lambda=e^{z/2}$. The first three terms on the right
of \eqref{crit:heat3:test}, divided by $\Lambda\sigma^2$, are at most
\[
 L_0^{-2}+0.30+
 2.67L_0^2(0.94+12.5L_0)\Gamma_l e^{-3z/4}<40.5
\]
because $l<22.63+z$ and $\Gamma_{22.63+z}e^{-3z/4}<33.7$.

For the integral, $k(a)r^a\le3$ when $r\le L_0$.
Set $r_0=0.4\sigma^{2/3}$. The estimate \eqref{su:tl:translation}
on $(0,r_0)$ contributes at most
$3\cdot0.465\cdot120(r_0+0.12r_0^3/\sigma^2)<1.3$
after division by $\Lambda\sigma^2$.
On $[r_0,L]$ the fourth bound in the proof of
\eqref{su:tl:super} gives
\begin{align*}
 \frac{R_\sigma(r)}{\Lambda\sigma^2}
 &\le P_0(r)+\frac{0.399\sigma^2}{2r^3}
             +\frac{1.16\cdot120\sigma^2}{r}
             +\frac{0.798\cdot120\sigma}{0.636},\\
 P_0(r)&=\frac{\min(0.399,69.6r^2)}{r}
             +0.798\mathcal H(r/\sqrt2).
\end{align*}
After integration against $3\,dr/r$ on $[r_0,L_0]$, the last
three terms contribute at most
\[
 \frac{0.399}{2(0.4)^3}
 +1044\sigma^{4/3}+452\sigma\log(L_0/r_0)<3.2,
\]
by evaluation at $\sigma=2^{-22}$. For
$J_i=3\int_0^{L_0}(r/L_0)^iP_0(r)\,dr/r$ we have
\[
 J_0<82.13,\qquad J_2>19.32,\qquad J_4>9.90.
\]
To see all three bounds at once, scale $r$ by $L_0$ and split
the two terms of $P_0$ at
$y=\sqrt{0.399/69.6}/L_0$ and $x=\sqrt2/(20L_0)$ respectively.
Direct integration yields
\[
 \begin{aligned}
 \frac{J_i}3={}&69.6L_0\frac{y^{i+1}}{i+1}
     +\frac{0.399}{L_0}\frac{1-y^{i-1}}{i-1}\\
 &+0.798\left[12\frac{x^i}{i+1}+12\frac{1-x^i}i+
  1.51\frac{i\log(1/x)-1+x^i}{i^2}\right].
 \end{aligned}
\]
At $i=0$ the last two quotients are $\log(1/x)$ and
$\frac12\log^2(1/x)$. By squaring,
$0.420638<y<0.420639$ and $0.39283710<x<0.39283711$.
For $w=(1-x)/(1+x)<0.436$,
\[
 \begin{aligned}
 0.934360&<2\sum_{k=0}^8\frac{w^{2k+1}}{2k+1}
 <\log(1/x)\\
 &\le2\sum_{k=0}^8\frac{w^{2k+1}}{2k+1}
   +\frac{2w^{19}}{19(1-w^2)}<0.934361.
 \end{aligned}
\]
Substitution gives the stated bounds.
Since $(1-x)^{0.37}\le1-0.37x-0.116x^2$ on $[0,1]$, the
remaining integral is at most $J_0-0.37J_2-0.116J_4<74$.
Thus
\[
 \frac{\zeta(\sigma)}{\Lambda\sigma^2}
 \le\frac{40.5+1.3+3.2+74}{1-1.6\sigma/L}<120 .
\]
This proves \eqref{crit:heat3:zeta} at every scale.

The line averaging estimate \eqref{su:tl:intdelta} for $F$,
rescaled to $E$, gives for $t=\ell/\sqrt{12}$
\[
 \int_0^\ell\delta(r)\,dr
 \le e^{3/2}\int_0^\infty e^{-r^2/(8t^2)}\delta(r)\,dr
 \le e^{3/2}\sqrt{2\pi}\,t\zeta(\varrho t).
\]
Since $120e^{3/2}\sqrt{2\pi}(1.125)^2/12^{3/2}<42$,
we obtain \eqref{crit:heat3:delta}. Among sets of fixed mass the
spherical cap maximizes the first normal moment, so
$|A_x(r)-1|^2\le\delta_x(r)$. For $0\le b\le2$,
Cauchy--Schwarz with weight $r^b$ bounds the square in
\eqref{crit:heat3:tail} by
\[
 \frac{R^{1+b}}{1+b}\int_0^R r^{b-2}\delta(r)\,dr.
\]
Integration by parts in \eqref{crit:heat3:delta} bounds the
integral by
\[
 \frac{42}{1+b}\left(3R^{1+b}
      +\frac{2-b}{1+2b}(4\cdot10^{-9})^{1+b}\right).
\]
Since $4\cdot10^{-9}/R\le0.04$, we obtain \eqref{crit:heat3:tail} for $0\le b\le2$.
\end{proof}

The following Gaussian estimate also applies when the constant
$90$ in \eqref{crit:cur:zeta} can be reduced. For
$\theta=\varrho^2/(8z^2)$, set
\[
 G(v)=\exp\!\big(\min\{1.50(1-v^2),1.51(1-v^2)\}\big).
\]
Since $0.32420<z<0.32421$ and $1.124<\varrho<1.125$,
we have $1.50<\theta<1.506$. Thus
$\mathbf1_{[0,1]}(v)\le G(v)\le\exp(\theta(1-v^2))$ for
$v\ge0$. If $\zeta(z\ell)\le C\,(z\ell)^2$, the Gaussian
line estimate of Lemma~\ref{crit:heat3:lemma}, applied with
$t=z\ell/\varrho$, gives
\begin{equation}\label{crit:cur:scalebound}
 \int_0^\infty G(r/\ell)\delta(r)\,dr
 \le e^\theta\sqrt{2\pi}\,t\zeta(z\ell)
 \le 0.343\,C\ell^3 .
\end{equation}
Indeed $e^{1.506}<4.509$ by the exponential series, and
$4.509\cdot2.507\cdot0.32421^3<0.343\cdot1.124$.

\subsection{Angular estimates with a singular weight}

\begin{numericallemma}\label{crit:curves:perimeter}
Suppose $0<a\le0.26$ and $E$ is a minimizer tied with
the ball at $t_s$. Then $1000d<U_i$ whenever $1000a\ge L_i$,
where for $i=0,\ldots,5$ we set
\[
 (L_i)=(20,40,65,115,165,210),\qquad
 (U_i)=(240,235,230,220,210,200).
\]
\end{numericallemma}

\begin{proof}
Lemmas~\ref{ang:cap:bound} and~\ref{crit:hf:main} give
$p<5/4$ and $|H|<30$ at the crossing.
We use a singular weight at short distances. In the screened
term the error estimates in the parallel comparison control
the contribution of the bounded components of the complement.

Let $\delta$ be the angular deficit in Lemma~\ref{crit:heat3:lemma}.
For the seven lengths
\[
 10^6(\ell_i)=(30,100,500,2000,6000,15000,24000)
\]
and for $w_i\ge0$, put
\begin{align*}
 N(r)&=w_1\sqrt{\frac{\ell_1}{1.125r^3}}\,
         e^{-(1.125r/\ell_1)^2}
      +1.124\sum_{i=2}^7\frac{w_i}{\ell_i}e^{-(1.125r/\ell_i)^2},\\
 L&=65w_1\ell_1^2+13.3\sum_{i=2}^7w_i\ell_i^2.
\end{align*}
Then
\begin{equation}\label{crit:curves:near}
 \int_0^\infty N(r)\delta(r)\,dr\le L,\qquad
 \int_{\partial E}H_+\,dS<5.3P(E).
\end{equation}

The preliminary tests of Section~\ref{su:sec9}
apply to the dilation $F=\varrho E$ of Lemma~\ref{crit:heat3:lemma}.
Indeed $\varrho^3>\sqrt2$, $0<3p/\varrho<4.5$ and $S_0\le3.04$
by the two-ball comparison. Rescaling the bound on the positive
curvature introduces a factor of at most $1.125$, and $4.7\cdot1.125<5.3$.
By \eqref{crit:heat3:zeta} and the Gaussian line estimate,
\[
 \int_0^\infty e^{-(r/\ell)^2}\delta(r/\varrho)\,dr
 \le\frac{\sqrt{2\pi}}{\sqrt8}\ell\,\zeta(\ell/\sqrt8)
 \le13.3\ell^3\,\Lambda(\ell/\sqrt8).
\]
For the first length $\ell=\ell_1$, we use the identity
\[
 r^{-3/2}=\frac{\ell^{-3/2}}{\Gamma(3/4)}
          \int_0^\infty u^{-1/4} e^{-u(r/\ell)^2}\,du .
\]
The bound for the integral against
$\sqrt{\ell}\,r^{-3/2}e^{-(r/\ell)^2}$ becomes
\[
 \frac{13.3\ell^2}{\Gamma(3/4)}
 \int_0^\infty u^{-1/4}(1+u)^{-3/2}
       [1+0.01(1+u)^{1/4}]\,du<65\ell^2 .
\]
Here $\Gamma(3/4)\ge16/21$ follows by integrating
$t^{-1/4}(1-t)$ on $[0,1]$. Splitting at $u=1$ bounds the
integral by $8/3+0.01\cdot10/3$. Rescaling gives the weights
displayed above.

Use the signed estimate and the boundary correction
of Sections~\ref{su:sec3} and~\ref{su:sec4}. Write
\[
 \Theta_\kappa(h)=|h|+\kappa-\sqrt{\kappa^2+2\kappa |h|},
 \quad A_\kappa=\frac1{4\pi}\int_{\partial E}\Theta_\kappa(H)\,dS,
 \quad \theta=1.8 .
\]
Let $j$ denote the test index and $\kappa=0.84$ the screening
parameter. For even indices we assume $A_\kappa\le\theta$
and use the boundary correction with coefficient $\alpha$ of
either sign. For odd indices we use $A_\kappa\ge\theta$ with
multiplier $\eta\ge0$. Thus $\eta=0$ in the even tests and
$\alpha=0$ in the odd tests. In the latter case we take
$\tau=1.15$ and delay $t_0=0.85$ in Lemma~\ref{su:thl:exterior}.
The delay condition follows from
\eqref{crit:curves:near}, $\tau t_0<1$ and
$3.78(1+5.3t_0)+3t_0^2<54/\tau^2$.

In the even tests we take $\tau=1.34$ and $t_0=1.40$.
Since $\tau t_0>1$, we modify the exterior comparison.
In the notation of Lemma~\ref{su:thl:exterior}, let $\Omega_t$
be the largest enclosure with obstacle $E+B_t$ and put
\[
 A_t=P(\Omega_t)/V_0,\quad \widetilde A_t=A_t-3(1+t)^2,
 \qquad d\xi=V_0^{-1}d|\Omega_t|-A_t\,dt .
\]
Both $\widetilde A_t$ and $d\xi$ are nonnegative.
Write $h_0=V_0^{-1}\int_{\partial\Omega_0}H_0\,dS$.
By the contact property and $|h|=\Theta_\kappa(h)+
\sqrt{2\kappa\Theta_\kappa(h)}$,
\[
 h_0\le3(\theta+\sqrt{2\kappa\theta p})<11.24,\qquad
 A_0\le3p\le3.75 .
\]
Set
\[
 \gamma=2\tau^2/9,\qquad
 J(t)=\widetilde A_t\mathbf1_{\{A_t\ge54/\tau^2\}},\qquad
 B(t)=A_0-3+(h_0-6)t.
\]
Before imposing any delay, the parallel comparison of
Lemma~\ref{su:thl:exterior} gives
\[
 \widetilde A_t\le B(t)+
 \gamma\int_0^t(t-r)J(r)\,dr+
 \tau\int_{(0,t]}(\tau(t-r)-1)\,d\xi(r).
\]
For $0\le t\le t_0$,
\[
 B(t)\le0.75+5.24t
 \le\tfrac23\big[54/\tau^2-3(1+t)^2\big].
\]
Hence $J(t)>0$ implies $B(t)\le2J(t)/3$ on this interval.
On the whole half-line we therefore have
\[
 J(t)\le B(t)\mathbf1_{\{t\ge t_0\}}+
 3\gamma\int_0^t(t-r)J(r)\,dr+
 3\tau\int_{(0,t]}(\tau(t-r)-1)_+\,d\xi(r).
\]
For $t\ge t_0$ this follows directly from $J(t)\le\widetilde A_t$.

Consequently, for each exterior pair with
$Z=z_i+z_j$ and $x=Zt_0$, the Laplace transforms
$X,\Delta,X_*$ of $A_t\,dt,d\xi,J(t)\,dt$ at $Z$ satisfy
\[
 \begin{aligned}
 Z^2 X+\tau(Z-\tau)\Delta
   &\le ZA_0+h_0+6/Z+\gamma X_*,\\
 (Z^2-c_*\gamma)X_*
   &\le e^{-x}[Z(A_0-3)+(1+x)(h_0-6)]
                              +c_*\tau^2e^{-Z/\tau}\Delta,
 \end{aligned}
\]
where $c_*=3$. The original delay gives the same estimates in
the odd tests with $c_*=1$. Thus the delay coefficient in
Lemma~\ref{su:thl:exterior} is $\gamma e^{-x}/(Z^2-c_*\gamma)$.
We can discard the coefficient of $\Delta$ when
\[
 \tau\left(Z-\tau-\frac{\tau c_*\gamma e^{-Z/\tau}}{Z^2-c_*\gamma}\right)
 \frac{z_iz_j+\kappa^2}{Z^2}\ge\kappa^2.
\]
All other steps of the screened estimate are unchanged.

We group the tests in pairs $j=2i,2i+1$. For $0\le i\le4$ we
take $R=9.35$, $1000+U_i\le1000p\le1250$ and $L_i\le1000a\le L_{i+1}$,
extending the last interval to $260$. Thus the upper endpoints
for $1000a$ are $40,65,115,165,260$ and the lower endpoints for
$1000p$ are $1240,1235,1230,1220,1210$, respectively.
For $i=5$ we take $R=5.40$ with
$210\le1000a\le260$, $1200\le1000p\le1210$.
The diameter bounds $\operatorname{diam}E<R$ follow from
Lemma~\ref{crit:lem:projections}. For the last pair we first
use the conclusion for the preceding pair.

We take $z_3=8\kappa$ and use the notation of
Section~\ref{joint:radial} for the remaining rates and the
exterior and interior coefficients. Write
\[
 \mathbf X_j=10^5(c_1,c_2,c_3,b_0,u,w,v),\qquad
 \mathbf Y_j=10^9(C_0,C_1,C_2,C_3,C_4).
\]
A star denotes the common choice for odd $j$. We take
$(z_1,z_2)/\kappa=(1.804,5.700)$ for odd $j$, and for even $j$
we take $z_1/\kappa=1.760$ with the successive values
\[
 z_2/\kappa=7.751,7.751,7.836,7.801,7.750,7.750.
\]
The coefficient vectors are
\[
\begin{aligned}
 \mathbf X_{0}&=(11629,544,487,42971,23899,18047,12263),\\
 \mathbf X_{2}&=(11661,652,388,43292,23982,18113,12342),\\
 \mathbf X_{4}&=(11729,1048,1,44178,24063,18060,12435),\\
 \mathbf X_{6}&=(11795,1064,1,44883,24233,18188,12600),\\
 \mathbf X_{8}&=(11893,1085,1,46963,24407,18052,12760),\\
 \mathbf X_{10}&=(11980,1091,1,47934,24583,18100,12870),\\
 \mathbf X_{*}&=(11753,1,963,45379,24061,18208,12866).
\end{aligned}
\]

To estimate the curvature cost here and below, for any $h_c>0$
we take
\[
 h_*=\max(h,-\tau),\qquad z=\min(h_c,h_*),\qquad
 \Phi(h)=C_2z+C_3z^2+C_4(h_*-z).
\]
Indeed the interior test on $[0,b_0]$ has weight
\[
 g'(t)^2+(G-g(t))[2-\kappa^2(2f(0)+G+g(t))]\ge0,\quad
 G=g(b_0),
\]
since $0\le g\le G$ and $\kappa^2(f(0)+G)\le1$.
Hence $(1-h_*t/2)_+^2\le(1-zt/2)^2$ allows us to use $z$ in
the interior quadratic without changing the exterior linear term,
whose slope is $15M_0/2$. The conditions
$C_2\ge2\tau C_3>0$ and $C_2+2h_cC_3\le C_4$ make the cost
nondecreasing and convex across both junctions. Here $h_c=4$
and $b_0\le1/2$, so the quadratic is exact for $h_*\le4$.
The coefficients are
\[
\begin{aligned}
 \mathbf Y_{0}&=(840854057,317345540,14613473,1001525,36770587),\\
 \mathbf Y_{2}&=(845463713,321586579,14273048,1035249,36999373),\\
 \mathbf Y_{4}&=(854344928,330122248,13424138,1116878,37443358),\\
 \mathbf Y_{6}&=(864036732,339383617,12574234,1197575,37908237),\\
 \mathbf Y_{8}&=(882132042,358659350,9985528,1415371,38595095),\\
 \mathbf Y_{10}&=(893285950,369932500,8754402,1535083,39155358),\\
 \mathbf Y_{*}&=(862938332,342546038,10750532,1261912,37069078).
\end{aligned}
\]
We round $C_0$ down and the other coefficients up, adding
$2\cdot10^{-9}$ to $C_1$ for the linear term at $z<0$.
The stated bounds follow by substituting $\mathbf X_j$ in
the interior polynomials and exterior sums, with $e^{-y}$
bounded by the $32$nd powers of the Taylor sums of orders
$23,24$ at $-y/32$. In particular
$C_2\ge2\tau C_3>0$ and $C_2+8C_3\le C_4$.

Put $b=15/(8\pi)$, $B_a=3\cdot2^a/(a(1+a)(3+a))$,
$B_a/t_s=Q_a$ as in Section~\ref{sec:first} and $r_0=1/20$. At frequencies
\[
 (k_i)=(5.17,5.50,6.11,6.65,7.20,10.33,11.75,12.43,17.06)
\]
use the fields
\[
\begin{aligned}
 W(r)&=Ar^{a-1}-br e^{-\kappa r}+cr^2-\sum_{i=1}^9 g_i r\sin(k_i r)/k_i,\\
 F(r)&=F_R+\int_r^R W(t)\,dt,\\
 X&=T/r-T'-\beta r^{a-1}-\mu r^2-2b\alpha r e^{-\kappa r},\\
 Y&=F+hT,\qquad Z=T'-3T/r.
\end{aligned}
\]
Here $g_i\ge0$, $T(0)=0$ and $T$ is continuous and affine between
successive knots $i/20$. Since $R$ exceeds the diameter, $F_R,T(R)$ are free.
With $f(0)=\sum_{i=1}^3 c_i$ define
\begin{align*}
 J={}&2\pi\int_0^R\left[\int_{-1}^1
       (X+(Y+N)v+Zv^2)_+\,dv-N/2
                      +\beta r^{a-1}\mathbf1_{\{r\le r_0\}}\right]dr,\\
 Y_a={}&(3+a)B_a-3r_0^a/a+Q_a(2-h-(1+a)d),\\
 \mathcal B={}&V_0\big[A(B_a-Q_a d)+c/3-F(0)\big]-C_0-\eta\theta\\
 &+p\big[C_1+\Phi(h)+15f(0)\alpha+\tfrac{15}2\theta\alpha^2
               +\eta\Theta_\kappa(h)
               +V_0(\mu+\tfrac12\beta Y_a)+\pi L+J\big].
\end{align*}
Then $0\le\sup_h\mathcal B$. To see this, apply the comparison
in Lemma~\ref{su:thl:perimeter} with zero energy gap. Before
taking the positive part in the angular integral, add
the nonnegative quantity $\pi p(L-\int_0^R N\delta)$ from \eqref{crit:curves:near}.
This replaces $Y$ by $Y+N$ and subtracts $N/2$ in the radial
integral. One can first set $N$ to zero near the
origin and pass to the limit, since after subtracting $N/2$
the absolute value of the angular expression is bounded by
$\int_{-1}^1|X+Yv+Zv^2|\,dv$. The added term with $\beta$
on $[0,r_0]$ cancels precisely the subtraction in $Y_a$
since $3V_0/2=2\pi$.

The remaining estimates reduce to a common extremum over the
coefficients of the test fields. In particular, no optimization
over sets is required. On each test rectangle we consider
\begin{equation}\label{crit:curves:optimization}
 \mathcal B_j=
 \max_{a}\min_{A,c,T,g,F_R,\eta,w}
 \max_{-30\le h\le30}\min_{\beta,\mu,\alpha}\max_p\mathcal B .
\end{equation}
Here $a,p$ range over the two closed intervals of the test,
$g=(g_i)_{i=1}^9$, $w=(w_i)_{i=1}^7$ and $T$ is specified by
its values at $r_i=i/20$, $0\le i\le20R$.
The two minima are taken in $[-21,21]$ in each coordinate, with
the sign and vanishing conditions above and the following bounds,
\[
\begin{gathered}
 0\le A\le0.7,\quad |c|\le0.02,\quad |F_R|\le0.5,\quad
 |\mu|,|\beta|\le0.1,\quad |\alpha|\le0.02,\quad
 \sum_{i=1}^9g_i\le0.54,\quad w_1\ge0.1,\\
 |T'|\le0.3,\qquad
 2\sum_{i=1}^{20R-1}|e_i|(r_i^{-2}-r_{i+1}^{-2})\le5 ,
\end{gathered}
\]
where $e_i$ is the intercept on $[r_i,r_{i+1}]$.
At $a=0$ we use the cancellations below. Uniformly over the
coefficient boxes as $r\downarrow0$, we have $F=O(1+|\log r|)$,
$X=O(r^{-1})$ and $Z=O(1)$. Since $w_1\ge0.1$, $N$ is bounded
below near zero by a positive multiple of $r^{-3/2}$.
After cancellation the signed term is $O(1+|\log r|)$ and
the remainder is $O(r^{-1/2})$. Hence continuity follows by
dominated convergence, and compactness gives all the extrema.
The outer coefficients are common to the entire boundary,
whereas $\beta,\mu,\alpha$ may depend on $h$ since the moment
identities hold pointwise and the boundary correction holds for
bounded measurable $\alpha$. By Lemma~\ref{num:compact} a strict
upper bound can be attained with piecewise choices. Consequently
$\mathcal B_j<0$ contradicts the integrated inequality.

To bound \eqref{crit:curves:optimization} by a finite comparison,
we partition the curvature range at $h=i/100$, where $i$ runs
through the increasing sequence
\[
\begin{aligned}
 &-3000,-700,-400,-300,-230,-170,-120,-70,-20,10,40,65,90,\\
 &112,135,150,165,174,182,189,196,203,210,216,223,230,236,242,\\
 &249,256,262,268,275,282,290,297,305,314,322,332,342,356,\\
 &370,400,440,500,600,750,1000,3000 .
\end{aligned}
\]
At fixed $a$ we choose $\beta,\mu,\alpha$ on each curvature
interval independently of $p$. By convexity in $h$, it suffices
to consider the two endpoints. On each exponent segment of length
$1/200$ we interpolate the coefficients affinely in $a$, imposing
$|A'|\le1.4$, $|\beta'|\le0.21$ and $|F(r_0)|\le5$ at both
endpoints. Each endpoint expression is quadratic in $p$.
Its maximum occurs at an endpoint or, for a concave quadratic,
at the vertex if it lies in the interval. Thus a single bound on
each segment applies to the whole interval of $p$.

Put $\epsilon=10^{-9}$. For $r<\epsilon$ we split the angular
integral at zero and retain the signed integral on $[0,1]$.
After compensation we obtain
\[
 X+\beta r^{a-1}+Y/2+Z/3
\]
plus the two residual integrals on $[0,1]$ of
$(\pm X-(Y+N)v\pm Zv^2)_+$. Their sum is at most
$X^2/(2(Y+N-|Z|))$, by replacing $\pm Zv^2$ by $|Z|v$
and integrating the resulting positive part.
For $r\le r_0$ we have
\[
 |F(r)|\le5.01+0.7\log(r_0/r)
\]
at the exponent nodes, where $|F(r_0)|\le5$.
Between nodes the same bound with $5.01$ follows from
$|\partial_a^2 F(r_0)|\le110$ by the integral formula for $F$.
On $r\le\epsilon$ the signed contribution to $J$ has
absolute value $<3\cdot10^{-7}$ and
\[
 r(Y+N-|Z|)\ge149w_1\sqrt{\epsilon/r},
 \qquad
 |rX|\le(|\beta|\epsilon^a+10^{-12})(r/\epsilon)^a .
\]
Indeed $T$ is linear from the origin, $|h|\le30$, and
$\sqrt{\ell_1/(1.125\epsilon)}>163$.
On each exponent subinterval with left endpoint $a_-$, put
$m=\max|\beta|$ over that subinterval. Since $\pi p<4$,
the residual contribution to $pJ$ is at most
\[
 \frac{4(m\epsilon^{a_-}+10^{-12})^2}{149(\min w_1)(2a_-+1/2)} .
\]

We take $n=45$ for the odd tests, $n=60$ for the even tests
through $6$, and $n=90$ for tests $8$ and $10$.
On $[\epsilon,r_0]$ we use $180n$ equal steps in $z=\log r$,
each shorter than $1/(10n)$, and include the Jacobian $r$ in
the arguments. Each coefficient of $w_i$ in $rN(r)$ admits a
piecewise linear minorant in $z$. At each node we take the least
of the lower bounds there and at its neighbors, using zero if
the upper bound for $1.125 r/\ell_i$ exceeds $5$. Linear
interpolation gives a minorant since the minimum on each step
occurs at an endpoint. We take $N=0$ on $[r_0,R]$ with step
$1/(20n)$ in $r$. These substitutions give upper bounds since
the integral of the positive part in $v$, less $N/2$, is
nonincreasing in $N$.

We first apply the trapezoidal rule in the radial variable,
interpolating the arguments of the positive part separately on
each step. For a step of width $\Delta$, the integral of the
absolute interpolation error for a scalar function $g$ is at most
$\Delta^2\int|g''|/8$ by the Dirichlet Green function.
On $[r_0,R]$ the sum of the integrals of
$|X''|,|Y''|,|Z''|$ off the knots is bounded by
\[
 14+bR+0.02R^2+0.54(R/5+R^2/2)+10+0.2R+40
             +0.08b\kappa R<105 .
\]
On the logarithmic scale the corresponding sum for
$rX,rY,rZ,\beta r^a$ is less than $1$. Indeed
$(rF)''=rF-3r^2W-r^3W'$ in $z$,
$|3rW+r^2W'|\le2$ and
$\int_0^{r_0} |F|\,dr\le5.71r_0$.
The terms from $hrT$ and $rZ$ contribute at most $0.075$
and $0.03$, respectively, and each occurrence of $\beta r^a$
contributes at most $0.026$. Direct differentiation bounds the
remaining contribution by less than $0.01$. By convexity the
total radial error in $J$ is at most $180/(20n)^2$, since
$4\pi(105+4)/8<180$.

The angular variable can be eliminated exactly. For a nonzero
polynomial $q(v)=x+yv+zv^2$, adjoin $-1,1$ to its distinct
zeros in $(-1,1)$ and list the result as $v_0<\cdots<v_m$.
Then
\begin{equation}\label{crit:curves:angularintegral}
 \int_{-1}^1 q(v)_+\,dv=
 \sum_{q((v_i+v_{i+1})/2)>0}
 \left[xv+\tfrac12 yv^2+\tfrac13 zv^3\right]_{v_i}^{v_{i+1}} .
\end{equation}
The zero polynomial contributes zero. Thus even in the
harmonic refinements below there are at most three intervals
and only quadratic radicals occur. The integral is convex in
$(x,y,z)$, with increment bounded in absolute value by
$2|\Delta x|+|\Delta y|+\tfrac23|\Delta z|$.

Use the continuous extensions of $\Psi_a(x)$ and $\bar B_a$
from the proof of Lemma~\ref{ang:bridge:angular}, with primes
now denoting exponent derivatives. We have
\[
 \bar B_a=\frac{3\Psi_a(2)-4-a}{(1+a)(3+a)},\qquad
 Q_a=\frac{3\cdot2^a}{(1+a)(3+a)}
        \int_0^{(\log2)/3}\frac{e^{-at}}{2^{1/3}-1}\,dt.
\]
The pole subtraction can be expressed in terms of the normalized
overlap of two unit balls. At distance $r\le2$ the overlap is
$1-3r/4+r^3/16$, so direct integration gives
\[
 \bar B_a=\int_0^2 r^{a-1}
 \left(1-\tfrac34r+\tfrac1{16}r^3-\mathbf1_{\{r<1\}}\right)\,dr .
\]
The two parts have opposite signs. On $(0,1)$ the parenthesis
is bounded in modulus by $3r/4$, and on $(1,2)$ by $5/16$.
Thus $|\bar B_a|\le3/4$ and
$|\partial_a^j\bar B_a|\le3j!/4+5(\log2)^j/16$ for $j=1,2$.
For $Q_a$ the logarithmic derivative of the prefactor belongs
to $[-0.65,0]$, with derivative below $1.12$. Since
$(\log2)/3<0.232$, the integral representation gives
\[
 (|\bar B_a|,|\bar B'_a|,|\bar B''_a|)\le(0.75,1,2),
 \qquad (Q_a,|Q'_a|,|Q''_a|)\le(0.90,0.82,1.8).
\]
Combining $A(B_a-Q_a d)$ with $-F(0)$ leaves
$\bar B_a-Q_a d-\Psi_a(R)$ as the coefficient of $A$. Similarly
\[
 Y_a=1+(3+a)\bar B_a-3\Psi_a(r_0)+Q_a(2-h-(1+a)d).
\]
Since $\Psi_a(x)=\int_0^{\log x}e^{at}\,dt$, $R\le9.35$ and
$|\log r_0|<3$, we have $(|\Psi_a'(R)|,|\Psi_a''(R)|)\le(4.5,6.7)$ and
$(|\Psi_a'(r_0)|,|\Psi_a''(r_0)|)\le(4.5,9)$. With $d\le1/4$ this gives
\[
 \begin{aligned}
 (|\partial_a^j(\bar B_a-Q_a d-\Psi_a(R))|)_{j=1,2}&\le (6,10),\\
 (|\partial_a^jY_a|)_{j=1,2}&\le(20+|h|,40+2|h|).
 \end{aligned}
\]
On an exponent segment of length $\Delta$, $A'$ and $\beta'$ are
constant and
\[
 \int_0^R\sup_a |\partial_a^2 F|\,dr
 \le\int_0^R \max(1,r^{0.26})
    \big(0.7\log^2r+2|A'||\log r|\big)\,dr\le35+50|A'| .
\]
After compensation, the angular expression is Lipschitz in
$\beta r^{a-1}$ with constant one below $r_0$, two above. For $k=1,2$, respectively,
\[
 \int_\epsilon^R(1+\mathbf1_{\{r>r_0\}})
       \max(r^{-1},r^{-0.74})|\log r|^k\,dr
        \le 230,\ 3000 ,
\]
by splitting the integral at $r_0,1$. All other arguments of the angular
integral on $[\epsilon,R]$ are affine in $a$. Thus by convexity,
apart from the preceding tail estimate, the error in using the
larger endpoint bound for $\mathcal B$ is at most
\[
\begin{aligned}
 \frac{\Delta^2}{8}\Big\{&
 4.2\big[7+12|A'|+
   0.63\big(m(40+2|h|)+2|\beta'|(20+|h|)\big)\big]\\
 &+8(35+50|A'|+3000m+460|\beta'|)\Big\}.
\end{aligned}
\]
Here we use the curvature endpoint of larger absolute value.
Each exponent segment is bisected at most five times as needed.

We use interval arithmetic with outward rounding in units of $10^{-14}$.
After reduction by powers of two, we evaluate logarithms by
the first sixteen terms of $2\operatorname{arctanh}((x-1)/(x+1))$
with argument at most $0.34$. For exponentials we use the Taylor
polynomial of degree $15$ on $[-1/2,1/2]$ with repeated squaring
or of degree $40$ on $[-4,0]$. For sine and cosine we reduce
the argument to $[-4,4]$ and use Taylor polynomials through
degrees $41,40$. The geometric or factorial bounds give errors
of less than one unit before squaring. In the angular polynomial
we round $x,z$ upwards in units of $10^{-9}$ and add the absolute
rounding error of $y$ to $x$, since $|v|\le1$.
Integer squaring with outward rounding gives bounds in
\eqref{crit:curves:angularintegral}. Alternatively, on a uniform
mesh of width $\delta$, the trapezoidal sum for $q_+$ plus
$\delta^2(-z)_+/3$ gives a rational upper bound. Indeed the
quadratic lies at most $(-z)_+(v-u)(u+\delta-v)$ above its
chord on $[u,u+\delta]$. On each interval of constant sign
the trapezoidal sum involves only sums of powers through degree
two. In all subsequent tests, $\delta\le1/8192$ gives an error
of less than $10^{-6}$ in $J$. In fact $|Z|\le1.2$ here, and
the refinements add at most $\sqrt5\cdot0.54\cdot0.045R^2$ when $R\le6.10$.
Hence $(R+1)\sup |Z|\le24$. The error is at most
$2\pi\cdot24\delta^2/3$, where the extra unit bounds the
trapezoidal sum for $r$ in logarithmic radius. This additional
error bound applies only to the rational alternative.

Let $U(I)$ denote the resulting upper bound on an exponent
segment $I$. We evaluate the trapezoidal sums at the four
corners $(a,h)$ of the product of $I$ with each curvature interval.
At each corner we add $3\cdot10^{-7}+180/(20n)^2$ to the
truncated quadrature for $J$ and maximize in $p$. After adding
the residual and exponent error bounds for that curvature
interval, we take the maximum over all corners and curvature
intervals. We then minimize over the admissible endpoint
coefficients on $I$, keeping the outer coefficients common to
all curvature intervals. Thus
\[
 \begin{gathered}
 \mathcal B_j\le\max_{|I|=1/200} U^{(5)}(I),\qquad U^{(0)}(I)=U(I),\\
 U^{(m+1)}(I)=\min\{U(I),\max_{\pm} U^{(m)}(I_\pm)\},
 \end{gathered}
\]
where the maximum uses the initial partition and $I_\pm$ are
the two halves of $I$. The inequality follows by restricting an
affine choice or making independent choices on the two halves.

For an upper bound it suffices to exhibit admissible coefficients.
Before rounding, the objective in $U(I)$ is convex in these coefficients.
Indeed the positive part is convex, the only quadratic cost in the
local variables is a nonnegative multiple of $\alpha^2$, and the
residual cost uses the convex function $u^2/v$ for $v>0$.
The maximum over $p$ preserves convexity. One may minimize on
the coefficient polytope the maximum of finitely many supporting
affine functions, adjoining after each evaluation a supporting
function at a maximizing corner and value of $p$. A subgradient of
\eqref{crit:curves:angularintegral} is the integral of
$(1,v,v^2)$ over the intervals of positivity. The inequality uses
only the upper bound obtained by direct evaluation at the chosen
coefficients. To obtain a finite comparison, we restrict the
endpoint coefficients at depth $m$ to multiples of $2^{-m}10^{-9}$
within their prescribed bounds. This preserves all midpoint
interpolants and can only increase the minimum. A choice fails
as soon as one corner exceeds the target. Conversely, one
admissible choice below the target at every corner, with all
errors included, suffices for the entire segment.

For $j=0,\ldots,11$ the numerical inequalities obtained in this way
are, componentwise,
\[
\begin{aligned}
 10^7(\mathcal B_j)_{j=0}^{5}&\le (-775,-1802,-145,-3302,-464,-3084),\\
 10^7(\mathcal B_j)_{j=6}^{11}&\le (-273,-673,-189,-387,-278,-131).
\end{aligned}
\]
Each bound contradicts $0\le\sup_h\mathcal B$, which excludes
all six cases.
\end{proof}

\subsection{Spherical harmonics and sharper perimeter bounds}

\begin{numericallemma}\label{crit:curves:bessel}
Let $0<a\le0.26$. A minimizer tied with the ball at the crossing
satisfies $d<0.24$. If $a\ge0.08$, then $d<0.22$.
\end{numericallemma}

\begin{proof}
Lemmas~\ref{ang:cap:bound} and~\ref{crit:curves:perimeter}
leave the following ranges. In the first one only the cap
bound $p<1.25$ is needed. The zero endpoint is interpreted by
continuity.
\[
\begin{aligned}
 (I_i)&=([0,20],[80,100],[100,115],[80,100]),\\
 (J_i)&=([1240,1250],[1225,1230],[1220,1230],[1220,1225]).
\end{aligned}
\]
For $j=2i,2i+1$ with $0\le i\le3$ take $(1000a,1000p)\in I_i\times J_i$
and use $R=6.10$ for $i=0$, $R=5.70$ otherwise.
By Lemma~\ref{crit:pin:variance}, $T/d<15$ in the first pair
and $T/d<10$ in the remaining three pairs. Lemma~\ref{crit:lem:projections}
gives $D<5.817$ and $D<5.661$ respectively. In particular
$D<R$ in every test.

We sharpen the lower bound of zero for the Fourier integrals
by projecting onto the zonal harmonics of degrees zero, one and
two at each boundary point separately. Restricting the degree in
this way keeps the angular integrand quadratic in $v$.

Let $d\sigma$ be the uniform probability measure on $S^2$ and put
\[
 G_k=\int_{S^2}\left|\frac1{V_0}\int_E e^{ik\xi\cdot y}\,dy\right|^2
             d\sigma(\xi).
\]
For $x\in\partial E$, let $r=|x-y|$ and
$v=(x-y)\cdot\nu(x)/r$. With $P_l$ the Legendre polynomials,
use
\[
 j_l(z)=\frac{i^l}2\int_{-1}^1e^{-izt}P_l(t)\,dt,\qquad
 b_l(x;k)=\frac{\sqrt{2l+1}}{V_0}
            \int_E j_l(kr)P_l(v)\,dy .
\]
Then $G_k\ge\sum_{l=0}^2 b_l(x;k)^2$. Indeed the three functions
\[
 (-i)^l\sqrt{2l+1}\,e^{ik\xi\cdot x}P_l(\xi\cdot\nu(x)),
 \qquad l=0,1,2 ,
\]
are orthonormal in $L^2(d\sigma)$ and the corresponding
coefficients of $V_0^{-1}\int_E e^{ik\xi\cdot y}\,dy$
are $b_l(x;k)$. The latter assertion
follows by averaging on the circle $\xi\cdot(x-y)=tr$,
where the mean of $P_l(\xi\cdot\nu(x))$ is $P_l(t)P_l(v)$.
For these three degrees the identity follows immediately
from the first and second moments on a circle.

In the notation of Lemma~\ref{crit:curves:perimeter}, the contribution
of the Fourier integrals to $\mathcal B$ before they are
discarded is
\[
 -\sum_i\frac{g_i}{4\pi}\iint_{E\times E}
         \frac{\sin(k_i|x-y|)}{k_i|x-y|}\,dx\,dy
 =-\frac{V_0}3\sum_i g_i G_{k_i}.
\]
At every boundary point choose real $t_{il}$ according to the
curvature interval and use
\[
 G_{k_i}\ge\sum_{l=0}^2(2p\,t_{il}b_l(x;k_i)-p^2 t_{il}^2).
\]
Thus in the definition of $J$, before taking the positive
part, we may add
\[
 -\frac23\sum_{i,l} g_i t_{il}\sqrt{2l+1}\,
                           r^2j_l(k_i r)P_l(v),
\]
provided we add $p^2V_0\sum_{i,l}g_i t_{il}^2/3$ to
$\mathcal B$. As in the previous lemma, one first averages
over $\partial E$ with probability measure $dS/P(E)$
and then takes the supremum over the curvature.

Use the frequencies
\[
 (k_i)=(5.35,5.49,6.20,6.91,7.14,10.35,11.25,12.44,17.09)
\]
and threshold $\theta=1.70$ in tests $0$--$5$ and $\theta=1.43$
in tests $6,7$. In the even tests take
$A_\kappa\le\theta$, $c_*=3$ and the following
parameters, with $z_3=8\kappa$, $z_2=7.750\kappa$.
For the delay comparison choose
\[
 (\kappa,\tau,t_0,z_1/\kappa)=
 \begin{cases}
 (0.92,1.45,1.24,1.761)&j=0,\\
 (0.90,1.45,1.25,1.759)&j=2,4,\\
 (0.96,1.50,1.27,1.762)&j=6 .
 \end{cases}
\]
In these three cases $h_0<11.04,10.98,9.85$, respectively.
In each case $0.75+(h_0-6)t_0<
\tfrac23(54/\tau^2-3(1+t_0)^2)$ by the corresponding bound,
which follows from $h_0\le3(\theta+\sqrt{2\kappa\theta p})$.
This gives the delay comparison on the whole interval by
convexity, since the inequality at zero is immediate.
Use the following coefficients.
\[
\begin{aligned}
 \mathbf X_{0}&=(11217,1,705,43497,23483,17559,12009),\\
 \mathbf X_{2}&=(11446,1,799,44775,23828,17783,12310),\\
 \mathbf X_{4}&=(11479,1,804,45140,23910,17842,12391),\\
 \mathbf X_{6}&=(11126,1,588,44935,23588,17590,12176).
\end{aligned}
\]
\[
\begin{aligned}
 \mathbf Y_{0}&=(799057131,307323649,11429830,1000715,33319594),\\
 \mathbf Y_{2}&=(825805372,325531307,10745268,1141048,34966190),\\
 \mathbf Y_{4}&=(830463686,330077291,10293536,1182159,35176267),\\
 \mathbf Y_{6}&=(794991588,317488365,8570519,1127209,32420737).
\end{aligned}
\]
In odd tests take $A_{0.84}\ge\theta$ and the screened
parameters of the odd tests of Lemma~\ref{crit:curves:perimeter}.
These alternatives are exhaustive since $\Theta_\kappa$
decreases in $\kappa$.

In \eqref{crit:curves:optimization} the $t_{il}$ are additional
local variables satisfying $|t_{il}|\le0.045$. They vanish in
the odd tests. For even indices we retain $l=0,1,2$ and
$i=2,3,4,5$ in tests $0,2,4$, or $1\le i\le9$ in test $6$,
with all other entries zero. In the finite comparison they are
constant on each curvature interval and exponent segment, and
the corresponding $g_i$ are constant in $a$. Hence these terms
add no interpolation error in the exponent. Convexity is preserved
by taking the products $g_it_{il}$ as variables. Each lies in
$[-0.045g_i,0.045g_i]$. Its cost, the square of the product
divided by $g_i$ and extended by zero at $g_i=0$, is continuous
and convex on this cone. The new terms inside the positive
part are linear. For the finite alternative we restrict $t_{il}$
to multiples of $10^{-4}$.

For the radial integrals use the elementary identities
\[
 j_0(z)=\sin(z)/z,\qquad
 j_1(z)=-j_0'(z),\qquad
 j_2(z)=3j_1(z)/z-j_0(z).
\]
Their integral representations give $|j_l^{(i)}|\le1/(i+1)$
for $0\le i\le2$. For the radial error, observe that
\[
 \frac{d^2}{dz^2}\big(z^2(j_0,j_1,j_2)\big)
 =\big(2\cos z-z\sin z,\ \sin z+z\cos z,\
       3j_0''+\cos z+z\sin z\big).
\]
Thus $|(r^2j_l(kr))''|\le2+kr$ for all three degrees.
The sum of the absolute scalar coefficients of the three
added angular terms, before including $r^2j_l$, is at most
\[
 \tfrac23\cdot0.54\cdot0.045(1+\sqrt3+2\sqrt5)<0.117 .
\]
In all subsequent tests, including the present ones, $R\le6.10$
and $k_i\le17.09$. Thus the integral of the absolute second
derivatives in the radial variable increases by at most
\[
 0.117(2R+17.09R^2/2)<39 .
\]
In logarithmic radius, $z=kr\le17.09/20$ gives
\[
 |(r\partial_r)^2(r^3j_l(kr))|\le r^3(9+7z/2+z^2/3)<13r^3,
\]
so the total bound on this interval is $2$. For $r<10^{-9}$ the
sum of the absolute values of the coefficients added to the
angular polynomial is at most $0.117r^2$. The preceding bounds
for the residual and the signed integral therefore still apply,
as does the angular formula \eqref{crit:curves:angularintegral}.
A common radial allowance is therefore $240/(20n)^2$, since
$4\pi(105+39+8)/8<240$.

Taking $n=145,80,110,80,110,80,210,80$, respectively, and using
this allowance in $U(I)$, we obtain
\[
 10^7(\mathcal B_j)_{j=0}^7
 \le(-47,-641,-375,-473,-464,-891,-62,-25).
\]
All eight bounds are negative, proving the lemma.
\end{proof}

\begin{numericallemma}\label{crit:curves:sharp}
Let $0<a\le0.26$. A minimizer tied with the ball at the crossing
satisfies $d<0.23$. If $a\ge0.05$, then $d<0.22$.
\end{numericallemma}

\begin{proof}
In the curvature cost of Lemma~\ref{crit:curves:perimeter}
we now take $z=\min(10,h_*)$. The same argument applies since
$\kappa^2(f(0)+G)<1$, $C_2\ge2\tau C_3>0$ and
$C_2+20C_3\le C_4$. The transfer to the obstacle is unaffected.

In view of Lemmas~\ref{crit:curves:perimeter} and~\ref{crit:curves:bessel},
it suffices to exclude the first pair below and then the second.
For $j=0,1$ use $0\le1000a\le65$, $1230\le1000p\le1240$,
$R=5.75$ and $\theta=1.55$. For $j=2,3$ use
$50\le1000a\le80$, $1220\le1000p\le1230$, $R=5.70$ and
$\theta=1.43$.
Indeed Lemmas~\ref{crit:pin:variance} and~\ref{crit:lem:projections}
give $T/d<10$ and $D<5.705$ in the first pair and $D<5.661$
in the second. The convention at zero is as before.

We use the even and odd cases of Lemma~\ref{crit:curves:bessel},
retaining the screened coefficients in the odd tests. In the
even tests we take $\kappa=1.04$, $\tau=1.60$, $c_*=3$ and
$(z_1,z_2,z_3)/\kappa=(1.765,7.750,8)$. Use $t_0=1.04$,
$h_0<10.68$ for $j=0$ and $t_0=1.09$, $h_0<10.08$ for $j=2$.
The corresponding coefficients are
\[
\begin{aligned}
 \mathbf X_{0}&=(10589,1,363,46053,23011,16772,11762),\\
 \mathbf X_{2}&=(10697,1,344,45526,23162,16955,11756).
\end{aligned}
\]
The delay condition is checked as before. Substituting in the pair sums gives
\[
\begin{aligned}
 \mathbf Y_{0}&=(752339340,305764921,5008298,1152948,28856654),\\
 \mathbf Y_{2}&=(754373778,305310212,6059654,1113209,29367701).
\end{aligned}
\]
In the even tests we use all nine frequencies of
Lemma~\ref{crit:curves:bessel} in degrees $0,1,2$, while
$t_{il}=0$ in the odd tests. The harmonic ranges and radial
error bound are the same throughout. With $(n_j)=(360,200,190,200)$
we obtain
\[
 10^7(\mathcal B_j)_{j=0}^3\le (-71,-859,-189,-542).
\]
All four comparisons give strict exclusions.
\end{proof}

\begin{numericallemma}\label{crit:curves:strong}
Let $0<a\le0.26$ and let $E$ be a minimizer tied with the
ball at the crossing. Then $d<0.225$ for $a\ge0.02$
and $d<0.22$ for $a\ge0.04$.
\end{numericallemma}

\begin{proof}
By Lemma~\ref{crit:curves:sharp} only two rectangles remain.
On these we apply the same tests with the following parameters.
For $j=0,1$ use $20\le1000a\le40$, $1225\le1000p\le1230$
and $\theta=1.51$. For $j=2,3$ use $40\le1000a\le50$,
$1220\le1000p\le1230$ and $\theta=1.47$. The even tests
use $t_0=0.91$, $h_0<10.48$ for $j=0$ and
$t_0=0.92$, $h_0<10.28$ for $j=2$. In the odd tests use
the same screened coefficients and delay as before.
In each case $R=5.70$ suffices by Lemmas~\ref{crit:pin:variance}
and~\ref{crit:lem:projections}. For the even tests take
$\kappa=1.04$, $\tau=1.72$, $c_*=3$ and
\[
 \begin{aligned}
 (z_1,z_2,z_3)/\kappa&=(1.758,7.750,8),\\
 10^5(c_1,c_2,c_3)&=(10691,1,373),\\
 10^5(b_0,u,w,v)&=(46306,23156,16842,11774).
 \end{aligned}
\]
The pair sums yield
\[
\begin{aligned}
 \mathbf Y_{0}&=(759254211,310599841,5314780,1179493,29594621),\\
 \mathbf Y_{2}&=(759232399,310592133,5307727,1179493,29587568).
\end{aligned}
\]
Applying the angular comparison in Lemma~\ref{crit:curves:sharp}
with $(n_j)=(230,190,360,190)$, we obtain numerically
\[
 10^7(\mathcal B_j)_{j=0}^3\le(-215,-5,-114,-596),
\]
as required.
\end{proof}

\begin{numericallemma}\label{crit:curves:limit}
For $0<a\le0.26$, a minimizer tied with the ball at the
crossing satisfies $d<0.225$.
\end{numericallemma}

\begin{proof}
By Lemmas~\ref{crit:curves:sharp} and~\ref{crit:curves:strong}
it suffices to consider $0<a\le0.02$, $1.225\le p\le1.230$.
The heat estimate also applies to the rectangle
$0<a\le0.04$, $1.220\le p\le1.225$ needed below.
In \eqref{crit:cur:zeta} we take $q=2^{1/64}$ with initial
index $192$ and shift $16$ for $0<y<1$. If $a\le0.04$, then
$\beta\le1.04/3$, $aJ\le3.094$ and $G'(1)\le1.032$. Thus in
\eqref{crit:heat3:volume}, before the final quadratic term,
the constant part is bounded by
\[
 \tfrac{1.04}3\cdot2.34+
 \tfrac{3.04-1.95+3.094}3+
 1.17\cdot\tfrac{1.04}3\cdot1.032+0.051<2.68.
\]
The coefficient of $l$ is at most $3\beta\le1+a$.
For $j=2,\ldots,7$ take
\[
 10^6(\ell_j)=(100,500,2000,6000,15000,24000),\qquad
 (i_j)=(946,797,669,568,483,440).
\]
Since $q^{-i_j}\ge\ell_j/\sqrt8$ and $\sqrt\pi/2<0.887$,
monotonicity and the Gaussian estimate of
Lemma~\ref{crit:curves:perimeter} permit the replacement of
$13.3$ in the $j$th term of $L$ by any $c'_j$ satisfying
$0.887\,\zeta(q^{-i_j})\le c'_j\ell_j^2$.

Consider first $a\le0.02$, $p\le1.230$.
Here $3p/(2\varrho)<1.642$, $\beta\le1.02/3$, $aJ\le3.047$
and $G'(1)<1.016$. Since $2.68<2.70$, we may take
\[
 \zeta(t)\le1-\frac{(1-1.642t)_+^{2/3}}{1.230},\qquad
 \Gamma_l=2.70+1.02l+0.0031(1.02+l)^2 .
\]
In \eqref{crit:heat3:test} use exponent $0.49$ and
$k(a)r^a\le3\max\{1,(2^{3/2}r)^{0.02}\}$.
The recurrence gives the desired inequalities with
\[
 100(c^\prime_j)=(871,870,862,849,856,848).
\]

Take the screened coefficients and threshold of the first pair
of Lemma~\ref{crit:curves:strong}. Use $R=5.70$,
\[
 (k_i)=(5.419,5.630,6.371,7.158,7.201,10.350,11.583,12.924,16.856)
\]
and all three harmonic degrees at these frequencies in the even
test. On each curvature interval we now allow $\mu,\alpha$
to be affine in $h$ with the same bounds at both endpoints.
Endpoint testing is still sufficient since $\beta$ is
constant on each such interval, the angular arguments
are affine in $h$ and the cost of $\alpha$ is convex.

On the logarithmic grid we refine the piecewise affine
minorant of each $rN_j(r)$. Take the lower endpoint values
as before, still using zero above the cutoff $1.125r/\ell_j=5$,
but multiply each by $1-4/n^2$ and interpolate in $\log r$
without comparing adjacent nodes. To verify the lower bound,
observe that on every cell with a nonzero endpoint value we have
$1.125r/\ell_j\le5e^{0.1/n}<5.013$. Hence
$\log(rN_j(r))$ is concave in $\log r$ with derivative
bounded in absolute value by $51$. For $u,v>0$ and
$0\le t\le1$,
\[
 (1-t)u+tv\le u^{1-t}v^t
 \exp\!\left(\frac{(\log u-\log v)^2}{8}\right)
\]
by bounding the second derivative of
$s\mapsto\log(1-t+te^s)$ by $1/4$.
Apply this to the true values at the two endpoints.
Since $(51\cdot0.1/n)^2/8<4/n^2$, the claimed
minorant follows.

We allow six bisections in the exponent. All previous error allowances
remain valid. With $n_0=440$, $n_1=190$ and the continuous
extension at $a=0$, \eqref{crit:curves:optimization} gives
\[
 10^7(\mathcal B_0,\mathcal B_1)\le(-104,-420).
\]
This proves the lemma.
\end{proof}

\subsection{Varying the volume penalty in the exterior comparison}

\begin{numericallemma}\label{crit:curves:mixed}
Let $0<a\le0.26$. A minimizer tied with the ball at the crossing
satisfies $d<0.22$.
\end{numericallemma}

\begin{proof}
By Lemmas~\ref{crit:curves:strong} and~\ref{crit:curves:limit} the remaining
rectangle is
\[
 0<a\le0.04,\qquad 1.220\le p\le1.225 .
\]
We vary the volume penalty $\tau$ together with the parallel
distance $t$. The mixed derivative then contributes a nonnegative
multiple of the excess volume measure. Averaging over $\tau$
bounds the additional term on the right.

Write $\Omega(t,\tau)$ for the largest enclosure with obstacle
$E+B_t$ (obstacle $E$ when $t=0$), and put
\[
 A=\frac{P(\Omega(t,\tau))}{V_0},\quad
 U=\frac{|\Omega(t,\tau)|}{V_0},\quad
 \mathcal P=A+\tau U,\quad
 h_t=\frac1{V_0}\int_{\partial\Omega(t,\tau)}H_t\,dS.
\]
By the enclosure properties in Lemma~\ref{scr:hull} and the comparison
in Lemma~\ref{su:thl:exterior}, at fixed $\tau$ we have
$d_t U=A\,dt+d\xi$ with $d\xi\ge0$. For fixed $t$, the minimum
$\mathcal P$ is concave in $\tau$ with supergradient $U$.
Thus $\partial_\tau\mathcal P=U$ almost everywhere and
$-\partial_\tau U$ is a positive measure. At a corner the
largest enclosure gives the left derivative. As the penalty
increases to $\tau$, the enclosing regions decrease by the
obstacle comparison. By lower semicontinuity and maximality
their limit is the largest enclosure.

Put
\[
 J=(A-3(1+t)^2)\mathbf1_{\{A\ge54/\tau^2\}},
 \qquad \gamma=2\tau^2/9 .
\]
For every constant $\lambda\ge0$, in distributions on $t,\tau>0$,
\begin{equation}\label{crit:mixed:direction}
 \mathcal P_{tt}-\tau\mathcal P_t+\tau^2 A
       +2\lambda(\partial_t U-A)
 \le 6+\gamma J-\lambda^2\partial_\tau U .
\end{equation}
To prove this, take the signed parallel region at distance $s$
from $\Omega(t,\tau)$ as a competitor at $(t+s,\tau+\lambda s)$.
For sufficiently small $s$ of either sign this region contains
the new obstacle, as in the comparison at fixed penalty. The
linear coefficient of its cost divided by $V_0$ is
$h_t+\tau A+\lambda U$, and the second derivative is
\[
 2V_0^{-1}\int_{\partial\Omega(t,\tau)}K_t\,dS+
       \tau h_t+2\lambda A
 \le 6+\gamma J+\tau h_t+2\lambda A ,
\]
where $K_t$ is Gauss curvature. Here we used the component count
in Lemma~\ref{su:thl:exterior}.

The function $\mathcal P$ is jointly continuous by continuity
in $t$ and the locally uniform Lipschitz bound in $\tau$
obtained by comparison with a containing ball. The preceding
upper bound for the second derivative is uniform on compact
subsets of the open quadrant. Indeed
$H_t\le2/t$ by the interior tangent balls on contact and
$H_t=-\tau$ off contact. On each line of direction $(1,\lambda)$
the local upper bounds on symmetric second differences therefore
give local semiconcavity. One can subtract a quadratic with
strictly larger second derivative and use the minimum relative
to any chord. Consequently the singular part of the second
derivative on that line is nonpositive, and the same parallel
test bounds the density from above as stated. Integration
along the lines gives the distributional inequality for
$(\partial_t+\lambda\partial_\tau)^2\mathcal P$. The linear
coefficient at $\lambda=0$ gives $\mathcal P_t=h_t+\tau A$
almost everywhere. Substitution proves \eqref{crit:mixed:direction}.

For $Z>0$ write $X,\Delta,X_*$ for the Laplace transforms
in $t$ of $A\,dt,d\xi,J\,dt$, respectively, and put
\[
 W_Z=-\partial_\tau\int_0^\infty e^{-Zt}U(t,\tau)\,dt .
\]
With $A_0=A(0,\tau)$ and $U_0=U(0,\tau)$ the transformed
inequality is
\begin{equation}\label{crit:mixed:lap}
 Z^2X+[\tau(Z-\tau)+2\lambda]\Delta
 \le ZA_0+h_0+6/Z+\gamma X_*+\lambda^2 W_Z .
\end{equation}
In inequalities between measures in $\tau$, functions denote
densities with respect to $d\tau$. We have
$Z\int e^{-Zt}U\,dt=U_0+X+\Delta$ and
$\mathcal P_t(0+)\le h_0+\tau A_0$ by the outer parallel test.
To justify the integrations, we first test on a compact penalty
interval inside the quadrant. On this interval $A,U$ are
bounded by a polynomial in $1+t$ by comparison with a ball.
The same holds for $|\mathcal P_t|$ almost everywhere by the
curvature bounds above, using the uniform interior ball radius
of $E$ for small $t$. Thus one may integrate on $t>0$ by
parts at fixed penalty with the one-sided trace at zero and
pass to the limit by dominated convergence. The two positive
measure terms are locally finite up to $t=0$ and have the
same integrability at infinity by monotonicity and the bounds
on $U$.

We take $\theta=1.58$. If $A_{0.84}\ge\theta$, we apply the odd test
of Lemma~\ref{crit:curves:limit} with this threshold. Otherwise
$A_\kappa\le\theta$ for $\kappa=1.04$. In this case we use
the even test with coefficients
\[
 \begin{aligned}
  (z_1,z_2,z_3)/\kappa&=(1.60128,5.96652,8),\\
  10^5(c_1,c_2,c_3)&=(10080,1025,1),\\
  10^5(b_0,u,w,v)&=(45555,23144,16937,11746).
 \end{aligned}
\]
Between $\tau_-=1.21$ and $\tau_+=1.84$ we take the $63$ open
intervals $I=(u_0,u_1)$ of length $0.01$, omitting their
endpoints in the average. On each interval let $t_0$ be the
largest multiple of $10^{-4}$ satisfying
\[
 0.675+4.76t_0<\tfrac23(54/u_1^2-3(1+t_0)^2).
\]
It is positive. Since $h_0\le3(\theta+\sqrt{2\kappa\theta p})
<10.76$ and $A_0\le3p$, this gives the delay of
Lemma~\ref{crit:curves:perimeter} with $c_*=3$.

For each pair put $Z=z_i+z_j$, $\mu=(z_i z_j+\kappa^2)/Z^2$,
$x=Zt_0$, $\gamma_1=2u_1^2/9$. Use
\[
 \begin{aligned}
 \rho&=\frac{\gamma_1 e^{-x}}{Z^2-3\gamma_1},\qquad
 T_Z=6/Z+10^{-14}-\rho[3Z+6(1+x)],\\
 m_Z&=\min_{u=u_0,u_1}u(Z-u)
       -\frac{3u_1^2\gamma_1e^{-Z/u_1}}{Z^2-3\gamma_1}.
 \end{aligned}
\]
We bound the exponentials from above. For $e^{-y}$ we take
the Taylor sum of degree $24$ for $e^{-y/32}$, raise it to
the power $32$ and round upwards in units of $10^{-21}$.
Substituting the delay estimate in \eqref{crit:mixed:lap}, we obtain on $I$
\begin{equation}\label{crit:mixed:cell}
 Z^2 X+(m_Z+2\lambda)\Delta
 \le Z(1+\rho)A_0+[1+(1+x)\rho]h_0+T_Z+\lambda^2 W_Z .
\end{equation}
The bracket multiplying $\rho$ on the right,
$Z(A_0-3)+(1+x)(h_0-6)$, may have either sign. To justify
upward rounding we first use the bound for $X_*$ with its entire
nonnegative right side, including the $\Delta$ term.
If the bracket is negative, rounding $e^{-x}$ upwards alone
could decrease the result. Here and in Lemma~\ref{crit:curves:extra} we have
$1.18\le u_0<u_1\le1.84$, $3.33\le Z<18$ and $0<t_0<2$
by substitution in the delay inequalities. Hence $x,Z/u_1<36$.
As $3\le A_0\le3.675$ and $-7<-\tau A_0\le h_0<11.08$,
the bracket has modulus below $500$ and
$\gamma_1/(Z^2-3\gamma_1)<1$.
For $0\le y\le36$ the Taylor
sums of degrees $23,24$ for $e^{-y/32}$ lie in $[0,1]$
by the alternating series bound, and $t^{32}$ has derivative
at most $32$ there. Thus the error after rounding is at most
\[
 32\frac{(36/32)^{24}}{24!}+10^{-21}<10^{-19}.
\]
This proves that the addition of $10^{-14}$ in $T_Z$ suffices.

For pairs other than $(1,1)$ use $\lambda=0$. For the first
pair write $S=2z_1$, $\mu_0=(z_1^2+\kappa^2)/S^2$ and take
\[
 \lambda_I=10^{-6}\Big\lceil
     10^6(\kappa^2/\mu_0-m_S)/2\Big\rceil,
 \qquad q_I=10^{-7}\lfloor10^7/\lambda_I^2\rfloor .
\]
The sign bounds for all pairs here and in
Lemma~\ref{crit:curves:extra} follow from the same inequalities.
Since $1.18\le u\le1.84$ and $Z\ge3.33$, the term subtracted
in $m_Z$ is at most
\[
 \frac{2(1.84)^4}{3Z^2-2(1.84)^2}<0.87 ,
\]
even with upward rounding of the exponential. Hence
$0<m_Z\le Z^2/4$. Outside the first pair, order the indices
so $z_i\ge1.66$, $z_j\ge6.19$. Then $Z\ge7.85$, the same
term is below $0.13$, and $m_Z\ge1.18(Z-1.18)-0.13>0.98Z$.
Consequently
\[
 m_Z\mu\ge\frac{0.98}{1/1.66+1/6.19}>1.12^2\ge\kappa^2 .
\]
For the first pair $z_1/\kappa\le1.61$ gives
\begin{equation}\label{crit:mixed:defect}
 5.1>4\kappa^2>\kappa^2/\mu_0-m_S
 \ge z_1^2\frac{3-(z_1/\kappa)^2}{1+(z_1/\kappa)^2}>0.3 .
\end{equation}
Thus $\lambda_I,q_I>0$ and $(m_Z+2\lambda)\mu\ge\kappa^2$
for every pair. Each exterior pair contributes at most
$(z_i z_j+\kappa^2)X+\kappa^2(U_0+\Delta)$ before multiplication
by $c_i c_j$. We may therefore discard the $\Delta$ term. Put
\[
 \begin{aligned}
 J_0&=\Big(\sum_I q_I |I|\Big)^{-1},\\
 (L_I,M_I,T_I)&=\sum_{i,j}c_i c_j\mu\big(Z(1+\rho),1+(1+x)\rho,T_Z\big).
 \end{aligned}
\]
Averaging with density $J_0q_I$ on $I$ adds at most
\[
 J_0c_1^2\mu_0 W_S((\tau_-,\tau_+))
\]
to the exterior energy divided by $V_0$, since
$q_I\lambda_I^2\le1$. To justify the averaging one may first
take the absolutely continuous parts of \eqref{crit:mixed:cell}
in the penalty variable. This gives the
desired inequalities almost everywhere for the finitely many
parameters, with $W_S$ replaced by its density. The integral
of that density is at most the mass displayed above.

To estimate the mass, let $L_S,M_S,m_S$ refer to the first interval
and take the enclosure at $\tau=\tau_-$. By monotonicity in the
penalty and the Brunn--Minkowski inequality,
\[
 W_S((\tau_-,\tau_+))\le
   \int_0^\infty e^{-St}\big[U(t,\tau_-)-(1+t)^3\big]dt .
\]
Write $X_b$ for the transform of $3(1+t)^2$. We have $X\ge X_b$
and the last integral equals $(U_0-1+X-X_b+\Delta)/S$.
Use \eqref{crit:mixed:cell} at $\lambda=0$, which is valid
pointwise for every penalty of the closed interval by the
original parallel comparison. Subtraction of $S^2 X_b$ gives
\[
 m_S(X-X_b+\Delta)
 \le L_S(A_0-3)+M_S(h_0-6)+10^{-14} .
\]
Put $H_B=V_0^{-1}\int_{\partial E}\max(H,-\tau_-)\,dS$. The enclosure and
contact properties give
\[
 \tau_-(U_0-1)\le3p-A_0,\qquad
 h_0+\tau_-A_0\le H_B+3\tau_-p.
\]
For both penalty ranges one has $L_S-\tau_-M_S\ge m_S/\tau_-$,
where $L_S=S(1+\rho)$, $M_S=1+(1+x)\rho$. In fact, for $u=\tau_-$,
\[
 [u(1+x)-S]e^{-x}\le u e^{-S/u}
 \le \frac{u_1^2}{u}e^{-S/u_1}
\]
by maximizing at $x=S/u$. The last term is subtracted in $m_S/u$
with factor $3\gamma_1/(S^2-3\gamma_1)$. The factor $3$ covers
upward rounding on the left since
$S/u<3$ and $u(1+x)10^{-19}<10^{-16}$. Thus
we obtain
\[
 W_S((\tau_-,\tau_+))\le
 \frac{L_S(3p-3)+M_S(H_B-6)+10^{-14}}{S m_S}.
\]

For each $I$ we apply the signed comparison and the surface measure
correction of Sections~\ref{su:sec3} and~\ref{su:sec4} with
$L_I,M_I,T_I$. In the notation of those sections, substitution gives
\[
 M_I-m_1\ge\tfrac12\tau m_2,\qquad
 \tau(L_I+m_0+b_*-G/25)\ge D_0+\|g'\|_\infty/25
 \quad(\tau\in I),
\]
where $b_*=-(M_I-m_1)\tau+m_2\tau^2/4$. For
the first inequality we bound $M_I$ from below by setting
$\rho=0$. In the second inequality we do the same for $L_I$.
In $b_*$ we retain the full value of $M_I$ and use the upper
endpoint of $I$, since $b_*$ is nonincreasing in $\tau$. We take
$\tau_-$ in the outer factor. The curvature cost is nondecreasing
on $[-\tau,\infty)$. Hence after the transfer we replace
$\max(H,-\tau)$ by $\max(H,-\tau_-)$ and truncate at $10$
as in Lemma~\ref{crit:curves:sharp}.

Thus, including the endpoint estimate, the coefficients to
use in place of the exterior $L_0,M_0,T_0$ are
\[
 \begin{aligned}
 (L,M,T)={}&J_0\sum_I q_I |I|(L_I,M_I,T_I)\\
 &+\frac{J_0 c_1^2\mu_0}{S m_S}
       (L_S,M_S,-3L_S-6M_S+10^{-14}).
 \end{aligned}
\]
The surface measure correction is unchanged since $f(0)$ and
the interior coefficients are independent of $\tau$. With the notation
of Lemma~\ref{crit:curves:perimeter} use $h_*=\max(h,-1.21)$ in
the even test. Direct substitution gives
\[
 10^9(C_0,C_1,C_2,C_3,C_4)=
 (757413258,305934685,6688240,1113781,29993834),
\]
with the earlier rounding conventions. The odd test retains
its earlier coefficients and $h_*=\max(h,-1.15)$.

For the second rectangle of Lemma~\ref{crit:curves:limit},
$3p/(2\varrho)<1.635$. Use the same heat iteration with
\[
 \zeta(t)\le1-\frac{(1-1.635t)_+^{2/3}}{1.225},\qquad
 \Gamma_l=2.95+1.04l+0.0031(1.02+l)^2.
\]
In \eqref{crit:heat3:test} take exponent $0.48$ in the weight
and use $k(a)r^a\le3\max\{1,(2^{3/2}r)^{0.04}\}$
by $k(a)\le3e^{1.02a}$. The recurrence gives
\[
 100(c^\prime_j)=(873,873,865,852,859,851)
\]
in the notation of Lemma~\ref{crit:curves:limit}. We apply its
angular test with the same frequencies, $R=5.70$, interpolation,
quadrature and error bounds. For $n_0=300$, $n_1=145$ this gives
\[
 10^7(\mathcal B_0,\mathcal B_1)\le(-61,-186)
\]
by continuous extension at $a=0$. The negative signs prove
the exclusion.
\end{proof}

\begin{numericallemma}\label{crit:curves:extra}
For $0<a\le0.05$, a minimizer tied with the ball at the
crossing satisfies $d<0.215$.
\end{numericallemma}

\begin{proof}
By Lemma~\ref{crit:curves:mixed} it suffices to exclude
$1.215\le p\le1.220$. We use the same exterior estimate for
the entire interval, changing only the heat bound for $a>0.04$.
We improve the averaging by retaining a
multiple of $\Delta$ and integrating its derivative in the
penalty parameter.

Use the notation of Lemma~\ref{crit:curves:mixed} with threshold
$\theta=1.60$. Keep the screened coefficients of the odd test.
For the even test use $\kappa=1.12$, $|\alpha|\le0.014$ and
\[
 \begin{aligned}
  (z_1,z_2,z_3)/\kappa&=(1.55110,5.52902,8),\\
  10^5(c_1,c_2,c_3)&=(9480,1013,1),\\
  10^5(b_0,u,w,v)&=(46028,22698,16496,11501).
 \end{aligned}
\]
Here $\tau_-=1.18$, $\tau_+=1.67$ and $h_0<11.08$ since
$3(\theta+\sqrt{2\kappa\theta p})<11.08$. Use intervals
$I=(u_0,u_1)$ of length $0.01$ and choose the largest multiple
$t_0$ of $10^{-4}$ with
\[
 0.660+5.08t_0<\tfrac23(54/u_1^2-3(1+t_0)^2).
\]
The same formulas and rounding bounds give \eqref{crit:mixed:cell}.

At $Z=S=2z_1$ set
\[
 Y(\tau)=\Delta+U_0-1
  =(S+\tau)\int_0^\infty e^{-St}U(t,\tau)\,dt
       -\int_0^\infty e^{-St}\mathcal P(t,\tau)\,dt-1 .
\]
Since $\partial_\tau\mathcal P=U$ almost everywhere, we have
\[
 Y\ge0,\qquad -dY=(S+\tau)W_S .
\]
Hence $Y$ is nonincreasing, and the formula in terms of
$U,\mathcal P$ gives its left-continuous representative.

For $z>0$ write $[z]_- =10^{-8}\lfloor10^8z\rfloor$.
We define a continuous piecewise affine function $r(\tau)$
recursively, starting from $r(\tau_-)=1$. On successive intervals
$I$ in increasing order we set
\[
 \begin{aligned}
 e_I&=\kappa^2/\mu_0-m_S,&
 \lambda_I&=10^{-6}\lceil860000 e_I\rceil,\\
 q_I&=\left[\frac{r(u_0)(S+u_0)}{\lambda_I^2}\right]_- ,&
 r'|_I=s_I&=[q_I(2\lambda_I-e_I)]_- .
 \end{aligned}
\]
By \eqref{crit:mixed:defect} we have $0.3<e_I<5.1$ and
$0.86e_I\le\lambda_I<4.4$. Inductively $r\ge1$, $q_I>0.2$
and $s_I>0.04$. Set $J_0=(\sum_I q_I|I|)^{-1}$
as before. In the first pair use $\lambda=\lambda_I$ in
\eqref{crit:mixed:cell}. For the other pairs use $\lambda=0$ as before.

Denote the density of the absolutely continuous part of $W_S$
by $w_S$. The additional term in the averaged estimate for
the first pair, before multiplication by $J_0c_1^2\mu_0$, is
bounded by
\begin{align*}
 &\sum_I q_I\int_I
   \big[\lambda_I^2 w_S-(2\lambda_I-e_I)\Delta\big]\,d\tau\\
 &\qquad\le-\int_{(\tau_-,\tau_+)}r\,dY
          -\int_{\tau_-}^{\tau_+} r'\Delta\,d\tau\\
 &\qquad\le Y(\tau_-)+\sum_I s_I\int_I(U_0-1)\,d\tau .
\end{align*}
The first inequality uses $q_I\lambda_I^2\le r(\tau)(S+\tau)$
and $-dY\ge0$, including any singular part. The second follows
by integration by parts and nonnegativity of $rY$ at the right
endpoint.

The argument for the endpoint estimate of
Lemma~\ref{crit:curves:mixed} gives, using $X-X_b\ge0$,
\[
 Y(\tau_-)\le
 \frac{L_S(3p-3)+M_S(H_B-6)+10^{-14}}{m_S}.
\]
Here $L_S,M_S,m_S$ are from the first interval and $H_B$ is as
in the endpoint estimate above.
The remaining integrals of $U_0-1$ are absorbed in the
transfer to the obstacle. Indeed the loss on interval $I$
per unit of averaging density is
$c_1^2\mu_0(s_I/q_I)(U_0-1)$. The bound on $|\alpha|$
replaces $1/25$ by $0.028$ in the boundary correction, and
we verify
\[
 \begin{aligned}
 M_I-m_1&\ge\tau m_2/2,\\
 \tau(L_I+m_0+b_*-0.028G)
 &\ge D_0+0.028\|g'\|_\infty+c_1^2\mu_0s_I/q_I .
 \end{aligned}
\]
In this comparison we keep the full value of $M_I$ in $b_*$.
Setting $\rho=0$ gives lower bounds for the left side of the
first inequality and for $L_I$. We use the upper endpoint of
each interval in $b_*$. Thus the transfer follows from the same
enclosure inequality $3p-A_0\ge\tau(U_0-1)$.

In the resulting coefficients
\[
 \begin{aligned}
 (L,M,T)={}&J_0\sum_I q_I |I|(L_I,M_I,T_I)\\
 &+\frac{J_0 c_1^2\mu_0}{m_S}
       (L_S,M_S,-3L_S-6M_S+10^{-14})
 \end{aligned}
\]
the endpoint values in the last line again refer to the first
interval. Use $h_*=\max(h,-1.18)$ in the even test and the same
clipping at $10$. The pair sums give
\[
 10^9(C_0,C_1,C_2,C_3,C_4)=
 (719487017,294354411,4222081,1103855,27098832).
\]
We apply the angular estimate in Lemma~\ref{crit:curves:mixed}.
The bound on the integral of the radial second derivatives
remains valid for $\kappa=1.12$ and $R=5.70$. On $0\le a\le0.04$
we also use its heat bound. With $n_0=375$, $n_1=145$ we obtain
\[
 10^9(\mathcal B_0,\mathcal B_1)\le(-45,-24910).
\]
For $0.04\le a\le0.05$ retain the screened coefficients and
replace the six improved heat constants by $13.3$
from Lemma~\ref{crit:curves:perimeter}. With $n_0=135$,
$n_1=130$ the finite maxima satisfy
\[
 10^7(\mathcal B_0,\mathcal B_1)\le(-1031,-819),
\]
completing the exclusion on both intervals.
\end{proof}

\section{Exclusion of a second minimizer at the crossing}\label{crit:sec4}
We first eliminate the curvature from two identities and use
them to bound $d$ and $T$ from below. For the remaining
parameters we keep the curvature as a variable and apply
Lemma~\ref{crit:cur:transfer}.

\subsection{Boundary identities and the lower bounds for the moments}
We use the notation of Section~\ref{su:sec6}, with
$|E|=V_0=4\pi/3$, $p=1+d$, $T=dj$, $I=3/5+T$.  Write
$x=Y\nu+Ze$ on $\partial E$, with $\nu$ the outer normal,
$e$ a unit tangent vector and $Z\ge0$. Set
$\omega_1=\nu\cdot\omega$, $\omega_2=e\cdot\omega$,
$S=Y^2+Z^2$, $W=Y\omega_1+Z\omega_2$, and write
$\chi=\mathbf 1_E(x-r\omega)$.  We put
\[
 \langle g\rangle=\frac1{4\pi}\int_{\partial E}g\,dS_x,
 \qquad \mathcal J(g)=\int_0^R\int_{\mathbb S^2}g\,d\omega\,dr ,
 \qquad R\ge\operatorname{diam}E .
\]
For $0<a\le0.26$ set
\[
 \Psi_a(r)=\frac{r^a-1}{a},\qquad \bar B_a=B_a-1/a,\qquad
 \kappa=\frac3{2\pi Q_a}.
\]
At $a=0$ take $\Psi_0(r)=\log r$, $\bar B_0=\log2-4/3$
and $at_s=1/Q_0$ by continuity. The fields
\[
 \mathcal R=(S-r^2/2)\omega_1,\qquad
 \mathcal L=Yr(6S+10r^2)-\tfrac72 S^2\omega_1-20Yr^2W
\]
are the residues in two exchange identities. With
$\Psi=\Psi_a(r)$, direct substitution in
Lemmas~\ref{cl:ex:knot} and~\ref{cl:arc:exchange} gives
\begin{align*}
 \mathcal U
 &=\mathcal Q_{r^{a-1}}-2YSr^{a-1}+\frac5a\mathcal R\\
 &=Yr^{1+a}-2Yr^aW+
 \left[r^2\frac{(a+5)\Psi-3/2}{a+2}
       -S\{1+(a+5)\Psi\}\right]\omega_1,\\
 \mathcal V
 &=\mathcal X_{a-1}-YS^2r^{a-1}-\frac1a\mathcal L\\
 &=YrS\left[6\Psi+\left(1+\frac6{1-a}\right)r^a\right]
   -\tfrac12(7\Psi+r^a)S^2\omega_1\\
 &\quad-2YSr^aW+Yr^2(r-2W)
       \left[10\Psi+\frac{a+29}{2(1-a)}r^a\right].
\end{align*}
Both remainders are bounded by a constant times
$1+|\log r|$ uniformly in $a$, since $|\Psi|\le|\log r|$ for $r\le1$.

\begin{lemma}
For any bounded open set of volume $V_0$ with $C^2$ boundary,
\begin{equation}\label{crit:pol:two}
 \langle\mathcal J(\mathcal R\chi)\rangle=V_0 I,\qquad
 \langle\mathcal J(\mathcal L\chi)+2\pi YS^2\rangle=0 .
\end{equation}
\end{lemma}
\begin{proof}
For fixed $E$ the boundary averages of the integrals of
$\mathcal Q_{r^{a-1}}\chi$ and $\mathcal X_{a-1}\chi$ vanish.
Multiplying the two identities above by $a$ and letting $a\downarrow0$,
we see that the contributions of the remainders tend to zero. At each boundary point
the solid angle tends to $2\pi$, so
$a\mathcal J(r^{a-1}\chi)\to2\pi$ with upper bound $4\pi R^a$.
Dominated convergence and $\langle YS\rangle=5I/3$ give both claims.
\end{proof}

Consequently, for $f(S)=vS+wS^2$ the same exchange identities give
\[
 \left\langle Yf\mathcal J(r^{a-1}\chi)\right\rangle
 =\frac{2\pi}a\langle Yf\rangle
     -\left\langle\mathcal J((v\mathcal U/2+w\mathcal V)\chi)\right\rangle .
\]
Set
\[
 \lambda_0=2+(3+a)t_s-(1+a)d-\frac{2\pi\kappa}{a}
 =2-(1+a)d+(at_s)(3+a)\frac{\Psi_a(2)-1}{2^a}.
\]
Testing \eqref{late:euler} with $Yf$ and integrating the surface
divergence of $xf(S)$ now gives
\begin{equation}\label{crit:pol:euler}
 \left\langle(2-\lambda_0Y)f+2Z^2 f'
 -\kappa\mathcal J\big[(v\mathcal U/2+w\mathcal V)\chi\big]
 \right\rangle=0.
\end{equation}

We apply Lemma~\ref{num:moment} on $(0,R)\times\mathbb S^2$ with
measure $dr\,d\omega$. We allow $0\le\chi\le1$ supported on
$\Omega_r$ with $2\pi\eta(r)\le\int\chi\,d\omega\le2\pi(2-\eta(r))$.
In \eqref{num:support} the angular support integral is then
\begin{equation}\label{end:angular}
 \min_{|v|\le\|F(r,\cdot)\|_\infty}
 \left\{\int_{\Omega_r}(F-v)_+\,d\omega
 +2\pi\big((2-\eta(r))v_+-\eta(r)v_-\big)\right\}.
\end{equation}
Its variation is bounded by the angular $L^1$ variation of $F$.
We require $|\Omega_r|\ge2\pi\eta(r)$ almost everywhere. For
moving caps this condition is closed by dominated convergence
applied to the integral of $(2\pi\eta(r)-|\Omega_r|)_+$.

At fixed $\omega_1=x$ write $\omega_2=\sqrt{1-x^2}\cos u$,
so $d\omega=dx\,du$. For the caps used here $Z\ge0$ gives
$|u|\le\gamma$, $0\le\gamma\le\pi$. Every angular field on this
arc has the form $F-v=c+q\cos u$. Thus
\[
 \int_{-\gamma}^\gamma(c+q\cos u)_+\,du
 =2\max_{0\le s\le t\le\gamma}
          \big[c(t-s)+q(\sin t-\sin s)\big].
\]
By monotonicity the positive set on $[0,\gamma]$ is an interval.
Hence we need only consider the endpoints and a possible
interior zero. Only the integral in $x$ remains.

For affine fields we may discard the cap restriction.
At fixed area $2\pi t$, a cap about $v$ is optimal by
Lemma~\ref{ang:lem:polar}. Thus, for any lower bound $\eta$ on
the cell,
\begin{equation}\label{crit:common:affine}
 \int_{\mathbb S^2}(c+v\cdot\omega)\chi\,\frac{d\omega}{2\pi}
 \le ct+|v|t(2-t)/2,
\end{equation}
where $t=1+\operatorname{sgn}(c)\min\{1-\eta,|c|/|v|\}$ with
the ratio taken as $+\infty$ for $v=0$. This choice
maximizes the quadratic on $[\eta,2-\eta]$. The maximum is
convex in $(c,v)$. Thus, after interpolation at fixed density,
we may apply the bound to each control separately.

Both comparisons impose the same four moments. For
$U=(r^2,r^3\omega_1,r^3\omega_2,r^4)$ the volume, centroid and
inertia identities give
\begin{equation}\label{crit:cur:vol}
 \mathcal J(U\chi)=u,\qquad u=V_0(1,Y,Z,S+I).
\end{equation}
We keep these moments fixed during spatial interpolation.

\begin{lemma}\label{crit:moment:quadratic}
For a polynomial $P(d,T)$ of total degree at most two, the
maximum of $P(d,T)/(1+d)$ on
\[
 d_-\le d\le d_+,\qquad j_-d\le T\le j_+d,\qquad d_->0
\]
is the largest of at most four candidate values.
\end{lemma}
\begin{proof}
Write $P=A(d)+B(d)T+cT^2$. On any affine branch $T=T(d)$
the quotient and its derivative have the forms
\[
 f(p)=\alpha p+\beta+\gamma/p,\qquad p^2 f'(p)=\alpha p^2-\gamma .
\]
If $c\ge0$, it suffices to consider $T=j_\pm d$. On each edge
the maximum occurs at an endpoint unless $\alpha,\gamma<0$ and
the root is interior. In that case the unique maximizer is $p=\sqrt{\gamma/\alpha}$.

If $c<0$, project $-B(d)/(2c)$ onto $[j_-d,j_+d]$.
Since $B$ is affine this gives at most three affine pieces.
At the junctions the maximum $f$ is $C^1$ since
$\partial_TP=0$ there. Hence $p^2f'(p)$ is continuous and
piecewise affine in $p^2$. With at most three affine pieces it
can change from positive to negative at most twice, counting
a zero interval as one crossing. Test these crossings and the
two outer endpoints. A constant part attaining the maximum
either contains an endpoint or gives such a crossing.
\end{proof}

In both applications we choose the trial coefficients on each
box independently of $(d,T)$ except for the affine functions
$m,k$ below. For a fixed spatial vertex and exponent control the
radial fields are then independent of $(d,T)$, and $I=3/5+T$.
Multiplying the vertex bound by $p$ gives a polynomial as in
Lemma~\ref{crit:moment:quadratic}. For interval enclosures one
may also take the largest ratio of the nine corresponding
biquadratic Bernstein controls of $P(d,dj)$ and $p$. Indeed the
quotient is their convex combination with weights proportional
to the controls of $p$ times the basis functions.

Partition the $d$-axis at $10^{-3}(65,80,100,140,170,200,220,250)$.
Of the seven resulting closed intervals, the last five are
considered here only for $j\le3$. By Lemma~\ref{crit:lem:projections},
for $0<a\le0.20$ the successive upper bounds for $1000D$ and
$1000M$ are respectively
\[
 (4190,4684,4490,4790,5100,5610,6055),\quad
 (2501,2780,2830,3080,3310,3540,3720).
\]
For $0.20\le a\le0.26$ the corresponding bounds are
\[
 (3870,4160,4370,4710,5080,5330,6055),\quad
 (2260,2430,2700,3000,3240,3420,3720).
\]

\begin{numericallemma}\label{crit:pol:req}
The estimate \eqref{polar:bound} below holds on the fourteen
products specified above, for $3\le j\le9$ on the first
$d$-interval, $0\le j\le9.2$ on the second and $0\le j\le3$ on
the remaining five. Hence none of these regions admits a
nonball minimizer tied with the ball.
\end{numericallemma}
\begin{proof}
Take $\rho=\sqrt3$ in Lemma~\ref{sc:ex:local}, retaining its
coefficients $A_\rho,C_\rho,\gamma_\rho$.
We use $b,c,c_1,c_2\in\R$, $h\ge0$ and $m,k$ affine in $(d,T)$.
The letter $h$ here denotes a multiplier. Let
\begin{align*}
 A={}&V_0(\bar B_a-Q_a d-b-c_1I)-\tfrac{8\pi}9cI+m+\tfrac53 kI\\
 &+36h\big[C_\rho(p-2)+A_\rho d+2\gamma_\rho T/3-Q_a d\big],\\
 B'={}&36hC_\rho Y^2-Y(m+kS)+(2-\lambda_0Y)f+2Z^2 f'
                 +2\pi c_2 YS^2,\\
 \mathcal F={}&(b-\Psi+cr^5/5)\omega_1
      -\kappa(v\mathcal U/2+w\mathcal V)
      +c_1\mathcal R+c_2\mathcal L\\
 &+\mathcal P_L+\mathcal Q_K+
      \sum_{i\in\{-1/2,1/2,1,2,3\}}x_i\mathcal X_i .
\end{align*}
Here $\mathcal P_L,\mathcal Q_K,\mathcal X_i$ are the exchange
fields in Section~\ref{su:sec6}, with $L,K$ specified below. We have
\begin{equation}\label{crit:pol:ineq}
 0\le\left\langle A/p+B'+\mathcal J(\mathcal F\chi)\right\rangle .
\end{equation}
The right side of \eqref{crit:pol:ineq} equals
\[
 36h\big[C_\rho\langle(Y-1)^2\rangle+
                  A_\rho d+2\gamma_\rho T/3-Q_a d\big],
\]
which is nonnegative by the overlap inequality
\eqref{sc:ex:over} since $B_a(1-q_s)=Q_a d$. To check the equality,
use \eqref{crit:pol:two}, \eqref{crit:pol:euler}, the vanishing integrals
of the exchange fields and
\[
 \left\langle\mathcal J((b-\Psi+cr^5/5)\omega_1\chi)\right\rangle
 =V_0(b+1/a-B_aq_s)+\tfrac{8\pi}9cI .
\]
The last identity follows by integrating the divergence
of $z|z|^{-3}(b-\Psi+cr^5/5)$, with $r=|z|$.

Fourier positivity allows us to strengthen
\eqref{crit:pol:ineq}. As in Section~\ref{su:sec4}, for each of the frequencies $k>0$
specified below we add
\[
 b_k\omega_1 F_k(r),\qquad
 F_k(r)=\frac{\sin(kr)-kr\cos(kr)}{k^3},\qquad b_k\ge0
\]
to $\mathcal F$. In fact $F_k'=r^2\sin(kr)/(kr)$ and
the divergence theorem gives
\[
 \langle\mathcal J(\omega_1 F_k\chi)\rangle
 =\frac1{4\pi}\iint_{E\times E}\frac{\sin(k|x-y|)}{k|x-y|}\,dx\,dy
 =\frac1{16\pi^2}\int_{\mathbb S^2}
        \left|\int_E e^{ik\omega\cdot x}\,dx\right|^2d\omega\ge0 .
\]
We take $k=1,1.4$ and all frequencies from $1.8$ to $5$ in
steps of $0.2$. The remaining frequencies range from $5$ to $7$
in steps of $0.4$, from $7$ to $9$ in steps of $0.5$, and from
$9$ to $13$ in steps of $1$.

Denote by $g$ the scalar coefficients in $A,B',\mathcal F$,
including the nonnegative $b_k$. Here $L$ contains the powers
$r^i$, $i=-1/2,0,1/2,1,2,3,4$, and $K$ the first four of
these powers. Both include the functions $(r-q)_+$ with
\[
 q\in\{0.45,0.85,1.25,1.60,1.85,2,2.25,2.6,3,3.5\}.
\]
We impose the bounds of Section~\ref{sec:compact} and $h,b_k\ge0$.

Let $R,M_0$ be the stated bounds on $D,M$ and take
$\Omega_r=\mathbb S^2$. On $((i-1)/10,i/10]$,
$i=1,\ldots,5$, let $\eta$ take the successive values
$0.149,0.103,0.075,0.056,0.043$ and set it to zero thereafter,
by Lemma~\ref{ang:dens:uniform}.
Let $K_{a,d,j}$ consist of $(Y,Z,v_*)$ with
$Y^2+Z^2\le M_0^2$, $Z\ge0$, where $v_*$ comprises the
moments of the coefficient functions of $\mathcal F$ in $g$,
including its fixed term, subject to $\mathcal J(U\chi)=u$.
Thus $v_*$ is specified by \eqref{num:support} using
\eqref{end:angular}. For any density realizing these moments, the bound reads
\begin{equation}\label{polar:bound}
 \max_{a,d,j}\ \min_g\ \max_{(Y,Z,v_*)\in K_{a,d,j}}
    \big[A/p+B'+\mathcal J(\mathcal F\chi)\big]<-2\cdot10^{-6}.
\end{equation}
Only $v_*$ enters the integral. The kernels are continuous
in $L^1$ through $a=0$ by the cancellations above. Thus
\eqref{polar:bound} has the form \eqref{num:feasible} and its
common choice of $g$ contradicts \eqref{crit:pol:ineq} upon integration.

As in Lemma~\ref{su:mc:two}, we add the vanishing term
$\mu\cdot(u-\mathcal J(U\chi))$ with $\mu\in[-200,200]^4$.
We interpolate the multipliers bilinearly from their values at
the vertices of each $(Y,Z)$ square. At these vertices we use
\eqref{crit:common:affine} and Lemma~\ref{crit:moment:quadratic}.
In the two pure second derivatives of Lemma~\ref{su:mc:two}
we set $\theta=-\lambda_0$, substitute the new radial coefficients
and add, respectively,
\[
 2\pi c_2(12YS+8Y^3),\qquad
 2\pi c_2(4YS+8YZ^2).
\]
All other derivative bounds are unchanged. For radial and
exponent interpolation the additional terms are linear
combinations of $r^m$ and $r^m\Psi$, $0\le m\le3$, by
$r^a=1+a\Psi$. We use
\[
 \frac{d^2}{dr^2}(r^m\Psi)
 =r^{m-2}\big[m(m-1)\Psi+(2m+a-1)r^a\big].
\]
The only new elementary function in the interpolation is
$J(a,x)=\int_0^x e^{at}\,dt$, with $x=\log r$, $\log 2$ or
$-(\log 2)/3$. In particular,
$at_s=-(\sigma-1)/J(a,-(\log 2)/3)$. For $0\le k\le4$ and $|ax|\le1/4$,
\[
 \left|\frac{\partial_a^kJ(a,x)}{k!}
 -\frac{x^{k+1}}{k!}
 \sum_{n=0}^{16}\frac{(ax)^n}{n!(n+k+1)}\right|
 \le10^{-22}\frac{|x|^{k+1}}{k!}.
\]
A geometric series bounds the tail starting at $n=17$. For larger
arguments we halve $x$ using $J(a,2x)=(1+e^{ax})J(a,x)$. The derivatives
$\partial_a^kJ=\int_0^x t^ke^{at}\,dt$ are monotone in $a$
for fixed $x$. Thus the endpoint values on $32$ equal subintervals
bound the fourth Taylor coefficients.

We express the Taylor polynomial of $F_k$ of degree four at the
left endpoint of each cell in the Bernstein basis of degree five,
using
$F_k^{(5)}(r)=k^2(kr\sin(kr)-4\cos(kr))$ for the remainder.
After reduction by multiples
of $\pi/2$ to $[-1,1]$, the sine and cosine polynomials of
degrees $21,20$ have errors below $10^{-20}$.

For the midpoint error let $e_l$ be the radius of the radial
coefficient interval at Bernstein control $l$, $w_l$ the cell
length divided by six and $q_l>0$ the coefficient of $r^2$.
In units of $4\pi$ the error over all cells is bounded by
\[
 \min_{t\ge0}\left\{t/3+\sum_l w_l(e_l-tq_l)_+\right\}.
\]
To see this, we subtract $tr^2$ from the error majorant. The
subtracted term contributes at most $t\mathcal J(r^2\chi)/(4\pi)=t/3$,
and for the rest we use $0\le\chi\le1$.
The right derivative is $1/3-\sum_{e_l/q_l>t}w_lq_l$.
Thus it suffices to sort the ratios and take the first
nonnegative $t$ at which this derivative is nonnegative.

We subdivide $[0,0.20]$ at $0.10$ and, for the last five $d$-intervals,
also at $0.05$. On the first two $d$-intervals the interior
subdivision points in $j$ are $(5,7)$ and $(3,4,5,7)$ for $a\le0.20$, and $(4)$
and $(3,4,7)$ for $a\ge0.20$. This gives $8+14+20=42$
closed products. On each product, multiplying the affine functions
$g$ of $a$ by the cubic enclosures gives five Bernstein controls.

The radial interpolation starts at $\varepsilon=2^{-124}$. For $n=32,64,\ldots,4096$
let $m=\lfloor n/3\rfloor$. From the first of the points $(k/m)^4/16$,
$4\le k\le m$, we subdivide geometrically down to $\varepsilon$,
with ratio $2/3$ above $10^{-10}$ and $1/2$ below.
From $1/16$ to $R$ we split at the knots and use
$\lceil nL/R\rceil$ equal pieces on each interval of length $L$.
The refinement may depend on the parameter product.
The same argument allows larger values of $R$ since we can extend
$\chi$ by zero.

For this estimate it suffices to use global coefficients
of magnitude at most $30$. During interpolation we omit the integral of
$(\mathcal F-\mu\cdot U)\chi$ on $(0,\varepsilon)$,
retaining the full moments in
$\mu\cdot u$. At the point under consideration,
$|\mathcal F-\mu\cdot U|\le10^9r^{-1/2}$ on this interval.
Indeed $|Y|,|Z|\le4$, $S\le32$, $\kappa<2$,
$|\Psi|\le|\log r|\le r^{-1/2}$, and the two brackets in
$\mathcal V$ are bounded by $10+6|\log r|$ and $20+10|\log r|$.
The contribution is then at most $8\pi\cdot10^9\cdot2^{-62}<10^{-8}$.
The numerical upper estimate on the fourteen products, using
five controls in $a$ on each subdivision, is $-3\cdot10^{-6}$
before the allowance of $10^{-8}$ at the origin. This gives
\eqref{polar:bound}.
\end{proof}

\begin{lemma}\label{crit:pol:main}
For $0<a\le0.26$ the nonball minimizer tied with the
ball at the first exponent of failure satisfies $d>0.100$ and $T>3d$.
\end{lemma}
\begin{proof}
Section~\ref{ang:sec5} gives $0.065<d<0.25$ and $j>3$ if
$d\le0.080$. By Lemma~\ref{crit:lem:projections},
$j<8.528$ on $[0.065,0.080]$ and $j<9.083$ on $[0.080,0.100]$.
Numerical Lemma~\ref{crit:pol:req} therefore excludes
$d\le0.100$, and its remaining five intervals exclude $j\le3$.
\end{proof}

\subsection{Curvature and interpolation of the Euler equation}
For each exponent interval $[b,b+\Delta]\subset[0,0.26]$ below,
retain the curvature $h=H(x)$ and set $c_b=Q_b(d-0.052\Delta^2)$.
Since $0.014+0.096d<0.039$ for $d<0.26$,
Lemma~\ref{crit:cur:transfer} gives $N_b\ge c_b$.
Applying the divergence theorem to the radial field gives
\begin{equation}\label{crit:new:flux}
 \left\langle\frac{V_0}{p}(\bar B_b-c_b)
                  -\mathcal J(\omega_1\Psi_b\chi)\right\rangle
 =V_0(N_b-c_b)\ge0 .
\end{equation}
Indeed $-z|z|^{-3}\Psi_b(|z|)$ has divergence
$(4\pi/b)\delta_0-|z|^{b-3}$ for $b>0$. The limit at $b=0$ follows from
$|\Psi_b(r)|\le|\log r|$ on $(0,1]$.

All the additional surface terms arise from a single field.
For $y=x-r\omega\in E$ we take
\[
 x\Phi(S,r)+(x-y)\Theta(S,r),\qquad
 \Phi(S,r)=\sum_{i=0}^4 w_i(S)\phi_i(r),\quad
 \Theta(S,r)=\psi(r)+S\xi(r),
\]
where $(w_i)_{i=0}^4=(1,S,S^2,(S+1/5)^{-1},(S+1)^{-1})$.
Take $m,k$ affine in $d,T$, $b_0,c$ real and $\lambda\ge0$.
To the three exchange fields of Section~\ref{su:sec6} add
the surface divergence of this field minus $h$ times its
normal component. With the radial Jacobian included, this gives
\begin{align*}
 A={}&-V_0 b_0-\tfrac{8\pi}9cI+m+\tfrac53 kI
      +\lambda V_0(\bar B_b-c_b),\\
 B'={}&-Y(m+kS)+(2-hY)f(S)+2Z^2 f'(S),\\
 \mathcal F={}&
    (b_0+cr^5/5-\lambda\Psi_b(r))\omega_1
      +\mathcal P_L+\mathcal Q_K+\mathcal X[X]\\
 &+r^2\big[(2-hY)\Phi+2Z^2\partial_S\Phi+Z\omega_2\partial_r\Phi\big]\\
 &+r^2\big[(2-hr\omega_1)\Theta
       +r(1-\omega_1^2)\partial_r\Theta+2Zr\omega_2\partial_S\Theta\big].
\end{align*}
Indeed the tangential gradients of $S$ and $r$ are $2Ze$ and
$\omega-\omega_1\nu$. The last two lines therefore have zero
integrated average. By \eqref{crit:new:flux},
$\langle Y\rangle=1$ and $\langle YS\rangle=5I/3$,
\begin{equation}\label{crit:eq:current}
 \left\langle A/p+B'+\mathcal J(\mathcal F\chi)\right\rangle
   =\lambda V_0(N_b-c_b)\ge0 .
\end{equation}
To specify the coefficient spaces, let
$\mathcal H$ denote the span of the functions $(r-q)_+$ with
\[
 q\in\{i/5:0\le i\le20\}\cup
 \{0.45,0.85,1.25,1.5,1.85,2.25,2.5,3.5\}.
\]
We allow the following powers in addition to the indicated hinges.
For $L,K$ take $\mathcal H$ and
$r^i$ with $4i=-3,-2,-1,0,2,4,12$. For $X$ take $r\mathcal H$
and $4i=-3,-2,-1,2,4,8,12$. For each $\phi_j$, $0\le j\le4$,
take $\mathcal H$ and $4i=-7,-6,-5,-4,-2,4,12$. For $\psi,\xi$
take $\mathcal H$ and $2i=-4,-3,-2,-1,1,2,4$.
The scalar function $f(S)$ now belongs to the span of $1,S,\ldots,S^5$
and $(S+c')^{-1}$ with $c'\in\{0.09,0.36,1,2,4\}$. We use the
coefficient bounds of Section~\ref{sec:compact}. All these spaces
are independent of the exponents. The identities extend to them
by linearity, since the singular powers in the integrated fields
are locally integrable. The signs of the derivatives of $\psi$
and $\xi$ are needed only in applying a one-sided tangent bound,
where they can instead be imposed as constraints on the coefficients.

A single radial weight, fixed over each exponent interval,
controls the singular part of the Euler equation.
Set $\rho=2^{-20}$, $\ell_n=2^{-n}$, $n=18,16,13,11,9,7$
in this order, and use
\[
 1000(w_n)_n=
 \begin{cases}
 (800000,148000,17000,2180,310,38),& b<0.18,\\
 (0,1000,380,180,65,19),& b\ge0.18 .
 \end{cases}
\]
Use the kernel $G$ of \eqref{crit:cur:scalebound}, and set
\[
 \mathcal G(r)=\sum_n\frac{w_n}{\ell_n}G(r/\ell_n).
\]
With $z=2^{-13/8}$ as in \eqref{crit:cur:zeta}, we need only
the weighted estimate
\begin{equation}\label{crit:weighted:six}
 \sum_n w_n\zeta(z\ell_n)\le C z^2\sum_n w_n\ell_n^2 .
\end{equation}
Numerical Lemma~\ref{crit:six} gives $C=90$ in general.

\begin{numericallemma}
For a tied minimizer with $0.10\le d\le0.23$ one may take
$C=80,77,74$ in \eqref{crit:weighted:six} on $[0,0.03]$,
$[0.03,0.05]$, $[0.05,0.08]$, respectively. At zero we mean
the limiting upper estimate.
\end{numericallemma}
\begin{proof}
We apply the iteration of
Lemma~\ref{crit:curves:limit} with ratio $2^{1/64}$, starting
at $192$ with shift $16$ for $0<y<1$. In \eqref{crit:heat3:volume}
we take $\Gamma_l=2.85+1.08l+0.0031(1.02+l)^2$.
Indeed $\beta\le0.36$, $aJ\le3.188$, and
\[
 0.36\cdot2.34+(3.04-1.95+3.188)/3+
 1.17\cdot0.36\cdot1.21+0.051<2.85.
\]
In the integration weight we use the exponent $0.46\le(1-a)/2$ together with the bound
\[
 k(a)r^a\le3\max\{(2^{3/2}r)^b,(2^{3/2}r)^{0.08}\}.
\]
At the six indices $64n+104$ the resulting upper bounds for
$\zeta(z\ell_n)/(z\ell_n)^2$ are $82,77,74$ on the three
intervals, with $78$ at $n=7$ on the first. The last scale
accounts for at least half the weight, since
$2w_7\ell_7^2>\sum_n w_n\ell_n^2$ by direct substitution.
Averaging gives \eqref{crit:weighted:six}.
\end{proof}

We take the indicated value of $C$ on each of these three intervals and $90$
elsewhere. We may add to the integrand of \eqref{crit:eq:current}
\begin{equation}\label{crit:eq:charge}
 \pi\left(0.343C\sum_n w_n\ell_n^2-
           \int_0^\infty\mathcal G(r)\delta_x(r)\,dr\right)
 +\frac\pi4\left(101\rho^{5/4}
                  -\int_0^\rho r^{-7/4}\delta_x(r)\,dr\right).
\end{equation}
Indeed the first term has nonnegative average by
\eqref{crit:cur:scalebound} with the individual ratios
$\zeta(z\ell_n)/(z\ell_n)^2$, followed by \eqref{crit:weighted:six}.
For the second term, integration by parts in \eqref{crit:heat3:delta}
gives
\[
 \int_0^\rho r^{-7/4}\delta(r)\,dr
 \le42\left(\frac{12}5\rho^{5/4}
       +\frac{14}{15}(4\cdot10^{-9})^{5/4}\right)
 <101\rho^{5/4},
\]
using $4\cdot10^{-9}<\rho/200$. Since $\delta_x\ge0$, any lower estimate for $\mathcal G$ gives
an upper estimate in \eqref{crit:eq:charge}. Thus we may use its
right endpoint value on each radial cell, or the simpler bound
$G(v)\ge\mathbf1_{\{v\le1\}}$.

To the four moment identities \eqref{crit:cur:vol} we add the Euler equation
\begin{equation}\label{crit:cur:eul}
 \mathcal J(r^{a-1}\chi)=
   \frac{2\pi 2^a}{a(1+a)}+
    \tfrac{2\pi}3 Q_a(2-(1+a)d-h).
\end{equation}
On $0<r<\rho$ we subtract the hemispherical indicator
$\chi_0=\mathbf1_{\{\omega_1>0\}}$. This replaces
$2\pi 2^a/[a(1+a)]$ on the right by
$2\pi(\int_\rho^2 r^{a-1}\,dr-2^a/(1+a))$.
For $m=1,\omega_1,\omega_2,\omega_1^2$,
\begin{equation}\label{crit:cur:small}
 \left|\int_{\mathbb S^2}m(\chi-\chi_0)
                  \frac{d\omega}{2\pi}\right|
 \le\min\{1,\sqrt{\delta_x(r)}\}.
\end{equation}
For $m=1$ use Lemma~\ref{crit:heat3:lemma} and $0\le\chi\le1$.
For $\omega_2$ the normalized vector moment has length at
most $1/2$ and normal component $(1-\delta_x)/2$. For the
other two moments we use $\int|\omega_1||\chi-\chi_0|\,d\omega/(2\pi)
=\delta_x/2$ and $0\le\delta_x\le2$.

Let $K_*$ bound the sum of the absolute values of the angular coefficients of
$r^{3/4}(\mathcal F-\mu\cdot U)$ below $\rho$. This is finite
by the powers specified above. Retain the four prescribed
moments down to zero, but cut off the Euler kernel and the
negative term in $r^{-7/4}$ at $\varepsilon=2^{-124}$.
The two required bounds follow from
\[
 2\pi q\sqrt{\delta_x}-\frac\pi4r^{-7/4}\delta_x
       \le4\pi r^{7/4}q^2.
\]
On $(0,\varepsilon)$ take $q=|\beta|r^{a-1}$, $|\beta|\le6$,
for the Euler difference against $\chi-\chi_0$. Its contribution, including the negative term, is at most
$4\pi\beta^2\int_0^\varepsilon r^{-1/4}\,dr
\le192\pi\varepsilon^{3/4}$.
On $(\varepsilon,\rho)$ we include the other fields by taking
$q=K_*r^{-3/4}+|\beta|r^{b-1}$. The combined contribution is at most
\[
 4\pi\int_0^\rho(K_*r^{1/8}+|\beta|r^{b-1/8})^2\,dr.
\]
To absorb the error below $\varepsilon$, use
$(x+y)^2=2(x^2+y^2)-(x-y)^2$. Integrating and minimizing
the subtracted square in $|\beta|$ yields, for $b\le0.20$,
\[
 \int_0^\rho (K_*r^{1/8}-|\beta|r^{b-1/8})^2\,dr
 \ge\frac45 K_*^2\rho^{5/4}\frac{(1/4-b)^2}{(1+b)^2}
 \ge\frac{K_*^2\rho^{5/4}}{720}.
\]
Thus we may use the hemisphere moments $1,1/2,0,1/3$
in the order of \eqref{crit:cur:small} for $\mathcal F-\mu\cdot U$
below $\rho$, adding
\begin{equation}\label{crit:cur:tail}
 8\pi\left(\frac45 K_*^2\rho^{5/4}
      +\beta^2\frac{\rho^{3/4+2b}}{3/4+2b}\right)
\end{equation}
and increasing $101$ in \eqref{crit:eq:charge} to $115$.
Indeed \eqref{crit:cur:small} bounds the error of the remaining
fields on $(0,\varepsilon)$ by $8\pi K_*\varepsilon^{1/4}$.
Including the Euler term, the
net contribution is at most
\[
 192\pi\varepsilon^{3/4}+
 \max_{t\ge0}\left(8\pi t\varepsilon^{1/4}
                    -\frac{\pi\rho^{5/4}t^2}{180}\right)
 =192\pi\varepsilon^{3/4}+2880\pi\,2^{-37}
 <\tfrac\pi4(115-101)\rho^{5/4}.
\]

We choose the common coefficients to be cubic in $a$ and use the
same $\beta$ for all four Bernstein controls at each spatial vertex. Below $\rho$ we have already bounded the error at
the actual exponent. Only the following part of the Euler
equation needs interpolation.
\begin{align*}
 U_y(x)={}&2\pi\left(\int_\rho^2r^{y-1}\,dr-\frac{2^y}{1+y}\right)
      +\tfrac{2\pi}3 Q_y(2-(1+y)d-h)\\
   &-\int_\rho^R r^{y-1}\int_{\mathbb S^2}\chi\,d\omega\,dr .
\end{align*}
The four controls of its cubic Hermite interpolant are
$U_y+\epsilon U_y'$ with
\[
 (y,\epsilon)=(b,0),\ (b,\Delta/3),\
       (b+\Delta,-\Delta/3),\ (b+\Delta,0).
\]
Assume $0.10\le d<0.26$ and $\lambda\ge0.38$.

\begin{lemma}\label{crit:cur:hermite}
Suppose $\|H\|_\infty\le24$ and
\begin{equation}\label{crit:cur:interptab}
 \Delta^2\left(\frac{\pi(15.4+\|H\|_\infty/2)}{(1+b)^5}-19\right)
 \le0.08 .
\end{equation}
For every measurable $\beta$ on $\partial E$ with $|\beta|\le6$
and the cubic Hermite interpolant $\widetilde U_a$ above,
\begin{equation}\label{crit:cur:herm}
 \big|\langle\beta(U_a-\widetilde U_a)\rangle\big|
 \le p\,\frac{125}{16}\Delta^4+
       \lambda V_0(N_b-c_b)-p\Delta^2/200.
\end{equation}
\end{lemma}
\begin{proof}
We first show
\begin{equation}\label{crit:cur:fourth}
 \frac1{P(E)}\int_{\partial E}\sup_{b\le y\le b+\Delta}
             \frac{|\partial_y^4 U_y(x)|}{24}\,dS_x
 \le 1+\frac{\pi(15.4+\|H\|_\infty/2)}{(1+b)^5}.
\end{equation}
By $|A_x(r)-1|^2\le\delta_x(r)$, the boundary mean of
$|A_x(r)-1|$ is at most $\sqrt{\delta(r)}$. For $\rho\le u\le1$,
\begin{align*}
 \left(\int_0^u\sqrt{\delta(r)}\,dr\right)^2
 &\le\int_0^\infty e^{-2r^2/u^2}\delta(r)\,dr
                  \int_0^u e^{2r^2/u^2}\,dr\\
 &\le\frac{\sqrt{2\pi}\,95(1.125)^2}{64}
                   u^4\int_0^1 e^{2v^2}\,dv
 <(3.35)^2u^4 .
\end{align*}
Here the Gaussian line estimate of Lemma~\ref{crit:heat3:lemma}
at $t=u/4$ uses \eqref{crit:cur:zeta}, since
$2^{-22}\le\varrho u/4\le1$. The last integral is less than
$2.37$ by summing $2^k/((2k+1)k!)$ through $k=10$ and bounding
the tail geometrically. We combine the two integrals defining
$U_y$ on $[\rho,1]$ before taking absolute values. Integration
by parts with the decreasing weight bounds their contribution by
\[
 2\pi\int_\rho^1\sqrt{\delta(r)}\,r^{b-1}
                 \frac{\log^4 r}{24}\,dr
 \le\frac{4\pi\cdot3.35}{(1+b)^5}.
\]
On $r\ge1$ use $\mathcal J(r^2\chi)=V_0$ and maximize
$r^{-2.74}\log^4 r$. The two integrals contribute at most
\[
 \frac{2\pi\,2^{0.26}(\log 2)^5}{120}
 +\frac{V_0}{24}\left(\frac4{2.74\,e}\right)^4<0.03 .
\]
For the remaining terms use
\[
 \frac{2^y}{1+y}=\frac12\int_0^2r^y\,dr,\qquad
 \frac{2\pi}3 Q_y=\frac{\pi}{\sigma-1}\int_0^{\log\sigma}
       \frac1v\int_0^v r^y(1-r^2/v^2)\,dr\,du,\quad v=2e^{-u}.
\]
Since $\int_0^{\log\sigma}du/v=(\sigma-1)/2$, the absolute
$i$th derivatives divided by $i!$ are bounded, respectively,
by $1/2$ and $\pi/2$ times
\[
 (1+b)^{-i-1}+2^{0.26}(\log 2)^i/i!,\qquad i=3,4.
\]
Here we split the inner integral at one and use $v-1\le1$.
The second summand is below $0.067$ and $0.012$, respectively.
Collecting the coefficients of $(1+b)^{-5}$ gives
$\pi(15.4+\|H\|_\infty/2)$. All remaining terms total at most
\[
 0.03+0.012\pi+\frac\pi2(26\cdot0.012+0.26\cdot1.067)<1.
\]
This proves \eqref{crit:cur:fourth}.

Write $\tau=(a-b)/\Delta$. By \eqref{crit:cur:interptab} and
\eqref{crit:cur:fourth} the Hermite remainder, divided by
$p\Delta^2$, is at most
\[
 6(20\Delta^2+0.08)\tau^2(1-\tau)^2
 \le \frac{125}{16}\Delta^2+0.12\tau(1-\tau),
\]
using $\tau(1-\tau)\le1/4$. On the other hand,
\eqref{crit:cur:cost} and $0.38\cdot3.09/1.26>0.93$ give
\[
 \frac{\lambda V_0}{p\Delta^2}(N_b-c_b)
 \ge0.93(0.052-0.039\tau^2)
 >0.12\tau(1-\tau)+1/200 .
\]
The last inequality follows by completing the square, since
$0.04836-0.12^2/(4\cdot0.08373)>1/200$.
\end{proof}

\subsection{The final boundary comparison}

Write $x=1000a$, $z=1000d$. For $x\in[0,260]$
define the upper envelope
\begin{equation}\label{crit:cover:m}
 m(x)=215+5\mathbf1_{\{x\ge50\}}-10\mathbf1_{\{x>165\}}
                                   -10\mathbf1_{\{x>210\}}.
\end{equation}
This convention retains the larger bound at every shared endpoint.

\begin{lemma}\label{crit:cover}
The $59$ closed parameter boxes defined below cover
\[
 0\le x\le260,\qquad 100\le z\le m(x),\qquad 3\le j\le9.2 .
\]
For a putative first contact in this region the bounds $D\le R$,
$M\le M_0$ associated to each applicable box hold.
\end{lemma}
\begin{proof}
On $[0,180]$ divide the $x$-axis at $30,50,80,110,140$.
Number the six intervals by $i=1,\dots,6$ and the eight boxes
in each by $8(i-1)+k$. For $100\le z\le200$
the construction is as follows.
\begin{itemize}
\item For $3\le j\le6$ split at $z=140,170$ and take
$k=1,4,5$ in order.
\item On the entire $z$-interval take $k=2,3$ for
$j\in[6,8]$ and $j\in[8,9.2]$, respectively.
\end{itemize}
On $200\le z\le215$ for $i=1,2$, and $200\le z\le220$
for $i\ge3$, take $k=6,7,8$ for $j\in[3,6],[6,8],[8,9.2]$,
respectively. At $x=50$ the third interval gives coverage up to $220$.

The bounds are given in pairs $1000(R,M_0)$.
For $k=1,4,5$ take $(4400,2810),\allowbreak (4750,3080),\allowbreak (5090,3330)$,
replacing the first and last at $i=6$ by $(4450,2830)$ and
$(5090,3320)$. For $k=2,3$ use $(5120,3350)$, except in boxes
$2,10,18$ where the respective pairs are
$(5110,3340),\allowbreak (5107,3158),\allowbreak (5110,3340)$.
For $k=6,7,8$ the three pairs depend on $i$.
When $i=1$ they are $(5258,3299)$ followed twice by $(5397,3418)$.
When $i=2$ we use $(5249,3275)$ twice and then $(5340,3300)$.
For $i=3$ use $(5397,3418),\allowbreak (5233,3254),\allowbreak (5398,3419)$.
For $i=4$ the first pair is $(5458,3410)$ and the other two are both $(5228,3269)$.
For both $i=5,6$ the sequence is $(5360,3417)$ followed twice by $(5444,3477)$.

For $180\le x\le260$, split at $200$. On each part repeat the
first construction for $100\le z\le200$ up to $j=8$, omitting
$k=3$. Number the boxes in the order $k=1,2,4,5$ by $49$--$52$
and $56$--$59$, respectively. The four corresponding pairs are
$(4300,2700),\allowbreak (5055,3260),\allowbreak (4630,2960),\allowbreak (4990,3210)$.
On $[180,224]\times[200,210]$ take boxes $53,54$ for
$j\in[3,6],[6,8]$ with pairs $(5090,3250),\allowbreak (5170,3320)$.
Finally box $55$ is $[180,260]\times[100,210]\times[8,9.2]$
with pair $(5170,3320)$. This suffices since $m(x)=200$ for
$x>210$.

In each case we apply Lemma~\ref{crit:lem:projections} at the lower
endpoint of $a$ and the upper endpoints of $d,j$.
These are the least favorable endpoints, so the bounds apply
throughout each closed box.
\end{proof}

For a box in Lemma~\ref{crit:cover} denote the $a$-interval
by $[b,b+\Delta]$. Restrict the box to $1000d\le m(1000a)$.
For $100b=0,3,5,8,11,14,18,20$ take $h_+$ equal to
$24,22,21,19,18,17,15,15$, respectively.
Lemmas~\ref{crit:cap3:lemma} and \ref{crit:extra:lemma} give
\[
 -h_++\mathbf1_{\{b\ge0.14\}}+\mathbf1_{\{b\ge0.20\}}
          \le h\le h_+ .
\]
For $\Delta\le0.03$ even $b=0$ and $\|H\|_\infty=24$
give \eqref{crit:cur:interptab}. For $0.03<\Delta\le0.04$
use $b\ge0.08$ and the same curvature bound, and for
$\Delta>0.04$ use $b\ge0.18$, $\Delta\le0.08$ and
$\|H\|_\infty\le15$. The respective upper bounds are
$0.061,0.064,0.080$. Thus Lemma~\ref{crit:cur:hermite}
applies on every box. In \eqref{end:angular} take
$\eta(r)=\max_{i=0,\ldots,100b}\eta_{i/100,h_+}(r)$
from \eqref{crit:cap:family}, and set
\[
 \Omega_r=\{\omega\in\mathbb S^2:S+r^2-2rW\le M_0^2\}.
\]
This restriction follows from $x-r\omega\in E$. We also impose
$Y^2+Z^2\le M_0^2$, $Z\ge0$.

We combine the two curvature estimates of Section~\ref{su:sec6}
in a single closed constraint. For $b>0$ put
$t=(M_0^2-S)/(2\sqrt S)$, with $t=\infty$ for $S=0$.
We impose
\begin{align*}
 \frac{4\pi}a-\frac{2\pi 2^a}{a(1+a)}
   -\tfrac{2\pi}3 Q_a(2-(1+a)d-h)
 \ \ge\ & \frac{V_0}5(\sqrt S-1)_+\\
 &+2\pi\int_0^1(r^{a-1}-r^2)
            \left(1+\frac r{2M_0}-\frac tr\right)_+dr .
\end{align*}
By \eqref{crit:cur:eul} the left side is the loss of potential
relative to the unit ball centered at $x$. After subtracting $1$
from the kernel the two parts of the loss are nonnegative.
Inside that ball the angular factor times $2\pi$ is a lower
bound on the unoccupied area. Outside, use
$1-r^{-s}\ge(r-1)/5$ on $[1,5.8]$ by concavity and
$\int_E |x-y|\,dy\ge V_0\sqrt S$ by the centroid identity.
For $S>0$ the positive part starts at
$2t/(1+\sqrt{1+2t/M_0})$, so only elementary powers need
integration from this point to one, with zero contribution
if the point exceeds one. The constraint is closed by
dominated convergence. We omit it for $b=0$.

The Hermite interpolant $\widetilde U_a$ has radial controls
$r^{y-1}(1+\epsilon\log r)$ on $[\rho,R]$ for the stated
pairs $(y,\epsilon)$. Define
\[
 L_\varepsilon=\widetilde U_a-
 \mathcal J(\mathbf1_{\{\varepsilon\le r<\rho\}}
                    r^{a-1}(\chi-\chi_0)).
\]
Write $g$ for the coefficients in \eqref{crit:eq:current},
with $\lambda\ge0.38$. Set
\begin{align*}
 \mathcal W={}& A/p+B'+\mathcal J(\mathcal F\chi)
          -6|L_\varepsilon|+192\pi\varepsilon^{3/4}\\
 &+\pi\left(0.343C\sum_n w_n\ell_n^2-
                   \int_\rho^R\mathcal G(r)\delta_x(r)\,dr\right)\\
 &+\frac\pi4\left(101\rho^{5/4}
                   -\int_\varepsilon^\rho r^{-7/4}\delta_x(r)\,dr\right).
\end{align*}
As in \eqref{polar:bound}, $K_{a,d,j}$ consists of the admissible
triples $(Y,Z,h)$ together with their moment vectors $v_*$.
These are the moments of the coefficients of $\mathcal F$ in $g$,
of the kernel of $L_\varepsilon$ and of the two weights of
$\delta_x$ multiplied by $\omega_1$ on the indicated intervals.
We impose \eqref{crit:cur:vol} and the angular constraints in
\eqref{num:support}. Since the kernels are continuous in $L^1$ through
$a=0$, the graph is compact by Lemma~\ref{num:moment}.
Since $L_\varepsilon$ is independent of $g$, both comparisons
are affine in $g$. Each reduces by \eqref{num:dual} to one
maximum on a closed bounded set.

\begin{numericallemma}\label{crit:lem:angular}
On each of the boxes in Lemma~\ref{crit:cover} the numerical comparison is
\begin{equation}\label{crit:finite}
 \max_{a,d,j}\min_g\max_{(Y,Z,h,v_*)\in K_{a,d,j}}\mathcal W
                +\frac{125}{16}\Delta^4\le 0 .
\end{equation}
It excludes a first contact in the region of that lemma.
\end{numericallemma}
\begin{proof}
We add \eqref{crit:eq:charge} to the integrand of
\eqref{crit:eq:current}, discarding
$-\pi\mathcal G(r)\delta_x(r)$ off $[\rho,R]$. We multiply the difference
between the right and left sides of \eqref{crit:cur:eul}
by the measurable function $\beta=-6\operatorname{sgn}
L_\varepsilon$. After the cutoff its contribution is
$-6|L_\varepsilon|+\beta(U_a-\widetilde U_a)$. Thus
\eqref{crit:finite} and \eqref{crit:cur:herm} give
\begin{align*}
 \lambda V_0(N_b-c_b)
 &\le \langle\mathcal W\rangle+
          |\langle\beta(U_a-\widetilde U_a)\rangle|\\
 &\le\lambda V_0(N_b-c_b)-p\Delta^2/200,
\end{align*}
a contradiction.

For a fixed spatial point and any density realizing $v_*$ we use
$-6|L_\varepsilon|\le\beta L_\varepsilon$ for $|\beta|\le6$
and add $\mu\cdot(u-\mathcal J(U\chi))$ with
$\mu\in[-1200,1200]^4$. At each vertex we take the four cubic
controls of the global coefficients with $\lambda\ge0.38$.
The local $\mu$ may vary between controls, but $\beta$ must
be common to all four. We interpolate the local multipliers
trilinearly and use Lemma~\ref{crit:moment:quadratic} for $(d,T)$.

For $h$ in the stated interval we take
$|Y|,Z\le\lceil M_0\rceil$, $Z\ge0$, and split at $Y=-2,0,2$.
Boxes with $\inf S>M_0^2$ may be discarded.
For $b>0$ we may bound the curvature constraint from below
by integrating only from an upper bound for $t$ to one when
that bound is less than one. For the exterior term use a
lower bound for $\sqrt S$, for instance $M_0-t$, and in the Euler
expression allow $0\le d\le0.26$.

The spatial interpolation uses \eqref{common:edge} in all
three coordinates and the pure second derivatives from
Lemmas~\ref{su:mc:exclusion} and \ref{su:scd:furthest}
at fixed density. The flux $-\lambda\Psi_b\omega_1$ and the
added angular terms have zero spatial derivatives.
When bounding the other derivatives below $\rho$, we integrate
the absolute values over the full sphere. In the variable
$u=r^{1/4}$ the contribution is at most $16\pi\,2^{-5}$ times a
bound for the sum of the absolute coefficients after multiplication
by $u^3$. In particular no derivative of a pointwise maximum or
of the error in \eqref{crit:cur:tail} is used.

We evaluate the radial terms only after spatial interpolation.
Below $\rho$ we use \eqref{crit:cur:tail} with the enlarged
constant $115$, which includes the entire cutoff error.
Below $u=1/32$ the ordinary powers $u^i$ in the density,
including the Jacobian apart from the common factor of $4$,
are replaced by $2^{-5(i+1)}/(i+1)$ for integration and by
$[0,2^{-5i}]$ to compute $K_*$ in \eqref{crit:cur:tail}. This also
applies to $i=3+4b$. Above $1/32$ split at the knots, including $\ell_n^{1/4}$,
and use the right endpoint values of $\mathcal G$. The two
nonpolynomial factors are
\[
 u^{4y-1}(1+4\epsilon\log u),\qquad u^3\Psi_b(u^4).
\]
Their fourth derivatives are, respectively,
\begin{align*}
 &\left.(1+4\epsilon\partial_\alpha)
   \big[\alpha(\alpha-1)(\alpha-2)(\alpha-3)u^{\alpha-4}\big]
       \right|_{\alpha=4y-1},\\
 &4(1+4b)(2+4b)(3+4b)u^{4b-1}.
\end{align*}
In particular the second formula holds at $b=0$. Each derivative
is a power of $u$ times an affine function of $\log u$. Unless constant, it has at most one
interior turning point. Its absolute maximum occurs at an endpoint or at this point.
For a fourth derivative bounded by $L$ on a cell of length $w$,
the integrated Hermite error is at most
\[
 \frac{16\pi L w^5}{24}\int_0^1t^2(1-t)^2\,dt
 =\frac{16\pi L w^5}{720},
\]
times $|\beta|$ and $\lambda$, respectively. We include these errors
at the vertices separately from \eqref{crit:cur:herm}.

At $b=0$ the flux factor $4u^3\log u$ ranges in
$[-20(\log2)\,2^{-15},0]$ below $1/32$ and integrates there
to $-\rho(5\log2+1/4)$. The scalar endpoint values in $U_y$
follow by expansion through order two. With $L=\log 2$,
\begin{align*}
 Q_0&=\frac{L}{3(\sigma-1)},\qquad
 Q_0'=Q_0\left(\frac56L-\frac43\right),\\
 \int_\rho^2 r^{y-1}\,dr-\frac{2^y}{1+y}
 &=21L-1+y(1-L-399L^2/2)+O(y^2).
\end{align*}

For the polynomial terms we apply Lemma~\ref{su:scd:furthest}. In the
unit coordinate $t$, we retain terms of degree at most $n$ exactly and
enclose $t^i$ by $[0,t^n]$ for $i>n$. Each Bernstein basis
function has integral $1/(n+1)$. At an angular
control we use the two tangent bounds of Section~\ref{ang:sec4}
for the term in $\omega_1^2$, followed by
\eqref{crit:common:affine} with $\eta$ evaluated at the right end of
the radial cell. We may use the following additional constraint.
Wherever $\chi>0$ on the product of the spatial box and
the radial cell,
\[
 \operatorname{mid}(Y)\omega_1+\operatorname{mid}(Z)\omega_2
 +\frac{\operatorname{osc}Y+\operatorname{osc}Z}2
 \ge\frac{(\inf r)^2+\inf S-M_0^2}{2\inf r}.
\]
Indeed the left side dominates $W$ by the midpoint and
width bounds. Since $S+r^2-2rW\le M_0^2$, the expression on
the right is a lower bound for $W$ by monotonicity in $r$.
We may add any nonnegative multiple of the difference
before using \eqref{crit:common:affine}. If
$\inf r>M_0+\sqrt{\sup S}$, the integral against $\chi$ vanishes.

After adding $125\Delta^4/16$ at each control, we bound the cubic on the
exponent interval by midpoint subdivision of its Bernstein
coefficients to depth at most four. If the bound exceeds $-10^{-6}$,
we refine the spatial boxes. Over the four sectors of the
$59$ boxes the resulting numerical upper estimate, including
$125\Delta^4/16$ and the cutoff error, is at most $-10^{-6}$.
This proves \eqref{crit:finite}.
\end{proof}

\section{Proof of the main theorem}\label{final:proof}
\begin{proof}[Proof of Theorem~\ref{main:thm}]
In Section~\ref{part:small} we proved both assertions for $0<s\le1.07$.
For $1.07<s<3$, Lemmas~\ref{main:reduction}
and~\ref{joint:perimeter} reduce the problem to uniqueness
at $t_s$. By Lemma~\ref{joint:rc}, uniqueness holds up to and
including $s=2.01$.

Suppose that uniqueness fails at some larger exponent. By
Lemma~\ref{late:first} there is a least such exponent $s_c$ and
a nonspherical minimizer satisfying
\[
 1<p<\sigma,\qquad p+t_{s_c}q_{s_c}=1+t_{s_c}.
\]
Lemmas~\ref{joint:boundary}, \ref{su:ex:cross} and
\ref{late:mid} rule out, respectively, the intervals
$(2.01,2.43]$, $[2.43,2.65]$ and $[2.65,2.74]$.
Hence $0<a=3-s_c<0.26$. By Lemmas~\ref{ang:bridge:prop},
\ref{ang:cap:bound} and~\ref{crit:pol:main},
\[
 0.10<d<0.25,\qquad j=T/d>3 .
\]
Lemmas~\ref{crit:curves:perimeter}, \ref{crit:curves:extra},
\ref{crit:curves:mixed} and~\ref{crit:pin:sharper} give
$j\le9.2$ and $1000d\le m(1000a)$ with $m$ as in
\eqref{crit:cover:m}. By Lemma~\ref{crit:cover}, every such point
lies in one of the regions excluded by Lemma~\ref{crit:lem:angular}.
This contradiction completes the proof.
\end{proof}

\section*{Acknowledgement}
We used AI to assist the long but finite computations.
We used AI assistance in developing and checking some of the mathematical arguments.

\end{document}